\pdfoutput=1
\documentclass[12pt]{article}

\usepackage{amsmath, amssymb, amsthm}
\usepackage{mathtools}
\usepackage{geometry}
\usepackage{hyperref}
\usepackage{enumitem}
\usepackage{booktabs}
\usepackage{array}
\usepackage{xcolor}
\usepackage{tikz}
\usetikzlibrary{arrows.meta,calc,positioning,shapes.geometric,backgrounds,fit}
\definecolor{lkblue}{HTML}{0072B2}
\definecolor{lkverm}{HTML}{D55E00}
\definecolor{lkgreen}{HTML}{009E73}
\definecolor{lkorange}{HTML}{E69F00}
\definecolor{lksky}{HTML}{56B4E9}
\definecolor{lkpurple}{HTML}{CC79A7}
\definecolor{lkgray}{HTML}{5F6B73}
\definecolor{lkplane}{HTML}{DCEBF7}
\tikzset{
  lkvec/.style={-{Stealth[length=2.6mm,width=1.8mm]}, line width=1.15pt, line cap=round},
  lkvecs/.style={-{Stealth[length=2.0mm,width=1.4mm]}, line width=0.85pt, line cap=round},
  lkthin/.style={-{Stealth[length=1.6mm,width=1.1mm]}, line width=0.55pt},
  lkaxis/.style={lkgray, line width=0.6pt, dash pattern=on 3pt off 2pt},
  lkplanefill/.style={fill=lkplane, fill opacity=0.6, draw=lkgray!50, line width=0.35pt},
  lkdot/.style={circle, fill=black, inner sep=0pt, minimum size=3.3pt},
  lkodot/.style={circle, draw=black, fill=white, line width=0.5pt, inner sep=0pt, minimum size=3.3pt},
  lkgdot/.style={circle, fill=lkgray, inner sep=0pt, minimum size=2.2pt},
  lkpanel/.style={font=\small\bfseries, anchor=north west},
  lklab/.style={font=\footnotesize, inner sep=1.5pt},
}
\usepackage{thmtools}

\hypersetup{colorlinks=true, linkcolor=blue!70!black, urlcolor=blue!70!black,
  citecolor=blue!70!black, pdfauthor={Nicholas Castillo},
  pdftitle={A Geometric Theory of Linkages in C\textasciicircum n}}

\theoremstyle{plain}
\newtheorem{theorem}{Theorem}[section]
\newtheorem{proposition}[theorem]{Proposition}
\newtheorem{lemma}[theorem]{Lemma}
\newtheorem{corollary}[theorem]{Corollary}

\theoremstyle{definition}
\newtheorem{definition}[theorem]{Definition}
\newtheorem{example}[theorem]{Example}

\theoremstyle{remark}
\newtheorem{remark}[theorem]{Remark}
\newtheorem{observation}[theorem]{Observation}

\newcommand{\C}{\mathbb{C}}
\newcommand{\R}{\mathbb{R}}
\newcommand{\Z}{\mathbb{Z}}
\newcommand{\T}{\mathbb{T}}
\newcommand{\CP}{\mathbb{CP}}
\newcommand{\norm}[1]{\left\|#1\right\|}
\newcommand{\abs}[1]{\left|#1\right|}
\newcommand{\ip}[2]{\langle #1,\, #2 \rangle}
\renewcommand{\Re}{\operatorname{Re}}
\renewcommand{\Im}{\operatorname{Im}}
\newcommand{\diag}{\operatorname{diag}}
\newcommand{\Lk}{\operatorname{lk}}
\newcommand{\sgn}{\operatorname{sgn}}
\newcommand{\Arg}{\operatorname{Arg}}
\newcommand{\Stab}{\operatorname{Stab}}
\newcommand{\wind}{\operatorname{wind}}
\newcommand{\Mat}{\operatorname{Mat}}
\newcommand{\tr}{\operatorname{tr}}
\newcommand{\one}{\mathbf{1}}
\newcommand{\calL}{\mathcal{L}}
\newcommand{\calC}{\mathcal{C}}
\newcommand{\calP}{\mathcal{P}}
\newcommand{\calA}{\mathcal{A}}
\newcommand{\G}{\mathsf{G}}
\newcommand{\bs}{\boldsymbol}
\newcommand{\tavg}[1]{\big\langle #1 \big\rangle_{t}}
\newcommand{\tw}{\operatorname{tw}}
\newcommand{\calK}{\mathcal{K}}
\newcommand{\Log}{\operatorname{Log}}
\newcommand{\N}{\mathbb{N}}
\newcommand{\hol}{\operatorname{hol}}

\makeatletter
\renewcommand*\l@subsection{\@dottedtocline{2}{1.5em}{2.8em}}
\renewcommand*\l@subsubsection{\@dottedtocline{3}{4.3em}{3.4em}}
\makeatother

\begin{document}

\title{\textbf{A Geometric Theory of Linkages in $\C^n$}}
\author{Nicholas Castillo\\[0.3em]
  {\normalsize\href{mailto:nickandpreeti@gmail.com}{\texttt{nickandpreeti@gmail.com}}}}
\date{December 2026}
\maketitle

\begin{abstract}
  We study the map $\Lambda$ sending $z \in \C^n$ to the polygonal chain in
  $\R^3$ whose $k$-th vertex is $z_k$ in the horizontal plane at height $k$.
  Under $\Lambda$ discrete calculus becomes Frenet geometry: bending and
  torsion are governed by second differences, on non-planar chains with
  nonzero bending the Frenet data are a complete invariant of the rigid
  motions preserving the construction, and the segments, read as imaginary
  quaternions, carry a canonical spin frame that is real-analytic on all of
  $\C^n$. Under Schr\"odinger evolution, single-time shape data see the
  spectrum only up to a common shift, two-time correlations see the
  eigenvalues, and zero angular momentum defines a connection whose holonomy
  separates the energy shift from the Aharonov--Anandan phase. Infinite chains
  realize sequence spaces: the norms of $\ell^1$ and $\ell^2$ measure how a
  chain approaches the height axis, in the Hardy space the spirals are the
  reproducing kernels and the index of a Toeplitz operator counts the spirals
  that rest on the floor, and the linear maps that carry spirals to spirals
  are the M\"obius transformations of their ratios. The set of spirals is a
  round sphere for one segment and the hyperbolic disc for infinite chains;
  with binomial masses its points are spin coherent states and the holonomy
  along it is Berry's phase. Two chains over the same planes that do not meet
  form a braid, decided for fixed ends by their relative winding, and for
  random strands a transfer operator on the universal cover of the punctured
  plane gives the probability of every braid class and, for braided DNA, the
  free energy and torque. We also treat holomorphic graphs, multivalued
  continuation, integration and differential equations. The ingredients are
  classical; what is new is the dictionary between them and an exact account
  of what each layer of the geometry sees.
\end{abstract}

\tableofcontents
\newpage

\section*{Introduction}
\addcontentsline{toc}{section}{Introduction}

The central idea of this paper is a concrete geometric model of vectors in
$\C^n$.  We embed $\C^n$ as a space of polygonal chains in $\R^3$ by placing
the $k$-th complex coordinate in the horizontal plane at height $k$ and joining
consecutive points by segments.  The resulting \emph{linkage} $\Lambda(z)$ is
the piecewise-linear graph of the discrete function $k \mapsto z_k$: its
segment vectors carry the discrete velocity $\delta_k = z_{k+1} - z_k$ (with
unit vertical component), and the second differences
$\Delta_k = \delta_{k+1} - \delta_k$ play the role of acceleration.  The map
$\Lambda : \C^n \to \calL_n$ is a bijection, and it translates algebraic and
analytic structure (unitary group actions, Hermitian inner products,
eigenvalue equations, holomorphic maps, measures, differential equations)
into three-dimensional geometry (bending angles, torsion, winding numbers,
braids, spirals).  We use the word \emph{linkage} for such a chain, with one vertex in
each plane and free edge lengths; chains with prescribed edge lengths, closer
to the mechanical meaning of the word, are the configuration spaces of
\S\ref{sec:config}.

The main goals are: (1) to identify which geometric invariants of the linkage
are preserved by which subgroups of $U(n)$; (2) to study the topology of
spaces of linkages with prescribed combinatorial data (configuration spaces);
(3) to develop winding number invariants and understand their behavior under
group actions; (4) to determine precisely which spectral information about
a Hamiltonian $H$ is encoded in the geometry of a linkage evolving under
$z(t) = e^{-iHt}z(0)$, and in what sense; (5) to read the graph of a
holomorphic function of one variable, a curve in $\C^2$, as a family of
linkages; (6) to see the sequence spaces $\ell^1$ and $\ell^2$ as spaces
of infinite linkages; (7) to identify the linkages that represent
functionals, and to read the operator theory of the Hardy space $H^2$ in
them; (8) to treat rotation about the axis as a symmetry with a
connection, and to locate the energy shift of (4) in it; (9) to braid several
linkages over the same planes; (10) to read conformal maps onto polygons in
linkages; (11) to let holomorphic functions, single- and multivalued, act on
linkages, and to read a function $\C^n \to \C$ as a rule that adds a vertex;
(12) to find the linear maps that preserve spirals, and the geometry of the
set of spirals; (13) to integrate over families of linkages; (14) to read
the solutions of differential equations as motions of linkages; and (15) to put
probability on linkages: random walks, Brownian motion and the braiding of
random strands.

\medskip\noindent\textbf{Organization.}  The sections fall into six parts.
Part~\ref{part:finite} (\S\S\ref{sec:linkage}--\ref{sec:cpn}) builds the
representation, its invariants, the quaternion frame and the projective shape.
Part~\ref{part:topology} (\S\S\ref{sec:winding}--\ref{sec:graphs}) treats
winding numbers, configuration spaces, spectral content and graphs of
holomorphic functions.  Part~\ref{part:infinite}
(\S\S\ref{sec:sequences}--\ref{sec:hardy}) passes to infinite linkages,
duality and the Hardy space.  Part~\ref{part:transport}
(\S\S\ref{sec:holonomy}--\ref{sec:braids}) studies transport in time and
braiding.  Part~\ref{part:complex} (\S\S\ref{sec:polygons}--\ref{sec:spiral-set})
lets holomorphic functions act on linkages and studies the set of spirals.
Part~\ref{part:measure} (\S\S\ref{sec:integration}--\ref{sec:random})
integrates over linkages, moves them by differential equations and makes them
random.  The Summary collects the results and the open directions.

\medskip\noindent\textbf{Main results.}
\begin{itemize}[leftmargin=*]
  \item \emph{Frenet geometry as discrete calculus.}  Bending vanishes exactly
    where the second difference vanishes, the horizontal part of the hinge
    normal is $i\Delta_k$, the sign of the torsion is
    $\sgn\Im(\bar\Delta_k\Delta_{k+1})$, and a linkage is planar if and only
    if its hodograph $k \mapsto \delta_k$ is straight
    (Lemma~\ref{lem:normal}, Propositions~\ref{prop:torsion-delta}
    and~\ref{prop:planar}).  Read as imaginary quaternions, one product of
    consecutive segments carries both the bending and the hinge normal, and
    transport by unit quaternions gives a frame and complex curvatures $\xi_k$,
    with $\abs{\xi_k} = \sin(\theta_k/2)$, that are real-analytic on all of $\C^n$.
    The total torsion between two bent edges therefore extends across straight
    runs, although a single torsion does not
    (Proposition~\ref{prop:segment-quaternions},
    Theorem~\ref{thm:quaternion-frame}).
  \item \emph{Shape and reconstruction.}  The rigid motions preserving
    $\calL_n$ form the group $\G = \{z \mapsto e^{i\vartheta}z + \kappa\one\}$.
    The Frenet data $(\ell, \theta, \tau)$ are a complete invariant of $\G$ on
    non-planar linkages, and they satisfy exactly $n-3$ relations, because the
    lengths and bending angles together with finitely many signs already
    determine the linkage (Theorem~\ref{thm:reconstruction},
    Proposition~\ref{prop:realizability}).
  \item \emph{Winding.}  The vertex winding number $V$, which is the
    linking number with the height axis, is preserved by the center $U(1)$
    and, for $n \geq 4$, by no larger subgroup of the closure-preserving torus
    (Theorem~\ref{thm:maximal}).  It depends on where the linkage sits
    relative to the axis; its translation-invariant counterpart, the rotation
    number of the hodograph, is the integer invariant that lives on the
    polygon moduli space (\S\ref{subsec:rotation}).
  \item \emph{Polygon spaces.}  We recall the topology of the moduli space
    $M(\bs\rho)$ of closed linkages with prescribed edge lengths
    \cite{KM95, FS07}, give self-contained proofs for the quadrilateral case
    and for the surgery at a wall, and derive from the homology computation
    of \cite{FS07} the Euler characteristic
    $\chi(M(\bs\rho)) = -\sum_{S \text{ short}}(-1)^{|S|}$ for an odd number
    of edges (\S\ref{sec:config}).
  \item \emph{Spectral content.}  For $z(t) = e^{-iHt}z(0)$, all single-time
    shape data are invariant under the energy shift $H \mapsto H + \beta I$,
    so they see the spectrum at best modulo a common shift, and generically
    they see exactly that; for $n = 3$ the lengths and bending angles leave
    the reflection $\lambda \mapsto -\lambda$ as well
    (Theorems~\ref{thm:shift} and~\ref{thm:shape-recovery}).  Two-time
    correlations see the eigenvalues themselves.  The lagged cross-correlation
    of the differences satisfies $\mathbf R(s) = D\,\mathbf C(s)\,D^*$; from
    its trace, $n$ lags recover the eigenvalues and $n - 1$ never do
    (Theorem~\ref{thm:trace}).  Differencing loses exactly the circle
    $\Stab(D) \cong U(1)$: replacing $(H, z(0))$ by $(UHU^*, Uz(0))$ with
    $U \in \Stab(D)$ leaves the whole difference trajectory unchanged, and
    generically this is the only ambiguity (Theorem~\ref{thm:stab}); one
    cross-correlation with the common mode removes it
    (Theorem~\ref{thm:completion}).
  \item \emph{Graphs of holomorphic functions.}  For $n = 2$ the graph of
    $f$ becomes a congruence of lines.  Its twist form is isotropic exactly
    where $f$ satisfies the Cauchy--Riemann equations, and its density is
    then $\Im f'$ (Theorem~\ref{thm:CR-geometry}); the derivative acts on
    neighbouring lines as a screw (Theorem~\ref{thm:screw}); fixed points
    are the vertical lines, and the height of the waist of the lines around
    them tells attracting, indifferent and repelling fixed points apart
    (Proposition~\ref{prop:multiplier});
    orbits near an attracting fixed point are linkages with the handedness
    of the twist (Proposition~\ref{prop:orbit}); inverse functions are
    mirror images, and the sheets of a multivalued inverse carry the same
    screws exactly when they differ by constants
    (Propositions~\ref{prop:mirror} and~\ref{prop:monodromy}).
  \item \emph{Sequence spaces.}  Chains in $\ell^1$ and $\ell^2$ are asymptotic
    to the height axis, which therefore becomes intrinsic, and their shape
    determines them, but not stably (Propositions~\ref{prop:asymptote}
    and~\ref{prop:unstable}).  The isometries of $\ell^2$ see only the moment
    of inertia, those of $\ell^1$ the radial profile up to rearrangement
    (Theorem~\ref{thm:isometries}).  Membership is a property of the radial
    profile, not a summability condition on the shape
    (Theorems~\ref{thm:tail-shape} and~\ref{thm:hardy}).  The backward shift
    is a vertical translation whose eigenvectors are the spirals of
    \S\ref{sec:graphs} and whose approximate eigenvectors are helices
    (Theorem~\ref{thm:backward-shift}), and Parseval's identity says that the
    moment of inertia is the mean square of the vertex sum over all twists of
    space (Theorem~\ref{thm:parseval}).  For $0 < p < 1$, $\ell^p$ is not
    locally convex because spreading a displacement over many levels makes it
    large; the convex hull of its unit ball is the unit ball of $\ell^1$, and
    linear tests see only that hull (Theorem~\ref{thm:convexity},
    Proposition~\ref{prop:dual-p}).
  \item \emph{Dual linkages.}  A functional is represented by the chain of the
    gradients of its real part, which moves with the chains it tests; in
    $\C^n$ every linkage is its own dual (Proposition~\ref{prop:gradient}).
    The dual chains of $\ell^p$ are the chains of $\ell^q$, and $1/p + 1/q = 1$
    divides the harmonic decay between them (Theorem~\ref{thm:dual-ellp}).  The
    dual linkage of a chain slides each vertex along its ray and raises the
    radial profile to the power $p - 1$, from the phase chain on the unit
    cylinder at $p = 1$ to the spikes at the farthest vertices as $p \to \infty$
    (Theorem~\ref{thm:dual-linkage}); the norm of $\ell^1$ is nowhere Fr\'echet
    differentiable because every chain has vertices near the cone point of the
    axis (Corollary~\ref{cor:smooth}).  In $\ell^1$ and $c_0$, maximizing chains
    escape to infinity (Proposition~\ref{prop:attainment}), some functionals on
    $\ell^\infty$ are observers at infinity (Proposition~\ref{prop:observers}),
    and duality exchanges the tail of a chain with the head of its dual: the
    Copson bound on the distance to the axis is Hardy's inequality for the
    centroids of initial segments (Theorem~\ref{thm:hardy-copson}).
  \item \emph{Hardy space and operators.}  The spirals are the dual chains of
    point evaluations and form a disc of curvature $-4$ in the projective space
    of chains (Proposition~\ref{prop:spiral-disc}).  They are the common
    eigenvectors of the anticausal filters, which are exactly the operators
    commuting with lowering (Theorem~\ref{thm:filters}).  The index of a
    Toeplitz operator with polynomial symbol counts the spirals that decay
    upward and can rest on the floor at height $1$; on bi-infinite chains there
    is no floor and no index (Theorem~\ref{thm:floor}).  In weighted spaces the
    vertices carry masses, the kernels are spirals divided by the masses,
    duality inverts the masses, exchanging the Bergman and Dirichlet spaces,
    and the twist makes the spectra of weighted shifts circular
    (Proposition~\ref{prop:weighted}).
  \item \emph{Holonomy.}  Zero angular momentum about the axis defines a
    connection on the $U(1)$-bundle of linkages over their shapes; the kinetic
    energy splits into rotation and change of shape, the curvature is twice
    the Fubini--Study form, and no heading can be chosen continuously
    (Proposition~\ref{prop:connection}, Corollary~\ref{cor:heading}).  A
    cycle of shapes performed without angular momentum turns the chain
    through minus twice the area it spans; for one segment this is half the
    solid angle it encloses on the Hopf sphere, and for $n \geq 2$ every
    rotation can be produced in this way (Theorem~\ref{thm:holonomy},
    Corollary~\ref{cor:reorient}, Proposition~\ref{prop:half-area}).  Under
    Schr\"odinger evolution the angular momentum is $-E\norm z^2$, the shape
    moves at Fubini--Study speed $\Delta E$, and the rotation over a cycle is
    $-ET$ plus the holonomy of the cycle of shapes, so the energy shift lives
    entirely in the dynamical part (Proposition~\ref{prop:energy-momentum},
    Theorem~\ref{thm:cyclic}); without cyclicity the best-fit rotation plays
    the same role (Proposition~\ref{prop:open-path}).  The holonomy sees the
    position of the chain relative to the axis, so it is not a function of
    the Frenet data; the spin about the centroid gives a holonomy that is,
    with an explicit formula (Propositions~\ref{prop:sees-axis}
    and~\ref{prop:spin}).
  \item \emph{Braids.}  A single linkage is never knotted, but several
    linkages over the same planes form a geometric braid.  Two strands meet
    exactly when their difference linkage passes through the axis
    (Proposition~\ref{prop:collision}).  With fixed ends the braid is decided
    by the relative winding, each fibre of which is a contractible component
    of the space of braided pairs, and $k$ half-twists need exactly $\abs k + 2$
    levels (Theorem~\ref{thm:two-strands}).  Closed up, two strands give the
    torus links and knots $T(2, k)$, with linking number equal to the vertex
    winding of the difference (Corollary~\ref{cor:closures}).
  \item \emph{Conformal maps onto polygons.}  A Schwarz--Christoffel map is
    seen twice.  In its graph congruence the corners are focal events: the
    waist of the pencil descends to the disc plane at a convex corner and
    rises to the polygon plane at a reflex one.  In its coefficient chain each
    corner contributes a helix, with pitch set by the prevertex and damping
    by the corner angle; for regular polygons the helices cancel except at
    every $m$-th level, and the area of the polygon is the moment of inertia
    of the chain with Dirichlet masses (\S\ref{sec:polygons},
    Examples~\ref{ex:regular-polygons} and~\ref{ex:schwarz-christoffel}).
  \item \emph{Functions on linkages.}  Holomorphic functions on linkages are
    graded by rotation and twist, so a holomorphic function that turns with
    the linkage is linear, a dual chain, and no nonconstant geometric
    invariant is holomorphic (Proposition~\ref{prop:charges}).  The
    polynomial invariants of $\G$ are generated by the Hermitian products of
    segments; nearest-neighbour products generate them only rationally, and
    the Frenet data reach two segments apart
    (Proposition~\ref{prop:invariant-ring}, Remark~\ref{rem:reach}).
    Holomorphic maps that commute with rigid motions are affine averages of
    vertices, and those that preserve every shape are rigid in rotation but
    may move each linkage by a holomorphic function of its shape
    (Propositions~\ref{prop:equivariant-maps} and~\ref{prop:shape-maps}).  A
    function $\C^n \to \C$ is a rule for adding a vertex: linear rules grow
    superpositions of spirals, the model spaces of finite Blaschke products,
    and the reversible polynomial rules are the shift maps, the H\'enon maps
    for $n = 2$ (Proposition~\ref{prop:rules}).  Near a fixed point the orbit
    linkage is a spiral when the point attracts, a helix on an invariant
    curve at a Siegel point, and at a parabolic point it lies in $\ell^p$
    exactly for $p$ above the number of petals
    (Proposition~\ref{prop:orbit-linkages}).
  \item \emph{Multivalued functions.}  A multivalued function acts on a
    linkage once a branch is continued from the first vertex along the
    shadow.  The images are countable (Proposition~\ref{prop:coherent}); they
    are translates of one another exactly when $f'$ is single-valued, and
    congruent exactly when $\abs{f'}$ is
    (Proposition~\ref{prop:congruent-images}).  The coherent logarithm is the
    universal cover of the admissible linkages: a closed linkage opens into
    one whose ends differ by $2\pi$ times its vertex winding number, and
    spirals become straight (Proposition~\ref{prop:coherent-log}).  A
    Schwarz--Christoffel map continued past the circle turns the linkage
    about the corners of the polygon through twice the interior angles
    (Theorem~\ref{thm:corner-monodromy}); for a regular $m$-gon the images are
    locally finite exactly for $m = 3, 4, 6$, and dense otherwise
    (Theorem~\ref{thm:crystallographic}).
  \item \emph{M\"obius maps and the set of spirals.}  A linear map of linkage
    space that carries spirals to spirals acts on their ratios by a M\"obius
    transformation, and every M\"obius transformation arises, generated by the
    twist, the reversal of the chain and the binomial transform
    (Proposition~\ref{prop:moebius-linear}, Theorem~\ref{thm:spiral-linear}).
    Holomorphic maps of linkage space induce holomorphic maps of ratios,
    while vertexwise maps can preserve spirals and still act non-conformally
    (Proposition~\ref{prop:spiral-extensions}).  With the Fubini--Study
    metric the set of spirals is a round sphere for one segment and the
    hyperbolic disc for infinite linkages; in between its curvature tends to
    $-4$ at the spirals that collapse or grow fastest and equals
    $\frac{12}{5}(n^2 + 1)/(n^2 - 1)$ on the helices.  For $3 \leq n \leq 12$ it runs
    monotonically between these values, and the isometries are only the twist,
    the reversal and conjugation (Theorem~\ref{thm:spiral-curvature}).
  \item \emph{Integration.}  Corridors, the families of linkages whose
    vertices are confined to rectangles of their planes, generate the
    measurable families, and their volumes rebuild Lebesgue's measure and
    integral, transported by $\Lambda$ (Proposition~\ref{prop:corridors},
    Theorems~\ref{thm:volume} and~\ref{thm:transfer}).  The volume has four
    faces: plane by plane; first vertex and horizontal steps; first vertex and
    segment directions, with the weight $\prod_k\ell_k^3$; and position,
    orientation, size and shape (Theorem~\ref{thm:faces}).  Gaussian linkages
    have shapes distributed by the Fubini--Study volume, and chains with
    uniformly random upward segment directions are Cauchy walks whose
    end-to-end direction is again uniform
    (Corollaries~\ref{cor:gaussian-linkages} and~\ref{cor:cauchy}).  Linear
    maps multiply volume by $\abs{\det}^2$, and among vertexwise holomorphic maps
    $\G$ is exactly where conformality and preservation of volume meet
    (Propositions~\ref{prop:volume-linear}--\ref{prop:volume-rules}).
  \item \emph{Differential equations.}  A solution of a differential equation
    is a motion of linkages, read as the state, the phase linkage, the jet
    linkage or the sample linkage (Definition~\ref{def:readings}).  Jets
    follow the shift map of the rule, used as a vector field
    (Proposition~\ref{prop:jet-shift}).  For constant coefficients the modes
    are spirals whose ratios are the characteristic roots, the shape converges
    to the dominant spiral, and multiplying solutions by $e^{bt}$ acts on jets
    by the binomial transform (Proposition~\ref{prop:spiral-modes}).  Abel's
    identity is Liouville's theorem for jet linkages; the shift vector field
    changes volume through the last vertex, where the shift map changes it
    through the first; and Hamiltonian evolutions preserve volume and cannot
    squeeze (Proposition~\ref{prop:abel-liouville},
    Remark~\ref{rem:nonsqueezing}).  The heat flow flattens every linkage into
    a vertical plane, for generic data in the shape of a half-wave and in
    general in the shape of the first Neumann mode present; the length-shortening flow
    carries it to the straight linkage (Proposition~\ref{prop:heat-flow},
    Theorem~\ref{thm:length-flow}), and at a pole of order $p$ the jet linkage
    reaches the spiral at infinity at distance $\abs{t - t_0}/(p + n - 2)$
    (Proposition~\ref{prop:blowup}).
  \item \emph{Random linkages and braiding.}  Corridors that constrain finitely
    many planes are cylinder sets, so random-walk and Brownian linkages are
    measures on infinite linkages, and a Gaussian linkage is the bead--spring
    chain whose modes are those of the heat flow
    (Propositions~\ref{prop:cylinder} and~\ref{prop:rouse}).  For two random
    strands the braid class is a random variable decided by the difference
    walk, and every class allowed by the topology has positive probability
    (Proposition~\ref{prop:random-strands}).  For three levels its law is the
    Gaussian measure of a wedge (Theorem~\ref{thm:three-levels}); in general a
    transfer operator on the universal cover of the punctured plane gives the
    probability of every class, for strands of any thickness
    (Theorem~\ref{thm:braid-transfer}), and its kernel differs from the Brownian
    winding kernel only by a term that is exponentially small away from the
    axis (Proposition~\ref{prop:bessel-kernel}).  The free energy of braiding is
    mostly entropic, and for strands attached far apart the torque needed to
    turn the bead has a maximum before half a turn and a minimum before one turn
    (Examples~\ref{ex:braid-energy} and~\ref{ex:braid-torque}).
\end{itemize}

Several of these objects are classical in other languages.  The closed
linkages of \S\ref{sec:config} are planar polygon spaces
\cite{KM95, FS07}, and the estimators of \S\ref{sec:spectral} are standard
harmonic-retrieval methods \cite{Pis73, Sch86, RK89, SM05} applied to the
differences $Dz(t)$.  The graphs of \S\ref{sec:graphs} are line congruences,
whose classical optical invariants \cite{Sac61, GK05} we compare with ours in
Remark~\ref{rem:classical-congruences}, and the facts about $\ell^1$ and
$\ell^2$ used in \S\ref{sec:sequences} are classical
\cite{Ban32, Lam58, Cop28, Car66, Sch21, Day40}, as are the duality theory and
the operator theory of \S\S\ref{sec:duality}--\ref{sec:hardy}
\cite{Maz29, Jam64, YH52, BH64, Shi74, BS06, MR07, GMR16}.  The holonomy of
\S\ref{sec:holonomy} is the mechanical connection of a system with symmetry
\cite{Gui84, MMR90, Mon93, LR97}, the planar shapes in its last part are
Kendall's \cite{Ken84}, and for Schr\"odinger evolution its geometric part is
the phase of Berry and of Aharonov and Anandan
\cite{Ber84, Sim83, AA87, AA90, SB88}.  The quaternion frame of
\S\ref{subsec:quaternion-frame} combines quaternion rotations \cite{CS03} with
Bishop's frames \cite{Bis75} and Hasimoto's complex curvature
\cite{Has72, DS95}.  The braids of \S\ref{sec:braids} are geometric braids
\cite{KT08}.  The Schwarz--Christoffel maps of \S\S\ref{sec:polygons}
and~\ref{sec:multivalued} are classical \cite{Neh52, DT02}, as are the
singularity analysis of their coefficients \cite{FlS09}, the invariant theory,
H\'enon maps and one-variable dynamics of \S\ref{sec:functions}
\cite{Wey39, FM89, Mil06}, and the analytic continuation and cyclotomic
integers of \S\ref{sec:multivalued} \cite{For81, Was97}.  The set of spirals
of \S\ref{sec:spiral-set} is the rational normal curve \cite{GH78, Har92}.
The integral of \S\ref{sec:integration} is Lebesgue's \cite{Fol99, Fed69},
with Gaussian measures, Kendall's shapes and the Cauchy law
\cite{Bog98, Ken84, Fel71}, and the differential equations of
\S\ref{sec:odes} are treated in \cite{CL55, Arn89, Gro85, MS98}.  The
probability of \S\ref{sec:random} rests on the theorems of Kolmogorov and
Donsker \cite{Bil95, Don51}, the chain of Rouse \cite{Rou53}, the winding laws
of Spitzer and B\'elisle \cite{Spi58, Bel89, Bel91} and Bessel processes
\cite{RY91}, and its physical setting is braided DNA \cite{Mar97, CVBC05}.  What the
linkage picture adds is a geometric dictionary between these objects and an
exact account of what each geometric layer carries.  The paper is intended as a working foundation:
results are proved or referred to the literature, with open directions identified
throughout.

\clearpage
\part{Finite Linkages: Geometry, Invariants and Shape}
\label{part:finite}
\section{The Linkage Representation}
\label{sec:linkage}

\subsection{Setup and the Linkage Map}

Points of $\R^3$ are written $x = (x_1, x_2, x_3)$, and $e_1, e_2, e_3$ is the
standard basis.  We call the $x_3$-axis $\calA = \R e_3$ the \emph{height
axis}; \emph{horizontal} means orthogonal to $e_3$, and
$\pi(x) = x_1 + i x_2 \in \C$ is the horizontal projection.

\begin{definition}[Embedded planes]
  For $k = 1, \ldots, n$, the \emph{$k$-th plane} is
  $\Pi_k = \{x \in \R^3 : x_3 = k\}$, identified with $\C$ by
  \[
    \iota_k : \C \xrightarrow{\;\sim\;} \Pi_k,
    \qquad \iota_k(a + ib) = (a,\, b,\, k).
  \]
  The planes are parallel, equally spaced and perpendicular to $\calA$, which
  meets $\Pi_k$ at $\iota_k(0) = (0, 0, k)$.
\end{definition}

\begin{remark}[Orientation convention]
  \label{rem:orientation}
  Each $\Pi_k$ carries the complex orientation transported by $\iota_k$, with
  oriented basis $(e_1, e_2)$.  Since $e_1 \times e_2 = e_3$, this is
  the orientation that $+e_3$ induces on horizontal planes by the right-hand
  rule: the frame $(\Re, \Im, \text{height}) = (e_1, e_2, e_3)$ is right-handed.
  Consequently multiplication by $e^{i\vartheta}$, a counterclockwise rotation
  of $\C$, acts on $\R^3$ as the rotation about $+e_3$ through $\vartheta$ in
  the right-hand convention, a curve that turns counterclockwise in $\C$ as
  the height increases is right-handed, and a horizontal plane seen from above
  shows $\C$ in its usual orientation.  This enters
  Proposition~\ref{prop:center}, Proposition~\ref{prop:linking} and
  Theorem~\ref{thm:rigid}.
\end{remark}

\begin{definition}[Linkage map]
  A \emph{polygonal chain} in $\R^3$ is a finite sequence of points
  $P_1, \ldots, P_n$, its \emph{vertices}, together with the segments
  $[P_k, P_{k+1}]$; the order of the vertices is part of the data, so two chains
  are equal when their vertex sequences are.  Let $\calL_n$ denote the set of
  polygonal chains in $\R^3$ with exactly $n$ vertices, the $k$-th of which lies
  in $\Pi_k$.  The
  \emph{linkage map} $\Lambda : \C^n \to \calL_n$ is
  \[
    \Lambda(z) \;=\; \text{chain}\; P_1 P_2 \cdots P_n,
    \qquad P_k = \iota_k(z_k) = \bigl(\Re z_k,\; \Im z_k,\; k\bigr).
  \]
  Thus $\Lambda(z)$ is the piecewise-linear graph of $k \mapsto z_k$, drawn
  with height as the independent variable.
\end{definition}

\begin{proposition}
  $\Lambda$ is a bijection.
\end{proposition}
\begin{proof}
  Injectivity: $P_k$ determines $z_k$ via $z_k = \iota_k^{-1}(P_k)$.
  Surjectivity: any chain in $\calL_n$ has vertices $P_k \in \Pi_k$,
  uniquely defining $z_k$.
\end{proof}

\subsection{Segment Vectors and Differences}

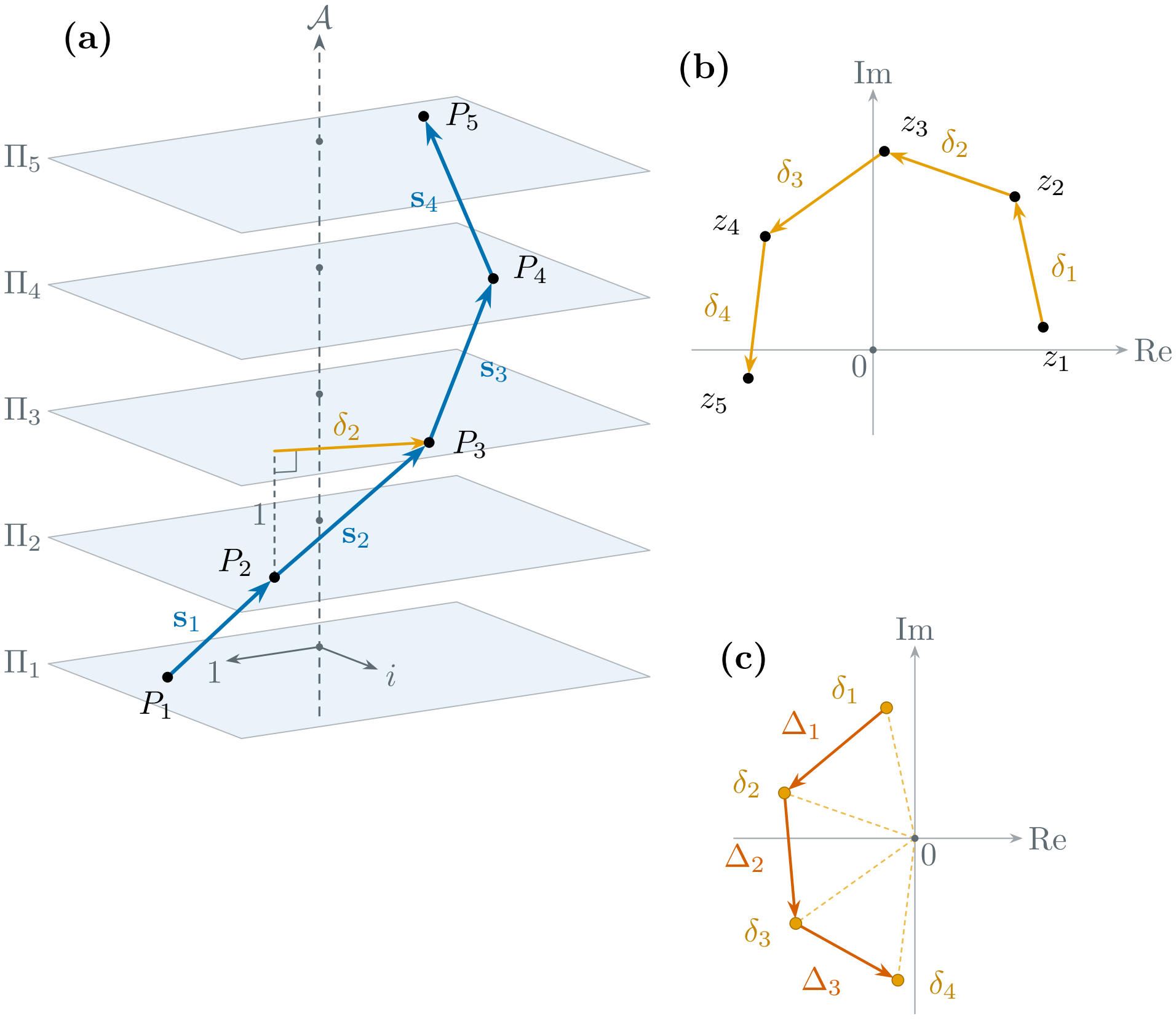
\begin{figure}[tbp]
  \centering
\begin{tikzpicture}[line join=round]
\path[lkplanefill] (1.477,1.841) -- (-2.916,1.177) -- (-0.839,0.373) -- (3.554,1.037) -- cycle;
\node[lklab, lkgray, anchor=east] at (-2.916,1.177) {$\Pi_{1}$};
\path[lkplanefill] (1.477,3.2) -- (-2.916,2.536) -- (-0.839,1.731) -- (3.554,2.395) -- cycle;
\node[lklab, lkgray, anchor=east] at (-2.916,2.536) {$\Pi_{2}$};
\path[lkplanefill] (1.477,4.558) -- (-2.916,3.894) -- (-0.839,3.09) -- (3.554,3.754) -- cycle;
\node[lklab, lkgray, anchor=east] at (-2.916,3.894) {$\Pi_{3}$};
\path[lkplanefill] (1.477,5.916) -- (-2.916,5.252) -- (-0.839,4.448) -- (3.554,5.112) -- cycle;
\node[lklab, lkgray, anchor=east] at (-2.916,5.252) {$\Pi_{4}$};
\path[lkplanefill] (1.477,7.275) -- (-2.916,6.611) -- (-0.839,5.807) -- (3.554,6.471) -- cycle;
\node[lklab, lkgray, anchor=east] at (-2.916,6.611) {$\Pi_{5}$};
\draw[lkaxis, -{Stealth[length=1.8mm,width=1.3mm]}] (0,0.611) -- (0,7.947);
\node[lklab, lkgray, anchor=south] at (0,7.947) {$\mathcal A$};
\node[lkgdot] at (0,1.358) {};
\node[lkgdot] at (0,2.717) {};
\node[lkgdot] at (0,4.075) {};
\node[lkgdot] at (0,5.434) {};
\node[lkgdot] at (0,6.792) {};
\draw[lkthin, lkgray] (0,1.358) -- (-1.009,1.206);
\draw[lkthin, lkgray] (0,1.358) -- (0.631,1.114);
\node[lklab, lkgray] at (-1.129,1.086) {$1$};
\node[lklab, lkgray] at (0.771,1.054) {$i$};
\draw[lkgray, line width=0.6pt, dash pattern=on 2pt off 1.5pt] (-0.483,2.105) -- (-0.483,3.463);
\draw[lkgray, line width=0.4pt] (-0.483,3.232) -- (-0.25,3.245) -- (-0.25,3.476);
\draw[lkvecs, lkorange] (-0.483,3.463) -- (1.18,3.555);
\node[lklab, lkorange!85!black] at (0.299,3.729) {$\delta_{2}$};
\node[lklab, lkgray] at (-0.643,2.784) {$1$};
\draw[lkvec, lkblue, shorten >=1.4pt] (-1.633,1.032) -- (-0.483,2.105);
\node[lklab, lkblue] at (-1.418,1.628) {$\mathbf s_{1}$};
\draw[lkvec, lkblue, shorten >=1.4pt] (-0.483,2.105) -- (1.18,3.555);
\node[lklab, lkblue] at (0.399,2.53) {$\mathbf s_{2}$};
\draw[lkvec, lkblue, shorten >=1.4pt] (1.18,3.555) -- (1.87,5.317);
\node[lklab, lkblue] at (1.885,4.316) {$\mathbf s_{3}$};
\draw[lkvec, lkblue, shorten >=1.4pt] (1.87,5.317) -- (1.121,7.061);
\node[lklab, lkblue] at (1.135,6.139) {$\mathbf s_{4}$};
\node[lkdot] at (-1.633,1.032) {};
\node[lklab] at (-1.753,0.732) {$P_{1}$};
\node[lkdot] at (-0.483,2.105) {};
\node[lklab] at (-0.903,2.265) {$P_{2}$};
\node[lkdot] at (1.18,3.555) {};
\node[lklab] at (1.62,3.535) {$P_{3}$};
\node[lkdot] at (1.87,5.317) {};
\node[lklab] at (2.27,5.417) {$P_{4}$};
\node[lkdot] at (1.121,7.061) {};
\node[lklab] at (1.541,7.061) {$P_{5}$};
\node[lkpanel] at (-2.916,8.225) {(a)};
\begin{scope}[shift={(5.954,4.55)}, scale=1.22]
\draw[lkgray!60, line width=0.4pt, -{Stealth[length=1.4mm]}] (-1.6,0) -- (2.25,0) node[lklab, lkgray, right] {$\mathrm{Re}$};
\draw[lkgray!60, line width=0.4pt, -{Stealth[length=1.4mm]}] (0,-0.75) -- (0,2.3) node[lklab, lkgray, above] {$\mathrm{Im}$};
\draw[lkvecs, lkorange, shorten >=1.3pt, shorten <=1.0pt] (1.5,0.2) -- (1.25,1.35);
\draw[lkvecs, lkorange, shorten >=1.3pt, shorten <=1.0pt] (1.25,1.35) -- (0.1,1.75);
\draw[lkvecs, lkorange, shorten >=1.3pt, shorten <=1.0pt] (0.1,1.75) -- (-0.95,1);
\draw[lkvecs, lkorange, shorten >=1.3pt, shorten <=1.0pt] (-0.95,1) -- (-1.1,-0.25);
\node[lklab, lkorange!85!black] at (1.695,0.725) {$\delta_{1}$};
\node[lklab, lkorange!85!black] at (0.725,1.82) {$\delta_{2}$};
\node[lklab, lkorange!85!black] at (-0.725,1.555) {$\delta_{3}$};
\node[lklab, lkorange!85!black] at (-1.365,0.375) {$\delta_{4}$};
\node[lkdot] at (1.5,0.2) {};
\node[lklab] at (1.62,-0.1) {$z_{1}$};
\node[lkdot] at (1.25,1.35) {};
\node[lklab] at (1.57,1.45) {$z_{2}$};
\node[lkdot] at (0.1,1.75) {};
\node[lklab] at (0.37,1.97) {$z_{3}$};
\node[lkdot] at (-0.95,1) {};
\node[lklab] at (-1.29,1.1) {$z_{4}$};
\node[lkdot] at (-1.1,-0.25) {};
\node[lklab] at (-1.4,-0.47) {$z_{5}$};
\node[lkgdot] at (0,0) {};
\node[lklab, lkgray, anchor=north east] at (0,0) {$0$};
\node[lkpanel] at (-1.85,2.75) {(b)};
\end{scope}
\begin{scope}[shift={(6.404,-0.7)}, scale=1.22]
\draw[lkgray!60, line width=0.4pt, -{Stealth[length=1.4mm]}] (-1.6,0) -- (0.95,0) node[lklab, lkgray, right] {$\mathrm{Re}$};
\draw[lkgray!60, line width=0.4pt, -{Stealth[length=1.4mm]}] (0,-1.55) -- (0,1.7) node[lklab, lkgray, above] {$\mathrm{Im}$};
\draw[lkorange!70, line width=0.5pt, dash pattern=on 1.6pt off 1.2pt] (0,0) -- (-0.25,1.15);
\draw[lkorange!70, line width=0.5pt, dash pattern=on 1.6pt off 1.2pt] (0,0) -- (-1.15,0.4);
\draw[lkorange!70, line width=0.5pt, dash pattern=on 1.6pt off 1.2pt] (0,0) -- (-1.05,-0.75);
\draw[lkorange!70, line width=0.5pt, dash pattern=on 1.6pt off 1.2pt] (0,0) -- (-0.15,-1.25);
\draw[lkvecs, lkverm, shorten >=1.4pt, shorten <=1.0pt] (-0.25,1.15) -- (-1.15,0.4);
\draw[lkvecs, lkverm, shorten >=1.4pt, shorten <=1.0pt] (-1.15,0.4) -- (-1.05,-0.75);
\draw[lkvecs, lkverm, shorten >=1.4pt, shorten <=1.0pt] (-1.05,-0.75) -- (-0.15,-1.25);
\node[lklab, lkverm] at (-1,0.995) {$\Delta_{1}$};
\node[lklab, lkverm] at (-1.5,-0.175) {$\Delta_{2}$};
\node[lklab, lkverm] at (-0.82,-1.26) {$\Delta_{3}$};
\node[circle, fill=lkorange, draw=lkorange!70!black, line width=0.3pt, inner sep=0pt, minimum size=3.6pt] at (-0.25,1.15) {};
\node[lklab, lkorange!85!black] at (-0.61,1.31) {$\delta_{1}$};
\node[circle, fill=lkorange, draw=lkorange!70!black, line width=0.3pt, inner sep=0pt, minimum size=3.6pt] at (-1.15,0.4) {};
\node[lklab, lkorange!85!black] at (-1.48,0.48) {$\delta_{2}$};
\node[circle, fill=lkorange, draw=lkorange!70!black, line width=0.3pt, inner sep=0pt, minimum size=3.6pt] at (-1.05,-0.75) {};
\node[lklab, lkorange!85!black] at (-1.38,-0.83) {$\delta_{3}$};
\node[circle, fill=lkorange, draw=lkorange!70!black, line width=0.3pt, inner sep=0pt, minimum size=3.6pt] at (-0.15,-1.25) {};
\node[lklab, lkorange!85!black] at (0.25,-1.29) {$\delta_{4}$};
\node[lkgdot] at (0,0) {};
\node[lklab, lkgray, anchor=north west] at (0,0) {$0$};
\node[lkpanel] at (-1.85,1.85) {(c)};
\end{scope}
\end{tikzpicture}
  \caption{The linkage map.  (a) $\Lambda(z)$ for $z \in \C^5$: the vertex
    $P_k = \iota_k(z_k)$ lies in the plane $\Pi_k$, which the height axis
    $\calA$ meets at $\iota_k(0)$; the gray arrows in $\Pi_1$ point along
    $\iota_1(1)$ and $\iota_1(i)$, the complex orientation of the planes
    (Remark~\ref{rem:orientation}).  Every segment vector $\mathbf s_k$ has
    height $1$ and horizontal part $\delta_k$ (shown for $k = 2$).  (b) The
    vertices $z_k$ in $\C$, joined by the first differences $\delta_k$.
    (c) The hodograph $\delta_1 \to \cdots \to \delta_4$, whose edges are the
    second differences $\Delta_k$.}
  \label{fig:linkage}
\end{figure}

\begin{definition}[First and second differences]
  For $z \in \C^n$, the \emph{first differences} and \emph{second
  differences} are
  \[
    \delta_k = z_{k+1} - z_k \quad (k = 1, \ldots, n-1),
    \qquad
    \Delta_k = \delta_{k+1} - \delta_k \quad (k = 1, \ldots, n-2).
  \]
  The \emph{segment vector} of the $k$-th edge is
  \[
    \mathbf{s}_k \;=\; P_{k+1} - P_k
    \;=\; \bigl(\Re\delta_k,\; \Im\delta_k,\; 1\bigr) \;\in\; \R^3 .
  \]
  The polygon $\delta_1 \to \delta_2 \to \cdots \to \delta_{n-1}$ in $\C$ is
  the \emph{hodograph} of $z$ (its discrete velocity curve); its edges are the
  $\Delta_k$ (Figure~\ref{fig:linkage}).
\end{definition}

\begin{observation}[Fundamental constraint]
  The height component of every segment vector is exactly $1$.  This is the
  essential geometric signature of $\calL_n$ among all polygonal chains in
  $\R^3$:
  \[
    \abs{\mathbf{s}_k}^2 \;=\; \abs{\delta_k}^2 + 1 \;\geq\; 1,
  \]
  with equality iff $\delta_k = 0$.  Set $\ell_k := \abs{\mathbf{s}_k} =
  \sqrt{1 + \abs{\delta_k}^2} \geq 1$.
\end{observation}

\begin{definition}[Difference operator]
  \label{def:D}
  The linear map $D : \C^n \to \C^{n-1}$, $D(z)_k = \delta_k$, satisfies
  $\ker D = \C\one$, where $\one = (1,\ldots,1)^T$.  Since $D$ is surjective,
  \[
    \C^n \;\xrightarrow{\;\sim\;}\; \C \times \C^{n-1},
    \qquad z \;\mapsto\; (z_1,\, D(z)),
  \]
  with inverse $z_k = z_1 + \sum_{j=1}^{k-1}\delta_j$.  As a matrix, $D$ is
  the transposed incidence matrix of the path graph on $n$ vertices: $D^*D$
  is the path-graph Laplacian $L_P$, and $DD^*$ is the $(n-1)\times(n-1)$
  tridiagonal matrix with $2$ on the diagonal and $-1$ beside it.
\end{definition}

\subsection{Polar Parametrization}

Write $z_1 = r_1 e^{i\alpha_1}$ and $\delta_k = \rho_k e^{i\psi_k}$ with
$\rho_k = \abs{\delta_k}$, and define the \emph{turning angles}
$\omega_k = \psi_{k+1} - \psi_k \pmod{2\pi}$ for $k = 1, \ldots, n-2$.  These
coordinates are valid on the open dense set where $z_1 \neq 0$ and all
$\delta_k \neq 0$.

\medskip\noindent\textbf{Parameter count.}
The data $(z_1, \delta_1, \ldots, \delta_{n-1})$ comprise $2n$ real
parameters.  In polar form they are $(r_1, \alpha_1, \rho_1, \psi_1)$ together
with $(\rho_2, \omega_1, \ldots, \rho_{n-1}, \omega_{n-2})$, that is
$4 + 2(n-2) = 2n$.

\section{Geometric Invariants}
\label{sec:invariants}

\subsection{Segment Lengths}

\[
  \ell_k \;=\; \sqrt{1 + \abs{\delta_k}^2} \;=\; \sqrt{1 + \rho_k^2}
  \;\in\; [1,\infty), \qquad k = 1, \ldots, n-1.
\]
These are determined by $D(z)$ alone, not by $z_1$.

\subsection{Bending Angles}

\begin{definition}
  For $k = 1, \ldots, n-2$, the \emph{bending angle} $\theta_k \in [0,\pi]$
  is the angle between consecutive segment vectors:
  \[
    \cos\theta_k \;=\;
    \frac{\mathbf{s}_k \cdot \mathbf{s}_{k+1}}{\abs{\mathbf{s}_k}\,\abs{\mathbf{s}_{k+1}}}.
  \]
\end{definition}

\begin{proposition}[Bending angle formula]
  \label{prop:bending}
  \[
    \cos\theta_k
    \;=\; \frac{1 + \Re(\bar\delta_k\,\delta_{k+1})}{\ell_k\,\ell_{k+1}}
    \;=\; \frac{1 + \rho_k\rho_{k+1}\cos\omega_k}{\ell_k\,\ell_{k+1}},
  \]
  the second expression where $\delta_k\delta_{k+1} \neq 0$.
\end{proposition}
\begin{proof}
  Direct computation:
  $\mathbf{s}_k \cdot \mathbf{s}_{k+1}
  = \Re\delta_k\cdot\Re\delta_{k+1} + 1 + \Im\delta_k\cdot\Im\delta_{k+1}
  = 1 + \Re(\bar\delta_k\delta_{k+1})$.
  Where $\delta_k\delta_{k+1} \neq 0$, so that $\omega_k$ is defined, the polar form
  follows from
  $\Re(\bar\delta_k\delta_{k+1}) = \rho_k\rho_{k+1}\cos(\psi_{k+1}-\psi_k)
  = \rho_k\rho_{k+1}\cos\omega_k$.
\end{proof}

The numerator splits into a ``structural $1$'' (from the fixed vertical
spacing) and $\Re(\bar\delta_k\delta_{k+1})$, the real part of the complex inner
product of consecutive differences.

\begin{corollary}
  \label{cor:bending-range}
  For every $k$, $\theta_k < \pi$, and $\theta_k = 0$ if and only if
  $\Delta_k = 0$.
\end{corollary}
\begin{proof}
  The vectors $\mathbf s_k$ and $\mathbf s_{k+1}$ have the same height
  component $1$, so neither can be a negative multiple of the other, and one
  is a positive multiple of the other only if they are equal.  Finally
  $\mathbf s_k = \mathbf s_{k+1}$ iff $\delta_k = \delta_{k+1}$.
\end{proof}

\subsection{Normal Vectors and Torsion}

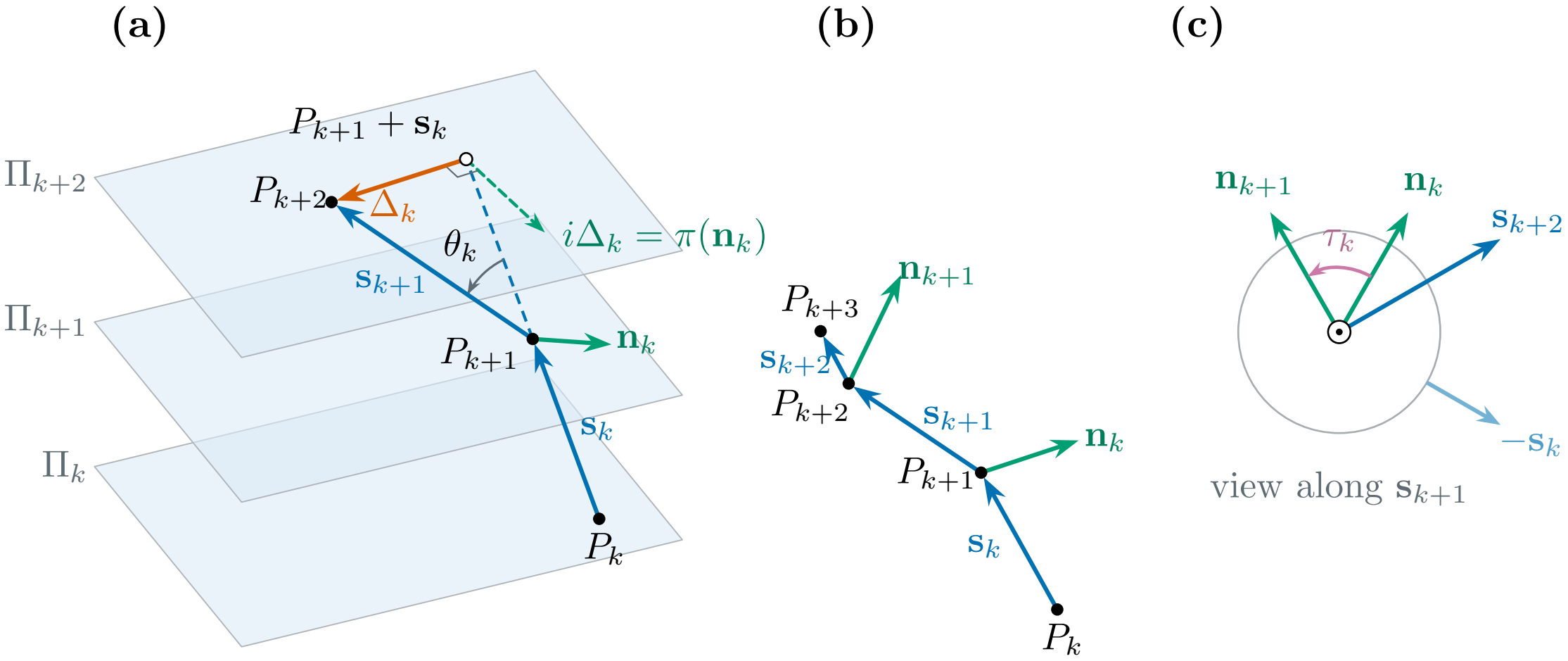
\begin{figure}[tbp]
  \centering
\begin{tikzpicture}[line join=round]
\path[lkplanefill] (0.796,1.304) -- (-3.348,0.299) -- (-1.964,-1.394) -- (2.18,-0.389) -- cycle;
\path[lkplanefill] (0.796,2.662) -- (-3.348,1.658) -- (-1.964,-0.035) -- (2.18,0.97) -- cycle;
\path[lkplanefill] (0.796,4.021) -- (-3.348,3.016) -- (-1.964,1.324) -- (2.18,2.328) -- cycle;
\node[lklab, lkgray, anchor=east] at (-3.348,0.299) {$\Pi_k$};
\node[lklab, lkgray, anchor=east] at (-3.348,1.658) {$\Pi_{k+1}$};
\node[lklab, lkgray, anchor=east] at (-3.348,3.016) {$\Pi_{k+2}$};
\draw[lkblue, line width=0.8pt, dash pattern=on 3pt off 2pt] (0.773,1.498) -- (0.147,3.188);
\draw[lkgray, line width=0.6pt, -{Stealth[length=1.5mm,width=1.1mm]}] (0.498,2.242) -- (0.487,2.237) -- (0.476,2.231) -- (0.466,2.226) -- (0.455,2.22) -- (0.445,2.214) -- (0.435,2.208) -- (0.425,2.201) -- (0.414,2.195) -- (0.404,2.188) -- (0.395,2.181) -- (0.385,2.174) -- (0.375,2.167) -- (0.365,2.16) -- (0.356,2.152) -- (0.347,2.145) -- (0.337,2.137) -- (0.328,2.129) -- (0.319,2.121) -- (0.31,2.112) -- (0.301,2.104) -- (0.292,2.095) -- (0.284,2.086) -- (0.275,2.077) -- (0.267,2.068) -- (0.259,2.059) -- (0.251,2.05) -- (0.243,2.04) -- (0.235,2.03) -- (0.227,2.021) -- (0.22,2.011) -- (0.212,2.001) -- (0.205,1.99) -- (0.198,1.98) -- (0.191,1.97) -- (0.184,1.959) -- (0.178,1.948) -- (0.171,1.937) -- (0.165,1.927) -- (0.159,1.916);
\node[lklab] at (0.1,2.376) {$\theta_k$};
\draw[lkvec, lkgreen] (0.773,1.498) -- (1.514,1.447);
\node[lklab, lkgreen!80!black] at (1.754,1.467) {$\mathbf n_k$};
\draw[lkvecs, lkgreen, dash pattern=on 2.5pt off 1.5pt] (0.147,3.188) -- (0.888,2.498);
\node[lklab, lkgreen!80!black, anchor=west] at (0.988,2.458) {$i\Delta_k = \pi(\mathbf n_k)$};
\draw[lkgray, line width=0.4pt] (-0.048,3.125) -- (0.066,3.019) -- (0.262,3.081);
\draw[lkvec, lkverm, shorten >=1.4pt] (0.147,3.188) -- (-1.119,2.784);
\node[lklab, lkverm] at (-0.536,2.746) {$\Delta_k$};
\node[lkodot] at (0.147,3.188) {};
\node[lklab, anchor=south east] at (0.047,3.288) {$P_{k+1}+\mathbf s_k$};
\draw[lkvec, lkblue, shorten >=1.4pt] (1.398,-0.192) -- (0.773,1.498);
\draw[lkvec, lkblue, shorten >=1.4pt] (0.773,1.498) -- (-1.119,2.784);
\node[lklab, lkblue] at (1.386,0.653) {$\mathbf s_k$};
\node[lklab, lkblue] at (-0.553,2.021) {$\mathbf s_{k+1}$};
\node[lkdot] at (1.398,-0.192) {};
\node[lklab] at (1.448,-0.472) {$P_{k}$};
\node[lkdot] at (0.773,1.498) {};
\node[lklab] at (0.273,1.348) {$P_{k+1}$};
\node[lkdot] at (-1.119,2.784) {};
\node[lklab] at (-1.519,2.864) {$P_{k+2}$};
\node[lkpanel] at (-3.348,4.771) {(a)};
\draw[lkvec, lkblue, shorten >=1.4pt] (5.705,-1.044) -- (4.989,0.242);
\draw[lkvec, lkblue, shorten >=1.4pt] (4.989,0.242) -- (3.744,1.079);
\draw[lkvec, lkblue, shorten >=1.4pt] (3.744,1.079) -- (3.48,1.571);
\node[lklab, lkblue] at (5.027,-0.451) {$\mathbf s_{k}$};
\node[lklab, lkblue] at (4.787,0.741) {$\mathbf s_{k+1}$};
\node[lklab, lkblue] at (3.252,1.265) {$\mathbf s_{k+2}$};
\draw[lkvec, lkgreen] (4.989,0.242) -- (5.907,0.545);
\draw[lkvec, lkgreen] (3.744,1.079) -- (4.238,2.101);
\node[lklab, lkgreen!80!black] at (6.157,0.545) {$\mathbf n_k$};
\node[lklab, lkgreen!80!black] at (4.578,2.101) {$\mathbf n_{k+1}$};
\node[lkdot] at (5.705,-1.044) {};
\node[lklab] at (5.755,-1.324) {$P_{k}$};
\node[lkdot] at (4.989,0.242) {};
\node[lklab] at (4.569,0.222) {$P_{k+1}$};
\node[lkdot] at (3.744,1.079) {};
\node[lklab] at (3.384,0.859) {$P_{k+2}$};
\node[lkdot] at (3.48,1.571) {};
\node[lklab] at (3.48,1.841) {$P_{k+3}$};
\node[lkpanel] at (3.28,4.771) {(b)};
\draw[lkgray!55, line width=0.5pt] (8.357,1.564) circle (0.95);
\draw[lkblue!55, line width=1.1pt, -{Stealth[length=2.2mm,width=1.6mm]}] (9.18,1.089) -- (9.874,0.69);
\draw[lkvec, lkblue] (8.357,1.564) -- (9.874,2.437);
\node[lklab, lkblue!70] at (10.16,0.525) {$-\mathbf s_k$};
\node[lklab, lkblue] at (10.134,2.587) {$\mathbf s_{k+2}$};
\draw[lkvec, lkgreen] (8.357,1.564) -- (9.006,2.69);
\node[lklab, lkgreen!80!black] at (9.156,2.95) {$\mathbf n_k$};
\draw[lkvec, lkgreen] (8.357,1.564) -- (7.708,2.69);
\node[lklab, lkgreen!80!black] at (7.558,2.95) {$\mathbf n_{k+1}$};
\draw[lkpurple, line width=0.9pt, -{Stealth[length=1.7mm,width=1.2mm]}] ([shift=(60.046:0.6)]8.357,1.564) arc[start angle=60.046, end angle=119.954, radius=0.6];
\node[lklab, lkpurple!85!black] at (8.357,2.424) {$\tau_k$};
\node[circle, draw=black, fill=white, line width=0.5pt, inner sep=0pt, minimum size=6pt] at (8.357,1.564) {};
\fill (8.357,1.564) circle (0.9pt);
\node[lklab, lkgray, anchor=north] at (8.357,0.314) {view along $\mathbf s_{k+1}$};
\node[lkpanel] at (6.607,4.771) {(c)};
\end{tikzpicture}
  \caption{Geometry at a hinge.  (a) Continued straight from $P_{k+1}$, the
    segment $\mathbf s_k$ reaches $\Pi_{k+2}$ at $P_{k+1} + \mathbf s_k$; the
    actual vertex $P_{k+2}$ differs from this point by the horizontal vector
    $\Delta_k$, so $\theta_k = 0$ exactly when $\Delta_k = 0$
    (Corollary~\ref{cor:bending-range}).  The hinge normal
    $\mathbf n_k = \mathbf s_k \times \mathbf s_{k+1}$ has horizontal part
    $\pi(\mathbf n_k) = i\Delta_k$, perpendicular to $\Delta_k$
    (Lemma~\ref{lem:normal}).  (b) The hinge normals at two consecutive
    hinges.  (c) Seen along $\mathbf s_{k+1}$, which points at the viewer,
    both normals lie in the picture plane, and the signed torsion $\tau_k$ is
    the angle from $\mathbf n_k$ to $\mathbf n_{k+1}$, equal to the angle
    from $-\mathbf s_k$ to $\mathbf s_{k+2}$.  Here $\tau_k > 0$ and
    $\Im(\bar\Delta_k\Delta_{k+1}) > 0$, as
    Proposition~\ref{prop:torsion-delta} requires.}
  \label{fig:hinge}
\end{figure}

\begin{definition}
  For $k = 1, \ldots, n-2$, the \emph{hinge normal} is
  $\mathbf{n}_k = \mathbf{s}_k \times \mathbf{s}_{k+1}$ (Figure~\ref{fig:hinge}).
\end{definition}

\begin{lemma}
  \label{lem:normal}
  \[
    \mathbf{n}_k \;=\;
    \bigl(-\Im\Delta_k,\;\; \Re\Delta_k,\;\; \Im(\bar\delta_k\delta_{k+1})\bigr),
    \qquad
    \pi(\mathbf n_k) = i\,\Delta_k,
  \]
  \[
    \abs{\mathbf{n}_k}^2 \;=\; \abs{\Delta_k}^2 + \Im(\bar\delta_k\delta_{k+1})^2
    \;=\; \ell_k^2\,\ell_{k+1}^2\sin^2\theta_k .
  \]
  In particular $\mathbf n_k \neq 0$ if and only if $\Delta_k \neq 0$.
\end{lemma}
\begin{proof}
  Set $\mathbf{s}_k = (a,b,1)$ and $\mathbf{s}_{k+1} = (c,d,1)$.  Then
  $\mathbf{s}_k \times \mathbf{s}_{k+1} = (b-d,\; c-a,\; ad-bc)$, and
  $b - d = -\Im\Delta_k$, $c - a = \Re\Delta_k$,
  $ad - bc = \Im(\bar\delta_k\delta_{k+1})$.  The horizontal part is
  $-\Im\Delta_k + i\Re\Delta_k = i\Delta_k$.  The norm identities follow from
  $\abs{\mathbf{a}\times\mathbf{b}}^2 = \abs{\mathbf{a}}^2\abs{\mathbf{b}}^2
  - (\mathbf{a}\cdot\mathbf{b})^2$, and the last claim from the first one
  together with Corollary~\ref{cor:bending-range}.
\end{proof}

\begin{definition}[Torsion]
  \label{def:torsion}
  Let $k \in \{1, \ldots, n-3\}$ with $\Delta_k \neq 0$ and
  $\Delta_{k+1} \neq 0$.  The \emph{torsion angle} $\phi_k \in [0,\pi]$ is the
  angle between successive hinge normals,
  $\cos\phi_k = \mathbf{n}_k \cdot \mathbf{n}_{k+1}/(\abs{\mathbf{n}_k}\,\abs{\mathbf{n}_{k+1}})$,
  and the \emph{signed torsion} is
  \[
    \tau_k \;=\; \operatorname{atan2}\Bigl(
      \frac{(\mathbf n_k \times \mathbf n_{k+1})\cdot \mathbf s_{k+1}}{\ell_{k+1}},\;
      \mathbf n_k \cdot \mathbf n_{k+1}\Bigr) \;\in\; (-\pi, \pi].
  \]
  By Proposition~\ref{prop:torsion-delta}(ii), $\mathbf n_k \times \mathbf n_{k+1}$
  is parallel to $\mathbf s_{k+1}$, so $\abs{\tau_k} = \phi_k$.
\end{definition}

\begin{proposition}[Torsion through second differences]
  \label{prop:torsion-delta}
  For $k = 1, \ldots, n-3$:
  \begin{enumerate}[label=(\roman*)]
    \item $\det(\mathbf s_k, \mathbf s_{k+1}, \mathbf s_{k+2})
      = \Im\bigl(\bar\Delta_k\Delta_{k+1}\bigr)$;
    \item $\mathbf n_k \times \mathbf n_{k+1}
      = \det(\mathbf s_k, \mathbf s_{k+1}, \mathbf s_{k+2})\;\mathbf s_{k+1}$;
    \item $\mathbf n_k \cdot \mathbf n_{k+1}
      = \Re\bigl(\bar\Delta_k\Delta_{k+1}\bigr)
      + \Im(\bar\delta_k\delta_{k+1})\,\Im(\bar\delta_{k+1}\delta_{k+2})$.
  \end{enumerate}
  Consequently, when $\Delta_k, \Delta_{k+1} \neq 0$,
  \begin{gather*}
    \tau_k = \operatorname{atan2}\Bigl(\ell_{k+1}\Im\bigl(\bar\Delta_k\Delta_{k+1}\bigr),\;
      \mathbf n_k\cdot\mathbf n_{k+1}\Bigr),\\
    \sgn\tau_k = \sgn\Im\bigl(\bar\Delta_k\Delta_{k+1}\bigr)
    \quad \text{if } 0 < \phi_k < \pi .
  \end{gather*}
\end{proposition}
\begin{proof}
  (i) Subtracting the first row from the other two leaves the rows
  $(\Re\delta_k, \Im\delta_k, 1)$, $(\Re\Delta_k, \Im\Delta_k, 0)$ and
  $(\Re(\Delta_k+\Delta_{k+1}), \Im(\Delta_k+\Delta_{k+1}), 0)$; expanding
  along the last column gives
  $\Im\bigl(\bar\Delta_k(\Delta_k + \Delta_{k+1})\bigr)
  = \Im(\bar\Delta_k\Delta_{k+1})$.
  (ii) is the identity
  $(\mathbf a\times\mathbf b)\times(\mathbf b\times\mathbf c)
  = \det(\mathbf a,\mathbf b,\mathbf c)\,\mathbf b$.
  (iii) The horizontal parts of $\mathbf n_k, \mathbf n_{k+1}$ are
  $i\Delta_k, i\Delta_{k+1}$ (Lemma~\ref{lem:normal}), and the dot product
  of horizontal vectors $u, v \in \C$ is $\Re(\bar u v)$; the height
  components contribute the second term.  The formula for $\tau_k$ follows
  from (i), (ii) and $\mathbf s_{k+1}\cdot\mathbf s_{k+1} = \ell_{k+1}^2$: the first
  argument of $\operatorname{atan2}$ in Definition~\ref{def:torsion} is
  $\det(\mathbf s_k, \mathbf s_{k+1}, \mathbf s_{k+2})\,\ell_{k+1}
  = \ell_{k+1}\Im(\bar\Delta_k\Delta_{k+1})$.  If $0 < \phi_k < \pi$ then
  $\tau_k \notin \{0, \pi\}$, so this argument is nonzero, and $\operatorname{atan2}(y, x)$
  has the sign of $y$ when $y \neq 0$; since $\ell_{k+1} > 0$, the sign statement
  follows.
\end{proof}

\begin{remark}[Continuum analogue]
  For a smooth curve $r(t) = (\Re\gamma(t),\, \Im\gamma(t),\, t)$, the graph
  of $\gamma : \R \to \C$, the same computation gives
  $\det(r', r'', r''') = \Im(\bar\gamma''\gamma''')$, and the torsion is
  $\det(r', r'', r''')/\abs{r' \times r''}^2$.  The second differences
  $\Delta_k$ thus play the role of $\gamma''$, and
  Proposition~\ref{prop:torsion-delta} is the discrete form of
  $\tau \propto \Im(\bar\gamma''\gamma''')$.
\end{remark}

\subsection{Invariant Count and the Frenet Deficit}
\label{subsec:count}

The Frenet data $(\ell_k, \theta_k, \tau_k)$ consist of
$(n-1) + (n-2) + (n-3) = 3n-6$ numbers (for $n \geq 3$), and they determine a
polygonal chain with nonzero bending angles up to proper rigid motion.  For
$n \geq 2$ the proper rigid motions of $\R^3$ that map $\calL_n$ to itself,
acting on vertices, are the rotations about the height axis composed with
horizontal translations; in coordinates they form the three-dimensional group
\[
  \G \;=\; \{\, z \mapsto e^{i\vartheta}z + \kappa\one \;:\; \vartheta \in \R,\ \kappa \in \C \,\}
  \;\cong\; U(1) \ltimes \C .
\]
Indeed, the $k$-th vertex of a chain in $\calL_n$ can be any point of $\Pi_k$,
so a motion $g(x) = Ax + b$ preserving $\calL_n$ maps $\Pi_1$ and $\Pi_2$ into
themselves.  Then $\ip{Ax}{e_3}$ is constant on each of these planes, so
$A^Te_3 = \pm e_3$; the plus sign and $\ip{b}{e_3} = 0$ follow from $\pm k + \ip{b}{e_3} = k$
for $k = 1, 2$.  A proper $A$ fixing $e_3$ is a rotation about the height axis,
and $b$ is horizontal.  Because chains are ordered, motions that reverse the
order of the vertices are excluded: the half-turn
$H(x_1, x_2, x_3) = (x_1, -x_2, n + 1 - x_3)$ maps the point set of $\Lambda(z)$
onto that of $\Lambda(\bar z_n, \ldots, \bar z_1)$, the composition of reversal and
complex conjugation (cf.\ \S\ref{sec:spiral-set}), but it sends the $k$-th
vertex to $\Pi_{n+1-k}$.
Hence the shapes of linkages form a family of dimension $2n - 3$, and the
Frenet data of linkages satisfy $(3n-6) - (2n-3) = n-3$ relations.
Geometrically, a chain lies in $\calL_n$ after a rigid motion iff some unit
vector $e$ satisfies $\ip{\mathbf s_k}{e} = 1$ for all $n-1$ segment vectors
(Proposition~\ref{prop:realizability}); the choice of the direction
$e \in S^2$ absorbs two of these $n-1$ conditions.  Algebraically, the
$2n-3$ numbers $(\ell, \theta)$ together with finitely many signs already
determine the shape (Theorem~\ref{thm:reconstruction}), so the torsions are
functions of them (Corollary~\ref{cor:torsion-determined}).

\section{The Reconstruction Problem}
\label{sec:reconstruction}

\begin{theorem}[Reconstruction]
  \label{thm:reconstruction}
  Let $n \geq 3$.  Suppose we are given $z_1 \in \C$, $\psi_1 \in \R$, lengths
  $\ell_k > 1$ $(k = 1, \ldots, n-1)$, bending angles $\theta_k \in [0,\pi)$
  and signs $\varepsilon_k \in \{\pm 1\}$ $(k = 1, \ldots, n-2)$, such that,
  with $\rho_k = \sqrt{\ell_k^2 - 1}$,
  \begin{equation}
    \label{eq:feasible}
    c_k \;:=\; \frac{\ell_k\ell_{k+1}\cos\theta_k - 1}{\rho_k\rho_{k+1}} \;\in\; [-1, 1]
    \qquad (k = 1, \ldots, n-2).
  \end{equation}
  Then there is exactly one $z \in \C^n$ with first vertex $z_1$, segment
  lengths $\ell_k$, bending angles $\theta_k$, $\arg\delta_1 = \psi_1$, and
  turning angles $\omega_k = \varepsilon_k \arccos c_k$ (when $c_k = \pm1$
  both signs give the same $\omega_k \in \{0, \pi\}$).  Conversely, every
  $z$ with all $\delta_k \neq 0$ arises in this way.
\end{theorem}
\begin{proof}
  The lengths give $\rho_k = \abs{\delta_k} > 0$.  By
  Proposition~\ref{prop:bending}, the bending angles are equivalent to
  $\cos\omega_k = c_k$, which by \eqref{eq:feasible} has the solutions
  $\omega_k = \pm\arccos c_k$; the signs select one.  Then
  $\psi_{k+1} = \psi_k + \omega_k$, $\delta_k = \rho_k e^{i\psi_k}$ and
  $z_k = z_1 + \sum_{j<k}\delta_j$ are forced, which proves existence and
  uniqueness.  Conversely, any $z$ with all $\delta_k \neq 0$ satisfies
  \eqref{eq:feasible} with $\varepsilon_k = \sgn\omega_k$ (either sign when
  $\omega_k \in \{0, \pi\}$).
\end{proof}

\begin{corollary}[Torsion is determined]
  \label{cor:torsion-determined}
  Fix $\ell_k > 1$ and $\theta_k$ satisfying \eqref{eq:feasible}, and let $m$ be
  the number of $k$ with $\abs{c_k} < 1$.  The linkages with these lengths and
  bending angles form exactly $2^m$ orbits of $\G$; sign vectors that differ
  only at indices with $c_k = \pm 1$ give the same orbit.  The torsions, defined
  where $\theta_k, \theta_{k+1} > 0$, are constant on each orbit.  Hence $\tau$ is a
  function of $(\ell, \theta, \varepsilon)$, and a triple $(\ell, \theta, \tau)$ is
  realizable only if $\tau = \tau(\ell, \theta, \varepsilon)$ for some
  $\varepsilon$.  Reversing all signs corresponds to $z \mapsto \bar z$ (up
  to $\G$) and negates every $\tau_k$.
\end{corollary}
\begin{proof}
  Varying $(z_1, \psi_1)$ in Theorem~\ref{thm:reconstruction} sweeps out one
  $\G$-orbit, and $\G$ acts by proper rigid motions, which preserve $\tau$.
  Since $\G$ multiplies every $\delta_k$ by the same $e^{i\vartheta}$, two linkages with
  all $\delta_k \neq 0$ lie in the same orbit iff they have the same $\rho_k$ and
  $\omega_k$.  The admissible turning-angle vectors are
  $\omega_k = \pm\arccos c_k$, with two values when $\abs{c_k} < 1$ and one when
  $c_k = \pm 1$, so there are exactly $2^m$ of them.
  Complex conjugation negates every $\omega_k$ and is the reflection in the
  vertical plane $\{x_2 = 0\}$, which reverses orientation and so negates the
  signed torsion.
\end{proof}

\begin{proposition}[Which Frenet data come from linkages]
  \label{prop:realizability}
  Let $C \subset \R^3$ be a polygonal chain with $n \geq 3$ vertices and
  segment vectors $\mathbf s_1, \ldots, \mathbf s_{n-1}$.
  \begin{enumerate}[label=(\alph*)]
    \item $C$ is the image of a linkage $\Lambda(w)$ under a proper rigid
      motion if and only if some unit vector $e$ satisfies
      $\ip{\mathbf s_k}{e} = 1$ for all $k$.
    \item If the $\mathbf s_k$ span $\R^3$ (that is, $C$ is not planar), then
      $e$ is unique and $w$ is unique up to $\G$.
    \item If $C = g(\Lambda(w))$ as in (a) is planar but not collinear, then the
      linkages $w'$ with $C = g'(\Lambda(w'))$ for some proper $g'$ form the set
      $\G w \cup \G\bar w$, and the two orbits coincide iff the plane of
      $\Lambda(w)$ is vertical.
  \end{enumerate}
  In particular, the Frenet data $(\ell, \theta, \tau)$ of linkages with all
  $\theta_k > 0$ are a complete invariant of the $\G$-action on non-planar
  linkages, and of the action of $\G$ and complex conjugation on planar ones.
\end{proposition}
\begin{proof}
  (a) If $C = g(\Lambda(w))$ with $g = (A, b)$ proper, then $e = Ae_3$ gives
  $\ip{\mathbf s_k(C)}{e} = \ip{A\mathbf s_k(\Lambda(w))}{Ae_3} = 1$.
  Conversely, given $e$, choose a proper rotation $A$ with $Ae = e_3$ and a
  translation placing the first vertex in $\Pi_1$; all segment vectors then
  have height component $1$, so the $k$-th vertex lies in $\Pi_k$.
  (b) The linear system $\ip{\mathbf s_k}{e} = 1$ has at most one solution
  when the $\mathbf s_k$ span $\R^3$.  Two placements as in (a) then differ
  by a proper motion fixing $e_3$ and preserving every $\Pi_k$, i.e.\ by an
  element of $\G$.
  (c) If the $\mathbf s_k$ span a plane $W$, the solutions of the linear
  system form a line $e_0 + \R\nu$ with $e_0 \in W$ and $\nu \perp W$ a unit
  vector, so the unit solutions are $e_0 \pm t\nu$ with
  $t = (1 - \abs{e_0}^2)^{1/2}$.  The reflection in the plane of $C$ fixes
  every vertex and exchanges the two solutions, so the corresponding
  linkages differ by an improper motion fixing $e_3$, that is, by
  $w \mapsto \bar w$ followed by an element of $\G$.  If $t > 0$, the two
  linkages lie in different $\G$-orbits: an element of $\G$ relating them
  would induce a proper motion of $\R^3$ that fixes every vertex of $C$
  (hence is the identity, the vertices being non-collinear) and carries one
  unit solution to the other.  Finally $t = 0$ iff the unique unit solution
  $e = e_0$ lies in $W$, i.e.\ iff the plane of $\Lambda(w)$ contains $e_3$.  In
  that case the reflection in this vertical plane preserves every $\Pi_k$, acts
  on vertices as $z \mapsto e^{i\vartheta}\bar z + \kappa\one$ for some $\vartheta, \kappa$, and fixes
  $\Lambda(w)$; hence $w = e^{i\vartheta}\bar w + \kappa\one$, so $\bar w \in \G w$ and
  the two orbits coincide.
\end{proof}

\begin{corollary}
  \label{cor:gauge}
  In Theorem~\ref{thm:reconstruction}, $z_1$ and $\psi_1$ together exhaust the
  $\G$-freedom: varying $\psi_1$ with $z_1$ fixed rotates the linkage about
  the vertical line through $P_1$, which is the subgroup of $\G$ fixing $z_1$.
  The space of shapes $\{z : \text{all } \delta_k \neq 0\}/\G$ has dimension
  $2n - 3$.
\end{corollary}

\begin{remark}[Degenerate edges]
  Theorem~\ref{thm:reconstruction} assumes all $\rho_k > 0$.  If
  $\rho_k = 0$ then $\mathbf s_k = e_3$, the angles
  $\theta_{k-1} = \arccos(1/\ell_{k-1})$ and $\theta_k = \arccos(1/\ell_{k+1})$
  are forced, and $\psi_k$ is undefined, so the bending angles no longer fix
  the direction of $\delta_{k+1}$ relative to $\delta_{k-1}$.
\end{remark}

\section{Unitary Group Actions}
\label{sec:unitary}

\subsection{\texorpdfstring{The Center $U(1)$}{The Center U(1)}}

\begin{proposition}[Center acts as rigid rotation]
  \label{prop:center}
  The scalar unitary $e^{i\vartheta}I$ acts on $\Lambda(z)$ as the rotation
  about the height axis through the angle $\vartheta$, measured in the complex
  orientation of the planes $\Pi_k$, which is the right-hand rotation through
  $\vartheta$ about $+e_3$ (Remark~\ref{rem:orientation}).
\end{proposition}
\begin{proof}
  $(e^{i\vartheta}z)_k = e^{i\vartheta}z_k$, so each $P_k$ is rotated within
  $\Pi_k$ about $\iota_k(0) \in \calA$ by the same angle $\vartheta$.
\end{proof}

\begin{corollary}
  \label{cor:U1-invariants}
  The lengths $\ell_k$, bending angles $\theta_k$, torsion angles $\phi_k$,
  signed torsions $\tau_k$ (rotations are proper motions) and the radial
  profile $(\abs{z_k})_k$ are $U(1)$-invariant.  Under $e^{i\vartheta}I$ we
  have $\alpha_1 \mapsto \alpha_1 + \vartheta$ and
  $\psi_k \mapsto \psi_k + \vartheta$, so the $U(1)$-invariant angles are the
  turning angles $\omega_k$ and $\alpha_1 - \psi_1$.  The quantities
  $\ell_k, \theta_k, \tau_k, \omega_k$ are moreover invariant under the
  translations $z \mapsto z + \kappa\one$, i.e.\ under the whole group $\G$
  of \S\ref{subsec:count}.
\end{corollary}

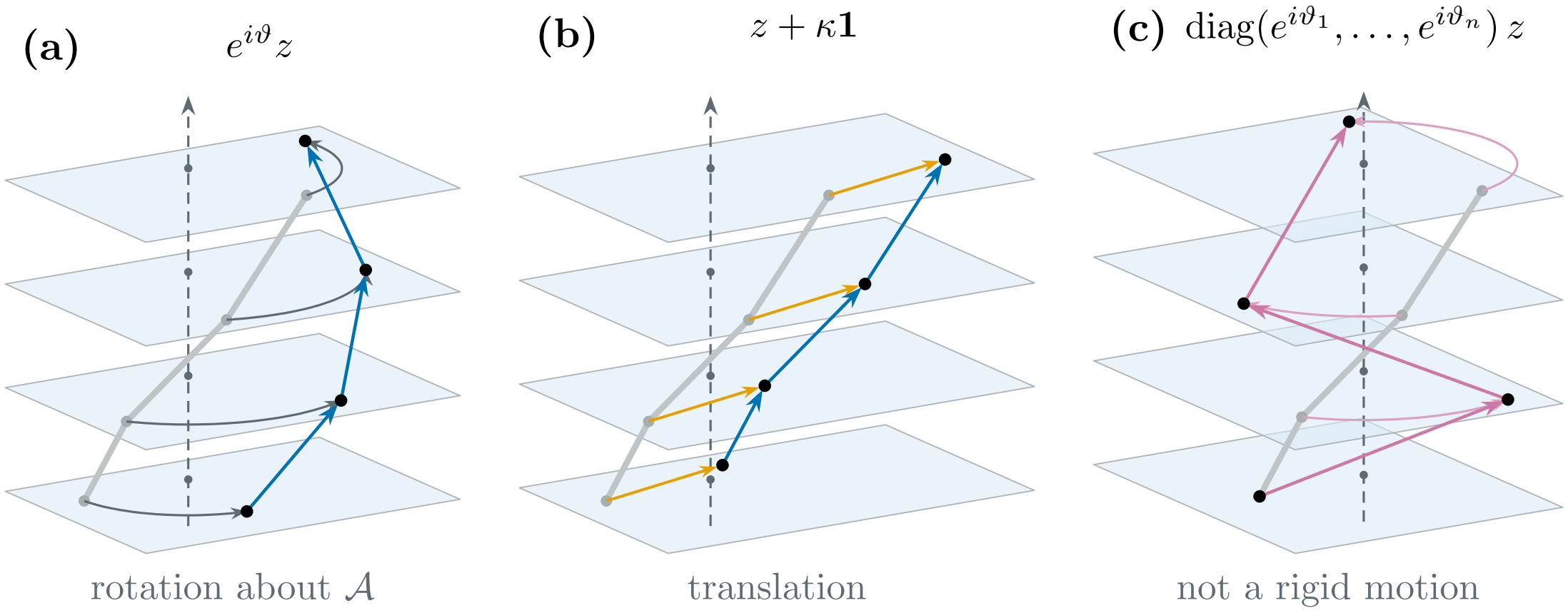
\begin{figure}[tbp]
  \centering
\begin{tikzpicture}[line join=round]
\path[lkplanefill] (2.91,1.076) -- (0,0.575) -- (1.303,0) -- (4.213,0.501) -- cycle;
\path[lkplanefill] (2.91,2.037) -- (0,1.536) -- (1.303,0.961) -- (4.213,1.462) -- cycle;
\path[lkplanefill] (2.91,2.998) -- (0,2.497) -- (1.303,1.923) -- (4.213,2.424) -- cycle;
\path[lkplanefill] (2.91,3.96) -- (0,3.459) -- (1.303,2.884) -- (4.213,3.385) -- cycle;
\draw[lkaxis, -{Stealth[length=1.8mm,width=1.3mm]}] (1.695,0.253) -- (1.695,4.242);
\node[lkgdot] at (1.695,0.685) {};
\node[lkgdot] at (1.695,1.646) {};
\node[lkgdot] at (1.695,2.608) {};
\node[lkgdot] at (1.695,3.569) {};
\draw[lkgray!40, line width=1.6pt, line cap=round] (0.731,0.486) -- (1.123,1.223) -- (2.05,2.165) -- (2.792,3.319);
\node[circle, fill=lkgray!55, inner sep=0pt, minimum size=3pt] at (0.731,0.486) {};
\node[circle, fill=lkgray!55, inner sep=0pt, minimum size=3pt] at (1.123,1.223) {};
\node[circle, fill=lkgray!55, inner sep=0pt, minimum size=3pt] at (2.05,2.165) {};
\node[circle, fill=lkgray!55, inner sep=0pt, minimum size=3pt] at (2.792,3.319) {};
\draw[lkgray, line width=0.6pt, -{Stealth[length=1.5mm,width=1.1mm]}] (0.731,0.486) -- (0.757,0.477) -- (0.785,0.468) -- (0.814,0.459) -- (0.843,0.451) -- (0.874,0.442) -- (0.906,0.434) -- (0.94,0.427) -- (0.974,0.419) -- (1.009,0.413) -- (1.044,0.406) -- (1.081,0.4) -- (1.119,0.394) -- (1.157,0.388) -- (1.196,0.383) -- (1.235,0.378) -- (1.275,0.374) -- (1.316,0.37) -- (1.357,0.367) -- (1.399,0.363) -- (1.441,0.361) -- (1.483,0.358) -- (1.526,0.357) -- (1.568,0.355) -- (1.611,0.354) -- (1.654,0.353) -- (1.697,0.353) -- (1.741,0.353) -- (1.784,0.354) -- (1.826,0.355) -- (1.869,0.357) -- (1.912,0.359) -- (1.954,0.361) -- (1.996,0.364) -- (2.038,0.367) -- (2.079,0.37) -- (2.119,0.374) -- (2.159,0.379) -- (2.199,0.384) -- (2.238,0.389);
\draw[lkgray, line width=0.6pt, -{Stealth[length=1.5mm,width=1.1mm]}] (1.123,1.223) -- (1.178,1.217) -- (1.234,1.213) -- (1.291,1.208) -- (1.348,1.205) -- (1.406,1.201) -- (1.464,1.199) -- (1.522,1.197) -- (1.58,1.195) -- (1.639,1.195) -- (1.698,1.194) -- (1.756,1.195) -- (1.815,1.196) -- (1.874,1.197) -- (1.932,1.199) -- (1.99,1.202) -- (2.047,1.205) -- (2.104,1.209) -- (2.161,1.213) -- (2.217,1.218) -- (2.272,1.223) -- (2.327,1.229) -- (2.381,1.236) -- (2.434,1.243) -- (2.485,1.25) -- (2.536,1.258) -- (2.586,1.267) -- (2.635,1.276) -- (2.683,1.285) -- (2.729,1.295) -- (2.774,1.306) -- (2.817,1.317) -- (2.859,1.328) -- (2.9,1.34) -- (2.939,1.352) -- (2.977,1.364) -- (3.012,1.377) -- (3.046,1.39) -- (3.079,1.404) -- (3.11,1.417);
\draw[lkgray, line width=0.6pt, -{Stealth[length=1.5mm,width=1.1mm]}] (2.05,2.165) -- (2.108,2.169) -- (2.164,2.173) -- (2.22,2.178) -- (2.276,2.184) -- (2.331,2.19) -- (2.384,2.196) -- (2.437,2.203) -- (2.49,2.211) -- (2.541,2.219) -- (2.591,2.227) -- (2.639,2.236) -- (2.687,2.246) -- (2.733,2.256) -- (2.778,2.266) -- (2.822,2.277) -- (2.864,2.289) -- (2.905,2.3) -- (2.944,2.313) -- (2.981,2.325) -- (3.017,2.338) -- (3.051,2.351) -- (3.084,2.365) -- (3.115,2.379) -- (3.143,2.393) -- (3.17,2.407) -- (3.195,2.422) -- (3.219,2.437) -- (3.24,2.452) -- (3.259,2.467) -- (3.276,2.483) -- (3.292,2.498) -- (3.305,2.514) -- (3.316,2.53) -- (3.325,2.546) -- (3.332,2.562) -- (3.337,2.578) -- (3.339,2.595) -- (3.34,2.611) -- (3.339,2.627);
\draw[lkgray, line width=0.6pt, -{Stealth[length=1.5mm,width=1.1mm]}] (2.792,3.319) -- (2.824,3.33) -- (2.854,3.341) -- (2.883,3.353) -- (2.911,3.365) -- (2.936,3.377) -- (2.96,3.389) -- (2.983,3.402) -- (3.004,3.415) -- (3.023,3.428) -- (3.04,3.441) -- (3.056,3.454) -- (3.07,3.468) -- (3.082,3.481) -- (3.093,3.495) -- (3.102,3.509) -- (3.109,3.523) -- (3.114,3.537) -- (3.117,3.551) -- (3.118,3.565) -- (3.118,3.579) -- (3.116,3.593) -- (3.112,3.607) -- (3.106,3.621) -- (3.098,3.635) -- (3.089,3.649) -- (3.078,3.662) -- (3.064,3.676) -- (3.05,3.689) -- (3.033,3.703) -- (3.015,3.716) -- (2.995,3.729) -- (2.974,3.741) -- (2.95,3.754) -- (2.926,3.766) -- (2.899,3.778) -- (2.871,3.79) -- (2.842,3.801) -- (2.811,3.812) -- (2.778,3.823);
\draw[lkvecs, lkblue, shorten >=1.2pt] (2.238,0.389) -- (3.11,1.417);
\draw[lkvecs, lkblue, shorten >=1.2pt] (3.11,1.417) -- (3.339,2.627);
\draw[lkvecs, lkblue, shorten >=1.2pt] (3.339,2.627) -- (2.778,3.823);
\node[lkdot] at (2.238,0.389) {};
\node[lkdot] at (3.11,1.417) {};
\node[lkdot] at (3.339,2.627) {};
\node[lkdot] at (2.778,3.823) {};
\node[lkpanel] at (0,5.01) {(a)};
\node[lklab, anchor=north] at (2.356,4.96) {$e^{i\vartheta}z$};
\node[lklab, lkgray, anchor=north] at (2.106,-0.12) {rotation about $\mathcal A$};
\path[lkplanefill] (8.155,1.192) -- (4.763,0.608) -- (6.14,0) -- (9.533,0.584) -- cycle;
\path[lkplanefill] (8.155,2.153) -- (4.763,1.569) -- (6.14,0.961) -- (9.533,1.546) -- cycle;
\path[lkplanefill] (8.155,3.115) -- (4.763,2.53) -- (6.14,1.923) -- (9.533,2.507) -- cycle;
\path[lkplanefill] (8.155,4.076) -- (4.763,3.492) -- (6.14,2.884) -- (9.533,3.468) -- cycle;
\draw[lkaxis, -{Stealth[length=1.8mm,width=1.3mm]}] (6.533,0.253) -- (6.533,4.242);
\node[lkgdot] at (6.533,0.685) {};
\node[lkgdot] at (6.533,1.646) {};
\node[lkgdot] at (6.533,2.608) {};
\node[lkgdot] at (6.533,3.569) {};
\draw[lkgray!40, line width=1.6pt, line cap=round] (5.568,0.486) -- (5.96,1.223) -- (6.888,2.165) -- (7.63,3.319);
\node[circle, fill=lkgray!55, inner sep=0pt, minimum size=3pt] at (5.568,0.486) {};
\node[circle, fill=lkgray!55, inner sep=0pt, minimum size=3pt] at (5.96,1.223) {};
\node[circle, fill=lkgray!55, inner sep=0pt, minimum size=3pt] at (6.888,2.165) {};
\node[circle, fill=lkgray!55, inner sep=0pt, minimum size=3pt] at (7.63,3.319) {};
\draw[lkthin, lkorange, line width=0.75pt, shorten >=1.5pt] (5.568,0.486) -- (6.644,0.818);
\draw[lkthin, lkorange, line width=0.75pt, shorten >=1.5pt] (5.96,1.223) -- (7.036,1.554);
\draw[lkthin, lkorange, line width=0.75pt, shorten >=1.5pt] (6.888,2.165) -- (7.964,2.497);
\draw[lkthin, lkorange, line width=0.75pt, shorten >=1.5pt] (7.63,3.319) -- (8.706,3.651);
\draw[lkvecs, lkblue, shorten >=1.2pt] (6.644,0.818) -- (7.036,1.554);
\draw[lkvecs, lkblue, shorten >=1.2pt] (7.036,1.554) -- (7.964,2.497);
\draw[lkvecs, lkblue, shorten >=1.2pt] (7.964,2.497) -- (8.706,3.651);
\node[lkdot] at (6.644,0.818) {};
\node[lkdot] at (7.036,1.554) {};
\node[lkdot] at (7.964,2.497) {};
\node[lkdot] at (8.706,3.651) {};
\node[lkpanel] at (4.763,5.126) {(b)};
\node[lklab, anchor=north] at (7.398,5.076) {$z + \kappa\mathbf 1$};
\node[lklab, lkgray, anchor=north] at (7.148,-0.12) {translation};
\path[lkplanefill] (12.56,1.25) -- (10.083,0.823) -- (11.949,0) -- (14.427,0.427) -- cycle;
\path[lkplanefill] (12.56,2.211) -- (10.083,1.785) -- (11.949,0.961) -- (14.427,1.388) -- cycle;
\path[lkplanefill] (12.56,3.173) -- (10.083,2.746) -- (11.949,1.923) -- (14.427,2.349) -- cycle;
\path[lkplanefill] (12.56,4.134) -- (10.083,3.707) -- (11.949,2.884) -- (14.427,3.311) -- cycle;
\draw[lkaxis, -{Stealth[length=1.8mm,width=1.3mm]}] (12.584,0.294) -- (12.584,4.283);
\node[lkgdot] at (12.584,0.727) {};
\node[lkgdot] at (12.584,1.688) {};
\node[lkgdot] at (12.584,2.649) {};
\node[lkgdot] at (12.584,3.611) {};
\draw[lkgray!40, line width=1.6pt, line cap=round] (11.619,0.528) -- (12.011,1.264) -- (12.939,2.207) -- (13.681,3.361);
\node[circle, fill=lkgray!55, inner sep=0pt, minimum size=3pt] at (11.619,0.528) {};
\node[circle, fill=lkgray!55, inner sep=0pt, minimum size=3pt] at (12.011,1.264) {};
\node[circle, fill=lkgray!55, inner sep=0pt, minimum size=3pt] at (12.939,2.207) {};
\node[circle, fill=lkgray!55, inner sep=0pt, minimum size=3pt] at (13.681,3.361) {};
\draw[lkpurple!70, line width=0.6pt, -{Stealth[length=1.5mm,width=1.1mm]}] (12.011,1.264) -- (12.063,1.259) -- (12.115,1.255) -- (12.168,1.251) -- (12.222,1.247) -- (12.276,1.244) -- (12.33,1.241) -- (12.385,1.239) -- (12.439,1.238) -- (12.494,1.237) -- (12.549,1.236) -- (12.604,1.236) -- (12.659,1.236) -- (12.714,1.237) -- (12.769,1.239) -- (12.824,1.241) -- (12.878,1.243) -- (12.932,1.246) -- (12.985,1.25) -- (13.039,1.254) -- (13.091,1.258) -- (13.143,1.263) -- (13.195,1.269) -- (13.245,1.274) -- (13.295,1.281) -- (13.345,1.288) -- (13.393,1.295) -- (13.44,1.303) -- (13.487,1.311) -- (13.532,1.319) -- (13.577,1.328) -- (13.62,1.338) -- (13.662,1.347) -- (13.703,1.358) -- (13.742,1.368) -- (13.781,1.379) -- (13.818,1.39) -- (13.853,1.402) -- (13.887,1.414) -- (13.92,1.426);
\draw[lkpurple!70, line width=0.6pt, -{Stealth[length=1.5mm,width=1.1mm]}] (12.939,2.207) -- (12.899,2.204) -- (12.859,2.202) -- (12.819,2.201) -- (12.779,2.199) -- (12.739,2.198) -- (12.698,2.197) -- (12.658,2.196) -- (12.617,2.196) -- (12.577,2.196) -- (12.537,2.196) -- (12.496,2.197) -- (12.456,2.197) -- (12.415,2.198) -- (12.375,2.2) -- (12.335,2.201) -- (12.295,2.203) -- (12.255,2.205) -- (12.216,2.207) -- (12.176,2.21) -- (12.137,2.213) -- (12.099,2.216) -- (12.06,2.22) -- (12.022,2.223) -- (11.984,2.227) -- (11.946,2.231) -- (11.909,2.236) -- (11.873,2.241) -- (11.836,2.245) -- (11.8,2.251) -- (11.765,2.256) -- (11.73,2.262) -- (11.696,2.268) -- (11.662,2.274) -- (11.629,2.28) -- (11.596,2.287) -- (11.564,2.294) -- (11.533,2.301) -- (11.502,2.308) -- (11.472,2.315);
\draw[lkpurple!70, line width=0.6pt, -{Stealth[length=1.5mm,width=1.1mm]}] (13.681,3.361) -- (13.733,3.379) -- (13.782,3.399) -- (13.826,3.419) -- (13.866,3.44) -- (13.901,3.462) -- (13.931,3.484) -- (13.956,3.507) -- (13.976,3.53) -- (13.991,3.553) -- (14.001,3.577) -- (14.006,3.6) -- (14.006,3.624) -- (14,3.648) -- (13.989,3.671) -- (13.974,3.695) -- (13.953,3.718) -- (13.927,3.74) -- (13.896,3.762) -- (13.86,3.784) -- (13.82,3.805) -- (13.775,3.825) -- (13.726,3.844) -- (13.673,3.863) -- (13.616,3.881) -- (13.555,3.897) -- (13.49,3.913) -- (13.422,3.927) -- (13.351,3.941) -- (13.277,3.953) -- (13.201,3.964) -- (13.123,3.974) -- (13.042,3.982) -- (12.96,3.989) -- (12.876,3.994) -- (12.792,3.999) -- (12.706,4.001) -- (12.621,4.003) -- (12.535,4.003) -- (12.449,4.001);
\draw[lkvecs, lkpurple, shorten >=1.2pt] (11.619,0.528) -- (13.92,1.426);
\draw[lkvecs, lkpurple, shorten >=1.2pt] (13.92,1.426) -- (11.472,2.315);
\draw[lkvecs, lkpurple, shorten >=1.2pt] (11.472,2.315) -- (12.449,4.001);
\node[lkdot] at (11.619,0.528) {};
\node[lkdot] at (13.92,1.426) {};
\node[lkdot] at (11.472,2.315) {};
\node[lkdot] at (12.449,4.001) {};
\node[lkpanel] at (10.083,5.184) {(c)};
\node[lklab, anchor=north] at (12.505,5.134) {$\mathrm{diag}(e^{i\vartheta_1},\dots,e^{i\vartheta_n})\,z$};
\node[lklab, lkgray, anchor=north] at (12.255,-0.12) {not a rigid motion};
\end{tikzpicture}
  \caption{Rigid and non-rigid unitary actions on a linkage with $n = 4$ (gray:
    original; color: image).  (a) The center $e^{i\vartheta}I$ rotates every
    vertex about the height axis $\calA$ (dashed) through the same angle, in
    the complex orientation (Proposition~\ref{prop:center}).  (b) The
    translation $z \mapsto z + \kappa\one$ moves every vertex by the same
    horizontal vector.  These two motions generate $\G$ and preserve
    $\ell_k$, $\theta_k$ and $\tau_k$ (Corollary~\ref{cor:U1-invariants}).
    (c) A diagonal unitary turns each vertex through its own angle: it
    preserves the radial profile $(\abs{z_k})_k$ but not the shape.}
  \label{fig:symmetries}
\end{figure}

Figure~\ref{fig:symmetries} shows the two rigid motions that generate $\G$ next
to a diagonal unitary, which is not rigid.

\subsection{\texorpdfstring{The Diagonal Torus $\T^n$}{The Diagonal Torus}}
\label{subsec:diag-torus}

\[
  \T^n \;=\;
  \{\,E_{\bs\vartheta} = \diag(e^{i\vartheta_1},\ldots,e^{i\vartheta_n})
  \;:\; \bs\vartheta \in \R^n\,\}
  \;\leq\; U(n).
\]

\begin{proposition}[Diagonal orbits and the radial profile]
  The \emph{radial profile}
  $\mathbf{r}(z) = (\abs{z_1}, \ldots, \abs{z_n}) \in \R_{\geq 0}^n$
  is a complete invariant of the $\T^n$-action:
  $z \sim_{\T^n} w$ if and only if $\mathbf{r}(z) = \mathbf{r}(w)$.
\end{proposition}
\begin{proof}
  $\abs{e^{i\vartheta_k}z_k} = \abs{z_k}$, so $\mathbf{r}$ is preserved.
  Conversely, if $\abs{w_k} = \abs{z_k}$ for all $k$, then
  $w_k = e^{i\vartheta_k}z_k$ with $\vartheta_k = \arg w_k - \arg z_k$
  (any $\vartheta_k$ if $z_k = 0$).
\end{proof}

\begin{observation}[Symplectic structure]
  \label{obs:moment-map}
  For the standard symplectic form $\varpi$ on $\C^n$, the $\T^n$-action is
  Hamiltonian with moment map
  $\mu(z) = \tfrac12(\abs{z_1}^2, \ldots, \abs{z_n}^2)$, up to a sign
  convention.  In linkage terms, $2\mu(z)$ lists the squared distances of the
  vertices from the height axis; for unit vectors it ranges over the standard
  simplex $\{p \in \R^n_{\geq 0} : \sum_k p_k = 1\}$.
\end{observation}

\subsection{\texorpdfstring{The Full Unitary Group $U(n)$}{The Full Unitary Group U(n)}}

\begin{theorem}[Unitary orbits]
  The $U(n)$-orbits in $\C^n$ are the spheres $\{z : \norm{z} = r\}$,
  $r \geq 0$.  In particular $\norm{z}^2$ is a complete invariant.
\end{theorem}
\begin{proof}
  For $r = 0$ the sphere is $\{0\}$, a fixed point.  Given $\norm{z} = \norm{w} = r > 0$,
  complete $z/r$ and $w/r$ to orthonormal bases; the change-of-basis unitary sends
  $z$ to $w$.  Invariant functions are constant on orbits.
\end{proof}

\begin{corollary}
  The geometric invariants $\ell_k, \theta_k, \phi_k$ are \emph{not}
  $U(n)$-invariants.  The linkage carries strictly finer geometric information
  than the $U(n)$-orbit.
\end{corollary}

\subsection{Block Diagonal Subgroups}

$U(p) \times U(q) \leq U(n)$ (with $p + q = n$) acts on
$(z_1,\ldots,z_p)$ and $(z_{p+1},\ldots,z_n)$ independently, with complete
invariant $(\norm{z_{1:p}}^2, \norm{z_{p+1:n}}^2)$.  In linkage terms these are
the moments of inertia of the two sub-linkages about the height axis, with unit
masses at the vertices.  No segment of the linkage is invariant in general:
inside a block of size at least two the vertices are mixed, and the connecting
segment $[P_p, P_{p+1}]$ joins two independently transformed blocks.

\subsection{Linear Maps and the Linkage Structure}
\label{subsec:linear-maps}

A linear map of $\C^n$ is a sum of rank-one maps $uv^*$, i.e.\ an element of
$\C^n \otimes (\C^n)^*$.  In linkage terms, $uv^*$ measures $w$ against the
template $v$ and emits a copy of $\Lambda(u)$, rotated about the height axis
by $\arg\ip{v}{w}$ and stretched horizontally by $\abs{\ip{v}{w}}$.  The
pairing itself is read off plane by plane: writing the horizontal positions
$v_k, w_k$ as vectors of $\R^2$,
$\overline{v_k}w_k = v_k \cdot w_k + i\,(v_k \times w_k)$, so
$\ip{v}{w}$ is the sum of the dot products of the two linkages' vertices plus
$i$ times the sum of the signed areas they span.  This picture is only the
singular value decomposition.  What the linkage adds is a structure on $\C^n$
that a general unitary does not respect: the line $\C\one = \ker D$ of
translations and the shape map $D$.  Linear maps can be sorted by how they
treat it.

Throughout, $\Pi_{\one} = \frac1n\one\one^T$, $P_\perp = I - \Pi_{\one}$ and
$D^+ = D^*(DD^*)^{-1}$, so that $DD^+ = I_{n-1}$ and $D^+D = P_\perp$.

\begin{definition}[Shape-compatible maps]
  \label{def:shape-compatible}
  A matrix $A \in \Mat_n(\C)$ is \emph{shape-compatible} if
  $DA = \tilde AD$ for some $\tilde A \in \Mat_{n-1}(\C)$, i.e.\ if the
  differences of $Az$ are determined by the differences of $z$.  Then
  $\tilde A$ is unique, since $D$ is onto, and it acts on hodographs:
  $\delta(Az) = \tilde A\,\delta(z)$.
\end{definition}

\begin{proposition}
  \label{prop:shape-compatible}
  \leavevmode
  \begin{enumerate}[label=(\roman*)]
    \item $A$ is shape-compatible iff $A\one \in \C\one$, i.e.\ iff $\one$ is
      an eigenvector of $A$ (all row sums are equal); equivalently, iff $A$
      descends to the translation quotient $\C^n/\C\one$, which $D$
      identifies with $\C^{n-1}$.  Then $\tilde A = DAD^+$.
    \item The shape-compatible matrices form the subalgebra
      $\mathfrak p_{\one} \subset \Mat_n(\C)$ stabilizing the line $\C\one$,
      and $A \mapsto \tilde A$ is a surjective algebra homomorphism
      $\mathfrak p_{\one} \to \Mat_{n-1}(\C)$ whose kernel
      $\{\one c^T : c \in \C^n\}$ consists of the maps with image in
      $\C\one$.
  \end{enumerate}
\end{proposition}
\begin{proof}
  (i) If $DA = \tilde AD$, then $DA\one = \tilde AD\one = 0$, so
  $A\one \in \ker D = \C\one$.  Conversely, if $A\one \in \C\one$, then
  $DA\Pi_{\one} = 0$ and $DA = DAP_\perp = (DAD^+)D$.  The condition
  $A(\C\one) \subset \C\one$ is exactly descent to $\C^n/\C\one$, and
  $z + \C\one \mapsto Dz$ is an isomorphism onto $\C^{n-1}$ that intertwines
  the induced map with $\tilde A$.
  (ii) The stabilizer of a line is a subalgebra containing $I$.  If
  $A, B \in \mathfrak p_{\one}$, then $DAB = \tilde ADB = \tilde A\tilde BD$,
  so $\widetilde{AB} = \tilde A\tilde B$.  Given $M \in \Mat_{n-1}(\C)$, the
  matrix $A = D^+MD$ has $A\one = 0$ and $DA = MD$, so the homomorphism is
  onto.  Finally $\tilde A = 0$ iff $DA = 0$ iff $A\C^n \subset \C\one$ iff
  $A = \one c^T$ for some $c$.
\end{proof}

Circulant matrices (\S\ref{sec:specific}) and graph Laplacians are
shape-compatible; a generic matrix is not.  A rank-one map $uv^*$ is
shape-compatible iff $u \in \C\one$ or $v \perp \one$.

\begin{proposition}[Unitary shape-compatible maps]
  \label{prop:unitary-shape}
  A unitary $U$ is shape-compatible iff $U = e^{i\varphi}\Pi_{\one} + W$ with
  $W$ unitary on $\one^\perp$ and zero on $\C\one$; these $U$ form a group
  $U(1) \times U(\one^\perp) \cong U(1) \times U(n-1)$.  For such $U$, the
  matrix $\tilde U$ is unitary for the inner product
  $\ip{x}{(DD^*)^{-1}y}$ on $\C^{n-1}$, and the sequence
  \[
    1 \to \Stab(D) \to U(1) \times U(n-1)
    \xrightarrow{\;U \mapsto \tilde U\;}
    U\bigl(\C^{n-1}, (DD^*)^{-1}\bigr) \to 1
  \]
  is exact.  Thus the circle $\Stab(D)$ of Lemma~\ref{lem:stab} is
  exactly the set of shape-compatible unitaries acting trivially on all
  hodographs.
\end{proposition}
\begin{proof}
  A unitary that preserves $\C\one$ also preserves $\one^\perp$, which gives
  the block form.  The restriction of $D$ to $\one^\perp$ is an isomorphism
  onto $\C^{n-1}$, isometric for the form $(DD^*)^{-1}$, since
  $\ip{Dz}{(DD^*)^{-1}Dz'} = \ip{z}{P_\perp z'} = \ip{z}{z'}$ for
  $z, z' \in \one^\perp$ (cf.\ Proposition~\ref{prop:diff-orth}).  As
  $\tilde UDz = DUz = DWz$, the matrix $\tilde U$ is $W$ transported by this
  isometry; this proves unitarity and surjectivity.  The kernel consists of
  the $U$ with $W = P_\perp$, i.e.\ $U = P_\perp + e^{i\varphi}\Pi_{\one}$,
  which is $\Stab(D)$.
\end{proof}

\begin{theorem}[Maps that respect the geometry]
  \label{thm:geometric-maps}
  Let $n \geq 2$ and $A \in \Mat_n(\C)$.
  \begin{enumerate}[label=(\alph*)]
    \item $\Lambda(Az)$ has the same segment lengths as $\Lambda(z)$ for
      every $z$ iff $A = D^+ED + \one c^T$ with
      $E = \diag(e^{i\alpha_1}, \ldots, e^{i\alpha_{n-1}})$ and
      $c \in \C^n$.  Such an $A$ turns the $k$-th edge through $\alpha_k$:
      $\delta_k(Az) = e^{i\alpha_k}\delta_k(z)$.
    \item $\Lambda(Az)$ is congruent to $\Lambda(z)$ under $\G$ for every $z$
      iff $A = e^{i\alpha}I + \one c^T$, i.e.\
      $Az = e^{i\alpha}z + (c^Tz)\one$.
  \end{enumerate}
\end{theorem}
\begin{proof}
  In both cases $z = \one$ gives $\delta(A\one) = 0$, so $A$ is
  shape-compatible, and $\tilde A$ must have the stated property for every
  $x = Dz \in \C^{n-1}$.  (a) Since $\ell_k = \sqrt{1 + \abs{\delta_k}^2}$,
  the condition is $\abs{(\tilde Ax)_k} = \abs{x_k}$ for all $x$ and $k$;
  taking $x = e_j$ shows that the $j$-th column of $\tilde A$ is
  $e^{i\alpha_j}e_j$, so $\tilde A = E$, and conversely $E$ has the property.
  (b) Congruence under $\G$ means $Az = e^{i\vartheta}z + \kappa\one$, i.e.\
  $\delta(Az) = e^{i\vartheta(z)}\delta(z)$; so every $x$ is an eigenvector
  of $\tilde A$, which forces $\tilde A = e^{i\alpha}I$ with $\abs{e^{i\alpha}} = 1$.
  In both cases $A$ is determined up to the kernel of
  Proposition~\ref{prop:shape-compatible}(ii), and $D^+ED$ and $e^{i\alpha}I$
  are particular solutions.
\end{proof}

\begin{remark}[Edges versus vertices]
  The maps in (a) form, modulo the kernel, a torus $\T^{n-1}$ that turns
  edges, acting on the configuration space
  $\calC(\bs\rho) \cong \C \times \T^{n-1}$ of \S\ref{sec:config} by
  $\psi_k \mapsto \psi_k + \alpha_k$.  For $n \geq 3$ an element of this torus maps
  the closure hyperplane $\{\sum_k\delta_k = 0\}$ of $\C^{n-1}$ into itself only if it
  lies on the diagonal $\alpha_1 = \cdots = \alpha_{n-1}$, which is the rotation of (b):
  it sends the closed difference vector $e_j - e_k$ to $e^{i\alpha_j}e_j - e^{i\alpha_k}e_k$,
  which is closed only if $\alpha_j = \alpha_k$.  So of the edge torus only $U(1)$
  preserves closure for all lengths at once.  Compare the diagonal
  torus $\T^n$ of \S\ref{subsec:diag-torus}, which turns vertices rather than edges and preserves
  the radial profile rather than the lengths.
\end{remark}

\begin{corollary}[Autonomous shape dynamics]
  \label{cor:shape-dynamics}
  Let $H$ be Hermitian.  The flow $e^{-iHt}$ is shape-compatible for all $t$
  iff $H\one = \mu\one$ for some $\mu \in \R$.  Then, with
  $\tilde H = DHD^+$,
  \[
    \delta(t) = e^{-i\tilde Ht}\,\delta(0),
    \qquad
    \zeta(t) = e^{-i\mu t}\,\zeta(0),
  \]
  where $\zeta = \frac1n\one^Tz$ is the common mode: the shape and the
  position of the linkage evolve independently.  $\tilde H$ is self-adjoint
  for $\ip{x}{(DD^*)^{-1}y}$, with the spectrum of $H$ on $\one^\perp$.  For
  the path Laplacian $H = L_P = D^*D$, $\tilde H = DD^*$: the vertices evolve
  under the vertex Laplacian and the edges under the edge Laplacian.
\end{corollary}
\begin{proof}
  If $e^{-iHt}\one \in \C\one$ for all $t$, differentiating at $t = 0$ gives
  $H\one \in \C\one$; the converse is clear, and $\mu$ is real because $H$ is
  Hermitian.  The map $A \mapsto DAD^+$ is linear and multiplicative on
  $\mathfrak p_{\one}$; applying it to the exponential series gives
  $D\,e^{-iHt}D^+ = e^{-i\tilde Ht}$.  Since $\bar H\one = \overline{H\one} =
  \mu\one$, we get $\one^TH = \mu\one^T$ and
  $\one^Te^{-iHt} = e^{-i\mu t}\one^T$.  By the proof of
  Proposition~\ref{prop:unitary-shape}, $\tilde H$ is the restriction of $H$
  to $\one^\perp$ transported by an isometry, whence the self-adjointness and
  the spectrum.  Finally
  $D(D^*D)D^+ = DD^*DD^*(DD^*)^{-1} = DD^*$.
\end{proof}

By Definition~\ref{def:invisible}, these are exactly the Hamiltonians with a
$D$-invisible eigenvector.  On this class hypothesis (ii) of
Theorem~\ref{thm:shape-recovery} fails, and $\Stab(D)$ commutes with $H$
(Theorem~\ref{thm:stab}(b)).  Corollary~\ref{cor:shape-dynamics} explains
why this class is exceptional in \S\ref{sec:spectral}: the linkage splits into
two decoupled systems, the hodograph driven by $\tilde H$ and the
centroid by $\mu$, so the shape cannot see $\mu$ and the common mode sees
nothing else.

\section{Invariant Hierarchy}
\label{sec:invariant-hierarchy}

\begin{center}
\renewcommand{\arraystretch}{1.4}
\begin{tabular}{l l p{6.2cm}}
  \toprule
  Subgroup & Complete invariant & Linkage geometric content \\
  \midrule
  $U(n)$ & $\norm{z}^2$ & Moment of inertia of the vertices about the
    height axis \\
  $U(p)\times U(q)$ & $\norm{z_{1:p}}^2,\;\norm{z_{p+1:n}}^2$ &
    Moments of inertia of the two sub-linkages \\
  $\T^n$ & $(\abs{z_1}^2,\ldots,\abs{z_n}^2)$ & Squared distances of the
    vertices from the axis \\
  $U(1) \triangleleft U(n)$ & Gram matrix $zz^*$ &
    $z$ up to rotation about the axis: the shape $(\ell, \theta, \tau)$, the
    radial profile, the winding number $V$ \\
  $\{I\}$ & $z$ & The linkage itself \\
  \bottomrule
\end{tabular}
\end{center}

The group $\G$ of rigid motions preserving $\calL_n$ (\S\ref{subsec:count}) is
not a subgroup of $U(n)$: it adds the translations $z \mapsto z + \kappa\one$.
Its invariants include the \emph{shape invariants} $(\ell, \theta, \tau)$, which
are complete on non-planar linkages with all bending angles positive
(Proposition~\ref{prop:realizability}).  Without that hypothesis they are not:
where some $\theta_k = 0$ the adjacent torsions are undefined, and the remaining
data no longer fix the linkage up to $\G$ (Remark~\ref{rem:reach}).  A complete
$\G$-invariant on all of $\C^n$ is the Gram matrix $\delta\delta^*$ of the
hodograph $\delta = (z_2 - z_1, \ldots, z_n - z_{n-1})$: the $U(1)$ row of the table
applied to $\delta$, since $\G$ acts on $\delta$ by $\delta \mapsto e^{i\vartheta}\delta$ and
$z$ is determined by $z_1$ and $\delta$ (Proposition~\ref{prop:invariant-ring}).
The $U(1)$-invariants that are not $\G$-invariant, such as the radial profile
and the winding number, record the position of the linkage relative to the
axis.

\medskip\noindent\textbf{Key principle.}
The interesting invariant theory lies in the intermediate subgroups between
$U(1)$ and $U(n)$.  Moving up the chain from $U(1)$ to $\T^n$ to
$U(p)\times U(q)$ to $U(n)$ corresponds geometrically to forgetting
successively more refined information about the linkage.

\begin{remark}[The shape layer and the phase layer]
  \label{rem:two-layers}
  Call the single-time quantities that are insensitive to rotation about the
  axis, above all the shape invariants $(\ell_k, \theta_k, \tau_k)$, the
  \emph{shape layer} of the linkage.  When $z(t) = e^{-iHt}z(0)$, replacing
  $H$ by $H + \beta I$ multiplies $z(t)$ by the time-dependent phase
  $e^{-i\beta t}$, which leaves every single-time $U(1)$-invariant unchanged.
  Hence the shape layer sees the spectrum at best modulo a common shift
  (Theorem~\ref{thm:shift}), and generically it sees exactly that much
  (Theorem~\ref{thm:shape-recovery}).  The \emph{phase layer} consists of
  two-time correlations such as $\mathbf R(s)$, which pick up the factor
  $e^{-i\beta s}$ under the shift and therefore see the eigenvalues
  themselves.  The separating symmetry is not the global $U(1)$ (lagged
  products $\delta_k(t+s)\overline{\delta_l(t)}$ are invariant under constant
  phases) but its time-dependent version, the energy shift.  In
  \S\ref{sec:holonomy} the shape layer becomes the base of a principal
  $U(1)$-bundle with a connection, and the energy shift a uniform spin in its
  fibres (Proposition~\ref{prop:energy-momentum}).
\end{remark}

\section{The Discrete Frenet Frame}
\label{sec:frenet}

\subsection{The Frame and Its Propagation}

\begin{definition}
  \label{def:frame}
  At edge $k$, the \emph{unit tangent} is
  \[
    \mathbf{T}_k \;=\; \frac{\mathbf{s}_k}{\ell_k}
    \;=\;
    \frac{(\Re\delta_k,\; \Im\delta_k,\; 1)}{\sqrt{1+\rho_k^2}},
  \]
  which makes the angle $\arccos(1/\ell_k)$ with $e_3$.  For $\theta_k > 0$
  (equivalently $\Delta_k \neq 0$), define the \emph{unit normal} and
  \emph{binormal}
  \[
    \mathbf{N}_k \;=\;
    \frac{\mathbf{T}_{k+1} - \cos\theta_k\;\mathbf{T}_k}{\sin\theta_k},
    \qquad
    \mathbf{B}_k \;=\; \mathbf{T}_k \times \mathbf{N}_k
    \;=\; \frac{\mathbf n_k}{\abs{\mathbf n_k}}.
  \]
  $(\mathbf{T}_k, \mathbf{N}_k, \mathbf{B}_k)$ is a right-handed orthonormal
  frame.
\end{definition}

\begin{proposition}[Frame propagation]
  \label{prop:frame}
  If $\theta_k, \theta_{k+1} > 0$ $(1 \leq k \leq n-3)$, then
  \[
    \begin{pmatrix}\mathbf{T}_{k+1}\\\mathbf{N}_{k+1}\\\mathbf{B}_{k+1}
    \end{pmatrix}
    = \Phi_k
    \begin{pmatrix}\mathbf{T}_k\\\mathbf{N}_k\\\mathbf{B}_k\end{pmatrix},
    \quad
    \Phi_k =
    \begin{pmatrix}
      \cos\theta_k & \sin\theta_k & 0 \\
      -\sin\theta_k\cos\tau_k & \cos\theta_k\cos\tau_k & \sin\tau_k \\
      \sin\theta_k\sin\tau_k & -\cos\theta_k\sin\tau_k & \cos\tau_k
    \end{pmatrix}.
  \]
  Moreover $\Phi_k = R_1(\tau_k)\,R_3(\theta_k)$, where $R_3(\theta)$ is the
  rotation with rows $(\cos\theta, \sin\theta, 0)$, $(-\sin\theta, \cos\theta, 0)$,
  $(0,0,1)$ and $R_1(\tau)$ the rotation with rows $(1,0,0)$,
  $(0,\cos\tau,\sin\tau)$, $(0,-\sin\tau,\cos\tau)$; in particular
  $\Phi_k \in SO(3)$.
\end{proposition}
\begin{proof}
  Put $\tilde{\mathbf N}_k = -\sin\theta_k\mathbf T_k + \cos\theta_k\mathbf N_k$.
  Since $\mathbf T_{k+1} = \cos\theta_k\mathbf T_k + \sin\theta_k\mathbf N_k$,
  the triple $(\mathbf T_{k+1}, \tilde{\mathbf N}_k, \mathbf B_k)$ is the
  right-handed frame $R_3(\theta_k)(\mathbf T_k, \mathbf N_k, \mathbf B_k)$, and
  $\mathbf T_{k+1} \times \mathbf B_k = -\tilde{\mathbf N}_k$.  Both
  $\mathbf B_k$ and $\mathbf B_{k+1}$ are orthogonal to $\mathbf T_{k+1}$, and
  by Definition~\ref{def:torsion} the right-handed rotation about
  $\mathbf T_{k+1}$ carrying $\mathbf B_k$ to $\mathbf B_{k+1}$ has angle
  $\tau_k$.  Hence
  $\mathbf B_{k+1} = \cos\tau_k\mathbf B_k + \sin\tau_k(\mathbf T_{k+1}\times\mathbf B_k)
  = \cos\tau_k\mathbf B_k - \sin\tau_k\tilde{\mathbf N}_k$, and
  $\mathbf N_{k+1} = \mathbf B_{k+1}\times\mathbf T_{k+1}
  = \cos\tau_k\tilde{\mathbf N}_k + \sin\tau_k\mathbf B_k$.  Expanding
  $\tilde{\mathbf N}_k$ gives the rows of $\Phi_k$.
\end{proof}

\begin{remark}[Relative orientation]
  \label{rem:relative-orientation}
  If all $\theta_k > 0$, the frames $F_k$ (with rows
  $\mathbf T_k, \mathbf N_k, \mathbf B_k$) satisfy
  $F_{n-2} = \Phi_{n-3}\cdots\Phi_1 F_1$; the product records the orientation
  of the last frame relative to the first.  For closed linkages one could
  close up the frame to define a genuine holonomy; we do not pursue this,
  but compare the holonomy in time of \S\ref{sec:holonomy} and
  Remark~\ref{rem:two-transports}.
\end{remark}

\subsection{Planarity and Torsion}

\begin{proposition}
  \label{prop:planar}
  Let $n \geq 3$.  The linkage $\Lambda(z)$ lies in an affine plane if and
  only if the points $\delta_1, \ldots, \delta_{n-1}$ lie on one real affine
  line in $\C$, that is, iff all nonzero second differences $\Delta_k$ are
  real multiples of one another.  If $\Lambda(z)$ is planar but not
  collinear, its plane is vertical (contains the direction $e_3$) iff that
  line passes through $0$; when all $\delta_k \neq 0$ this means
  $\omega_k \in \{0, \pi\}$ for all $k$.
\end{proposition}
\begin{proof}
  $\Lambda(z)$ lies in an affine plane iff
  $\dim\operatorname{span}\{\mathbf s_1, \ldots, \mathbf s_{n-1}\} \leq 2$.
  The span contains the non-horizontal vector $\mathbf s_1$ and the
  horizontal vectors $\mathbf s_k - \mathbf s_1 = (\delta_k - \delta_1, 0)$,
  so its dimension is $1 + \dim_\R\operatorname{span}_\R\{\delta_k - \delta_1\}$.
  Hence planarity means that the $\delta_k - \delta_1 = \sum_{j<k}\Delta_j$
  span at most a real line, i.e.\ that the $\delta_k$ are collinear, i.e.\
  that all $\Delta_j$ lie on one real line $\R u$.  In the non-collinear case
  the plane's direction is $W = \operatorname{span}\{\mathbf s_1, (u,0)\}$,
  and $e_3 = a\mathbf s_1 + b(u,0)$ forces $a = 1$ and $\delta_1 = -bu$,
  i.e.\ $0 \in \delta_1 + \R u$.  Then all $\delta_k \in \R u$, which for
  nonzero $\delta_k$ means $\omega_k \in \{0,\pi\}$; the converse is clear.
\end{proof}

\begin{corollary}
  \label{cor:planar-torsion}
  Suppose all $\theta_k > 0$.  Then $\Lambda(z)$ is planar if and only if
  $\tau_k \in \{0, \pi\}$ for $k = 1, \ldots, n-3$.
\end{corollary}
\begin{proof}
  By Proposition~\ref{prop:torsion-delta},
  $\tau_k \in \{0,\pi\}$ iff $\mathbf n_k \times \mathbf n_{k+1} = 0$ iff
  $\Im(\bar\Delta_k\Delta_{k+1}) = 0$ iff $\Delta_{k+1} \in \R\Delta_k$ (both
  are nonzero by Corollary~\ref{cor:bending-range}).  This holds for all $k$
  iff all $\Delta_k$ are real multiples of $\Delta_1$, which by
  Proposition~\ref{prop:planar} is planarity.
\end{proof}

\subsection{The Quaternion Frame}
\label{subsec:quaternion-frame}

The Frenet frame needs $\theta_k > 0$.  At a straight run ($\Delta_k = 0$) the
normal $\mathbf N_k$ is undefined, and the torsions on either side of the run
depend on how it is approached.  A frame that is carried from edge to edge by
rotations about the hinge normals, without turning about the tangent, has no
such defect, and the quaternions write it in closed form.

Let $\mathbb H = \C \oplus \C j$ be the quaternions, with $j^2 = -1$ and $jw = \bar wj$
for $w \in \C$, and let $\bar q$ denote the conjugate of $q \in \mathbb H$.  We
identify $\R^3$ with the purely imaginary quaternions by
\[
  x \;\longmapsto\; x_3\,i + \pi(x)\,j,
\]
and use the same letter for a vector and its quaternion.  Thus $e_3 = i$,
$e_1 = j$ and $e_2 = ij$; the height axis is $\R i$, the horizontal vectors are
$\C j$, $P_k = ki + z_kj$ and $\mathbf s_k = i + \delta_kj$.  The identification
preserves orientation, so that for $x, y \in \R^3$
\[
  xy \;=\; -\,x\cdot y \;+\; x \times y .
\]
A unit quaternion $q$ acts on $\R^3$ by $x \mapsto qx\bar q$, the rotation through
$2\arccos(\Re q)$ about the direction of $q - \Re q$; the quaternions $q$ and
$-q$ give the same rotation \cite{CS03}.  The rotation of every plane by
$e^{i\vartheta}$ is $x \mapsto e^{i\vartheta/2}\,x\,e^{-i\vartheta/2}$, the turn through $\vartheta$ about
$e_3 = i$, in agreement with Remark~\ref{rem:orientation}.

\begin{proposition}[Segments as quaternions]
  \label{prop:segment-quaternions}
  For $k = 1, \ldots, n-2$,
  \[
    \mathbf s_k\mathbf s_{k+1} \;=\; -\bigl(1 + \delta_k\bar\delta_{k+1}\bigr) \;+\; i\,\Delta_k\,j ,
  \]
  whose real part is $-\mathbf s_k\cdot\mathbf s_{k+1}$ and whose imaginary part is the
  hinge normal $\mathbf n_k$.  One product therefore contains
  Proposition~\ref{prop:bending} and Lemma~\ref{lem:normal}.  For
  $k = 1, \ldots, n-3$,
  \[
    \Re\bigl(\mathbf s_k\mathbf s_{k+1}\mathbf s_{k+2}\bigr)
    \;=\; -\det(\mathbf s_k, \mathbf s_{k+1}, \mathbf s_{k+2})
    \;=\; -\Im\bigl(\bar\Delta_k\Delta_{k+1}\bigr).
  \]
\end{proposition}
\begin{proof}
  Since $jw = \bar wj$, we have $\delta_kji = -i\delta_kj$
  and $\delta_kj\delta_{k+1}j = -\delta_k\bar\delta_{k+1}$.  Hence
  $(i + \delta_kj)(i + \delta_{k+1}j) = -1 - \delta_k\bar\delta_{k+1} + i(\delta_{k+1} - \delta_k)j$.
  The identification is an isometry, and it preserves orientation because
  $e_1e_2 = j\,ij = i = e_3$; so the product of two pure quaternions is
  $-x\cdot y + x \times y$.  For three of them, $\Re(xyw) = -x\cdot(y \times w) = -\det(x, y, w)$,
  and Proposition~\ref{prop:torsion-delta}(i) gives the last equality.
\end{proof}

Put $\delta_0 = 0$ and $\ell_0 = 1$, so that $\mathbf s_0 = e_3$ is a vertical unit
segment below $P_1$, and $\Delta_0 = \delta_1$.  For this extended chain the bending
angle $\theta_0$, the tangent $\mathbf T_0 = e_3$ and, when $\theta_0 > 0$ (that is,
$\delta_1 \neq 0$), the binormal $\mathbf B_0$ and normal $\mathbf N_0$ are given by the
same formulas as for $k \geq 1$ (\S\ref{sec:invariants} and
Definition~\ref{def:frame}).

\begin{definition}[Quaternion frame]
  \label{def:quaternion-frame}
  For $k = 0, \ldots, n-2$ let
  \[
    \tilde r_k \;=\; 1 + \ell_k\ell_{k+1} + \bar\delta_k\delta_{k+1} + i\,\Delta_k\,j,
    \qquad
    r_k \;=\; \tilde r_k/\abs{\tilde r_k},
  \]
  and let $Q_k = r_{k-1}\cdots r_1r_0$ for $k = 1, \ldots, n-1$.  The
  \emph{quaternion frame} $(\mathbf T_k, \mathbf U_k, \mathbf V_k)$ at edge $k$ is
  the image of $(e_3, e_1, e_2) = (i, j, ij)$ under the rotation $x \mapsto Q_kx\bar Q_k$.  For
  $k = 1, \ldots, n-2$ the \emph{complex curvature} $\xi_k \in \C$ is defined by
  writing $\bar Q_kQ_{k+1} = a_k + \xi_kj$ with $a_k, \xi_k \in \C$.
\end{definition}

\begin{theorem}[The quaternion frame]
  \label{thm:quaternion-frame}
  \begin{enumerate}[label=(\roman*)]
    \item $\Re\tilde r_k \geq 2$ and
      $\abs{\tilde r_k}^2 = 2\ell_k\ell_{k+1}(\ell_k\ell_{k+1} + \mathbf s_k\cdot\mathbf s_{k+1})$.  If
      $\theta_k > 0$, then $r_k = \cos(\theta_k/2) + \sin(\theta_k/2)\,\mathbf B_k$, so $r_k$ is
      the rotation through $\theta_k$ about the hinge normal, which carries
      $\mathbf T_k$ to $\mathbf T_{k+1}$; if $\theta_k = 0$, then $r_k = 1$.  The
      quaternion $r_0$ is the rotation about $e_3 \times \mathbf T_1$ that carries
      $e_3$ to $\mathbf T_1$.
    \item The quaternions $r_k$ and $Q_k$ and the vectors of the frame are
      real-analytic functions of $z$ on all of $\C^n$.  The frame is a
      right-handed orthonormal frame whose first vector is the unit tangent
      $\mathbf T_k$.  It does not turn about the tangent: $Q_{k+1} = r_kQ_k$, and
      \[
        \bar Q_kQ_{k+1} \;=\; \cos(\theta_k/2) + \xi_kj ,
      \]
      which has no component along $i$.
    \item $\xi_k$ is real-analytic on $\C^n$, $\abs{\xi_k} = \sin(\theta_k/2)$, and
      $\xi_k = 0$ if and only if $\Delta_k = 0$.  If $\Delta_k \neq 0$, then
      \[
        \mathbf N_k \;=\; Q_k\,\frac{-i\xi_k}{\abs{\xi_k}}\,j\,\bar Q_k :
      \]
      the Frenet normal is the horizontal direction $-i\xi_k/\abs{\xi_k}$ carried
      to edge $k$ by $Q_k$.
    \item If $\Delta_k, \Delta_{k+1} \neq 0$, then
      $\bar\xi_k\xi_{k+1} = \abs{\xi_k\xi_{k+1}}\,e^{i\tau_k}$.  Hence for $k < m$ the function
      \[
        \frac{\bar\xi_k\xi_m}{\abs{\xi_k\xi_m}} \;=\; e^{i(\tau_k + \cdots + \tau_{m-1})}
        \qquad (\Delta_k, \ldots, \Delta_m \neq 0)
      \]
      is real-analytic wherever $\Delta_k, \Delta_m \neq 0$.  The total torsion from
      edge $k$ to edge $m$ thus extends, modulo $2\pi$, across straight runs.
      A single torsion does not: $\tau_{j-1}$ has no limit at a linkage with
      $\Delta_{j-1} \neq 0 = \Delta_j$.
    \item Under $z \mapsto e^{i\vartheta}z + c\one$, the frame at each edge is turned
      through $-\vartheta$ about its tangent and then moved with the linkage, and
      $\xi \mapsto e^{i\vartheta}\xi$.  Under $z \mapsto \bar z$, $\xi \mapsto -\bar\xi$.  So $\abs{\xi_k}$
      and $\bar\xi_k\xi_m$ are invariant under the first motions and conjugated by
      the second.
    \item The map $z \mapsto (z_1, \delta_1, \xi_1, \ldots, \xi_{n-2})$ is a real-analytic
      diffeomorphism of $\C^n$ onto an open subset $W$ of $\C^2 \times \mathbb D^{n-2}$,
      where $\mathbb D$ is the open unit disc.  For $n \geq 3$, $W$ is a proper
      subset.
  \end{enumerate}
\end{theorem}
\begin{proof}
  (i) By Proposition~\ref{prop:segment-quaternions} with the factors in the
  other order, $\tilde r_k = \ell_k\ell_{k+1} - \mathbf s_{k+1}\mathbf s_k$; the computation
  there uses only $\mathbf s_k = i + \delta_kj$, so it covers $k = 0$.  Hence
  \[
    \tilde r_k \;=\; \ell_k\ell_{k+1}\bigl(1 + \mathbf T_k\cdot\mathbf T_{k+1}
      + \mathbf T_k\times\mathbf T_{k+1}\bigr)
    \;=\; 2\ell_k\ell_{k+1}\cos(\theta_k/2)\bigl(\cos(\theta_k/2) + \sin(\theta_k/2)\,\mathbf B_k\bigr),
  \]
  using $\mathbf T_k \times \mathbf T_{k+1} = \sin\theta_k\,\mathbf B_k$ (Definition~\ref{def:frame}).
  Since $\theta_k < \pi$ (Corollary~\ref{cor:bending-range}), $\cos(\theta_k/2) > 0$;
  this gives $r_k$ and $\abs{\tilde r_k}^2 = 4\ell_k^2\ell_{k+1}^2\cos^2(\theta_k/2)
  = 2\ell_k\ell_{k+1}(\ell_k\ell_{k+1} + \mathbf s_k\cdot\mathbf s_{k+1})$.  The rotation
  $\cos(\theta/2) + \sin(\theta/2)\mathbf B$ turns $\mathbf T_k$ to
  $\cos\theta_k\,\mathbf T_k + \sin\theta_k\,\mathbf N_k = \mathbf T_{k+1}$.  When $\theta_k = 0$,
  $\tilde r_k$ is a positive real number.  Finally
  $\Re\tilde r_k = 1 + \ell_k\ell_{k+1} + \Re(\delta_k\bar\delta_{k+1}) \geq 1 + \ell_k\ell_{k+1} - \rho_k\rho_{k+1} \geq 2$,
  because $\ell_k\ell_{k+1} \geq 1 + \rho_k\rho_{k+1}$ by the Cauchy--Schwarz inequality.

  (ii) The $\ell_k$ are real-analytic and $\abs{\tilde r_k} \geq 2$, so $r_k$, the
  products $Q_k$ and the rotated vectors are real-analytic.  Rotations carry
  the right-handed orthonormal frame $(e_3, e_1, e_2)$ to right-handed
  orthonormal frames.  By (i) and induction, $Q_{k+1}i\bar Q_{k+1} = r_k\mathbf T_k\bar r_k
  = \mathbf T_{k+1}$.  Next,
  $\bar Q_kQ_{k+1} = \bar Q_kr_kQ_k = \cos(\theta_k/2) + \sin(\theta_k/2)\,\bar Q_k\mathbf B_kQ_k$.
  The rotation $x \mapsto \bar Q_kxQ_k$ carries $\mathbf T_k$ to $e_3$, and
  $\mathbf B_k \perp \mathbf T_k$, so $\bar Q_k\mathbf B_kQ_k$ is horizontal, that is, it
  lies in $\C j$.  This gives $a_k = \cos(\theta_k/2)$ and
  $\xi_kj = \sin(\theta_k/2)\,\bar Q_k\mathbf B_kQ_k$.

  (iii) $\xi_k$ is a component of the real-analytic quaternion $\bar Q_kQ_{k+1}$, and
  $\abs{\xi_k} = \sin(\theta_k/2)$ by (ii).  So $\xi_k = 0$ iff $\theta_k = 0$, iff
  $\Delta_k = 0$ (Corollary~\ref{cor:bending-range}).  For orthogonal pure
  quaternions $xy = x \times y$, so
  $\bar Q_k\mathbf N_kQ_k = \bar Q_k(\mathbf B_k \times \mathbf T_k)Q_k
  = (\bar Q_k\mathbf B_kQ_k)(\bar Q_k\mathbf T_kQ_k) = (\xi_kj/\abs{\xi_k})\,i = (-i\xi_k/\abs{\xi_k})\,j$.

  (iv) The rotation $r_k$ fixes $\mathbf B_k$, so pulling back by $Q_{k+1} = r_kQ_k$
  gives $\bar Q_{k+1}\mathbf B_kQ_{k+1} = \bar Q_k\mathbf B_kQ_k = \xi_kj/\abs{\xi_k}$, while
  $\bar Q_{k+1}\mathbf B_{k+1}Q_{k+1} = \xi_{k+1}j/\abs{\xi_{k+1}}$.  By
  Definition~\ref{def:torsion}, $\mathbf B_{k+1}$ is $\mathbf B_k$ turned through $\tau_k$
  about $\mathbf T_{k+1}$ by the right-hand rule.  Pulled back, this is the turn
  through $\tau_k$ about $e_3 = i$, which is conjugation by $e^{i\tau_k/2}$ and sends
  $wj$ to $e^{i\tau_k}wj$.  Hence $\xi_{k+1}/\abs{\xi_{k+1}} = e^{i\tau_k}\xi_k/\abs{\xi_k}$, and the
  product over $k, \ldots, m-1$ telescopes.  For the last claim, fix
  $\delta_1, \ldots, \delta_j$ and let $\delta_{j+1} \to \delta_j$.  Then $\xi_{j-1}$ and
  $Q_j$ do not change.  The imaginary part of $\tilde r_j$ is
  $i\Im(\bar\delta_j\Delta_j) + i\Delta_jj$ and $\abs{\tilde r_j} \to 2\ell_j^2$, so
  $\xi_jj = \bar Q_j(\Im r_j)Q_j = A(\Delta_j) + O(\abs{\Delta_j}^2)$ with
  $A$ real-linear and injective.  Along $\Delta_j = te^{i\beta}$, $t \downarrow 0$,
  the argument of $\xi_j$ therefore tends to a limit that takes every value as
  $\beta$ varies, and so does $\tau_{j-1} = \arg(\xi_{j-1}\bar\xi_j)$.

  (v) Under $z \mapsto e^{i\vartheta}z + c\one$, every $\delta_k$ is multiplied by
  $e^{i\vartheta}$, and with $S = e^{i\vartheta/2}$ every $\mathbf s_k$ becomes $S\mathbf s_k\bar S$,
  including $\mathbf s_0 = i$.  Hence $r_k \mapsto Sr_k\bar S$ and $Q_k \mapsto SQ_k\bar S$.  The
  new frame is the image of $(\bar Se_3S, \bar Se_1S, \bar Se_2S)$ under $Q_k$, moved
  by $S$.  Conjugation by $\bar S = e^{-i\vartheta/2}$ is the turn through $-\vartheta$ about $e_3$,
  and $Q_k$ carries it to the turn through $-\vartheta$ about $\mathbf T_k$.  The reference
  directions $e_1, e_2$ do not move with the linkage, which is why the extra
  turn appears.  Also
  $\bar Q_kQ_{k+1} \mapsto S(\cos(\theta_k/2) + \xi_kj)\bar S = \cos(\theta_k/2) + e^{i\vartheta}\xi_k\,j$.
  Conjugation $z \mapsto \bar z$ is the reflection $x \mapsto e_2xe_2$ in the plane
  $\{x_2 = 0\}$.  It satisfies $(e_2xe_2)(e_2ye_2) = -e_2xye_2$, so
  $\tilde r_k \mapsto e_2\tilde r_ke_2^{-1}$ and $Q_k \mapsto e_2Q_ke_2^{-1}$, and
  $e_2(\xi j)e_2^{-1} = -\bar\xi j$.

  (vi) By (ii) and (iii), $Q_{k+1} = Q_k\bigl(\sqrt{1 - \abs{\xi_k}^2} + \xi_kj\bigr)$ and
  $Q_1 = r_0$ depends only on $\delta_1$.  The tangent
  $\mathbf T_{k+1} = Q_{k+1}i\bar Q_{k+1}$ has height $1/\ell_{k+1} > 0$, and
  $\delta_{k+1} = \pi(\mathbf T_{k+1})/(\mathbf T_{k+1})_3$.  These formulas define a
  real-analytic map on the open set $W$ of $(z_1, \delta_1, \xi) \in \C^2 \times \mathbb D^{n-2}$
  for which every tangent they produce has positive height, and the map
  inverts $z \mapsto (z_1, \delta_1, \xi)$.  Every point of $W$ is attained by the
  linkage $z$ that the formulas produce, whose tangents are the $\mathbf T_k$ above.
  To see this, suppose by induction that $Q_k(z)$ is the $Q_k$ of the formulas;
  this holds for $k = 1$.  Then $\bar Q_kr_k(z)Q_k$ and $\sqrt{1 - \abs{\xi_k}^2} + \xi_kj$
  are unit quaternions in $\R_{>0} \oplus \C j$ that both carry $i$ to
  $\bar Q_k\mathbf T_{k+1}Q_k$.  Two such quaternions $c, c'$ satisfy $c = c'e^{i\beta}$,
  because $\bar c'c$ commutes with $i$ and so lies in $\C$, and positivity of the
  real parts forces $e^{i\beta} = 1$.  Hence $\xi_k(z) = \xi_k$ and $Q_{k+1}(z) = Q_{k+1}$.  If
  $\delta_1 = 0$, then $Q_1 = 1$ and $\mathbf T_2$ has height $\cos\theta_1$, so
  $\abs{\xi_1} < 1/\sqrt2$.  Hence $(0, 0, \xi_1, \ldots) \notin W$ when
  $1/\sqrt2 \leq \abs{\xi_1} < 1$.
\end{proof}

\begin{example}[Helices]
  \label{ex:helix-curvature}
  Let $z_k = \rho e^{i(k-1)\alpha}$ with $\rho > 0$ and $0 < \alpha < \pi$.  The screw
  motion that rotates every plane by $e^{i\alpha}$ and raises it by one carries
  $P_k$ to $P_{k+1}$, so $\theta_k = \theta$ and $\tau_k = \tau$ do not depend on $k$.
  Since $\Delta_k = (e^{i\alpha} - 1)\delta_k$, we have
  $\Im(\bar\Delta_k\Delta_{k+1}) = \abs{\Delta_k}^2\sin\alpha > 0$, and so $\tau > 0$
  (Proposition~\ref{prop:torsion-delta}).  By
  Theorem~\ref{thm:quaternion-frame}(iii)--(iv),
  \[
    \xi_k \;=\; e^{i(k-1)\tau}\,\xi_1, \qquad \abs{\xi_1} = \sin(\theta/2).
  \]
  The complex curvatures of a helix lie on a circle and turn by $\tau \in (0,\pi)$
  per step, in the same sense as the helix: $\Lambda(\xi)$ is again a helix.
  For $\rho = 1.3$ and $\alpha = 0.7$, $2.0$, $2.9$ one finds $\tau = 0.532$,
  $1.149$, $2.493$.
\end{example}

\begin{remark}[What is classical]
  \label{rem:quaternion-frame}
  Rotations by unit quaternions are classical \cite{CS03}.  Frames that do
  not turn about the tangent are Bishop's \cite{Bis75}; on smooth curves they
  remove the defect of the Frenet frame where the curvature vanishes.
  Hasimoto's complex curvature \cite{Has72}, which carries the motion of a
  vortex filament to the cubic Schr\"odinger equation, is undefined there for
  the same reason.  For discrete curves with equal edge lengths, Doliwa and
  Santini \cite{DS95} obtain the Ablowitz--Ladik lattice from natural geometric
  motions.  The linkage setting adds two things.  Consecutive tangents are
  never opposite (Corollary~\ref{cor:bending-range}), so the frame is defined
  and real-analytic on all of $\C^n$; for a general polygon the rotation
  between opposite tangents is not unique.  And $r_k$ has the closed form of
  Definition~\ref{def:quaternion-frame} in the first and second differences.
  The rotation $Q_m\bar Q_k$ carries the frame at edge $k$ to the frame at edge
  $m$ for every linkage, a counterpart of
  Remark~\ref{rem:relative-orientation} without its hypothesis.  Two features
  separate linkages from the curves of \cite{DS95}: the edge lengths $\ell_k$
  vary with $z$, and the complex curvatures of linkages fill only part of the
  polydisc (Theorem~\ref{thm:quaternion-frame}(vi)).
\end{remark}

\begin{remark}[The spin frame]
  \label{rem:spin-frame}
  The quaternion frame is a frame of spinors.  A rotation has two lifts $\pm q$ to
  the unit quaternions, and along a chain of rotations the lift is fixed by
  continuity once it is fixed at the start.  For linkages no choice is made:
  $r_k$ is the lift with positive real part $\cos(\theta_k/2)$, which exists
  because $\theta_k < \pi$ (Corollary~\ref{cor:bending-range}), and $Q_k$ is
  the resulting lift of the frame.  For a single edge it is the spinor of the
  tangent.  Definition~\ref{def:quaternion-frame} applied to the chain
  $(\mathbf s_0, \mathbf s_k)$ gives $r_0$ proportional to $(1 + \ell_k) + i\delta_kj$,
  which carries $e_3$ to $\mathbf T_k$.  As a spinor $(1 + \ell_k, i\delta_k)$ its ratio
  $u_k = i\delta_k/(1 + \ell_k)$ satisfies $\abs{u_k} = \tan(\gamma_k/2)$, where
  $\gamma_k = \arccos(1/\ell_k)$ is the angle between $\mathbf T_k$ and $e_3$, while
  $\abs{\delta_k} = \tan\gamma_k$.  So the linkage records the direction of an edge by
  its central projection $\delta_k$ to the plane at height $1$, and the spinor by
  its stereographic coordinate turned through a right angle: the full angle
  against the half angle.  On open linkages the lift carries nothing beyond the
  frame, since $\C^n$ is simply connected and a continuous lift is determined
  by its value at one linkage.

  It carries one bit on closed linkages.  Let $z$ be a closed linkage
  (Definition~\ref{def:admissible}) with $n \geq 3$, $\delta_1, \delta_{n-1} \neq 0$ and
  $z_1 \notin [z_k, z_{k+1}]$ for $2 \leq k \leq n - 2$.  Closing $\Lambda(z)$ by the
  vertical segment from $P_n$ down to $P_1$ gives an embedded polygon
  $\hat\Lambda(z)$, unknotted because its height has one maximum and one minimum.
  Consecutive tangents of $\hat\Lambda(z)$ are never opposite.  The rotations
  with positive real part from $\mathbf T_{n-1}$ to $-e_3$ and from $-e_3$ to $\mathbf T_1$
  are $r_\pm/\abs{r_\pm}$, where
  \[
    r_- \;=\; \ell_{n-1} - 1 + i\delta_{n-1}j, \qquad r_+ \;=\; \ell_1 - 1 - i\delta_1j .
  \]
  The product
  \[
    Q \;=\; \frac{r_+r_-}{\abs{r_+r_-}}\,r_{n-2}\cdots r_1
  \]
  is the parallel transport around the tangent indicatrix, the closed
  spherical polygon of the unit tangents, lifted to the unit quaternions.  It
  fixes $\mathbf T_1$, so $Q = \cos(\phi/2) + \sin(\phi/2)\,\mathbf T_1$ with $\phi$
  determined modulo $4\pi$.  Moreover $\phi \equiv A \pmod{4\pi}$, where $A = \int_{S^2} w\,dA$ is
  the area counted with the winding number $w$ of the indicatrix, oriented by
  the outward normal.  On the sphere $w$ is defined only up to an additive
  constant, which changes $A$ by a multiple of $4\pi$; for a simple indicatrix $A$
  is the area on its left.  Fuller's theorem \cite{Ful78},
  $1 + \mathrm{Wr} \equiv A/2\pi \pmod 2$ for this area, then gives
  \[
    \mathrm{Wr}\bigl(\hat\Lambda(z)\bigr) \;\equiv\; 1 + \frac{\phi}{2\pi} \pmod 2 ,
  \]
  which we checked on $240$ random closed linkages with $3 \leq n \leq 9$, and the
  congruence $\phi \equiv A$ on $36$ more, $30$ of them with self-intersecting
  indicatrices.  So the
  writhe lies within $\frac12$ of an odd integer if $\Re Q > 0$, and within $\frac12$ of
  an even integer if $\Re Q < 0$.  The rotation $x \mapsto Qx\bar Q$ determines $\phi$
  only modulo $2\pi$, and the writhe only modulo $1$: the sign of $Q$, which the
  canonical lift supplies, fixes $\mathrm{Wr}$ modulo $2$.  For $n = 3$ the polygon is a plane
  triangle, $Q = -1$ and $\mathrm{Wr} = 0$.
\end{remark}

\section{The Gram Matrix and Algebraic Invariants}
\label{sec:gram}

\begin{definition}
  The \emph{linkage Gram matrix} is $G = zz^* \in \Mat_n(\C)$, with entries
  $G_{jk} = z_j\bar z_k$.  It is Hermitian, positive semidefinite and of rank
  $1$ for $z \neq 0$, it determines $z$ up to a phase, and under
  $U \in U(n)$ it transforms as $G \mapsto UGU^*$.
\end{definition}

\begin{proposition}[Geometric invariants from $G$]
  \label{prop:gram}
  The radial profile, the squared segment lengths and the products
  $\ell_k\ell_{k+1}\cos\theta_k$ are real polynomials in the entries of $G$;
  hence $\ell_k$ and $\cos\theta_k$ are algebraic functions of $G$, and
  $\theta_k$ is the arccosine of one:
  \begin{enumerate}[label=(\roman*)]
    \item \emph{Radial profile:} $G_{kk} = \abs{z_k}^2$.
    \item \emph{Segment lengths:}
      $\ell_k^2 - 1 = G_{kk} + G_{k+1,k+1} - G_{k,k+1} - G_{k+1,k}$.
    \item \emph{Bending angles:}
      $\ell_k\ell_{k+1}\cos\theta_k =
      1 + \Re(G_{k+1,k+2} - G_{k,k+2} - G_{k+1,k+1} + G_{k,k+1})$.
  \end{enumerate}
\end{proposition}
\begin{proof}
  (ii): $\abs{\delta_k}^2 = \abs{z_{k+1}-z_k}^2
  = G_{k+1,k+1} + G_{kk} - G_{k,k+1} - G_{k+1,k}$.
  (iii): $\Re(\bar\delta_k\delta_{k+1})
  = \Re(\overline{(z_{k+1}-z_k)}(z_{k+2}-z_{k+1}))
  = \Re(G_{k+2,k+1} - G_{k+1,k+1} - G_{k+2,k} + G_{k+1,k})$, and
  $\Re G_{jk} = \Re G_{kj}$.
\end{proof}

\begin{observation}
  \label{obs:band}
  Formula (iii) involves $G_{k,k+2}$, which lies outside the tridiagonal
  band.  If all $z_k \neq 0$, the band still determines everything: the
  rank-one identity $G_{k,k+2} = G_{k,k+1}G_{k+1,k+2}/G_{k+1,k+1}$, iterated,
  recovers all of $G$ (hence $z$ up to phase) from the diagonal and the
  superdiagonal $G_{k,k+1} = z_k\bar z_{k+1}$, which records the relative
  phases of consecutive vertices.  Without that hypothesis the band does not
  suffice: $z = (1, 0, 1)$ and $z = (1, 0, -1)$ have the same tridiagonal
  entries but bending angles $\pi/2$ and $0$.
\end{observation}

\section{Specific Unitary Maps}
\label{sec:specific}

\subsection{Diagonal Unitaries: Independent Vertex Rotations}

Under $E_{\bs\vartheta}$, the vertex $P_k$ rotates within $\Pi_k$ about the
height axis by $\vartheta_k$.  For a \emph{uniform phase gradient}
$\vartheta_k = k\alpha$ the new differences are
\[
  \delta'_k \;=\; e^{i(k+1)\alpha}z_{k+1} - e^{ik\alpha}z_k
  \;=\; e^{ik\alpha}\bigl(\delta_k + (e^{i\alpha}-1)\,z_{k+1}\bigr),
\]
which in general differ from $\delta_k$ in length as well as in direction.
Geometrically, the vertices are moved by the screw map $S_\alpha$ that rotates
the horizontal plane at height $x_3$ about the height axis through the angle
$\alpha x_3$ (in the complex orientation), and $\Lambda(E_{\bs\vartheta}z)$ is
the polygon through the moved vertices: a
discrete helical twist of the linkage about the height axis.  ($S_\alpha$
carries each segment to a helical arc; re-straightening the arcs gives the new
linkage.)

\subsection{The Discrete Fourier Transform}

In this subsection we index $\C^n$ by $j, k \in \{0, \ldots, n-1\}$, read
modulo $n$.  The DFT matrix $F_{jk} = n^{-1/2}e^{2\pi ijk/n}$ transforms $z$
to $\hat z = Fz$.

\begin{proposition}[Fourier linkage differences]
  Let $D_c$ be the cyclic difference operator,
  $(D_c w)_j = w_{j+1} - w_j$ (indices mod $n$).  Then
  \[
    D_c\,F \;=\; F\,\Lambda_n,
    \qquad
    \Lambda_n = \diag\bigl(e^{2\pi ik/n} - 1\bigr)_{k=0}^{n-1},
  \]
  and $D(Fz)$ consists of the first $n-1$ entries of $F\Lambda_n z$.  The
  factor $e^{2\pi ik/n} - 1 = 2i\sin(\pi k/n)\,e^{i\pi k/n}$ has modulus
  $2\abs{\sin(\pi k/n)}$, so high-frequency modes ($k$ near $n/2$) contribute
  most to the differences: the Fourier linkage emphasizes the oscillatory
  components of $z$.
\end{proposition}
\begin{proof}
  $(Fz)_{j+1} - (Fz)_j = n^{-1/2}\sum_k e^{2\pi ijk/n}(e^{2\pi ik/n} - 1)z_k
  = (F\Lambda_n z)_j$.
\end{proof}

\subsection{Hamiltonian Evolution}

Let $H$ be Hermitian.  The time-evolved vector $z(t) = e^{-iHt}z(0)$ induces a
time-dependent linkage $\Lambda(z(t))$, whose spectral content is the subject
of \S\ref{sec:spectral}.  In particular, an eigenvector linkage rotates rigidly
about the height axis (Theorem~\ref{thm:rigid}), and every single-time shape
observable is blind to the energy shift $H \mapsto H + \beta I$
(Theorem~\ref{thm:shift}).

\section{\texorpdfstring{The $U(1)$-Reduced Theory and $\CP^{n-1}$}{The U(1)-Reduced Theory and CP\^{}(n-1)}}
\label{sec:cpn}

\begin{proposition}
  For $r > 0$, the space $\calL_n^r = \{\Lambda(z) : \norm{z} = r\}/U(1)$
  is homeomorphic to $\CP^{n-1}$.
\end{proposition}
\begin{proof}
  The sphere of radius $r$ in $\C^n$ modulo $z \mapsto e^{i\vartheta}z$ is
  $\CP^{n-1}$.  Topologize $\calL_n$ as a subset of $(\R^3)^n$ through the vertex
  sequences; then $\Lambda$ is the restriction of the affine embedding
  $z \mapsto (\iota_1(z_1), \ldots, \iota_n(z_n))$, hence a homeomorphism onto
  $\calL_n$, and it is equivariant for $z \mapsto e^{i\vartheta}z$ and the corresponding rotation
  about the height axis.  So it induces a homeomorphism of the quotients.
\end{proof}

The Fubini--Study metric on $\CP^{n-1}$ takes the intrinsic form
\[
  ds_{FS}^2 \;=\;
  \frac{\norm{dz}^2}{\norm{z}^2}
  - \frac{\abs{\ip{z}{dz}}^2}{\norm{z}^4}.
\]
It is invariant under $z \mapsto \lambda z$ for $\lambda \in \C^*$, so it
measures infinitesimal changes of the linkage modulo rotation about the height
axis and scaling.  It is not a function of the shape data
$(\ell, \theta, \tau)$, which are not scale-invariant.

\medskip\noindent\textbf{The Hopf fibration ($n=2$).}
For $n = 2$ a linkage is a single segment, and $S^3/U(1) = S^2$ is the Hopf
fibration.  For $\norm{z} = 1$ the Hopf map
$h(z) = \bigl(\abs{z_1}^2 - \abs{z_2}^2,\; 2z_1\bar z_2\bigr) \in S^2 \subset \R \times \C$
records the difference of the squared distances of the two vertices from the
height axis and their relative angular position seen from the axis; the fiber
is rotation about the axis.  The segment length is a linear height function on
this sphere: $\ell_1^2 = 1 + \abs{z_2 - z_1}^2 = 2 - \Re(2z_1\bar z_2)$.

\begin{remark}[Angles invariant under similarities]
  \label{rem:similarity-angles}
  The maps $z \mapsto az + b\one$, $a \in \C^*$, $b \in \C$, act on every plane $\Pi_k$
  by the same similarity, but they are not similarities of $\R^3$: $\Lambda(az)$ is
  $\abs a$ times the chain with vertices $\bigl((a/\abs a)z_k,\, k/\abs a\bigr)$, so
  rescaling is a change of the spacing of the planes.  Hence $\ell_k$, $\theta_k$ and
  $\tau_k$ are not invariant.  As $\abs a \to \infty$, $\theta_k$ tends to the turning
  angle $\abs{\omega_k}$ of the shadow (when $\delta_k, \delta_{k+1} \neq 0$), and
  $\sgn\tau_k = \sgn\Im(\bar\Delta_k\Delta_{k+1})$ is the same at every scale
  (Proposition~\ref{prop:torsion-delta}).
  \begin{enumerate}[label=(\roman*)]
    \item \emph{One linkage.}  For $z \notin \C\one$ the complete invariant is the point
      $[Dz] \in \CP^{n-2}$.  If every $\delta_k \neq 0$, it is the sequence of ratios
      $\delta_{k+1}/\delta_k$, $k = 1, \ldots, n-2$, and the spirals are the chains with
      constant ratio.
    \item \emph{Two linkages, independent similarities.}  The invariants of a pair are
      functions of $([Dz], [Dw])$.  Two natural angles are
      \[
        \arccos\frac{\abs{\ip{Dz}{Dw}}}{\norm{Dz}\norm{Dw}}
        \qquad\text{and}\qquad
        \arccos\frac{\abs{\ip{z'}{w'}}}{\norm{z'}\norm{w'}} ,
      \]
      the Fubini--Study distance between the segment sequences and, with
      $z' = z - \zeta\one$ measured from the centroid $\zeta$ of the $z_k$, Kendall's
      Procrustes distance on $\CP(\one^\perp)$ (\S\ref{sec:holonomy}, before
      Proposition~\ref{prop:spin}).  Both are invariant, and
      they differ, because $D$ is not a similarity from $\one^\perp$ onto $\C^{n-1}$ (on
      $\one^\perp$, $D^*D$ is the path Laplacian): for $z = (1, 0, 0)$ and $w = (0, 0, 1)$
      the first is $\pi/2$ and the second $\pi/3$.
    \item \emph{Two linkages, one rigid motion.}  Under a common element of $\G$ the
      complex number
      \[
        \ip{Dz}{Dw} \;=\; \sum_k\bigl(\mathbf s_k(z)\cdot\mathbf s_k(w) - 1\bigr)
        + i\sum_k e_3\cdot\bigl(\mathbf s_k(z)\times\mathbf s_k(w)\bigr)
      \]
      is invariant.  It measures how well the segments match:
      \[
        \min_\varphi\sum_k\abs{\delta_k(z) - e^{i\varphi}\delta_k(w)}^2
        \;=\; \norm{Dz}^2 + \norm{Dw}^2 - 2\abs{\ip{Dz}{Dw}} ,
      \]
      attained when $\Lambda(w)$ is turned about $\calA$ through
      $\varphi = -\arg\ip{Dz}{Dw}$.
    \item \emph{Linear dependence.}  Nonzero $z, w$ are linearly dependent if and only if
      $\Lambda(w)$ is obtained from $\Lambda(z)$ by a rotation about $\calA$ and a
      horizontal dilation centred on $\calA$, that is, $[z] = [w]$ in $\CP^{n-1}$.  This
      is not $\G$-invariant: for $z \notin \C\one$, $z$ and $z + \one$ are independent,
      although $\Lambda(z + \one)$ is a translate of $\Lambda(z)$.  The $\G$-invariant
      notion is the dependence of $Dz$ and $Dw$, the distance $0$ in (ii).
  \end{enumerate}
\end{remark}

\clearpage
\part{Winding, Topology, Spectra and Graphs}
\label{part:topology}
\section{Winding Number Invariants Under Subgroups}
\label{sec:winding}

\subsection{Closed Linkages and the Vertex Winding Number}

\begin{definition}[Closed linkages; pointed polygon space]
  \label{def:admissible}
  A \emph{closed linkage} is a vector $z \in \C^n$ $(n \geq 2)$ with
  $z_n = z_1$.  Its horizontal projection $\pi(\Lambda(z))$ is the closed
  polygon $z_1 \to z_2 \to \cdots \to z_n = z_1$ in $\C$; the chain
  $\Lambda(z)$ itself is not closed in $\R^3$, its endpoints lying at heights
  $1$ and $n$.  The closed linkage is \emph{admissible} if this polygon avoids
  $0$, i.e.\ no edge $[z_k, z_{k+1}]$ meets $0$ (equivalently, all $z_k \neq 0$
  and $z_{k+1}/z_k \notin \R_{<0}$).  For $\bs\rho \in [0,\infty)^{n-1}$ let
  \[
    \calP(\bs\rho) \;=\; \{\, z \in \C^n : z_n = z_1,\ \abs{\delta_k} = \rho_k
    \ (k = 1, \ldots, n-1) \,\}
  \]
  be the \emph{pointed polygon space} and $\calP^{\mathrm{adm}}(\bs\rho)$ its
  admissible part.  Via $z \mapsto (z_1, \delta)$,
  $\calP(\bs\rho) \cong \C \times \calC^{\mathrm{cl}}(\bs\rho)$, where
  $\calC^{\mathrm{cl}}(\bs\rho)$ is the polygon space of
  Definition~\ref{def:polygon-space}.
\end{definition}

\begin{remark}
  \label{rem:adm-dense}
  $\calP^{\mathrm{adm}}(\bs\rho)$ is open and dense in $\calP(\bs\rho)$.
  Openness is clear.  For a fixed shape $\delta$, the positions $z_1$ for
  which the polygon $z_1 + \Gamma_\delta$ meets $0$ form the reflected polygon
  $-\Gamma_\delta$ (notation of Proposition~\ref{prop:V-fiber}), a finite union
  of segments; a closed subset of $\C \times \calC^{\mathrm{cl}}(\bs\rho)$
  whose slices $\C \times \{\delta\}$ have empty interior has empty interior.
\end{remark}

\begin{definition}[Vertex winding number]
  \label{def:vertex-winding}
  For an admissible closed linkage $z$, the \emph{vertex winding number} is
  \[
    V(z) \;=\; \frac{1}{2\pi i}\oint\frac{d\zeta}{\zeta}
    \;=\; \frac{1}{2\pi}\sum_{k=1}^{n-1}\Arg\frac{z_{k+1}}{z_k}
    \;\in\; \Z,
  \]
  the integral being taken over the polygon
  $z_1 \to \cdots \to z_n = z_1$, and $\Arg \in (-\pi, \pi)$ denoting the
  principal argument: the edge $[z_k, z_{k+1}]$ subtends the angle
  $\Arg(z_{k+1}/z_k)$ at $0$.
\end{definition}

\begin{proposition}[Linking number interpretation]
  \label{prop:linking}
  Let $\bar\Lambda(z)$ be the closed polygon obtained from $\Lambda(z)$ by
  adding the vertical segment from $P_n = \iota_n(z_1)$ back to
  $P_1 = \iota_1(z_1)$.  For admissible $z$, $\bar\Lambda(z)$ is disjoint
  from the height axis $\calA$, and
  \[
    \Lk\bigl(\bar\Lambda(z),\, \calA\bigr) \;=\; V(z),
  \]
  where $\calA$ is oriented by $+e_3$, $\R^3$ carries its standard
  orientation, and the linking number with the line $\calA$ is taken in
  $S^3 = \R^3 \cup \{\infty\}$.  With $\calA$ oriented by $-e_3$ the linking
  number equals $-V(z)$.
\end{proposition}
\begin{proof}
  For a closed curve $\Gamma \subset \R^3 \setminus \calA$, the linking number
  with $\calA$ is the degree of the direction map
  $t \mapsto \pi(\Gamma(t))/\abs{\pi(\Gamma(t))} \in S^1$, where the circle
  carries the orientation that $+e_3$ induces on $e_3^\perp$ by the right-hand
  rule.  Indeed, a half-plane bounded by $\calA$, say
  $\{x_2 = 0,\ x_1 > 0\}$, is a Seifert surface for $\calA \cup \{\infty\}$ in $S^3$, so
  $\Lk(\Gamma, \calA)$ is the signed number of crossings of $\Gamma$ through it
  (after a small perturbation in $\R^3 \setminus \calA$ making them transverse, which
  changes neither side); these crossings are the signed passages of the
  direction map through the point $1 \in S^1$, and their number is its degree.  By Remark~\ref{rem:orientation} this is the complex
  orientation, so $\Lk(\Gamma, \calA) = \wind(\pi\circ\Gamma, 0)$.  For
  $\Gamma = \bar\Lambda(z)$, the projection $\pi\circ\Gamma$ is the polygon
  $z_1 \to \cdots \to z_n = z_1$ followed by the constant path at $z_1$ (the
  image of the closing segment), whose winding number about $0$ is $V(z)$.
\end{proof}

\begin{figure}[tbp]
  \centering
\begin{tikzpicture}[line join=round]
\path[lkplanefill] (2.858,1.099) -- (0,0.672) -- (1.5,0) -- (4.358,0.427) -- cycle;
\path[lkplanefill] (2.858,2.065) -- (0,1.638) -- (1.5,0.966) -- (4.358,1.393) -- cycle;
\path[lkplanefill] (2.858,3.031) -- (0,2.604) -- (1.5,1.932) -- (4.358,2.359) -- cycle;
\path[lkplanefill] (2.858,3.997) -- (0,3.57) -- (1.5,2.898) -- (4.358,3.325) -- cycle;
\path[lkplanefill] (2.858,4.963) -- (0,4.536) -- (1.5,3.864) -- (4.358,4.291) -- cycle;
\draw[lkvecs, lkblue, shorten >=1.2pt] (0.921,0.466) -- (1.993,1.159);
\draw[lkvecs, lkblue, shorten >=1.2pt] (3.711,2.442) -- (2.495,3.823);
\draw[lkvecs, lkblue, shorten >=1.2pt] (2.495,3.823) -- (0.921,4.33);
\draw[lkpurple, line width=0.9pt, dash pattern=on 3pt off 2pt] (0.921,4.33) -- (0.921,0.466);
\draw[white, line width=3pt] (2.241,0.043) -- (2.241,5.21);
\draw[lkaxis, -{Stealth[length=1.8mm,width=1.3mm]}] (2.241,0.043) -- (2.241,5.21);
\node[lklab, lkgray, anchor=south] at (2.241,5.21) {$\mathcal A$};
\node[lkgdot] at (2.241,0.574) {};
\node[lkgdot] at (2.241,1.54) {};
\node[lkgdot] at (2.241,2.506) {};
\node[lkgdot] at (2.241,3.472) {};
\node[lkgdot] at (2.241,4.438) {};
\draw[white, line width=3.6pt] (2.13,1.262) -- (3.574,2.339);
\draw[lkvecs, lkblue, shorten >=1.2pt] (1.993,1.159) -- (3.711,2.442);
\node[lkdot] at (0.921,0.466) {};
\node[lkdot] at (1.993,1.159) {};
\node[lkdot] at (3.711,2.442) {};
\node[lkdot] at (2.495,3.823) {};
\node[lkdot] at (0.921,4.33) {};
\node[lklab] at (0.621,0.346) {$P_1$};
\node[lklab] at (0.601,4.41) {$P_{n}$};
\node[lklab, lkpurple!85!black, anchor=east] at (0.801,2.591) {closing};
\node[lklab, lkpurple!85!black, anchor=east] at (0.801,2.205) {segment};
\node[lkpanel] at (0,5.913) {(a)};
\node[lklab, anchor=north] at (2.179,-0.12) {$\Lk(\bar\Lambda(z), \mathcal A) = V(z) = 1$};
\begin{scope}[shift={(6.508,2.35)}, scale=0.74]
\draw[lkgray!60, line width=0.4pt, -{Stealth[length=1.4mm]}] (-1.7,0) -- (4.55,0) node[lklab, lkgray, right] {$\mathrm{Re}$};
\draw[lkgray!60, line width=0.4pt, -{Stealth[length=1.4mm]}] (0,-1.6) -- (0,2.1) node[lklab, lkgray, above] {$\mathrm{Im}$};
\path[fill=lksky, fill opacity=0.14] (1.35,-0.3) -- (0.95,1.15) -- (-1.15,0.95) -- (-0.9,-1.05) -- cycle;
\draw[lkvecs, lkblue, shorten >=1.2pt, shorten <=0.8pt] (1.35,-0.3) -- (0.95,1.15);
\draw[lkvecs, lkblue, shorten >=1.2pt, shorten <=0.8pt] (0.95,1.15) -- (-1.15,0.95);
\draw[lkvecs, lkblue, shorten >=1.2pt, shorten <=0.8pt] (-1.15,0.95) -- (-0.9,-1.05);
\draw[lkvecs, lkblue, shorten >=1.2pt, shorten <=0.8pt] (-0.9,-1.05) -- (1.35,-0.3);
\node[lkdot] at (1.35,-0.3) {};
\node[lkdot] at (0.95,1.15) {};
\node[lkdot] at (-1.15,0.95) {};
\node[lkdot] at (-0.9,-1.05) {};
\path[fill=lkorange, fill opacity=0.14] (3.95,0.2) -- (3.55,1.65) -- (1.45,1.45) -- (1.7,-0.55) -- cycle;
\draw[lkvecs, lkorange, shorten >=1.2pt, shorten <=0.8pt] (3.95,0.2) -- (3.55,1.65);
\draw[lkvecs, lkorange, shorten >=1.2pt, shorten <=0.8pt] (3.55,1.65) -- (1.45,1.45);
\draw[lkvecs, lkorange, shorten >=1.2pt, shorten <=0.8pt] (1.45,1.45) -- (1.7,-0.55);
\draw[lkvecs, lkorange, shorten >=1.2pt, shorten <=0.8pt] (1.7,-0.55) -- (3.95,0.2);
\node[lkdot] at (3.95,0.2) {};
\node[lkdot] at (3.55,1.65) {};
\node[lkdot] at (1.45,1.45) {};
\node[lkdot] at (1.7,-0.55) {};
\draw[lkthin, lkgray, line width=0.6pt, dash pattern=on 2pt off 1.5pt, shorten >=2pt, shorten <=2pt] (1.35,-0.3) -- (3.95,0.2) node[midway, below, lklab, lkgray] {$\kappa$};
\fill (0,0) circle (1.6pt); \node[lklab, anchor=north east] at (0,0) {$0$};
\node[lklab, lkblue, anchor=north] at (0.1,-1.55) {$V(z) = 1$};
\node[lklab, lkorange!85!black, anchor=north] at (2.75,-1.55) {$V(z + \kappa\mathbf 1) = 0$};
\node[lkpanel] at (-1.9,2.95) {(b)};
\end{scope}
\begin{scope}[shift={(12.483,2.35)}, scale=0.56]
\draw[lkgray!60, line width=0.4pt, -{Stealth[length=1.4mm]}] (-2.4,0) -- (2.75,0) node[lklab, lkgray, right] {$\mathrm{Re}$};
\draw[lkgray!60, line width=0.4pt, -{Stealth[length=1.4mm]}] (0,-2.4) -- (0,2.45) node[lklab, lkgray, above] {$\mathrm{Im}$};
\path[fill=lkorange, fill opacity=0.12] (-0.4,1.45) -- (-2.1,-0.2) -- (0.25,-2) -- (2.25,0.75) -- cycle;
\draw[lkorange!70, line width=0.5pt, dash pattern=on 1.6pt off 1.2pt] (0,0) -- (-0.4,1.45);
\draw[lkvecs, lkverm, shorten >=1.5pt, shorten <=1.0pt] (-0.4,1.45) -- (-2.1,-0.2);
\draw[lkorange!70, line width=0.5pt, dash pattern=on 1.6pt off 1.2pt] (0,0) -- (-2.1,-0.2);
\draw[lkvecs, lkverm, shorten >=1.5pt, shorten <=1.0pt] (-2.1,-0.2) -- (0.25,-2);
\draw[lkorange!70, line width=0.5pt, dash pattern=on 1.6pt off 1.2pt] (0,0) -- (0.25,-2);
\draw[lkvecs, lkverm, shorten >=1.5pt, shorten <=1.0pt] (0.25,-2) -- (2.25,0.75);
\draw[lkorange!70, line width=0.5pt, dash pattern=on 1.6pt off 1.2pt] (0,0) -- (2.25,0.75);
\draw[lkvecs, lkverm, shorten >=1.5pt, shorten <=1.0pt] (2.25,0.75) -- (-0.4,1.45);
\node[circle, fill=lkorange, draw=lkorange!70!black, line width=0.3pt, inner sep=0pt, minimum size=3.6pt] at (-0.4,1.45) {};
\node[lklab, lkorange!85!black] at (-0.52,1.884) {$\delta_{1}$};
\node[circle, fill=lkorange, draw=lkorange!70!black, line width=0.3pt, inner sep=0pt, minimum size=3.6pt] at (-2.1,-0.2) {};
\node[lklab, lkorange!85!black] at (-2.548,-0.243) {$\delta_{2}$};
\node[circle, fill=lkorange, draw=lkorange!70!black, line width=0.3pt, inner sep=0pt, minimum size=3.6pt] at (0.25,-2) {};
\node[lklab, lkorange!85!black] at (0.306,-2.447) {$\delta_{3}$};
\node[circle, fill=lkorange, draw=lkorange!70!black, line width=0.3pt, inner sep=0pt, minimum size=3.6pt] at (2.25,0.75) {};
\node[lklab, lkorange!85!black] at (2.677,0.892) {$\delta_{4}$};
\fill (0,0) circle (1.9pt); \node[lklab, anchor=north west] at (0,0) {$0$};
\node[lklab, anchor=north west] at (-2.3,-2.85) {$R(z) = R(z+\kappa\mathbf 1) = 1$};
\node[lkpanel] at (-2.5,3.35) {(c)};
\end{scope}
\end{tikzpicture}
  \caption{Winding numbers of a closed linkage ($n = 5$, $z_5 = z_1$).  (a) The
    closed polygon $\bar\Lambda(z)$, completed by the vertical closing segment
    from $P_n$ to $P_1$, winds once around the height axis $\calA$, oriented
    by $+e_3$: $\Lk(\bar\Lambda(z), \calA) = V(z) = 1$
    (Proposition~\ref{prop:linking}).  (b) $V$ is the winding number of the
    vertex polygon about $0$, so it depends on where the polygon sits:
    $V(z) = 1$, while the translate $z + \kappa\one$ has $V = 0$.  (c) The
    rotation number $R$ is the winding number about $0$ of the closed
    hodograph $\delta_1 \to \cdots \to \delta_4 \to \delta_1$, the same for $z$
    and $z + \kappa\one$ (Proposition~\ref{prop:rotation}).}
  \label{fig:winding}
\end{figure}
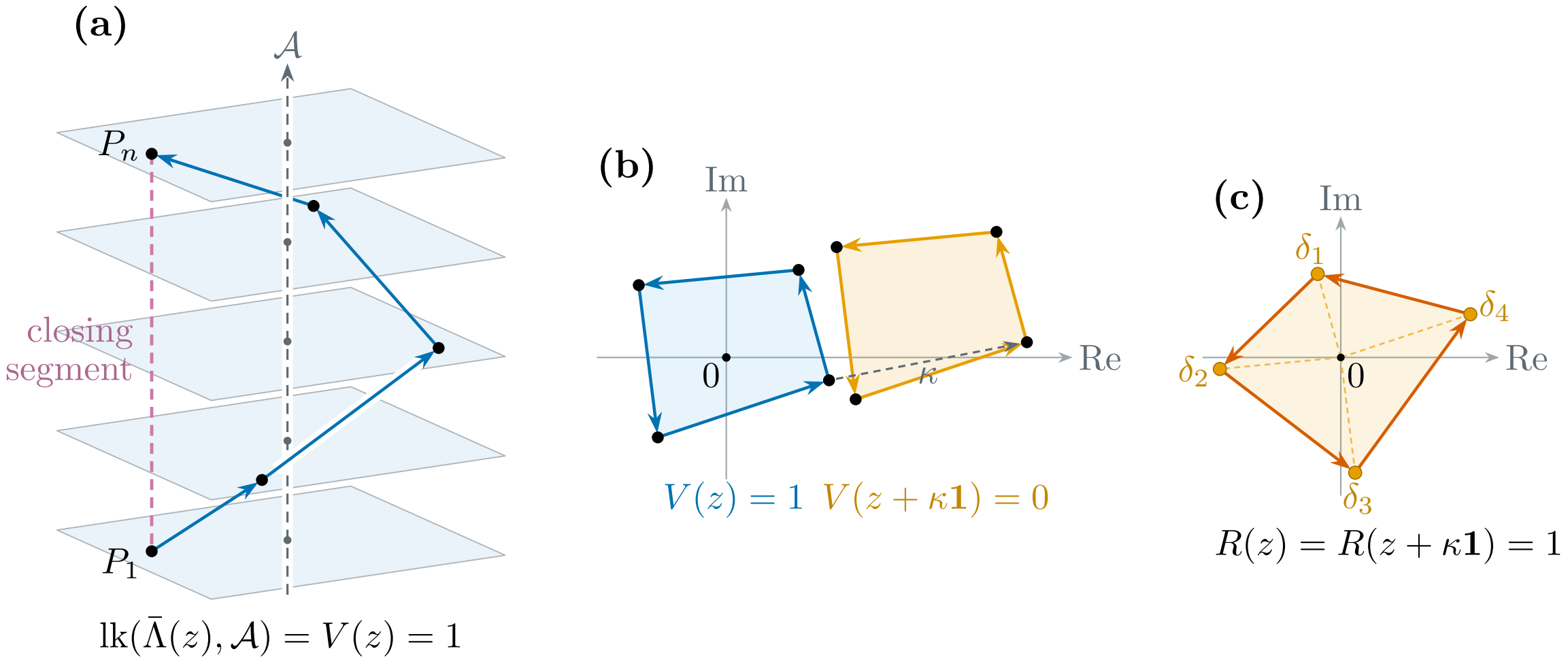

Figure~\ref{fig:winding} shows an example, together with the rotation number
$R$ of \S\ref{subsec:rotation}.

\begin{definition}[Total discrete turning]
  \label{def:total-turning}
  For any $z \in \C^n$ with all $\delta_k \neq 0$, the
  \emph{total discrete turning} is
  \[
    \Omega(z) \;=\; \frac{1}{2\pi}\sum_{k=1}^{n-2}\omega_k^{\mathrm{sgn}}
    \;\in\; \R,
  \]
  where $\omega_k^{\mathrm{sgn}} \in (-\pi, \pi]$ is the signed angle from
  $\delta_k$ to $\delta_{k+1}$.  Unlike $V$, this is defined for non-closed
  linkages, but it is generally not an integer.
\end{definition}

\begin{observation}
  $\Omega$ is \emph{translation-invariant}, since $\delta_k$ is unchanged
  under $z \mapsto z + \kappa\one$, and $U(1)$-invariant, since a global phase
  shifts all $\psi_k$ by the same amount and leaves the $\omega_k$ unchanged.
\end{observation}

\subsection{\texorpdfstring{Invariance of $V$ Under Subgroups}{Invariance of V Under Subgroups}}

\begin{theorem}[$U(1)$ invariance of $V$]
  \label{thm:U1-V}
  For any admissible closed linkage $z$ and any $\vartheta \in \R$,
  $V(e^{i\vartheta}z) = V(z)$.
\end{theorem}
\begin{proof}
  The polygon of $e^{i\vartheta}z$ is the rotation of that of $z$, and every
  ratio $z_{k+1}/z_k$ is unchanged.
\end{proof}

\begin{proposition}[Translations]
  \label{prop:V-translation}
  If $z$ and $z + \kappa\one$ are admissible closed linkages, then
  $V(z + \kappa\one)$ is the winding number of the polygon
  $z_1 \to \cdots \to z_n$ about the point $-\kappa$.  Hence $V$ is not
  translation-invariant: it records the position of the polygon relative to
  the height axis, not only its shape, and it changes whenever $-\kappa$
  crosses an edge.
\end{proposition}

We next identify which elements of $\T^n$ preserve closed linkages.

\begin{proposition}[Closure-preserving diagonal unitaries]
  \label{prop:Tncl}
  A diagonal unitary $E_{\bs\vartheta}$ maps every closed linkage with
  $z_1 \neq 0$ to a closed linkage iff $\vartheta_n \equiv \vartheta_1
  \pmod{2\pi}$.  Define
  \[
    \T^n_{\mathrm{cl}} \;=\;
    \{\,E_{\bs\vartheta} \in \T^n \;:\; \vartheta_n \equiv \vartheta_1\,\}
    \;\cong\; U(1) \times \T^{n-2},
  \]
  where the $U(1)$ factor is the common value $\vartheta_1 = \vartheta_n$ and
  the $\T^{n-2}$ factor is $(\vartheta_2, \ldots, \vartheta_{n-1})$.
\end{proposition}
\begin{proof}
  $(E_{\bs\vartheta}z)_n = e^{i\vartheta_n}z_1$ and
  $(E_{\bs\vartheta}z)_1 = e^{i\vartheta_1}z_1$; closure requires
  $e^{i\vartheta_n} = e^{i\vartheta_1}$.
\end{proof}

\begin{theorem}[$V$ is not generally $\T^n$-invariant]
  \label{thm:Tn-not-invariant}
  There exist admissible closed linkages $z$ and $E_{\bs\vartheta} \in
  \T^n_{\mathrm{cl}}$ such that $E_{\bs\vartheta}z$ is admissible and
  $V(E_{\bs\vartheta}z) \neq V(z)$.
\end{theorem}
\begin{proof}
  Let $n = 4$ and $z = (2,\; 2e^{2\pi i/3},\; 2e^{4\pi i/3},\; 2)$, an
  equilateral triangle centered at the origin traversed counterclockwise, so
  $V(z) = 1$.  Apply $E_{\bs\vartheta} = \diag(1, 1, -1, 1) \in
  \T^4_{\mathrm{cl}}$:
  \[
    w \;=\; E_{\bs\vartheta}z
    \;=\; \bigl(2,\; -1+i\sqrt{3},\; 1+i\sqrt{3},\; 2\bigr).
  \]
  The triangle with vertices $(2, 0)$, $(-1, \sqrt{3})$, $(1, \sqrt{3})$ lies
  in the closed upper half-plane, touches the real axis only at $(2,0)$, and
  does not contain the origin.  Thus $V(w) = 0 \neq V(z) = 1$.
\end{proof}

\begin{theorem}[Maximal subgroup of $\T^n_{\mathrm{cl}}$ preserving $V$]
  \label{thm:maximal}
  \leavevmode
  \begin{enumerate}[label=(\alph*)]
    \item If $n = 3$, then $V \equiv 0$ on admissible closed linkages, so
      every element of $\T^3_{\mathrm{cl}}$ preserves $V$.
    \item If $n \geq 4$ and $E_{\bs\vartheta} \in \T^n_{\mathrm{cl}}
      \setminus U(1)$, there is an admissible closed linkage $z$ with
      $E_{\bs\vartheta}z$ admissible and $V(E_{\bs\vartheta}z) \neq V(z)$.
  \end{enumerate}
  Consequently, for $n \geq 4$ a subgroup $K \leq \T^n_{\mathrm{cl}}$
  satisfies $V(gz) = V(z)$ for all $g \in K$ and all admissible $z$ with $gz$
  admissible if and only if $K \subseteq U(1)$.
\end{theorem}
\begin{proof}
  (a) For $n = 3$ the polygon $z_1 \to z_2 \to z_1$ traverses one segment out
  and back, so $2\pi V(z) = \Arg(z_2/z_1) + \Arg(z_1/z_2) = 0$.

  (b) Composing with an element of the center, which preserves $V$ by
  Theorem~\ref{thm:U1-V}, we may assume $\vartheta_1 = \vartheta_n = 0$.  Let
  $m = n - 1 \geq 3$, $\alpha_j = \vartheta_{j+1} - \vartheta_j$, and let
  $\tilde\alpha_j \in [0, 2\pi)$ be its residue mod $2\pi$.  Then
  $S := \sum_j\tilde\alpha_j \in 2\pi\Z$, since $\sum_j\alpha_j = 0$; and
  $2\pi \leq S \leq 2\pi(m-1)$, because some $\tilde\alpha_j > 0$ (as
  $E_{\bs\vartheta} \notin U(1)$) and each $\tilde\alpha_j < 2\pi$.

  \emph{Step 1 (an identity).}  Let $z$ be admissible with step angles
  $x_j = \Arg(z_{j+1}/z_j) \in (-\pi, \pi)$, and $w = E_{\bs\vartheta}z$.
  Since $w_{j+1}/w_j = e^{i\alpha_j}z_{j+1}/z_j$, the linkage $w$ is
  admissible iff $x_j + \tilde\alpha_j \neq \pi$ for all $j$, and then
  $\Arg(w_{j+1}/w_j) = x_j + \tilde\alpha_j - 2\pi\,[\,x_j + \tilde\alpha_j > \pi\,]$,
  where $[P]$ is $1$ if $P$ holds and $0$ otherwise.  Summing,
  \[
    V(w) - V(z) \;=\; \frac{S}{2\pi} - K(x),
    \qquad
    K(x) = \#\{\, j : x_j \in I_j \,\},
    \quad I_j = (\pi - \tilde\alpha_j,\, \pi).
  \]

  \emph{Step 2 (realizing step angles).}  Every $x \in (-\pi, \pi)^m$ with
  $\sum_j x_j \in 2\pi\Z$ is the step-angle vector of the admissible closed
  linkage $z_1 = 1$, $z_{j+1} = z_je^{ix_j}$: its vertices have modulus one,
  and no edge meets $0$ because $\abs{x_j} < \pi$.

  \emph{Step 3 (two values of $K$).}  Let $J = \{j : \tilde\alpha_j > 0\}$.
  For $P \subseteq J$ put $A_j = I_j$ for $j \in P$ and
  $A_j = O_j := (-\pi, \pi - \tilde\alpha_j)$ for $j \notin P$.  These are
  open intervals avoiding $\pi - \tilde\alpha_j$, of total length
  $L(P) = \sum_{j\in P}\tilde\alpha_j + \sum_{j\notin P}(2\pi - \tilde\alpha_j)$.
  If $L(P) > 2\pi$, the open interval
  $\{\sum_j x_j : x_j \in A_j\}$ contains a multiple of $2\pi$, so by Step~2
  some admissible $z$ with admissible $w$ has $K = \abs{P}$.  Now:
  \begin{itemize}[nosep]
    \item if $S \leq 2\pi(m-2)$, then $L(\emptyset) = 2\pi m - S \geq 4\pi$
      and $L(\{j\}) = L(\emptyset) + 2\tilde\alpha_j - 2\pi > 2\pi$ for any
      $j \in J$, so $K = 0$ and $K = 1$ both occur;
    \item if $S = 2\pi(m-1)$, then
      $L(J) = S + 2\pi(m - \abs{J}) \geq 2\pi(m-1) \geq 4\pi$ and
      $L(J \setminus \{j\}) = L(J) + 2\pi - 2\tilde\alpha_j > L(J) - 2\pi \geq 2\pi$,
      so $K = \abs{J}$ and $K = \abs{J} - 1$ both occur.
  \end{itemize}
  In either case two different values of $V(w) - V(z)$ occur, so one of them
  is nonzero.  The final statement follows from (b) and
  Theorem~\ref{thm:U1-V}.
\end{proof}

\begin{remark}
  The proof is constructive: the counterexamples are polygons inscribed in
  the unit circle whose step angles are placed inside or outside the ``wrap
  intervals'' $I_j$.
\end{remark}

\subsection{Winding Strata}

\begin{definition}[Winding strata]
  For $q \in \Z$, the \emph{$q$-th winding stratum} is
  $\calP^{\mathrm{adm}}_q(\bs\rho)
  = \{\,z \in \calP^{\mathrm{adm}}(\bs\rho) \;:\; V(z) = q\,\}$.
\end{definition}

\begin{proposition}
  \label{prop:strata-open}
  $V$ is locally constant on $\calP^{\mathrm{adm}}(\bs\rho)$, so each stratum
  is open in $\calP(\bs\rho)$.  Across a point of the non-admissible locus at
  which exactly one edge passes through $0$ transversally (and no vertex is
  $0$), $V$ changes by $\pm 1$.
\end{proposition}
\begin{proof}
  Each term $\Arg(z_{k+1}/z_k)$ is continuous on the admissible set, and the
  sum is an integer.  When a single edge crosses $0$, its subtended angle
  jumps by $\pm 2\pi$ while the others vary continuously.
\end{proof}

\begin{proposition}[$V$ on the fibers over the shape]
  \label{prop:V-fiber}
  The $U(1)$-action preserves each winding stratum, so $V$ descends to
  $\calP^{\mathrm{adm}}(\bs\rho)/U(1)$.  For $z \in \calP^{\mathrm{adm}}(\bs\rho)$,
  \[
    V(z) \;=\; \wind\bigl(\Gamma_\delta,\, -z_1\bigr),
  \]
  where $\Gamma_\delta$ is the closed polygon
  $0 \to \delta_1 \to \delta_1 + \delta_2 \to \cdots \to
  \sum_{k=1}^{n-1}\delta_k = 0$ determined by the shape.  Thus, over each
  shape, $V$ is the winding-number function of $\Gamma_\delta$ evaluated at the
  position of the axis.  In particular $V$ is \emph{not} a function on the
  moduli space $M(\bs\rho)$ of \S\ref{sec:config}, which forgets $z_1$; its
  walls are the codimension-one loci where an edge meets the axis.
\end{proposition}
\begin{proof}
  The polygon of $z$ is $z_1 + \Gamma_\delta$, and the winding number of
  $z_1 + \Gamma_\delta$ about $0$ equals that of $\Gamma_\delta$ about $-z_1$.
\end{proof}

\subsection{The Rotation Number}
\label{subsec:rotation}

\begin{definition}[Rotation number]
  \label{def:rotation}
  Let $z$ be a closed linkage with all $\delta_k \neq 0$ and no reversal:
  $\delta_{k+1}/\delta_k \notin \R_{<0}$ for $k = 1, \ldots, n-1$, where
  $\delta_n := \delta_1$.  Its \emph{rotation number} is
  \[
    R(z) \;=\; \frac{1}{2\pi}\sum_{k=1}^{n-1}\Arg\frac{\delta_{k+1}}{\delta_k}
    \qquad (\delta_n := \delta_1).
  \]
  The term $\Arg(\delta_{k+1}/\delta_k)$ is the exterior angle of the polygon
  at the vertex $z_{k+1}$, so $R(z)$ is its total turning divided by $2\pi$.
\end{definition}

\begin{proposition}
  \label{prop:rotation}
  \leavevmode
  \begin{enumerate}[label=(\roman*)]
    \item $R(z) \in \Z$: it is the winding number about $0$ of the closed
      hodograph $\delta_1 \to \delta_2 \to \cdots \to \delta_{n-1} \to
      \delta_1$.  In other words, $R$ is the vertex winding number of the
      hodograph.
    \item $R$ depends only on the $\delta_k$ up to a common rotation, so it is
      invariant under rotation about the axis and under translation.  It is
      locally constant on the set of non-reversing closed linkages, hence
      descends to the complement in $M(\bs\rho)$ of the reversal walls
      $\{\delta_{k+1}/\delta_k \in \R_{<0}\}$, which for generic $\bs\rho$
      (\S\ref{sec:config}) are smooth hypersurfaces, and stratifies it.
    \item $R = \pm 1$ for simple closed polygons (the discrete Umlaufsatz,
      cf.~\cite{Hop35}), and $R$ is invariant under regular deformations
      (edges nonzero, no reversals), the discrete counterpart of the
      Whitney--Graustein invariant~\cite{Whi37}.
  \end{enumerate}
\end{proposition}
\begin{proof}
  (i) The edges $[\delta_k, \delta_{k+1}]$ of the hodograph avoid $0$
  exactly when there is no reversal, and each subtends the angle
  $\Arg(\delta_{k+1}/\delta_k)$ at $0$.  (ii) Rotation multiplies all
  $\delta_k$ by the same phase, translation does not change them, and the sum
  of continuous terms is an integer.  For the walls, write $u_j = \delta_j$ and
  let $\bs\rho$ be generic.  Tangent vectors to $\calC^{\mathrm{cl}}(\bs\rho)$ at $u$ are the
  real $v$ with $\sum_j v_ju_j = 0$ (the variations of the angles $\psi_j$), and
  $\omega_k = \psi_{k+1} - \psi_k$ has differential $v_{k+1} - v_k$, which is unchanged
  by the diagonal direction of the $U(1)$-orbits.  At a point of the wall,
  $u_{k+1} = -(\rho_{k+1}/\rho_k)u_k$.  If $\rho_k \neq \rho_{k+1}$, the vector
  $v = (\rho_{k+1}/\rho_k)e_k + e_{k+1}$ is tangent and $d\omega_k(v) = 1 - \rho_{k+1}/\rho_k \neq 0$.  If
  $\rho_k = \rho_{k+1}$, the other edges close up by themselves; they are not all
  parallel, since otherwise a signed sum of all the $\rho_j$ would vanish, so
  some real $v'$ supported off $\{k, k+1\}$ has $\sum_j v'_ju_j = -u_k$, and
  $v = v' + e_k$ is tangent with $d\omega_k(v) = -1$.  So the wall is a regular level
  set of $\omega_k$ near each of its points, a smooth hypersurface of $M(\bs\rho)$.  (iii) is classical.
\end{proof}

\begin{remark}[$V$ versus $R$]
  $V$ is the winding of the vertices about the height axis and depends on
  where the linkage sits; $R$ is the intrinsic turning of the polygon, i.e.\
  the winding of the hodograph.  The non-closed analogue of $R$ is $\Omega$
  (Definition~\ref{def:total-turning}).  Both are $U(1)$-invariant; only $R$
  is translation-invariant (Figure~\ref{fig:winding}).
\end{remark}

\section{Configuration Space Topology}
\label{sec:config}

\subsection{The Configuration Space and Its Basic Structure}

\begin{definition}[Configuration space]
  For $\bs\rho = (\rho_1, \ldots, \rho_{n-1}) \in [0,\infty)^{n-1}$, the
  \emph{configuration space} of linkages with prescribed difference lengths
  is
  \[
    \calC(\bs\rho) \;=\;
    \{\,z \in \C^n \;:\; \abs{z_{k+1} - z_k} = \rho_k
    \text{ for all } k = 1,\ldots,n-1\,\}.
  \]
\end{definition}

\begin{theorem}[Configuration space structure]
  \label{thm:config-structure}
  Let $I = \{k : \rho_k > 0\}$ and $J = \{k : \rho_k = 0\}$.  Then via
  $\phi(z) = (z_1, \delta_1, \ldots, \delta_{n-1})$:
  \[
    \calC(\bs\rho) \;\cong\;
    \C \;\times\; \prod_{k \in I} S^1_{\rho_k}
    \;\times\; \prod_{k \in J}\{0\},
  \]
  where $S^1_{\rho_k} = \{\delta \in \C : \abs{\delta} = \rho_k\}$.  When all
  $\rho_k > 0$, $\calC(\bs\rho) \cong \C \times \T^{n-1}$.
\end{theorem}
\begin{proof}
  The map $\phi$ is a homeomorphism $\C^n \to \C \times \C^{n-1}$, under which
  the constraint $\abs{\delta_k} = \rho_k$ restricts the $k$-th factor to
  $S^1_{\rho_k}$.  The constraints involve different coordinates and are
  independent.
\end{proof}

\begin{corollary}[Homotopy type and homology]
  For all $\rho_k > 0$:
  \begin{itemize}[nosep]
    \item $\calC(\bs\rho) \simeq \T^{n-1}$ (homotopy equivalence, since
      $\C$ is contractible),
    \item $\pi_1(\calC(\bs\rho)) \cong \Z^{n-1}$,
    \item $H_k(\calC(\bs\rho);\Z) \cong \Z^{\binom{n-1}{k}}$
      for $k = 0, 1, \ldots, n-1$.
  \end{itemize}
  The generators of $H_1$ correspond to independent $2\pi$-rotations of the
  individual differences $\delta_k$ about the origin.
\end{corollary}
\begin{proof}
  $H_*(\T^{n-1};\Z) \cong \bigwedge^*\Z^{n-1}$ gives the binomial
  coefficients.
\end{proof}

\subsection{Reduced Configuration Spaces}

There are two natural quotients, encoding the gauge freedoms of the problem.

\begin{definition}[Reduced spaces]
  \begin{enumerate}[label=(\roman*)]
    \item \emph{Translation-reduced:}
      $\tilde{\calC}(\bs\rho) = \calC(\bs\rho)/{\sim}$, where $z \sim w$
      iff $w = z + \kappa\one$ for some $\kappa \in \C$.
    \item \emph{Fully reduced:}
      $\hat{\calC}(\bs\rho) = \tilde{\calC}(\bs\rho)/U(1) = \calC(\bs\rho)/\G$,
      the quotient by the whole group $\G \cong U(1)\ltimes\C$ of
      \S\ref{subsec:count}.  (The quotient $\calC(\bs\rho)/U(1)$ by rotations
      alone is $\C \times \T^{n-2}$ when all $\rho_k > 0$.)
  \end{enumerate}
\end{definition}

\begin{proposition}
  \label{prop:reduced}
  For all $\rho_k > 0$ and $n \geq 2$:
  (i) $\tilde{\calC}(\bs\rho) \cong \T^{n-1}$, and
  (ii) $\hat{\calC}(\bs\rho) \cong \T^{n-2}$.
\end{proposition}
\begin{proof}
  (i) Translation acts only on the $\C$ factor of
  Theorem~\ref{thm:config-structure}.
  (ii) In angular coordinates $\psi_k = \arg\delta_k$, $U(1)$ acts by the
  diagonal shift $\psi_k \mapsto \psi_k + \vartheta$, freely; the quotient is
  parametrized by the turning angles
  $\omega_k = \psi_{k+1} - \psi_k \pmod{2\pi}$, $k = 1,\ldots,n-2$.
\end{proof}

\begin{corollary}
  $\hat{\calC}(\bs\rho) \cong \T^{n-2}$ has angle coordinates
  $\omega_1, \ldots, \omega_{n-2}$, and its ring of regular functions (as a
  real algebraic torus) is generated by the $\cos\omega_k$ and $\sin\omega_k$.
  These are the $U(1)$-invariant angles of Corollary~\ref{cor:U1-invariants}
  that are free of the radial data $\bs\rho$.
\end{corollary}

\subsection{The Closed Configuration Space and Polygon Space}

\begin{definition}[Polygon space]
  \label{def:polygon-space}
  Let $m = n - 1$.  The \emph{closed configuration space} (or
  \emph{polygon space}) is
  \[
    \calC^{\mathrm{cl}}(\bs\rho)
    \;=\; \Bigl\{(\delta_1,\ldots,\delta_m)
    \;\in\; \prod_{k=1}^{m}S^1_{\rho_k}
    \;:\; \sum_{k=1}^{m}\delta_k = 0\Bigr\},
  \]
  in translation-reduced form (the position $z_1$ is factored out), and the
  \emph{moduli space} is $M(\bs\rho) = \calC^{\mathrm{cl}}(\bs\rho)/U(1)$.
  These are the planar polygon spaces of \cite{KM95, FS07}.
\end{definition}

The closure constraint $\sum_k \delta_k = 0$ amounts to the two real equations
$\sum_k\rho_k\cos\psi_k = 0$ and $\sum_k\rho_k\sin\psi_k = 0$, i.e.\
$\calC^{\mathrm{cl}}(\bs\rho) = F^{-1}(0)$ for
$F : \T^{m} \to \C$, $F(\bs\psi) = \sum_k \rho_k e^{i\psi_k}$.

\begin{definition}[Genericity]
  Call $\bs\rho$ \emph{generic} if $0$ is a regular value of $F$, i.e.\
  $dF$ is surjective at every point of $F^{-1}(0)$.
\end{definition}

\begin{theorem}[Generic polygon space is a manifold]
  \label{thm:generic-manifold}
  For generic $\bs\rho$ with all $\rho_k > 0$,
  $\calC^{\mathrm{cl}}(\bs\rho)$ is a smooth compact (possibly empty)
  submanifold of $\T^{m}$ of dimension $m - 2 = n - 3$, and $M(\bs\rho)$ is a
  smooth compact manifold of dimension $m - 3 = n - 4$.  For $n = 3$, generic means
  $\rho_1 \neq \rho_2$, and both spaces are empty.
\end{theorem}
\begin{proof}
  By the regular value theorem, $F^{-1}(0)$ is a smooth closed submanifold of
  codimension $\dim_\R\C = 2$, compact because $\T^m$ is.  The $U(1)$-action
  is free whenever all $\rho_k > 0$, since a rotation fixing a nonzero
  $\delta_k$ is trivial.  By the quotient manifold theorem (a free smooth action
  of a compact Lie group on a manifold has a smooth quotient manifold, of
  dimension reduced by that of the group), $M(\bs\rho)$ is a smooth compact
  manifold of dimension one less.  For $n = 3$, $\delta_1 + \delta_2 = 0$ forces
  $\rho_1 = \rho_2$, which is excluded by genericity.
\end{proof}

\subsection{Genericity Conditions and Wall-Crossing}

\begin{definition}[Short and long sets; walls]
  A subset $S \subseteq \{1,\ldots,m\}$ is \emph{short} if
  $\sum_{k \in S}\rho_k < \sum_{k \notin S}\rho_k$ and \emph{long} if the
  reverse strict inequality holds.  The vector $\bs\rho$ is
  \emph{non-degenerate} if no $S$ satisfies
  $\sum_{k \in S}\rho_k = \sum_{k \notin S}\rho_k$; the equations
  $\sum_{k \in S}\rho_k = \sum_{k \notin S}\rho_k$ are the \emph{walls}.
\end{definition}

\begin{proposition}
  \label{prop:generic-nondeg}
  $\bs\rho$ is generic if and only if it is non-degenerate.  For generic
  $\bs\rho$, $M(\bs\rho) \neq \emptyset$ iff no single edge is long, i.e.\
  $\rho_k < \sum_{j \neq k}\rho_j$ for all $k$.
\end{proposition}
\begin{proof}
  $\partial F/\partial\psi_k = i\delta_k$, so the image of $dF$ is the real
  span of the $i\delta_k$, which is all of $\C$ unless all $\delta_k$ lie on
  one real line through $0$.  A closed polygon with all edges on a line
  $\R u$ has $\delta_k = \pm\rho_k u$ with $\sum_{k \in S}\rho_k =
  \sum_{k \notin S}\rho_k$ for $S = \{k : \delta_k = \rho_k u\}$, and
  conversely such an $S$ gives a collinear closed polygon.  The second
  statement is the generalized triangle inequality \cite{KM95}.
\end{proof}

\begin{theorem}[Wall-crossing and topology change]
  \label{thm:wall}
  Let $\bs\rho^+$ and $\bs\rho^-$ be generic, and suppose the segment joining
  them meets the union of the walls in a single point, which lies on only one
  wall $\sum_{k \in A}\rho_k = \sum_{k \in B}\rho_k$, where
  $A \sqcup B = \{1, \ldots, m\}$, with $A$ long for $\bs\rho^+$ and short for
  $\bs\rho^-$.  Then $M(\bs\rho^-)$ is obtained from $M(\bs\rho^+)$ by a
  surgery that removes an embedded $S^{|A|-2} \times D^{|B|-1}$ and glues in
  $D^{|A|-1} \times S^{|B|-2}$ (with $S^{-1} = \emptyset$).  In particular
  \[
    \chi\bigl(M(\bs\rho^-)\bigr) - \chi\bigl(M(\bs\rho^+)\bigr)
    \;=\; \chi\bigl(S^{|B|-2}\bigr) - \chi\bigl(S^{|A|-2}\bigr).
  \]
\end{theorem}
\begin{proof}
  Parametrize the segment affinely as $\bs\rho(t)$, $t \in [-1, 1]$, with
  $\bs\rho(\pm1) = \bs\rho^\pm$ and the wall crossed at $t = 0$.  All
  $\rho_k(t) > 0$, $\bs\rho(t)$ is generic for $t \neq 0$, and
  $\eta(t) := \sum_{k \in A}\rho_k(t) - \sum_{k \in B}\rho_k(t) = \eta'\,t$
  with $\eta' > 0$.  Set $\epsilon_k = +1$ on $A$ and $-1$ on $B$.

  \emph{The cobordism.}  Let $\Phi(\bs\psi, t) = \sum_k\rho_k(t)e^{i\psi_k}$ on
  $\T^m \times [-1, 1]$ and $\widehat W = \Phi^{-1}(0)$.  For $t \neq 0$,
  $d_{\bs\psi}\Phi$ is onto by Proposition~\ref{prop:generic-nondeg}.  At
  $t = 0$ it fails to be onto exactly at the collinear closed polygons, and
  since $\bs\rho(0)$ lies on one wall only, these are
  $\delta_k = \epsilon_k\rho_k(0)u$, $u \in S^1$ (the partition $(B, A)$
  gives the same polygons with $u$ replaced by $-u$): a single $U(1)$-orbit.
  There the image of $d_{\bs\psi}\Phi$ is $\R\,iu$, while
  $\partial_t\Phi = \sum_k\epsilon_k\rho_k'(0)u = \eta'u$, so $d\Phi$ is onto.
  Hence $\widehat W$ is a compact manifold of dimension $m - 1$, with boundary
  over $t = \pm1$, on which $U(1)$ acts freely, and
  $W = \widehat W/U(1)$ is a compact cobordism of dimension $m - 2$ from
  $M(\bs\rho^-)$ to $M(\bs\rho^+)$.

  \emph{The height function.}  At a point of $\widehat W$ the tangent space is
  $\{(v, s) : d_{\bs\psi}\Phi\,v + s\,\partial_t\Phi = 0\}$, so $t$ is critical
  there iff $\partial_t\Phi \notin \operatorname{im}d_{\bs\psi}\Phi$; since
  $d\Phi$ is onto, this happens iff $d_{\bs\psi}\Phi$ is not onto.  So
  $t : W \to [-1, 1]$ has exactly one critical point $p_0$, the collinear
  polygon, and none on $\partial W$.

  \emph{Nondegeneracy and index.}  Near $p_0$ write
  $\delta_k = \epsilon_k\rho_k(t)e^{i\varphi_k}$ (taking $u = 1$), and use
  $\varphi_1 = 0$ as a slice for the rotations.  In the coordinates
  $(\varphi_2, \ldots, \varphi_m, t)$, $W$ is cut out by
  $g = \sum_k\epsilon_k\rho_k(t)\sin\varphi_k$ and
  $r = \sum_k\epsilon_k\rho_k(t)\cos\varphi_k$.  At the origin
  $dr = \eta'\,dt$, so $F = t - r/\eta'$ agrees with $t$ on $W$ and has a
  critical point there; hence the Hessian of $t|_W$ at $p_0$ is that of $F$
  restricted to
  $T_{p_0}W = \{s = 0,\ \sum_k\epsilon_k\rho_k(0)\varphi_k = 0,\ \varphi_1 = 0\}$.
  As $\rho_k$ is affine in $t$ and the mixed derivatives vanish at the origin,
  this Hessian is $Q(\varphi)/\eta'$ with
  $Q(\varphi) = \sum_k\epsilon_k\rho_k(0)\varphi_k^2$, a form of signature
  $(|A|, |B|)$ on $\R^m$.  The rotation direction $e = (1, \ldots, 1)$ is
  $Q$-null, since $Q(e) = \eta(0) = 0$, and its $Q$-orthogonal complement is
  the hyperplane $P = \{\sum_k\epsilon_k\rho_k(0)\varphi_k = 0\}$.  Choosing
  $f$ with $Q(e, f) = 1$ and $Q(f, f) = 0$ splits off the hyperbolic plane
  $\langle e, f\rangle$, so $Q$ induces on $P/\R e$ a nondegenerate form of
  signature $(|A| - 1, |B| - 1)$; and $T_{p_0}W = P \cap \{\varphi_1 = 0\}$
  maps isomorphically onto $P/\R e$.  So $p_0$ is a nondegenerate critical
  point of $t$ of index $|B| - 1$, i.e.\ of $-t$ of index $|A| - 1$.

  \emph{Conclusion.}  A cobordism with a Morse function having a single
  critical point is elementary \cite[\S3]{Mil65}: running $-t$ from
  $M(\bs\rho^+)$ to $M(\bs\rho^-)$, the critical point of index $|A| - 1$
  means that $M(\bs\rho^-)$ arises from $M(\bs\rho^+)$ by removing an embedded
  $S^{|A|-2} \times D^{|B|-1}$ and gluing in $D^{|A|-1} \times S^{|B|-2}$
  along the common boundary $S^{|A|-2} \times S^{|B|-2}$.  The Euler
  characteristic formula follows by additivity, since
  $\chi(S^a \times D^b) = \chi(S^a)$.
\end{proof}

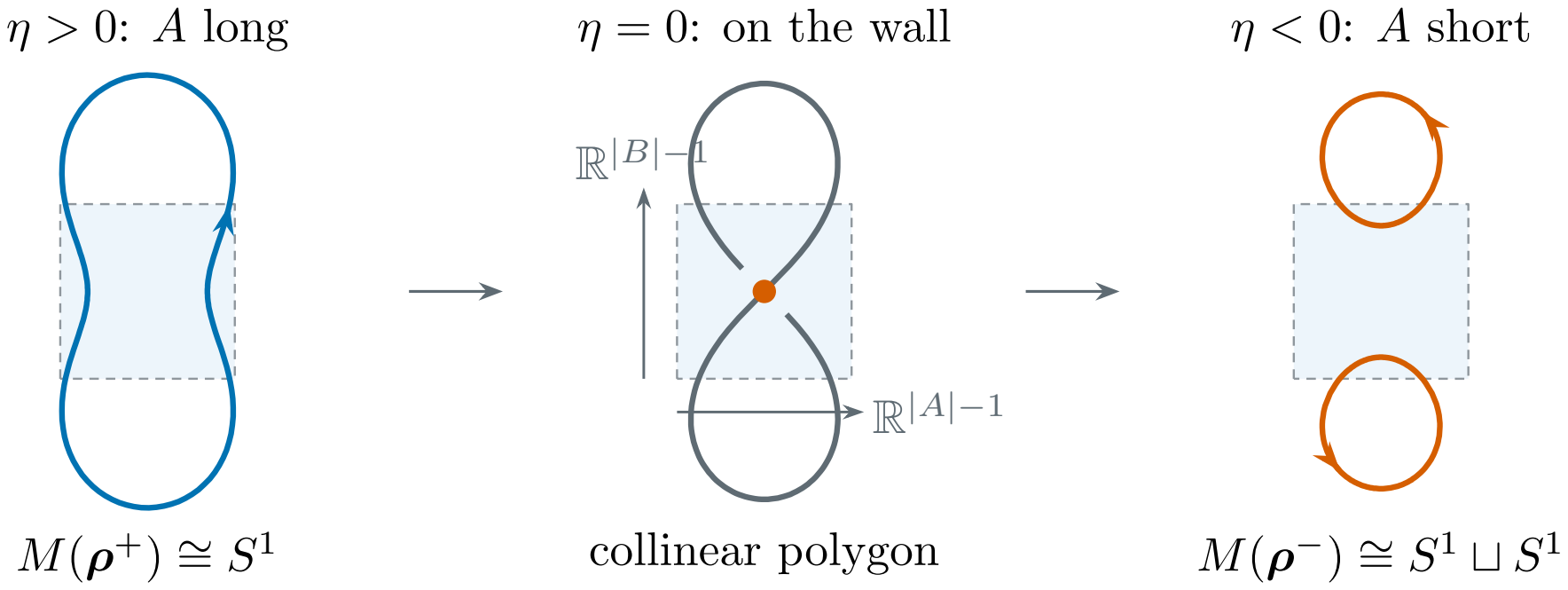
\begin{figure}[tbp]
  \centering
\begin{tikzpicture}[line join=round]
\begin{scope}[shift={(0,0)}, scale=1.55]
\draw[lkgray!70, line width=0.45pt, dash pattern=on 2pt off 1.5pt, fill=lkplane, fill opacity=0.5] (-0.42,-0.42) rectangle (0.42,0.42);
\draw[lkblue, line width=1.2pt] (0.288,0) -- (0.288,0.01) -- (0.289,0.02) -- (0.289,0.03) -- (0.29,0.041) -- (0.291,0.051) -- (0.293,0.062) -- (0.295,0.074) -- (0.297,0.085) -- (0.299,0.097) -- (0.302,0.11) -- (0.306,0.124) -- (0.31,0.138) -- (0.314,0.153) -- (0.319,0.17) -- (0.325,0.188) -- (0.331,0.207) -- (0.338,0.229) -- (0.346,0.252) -- (0.355,0.278) -- (0.364,0.306) -- (0.374,0.337) -- (0.383,0.371) -- (0.392,0.407) -- (0.4,0.445) -- (0.406,0.485) -- (0.411,0.527) -- (0.412,0.569) -- (0.411,0.611) -- (0.407,0.653) -- (0.4,0.695) -- (0.389,0.735) -- (0.376,0.774) -- (0.359,0.811) -- (0.34,0.845) -- (0.318,0.878) -- (0.293,0.908) -- (0.266,0.935) -- (0.237,0.959) -- (0.207,0.981) -- (0.174,0.999) -- (0.14,1.014) -- (0.106,1.026) -- (0.07,1.034) -- (0.034,1.039) -- (-0.002,1.041) -- (-0.039,1.039) -- (-0.075,1.033) -- (-0.11,1.025) -- (-0.145,1.012) -- (-0.178,0.997) -- (-0.21,0.978) -- (-0.241,0.957) -- (-0.27,0.932) -- (-0.296,0.904) -- (-0.321,0.874) -- (-0.342,0.841) -- (-0.362,0.806) -- (-0.378,0.769) -- (-0.391,0.73) -- (-0.401,0.69) -- (-0.408,0.648) -- (-0.411,0.606) -- (-0.412,0.564) -- (-0.41,0.522) -- (-0.406,0.48) -- (-0.399,0.44) -- (-0.391,0.402) -- (-0.382,0.366) -- (-0.372,0.333) -- (-0.363,0.302) -- (-0.354,0.274) -- (-0.345,0.249) -- (-0.337,0.226) -- (-0.33,0.205) -- (-0.324,0.185) -- (-0.318,0.168) -- (-0.313,0.151) -- (-0.309,0.136) -- (-0.305,0.122) -- (-0.302,0.109) -- (-0.299,0.096) -- (-0.297,0.084) -- (-0.295,0.072) -- (-0.293,0.061) -- (-0.291,0.05) -- (-0.29,0.04) -- (-0.289,0.029) -- (-0.289,0.019) -- (-0.288,0.009) -- (-0.288,-0.001) -- (-0.288,-0.011) -- (-0.289,-0.021) -- (-0.29,-0.032) -- (-0.29,-0.042) -- (-0.292,-0.053) -- (-0.293,-0.064) -- (-0.295,-0.075) -- (-0.297,-0.087) -- (-0.3,-0.099) -- (-0.303,-0.112) -- (-0.306,-0.125) -- (-0.31,-0.14) -- (-0.315,-0.155) -- (-0.32,-0.172) -- (-0.326,-0.19) -- (-0.332,-0.21) -- (-0.339,-0.231) -- (-0.347,-0.255) -- (-0.356,-0.281) -- (-0.365,-0.31) -- (-0.375,-0.341) -- (-0.384,-0.375) -- (-0.393,-0.411) -- (-0.401,-0.45) -- (-0.407,-0.491) -- (-0.411,-0.532) -- (-0.412,-0.574) -- (-0.411,-0.617) -- (-0.406,-0.659) -- (-0.399,-0.7) -- (-0.388,-0.74) -- (-0.374,-0.778) -- (-0.357,-0.815) -- (-0.337,-0.849) -- (-0.315,-0.882) -- (-0.29,-0.911) -- (-0.263,-0.938) -- (-0.234,-0.962) -- (-0.203,-0.983) -- (-0.17,-1.001) -- (-0.136,-1.016) -- (-0.101,-1.027) -- (-0.066,-1.035) -- (-0.03,-1.04) -- (0.007,-1.041) -- (0.043,-1.038) -- (0.079,-1.032) -- (0.114,-1.023) -- (0.149,-1.011) -- (0.182,-0.995) -- (0.214,-0.976) -- (0.245,-0.954) -- (0.273,-0.928) -- (0.3,-0.901) -- (0.324,-0.87) -- (0.345,-0.837) -- (0.364,-0.801) -- (0.38,-0.764) -- (0.392,-0.725) -- (0.402,-0.685) -- (0.408,-0.643) -- (0.412,-0.601) -- (0.412,-0.558) -- (0.41,-0.516) -- (0.405,-0.475) -- (0.398,-0.435) -- (0.39,-0.398) -- (0.381,-0.362) -- (0.371,-0.329) -- (0.362,-0.299) -- (0.353,-0.271) -- (0.344,-0.246) -- (0.336,-0.223) -- (0.329,-0.202) -- (0.323,-0.183) -- (0.318,-0.166) -- (0.313,-0.149) -- (0.309,-0.134) -- (0.305,-0.12) -- (0.302,-0.107) -- (0.299,-0.094) -- (0.296,-0.082) -- (0.294,-0.071) -- (0.293,-0.06) -- (0.291,-0.049) -- (0.29,-0.038) -- (0.289,-0.028) -- (0.289,-0.018) -- (0.288,-0.008) -- cycle;
\draw[lkblue, line width=1.2pt, -{Stealth[length=2.2mm,width=1.6mm]}] (0.388,0.388) -- (0.394,0.416);
\node[lklab, anchor=south] at (0,1.12) {$\eta > 0$: $A$ long};
\node[lklab, anchor=north] at (0,-1.12) {$M(\bs\rho^+) \cong S^1$};
\end{scope}
\begin{scope}[shift={(4.6,0)}, scale=1.55]
\draw[lkgray!70, line width=0.45pt, dash pattern=on 2pt off 1.5pt, fill=lkplane, fill opacity=0.5] (-0.42,-0.42) rectangle (0.42,0.42);
\draw[lkgray, line width=1.2pt] (0,0) -- (0.123,0.127) -- (0.172,0.183) -- (0.207,0.227) -- (0.234,0.266) -- (0.257,0.301) -- (0.276,0.334) -- (0.292,0.365) -- (0.306,0.395) -- (0.317,0.423) -- (0.327,0.45) -- (0.335,0.477) -- (0.341,0.503) -- (0.346,0.528) -- (0.35,0.552) -- (0.352,0.575) -- (0.353,0.598) -- (0.353,0.621) -- (0.353,0.642) -- (0.351,0.664) -- (0.348,0.684) -- (0.344,0.704) -- (0.34,0.723) -- (0.334,0.742) -- (0.328,0.76) -- (0.321,0.778) -- (0.314,0.795) -- (0.306,0.811) -- (0.297,0.827) -- (0.287,0.842) -- (0.277,0.856) -- (0.267,0.87) -- (0.255,0.883) -- (0.244,0.896) -- (0.232,0.908) -- (0.219,0.919) -- (0.206,0.929) -- (0.193,0.939) -- (0.179,0.948) -- (0.165,0.956) -- (0.151,0.964) -- (0.137,0.971) -- (0.122,0.977) -- (0.107,0.982) -- (0.092,0.987) -- (0.076,0.991) -- (0.061,0.994) -- (0.045,0.997) -- (0.029,0.999) -- (0.014,1) -- (-0.002,1) -- (-0.018,1) -- (-0.033,0.998) -- (-0.049,0.996) -- (-0.065,0.994) -- (-0.08,0.99) -- (-0.095,0.986) -- (-0.111,0.981) -- (-0.126,0.976) -- (-0.14,0.969) -- (-0.155,0.962) -- (-0.169,0.954) -- (-0.183,0.946) -- (-0.196,0.937) -- (-0.21,0.927) -- (-0.222,0.916) -- (-0.235,0.905) -- (-0.247,0.893) -- (-0.258,0.88) -- (-0.269,0.867) -- (-0.28,0.853) -- (-0.29,0.838) -- (-0.299,0.823) -- (-0.308,0.807) -- (-0.316,0.791) -- (-0.323,0.774) -- (-0.33,0.756) -- (-0.336,0.738) -- (-0.341,0.719) -- (-0.345,0.699) -- (-0.349,0.679) -- (-0.351,0.658) -- (-0.353,0.637) -- (-0.354,0.615) -- (-0.353,0.593) -- (-0.352,0.57) -- (-0.349,0.546) -- (-0.345,0.521) -- (-0.34,0.496) -- (-0.333,0.47) -- (-0.325,0.444) -- (-0.315,0.416) -- (-0.303,0.387) -- (-0.289,0.357) -- (-0.272,0.326) -- (-0.252,0.293) -- (-0.228,0.257) -- (-0.199,0.217) -- (-0.161,0.17) -- (-0.107,0.11);
\draw[lkgray, line width=1.2pt] (0,0) -- (-0.123,-0.127) -- (-0.172,-0.183) -- (-0.207,-0.227) -- (-0.234,-0.266) -- (-0.257,-0.301) -- (-0.276,-0.334) -- (-0.292,-0.365) -- (-0.306,-0.395) -- (-0.317,-0.423) -- (-0.327,-0.45) -- (-0.335,-0.477) -- (-0.341,-0.503) -- (-0.346,-0.528) -- (-0.35,-0.552) -- (-0.352,-0.575) -- (-0.353,-0.598) -- (-0.353,-0.621) -- (-0.353,-0.642) -- (-0.351,-0.664) -- (-0.348,-0.684) -- (-0.344,-0.704) -- (-0.34,-0.723) -- (-0.334,-0.742) -- (-0.328,-0.76) -- (-0.321,-0.778) -- (-0.314,-0.795) -- (-0.306,-0.811) -- (-0.297,-0.827) -- (-0.287,-0.842) -- (-0.277,-0.856) -- (-0.267,-0.87) -- (-0.255,-0.883) -- (-0.244,-0.896) -- (-0.232,-0.908) -- (-0.219,-0.919) -- (-0.206,-0.929) -- (-0.193,-0.939) -- (-0.179,-0.948) -- (-0.165,-0.956) -- (-0.151,-0.964) -- (-0.137,-0.971) -- (-0.122,-0.977) -- (-0.107,-0.982) -- (-0.092,-0.987) -- (-0.076,-0.991) -- (-0.061,-0.994) -- (-0.045,-0.997) -- (-0.029,-0.999) -- (-0.014,-1) -- (0.002,-1) -- (0.018,-1) -- (0.033,-0.998) -- (0.049,-0.996) -- (0.065,-0.994) -- (0.08,-0.99) -- (0.095,-0.986) -- (0.111,-0.981) -- (0.126,-0.976) -- (0.14,-0.969) -- (0.155,-0.962) -- (0.169,-0.954) -- (0.183,-0.946) -- (0.196,-0.937) -- (0.21,-0.927) -- (0.222,-0.916) -- (0.235,-0.905) -- (0.247,-0.893) -- (0.258,-0.88) -- (0.269,-0.867) -- (0.28,-0.853) -- (0.29,-0.838) -- (0.299,-0.823) -- (0.308,-0.807) -- (0.316,-0.791) -- (0.323,-0.774) -- (0.33,-0.756) -- (0.336,-0.738) -- (0.341,-0.719) -- (0.345,-0.699) -- (0.349,-0.679) -- (0.351,-0.658) -- (0.353,-0.637) -- (0.354,-0.615) -- (0.353,-0.593) -- (0.352,-0.57) -- (0.349,-0.546) -- (0.345,-0.521) -- (0.34,-0.496) -- (0.333,-0.47) -- (0.325,-0.444) -- (0.315,-0.416) -- (0.303,-0.387) -- (0.289,-0.357) -- (0.272,-0.326) -- (0.252,-0.293) -- (0.228,-0.257) -- (0.199,-0.217) -- (0.161,-0.17) -- (0.107,-0.11);
\fill[lkverm] (0,0) circle (1.6pt);
\node[lklab, anchor=south] at (0,1.12) {$\eta = 0$: on the wall};
\node[lklab, anchor=north] at (0,-1.12) {collinear polygon};
\end{scope}
\begin{scope}[shift={(9.2,0)}, scale=1.55]
\draw[lkgray!70, line width=0.45pt, dash pattern=on 2pt off 1.5pt, fill=lkplane, fill opacity=0.5] (-0.42,-0.42) rectangle (0.42,0.42);
\draw[lkverm, line width=1.2pt] (0.245,0.49) -- (0.269,0.55) -- (0.276,0.578) -- (0.279,0.6) -- (0.282,0.62) -- (0.283,0.638) -- (0.283,0.654) -- (0.282,0.67) -- (0.281,0.685) -- (0.279,0.699) -- (0.277,0.712) -- (0.274,0.725) -- (0.271,0.737) -- (0.267,0.748) -- (0.263,0.76) -- (0.259,0.771) -- (0.254,0.781) -- (0.25,0.791) -- (0.244,0.801) -- (0.239,0.81) -- (0.234,0.819) -- (0.228,0.828) -- (0.222,0.836) -- (0.215,0.844) -- (0.209,0.852) -- (0.202,0.859) -- (0.196,0.866) -- (0.189,0.873) -- (0.181,0.88) -- (0.174,0.886) -- (0.167,0.892) -- (0.159,0.897) -- (0.151,0.903) -- (0.144,0.908) -- (0.136,0.912) -- (0.128,0.917) -- (0.119,0.921) -- (0.111,0.925) -- (0.103,0.928) -- (0.095,0.932) -- (0.086,0.935) -- (0.078,0.937) -- (0.069,0.94) -- (0.06,0.942) -- (0.052,0.944) -- (0.043,0.945) -- (0.034,0.947) -- (0.025,0.947) -- (0.017,0.948) -- (0.008,0.949) -- (-0.001,0.949) -- (-0.01,0.949) -- (-0.019,0.948) -- (-0.028,0.947) -- (-0.036,0.946) -- (-0.045,0.945) -- (-0.054,0.943) -- (-0.062,0.941) -- (-0.071,0.939) -- (-0.08,0.937) -- (-0.088,0.934) -- (-0.097,0.931) -- (-0.105,0.928) -- (-0.113,0.924) -- (-0.122,0.92) -- (-0.13,0.916) -- (-0.138,0.911) -- (-0.146,0.907) -- (-0.153,0.901) -- (-0.161,0.896) -- (-0.169,0.89) -- (-0.176,0.884) -- (-0.183,0.878) -- (-0.19,0.872) -- (-0.197,0.865) -- (-0.204,0.858) -- (-0.211,0.85) -- (-0.217,0.842) -- (-0.223,0.834) -- (-0.229,0.826) -- (-0.235,0.817) -- (-0.241,0.808) -- (-0.246,0.798) -- (-0.251,0.789) -- (-0.256,0.778) -- (-0.26,0.768) -- (-0.264,0.757) -- (-0.268,0.746) -- (-0.272,0.734) -- (-0.275,0.721) -- (-0.277,0.709) -- (-0.28,0.695) -- (-0.281,0.681) -- (-0.282,0.666) -- (-0.283,0.65) -- (-0.283,0.634) -- (-0.281,0.615) -- (-0.279,0.595) -- (-0.274,0.571) -- (-0.266,0.541) -- (-0.245,0.49) -- (-0.215,0.441) -- (-0.202,0.423) -- (-0.191,0.411) -- (-0.182,0.401) -- (-0.174,0.393) -- (-0.167,0.386) -- (-0.16,0.38) -- (-0.154,0.375) -- (-0.148,0.37) -- (-0.142,0.366) -- (-0.137,0.362) -- (-0.132,0.359) -- (-0.127,0.356) -- (-0.122,0.353) -- (-0.118,0.35) -- (-0.113,0.347) -- (-0.109,0.345) -- (-0.105,0.343) -- (-0.101,0.341) -- (-0.097,0.339) -- (-0.093,0.337) -- (-0.089,0.335) -- (-0.085,0.334) -- (-0.081,0.332) -- (-0.078,0.331) -- (-0.074,0.329) -- (-0.071,0.328) -- (-0.067,0.327) -- (-0.064,0.326) -- (-0.061,0.325) -- (-0.057,0.324) -- (-0.054,0.323) -- (-0.051,0.322) -- (-0.048,0.322) -- (-0.045,0.321) -- (-0.042,0.32) -- (-0.038,0.32) -- (-0.035,0.319) -- (-0.032,0.319) -- (-0.029,0.318) -- (-0.026,0.318) -- (-0.023,0.318) -- (-0.02,0.317) -- (-0.017,0.317) -- (-0.014,0.317) -- (-0.011,0.317) -- (-0.008,0.316) -- (-0.006,0.316) -- (-0.003,0.316) -- (0,0.316) -- (0.003,0.316) -- (0.006,0.316) -- (0.009,0.316) -- (0.012,0.317) -- (0.015,0.317) -- (0.018,0.317) -- (0.021,0.317) -- (0.024,0.318) -- (0.027,0.318) -- (0.03,0.318) -- (0.033,0.319) -- (0.036,0.319) -- (0.039,0.32) -- (0.042,0.32) -- (0.045,0.321) -- (0.049,0.322) -- (0.052,0.323) -- (0.055,0.323) -- (0.058,0.324) -- (0.062,0.325) -- (0.065,0.326) -- (0.068,0.327) -- (0.072,0.329) -- (0.075,0.33) -- (0.079,0.331) -- (0.082,0.332) -- (0.086,0.334) -- (0.09,0.336) -- (0.094,0.337) -- (0.098,0.339) -- (0.102,0.341) -- (0.106,0.343) -- (0.11,0.345) -- (0.114,0.348) -- (0.119,0.35) -- (0.123,0.353) -- (0.128,0.356) -- (0.133,0.36) -- (0.138,0.363) -- (0.144,0.367) -- (0.149,0.372) -- (0.155,0.376) -- (0.162,0.382) -- (0.169,0.388) -- (0.176,0.395) -- (0.184,0.403) -- (0.194,0.414) -- (0.205,0.427) -- (0.219,0.447) -- cycle;
\draw[lkverm, line width=1.2pt] (-0.245,-0.49) -- (-0.269,-0.55) -- (-0.276,-0.578) -- (-0.279,-0.6) -- (-0.282,-0.62) -- (-0.283,-0.638) -- (-0.283,-0.654) -- (-0.282,-0.67) -- (-0.281,-0.685) -- (-0.279,-0.699) -- (-0.277,-0.712) -- (-0.274,-0.725) -- (-0.271,-0.737) -- (-0.267,-0.748) -- (-0.263,-0.76) -- (-0.259,-0.771) -- (-0.254,-0.781) -- (-0.25,-0.791) -- (-0.244,-0.801) -- (-0.239,-0.81) -- (-0.234,-0.819) -- (-0.228,-0.828) -- (-0.222,-0.836) -- (-0.215,-0.844) -- (-0.209,-0.852) -- (-0.202,-0.859) -- (-0.196,-0.866) -- (-0.189,-0.873) -- (-0.181,-0.88) -- (-0.174,-0.886) -- (-0.167,-0.892) -- (-0.159,-0.897) -- (-0.151,-0.903) -- (-0.144,-0.908) -- (-0.136,-0.912) -- (-0.128,-0.917) -- (-0.119,-0.921) -- (-0.111,-0.925) -- (-0.103,-0.928) -- (-0.095,-0.932) -- (-0.086,-0.935) -- (-0.078,-0.937) -- (-0.069,-0.94) -- (-0.06,-0.942) -- (-0.052,-0.944) -- (-0.043,-0.945) -- (-0.034,-0.947) -- (-0.025,-0.947) -- (-0.017,-0.948) -- (-0.008,-0.949) -- (0.001,-0.949) -- (0.01,-0.949) -- (0.019,-0.948) -- (0.028,-0.947) -- (0.036,-0.946) -- (0.045,-0.945) -- (0.054,-0.943) -- (0.062,-0.941) -- (0.071,-0.939) -- (0.08,-0.937) -- (0.088,-0.934) -- (0.097,-0.931) -- (0.105,-0.928) -- (0.113,-0.924) -- (0.122,-0.92) -- (0.13,-0.916) -- (0.138,-0.911) -- (0.146,-0.907) -- (0.153,-0.901) -- (0.161,-0.896) -- (0.169,-0.89) -- (0.176,-0.884) -- (0.183,-0.878) -- (0.19,-0.872) -- (0.197,-0.865) -- (0.204,-0.858) -- (0.211,-0.85) -- (0.217,-0.842) -- (0.223,-0.834) -- (0.229,-0.826) -- (0.235,-0.817) -- (0.241,-0.808) -- (0.246,-0.798) -- (0.251,-0.789) -- (0.256,-0.778) -- (0.26,-0.768) -- (0.264,-0.757) -- (0.268,-0.746) -- (0.272,-0.734) -- (0.275,-0.721) -- (0.277,-0.709) -- (0.28,-0.695) -- (0.281,-0.681) -- (0.282,-0.666) -- (0.283,-0.65) -- (0.283,-0.634) -- (0.281,-0.615) -- (0.279,-0.595) -- (0.274,-0.571) -- (0.266,-0.541) -- (0.245,-0.49) -- (0.215,-0.441) -- (0.202,-0.423) -- (0.191,-0.411) -- (0.182,-0.401) -- (0.174,-0.393) -- (0.167,-0.386) -- (0.16,-0.38) -- (0.154,-0.375) -- (0.148,-0.37) -- (0.142,-0.366) -- (0.137,-0.362) -- (0.132,-0.359) -- (0.127,-0.356) -- (0.122,-0.353) -- (0.118,-0.35) -- (0.113,-0.347) -- (0.109,-0.345) -- (0.105,-0.343) -- (0.101,-0.341) -- (0.097,-0.339) -- (0.093,-0.337) -- (0.089,-0.335) -- (0.085,-0.334) -- (0.081,-0.332) -- (0.078,-0.331) -- (0.074,-0.329) -- (0.071,-0.328) -- (0.067,-0.327) -- (0.064,-0.326) -- (0.061,-0.325) -- (0.057,-0.324) -- (0.054,-0.323) -- (0.051,-0.322) -- (0.048,-0.322) -- (0.045,-0.321) -- (0.042,-0.32) -- (0.038,-0.32) -- (0.035,-0.319) -- (0.032,-0.319) -- (0.029,-0.318) -- (0.026,-0.318) -- (0.023,-0.318) -- (0.02,-0.317) -- (0.017,-0.317) -- (0.014,-0.317) -- (0.011,-0.317) -- (0.008,-0.316) -- (0.006,-0.316) -- (0.003,-0.316) -- (0,-0.316) -- (-0.003,-0.316) -- (-0.006,-0.316) -- (-0.009,-0.316) -- (-0.012,-0.317) -- (-0.015,-0.317) -- (-0.018,-0.317) -- (-0.021,-0.317) -- (-0.024,-0.318) -- (-0.027,-0.318) -- (-0.03,-0.318) -- (-0.033,-0.319) -- (-0.036,-0.319) -- (-0.039,-0.32) -- (-0.042,-0.32) -- (-0.045,-0.321) -- (-0.049,-0.322) -- (-0.052,-0.323) -- (-0.055,-0.323) -- (-0.058,-0.324) -- (-0.062,-0.325) -- (-0.065,-0.326) -- (-0.068,-0.327) -- (-0.072,-0.329) -- (-0.075,-0.33) -- (-0.079,-0.331) -- (-0.082,-0.332) -- (-0.086,-0.334) -- (-0.09,-0.336) -- (-0.094,-0.337) -- (-0.098,-0.339) -- (-0.102,-0.341) -- (-0.106,-0.343) -- (-0.11,-0.345) -- (-0.114,-0.348) -- (-0.119,-0.35) -- (-0.123,-0.353) -- (-0.128,-0.356) -- (-0.133,-0.36) -- (-0.138,-0.363) -- (-0.144,-0.367) -- (-0.149,-0.372) -- (-0.155,-0.376) -- (-0.162,-0.382) -- (-0.169,-0.388) -- (-0.176,-0.395) -- (-0.184,-0.403) -- (-0.194,-0.414) -- (-0.205,-0.427) -- (-0.219,-0.447) -- cycle;
\draw[lkverm, line width=1.2pt, -{Stealth[length=2.2mm,width=1.6mm]}] (0.202,0.859) -- (0.197,0.865);
\draw[lkverm, line width=1.2pt, -{Stealth[length=2.2mm,width=1.6mm]}] (-0.202,-0.859) -- (-0.197,-0.865);
\node[lklab, anchor=south] at (0,1.12) {$\eta < 0$: $A$ short};
\node[lklab, anchor=north] at (0,-1.12) {$M(\bs\rho^-) \cong S^1 \sqcup S^1$};
\end{scope}
\draw[lkthin, lkgray] (3.949,-0.899) -- (5.344,-0.899) node[lklab, lkgray, right] {$\R^{|A|-1}$};
\draw[lkthin, lkgray] (3.701,-0.651) -- (3.701,0.775) node[lklab, lkgray, above] {$\R^{|B|-1}$};
\draw[lkgray, line width=0.6pt, -{Stealth[length=1.8mm]}] (1.95,0) -- (2.65,0);
\draw[lkgray, line width=0.6pt, -{Stealth[length=1.8mm]}] (6.55,0) -- (7.25,0);
\end{tikzpicture}
  \caption{The surgery at a wall (Theorem~\ref{thm:wall}), drawn schematically for
    quadrilaterals with $A = \{a, d\}$ and $B = \{b, c\}$, so that
    $\eta = a + d - b - c$.  Near the collinear polygon (shaded box), $M$ is
    the level set $\{Q = 2\eta\}$ of a quadratic form of signature
    $(|A| - 1, |B| - 1)$: for $\eta > 0$ it meets the box in
    $S^{|A|-2} \times D^{|B|-1}$, here two arcs; at $\eta = 0$ the arcs meet at
    the collinear polygon; for $\eta < 0$ they are replaced by
    $D^{|A|-1} \times S^{|B|-2}$.  Outside the box nothing changes, and one
    circle becomes two: the Grashof transition of Theorem~\ref{thm:quad}.}
  \label{fig:wall}
\end{figure}

For $|A| = 1$ the surgery is the birth of a sphere $S^{m-3}$: when one edge
stops being longer than all the others combined, $M$ changes from $\emptyset$
to a small sphere.  The diffeomorphism type of $M(\bs\rho)$ is constant on the
chambers cut out by the walls.  Figure~\ref{fig:wall} shows the surgery for
quadrilaterals.

\subsection{Small-Dimensional Cases: Explicit Topology}

\begin{center}
\renewcommand{\arraystretch}{1.4}
\begin{tabular}{c c c p{8.3cm}}
  \toprule
  $n$ & $m = n-1$ & $\dim M(\bs\rho)$ & Topology for generic $\bs\rho$ \\
  \midrule
  3 & 2 & $-1$ & $\emptyset$ (a point on the wall $\rho_1 = \rho_2$) \\
  4 & 3 & 0 & two points (triangle and its mirror image), or $\emptyset$ \\
  5 & 4 & 1 & $S^1$, $S^1 \sqcup S^1$ or $\emptyset$
    (Theorem~\ref{thm:quad}) \\
  6 & 5 & 2 & closed orientable surface of genus $\leq 4$, $T^2 \sqcup T^2$,
    or $\emptyset$ (Theorem~\ref{thm:pentagon}) \\
  7 & 6 & 3 & closed orientable $3$-manifold, $T^3 \sqcup T^3$, or
    $\emptyset$ \\
  \bottomrule
\end{tabular}
\end{center}

For every generic $\bs\rho$, $M(\bs\rho)$ is disconnected exactly when, with
the $\rho_k$ sorted increasingly, the set $\{m-2, m-1\}$ is long and $\{m\}$
is short; it is then $T^{m-3} \sqcup T^{m-3}$
\cite[Thm.~1]{KM95}, \cite{FS07}.  The nonempty spaces are orientable: by
\cite{FS07}, $H_{m-3}(M(\bs\rho);\Z)$ is free of rank equal to the number of
components.  (Planar polygon spaces have dimension $m-3$, which is odd for
even $m$; the polygon spaces with a natural symplectic structure are the
spatial ones, of dimension $2(m-3)$ \cite{KM96}.)

\subsubsection{\texorpdfstring{$n = 3$: Two-Edge Closed Linkages}{n = 3: Two-Edge Closed Linkages}}

The closure condition $\delta_1 + \delta_2 = 0$ forces $\delta_2 = -\delta_1$
and $\rho_2 = \rho_1$.  So $\calC^{\mathrm{cl}}(\rho_1, \rho_2) \neq \emptyset$
only on the wall $\rho_1 = \rho_2 =: \rho$, where
$\calC^{\mathrm{cl}}(\rho,\rho) = \{(\delta,-\delta) : \abs{\delta}=\rho\}
\cong S^1_\rho$ and $M(\rho,\rho)$ is a single point.

\subsubsection{\texorpdfstring{$n = 4$: Three-Edge Closed Linkages (Triangle Space)}{n = 4: Three-Edge Closed Linkages (Triangle Space)}}

With $m = 3$, the closure $\delta_1 + \delta_2 + \delta_3 = 0$ is generic iff
no triangle equality $\rho_k = \rho_j + \rho_l$ holds.

\begin{proposition}
  If $(\rho_1,\rho_2,\rho_3)$ satisfies the strict triangle inequalities,
  $M(\rho_1,\rho_2,\rho_3)$ consists of exactly two points, the two
  orientations of the triangle; if one $\rho_k$ exceeds the sum of the other
  two, it is empty.
\end{proposition}
\begin{proof}
  Fix the gauge $\delta_1 \in \R_{>0}$.  The constraint
  $\abs{\delta_1 + \delta_2} = \rho_3$ determines the angle between
  $\delta_1$ and $\delta_2$ up to sign by the law of cosines, giving two
  distinct solutions, mirror images of each other, when the strict triangle
  inequalities hold and none otherwise.
\end{proof}

At a wall $\rho_k = \rho_j + \rho_l$ the two triangles merge into a collinear
configuration.

\subsubsection{\texorpdfstring{$n = 5$: Four-Edge Closed Linkages (Quadrilateral Space)}{n = 5: Four-Edge Closed Linkages (Quadrilateral Space)}}

\begin{figure}[tbp]
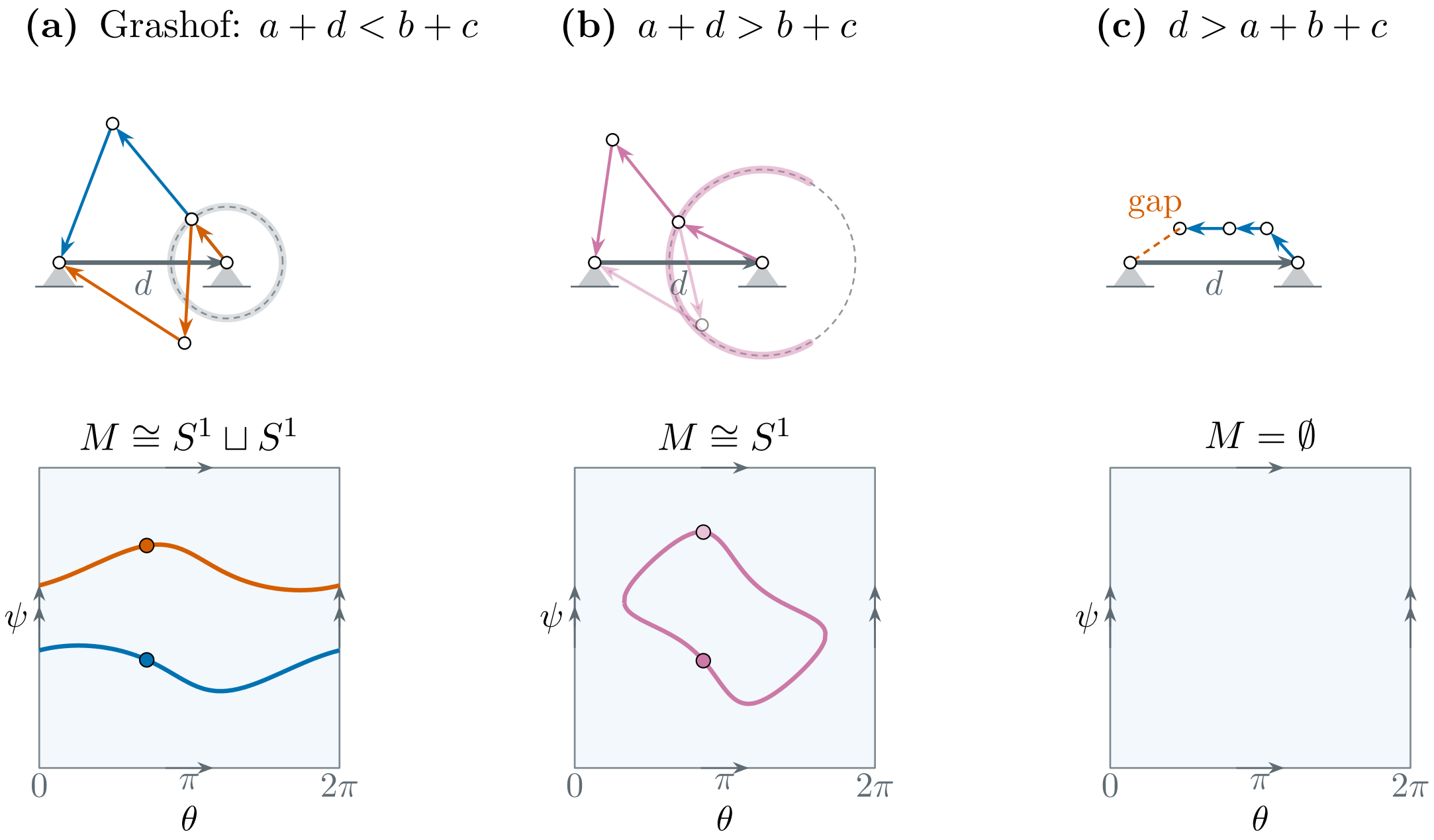

  \centering

  \caption{Quadrilateral spaces (Theorem~\ref{thm:quad}), with the edges ordered
    $(d, a, b, c)$ as in its proof.  The longest edge $\delta_1 = d$ is fixed
    (gray), $\delta_2 = ae^{i\theta}$ is the crank, and below each mechanism
    $M$ is drawn as the curve $\abs{d + ae^{i\theta} + be^{i\psi}} = c$ on the
    torus of angles $(\theta, \psi)$, $\psi = \arg\delta_3$ (opposite sides of
    each square are identified); dots mark the configurations drawn above.
    (a) $(a, b, c, d) = (0.9, 2.0, 2.4, 2.7)$: the crank turns fully, and the
    two assembly modes (blue, vermilion) are the two components.  (b)
    $(1.5, 1.7, 2.0, 2.7)$, where also $d < a + b + c$: the crank is confined to the shaded arc around
    $\theta = \pi$, and the two modes are the two sheets of a single circle,
    meeting where $\delta_3$ and $\delta_4$ are parallel.  (c)
    $(0.5, 0.6, 0.8, 2.7)$: the other three edges cannot span the longest
    one.}
  \label{fig:quad}
\end{figure}

\begin{theorem}
  \label{thm:quad}
  Let $(\rho_1, \ldots, \rho_4)$ be generic, with sorted values
  $a \leq b \leq c \leq d$.  Then
  \[
    M(\rho_1,\rho_2,\rho_3,\rho_4) \;\cong\;
    \begin{cases}
      S^1 \sqcup S^1 & \text{if } a + d < b + c,\\
      S^1 & \text{if } a + d > b + c \text{ and } d < a + b + c,\\
      \emptyset & \text{if } d > a + b + c.
    \end{cases}
  \]
  The first case, $a + d < b + c$, is the Grashof condition for four-bar
  linkages (Figure~\ref{fig:quad}).
\end{theorem}
\begin{proof}
  Permuting the edges is a diffeomorphism of $M$, so we may order them as
  $(d, a, b, c)$.  Fix the gauge $\delta_1 = d > 0$ and let
  $\theta = \arg\delta_2 \in S^1$.  The remaining edges must close the
  triangle $\delta_3 + \delta_4 = w(\theta) := -(d + ae^{i\theta})$ with
  $\abs{\delta_3} = b$, $\abs{\delta_4} = c$, which has two solutions (mirror
  images in the line through $w$) when $c - b < \abs{w} < b + c$, one when
  equality holds, and none otherwise.  Hence $M$ is a double cover of
  $\Theta = \{\theta : c - b \leq \abs{w(\theta)} \leq b + c\}$ whose two
  sheets meet exactly over $\partial\Theta$.  Now
  $\abs{w(\theta)}^2 = d^2 + a^2 + 2ad\cos\theta$ ranges over
  $[d-a, d+a]$, and $d - a > c - b$ for generic $\bs\rho$ (equality forces
  $a = b$ and $c = d$, and then $a + d = b + c$ is a wall).  So the lower
  constraint never binds, and:
  if $d + a < b + c$, then $\Theta = S^1$ and the two sheets never meet,
  giving $S^1 \sqcup S^1$;
  if $d - a < b + c < d + a$, then $\Theta$ is a closed arc around
  $\theta = \pi$, over which the sheets form one circle;
  if $d - a > b + c$, then $\Theta = \emptyset$.  Finally
  $d - a < b + c$ is the condition $d < a + b + c$.
\end{proof}

\begin{remark}
  In the one-circle case the angle $\theta = \arg\delta_2$ of the edge
  adjacent to the longest one sweeps an arc twice as $M$ is traversed once;
  in the two-circle case each component projects diffeomorphically onto the
  full circle of $\theta$ (the shortest edge rotates fully), and the two
  components are the two assembly modes of the four-bar mechanism.
\end{remark}

\subsubsection{\texorpdfstring{$n = 6$: Five-Edge Closed Linkages (Pentagon Space)}{n = 6: Five-Edge Closed Linkages (Pentagon Space)}}

\begin{lemma}
  \label{lem:short-sum}
  Let $m$ be odd, $\bs\rho$ generic and $i \in \{1, \ldots, m\}$.  Then
  \[
    \sum_{S \text{ short}}(-1)^{|S|}
    \;=\; 2\sum_{S \text{ short},\; i \in S}(-1)^{|S|}.
  \]
\end{lemma}
\begin{proof}
  Write $U$ and $W$ for the left sum and for the sum on the right without the
  factor $2$.  Genericity means that for every $S$ exactly one of $S$ and its
  complement $S^c$ is short, and subsets of short sets are short.  Pairing
  each short $S \ni i$ with the short set $S \setminus \{i\}$ cancels terms,
  so $U = \sum_{S \in \mathcal U}(-1)^{|S|}$ with
  $\mathcal U = \{S \not\ni i : S \text{ short},\ S \cup \{i\} \text{ long}\}$.
  Taking complements, and using $(-1)^{|S^c|} = -(-1)^{|S|}$ for odd $m$,
  \[
    U = -\!\!\sum_{\substack{T \ni i,\ T \text{ long}\\ T\setminus\{i\} \text{ short}}}\!\!(-1)^{|T|}.
  \]
  Since $\sum_{T \ni i}(-1)^{|T|} = 0$, the long sets containing $i$
  contribute $-W$ in total.  Those with $T \setminus \{i\}$ long contribute
  $\sum_{R \not\ni i \text{ long}}(-1)^{|R|+1}$, which equals $W$ after
  passing to complements once more.  Hence the sum in the display equals
  $-W - W = -2W$, and $U = 2W$.
\end{proof}

\begin{theorem}[Pentagon surface]
  \label{thm:pentagon}
  For generic $\bs\rho$ with $m = 5$ edges, $M(\bs\rho)$ is a closed
  orientable surface (possibly empty or disconnected), and
  \[
    \chi\bigl(M(\bs\rho)\bigr)
    \;=\; -\sum_{S \text{ short}}(-1)^{|S|}.
  \]
  The same formula holds for every odd $m$, while $\chi(M(\bs\rho)) = 0$ for
  even $m$.  At a simple wall $\chi$ changes by
  $\chi(S^{|B|-2}) - \chi(S^{|A|-2}) \in \{0, \pm 2\}$
  (Theorem~\ref{thm:wall}); for $m = 5$ this is a change of genus by one when
  $M$ stays connected, and otherwise the birth or death of a sphere, or the
  splitting of $M$ into two tori.
\end{theorem}
\begin{proof}
  By Farber--Sch\"utz \cite[Thm.~1]{FS07}, for generic $\bs\rho$ the group
  $H_k(M(\bs\rho);\Z)$ is free of rank $a_k + a_{m-3-k}$, where $a_k$ counts
  the short sets of cardinality $k+1$ containing a fixed longest edge $i$.
  For odd $m$, $m - 3$ is even and
  $\chi = \sum_k(-1)^k(a_k + a_{m-3-k}) = 2\sum_k(-1)^k a_k
  = -2\sum_{S \text{ short},\, i \in S}(-1)^{|S|}$, which is
  $-\sum_{S \text{ short}}(-1)^{|S|}$ by Lemma~\ref{lem:short-sum}.  For even
  $m$, $M$ is a closed odd-dimensional manifold.  Orientability was noted
  above.
\end{proof}

\begin{example}
  For $\rho = (1,1,1,1,1)$ the short sets are those with at most two
  elements, so $\sum_{S \text{ short}}(-1)^{|S|} = 1 - 5 + 10 = 6$ and
  $\chi(M) = -6$: the moduli space of equilateral planar pentagons is a closed
  orientable surface of genus $4$ \cite{KM95, FS07}.
\end{example}

\subsection{Winding Numbers Versus the Moduli Space}

The winding number $V$ of \S\ref{sec:winding} lives on the pointed polygon
space $\calP(\bs\rho) \cong \C \times \calC^{\mathrm{cl}}(\bs\rho)$, not on
$M(\bs\rho)$.  For generic $\bs\rho$ the quotient
$\calP(\bs\rho)/U(1)$ has dimension $n - 2$ and is a bundle over $M(\bs\rho)$
with fiber $\C$, the position of the height axis relative to the shape
(Proposition~\ref{prop:V-fiber}).  The walls of $V$ in it are the
codimension-one loci where an edge meets the axis; for $m = 4$, for example,
they are surfaces in a $3$-dimensional space.  Two linkages with the same
point of $M(\bs\rho)$ can therefore have different winding numbers, and they
differ only by the position of the axis.  The integer invariant that does live
on $M(\bs\rho)$ is the rotation number $R$ of
Proposition~\ref{prop:rotation}.

\section{Spectral Content of Linkage Geometry}
\label{sec:spectral}

\subsection{Setup and the Two-Layer Structure}

Let $H \in \Mat_n(\C)$ be Hermitian with spectral decomposition
$H = \sum_j \lambda_j v_jv_j^*$, eigenvalues
$\lambda_1 < \lambda_2 < \cdots < \lambda_n$ real and distinct, and
eigenvectors $\{v_j\}$ orthonormal.  Inner products are conjugate-linear in
the first slot, $\ip{x}{y} = x^*y$.  The state evolves as
\[
  z(t) = e^{-iHt}z(0), \qquad z(0) = \sum_j c_j v_j,
  \qquad c_j = \ip{v_j}{z(0)}.
\]
The $k$-th difference of $z(t)$ is
\[
  \delta_k(t) = z_{k+1}(t) - z_k(t)
  = \sum_{j=1}^n A_{kj}\,e^{-i\lambda_j t},
  \qquad A_{kj} = c_j\,d_{kj},
  \quad d_{kj} = (v_j)_{k+1} - (v_j)_k,
\]
so $Dv_j = (d_{kj})_k$ is the \emph{difference profile} of $v_j$.  The
\emph{common mode} is $\zeta(t) = \frac1n\sum_k z_k(t) = \frac1n\one^Tz(t)$.

\medskip\noindent\textbf{Time averages.}
For a quasi-periodic $F$ we write
$\tavg{F(t)} = \lim_{T\to\infty}\frac1T\int_0^T F(t)\,dt$.  The only fact
needed is that $\frac1T\int_0^Te^{i\nu t}\,dt \to [\nu = 0]$, since
$\abs{(e^{i\nu T}-1)/(i\nu T)} \leq 2/(\abs{\nu}T)$ for $\nu \neq 0$; here
$[P]$ is $1$ if $P$ holds and $0$ otherwise.  For a finite sum
$F(t) = \sum_\nu F_\nu e^{-i\nu t}$, the \emph{Bohr coefficient}
$\tavg{F(t)e^{i\nu t}}$ returns $F_\nu$.

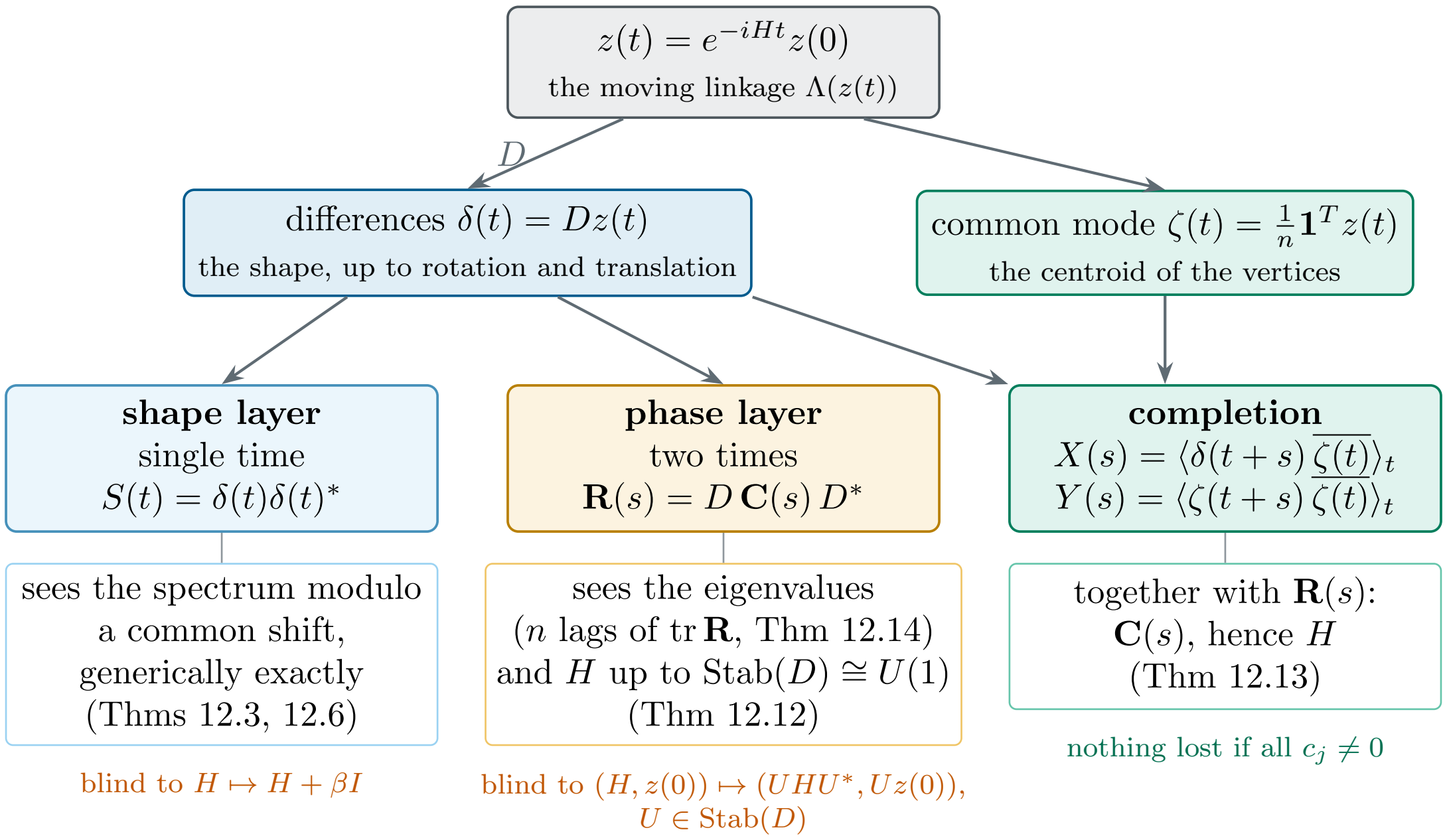
\begin{figure}[tbp]
  \centering
\begin{tikzpicture}[
  font=\footnotesize, line join=round,
  box/.style={rounded corners=3pt, draw=#1!80!black, fill=#1!12, line width=0.7pt, align=center, inner sep=4pt, minimum width=4.3cm},
  sees/.style={rounded corners=2pt, draw=#1!60, fill=white, line width=0.5pt, align=center, inner sep=3pt, minimum width=4.3cm, minimum height=1.45cm},
  flow/.style={-{Stealth[length=2.2mm,width=1.6mm]}, line width=0.8pt, lkgray},
  lost/.style={align=center, lkverm!90!black, font=\scriptsize}]
\node[box=lkgray] (z) at (0,0) {$z(t) = e^{-iHt}z(0)$\\[1pt] {\scriptsize the moving linkage $\Lambda(z(t))$}};
\node[box=lkblue] (d) at (-2.55,-1.8) {differences $\delta(t) = Dz(t)$\\[1pt] {\scriptsize the shape, up to rotation and translation}};
\node[box=lkgreen] (c) at (4.4,-1.8) {common mode $\zeta(t) = \tfrac1n\mathbf 1^{T}z(t)$\\[1pt] {\scriptsize the centroid of the vertices}};
\draw[flow] ([xshift=-1.0cm]z.south) -- node[left=1pt, lkgray] {$D$} (d.north);
\draw[flow] ([xshift=1.4cm]z.south) -- (c.north);
\node[box=lksky] (S) at (-5.0,-3.95) {\textbf{shape layer}\\ single time\\ $S(t) = \delta(t)\delta(t)^*$};
\node[box=lkorange] (R) at (0,-3.95) {\textbf{phase layer}\\ two times\\ $\mathbf R(s) = D\,\mathbf C(s)\,D^*$};
\node[box=lkgreen] (X) at (5.0,-3.95) {\textbf{completion}\\ $X(s) = \langle\delta(t+s)\,\overline{\zeta(t)}\rangle_t$\\ $Y(s) = \langle\zeta(t+s)\,\overline{\zeta(t)}\rangle_t$};
\draw[flow] ([xshift=-1.2cm]d.south) -- (S.north);
\draw[flow] ([xshift=0.9cm]d.south) -- (R.north);
\draw[flow] (d.south east) -- (X.north west);
\draw[flow] (c.south) -- ([xshift=-0.6cm]X.north);
\node[sees=lksky, anchor=north] (S1) at ([yshift=-0.3cm]S.south) {sees the spectrum modulo\\ a common shift,\\ generically exactly\\ (Thms~12.3, 12.6)};
\node[sees=lkorange, anchor=north] (R1) at ([yshift=-0.3cm]R.south) {sees the eigenvalues\\ ($n$ lags of $\operatorname{tr}\mathbf R$, Thm~12.14)\\ and $H$ up to $\operatorname{Stab}(D) \cong U(1)$\\ (Thm~12.12)};
\node[sees=lkgreen, anchor=north] (X1) at ([yshift=-0.3cm]X.south) {together with $\mathbf R(s)$:\\ $\mathbf C(s)$, hence $H$\\ (Thm~12.13)};
\draw[lkgray!70, line width=0.5pt] (S.south) -- (S1.north); \draw[lkgray!70, line width=0.5pt] (R.south) -- (R1.north); \draw[lkgray!70, line width=0.5pt] (X.south) -- (X1.north);
\node[lost, anchor=north] at ([yshift=-0.12cm]S1.south) {blind to $H \mapsto H + \beta I$};
\node[lost, anchor=north] at ([yshift=-0.12cm]R1.south) {blind to $(H, z(0)) \mapsto (UHU^*, Uz(0))$,\\ $U \in \operatorname{Stab}(D)$};
\node[lost, anchor=north, lkgreen!70!black] at ([yshift=-0.12cm]X1.south) {nothing lost if all $c_j \neq 0$};
\end{tikzpicture}
  \caption{What each layer of the data sees of $H$ (Section~\ref{sec:spectral}).
    The differences $\delta(t)$ carry the shape of the moving linkage and the
    common mode $\zeta(t)$ its position.  Single-time shape data see the
    spectrum only modulo a common shift; two-time correlations of the
    differences see the eigenvalues, and $H$ up to the circle $\Stab(D)$;
    the correlations with the common mode remove what is left.  Each
    statement holds under the hypotheses of the theorem cited.}
  \label{fig:layers}
\end{figure}

\medskip\noindent\textbf{The two layers.}
\begin{itemize}
  \item The \textbf{shape layer} consists of single-time data that are
    insensitive to rotation about the height axis, above all the shape
    invariants $(\ell_k, \theta_k, \tau_k)(t)$.  They are blind to the energy
    shift $H \mapsto H + \beta I$, so they see the spectrum at best modulo a
    common shift (Theorem~\ref{thm:shift}); generically the difference Gram
    matrix sees exactly that, and so do the Frenet data if $n \geq 4$
    (Theorem~\ref{thm:shape-recovery}).
  \item The \textbf{phase layer} consists of two-time correlations, above all
    the lagged cross-correlation $\mathbf R(s)$ of the differences
    (Definition~\ref{def:R}).  It is a sum of rank-one atoms at the
    eigenvalues themselves (Theorem~\ref{thm:Rtau}).  Differencing loses
    exactly the circle $\Stab(D)$ (Theorem~\ref{thm:stab}), and the
    correlations with the common mode restore completeness
    (Theorem~\ref{thm:completion}).
\end{itemize}
Figure~\ref{fig:layers} summarizes the section.

\subsection{The Eigenvector Case: Rigid Rotation}

\begin{theorem}[Rigid rotation]
  \label{thm:rigid}
  If $z(0) = v_j$ is a single eigenvector of $H$, then $\Lambda(z(t))$
  rotates rigidly about the height axis with constant angular velocity
  $-\lambda_j$, both in the complex orientation and in the right-hand
  convention about $+e_3$ (Remark~\ref{rem:orientation}).
  All shape invariants $(\ell_k, \theta_k, \tau_k)$ are constant in time.
\end{theorem}
\begin{proof}
  $z_k(t) = (v_j)_k e^{-i\lambda_j t}$, so the whole vertex sequence is
  multiplied by the common phase $e^{-i\lambda_j t}$, which by
  Proposition~\ref{prop:center} is a rigid rotation about the axis.
\end{proof}

\begin{corollary}[Eigenvalue readout: eigenvector case]
  \label{cor:readout}
  For any $k$ with $(v_j)_k \neq 0$,
  $\lambda_j = -\frac{d}{dt}\arg z_k(t)$.  The eigenvalue is the angular
  velocity of a vertex in its plane; no time-averaging is needed.
\end{corollary}

\subsection{The Shape Layer}

\begin{theorem}[Energy-shift invariance]
  \label{thm:shift}
  For every $\beta \in \R$,
  \[
    e^{-i(H+\beta I)t}z(0) \;=\; e^{-i\beta t}\,e^{-iHt}z(0).
  \]
  Consequently every single-time $U(1)$-invariant quantity, in particular
  $\ell_k(t)$, $\theta_k(t)$, $\tau_k(t)$, the radial profile and the Gram
  matrix $z(t)z(t)^*$, is the same for $H$ and $H + \beta I$, whereas the
  lagged correlations of Definition~\ref{def:R} satisfy
  $\mathbf R_{H+\beta I}(s) = e^{-i\beta s}\mathbf R_H(s)$.  Hence shape-layer
  data determine the spectrum at most modulo a common shift.
\end{theorem}
\begin{proof}
  $H$ and $\beta I$ commute.  At each time $t$ the two states differ by the
  phase $e^{-i\beta t}$, which no $U(1)$-invariant sees, while
  $\delta(t+s)\delta(t)^*$ acquires the factor
  $e^{-i\beta(t+s)}e^{i\beta t} = e^{-i\beta s}$.
\end{proof}

\begin{proposition}[Bilinear shape observables]
  \label{prop:bending-osc}
  The \emph{difference Gram matrix} $S(t) = \delta(t)\delta(t)^*$ has the
  expansion
  \[
    S(t) \;=\; \sum_{a,b} c_a\bar c_b\, e^{-i(\lambda_a-\lambda_b)t}\,(Dv_a)(Dv_b)^*,
  \]
  so each entry is a trigonometric polynomial with frequencies in
  $\{\lambda_a - \lambda_b\}$.  In particular, the numerator of the bending
  angle formula satisfies
  \[
    \Re\!\bigl(\overline{\delta_k(t)}\,\delta_{k+1}(t)\bigr)
    \;=\; \sum_{j,l}\Bigl[
      \Re(\overline{A_{kj}}A_{k+1,l})\cos((\lambda_j-\lambda_l)t)
      - \Im(\overline{A_{kj}}A_{k+1,l})\sin((\lambda_j-\lambda_l)t)
    \Bigr].
  \]
\end{proposition}
\begin{proof}
  $\delta(t) = \sum_a c_ae^{-i\lambda_at}Dv_a$.  For the second formula,
  expand
  \[
    \overline{\delta_k(t)}\,\delta_{k+1}(t) = \sum_{j,l}
    \overline{A_{kj}}A_{k+1,l}\,e^{i(\lambda_j - \lambda_l)t}
  \]
  and take the real part.
\end{proof}

\begin{figure}[tbp]
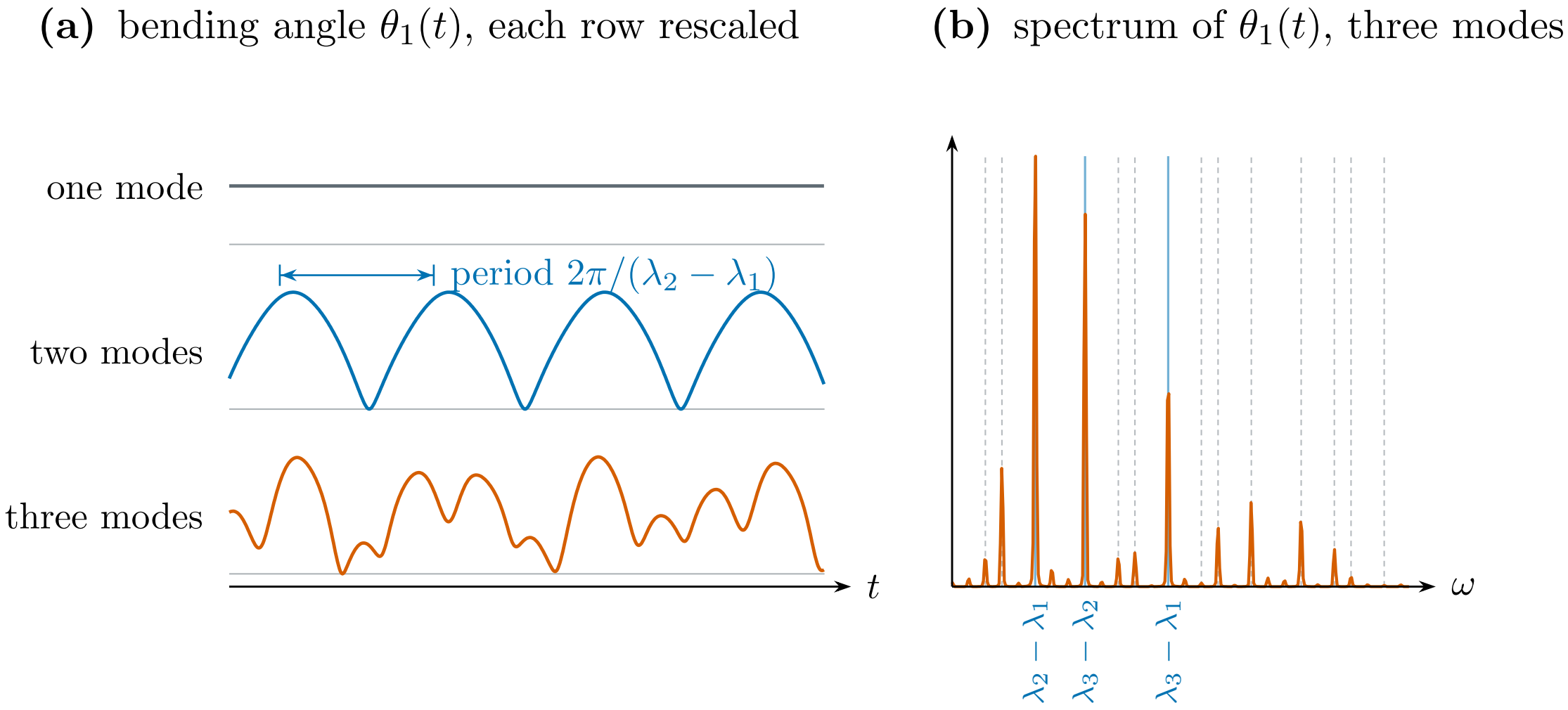

  \centering

  \caption{Shape dynamics for $n = 4$, spectrum $\{0.4, 1.4, 3.0, 4.1\}$.  (a)
    The bending angle $\theta_1(t)$ when $z(0)$ occupies one, two or three
    eigenmodes, each curve rescaled to its own range.  A single eigenvector
    rotates rigidly about the height axis (Theorem~\ref{thm:rigid}), so its
    shape is frozen; two modes make the shape oscillate with period
    $2\pi/(\lambda_2 - \lambda_1)$; three modes give a quasi-periodic signal.
    (b) Spectrum of the three-mode signal: peaks at the gaps
    $\lambda_a - \lambda_b$ (blue) and at combination frequencies (dashed)
    such as $2(\lambda_2 - \lambda_1)$, as
    Remark~\ref{rem:nonlinear} predicts; by Theorem~\ref{thm:shift} the
    picture would be identical for $H + \beta I$.}
  \label{fig:dynamics}
\end{figure}

\begin{remark}[Nonlinear shape observables]
  \label{rem:nonlinear}
  By Propositions~\ref{prop:bending} and~\ref{prop:torsion-delta}, the shape
  invariants are functions of the products
  $\overline{\delta_j}\delta_k = S_{kj}$: the lengths $\ell_k$ and the
  cosines $\cos\theta_k$ are smooth functions of $S$, the angles
  $\theta_k = \arccos(\cos\theta_k)$ are continuous (and smooth where
  $\theta_k > 0$), and $e^{i\tau_k}$ is smooth where
  $\theta_k, \theta_{k+1} > 0$.  Now
  $\delta(t) = \sum_jc_je^{i\varphi_j(t)}Dv_j$ along the linear flow
  $\varphi(t) = (-\lambda_1t, \ldots, -\lambda_nt)$ on $\T^n$, and $S$ is
  invariant under the diagonal circle.  A continuous function of $S$ is
  therefore a continuous function on $\T^n$, a uniform limit of
  trigonometric polynomials that may be averaged over the diagonal circle; so
  it is almost periodic in $t$, with Bohr spectrum in the additive group
  generated by the differences $\lambda_a - \lambda_b$.  This applies to
  $\ell_k$ and $\theta_k$, and to $e^{i\tau_k}$ when $\theta_k$ and
  $\theta_{k+1}$ stay bounded away from $0$; the principal-value angle
  $\tau_k$ itself can jump at its branch cut.  These observables are not
  trigonometric polynomials and typically contain combination frequencies,
  such as $2(\lambda_a - \lambda_b)$ or
  $(\lambda_a - \lambda_b) + (\lambda_c - \lambda_d)$, that are not
  themselves differences.  This is why the matrix $S(t)$, rather than any
  single scalar observable, is the natural carrier of the shape-layer
  spectrum (Figure~\ref{fig:dynamics}).
\end{remark}

\begin{theorem}[Shape data determine the spectrum modulo a shift]
  \label{thm:shape-recovery}
  Let $n \geq 3$ and assume
  (i) $c_a \neq 0$ for all $a$;
  (ii) the vectors $Dv_1, \ldots, Dv_n$ are pairwise linearly independent;
  (iii) the $n(n-1)$ numbers $\lambda_a - \lambda_b$ $(a \neq b)$ are pairwise
  distinct.
  Then the restriction of $t \mapsto S(t)$ to any open interval determines
  the spectrum modulo a common shift.  If $n \geq 4$ and $\Lambda(z(t))$ is
  non-planar with all $\theta_k(t) > 0$ on some open interval, the shape time
  series $(\ell_k(t), \theta_k(t), \tau_k(t))$ on that interval does the same.
  For $n = 3$ the shape determines $S(t)$ only up to complex conjugation, and
  the spectrum only up to shift and reflection $\lambda \mapsto -\lambda$.
\end{theorem}
\begin{proof}
  $S$ is a trigonometric polynomial, hence real-analytic, so its restriction
  to an interval determines it on $\R$ and thus its Bohr coefficients.  By
  Proposition~\ref{prop:bending-osc} and (iii), the coefficient at
  $\nu = \lambda_a - \lambda_b$ $(a \neq b)$ is the single term
  $c_a\bar c_b(Dv_a)(Dv_b)^*$, which by (i)--(ii) is nonzero, of rank one,
  with column space $\C\,Dv_a$; at every other $\nu \neq 0$ the coefficient
  vanishes.  So the nonzero frequencies with nonzero coefficient are exactly
  the $\lambda_a - \lambda_b$, and grouping them by column space produces, by
  (ii), the $n$ classes $F_a = \{\lambda_a - \lambda_b : b \neq a\}$ without
  any knowledge of the labels.  Any one class gives the spectrum as
  $\lambda_a + (\{0\} \cup -F_a)$.

  On an interval where the linkage is non-planar with nonzero bending angles,
  Proposition~\ref{prop:realizability}(b) shows that the shape determines
  $z(t)$ up to $\G$, hence $\delta(t)$ up to a common phase, hence $S(t)$.
  For $n = 3$ the linkage is planar and part (c) of that proposition leaves
  the ambiguity $z \mapsto \bar z$, which replaces $S(t)$ by $\overline{S(t)}$;
  this is the difference Gram matrix of the system $(-\bar H, \bar z(0))$,
  whose spectrum is $-\lambda$.
\end{proof}

\medskip\noindent\textbf{Genericity.}
  For $n \geq 3$, hypotheses (i)--(iii) hold on an open dense set of pairs
  $(H, z(0))$ with $H$ of simple spectrum: on that connected set the
  eigenvalues and eigenprojections are real-analytic, and each hypothesis
  fails only on a proper real-analytic subset.  Hypothesis (ii) does fail on
  an important class, the $H$ having
  $\one$ as an eigenvector (graph Laplacians, circulant matrices).  For that
  eigenvector $Dv_{j_0} = 0$, so $\lambda_{j_0}$ is absent from $\delta(t)$
  and from all shape data, and the proof recovers the remaining eigenvalues
  modulo a common shift when they satisfy (i)--(iii).

\begin{remark}[Relation to the turnpike problem]
  \label{rem:turnpike}
  A single scalar shape observable, with its amplitudes discarded, retains
  only a set of frequencies.  Recovering a point set from its unlabelled
  pairwise differences is the turnpike (partial digest) problem.  Its solution is
  unique at best up to translation and reflection, and not always even then:
  the sets $\{0,1,4,10,12,17\}$ and $\{0,1,8,11,13,17\}$ have the same multiset of
  differences but are not congruent \cite{Blo77}.  Its computational complexity
  is open \cite{SSL90, Zha94}.  The scalar route is weaker still:
  coincident differences merge into one spectral line, so only the set and not
  the multiset of differences is seen, and nonlinear observables add
  combination frequencies (Remark~\ref{rem:nonlinear}).
  Theorem~\ref{thm:shape-recovery} shows that the matrix structure of the
  shape layer removes the combinatorial problem altogether in the generic
  case.
\end{remark}

\subsection{The Phase Layer: Lagged Cross-Correlations}

\begin{definition}[Linkage cross-correlation matrix]
  \label{def:R}
  For $s \in \R$ let
  \[
    \mathbf{R}(s) \;=\; \tavg{\delta(t+s)\,\delta(t)^*},
    \qquad\text{i.e.}\qquad
    \mathbf{R}_{kl}(s) = \tavg{\delta_k(t+s)\,\overline{\delta_l(t)}},
  \]
  an $(n-1)\times(n-1)$ matrix, and similarly
  $\mathbf C(s) = \tavg{z(t+s)\,z(t)^*}$, the standard correlation matrix of
  $z(t)$.
\end{definition}

\begin{theorem}[Spectral decomposition of $\mathbf R$]
  \label{thm:Rtau}
  \[
    \mathbf{R}(s) \;=\; \sum_{j=1}^n \abs{c_j}^2\,e^{-i\lambda_js}\,
    (Dv_j)(Dv_j)^*,
    \qquad
    \mathbf C(s) = e^{-iHs}\bar\varrho,
    \qquad
    \mathbf R(s) = D\,\mathbf C(s)\,D^*,
  \]
  where $\bar\varrho = \sum_j\abs{c_j}^2v_jv_j^*$ is the time-averaged
  (dephased) density operator.  Each coefficient $\abs{c_j}^2(Dv_j)(Dv_j)^*$
  is positive semidefinite of rank at most one: an atom at frequency
  $\lambda_j$ with mode shape $Dv_j$.  The Fourier transform of $\mathbf R$ is a
  matrix-valued measure supported on $\{\lambda_1,\ldots,\lambda_n\}$.
\end{theorem}
\begin{proof}
  Expanding,
  \[
    \delta_k(t+s)\overline{\delta_l(t)} = \sum_{j,m}A_{kj}\overline{A_{lm}}\,
    e^{-i\lambda_js}\,e^{-i(\lambda_j - \lambda_m)t},
  \]
  and averaging keeps $j = m$, so
  $\mathbf R_{kl}(s) = \sum_j\abs{c_j}^2d_{kj}\overline{d_{lj}}\,e^{-i\lambda_js}$.  Likewise $z(t+s)z(t)^* = e^{-iHs}z(t)z(t)^*$ and
  $\tavg{z(t)z(t)^*} = \bar\varrho$; finally $\delta = Dz$.
\end{proof}

\begin{remark}[Relation to the standard correlation matrix]
  \label{rem:DCD}
  The identity $\mathbf{R}(s) = D\,\mathbf{C}(s)\,D^*$ is both the key
  structural fact and the principal honesty constraint of the theory: the
  linkage cross-correlation is the standard correlation matrix conjugated by
  the difference operator.  It is not a new observable in an
  information-theoretic sense but a linear preprocessing of the standard one,
  and a lossy one, as Theorem~\ref{thm:stab} makes precise.  What it does
  provide is a geometric decomposition into nearest-neighbor difference
  pairs, an explicit description of the noise (Theorem~\ref{thm:noise}), and a
  connection to the shape-layer geometry through the mode shapes $Dv_j$.
\end{remark}

\subsection{What Differencing Loses}

\begin{lemma}
  \label{lem:stab}
  Let $\Pi_{\one} = \frac1n\one\one^T$ and $P_\perp = I - \Pi_{\one}$.  Then
  \[
    \Stab(D) \;:=\; \{\, U \in U(n) : DU = D \,\}
    \;=\; \{\, U_\varphi = P_\perp + e^{i\varphi}\,\Pi_{\one} \;:\; \varphi \in \R \,\}
    \;\cong\; U(1).
  \]
\end{lemma}
\begin{proof}
  $DU = D$ iff the columns of $U - I$ lie in $\ker D = \C\one$, i.e.\
  $U = I + \one a^*$ for some $a \in \C^n$.  Write $a = \kappa\one + b$ with
  $b \perp \one$.  Unitarity gives
  $\one a^* + a\one^* + n\,aa^* = 0$; applying this to $b$ yields
  $(1 + n\kappa)\abs{b}^2\one + n\abs{b}^2 b = 0$, hence $b = 0$.  With
  $a = \kappa\one$ the condition becomes $\abs{1 + n\kappa} = 1$, i.e.\
  $U = I + (e^{i\varphi} - 1)\Pi_{\one} = U_\varphi$.  Conversely
  $DU_\varphi = D$ because $D\Pi_{\one} = 0$.
\end{proof}

\begin{theorem}[What the differences determine]
  \label{thm:stab}
  \leavevmode
  \begin{enumerate}[label=(\alph*)]
    \item For $U \in \Stab(D)$, the systems $(H, z(0))$ and
      $(UHU^*, Uz(0))$ have identical difference trajectories $\delta(t)$ for
      all $t$.  Hence they have the same shape $(\ell, \theta, \tau)(t)$, the
      same $S(t)$, the same $\mathbf R(s)$, and the same value of every
      functional of the differences.  The systems $(H, z(0))$ and
      $(U_\varphi HU_\varphi^*, e^{-i\varphi}U_\varphi z(0))$ have, in
      addition, the same common mode $\zeta(t)$, and still the same shape and
      $\mathbf R(s)$.
    \item $U_\varphi HU_\varphi^* = H$ for all $\varphi$ iff $\one$ is an
      eigenvector of $H$.  An eigenvector satisfies
      $U_\varphi v_j \in \C v_j$ for all $\varphi$ iff $\one^Tv_j = 0$ or
      $v_j \in \C\one$.
    \item Conversely, let $n \geq 3$, and suppose all $c_j \neq 0$, all
      $Dv_j \neq 0$, and the rank-one matrices
      $(P_\perp v_j)(P_\perp v_j)^*$ $(j = 1, \ldots, n)$ are linearly
      independent over $\R$.  Then $\mathbf R(s)$ determines the spectrum,
      and determines $H$ up to conjugation by $\Stab(D)$.
  \end{enumerate}
\end{theorem}
\begin{proof}
  (a) $e^{-iUHU^*t}Uz(0) = Ue^{-iHt}z(0)$ and $DU = D$.  With the extra phase
  the differences become $e^{-i\varphi}\delta(t)$, which changes neither the
  shape nor $\mathbf R$, while
  $\zeta'(t) = e^{-i\varphi}\frac1n\one^TU_\varphi z(t) = \zeta(t)$ because
  $\one^TU_\varphi = e^{i\varphi}\one^T$.

  (b) $U_\varphi HU_\varphi^* - H = (e^{i\varphi}-1)\,\Pi_{\one}HP_\perp
  + (e^{-i\varphi}-1)\,P_\perp H\Pi_{\one}$, which vanishes for all
  $\varphi$ iff $P_\perp H\one = 0$, i.e.\ $H\one \in \C\one$.  For an
  eigenvector, $U_\varphi v_j = P_\perp v_j + e^{i\varphi}\Pi_{\one}v_j$ is a
  multiple of $v_j$ for all $\varphi$ iff one of the two components vanishes.

  (c) The atoms of $\mathbf R$ give the $\lambda_j$ and the matrices
  $\abs{c_j}^2(Dv_j)(Dv_j)^*$, hence the lines $\C\,Dv_j$, hence the lines
  $\C\,P_\perp v_j$, since $D$ is injective on $\one^\perp$.  Write
  $P_\perp v_j = \sigma_jw_j$ with $w_j$ a known unit vector (its phase
  absorbed into $v_j$) and $\sigma_j > 0$ unknown, and $v_j = \sigma_jw_j +
  \mu_j\one$.  Orthonormality, $\sum_jv_jv_j^* = I$, splits into three
  blocks.  The $P_\perp$-block gives $\sum_j\sigma_j^2w_jw_j^* = P_\perp$,
  which determines the $\sigma_j^2$ by the independence hypothesis.  The
  off-diagonal block gives $\sum_j\bar\mu_j\sigma_jw_j = 0$; the $n$ vectors
  $\sigma_jw_j$ span the $(n-1)$-dimensional space $\one^\perp$, so their
  linear relations form a complex line $\C a$ and $(\bar\mu_j)_j = \kappa a$.
  The $\Pi_{\one}$-block gives $\sum_j\abs{\mu_j}^2 = 1/n$, which fixes
  $\abs{\kappa}$.  The remaining phase of $\kappa$ is exactly the action of
  $U_\varphi$, which multiplies every $\mu_j$ by $e^{i\varphi}$, and
  $H = \sum_j\lambda_jv_jv_j^*$ does not depend on the phases of the
  individual $v_j$.
\end{proof}

Part (a) says more than that second-order statistics are insufficient: the
whole difference trajectory, and with it the entire shape of the moving
linkage, is blind to the replacement of $(H, z(0))$ by $(UHU^*, Uz(0))$ with
$U \in \Stab(D)$.  The missing information is the relative phase between the
differences and the common mode.

\begin{theorem}[Completing the phase layer]
  \label{thm:completion}
  Let $X(s) = \tavg{\delta(t+s)\,\overline{\zeta(t)}}$ and
  $Y(s) = \tavg{\zeta(t+s)\,\overline{\zeta(t)}}$.  The functions
  $\mathbf R(s)$, $X(s)$ and $Y(s)$ determine $\mathbf C(s)$ for all $s$,
  and hence $H$ when all $c_j \neq 0$.  Under the map
  $(H, z(0)) \mapsto (U_\varphi HU_\varphi^*, e^{-i\varphi}U_\varphi z(0))$ of
  Theorem~\ref{thm:stab}(a), $\mathbf R$ and $Y$ are unchanged while
  $X \mapsto e^{-i\varphi}X$.
\end{theorem}
\begin{proof}
  Let $\tilde D$ be $D$ with the row $\frac1n\one^T$ appended; it is
  invertible because $\ker D \cap \ker\one^T = 0$, and
  $\tilde Dz(t) = (\delta(t), \zeta(t))$.  Hence
  \[
    \tilde D\,\mathbf C(s)\,\tilde D^* =
    \begin{pmatrix} \mathbf R(s) & X(s) \\ X(-s)^* & Y(s) \end{pmatrix},
  \]
  using $\tavg{\zeta(t+s)\delta(t)^*} = X(-s)^*$ (shift invariance of the time
  average).  So the data give $\mathbf C(s) = \tilde D^{-1}(\cdots)\tilde D^{-*}$.
  Then $\bar\varrho = \mathbf C(0)$, which is invertible iff all
  $c_j \neq 0$, and $e^{-iHs} = \mathbf C(s)\bar\varrho^{-1}$ determines $H$.
  The transformation rule follows from Theorem~\ref{thm:stab}(a): the
  differences pick up $e^{-i\varphi}$ and $m$ is unchanged.
\end{proof}

\subsection{Spectral Recovery From the Trace}

\begin{theorem}[Recovery from $n$ lags]
  \label{thm:trace}
  Assume all $c_j \neq 0$ and $Dv_j \neq 0$, and let
  $f(s) = \tr\mathbf R(s) = \sum_j\beta_je^{-i\lambda_js}$ with
  $\beta_j = \abs{c_j}^2\norm{Dv_j}^2 > 0$.
  \begin{enumerate}[label=(\alph*)]
    \item Let $h > 0$, and let $I \subset \R$ be a given interval of length
      less than $2\pi/h$ that contains all $\lambda_j$.  Then the $n$ values
      $f(h), f(2h), \ldots, f(nh)$ determine all $\lambda_j$ and $\beta_j$
      (and in particular $f(0)$).
    \item No $n - 1$ values of $f$, at any lags, determine them, and neither
      do $n$ values one of which is $f(0)$: on every nonempty open set of
      parameters $(\bs\lambda, \bs\beta)$ the map to these values fails to be
      injective.
  \end{enumerate}
\end{theorem}
\begin{proof}
  (a) Since the $\beta_j$ are real, $f(-s) = \overline{f(s)}$, so the data
  give $f(ph)$ for $0 < \abs{p} \leq n$: every entry of the Toeplitz matrix
  $T = [f((p-q)h)]_{p,q=0}^n$ except the diagonal, which is $f(0)$.  Write
  $T = T_0 + f(0)\,I$ with $T_0$ known.  Now $T = \sum_j\beta_ja_ja_j^*$ with
  $a_j = (x_j^p)_{p=0}^n$ and $x_j = e^{-i\lambda_jh}$.  The $x_j$ are
  distinct because $I$ is shorter than $2\pi/h$, so the $a_j$ are linearly
  independent (Vandermonde) and $T$ is positive semidefinite of rank
  $n < n + 1$.  Hence $0 = \lambda_{\min}(T) = \lambda_{\min}(T_0) + f(0)$,
  which determines $f(0)$ and with it $T$.  A nonzero kernel vector $q$ of $T$
  satisfies $q^*a_j = 0$ for all $j$, so the polynomial
  $Q(x) = \sum_p\bar q_px^p$, of degree at most $n$, has the $n$ distinct
  zeros $x_j$; these are therefore all its zeros.  Since
  $\lambda \mapsto e^{-i\lambda h}$ is injective on $I$, the $x_j$ give the
  $\lambda_j$, and the $\beta_j$ solve the invertible linear system
  $f(ph) = \sum_j\beta_jx_j^p$, $p = 1, \ldots, n$.

  (b) The parameters $(\bs\lambda, \bs\beta)$ range over an open subset of
  $\R^{2n}$.  Each value of $f$ is a complex number and $f(0) = \sum_j\beta_j$
  is real, so the values in question form a point of $\R^{2n-2}$, respectively
  of $\R \times \C^{n-1} \cong \R^{2n-1}$.  A continuous injective map from a
  nonempty open subset of $\R^{2n}$ into $\R^{2n-1} \subset \R^{2n}$ would be
  open by invariance of domain, which is impossible since its image lies in a
  hyperplane.
\end{proof}

\begin{remark}
  Prony's method uses $2n$ values and allows complex weights.  Positivity of
  the weights, inherited from $\mathbf R$ being a correlation, halves the
  requirement to $n$ values, none of them at lag zero, and by (b) this is
  optimal; the underlying fact is the Carath\'eodory--Fej\'er--Pisarenko
  harmonic decomposition \cite{Pis73}, see \cite{SM05}.  The step
  $f(0) = -\lambda_{\min}(T_0)$ is the mechanism by which Pisarenko's method
  reads off the noise variance as the smallest eigenvalue of a correlation
  matrix.  Avoiding lag zero also matters in practice: it is the only lag at
  which the sampled estimator is biased (Theorem~\ref{thm:noise}).  Every
  equispaced scheme needs a band condition as in (a), since equispaced lags
  determine $\lambda_j$ only modulo $2\pi/h$.
\end{remark}

\subsection{Degeneracy Analysis and Common Mode Completion}

\begin{definition}[$D$-invisible eigenvectors]
  \label{def:invisible}
  An eigenvector $v_j$ is \emph{$D$-invisible} if $Dv_j = 0$, i.e.\
  $v_j \in \C\one$.  This happens iff $\one$ is an eigenvector of $H$, i.e.\
  all row sums of $H$ are equal.  For example, every graph Laplacian has
  $\one$ as an eigenvector; the path-graph Laplacian $L_P = D^*D$ has distinct
  eigenvalues and a $D$-invisible zero mode.
\end{definition}

\begin{theorem}[Common mode completion]
  \label{thm:common-mode}
  Let $c_j \neq 0$.  If $v_j$ is $D$-invisible (so $v_j = \frac{1}{\sqrt{n}}\one$
  up to phase), then $\lambda_j$ appears in $\zeta(t)$ with a weight of modulus
  $\abs{c_j}/\sqrt{n}$; otherwise $\lambda_j$ appears in $\mathbf{R}(s)$ with
  nonzero weight.  Hence, if all $c_j \neq 0$, every eigenvalue appears in
  $\mathbf{R}(s)$ or in $\zeta(t)$.
\end{theorem}
\begin{proof}
  $\zeta(t) = \sum_j c_j(\one^Tv_j/n)\,e^{-i\lambda_jt}$, and
  $\abs{\one^Tv_j}/n = 1/\sqrt{n}$ for a unit vector $v_j \in \C\one$.  If $Dv_j \neq 0$,
  some $d_{kj} \neq 0$ and $\lambda_j$ appears in $\mathbf{R}_{kk}(s)$.
\end{proof}

\begin{corollary}
  Assume all $c_j \neq 0$.  Then the pair $(\mathbf R(s), \zeta(t))$ determines
  the full spectrum.  It does not distinguish $(H, z(0))$ from
  $(U_\varphi HU_\varphi^*, e^{-i\varphi}U_\varphi z(0))$
  (Theorem~\ref{thm:stab}(a)), so it determines $H$ at best up to conjugation
  by $\Stab(D)$, and under the hypotheses of Theorem~\ref{thm:stab}(c)
  exactly up to it.  Adding $X(s)$ makes the data complete
  (Theorem~\ref{thm:completion}).  In linkage terms, $\mathbf{R}(s)$ observes
  the shape dynamics, $\zeta(t)$ the motion of the centroid of the vertices, and
  $X(s)$ the relative phase between the two.
\end{corollary}

\subsection{Noise in Sampled Data}

\begin{theorem}[Noise in the sampled cross-correlation]
  \label{thm:noise}
  Suppose the vertices are observed at times $t_r = rh$ with additive noise,
  $\tilde z(t_r) = z(t_r) + \xi_r$, where the $\xi_r \in \C^n$ are independent
  and identically distributed with $\mathbb E\,\xi_r = 0$,
  $\mathbb E\,\xi_r\xi_r^* = \sigma^2 I$, $\mathbb E\,\xi_r\xi_r^T = 0$ and
  finite fourth moments.  For $p \geq 0$ let
  \[
    \hat{\mathbf R}(ph) = \frac1N\sum_{r=0}^{N-1}
    \tilde\delta(t_{r+p})\,\tilde\delta(t_r)^*,
    \qquad \tilde\delta = D\tilde z .
  \]
  Then $\mathbb E\,\hat{\mathbf R}(ph) = \mathbf R_N(ph) + [p = 0]\,\sigma^2DD^*$,
  where $\mathbf R_N(ph) = \frac1N\sum_r\delta(t_{r+p})\delta(t_r)^*$ is the
  noiseless sample average, and each entry of $\hat{\mathbf R}(ph)$ has
  variance $O(1/N)$, uniformly in $p$.  Thus at nonzero lags every entry is
  unbiased, while at
  zero lag the bias is $2\sigma^2$ on the diagonal, $-\sigma^2$ on the first
  off-diagonals and $0$ elsewhere.  If moreover
  $h(\lambda_j - \lambda_l) \notin 2\pi\Z$ for $j \neq l$, then
  $\mathbf R_N(ph) = \mathbf R(ph) + O(1/N)$.
\end{theorem}
\begin{proof}
  Expand $\tilde\delta = \delta + D\xi$.  The signal--noise cross terms have
  mean zero.  The noise--noise term
  $\frac1N\sum_rD\xi_{r+p}\xi_r^*D^*$ has mean $\sigma^2DD^*$ if $p = 0$ and
  $0$ otherwise, by independence.  The $r$-th term of the average depends on
  the noise only through $\xi_r$ and $\xi_{r+p}$, so the $r$-th and $r'$-th
  terms are independent unless $r' \in \{r, r \pm p\}$, and each term has
  variance bounded by a constant $C$ depending only on $\sigma$, the fourth
  moments and $\sup_t\abs{\delta(t)}$.  Hence each entry has variance at most
  $3C/N$, for every $p$.  Finally, the
  terms $j \neq l$ of $\mathbf R_N - \mathbf R$ are geometric sums with ratio
  $e^{-i(\lambda_j-\lambda_l)h} \neq 1$, hence $O(1/N)$.
\end{proof}

\begin{remark}
  Differencing doubles the noise variance per channel and correlates adjacent
  channels, so the nearest-neighbor entries $\hat{\mathbf R}_{k,k\pm1}$ carry
  a zero-lag bias; only non-adjacent pairs, or nonzero lags, are free of it.
  This is a general property of cross-correlating channels with independent
  noise, not a feature of the linkage geometry.  If the noise were white on
  the differences instead of the vertices, the zero-lag bias would be
  $\sigma^2 I$.  Continuous-time white noise is not a suitable model here:
  the noise--noise term of the time-averaged estimator would have infinite
  variance.
\end{remark}

\subsection{Difference Profiles and Spectral Geometry}

\begin{definition}[Difference profile]
  The \emph{difference profile} of the $j$-th eigenvector is
  $\mathbf{d}_j = Dv_j \in \C^{n-1}$, with components
  $(\mathbf{d}_j)_k = (v_j)_{k+1} - (v_j)_k$.
\end{definition}

\begin{proposition}[Orthogonality of difference profiles]
  \label{prop:diff-orth}
  \[
    \ip{\mathbf{d}_j}{(DD^*)^{-1}\mathbf{d}_l}
    \;=\; [j = l] \;-\; \frac{1}{n}\,\overline{(\one^Tv_j)}\,(\one^Tv_l).
  \]
  For eigenvectors with zero mean ($\one^Tv_j = 0$), the difference profiles
  are exactly orthogonal in the $(DD^*)^{-1}$ inner product; for $H = L_P$
  this holds for every eigenvector except the constant one.
\end{proposition}
\begin{proof}
  $D^*(DD^*)^{-1}D = P_\perp$ is the orthogonal projection onto
  $(\ker D)^\perp = \one^\perp$.  Hence
  $\ip{Dv_j}{(DD^*)^{-1}Dv_l} = \ip{v_j}{P_\perp v_l}
  = \ip{v_j}{v_l} - \frac1n\,\ip{v_j}{\one}\ip{\one}{v_l}$, and
  $\ip{v_j}{\one} = \overline{\one^Tv_j}$.
\end{proof}

\begin{proposition}[Difference profiles and Dirichlet energy]
  \label{prop:amplification}
  For $v \in \C^n$, $\norm{Dv}^2 = \ip{v}{L_Pv}$, the Dirichlet energy of $v$
  on the path graph.  The eigenvalues of $L_P = D^*D$ are
  $4\sin^2(\pi k/2n)$, $k = 0, \ldots, n-1$, with discrete cosine
  eigenvectors, so
  \[
    0 \;\leq\; \norm{Dv}^2 \;\leq\; 4\sin^2\!\Bigl(\frac{(n-1)\pi}{2n}\Bigr)\norm{v}^2
    \;<\; 4\norm{v}^2,
  \]
  and $\norm{Dv}^2$ is small for slowly varying $v$.  Consequently the weights
  $\beta_j = \abs{c_j}^2\norm{Dv_j}^2$ of $\mathbf R$ favor oscillatory
  eigenvectors, and smooth eigenvectors may be buried in noise.
\end{proposition}
\begin{proof}
  $\norm{Dv}^2 = \ip{Dv}{Dv} = \ip{v}{D^*Dv}$.  The matrix $L_P = D^*D$ is the free-end
  (Neumann) Laplacian of the path: $(L_Pv)_k = 2v_k - v_{k-1} - v_{k+1}$ with the
  convention $v_0 = v_1$, $v_{n+1} = v_n$.  For $j = 0, \ldots, n-1$ the discrete cosine
  vector $v_k = \cos(\pi j(k - \tfrac12)/n)$ satisfies these end conventions, and the
  addition formula gives $(L_Pv)_k = 2(1 - \cos(\pi j/n))v_k = 4\sin^2(\pi j/2n)v_k$.  These
  $n$ eigenvalues are distinct, so they are the whole spectrum, and the bounds
  follow from the largest one, $j = n - 1$ (the standard DCT-II diagonalization).
\end{proof}

\subsection{Single-Pair Sufficiency and the Minimal Observable}

\begin{theorem}[Single adjacent pair suffices generically]
  \label{thm:single-pair}
  For a single adjacent pair $k$,
  \[
    \mathbf R_{k,k+1}(s) = \sum_j\abs{c_j}^2\,d_{kj}\,\overline{d_{k+1,j}}\,
    e^{-i\lambda_js}
  \]
  contains all $n$ eigenfrequencies, provided $c_j \neq 0$,
  $d_{kj} \neq 0$ and $d_{k+1,j} \neq 0$ for all $j$.  The last two conditions
  hold generically (for $H$ without symmetries forcing zeros in its
  eigenvectors' differences at adjacent sites).  The frequencies are then
  recoverable by Prony's method from $2n$ equispaced lags under the band
  condition of Theorem~\ref{thm:trace}(a).
\end{theorem}
\begin{proof}
  Under these conditions all complex weights
  $\abs{c_j}^2d_{kj}\overline{d_{k+1,j}}$ are nonzero, and Prony's method
  recovers $n$ distinct frequencies from a sum of $n$ complex exponentials
  with nonzero coefficients.
\end{proof}

\begin{remark}
  The instantaneous product $\overline{\delta_k(t)}\,\delta_{k+1}(t)
  = S_{k+1,k}(t)$ is a single-time quantity: it oscillates at the
  differences $\lambda_a - \lambda_b$ and is blind to the energy shift
  (Theorem~\ref{thm:shift}).  It is the time lag, comparing one difference at time
  $t + s$ with another at time $t$, that moves from the shape layer to the phase
  layer and gives access to the individual eigenvalues.
\end{remark}

\subsection{Connection to Classical Spectral Estimation}

\begin{remark}[Relationship to MUSIC and ESPRIT]
  Theorem~\ref{thm:Rtau} exhibits the structure exploited by the classical
  subspace methods MUSIC \cite{Sch86} and ESPRIT \cite{RK89}: a correlation
  matrix that decomposes as a sum of rank-one atoms
  $\abs{c_j}^2(Dv_j)(Dv_j)^*$ at distinct frequencies $\lambda_j$.  These
  methods apply directly to $\mathbf{R}(s)$:
  \begin{enumerate}[label=(\roman*), nosep]
    \item form the block-Hankel matrix from samples
      $\mathbf{R}(0), \mathbf{R}(h), \ldots$;
    \item compute the SVD, whose rank-$n$ signal subspace carries the
      spectral information;
    \item apply the ESPRIT shift-invariance relation to extract
      $\{\lambda_j\}$;
    \item project onto each rank-one atom to extract the line $\C\,Dv_j$; the
      eigenvectors themselves are determined only up to $\Stab(D)$
      (Theorem~\ref{thm:stab}).
  \end{enumerate}
  Via $\mathbf{R}(s) = D\mathbf{C}(s)D^*$ (Remark~\ref{rem:DCD}), the linkage
  cross-correlation is a linear preprocessing of the standard correlation
  matrix, so the linkage does not provide a new estimation algorithm.  It
  provides a \emph{geometric decomposition} of an existing one, with these
  consequences: (a) the noise structure is explicit
  (Theorem~\ref{thm:noise}); (b) the mode shapes $Dv_j$ rather than $v_j$ are
  the primary output, which favors oscillatory modes
  (Proposition~\ref{prop:amplification}); (c) each geometric layer's spectral
  content is identified exactly: the shape layer sees the spectrum modulo a
  shift (Theorems~\ref{thm:shift} and~\ref{thm:shape-recovery}), and
  differencing loses exactly $\Stab(D)$ (Theorem~\ref{thm:stab}).  Item (c) is
  the contribution specific to the linkage framework.
\end{remark}

\subsection{Summary Table and Open Problems}

\begin{center}
\renewcommand{\arraystretch}{1.35}
\begin{tabular}{p{4.3cm} p{4.7cm} p{4.1cm}}
  \toprule
  Observable & Spectral content & Recovery \\
  \midrule
  Shape $\ell_k(t), \theta_k(t), \tau_k(t)$ & Frequencies in the group
    generated by the $\lambda_a - \lambda_b$ & Spectrum mod shift, generically,
    if $n \geq 4$, non-planar, all $\theta_k > 0$; for $n = 3$ also
    $\lambda \mapsto -\lambda$ (Thm~\ref{thm:shape-recovery}) \\
  Difference Gram matrix $S(t)$ & The $\lambda_a - \lambda_b$, with rank-one
    coefficients & Spectrum mod shift, generically (Thm~\ref{thm:shape-recovery}) \\
  Scalar $f(s) = \tr\mathbf{R}(s)$ & All $\lambda_j$, weights $\beta_j > 0$ &
    $n$ lags, none at $0$ (Thm~\ref{thm:trace}) \\
  Adjacent pair $\mathbf{R}_{k,k+1}(s)$ & All $\lambda_j$ (generically) &
    Prony, $2n$ lags \\
  Full matrix $\mathbf{R}(s)$ & All $\lambda_j$ (non-invisible); $H$ up to
    $\Stab(D)$ & ESPRIT; Thm~\ref{thm:stab} \\
  $\mathbf{R}(s)$ and $\zeta(t)$ & All $\lambda_j$; $H$ at best up to $\Stab(D)$ &
    Thms~\ref{thm:stab}, \ref{thm:common-mode} \\
  $\mathbf{R}(s)$, $X(s)$, $Y(s)$ & Complete & Thm~\ref{thm:completion} \\
  \bottomrule
\end{tabular}
\end{center}

\begin{remark}[Energy shifts as morphisms]
  \label{rem:shift-category}
  Theorem~\ref{thm:shift} suggests letting morphisms carry an energy shift.
  For Hermitian $H \in \Mat_n(\C)$ and $K \in \Mat_m(\C)$, call a pair $(F, \beta)$,
  with $F \in \C^{m\times n}$ and $\beta \in \R$, a \emph{shifted intertwiner} from $H$ to
  $K$ if $KF = F(H + \beta I)$.  Equivalently $Fe^{-iHt} = e^{i\beta t}e^{-iKt}F$ for all
  $t$, so that
  \[
    e^{-iKt}Fz(0) \;=\; e^{-i\beta t}\,Fz(t):
  \]
  the motion of $Fz(0)$ under $K$ is the image of the motion under $H$, up to
  the phase $e^{-i\beta t}$.  Its single-time $U(1)$-invariant data are therefore
  those of $Fz(t)$, whatever $\beta$ is, while its lagged correlations
  (Definition~\ref{def:R}) acquire the factor $e^{-i\beta s}$: the shape layer
  forgets $\beta$, and the phase layer reads it.

  If $(G, \gamma)$ goes from $K$ to $L$, then
  $LGF = G(K + \gamma I)F = GF(H + (\beta + \gamma)I)$.  So shifted intertwiners
  compose, with identities $(I, 0)$, and the shifts add: Hermitian matrices form
  a category whose morphisms are graded by $\R$.  An invertible $(F, \beta)$ is an
  isomorphism, and then $K = F(H + \beta I)F^{-1}$.  Since similar Hermitian
  matrices are unitarily similar, $H$ and $K$ are isomorphic if and only if $K$ is
  unitarily equivalent to $H + \beta I$ for some $\beta$, that is, if and only if
  their spectra agree modulo a common shift.  In this language
  Theorem~\ref{thm:shape-recovery} says that, under its hypotheses, the shape data
  on any interval determine the isomorphism class of $H$, and
  Theorem~\ref{thm:shift} says that they determine nothing finer about the
  spectrum.

  The definition extends to nonlinear maps,
  $F(e^{-iHt}z) = e^{i\beta t}e^{-iKt}F(z)$, but then the shifts need not add.  If $G$ is
  holomorphic of rotation charge $q$ (Proposition~\ref{prop:charges}), then
  $G(e^{i\beta t}w) = e^{iq\beta t}G(w)$, and the composite has shift $q\beta + \gamma$.  For
  instance $z \mapsto z \otimes z$ intertwines $H$ with $H \otimes I + I \otimes H$ and has charge
  $2$.  By Proposition~\ref{prop:charges}(ii), the holomorphic maps after which
  every shift is carried over unchanged are the linear ones.
\end{remark}

\medskip\noindent\textbf{Open problems in the spectral theory of linkages:}

\begin{enumerate}
  \item \emph{Sample complexity in noise.}
    In the sampled model of Theorem~\ref{thm:noise}, what is the optimal
    number of samples needed to recover all $n$ eigenvalues to precision
    $\varepsilon$, and how does it compare with estimation from $z(t)$
    directly, given the noise covariance $\sigma^2DD^*$ of the differences?

  \item \emph{Stability of shape-layer recovery.}
    Theorem~\ref{thm:shape-recovery} is an exact-data statement.  How stable
    is the column-space clustering under noise and finite observation time,
    and when does the shape layer (no time reference needed, spectrum only
    modulo a shift) outperform the phase layer?

  \item \emph{Minimal level spacing.}
    Write $g = \min_{a\neq b}|\lambda_a - \lambda_b|$ for the minimal level
    spacing.  The lowest frequency present in $\theta_k(t)$ need not be $g$,
    since combination frequencies can be smaller.  Is there a robust geometric readout of $g$, for
    instance from the lowest frequency of $S(t)$?

  \item \emph{Signal-to-noise of the differenced estimator.}
    Combining Proposition~\ref{prop:amplification} with the noise covariance
    of Theorem~\ref{thm:noise}, give explicit SNR comparisons with estimation
    from $z(t)$, and characterize which systems benefit from the linkage
    perspective.

  \item \emph{Conditioning modulo $\Stab(D)$.}
    Quantify the conditioning of the reconstruction in
    Theorem~\ref{thm:stab}(c), i.e.\ of the linear system
    $\sum_j\sigma_j^2w_jw_j^* = P_\perp$, in terms of the geometry of the
    difference profiles.
\end{enumerate}

\section{Graphs of Holomorphic Functions}
\label{sec:graphs}

For $n = 2$ the linkage map identifies $\C^2$ with the set $\calL_2$ of
segments joining $\Pi_1$ to $\Pi_2$.  A line that is not horizontal meets each
of the two planes exactly once, so $\calL_2$ is also the set of non-horizontal
lines in $\R^3$, and $\Lambda$ describes such a line by its two intercepts.  A
real surface in $\C^2$ is therefore a two-parameter family of lines, a
\emph{line congruence}.  This section studies the congruence attached to the
graph $\{(z, f(z))\}$ of a function of one complex variable.  The
Cauchy--Riemann equations, the derivative, the fixed points with their
multipliers, and the monodromy of inverse functions all become visible
features of the congruence, and its twist, the infinitesimal counterpart of
the torsion of \S\ref{sec:invariants}, is governed by $\Im f'$.  The complex
analysis involved is elementary; what the section adds is the dictionary.
Remark~\ref{rem:classical-congruences} compares it with the classical theory
of line congruences, and \S\ref{subsec:stack} stacks graph congruences into
holomorphic families of linkages in $\C^n$.

\medskip\noindent\textbf{Conventions.}
For $w \in \C$ and $h \in \R$ we write $[w, h] = (\Re w,\, \Im w,\, h) \in \R^3$,
so that $\pi[w, h] = w$ and $h$ is the height; thus $\iota_k(z) = [z, k]$ and
$\mathbf s_k = [\delta_k, 1]$.  For real $h$ let $\Pi_h = \{x_3 = h\}$.  For a
$C^1$ function $f$ we use $f_z = \tfrac12(f_x - if_y)$ and
$f_{\bar z} = \tfrac12(f_x + if_y)$, so that the derivative of $f$ in the
direction $v \in \C$ is $\partial_v f = f_z v + f_{\bar z}\bar v$.

\begin{lemma}
  \label{lem:det-horizontal}
  For $a, b, c \in \C$ and $h \in \R$,
  $\det\bigl([a,0],\, [b,0],\, [c,h]\bigr) = h\,\Im(\bar a b)$.
\end{lemma}
\begin{proof}
  The last column of the matrix with these rows is $(0, 0, h)^T$.  Expanding
  along it gives $h\,(\Re a\,\Im b - \Im a\,\Re b) = h\,\Im(\bar a b)$.
\end{proof}

\subsection{The Graph Congruence}
\label{subsec:graph-congruence}

\begin{definition}[Graph congruence]
  \label{def:graph-congruence}
  Let $U \subset \C$ be open and $f \in C^1(U)$.  For $z \in U$ let
  $\sigma_z = \Lambda(z, f(z))$ be the segment from $[z, 1]$ to $[f(z), 2]$,
  with segment vector $\mathbf s(z) = [\delta(z), 1]$, where
  \[
    \delta(z) = f(z) - z
  \]
  is the \emph{displacement} of $f$, and let $L_z \supset \sigma_z$ be the line
  through it.  The family $\calK_f = \{L_z\}_{z \in U}$ is the \emph{graph
  congruence} of $f$.  The point of $L_z$ at height $1 + t$ is
  $[g_t(z), 1 + t]$, where
  \[
    g_t = (1 - t)\,\mathrm{id} + t f = \mathrm{id} + t\,\delta
    \qquad (t \in \R)
  \]
  is the \emph{slice map} at height $1 + t$.
\end{definition}

\begin{remark}[Three readings]
  \label{rem:readings}
  (a) \emph{Homotopy.}  Between the planes, the horizontal sections of $\calK_f$
  form the straight-line homotopy from $g_0 = \mathrm{id}$ to $g_1 = f$.
  (b) \emph{Space-time.}  Read the height as time.  A non-horizontal line is
  then the world line of a point moving uniformly in $\C$: $L_z$ is the world
  line of the point that is at $z$ at time $1$ and at $f(z)$ at time $2$, its
  velocity is $\delta(z)$, and $g_t$ is the map that this free motion induces
  from time $1$ to time $1 + t$.
  (c) \emph{Orbits.}  The $k$-th edge of the linkage
  $\Lambda\bigl(z, f(z), \ldots, f^{n-1}(z)\bigr)$ is the segment
  $\sigma_{f^{k-1}(z)}$ raised by $k - 1$: an orbit of $f$ is a linkage built
  from segments of $\calK_f$ (Proposition~\ref{prop:orbit}).
\end{remark}

\begin{figure}[!t]
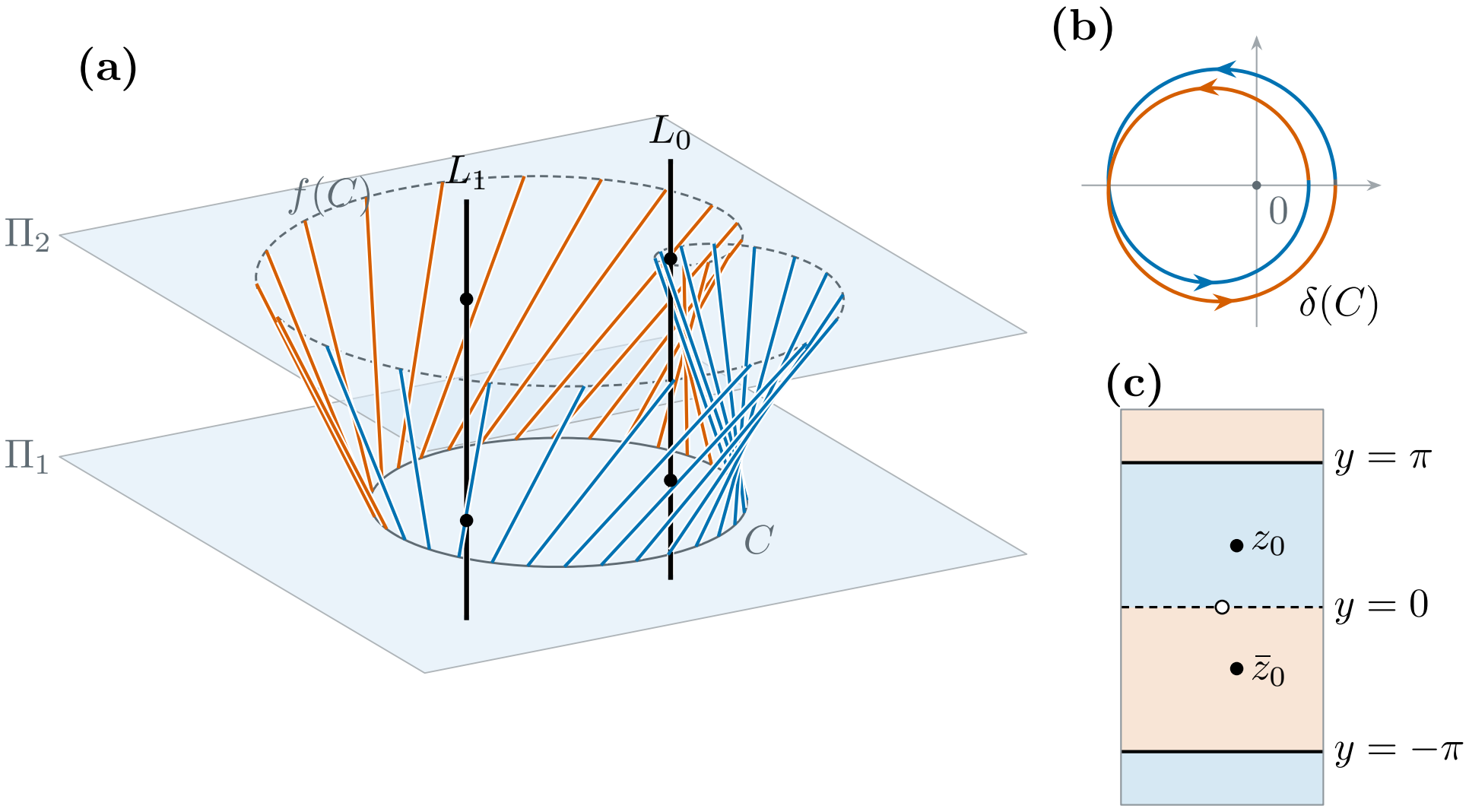

  \centering

  \caption{The graph congruence of $f(z) = z^2$ (Example~\ref{ex:zm}).  (a) The
    lines $L_z$ over the circle $C = \{\abs{z - 0.55} = 0.8\}$, which encloses
    the fixed points $0$ and $1$.  Blue lines twist positively
    ($\Im f'(z) > 0$), vermilion lines negatively
    (Proposition~\ref{prop:twist-form}); the fixed points are the vertical
    lines $L_0$, with multiplier $0$, and $L_1$, with multiplier $2$.
    (b) The horizontal part $\delta(z) = z^2 - z$ of the direction of $L_z$,
    for $z \in C$ (colours as in (a)): it turns twice around $0$, as
    Theorem~\ref{thm:index} requires for two fixed points.  (c) Chirality of
    $\calK_{\exp}$ over $\abs x \le 2.2$, $\abs y \le 4.3$ (blue:
    $\Im e^z > 0$).  On the solid lines $y = \pm\pi$ the focal points lie
    inside the slab; on the dashed line $y = 0$ they lie outside it, except at
    the open circle $z = 0$, where $f' = 1$.  The dots are the repelling fixed
    points $z_0$, $\bar z_0$ (Example~\ref{ex:exp}).}
  \label{fig:graph}
\end{figure}

Figure~\ref{fig:graph}(a) shows part of the graph congruence of $z^2$, coloured
by the sign of its twist (\S\ref{subsec:twist}).


\subsection{Twist and the Cauchy--Riemann Equations}
\label{subsec:twist}

For two lines $p_j + \R\,\mathbf u_j$ ($j = 1, 2$), the \emph{moment}
$\det(p_2 - p_1, \mathbf u_1, \mathbf u_2)$ does not depend on the choice of
the points $p_j$ on the lines.  It vanishes if and only if the lines are
coplanar, and otherwise its absolute value is $\abs{\mathbf u_1 \times \mathbf u_2}$
times the distance between them.  For neighbouring lines of $\calK_f$,
Lemma~\ref{lem:det-horizontal} gives, as $\varepsilon \to 0$,
\begin{equation}
  \label{eq:moment}
  \det\bigl([\varepsilon v, 0],\; \mathbf s(z),\; \mathbf s(z + \varepsilon v)\bigr)
  = -\varepsilon^2\,\Im\bigl(\bar v\,\partial_v\delta(z)\bigr) + O(\varepsilon^3),
\end{equation}
since $[z + \varepsilon v, 1] - [z, 1] = [\varepsilon v, 0]$ and
$\mathbf s(z + \varepsilon v) - \mathbf s(z)
= [\varepsilon\,\partial_v\delta(z) + O(\varepsilon^2),\, 0]$.

\begin{definition}[Twist form; horizontal expansion, rotation and shear]
  \label{def:twist-form}
  The \emph{twist form} of $\calK_f$ at $z \in U$ is the real quadratic form
  \[
    \tw_f(z; v) \;=\; \det\bigl([v, 0],\, [\partial_v\delta(z), 0],\, \mathbf s(z)\bigr)
    \;=\; \Im\bigl(\bar v\,\partial_v\delta(z)\bigr), \qquad v \in \C .
  \]
  The real-linear map $D\delta(z) : v \mapsto \partial_v\delta(z)
  = (f_z - 1)\,v + f_{\bar z}\,\bar v$ governs how neighbouring lines separate
  horizontally, since $g_t(z + \varepsilon v) - g_t(z)
  = \varepsilon\,(v + t\,\partial_v\delta(z)) + O(\varepsilon^2)$.  We call
  $\Re f_z - 1$, $\Im f_z$ and $f_{\bar z}$ the \emph{horizontal expansion},
  \emph{rotation} and \emph{shear} of $\calK_f$ at $z$.
\end{definition}

\begin{proposition}[The twist form]
  \label{prop:twist-form}
  Let $f \in C^1(U)$, $z \in U$ and $v \in \C$.
  \begin{enumerate}[label=(\roman*)]
    \item $\tw_f(z; v) = \abs v^2\,\Im f_z(z) + \Im\bigl(f_{\bar z}(z)\,\bar v^2\bigr)$.
      On unit vectors it takes every value in
      $\bigl[\Im f_z - \abs{f_{\bar z}},\; \Im f_z + \abs{f_{\bar z}}\bigr]$,
      and its mean over directions is $\Im f_z$: the rotation is the isotropic
      part of the twist form and the shear its anisotropic part.
    \item If $\partial_v\delta(z) \neq 0$, the distance between $L_z$ and
      $L_{z + \varepsilon v}$ is
      \[
        \frac{\varepsilon\,\abs{\tw_f(z; v)}}{\abs{\mathbf s(z) \times [\partial_v\delta(z), 0]}}
        + O(\varepsilon^2).
      \]
    \item Let $\xi(t) = g_t(z + \varepsilon v) - g_t(z)$ be the horizontal offset
      of $L_{z + \varepsilon v}$ from $L_z$ at height $1 + t$.  Then
      $\Im\bigl(\overline{\xi(t)}\,\xi'(t)\bigr)$ does not depend on $t$, and
      it equals $\varepsilon^2\,\tw_f(z; v) + O(\varepsilon^3)$.  Thus if
      $\tw_f(z; v) > 0$, then for small $\varepsilon$, as the height
      increases, $L_{z+\varepsilon v}$ turns counterclockwise about $L_z$ in
      the complex orientation of the planes.  By
      Remark~\ref{rem:orientation} this is a right-handed screw in $\R^3$,
      the handedness of a linkage with positive torsion.
  \end{enumerate}
\end{proposition}
\begin{proof}
  (i) $\bar v\,\partial_v\delta = (f_z - 1)\abs v^2 + f_{\bar z}\bar v^2$.  For
  $v = e^{i\varphi}$ the second term contributes $\Im(f_{\bar z}e^{-2i\varphi})$,
  which takes every value in $[-\abs{f_{\bar z}}, \abs{f_{\bar z}}]$ and has
  mean zero.
  (ii) With $\mathbf u = [\partial_v\delta(z), 0]$ we have
  $\mathbf s(z + \varepsilon v) = \mathbf s(z) + \varepsilon\mathbf u + O(\varepsilon^2)$,
  so $\abs{\mathbf s(z) \times \mathbf s(z + \varepsilon v)}
  = \varepsilon\,\abs{\mathbf s(z) \times \mathbf u} + O(\varepsilon^2)$; and
  $\mathbf s(z) \times \mathbf u \neq 0$ because $\mathbf u \neq 0$ is
  horizontal and $\mathbf s(z)$ is not.  Divide \eqref{eq:moment} by this.
  (iii) Since $g_t = \mathrm{id} + t\,\delta$, $\xi(t) = \varepsilon v + t\,\eta$
  with $\eta = \delta(z + \varepsilon v) - \delta(z)$, so
  $\Im(\bar\xi\,\xi') = \Im(\varepsilon\bar v\,\eta) + t\,\Im\abs\eta^2
  = \varepsilon\,\Im(\bar v\,\eta)$, and
  $\eta = \varepsilon\,\partial_v\delta(z) + O(\varepsilon^2)$.  When this
  quantity is positive, $\arg\xi(t)$ increases with $t$.  A curve that turns
  counterclockwise in $\C$ as the height increases is right-handed: for
  $r(h) = [e^{ih}, h]$ the formula of the remark after
  Proposition~\ref{prop:torsion-delta} gives
  $\det(r', r'', r''') = \Im(\bar\gamma''\gamma''') = 1$ with
  $\gamma(h) = e^{ih}$.
\end{proof}

In the space-time reading of Remark~\ref{rem:readings}(b), part (iii) says
that the twist form is the angular momentum of the relative motion of two
neighbouring points.  It is constant because their relative motion is free.

The horizontal section of the thin tube $\bigcup_{\abs w \le \varepsilon} L_{z + w}$
at height $1 + t$ is $g_t(z) + \varepsilon\,Dg_t(z)(\overline{\mathbb D}) + O(\varepsilon^2)$,
an ellipse whose semi-axes are $\varepsilon$ times the singular values of
$Dg_t(z)$.  We say that the section is \emph{round to first order} when these
two singular values are equal.

\begin{theorem}[The Cauchy--Riemann equations as geometry]
  \label{thm:CR-geometry}
  Let $f \in C^1(U)$ and $z \in U$.  The following are equivalent:
  \begin{enumerate}[label=(\alph*)]
    \item $f$ is complex differentiable at $z$, i.e.\ $f_{\bar z}(z) = 0$;
    \item the horizontal shear of $\calK_f$ vanishes at $z$, i.e.\ $D\delta(z)$
      is complex-linear;
    \item the twist form $\tw_f(z; \cdot)$ is isotropic, i.e.\ a multiple of
      $\abs v^2$;
    \item at every height, the horizontal sections of thin tubes around $L_z$
      are round to first order: the singular values of $Dg_t(z)$ are equal
      for every $t \in \R$;
    \item the singular values of $Dg_t(z)$ are equal for two distinct values
      $t \neq 0$.
  \end{enumerate}
  In this case $\tw_f(z; v) = \abs v^2\,\Im f'(z)$, and $Dg_t(z)$ is
  multiplication by $m_t(z) = 1 + t\,\bigl(f'(z) - 1\bigr)$.
\end{theorem}
\begin{proof}
  (a)$\Leftrightarrow$(b) because $D\delta = Df - I$, and (a)$\Leftrightarrow$(c)
  by Proposition~\ref{prop:twist-form}(i).  Write
  $Dg_t(z)v = a_t v + b_t\bar v$ with $a_t = 1 + t(f_z - 1)$ and
  $b_t = t f_{\bar z}$.  A real-linear map $v \mapsto av + b\bar v$ has
  singular values $\abs a + \abs b$ and $\bigl|\abs a - \abs b\bigr|$, which
  are equal if and only if $ab = 0$.  If $f_{\bar z}(z) = 0$, then $b_t = 0$
  for all $t$; so (a) implies (d), and (d) implies (e).  If
  $f_{\bar z}(z) \neq 0$, then $b_t \neq 0$ for $t \neq 0$, so (e) would
  require $a_t = 0$ for two distinct values of $t$; but $t \mapsto a_t$ is
  affine and not identically zero ($a_0 = 1$), so it vanishes at most once.
  Hence (e) implies (a).  The last statement follows from
  Proposition~\ref{prop:twist-form}(i) and $a_t = m_t$, $b_t = 0$.
\end{proof}

\begin{remark}[Why the intermediate heights matter]
  \label{rem:conj}
  At $t = 0$ the sections are always round, and at $t = 1$ roundness says
  only that $f$ is conformal or anticonformal at $z$.  For $f(z) = \bar z$ the
  sections are round at heights $1$ and $2$, but $g_{1/2}(z) = \Re z$: every
  line of $\calK_f$ meets the horizontal line $\{[x, 3/2] : x \in \R\}$, and
  thin tubes collapse to segments in the mid-plane $\Pi_{3/2}$.  By
  Corollary~\ref{cor:stigmatic}, this never happens for holomorphic $f$.
\end{remark}

\begin{proposition}[Normal graph congruences]
  \label{prop:normal}
  Let $f$ be holomorphic on a domain $U$, let
  $\hat{\mathbf s} = \mathbf s / \abs{\mathbf s}$, and let
  $\alpha = \hat{\mathbf s} \cdot d[z, 1]$, a real $1$-form on $U$.  Then
  \[
    d\alpha \;=\; \frac{2 + \abs\delta^2}{(1 + \abs\delta^2)^{3/2}}\;
    \Im f'\; dx \wedge dy .
  \]
  Consequently the following are equivalent:
  \begin{enumerate}[label=(\alph*)]
    \item there are a nonempty open set $V \subset U$ and a $C^1$ function
      $\varphi$ on $V$ such that the surface
      $z \mapsto [z, 1] + \varphi(z)\,\hat{\mathbf s}(z)$ meets every line
      $L_z$, $z \in V$, orthogonally;
    \item $f(z) = \lambda z + b$ with $\lambda \in \R$ and $b \in \C$.
  \end{enumerate}
  For $\lambda \neq 1$ all lines of $\calK_f$ then pass through the point
  $[c, 1 + 1/(1 - \lambda)]$, where $c = b/(1 - \lambda)$ is the fixed point
  of $f$; for $\lambda = 1$ they are parallel.
\end{proposition}
\begin{proof}
  Here $\alpha = \Re(\bar\delta\,dz)/\ell$ with $\ell = (1 + \abs\delta^2)^{1/2}$,
  so $2\alpha = \bar\delta\,dz/\ell + \delta\,d\bar z/\ell$.  Since $\delta$
  is holomorphic, $d\delta = \delta'dz$ and
  $d\ell = (\bar\delta\delta'\,dz + \delta\overline{\delta'}\,d\bar z)/(2\ell)$,
  whence
  \[
    2\,d\alpha
    = \Bigl(\frac1\ell - \frac{\abs\delta^2}{2\ell^3}\Bigr)
      \bigl(\overline{\delta'}\,d\bar z \wedge dz + \delta'\,dz \wedge d\bar z\bigr)
    = \frac{2 + \abs\delta^2}{2\ell^3}\cdot 2i\,\Im\delta'\; dz \wedge d\bar z .
  \]
  With $dz \wedge d\bar z = -2i\,dx \wedge dy$ and $\Im\delta' = \Im f'$ this
  is the formula.  Since $\hat{\mathbf s} \cdot d\hat{\mathbf s} = 0$,
  \[
    \hat{\mathbf s} \cdot d\bigl([z, 1] + \varphi\,\hat{\mathbf s}\bigr) = \alpha + d\varphi ,
  \]
  so (a) says that $\alpha = -d\varphi$ on $V$.  Then the integral of
  $\alpha$ over the boundary of every closed disc in $V$ vanishes, so
  $d\alpha = 0$ on $V$ by Stokes' theorem, i.e.\ $\Im f' = 0$ on $V$.  A holomorphic function with
  vanishing imaginary part on an open set is constant there, so
  $f' \equiv \lambda \in \R$ on $U$ by the identity theorem.  Conversely, if
  $f' \equiv \lambda \in \R$, then $d\alpha = 0$, and $\alpha = -d\varphi$ on
  any disc $V \subset U$.  For the last statement,
  $g_t(z) = c + (1 + t(\lambda - 1))(z - c)$ equals $c$ for
  $t = 1/(1 - \lambda)$, and $\mathbf s = [b, 1]$ is constant if $\lambda = 1$.
\end{proof}

\subsection{The Derivative as a Screw}
\label{subsec:screw}

\begin{figure}[!t]
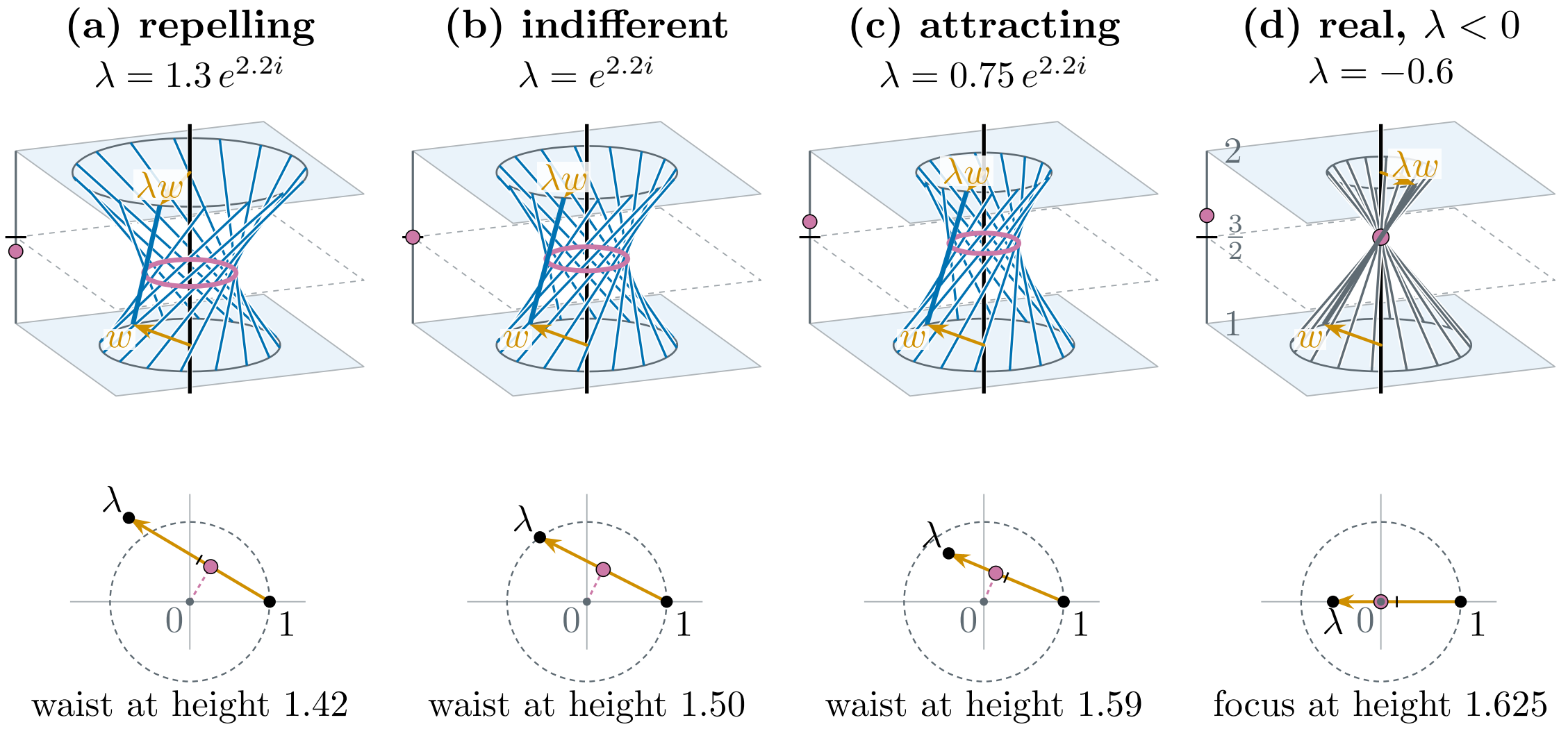

  \centering

  \caption{The derivative as a screw (Theorem~\ref{thm:screw},
    Proposition~\ref{prop:multiplier}) for $f(z) = \lambda z$, whose fixed
    point $0$ gives the vertical line $L_0$ (black).  Top: the lines over the
    circle $\abs z = 0.5$.  Between $\Pi_1$ and $\Pi_2$ the offset $w$ of a
    neighbouring line (orange) becomes $\lambda w$, turned through
    $\Arg\lambda$ and scaled by $\abs\lambda$.  For $\lambda \notin \R$ the
    lines form a hyperboloid whose waist (purple) lies at height
    $1 + \Re\nu$, $\nu = 1/(1 - \lambda)$; the post at the back marks this
    height against the mid-plane $\Pi_{3/2}$ (dashed): below it for a
    repelling, on it for an indifferent, above it for an attracting fixed
    point.  For real $\lambda$ the hyperboloid becomes a cone with apex at
    the focal point (d).  Bottom: $m_t$ runs along the segment from $1$ to
    $\lambda$; the waist is the foot of the perpendicular from $0$ (purple),
    which lies beyond the midpoint (tick) exactly when $\abs\lambda < 1$.}
  \label{fig:screw}
\end{figure}

From now on $f$ is holomorphic.  By Theorem~\ref{thm:CR-geometry}, all
first-order information about $\calK_f$ along $L_z$ is then carried by the
single complex number $f'(z)$ (Figure~\ref{fig:screw}).

\begin{theorem}[The screw]
  \label{thm:screw}
  Let $z \in U$, $\lambda = f'(z)$ and $m_t = 1 + t(\lambda - 1)$.
  \begin{enumerate}[label=(\roman*)]
    \item $g_t(z + w) - g_t(z) = m_t w + O(\abs w^2)$, uniformly for $t$ in
      compact sets.  As $t$ runs from $0$ to $1$, $m_t$ runs along the
      segment from $1$ to $\lambda$.  If $\lambda \notin (-\infty, 0]$, the
      lines near $L_z$ therefore turn about $L_z$ through the angle
      $\Arg\lambda \in (-\pi, \pi)$ between $\Pi_1$ and $\Pi_2$, and their
      distances from $L_z$ are multiplied by $\abs\lambda$.
    \item Let $\lambda \neq 1$ and $\nu = 1/(1 - \lambda)$.  Then
      $m_t = (\lambda - 1)(t - \nu)$.  To first order, the horizontal
      sections of thin tubes around $L_z$ are discs of radius proportional to
      $\abs{m_t}$.  They are smallest at height $1 + \Re\nu$, the
      \emph{waist}, where the radius is reduced by the factor
      $\abs{\Im\lambda}/\abs{1 - \lambda}$, the distance from $0$ to the line
      through $1$ and $\lambda$.
    \item $\det Dg_t(z) = \abs{m_t}^2$, and the focal points of $L_z$, where
      neighbouring lines meet it to first order, sit at the heights $1 + t$
      with $m_t = 0$.  If $\lambda \in \R \setminus \{1\}$ there is exactly
      one, at height $1 + \nu$; there $Dg_\nu(z) = 0$, so a thin tube
      collapses to a point.  If $\lambda \notin \R$, the roots $\nu, \bar\nu$
      of $\det Dg_t(z) = \abs{\lambda - 1}^2(t - \nu)(t - \bar\nu)$ are not
      real, and $L_z$ has no real focal point.  If $\lambda = 1$, then
      $Dg_t(z) = I$ for all $t$.
  \end{enumerate}
\end{theorem}
\begin{proof}
  (i) $g_t(z + w) - g_t(z) = w + t\,(\delta(z + w) - \delta(z))
  = (1 + t(\lambda - 1))\,w + O(\abs w^2)$, uniformly for bounded $t$.  If
  the segment from $1$ to $\lambda$ avoids $0$, the total change of
  $\arg m_t$ along it is the angle it subtends at $0$, namely $\Arg\lambda$.
  (ii) The first identity is algebra.  The image of a disc under
  multiplication by $m_t$ is a disc of radius $\abs{m_t}$ times as large.
  For real $t$, $\abs{t - \nu}$ is smallest at $t = \Re\nu$, where it equals
  $\abs{\Im\nu} = \abs{\Im\lambda}/\abs{1 - \lambda}^2$; multiplying by
  $\abs{\lambda - 1}$ gives the factor.  The distance from $0$ to the line
  $\{1 + s(\lambda - 1) : s \in \R\}$ is
  $\abs{\Im(\lambda - 1)}/\abs{\lambda - 1}$, the same number.
  (iii) Multiplication by $m_t$ has determinant $\abs{m_t}^2$.  The map
  $(z, t) \mapsto [g_t(z), 1 + t]$ parametrizes the congruence near $L_z$, and
  a point of $L_z$ is focal exactly when this map is singular there; expanding
  its Jacobian determinant along the row of the height coordinate gives
  $\pm\det Dg_t(z)$.
\end{proof}

\begin{definition}[Complex focal height]
  The \emph{complex focal height} of $\calK_f$ is the meromorphic function
  $\nu_f = 1/(1 - f')$ on $U$, with poles where $f' = 1$.  Thus
  $f' = 1 - 1/\nu_f$; by Theorem~\ref{thm:screw}, the waist of the lines near
  $L_z$ lies at height $1 + \Re\nu_f(z)$, and $L_z$ has a real focal point
  exactly when $\nu_f(z)$ is real, at height $1 + \nu_f(z)$.
\end{definition}

\begin{corollary}[No astigmatism]
  \label{cor:stigmatic}
  Let $f$ be holomorphic on a domain $U$, with $f'$ not constant.
  \begin{enumerate}[label=(\roman*)]
    \item No line of $\calK_f$ has two distinct real focal points, and thin
      tubes never collapse to segments.
    \item The lines with a real focal point are the $L_z$ with $z$ in
      \[ \mathcal F_f = \{z \in U : \Im f'(z) = 0,\ f'(z) \neq 1\}, \]
      a real-analytic set of dimension at most one, possibly empty, which is a
      smooth curve away from the zeros of $f''$ (where several branches may
      cross, as for $f' = z^2$); each line carries one focal point, at
      height $1 + \nu_f(z)$.  So the focal set of $\calK_f$ is the image of a
      curve, rather than a pair of surfaces as for a general congruence.
    \item At the points of $\mathcal F_f$ where $f'' \neq 0$, the chirality
      $\sgn\Im f'$ changes across $\mathcal F_f$.
  \end{enumerate}
\end{corollary}
\begin{proof}
  By Theorem~\ref{thm:screw}, $Dg_t(z)$ is multiplication by a complex
  number, hence either invertible or zero, which gives (i) and the
  description of the focal points in (ii).  $\Im f'$ is a non-constant
  harmonic function, so its zero set is a real-analytic set of dimension at
  most one, and by the implicit function theorem a smooth curve where
  $\nabla\Im f' \neq 0$; since $\abs{\nabla\Im f'} = \abs{f''}$ by the Cauchy--Riemann
  equations, this is where $f'' \neq 0$, which also gives (iii).
\end{proof}

In the language of geometric optics, a thin pencil of lines of $\calK_f$
either focuses to a point or does not focus at all; it never forms the two
focal lines of an astigmatic pencil, as the pencils of $\bar z$ do in
Remark~\ref{rem:conj}.

\begin{proposition}[Inverse functions are mirror images]
  \label{prop:mirror}
  Let $f : U \to V$ be biholomorphic with inverse $h$, and let
  $R[w, x_3] = [w, 3 - x_3]$ be the reflection in the mid-plane $\Pi_{3/2}$.
  Then $R(L^f_z) = L^h_{f(z)}$ for $z \in U$; more precisely, $R$ maps the
  point of $L^f_z$ at height $1 + t$ to the point of $L^h_{f(z)}$ at height
  $1 + (1 - t)$.  Moreover
  \[
    \tw_h\bigl(f(z);\, f'(z)\,v\bigr) = -\tw_f(z; v),
    \qquad
    \nu_h\bigl(f(z)\bigr) = 1 - \nu_f(z).
  \]
\end{proposition}
\begin{proof}
  $R[g^f_t(z), 1 + t] = [g^f_t(z), 2 - t]$, and
  $g^h_{1-t}(f(z)) = t f(z) + (1 - t)\,z = g^f_t(z)$.  For the twist forms,
  $\tw_h(f(z); f'v) = \abs{f'v}^2\,\Im(1/f') = -\abs v^2\,\Im f'$.  Finally
  $1/(1 - 1/\lambda) = 1 - 1/(1 - \lambda)$.
\end{proof}

The reflection reverses the orientation of $\R^3$, which is why the twist
changes sign, and it reflects waists and focal points in the mid-plane.
Applied to a function that is not injective, it still produces a family of
lines, now with several lines through some points of $\Pi_1$: the congruence
of the multivalued inverse (\S\ref{subsec:multivalued}).

\begin{remark}[Comparison with the classical theory of congruences]
  \label{rem:classical-congruences}
  The classical theory measures the separation of neighbouring lines in the
  planes orthogonal to them.  Let $\hat{\mathbf s}$ be the unit direction field
  of $\calK_f$ near a point of $L_z$ that is not focal, and let $B$ be the
  matrix, in an orthonormal basis, of the derivative of $\hat{\mathbf s}$ on
  the plane $\hat{\mathbf s}^\perp$.  Write $B = \theta I + \omega J + S$, with
  $J$ the rotation by $\pi/2$ and $S$ symmetric and trace-free; then
  $\theta$, $\omega$ and $\norm S$ are the expansion, twist and shear of the
  congruence, the optical scalars of Sachs \cite{Sac61}.  Here $\norm S$ is the
  operator norm, the common modulus of the two eigenvalues of $S$ (Sachs's
  $\abs\sigma$); the Frobenius norm is $\sqrt2$ times larger.  A congruence is
  normal if and only if $\omega = 0$, and Guilfoyle and Klingenberg showed that
  it is shear-free if and only if it is a holomorphic curve for a natural
  complex structure on the space $TS^2$ of oriented lines, a structure
  invariant under all proper Euclidean motions \cite{GK05}.

  For a graph congruence the optical scalars follow from
  Theorem~\ref{thm:screw}(i).  The deviation of a neighbouring line in
  $\hat{\mathbf s}^\perp$ is the image of its horizontal deviation $m_t w$ under
  the projection along $L_z$, which has singular values $1$ and $1/\ell$,
  $\ell = \abs{\mathbf s(z)}$.  A short computation gives, at the point of $L_z$
  at height $1 + t$,
  \[
    \theta = \frac{1}{\ell}\,\Re\frac{f' - 1}{m_t}, \qquad
    \abs\omega = \frac{(2 + \abs\delta^2)\,\abs{\Im f'}}{2\ell^2\abs{m_t}^2}, \qquad
    \norm S = \frac{\abs\delta^2\,\abs{\Im f'}}{2\ell^2\abs{m_t}^2},
  \]
  with $f'$ and $\delta$ evaluated at $z$.  So the classical twist vanishes
  exactly where $\Im f'$ does, in accordance with
  Proposition~\ref{prop:normal}, while the classical shear vanishes only where
  $\delta = 0$ or $\Im f' = 0$.  On a domain, $\calK_f$ is therefore
  classically shear-free if and only if it is normal, that is, if and only if
  $f$ is affine with real slope.  The horizontal shear-freeness of
  Theorem~\ref{thm:CR-geometry} is a different notion.  It belongs to the
  complex structure of $\calL_2 \cong \C^2$, which is preserved by the affine
  maps $[w, h] \mapsto [aw + bh + c,\; \alpha h + \beta]$ ($a \in \C^\times$,
  $b, c \in \C$, $\alpha \in \R^\times$, $\beta \in \R$), among them the
  \emph{boosts} $[w, h] \mapsto [w + bh, h]$ of the space-time reading and the
  reflection $R$ of Proposition~\ref{prop:mirror}, but not by rotations about
  horizontal axes.  The two notions meet along the vertical lines of
  $\calK_f$, where horizontal and orthogonal sections coincide and both kinds
  of shear vanish.
\end{remark}

\subsection{Fixed Points}
\label{subsec:fixed}

A point $c \in U$ is a fixed point of $f$ if and only if $\delta(c) = 0$, that
is, if and only if $L_c$ is the vertical line over $c$.  (For $n = 2$ these are
also the closed linkages of \S\ref{sec:winding}: $\Lambda(c, f(c))$ is closed
exactly when $f(c) = c$.)  The multiplier $\lambda = f'(c)$ controls the lines
near $L_c$ through Theorem~\ref{thm:screw}.

\begin{proposition}[The multiplier, read off the congruence]
  \label{prop:multiplier}
  Let $c$ be a fixed point with multiplier $\lambda \neq 1$, and let
  $\nu = \nu_f(c) = 1/(1 - \lambda)$.  Between $\Pi_1$ and $\Pi_2$, the
  lines near the vertical line $L_c$ turn about it through $\Arg\lambda$
  (if $\lambda \notin (-\infty, 0]$), their distances from it are multiplied
  by $\abs\lambda$, and their twist density is $\Im\lambda$.  Moreover:
  \begin{enumerate}[label=(\roman*)]
    \item $c$ is attracting, indifferent or repelling according as
      $\Re\nu > \tfrac12$, $\Re\nu = \tfrac12$ or $\Re\nu < \tfrac12$, that
      is, according as the waist lies above, on or below the mid-plane
      $\Pi_{3/2}$;
    \item $c$ is superattracting if and only if $\nu = 1$, that is, if and
      only if the focal point lies in $\Pi_2$;
    \item $\lambda$ is real if and only if thin tubes around $L_c$ are cones to
      first order, with apex at height $1 + \nu$; the apex lies strictly
      between $\Pi_1$ and $\Pi_2$ if and only if $\lambda < 0$.
  \end{enumerate}
  For the affine map $f(z) = c + \lambda(z - c)$ these statements are exact:
  the lines over the circle $\abs{z - c} = r$ form the surface
  $\{[c + m_t\,r e^{i\varphi},\, 1 + t]\}$, a hyperboloid of revolution of one
  sheet if $\lambda \notin \R$ and a cone if $\lambda \in \R$.  (For
  $\lambda = 1$ it is a cylinder.)
\end{proposition}
\begin{proof}
  The first sentence is Theorem~\ref{thm:screw}(i) and
  Theorem~\ref{thm:CR-geometry}.
  (i) $\abs\lambda < 1$ if and only if $\abs{1 - 1/\nu} < 1$, i.e.\
  $\abs{\nu - 1} < \abs\nu$, i.e.\ $\Re\nu > \tfrac12$; likewise with
  equality and with the reverse inequality.  (ii) $\nu = 1$ if and only if
  $\lambda = 0$.  (iii) $\nu$ is real if and only if $\lambda$ is, and
  $1/(1 - \lambda) \in (0, 1)$ if and only if $\lambda < 0$.  For the affine
  map, $g_t(c + re^{i\varphi}) = c + m_t\,re^{i\varphi}$ exactly.  The lines
  over the circle are obtained from one of them by rotation about $L_c$, and a
  line rotated about an axis sweeps a hyperboloid of one sheet if it is skew
  to the axis, a cone if it meets it, and a cylinder if it is parallel to it.
  The line $L_{c + r}$ meets $L_c$ exactly when $m_t = 0$ for some real $t$,
  i.e.\ when $\lambda$ is real.
\end{proof}

By Proposition~\ref{prop:mirror}, passing to the inverse map reflects the
waist in the mid-plane and so exchanges attracting and repelling fixed
points, as $\lambda \mapsto 1/\lambda$ must.

\begin{theorem}[Fixed-point index and the argument principle]
  \label{thm:index}
  Let $\gamma \subset U$ be a positively oriented Jordan curve whose interior
  lies in $U$, with no fixed point of $f$ on $\gamma$.  As $z$ runs once around
  $\gamma$, the horizontal part $\delta(z)$ of the direction of $L_z$ turns $N$
  times around $0$ in the complex orientation, where $N$ is the number of fixed
  points inside $\gamma$, counted with multiplicity.  In particular, around an
  isolated fixed point of multiplicity $\mu$ the directions turn $\mu \ge 1$
  times: the index of a vertical line is positive, and it equals $1$ if and
  only if $\lambda \neq 1$.
\end{theorem}
\begin{proof}
  By the argument principle, $\wind(\delta\circ\gamma, 0)$ counts the zeros of
  the holomorphic function $\delta = f - \mathrm{id}$ inside $\gamma$.  A
  fixed point is a simple zero if and only if $\delta'(c) = \lambda - 1 \neq 0$.
\end{proof}

Positivity of the index is special to holomorphic maps: for the smooth map
$f(z) = 2\Re z$, $\delta(z) = \bar z$, and the directions around the vertical
line $L_0$ turn $-1$ times.

\begin{proposition}[Orbit linkages wind with the twist]
  \label{prop:orbit}
  Let $c$ be a fixed point with multiplier $\lambda$, $0 < \abs\lambda < 1$
  and $\Im\lambda \neq 0$, and let $z_1$ lie in its basin of attraction, with
  $z_k = f^{k-1}(z_1) \neq c$ for all $k$.  There is a $k_0$ such that, for every
  $n$ and every $k$ with $k_0 \le k \le n - 3$, the orbit linkage
  $\Lambda(z_1, \ldots, z_n)$ has $\theta_k \neq 0$ and
  \[
    \sgn\tau_k = \sgn\Im\lambda .
  \]
  Its vertices approach the vertical line $L_c$, and it winds about $L_c$
  with the handedness of the twist of $\calK_f$ at $c$.
\end{proposition}
\begin{proof}
  Let $e_k = z_k - c$ and $r_k = e_{k+1}/e_k$.  Since $f(c + e) - c
  = \lambda e + O(e^2)$ and $e_k \to 0$, $r_k \to \lambda$.  Then
  $\delta_k = e_{k+1} - e_k = (r_k - 1)\,e_k$, so
  $\delta_{k+1}/\delta_k = r_k(r_{k+1} - 1)/(r_k - 1) \to \lambda$ because
  $\lambda \neq 1$; in particular $\delta_k \neq 0$ for large $k$.  In the same
  way $\Delta_k = \delta_{k+1} - \delta_k \neq 0$ for large $k$, and
  $\Delta_{k+1}/\Delta_k \to \lambda$.  Hence
  $\Im(\bar\Delta_k\Delta_{k+1}) = \abs{\Delta_k}^2\,\Im(\Delta_{k+1}/\Delta_k)$
  has the sign of $\Im\lambda$ for all large $k$.  By
  Corollary~\ref{cor:bending-range}, $\theta_k \neq 0$.  By
  Proposition~\ref{prop:torsion-delta},
  $\det(\mathbf s_k, \mathbf s_{k+1}, \mathbf s_{k+2}) \neq 0$, so
  $0 < \phi_k < \pi$ and $\sgn\tau_k = \sgn\Im(\bar\Delta_k\Delta_{k+1})$.
  Finally, positive torsion and positive twist are both right-handed
  (Proposition~\ref{prop:twist-form}(iii)).
\end{proof}

For an affine map $f(z) = c + \lambda(z - c)$ with $\lambda \notin \R$ the
conclusion holds for every $k$, since then $\Delta_k = (\lambda - 1)\,\delta_k$
and $\delta_{k+1} = \lambda\,\delta_k$.  If moreover $\abs\lambda = 1$, the screw motion
$[w, h] \mapsto [c + \lambda(w - c),\, h + 1]$ maps each vertex of an orbit
linkage to the next one.  It is
therefore a regular discrete helix, with constant $\ell_k$, $\theta_k$ and
$\tau_k$, and $\sgn\tau_k = \sgn\Im\lambda$.

\begin{example}[$f(z) = z^m$, $m \ge 2$]
  \label{ex:zm}
  The twist density has $2(m - 1)$ sectors of alternating chirality, since
  $\Im f' = m\abs z^{m-1}\sin\bigl((m - 1)\arg z\bigr)$.  They are separated
  by the $2(m - 1)$ rays from $0$ on which $f'$ is real; these rays, minus the
  points where $f' = 1$, form $\mathcal F_f$.  On the rays where $f' < 0$ the focal
  points lie inside the slab.  The fixed point $0$ is superattracting, so its
  focal point lies in $\Pi_2$.  The other fixed points are the $(m-1)$-th
  roots of unity, each with the real multiplier $m$: they are repelling, and
  the thin tubes around them are cones with apex at height
  $1 + 1/(1 - m)$, below $\Pi_1$.  By Theorem~\ref{thm:index}, the directions
  of the lines over the circle $\abs z = r$ turn once if $r < 1$ and $m$ times
  if $r > 1$ (Figure~\ref{fig:graph}(a,b), with $m = 2$).
\end{example}

\begin{example}[$\exp$ and $\log$]
  \label{ex:exp}
  For $f = \exp$, the twist density $\Im e^z = e^x\sin y$ is positive on the
  strips $2k\pi < y < (2k + 1)\pi$ and negative on the others (Figure~\ref{fig:graph}(c)), and $\mathcal F_f$
  consists of the lines $y = k\pi$ without the points $2k\pi i$, where
  $f' = 1$ and neighbouring lines are parallel to first order.  On
  $y = (2k + 1)\pi$, $f' = -e^x < 0$ and the focal point lies inside the
  slab, at height $1 + 1/(1 + e^x)$; on $y = 2k\pi$ it lies above $\Pi_2$ for
  $x < 0$ and below $\Pi_1$ for $x > 0$.  The fixed points are the numbers
  $-W_k(-1)$, $k \in \Z$, where the $W_k$ are the branches of the Lambert
  function; the pair closest to $0$ is $z_0 = 0.3181 + 1.3372i$ and $\bar z_0$.
  Since $f'(z) = e^z = z$ at a fixed point, each multiplier equals its fixed
  point.  No fixed point is real, because $e^x > x$ on $\R$, so every
  vertical line of $\calK_{\exp}$ twists.  All are repelling: if $\Re z \le 0$
  and $e^z = z$, then $\Re z = e^{\Re z}\cos\Im z$ forces $\cos\Im z \le 0$,
  so $\abs z \ge \abs{\Im z} \ge \pi/2$; if $\Re z > 0$, then
  $\abs z = e^{\Re z} > 1$.  So every waist lies below the mid-plane.  The
  periodicity of $\exp$ is a symmetry of $\calK_{\exp}$: the boost
  $[w, x_3] \mapsto [w + 2\pi i\,(2 - x_3),\, x_3]$, which fixes $\Pi_2$ and
  translates $\Pi_1$ by $2\pi i$, maps $L_z$ to $L_{z + 2\pi i}$.

  By Proposition~\ref{prop:mirror}, the mirror image $R(\calK_{\exp})$ is the
  congruence of $\log$: through $[w, 1]$, $w \neq 0$, pass the lines ending at
  $[\Log w + 2\pi ik,\, 2]$, $k \in \Z$, one for each branch.  Its vertical
  lines are those of $\calK_{\exp}$.  The vertical line over a fixed point
  $z$ of $\exp$ belongs to the branch of $\log$ that takes the value $z$ at
  $z$, with multiplier $1/z$; it is attracting, and its waist lies above the
  mid-plane.
\end{example}

\subsection{Multivalued Functions and Monodromy}
\label{subsec:multivalued}

Let $X$ be a connected Riemann surface and $p, q : X \to \C$ holomorphic, with
$p$ not constant, and let $\calK_{p,q}$ be the family of lines $L_\zeta$ through
$[p(\zeta), 1]$ and $[q(\zeta), 2]$, $\zeta \in X$.  Near a point where $dp \neq 0$,
$q = h \circ p$ for a holomorphic branch $h$, and $\calK_{p,q}$ coincides with
$\calK_h$; so \S\S\ref{subsec:twist}--\ref{subsec:fixed} apply, with the
screw multiplier given by the meromorphic function $h' = dq/dp$ on $X$.  For the
inverse of $f$ take $X = U$, $p = f$ and $q = \mathrm{id}$, so that
$\calK_{f, \mathrm{id}} = R(\calK_f)$; for an algebraic function take for $X$
the Riemann surface of its curve, with the coordinates as $p$ and $q$.  If
$w_0$ is not a critical value of $p$, the lines through $[w_0, 1]$ are indexed
by $p^{-1}(w_0)$.  When $p$ is a branched covering, as in all our examples,
analytic continuation along a loop $\gamma$ that avoids the critical values
permutes them: the monodromy of the multivalued function $q \circ p^{-1}$
becomes visible.

\begin{observation}[Critical points and branch points]
  \label{obs:critical}
  By Theorem~\ref{thm:screw}, $f'(z) = 0$ if and only if $\nu_f(z) = 1$: $z$ is
  a critical point of $f$ exactly when the focal point of $L_z$ lies in
  $\Pi_2$, where neighbouring lines then arrive at the same point to first
  order.
  Dually, as $\zeta$ approaches a critical point of $p$ at which $dq \neq 0$,
  $h' = dq/dp \to \infty$ and $\nu_h = 1/(1 - h') \to 0$: at a branch point
  the focal points descend to the base plane $\Pi_1$, where the sheets meet.
\end{observation}

\begin{proposition}[What the screw sees of the monodromy]
  \label{prop:monodromy}
  Let $h$ be a branch of $q \circ p^{-1}$ near $w_0$, and $h^\gamma$ its
  continuation along a loop $\gamma$.
  \begin{enumerate}[label=(\roman*)]
    \item $(h^\gamma)' = h'$ near $w_0$ if and only if $h^\gamma = h + a$ for a
      constant $a \in \C$.  In that case the boost
      $B_a[w, x_3] = [w + (x_3 - 1)\,a,\; x_3]$, which fixes $\Pi_1$ pointwise,
      maps the lines of the sheet of $h$ near $[w_0, 1]$ onto those of the
      sheet of $h^\gamma$.
    \item Boosts preserve twist forms, screw multipliers, complex focal heights,
      and the horizontal offsets between lines at every height.  So every
      first-order invariant of \S\S\ref{subsec:twist}--\ref{subsec:screw} is
      blind to additive monodromy.
    \item If $h^\gamma = \omega h$ with $\omega \neq 1$ and $h'(w_0) \neq 0$, then
      $(h^\gamma)'(w_0) = \omega\,h'(w_0) \neq h'(w_0)$: multiplicative
      monodromy changes the screw.  For $\omega = -1$ the two sheets have
      opposite twist densities at $w_0$.
  \end{enumerate}
\end{proposition}
\begin{proof}
  (i) Two holomorphic functions on a disc have the same derivative if and only
  if they differ by a constant, and $B_a[w, 1] = [w, 1]$,
  $B_a[h(w), 2] = [h(w) + a, 2]$.
  (ii) $B_a$ is affine, acts on each plane $\Pi_{1+t}$ as the translation by
  $ta$, and maps a direction $[\delta, 1]$ to $[\delta + a, 1]$.  So the
  displacement changes by the constant $a$, $D\delta$ does not change, and
  neither does the twist form, by Lemma~\ref{lem:det-horizontal}.
  (iii) is immediate.
\end{proof}

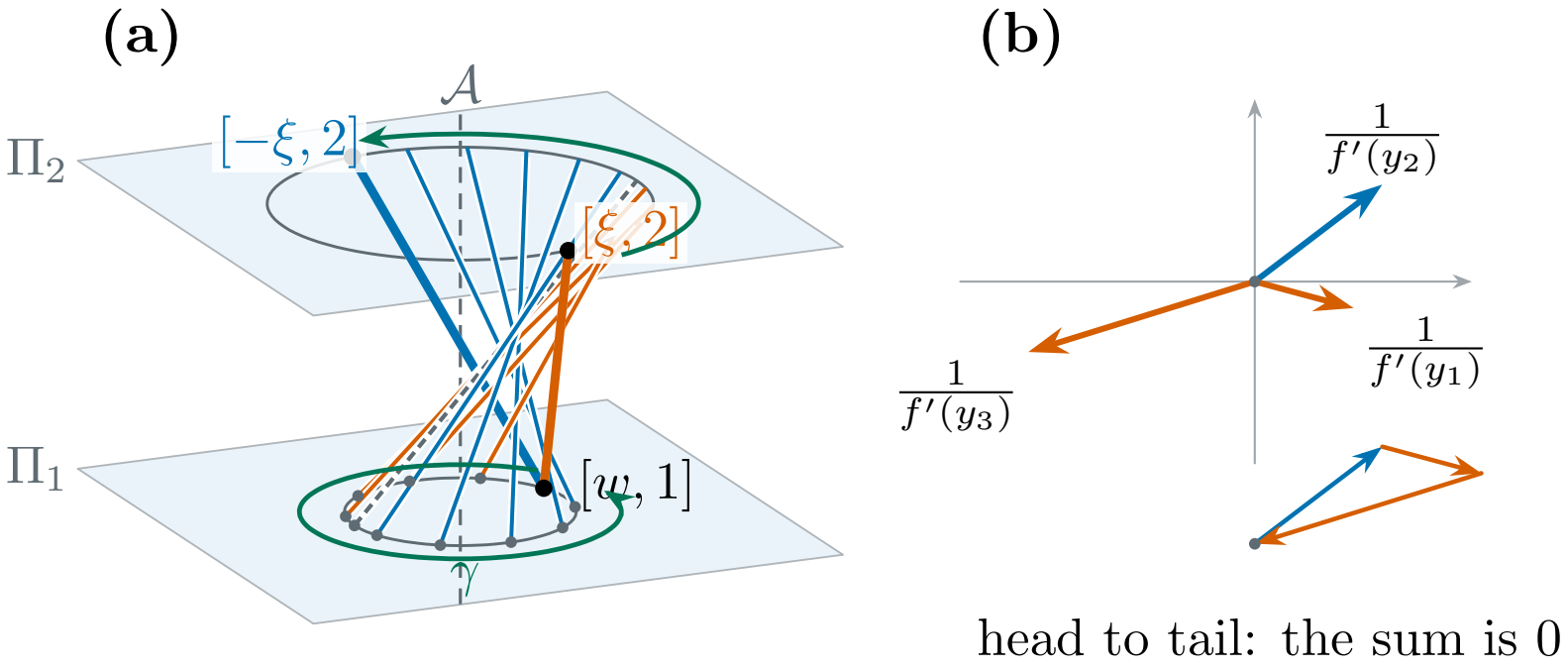
\begin{figure}[!t]
  \centering
\begin{tikzpicture}[line join=round]
\path[lkplanefill] (0.981,2.803) -- (-2.555,2.343) -- (-0.981,1.309) -- (2.555,1.769) -- cycle;
\node[lklab, lkgray, anchor=east] at (-2.555,2.343) {$\Pi_{1}$};
\path[lkplanefill] (0.981,4.859) -- (-2.555,4.399) -- (-0.981,3.365) -- (2.555,3.825) -- cycle;
\node[lklab, lkgray, anchor=east] at (-2.555,4.399) {$\Pi_{2}$};
\draw[lkaxis] (0,1.439) -- (0,4.729);
\node[lklab, lkgray, anchor=south] at (0,4.729) {$\mathcal A$};
\draw[lkgray, line width=0.55pt] (-0.707,1.964) -- (-0.685,1.951) -- (-0.66,1.938) -- (-0.632,1.925) -- (-0.602,1.914) -- (-0.568,1.902) -- (-0.533,1.892) -- (-0.495,1.882) -- (-0.455,1.873) -- (-0.413,1.865) -- (-0.369,1.857) -- (-0.324,1.851) -- (-0.277,1.845) -- (-0.23,1.84) -- (-0.181,1.836) -- (-0.131,1.833) -- (-0.081,1.831) -- (-0.03,1.83) -- (0.02,1.83) -- (0.071,1.831) -- (0.121,1.833) -- (0.171,1.835) -- (0.22,1.839) -- (0.268,1.844) -- (0.315,1.849) -- (0.36,1.856) -- (0.404,1.863) -- (0.447,1.871) -- (0.487,1.88) -- (0.525,1.89) -- (0.561,1.9) -- (0.595,1.911) -- (0.626,1.923) -- (0.655,1.935) -- (0.68,1.948) -- (0.703,1.961) -- (0.723,1.975) -- (0.739,1.989) -- (0.753,2.003) -- (0.763,2.018) -- (0.77,2.032) -- (0.773,2.047) -- (0.774,2.062) -- (0.771,2.077) -- (0.764,2.091) -- (0.755,2.106) -- (0.742,2.12) -- (0.726,2.134) -- (0.707,2.148) -- (0.685,2.161) -- (0.66,2.174) -- (0.632,2.187) -- (0.602,2.198) -- (0.568,2.21) -- (0.533,2.22) -- (0.495,2.23) -- (0.455,2.239) -- (0.413,2.247) -- (0.369,2.255) -- (0.324,2.262) -- (0.277,2.267) -- (0.23,2.272) -- (0.181,2.276) -- (0.131,2.279) -- (0.081,2.281) -- (0.03,2.282) -- (-0.02,2.282) -- (-0.071,2.281) -- (-0.121,2.28) -- (-0.171,2.277) -- (-0.22,2.273) -- (-0.268,2.268) -- (-0.315,2.263) -- (-0.36,2.256) -- (-0.404,2.249) -- (-0.447,2.241) -- (-0.487,2.232) -- (-0.525,2.222) -- (-0.561,2.212) -- (-0.595,2.201) -- (-0.626,2.189) -- (-0.655,2.177) -- (-0.68,2.164) -- (-0.703,2.151) -- (-0.723,2.137) -- (-0.739,2.123) -- (-0.753,2.109) -- (-0.763,2.094) -- (-0.77,2.08) -- (-0.773,2.065) -- (-0.774,2.05) -- (-0.771,2.035) -- (-0.764,2.021) -- (-0.755,2.006) -- (-0.742,1.992) -- (-0.726,1.978) -- (-0.707,1.964);
\draw[lkgray, line width=0.55pt] (-1.178,3.959) -- (-1.142,3.936) -- (-1.1,3.915) -- (-1.053,3.894) -- (-1.003,3.875) -- (-0.947,3.856) -- (-0.888,3.839) -- (-0.825,3.822) -- (-0.758,3.807) -- (-0.688,3.793) -- (-0.616,3.781) -- (-0.54,3.77) -- (-0.462,3.76) -- (-0.383,3.752) -- (-0.301,3.745) -- (-0.218,3.74) -- (-0.135,3.737) -- (-0.051,3.735) -- (0.034,3.735) -- (0.118,3.737) -- (0.202,3.74) -- (0.285,3.744) -- (0.366,3.75) -- (0.446,3.758) -- (0.525,3.768) -- (0.601,3.778) -- (0.674,3.791) -- (0.745,3.804) -- (0.812,3.819) -- (0.876,3.835) -- (0.936,3.852) -- (0.992,3.871) -- (1.044,3.89) -- (1.091,3.911) -- (1.134,3.932) -- (1.172,3.954) -- (1.204,3.977) -- (1.232,4) -- (1.254,4.024) -- (1.271,4.048) -- (1.283,4.073) -- (1.289,4.097) -- (1.29,4.122) -- (1.285,4.147) -- (1.274,4.171) -- (1.258,4.195) -- (1.237,4.219) -- (1.21,4.243) -- (1.178,4.266) -- (1.142,4.288) -- (1.1,4.309) -- (1.053,4.33) -- (1.003,4.349) -- (0.947,4.368) -- (0.888,4.386) -- (0.825,4.402) -- (0.758,4.417) -- (0.688,4.431) -- (0.616,4.444) -- (0.54,4.455) -- (0.462,4.464) -- (0.383,4.472) -- (0.301,4.479) -- (0.218,4.484) -- (0.135,4.487) -- (0.051,4.489) -- (-0.034,4.489) -- (-0.118,4.488) -- (-0.202,4.485) -- (-0.285,4.48) -- (-0.366,4.474) -- (-0.446,4.466) -- (-0.525,4.457) -- (-0.601,4.446) -- (-0.674,4.434) -- (-0.745,4.42) -- (-0.812,4.405) -- (-0.876,4.389) -- (-0.936,4.372) -- (-0.992,4.353) -- (-1.044,4.334) -- (-1.091,4.313) -- (-1.134,4.292) -- (-1.172,4.27) -- (-1.204,4.247) -- (-1.232,4.224) -- (-1.254,4.2) -- (-1.271,4.176) -- (-1.283,4.152) -- (-1.289,4.127) -- (-1.29,4.102) -- (-1.285,4.078) -- (-1.274,4.053) -- (-1.258,4.029) -- (-1.237,4.005) -- (-1.21,3.982) -- (-1.178,3.959);
\draw[white, line width=1.7pt, shorten <=1.2pt, shorten >=1.2pt] (0.557,2.213) -- (-0.721,4.425);
\draw[lkblue, line width=1.7pt] (0.557,2.213) -- (-0.721,4.425);
\draw[white, line width=1.7pt, shorten <=1.2pt, shorten >=1.2pt] (0.766,2.088) -- (-0.356,4.475);
\draw[lkblue, line width=0.75pt] (0.766,2.088) -- (-0.356,4.475);
\draw[white, line width=1.7pt, shorten <=1.2pt, shorten >=1.2pt] (0.683,1.95) -- (0.045,4.489);
\draw[lkblue, line width=0.75pt] (0.683,1.95) -- (0.045,4.489);
\draw[white, line width=1.7pt, shorten <=1.2pt, shorten >=1.2pt] (0.339,1.853) -- (0.441,4.467);
\draw[lkblue, line width=0.75pt] (0.339,1.853) -- (0.441,4.467);
\draw[white, line width=1.7pt, shorten <=1.2pt, shorten >=1.2pt] (-0.683,2.162) -- (1.289,4.099);
\draw[lkverm, line width=0.75pt] (-0.683,2.162) -- (1.289,4.099);
\draw[white, line width=1.7pt, shorten <=1.2pt, shorten >=1.2pt] (-0.339,2.259) -- (1.212,3.983);
\draw[lkverm, line width=0.75pt] (-0.339,2.259) -- (1.212,3.983);
\draw[white, line width=1.7pt, shorten <=1.2pt, shorten >=1.2pt] (-0.134,1.833) -- (0.794,4.409);
\draw[lkblue, line width=0.75pt] (-0.134,1.833) -- (0.794,4.409);
\draw[white, line width=1.7pt, shorten <=1.2pt, shorten >=1.2pt] (-0.766,2.025) -- (1.24,4.216);
\draw[lkverm, line width=0.75pt] (-0.766,2.025) -- (1.24,4.216);
\draw[white, line width=1.7pt, shorten <=1.2pt, shorten >=1.2pt] (-0.707,1.964) -- (1.178,4.266);
\draw[lkgray, line width=0.8pt, dash pattern=on 2pt off 1.2pt] (-0.707,1.964) -- (1.178,4.266);
\draw[white, line width=1.7pt, shorten <=1.2pt, shorten >=1.2pt] (-0.557,1.899) -- (1.069,4.323);
\draw[lkblue, line width=0.75pt] (-0.557,1.899) -- (1.069,4.323);
\draw[white, line width=1.7pt, shorten <=1.2pt, shorten >=1.2pt] (0.134,2.279) -- (1.017,3.88);
\draw[lkverm, line width=0.75pt] (0.134,2.279) -- (1.017,3.88);
\draw[white, line width=1.7pt, shorten <=1.2pt, shorten >=1.2pt] (0.557,2.213) -- (0.721,3.799);
\draw[lkverm, line width=1.7pt] (0.557,2.213) -- (0.721,3.799);
\node[lkgdot] at (0.134,2.279) {};
\node[lkgdot] at (-0.339,2.259) {};
\node[lkgdot] at (-0.683,2.162) {};
\node[lkgdot] at (-0.766,2.025) {};
\node[lkgdot] at (-0.557,1.899) {};
\node[lkgdot] at (-0.134,1.833) {};
\node[lkgdot] at (0.339,1.853) {};
\node[lkgdot] at (0.683,1.95) {};
\node[lkgdot] at (0.766,2.088) {};
\node[lkdot] at (0.557,2.213) {};
\node[lkdot] at (0.721,3.799) {};
\node[lkdot] at (-0.721,4.425) {};
\node[lkgdot] at (-0.707,1.964) {};
\node[lklab] at (1.177,2.233) {$[w,1]$};
\node[lklab, lkverm, fill=white, fill opacity=0.85, text opacity=1, inner sep=0.8pt] at (1.141,3.919) {$[\xi,2]$};
\node[lklab, lkblue, fill=white, fill opacity=0.85, text opacity=1, inner sep=0.8pt] at (-1.141,4.525) {$[-\xi,2]$};
\draw[lkgreen!75!black, line width=0.9pt, -{Stealth[length=2mm,width=1.5mm]}] (0.518,2.331) -- (0.457,2.341) -- (0.394,2.348) -- (0.329,2.355) -- (0.263,2.361) -- (0.196,2.365) -- (0.128,2.368) -- (0.06,2.37) -- (-0.009,2.37) -- (-0.077,2.37) -- (-0.145,2.367) -- (-0.213,2.364) -- (-0.28,2.36) -- (-0.346,2.354) -- (-0.41,2.347) -- (-0.472,2.338) -- (-0.533,2.329) -- (-0.592,2.318) -- (-0.648,2.307) -- (-0.701,2.294) -- (-0.752,2.281) -- (-0.799,2.266) -- (-0.843,2.251) -- (-0.884,2.235) -- (-0.921,2.218) -- (-0.955,2.2) -- (-0.984,2.182) -- (-1.01,2.164) -- (-1.031,2.145) -- (-1.049,2.125) -- (-1.062,2.105) -- (-1.07,2.086) -- (-1.075,2.066) -- (-1.074,2.045) -- (-1.07,2.025) -- (-1.061,2.006) -- (-1.048,1.986) -- (-1.03,1.966) -- (-1.009,1.947) -- (-0.983,1.929) -- (-0.953,1.911) -- (-0.92,1.893) -- (-0.882,1.876) -- (-0.841,1.86) -- (-0.797,1.845) -- (-0.749,1.831) -- (-0.698,1.817) -- (-0.645,1.805) -- (-0.589,1.793) -- (-0.53,1.783) -- (-0.469,1.773) -- (-0.407,1.765) -- (-0.342,1.758) -- (-0.276,1.752) -- (-0.21,1.748) -- (-0.142,1.745) -- (-0.074,1.742) -- (-0.005,1.742) -- (0.064,1.742) -- (0.132,1.744) -- (0.2,1.747) -- (0.267,1.752) -- (0.333,1.757) -- (0.397,1.764) -- (0.46,1.772) -- (0.521,1.781) -- (0.58,1.791) -- (0.637,1.803) -- (0.691,1.815) -- (0.742,1.829) -- (0.79,1.843) -- (0.835,1.858) -- (0.876,1.874) -- (0.914,1.891) -- (0.949,1.908) -- (0.979,1.926) -- (1.005,1.945) -- (1.028,1.964) -- (1.046,1.983) -- (1.059,2.003) -- (1.069,2.023) -- (1.074,2.043) -- (1.075,2.063) -- (1.071,2.083) -- (1.063,2.103) -- (1.051,2.122) -- (1.034,2.142) -- (1.013,2.161) -- (0.988,2.18) -- (0.959,2.198);
\node[lklab, lkgreen!75!black] at (0.03,1.605) {$\gamma$};
\draw[lkgreen!75!black, line width=0.9pt, -{Stealth[length=2mm,width=1.5mm]}] (1.077,3.77) -- (1.132,3.785) -- (1.184,3.802) -- (1.234,3.819) -- (1.281,3.836) -- (1.325,3.855) -- (1.366,3.874) -- (1.404,3.893) -- (1.438,3.913) -- (1.469,3.934) -- (1.497,3.954) -- (1.521,3.976) -- (1.542,3.997) -- (1.559,4.019) -- (1.572,4.041) -- (1.582,4.063) -- (1.588,4.086) -- (1.591,4.108) -- (1.59,4.13) -- (1.585,4.153) -- (1.576,4.175) -- (1.564,4.197) -- (1.548,4.219) -- (1.529,4.241) -- (1.506,4.262) -- (1.479,4.283) -- (1.45,4.304) -- (1.416,4.324) -- (1.38,4.344) -- (1.34,4.363) -- (1.297,4.381) -- (1.251,4.399) -- (1.203,4.417) -- (1.151,4.433) -- (1.097,4.449) -- (1.04,4.464) -- (0.981,4.478) -- (0.919,4.492) -- (0.856,4.504) -- (0.79,4.516) -- (0.723,4.526) -- (0.654,4.536) -- (0.583,4.545) -- (0.511,4.553) -- (0.438,4.559) -- (0.364,4.565) -- (0.289,4.57) -- (0.213,4.573) -- (0.137,4.576) -- (0.061,4.577) -- (-0.016,4.577) -- (-0.092,4.576) -- (-0.169,4.575) -- (-0.245,4.572) -- (-0.32,4.568) -- (-0.395,4.563) -- (-0.469,4.557) -- (-0.541,4.55) -- (-0.613,4.541) -- (-0.683,4.532);
\node[lkpanel] at (-2.555,5.559) {(a)};
\draw[lkgray!60, line width=0.4pt, -{Stealth[length=1.3mm]}] (3.333,3.592) -- (6.755,3.592);
\draw[lkgray!60, line width=0.4pt, -{Stealth[length=1.3mm]}] (5.305,2.374) -- (5.305,4.81);
\draw[lkvec, lkblue] (5.305,3.592) -- (6.157,4.24);
\draw[lkvec, lkverm] (5.305,3.592) -- (5.966,3.415);
\draw[lkvec, lkverm] (5.305,3.592) -- (3.792,3.122);
\node[lklab, anchor=south] at (6.157,4.24) {$\frac{1}{f'(y_{2})}$};
\node[lklab, anchor=north west] at (5.966,3.415) {$\frac{1}{f'(y_{1})}$};
\node[lklab, anchor=north east] at (3.792,3.122) {$\frac{1}{f'(y_{3})}$};
\node[lkgdot] at (5.305,3.592) {};
\draw[lkvecs, lkblue] (5.305,1.842) -- (6.157,2.49);
\draw[lkvecs, lkverm] (6.157,2.49) -- (6.818,2.313);
\draw[lkvecs, lkverm] (6.818,2.313) -- (5.305,1.842);
\node[lkgdot] at (5.305,1.842) {};
\node[font=\footnotesize] at (5.405,1.222) {head to tail: the sum is $0$};
\node[lkpanel] at (3.305,5.559) {(b)};
\end{tikzpicture}
  \caption{Sheets of multivalued inverses (\S\ref{subsec:multivalued}).  (a) The
    congruence of $\sqrt w$ over the circle $\abs w = 0.36$.  Through
    $[w, 1]$ pass the lines to $[\pm\zeta, 2]$, $\zeta^2 = w$, of opposite
    chirality (Example~\ref{ex:roots}).  Following the vermilion line while
    $w$ runs once around $\gamma$, its endpoint makes half a turn (green, in
    $\Pi_2$) and arrives at $[-\zeta, 2]$: the loop exchanges the two lines.
    The line changes colour over the positive real axis, where it has a focal
    point (dashed).  (b) Balanced screws (Proposition~\ref{prop:balanced}) for
    $f(y) = y^3 - 1.5y$ and $w = 0.45 + 0.55i$: the screw multipliers
    $1/f'(y_j)$ of the three lines of $R(\calK_f)$ through $[w, 1]$, coloured
    by the sign of their twist densities, add up to zero.}
  \label{fig:sheets}
\end{figure}

\begin{example}[Logarithm and roots]
  \label{ex:roots}
  For $\log$ ($X = \C$, $p = \exp$, $q = \mathrm{id}$), continuation once
  around $0$ adds $2\pi i$, the sheets differ by the boosts $B_{2\pi ik}$, and
  all the lines through $[w, 1]$ carry the same screw multiplier $1/w$:
  infinitely many sheets, indistinguishable to first order.  For $w^{1/m}$
  ($X = \C^\times$, $p(\zeta) = \zeta^m$, $q(\zeta) = \zeta$), the $m$ lines through
  $[w, 1]$ end at the points $[\zeta, 2]$ with $\zeta^m = w$ and carry the screw
  multipliers $dq/dp = \zeta/(mw)$, the vertices of a regular $m$-gon centred at
  $0$; continuation around $0$ rotates them by $e^{2\pi i/m}$, and their twist
  densities $\Im(\zeta/(mw))$ sum to zero.  For $\sqrt w$ the chirality of $L_\zeta$
  is $-\sgn\Im\zeta$.  So the two lines through $[w, 1]$, $w \notin [0, \infty)$,
  have opposite chirality, a loop around $0$ exchanges them, and a line
  followed once around the loop changes its chirality as it passes over the
  positive real axis, where it has a focal point (Figure~\ref{fig:sheets}(a)).
\end{example}

\begin{proposition}[Balanced screws]
  \label{prop:balanced}
  Let $f$ be a polynomial of degree $m \ge 2$, and let $w$ be a regular value
  of $f$, with preimages $y_1, \ldots, y_m$.  The $m$ lines of $R(\calK_f)$
  through $[w, 1]$ have screw multipliers $1/f'(y_j)$, and
  \[
    \sum_{j=1}^m \frac{1}{f'(y_j)} = 0 .
  \]
  In particular, their twist densities sum to zero.
\end{proposition}
\begin{proof}
  Write $f(y) = a_m y^m + a_{m-1}y^{m-1} + \cdots$.  By Vieta's formulas,
  $\sum_j y_j = -a_{m-1}/a_m$.  Since $m \ge 2$, only the constant term of
  $f(y) - w$ depends on $w$, so this sum does not depend on $w$.  Near a regular
  value the $y_j$ are holomorphic functions of $w$ with $y_j' = 1/f'(y_j)$, and
  differentiating the sum gives the claim.
\end{proof}

Figure~\ref{fig:sheets}(b) shows a cubic.  For $w^{1/m}$ this is the regular
$m$-gon of Example~\ref{ex:roots}.  For
$\log$, which is not the inverse of a polynomial, the screws over a point are
all equal instead of balanced.

\subsection{Holomorphic Families of Linkages}
\label{subsec:stack}

A holomorphic curve in $\C^n$ is a family of linkages, and its derivative
moves every vertex within its plane.  Slab by slab, the segments of the family
form graph congruences, so everything above applies between consecutive
planes.

\begin{proposition}[Holomorphic families are stacked congruences]
  \label{prop:stack}
  Let $X$ be a connected Riemann surface, $n \geq 2$, and
  $\Phi = (\Phi_1, \ldots, \Phi_n) : X \to \C^n$ holomorphic.  For
  $1 \leq k \leq n - 1$ the $k$-th segments of the linkages $\Lambda(\Phi(\zeta))$,
  $\zeta \in X$, lie on the lines of $\calK_{\Phi_k, \Phi_{k+1}}$ raised by $k - 1$.  Let
  $\zeta_0 \in X$ with $d\Phi_k(\zeta_0) \neq 0$ for $1 \leq k \leq n$, put
  $w_k = \Phi_k(\zeta_0)$, and let
  \[
    \lambda_k \;=\; \frac{d\Phi_{k+1}}{d\Phi_k}(\zeta_0) \;\in\; \C^\times,
    \qquad 1 \leq k \leq n - 1 .
  \]
  \begin{enumerate}[label=(\roman*)]
    \item Near $\zeta_0$ the $k$-th segments form the graph congruence of the
      holomorphic function $f_k = \Phi_{k+1} \circ \Phi_k^{-1}$ near $w_k$, raised by
      $k - 1$, and $f_k'(w_k) = \lambda_k$.  So Theorems~\ref{thm:CR-geometry}
      and~\ref{thm:screw} hold in the slab between $\Pi_k$ and $\Pi_{k+1}$, with
      $\lambda = \lambda_k$ and all heights raised by $k - 1$.  In particular the twist form there is $\abs w^2\,\Im\lambda_k$; for
      $\lambda_k \neq 1$ the waist lies at height $k + \Re\nu_k$, $\nu_k = 1/(1 - \lambda_k)$;
      and the segment over $w_k$ has a real focal point exactly when
      $\lambda_k \in \R \setminus \{1\}$, at height $k + \nu_k$.
    \item A tangent vector $u$ of $X$ at $\zeta_0$ moves the vertices with the
      velocities $v = d\Phi(\zeta_0)u$, and $v_{k+1} = \lambda_kv_k$.  So
      \[
        v \;=\; v_1\,\bigl(1,\ \lambda_1,\ \lambda_1\lambda_2,\ \ldots,\ \lambda_1\cdots\lambda_{n-1}\bigr),
      \]
      the same linkage up to the factor $v_1$ for every direction.  In the slab
      between $\Pi_k$ and $\Pi_{k+1}$ the motion has twist
      $\Im(\bar v_kv_{k+1}) = \abs{v_k}^2\,\Im\lambda_k$, of sign $\sgn\Im\lambda_k$ whatever
      the direction.
    \item Suppose that no $\lambda_k$ lies in $(-\infty, 0)$.  Then for $\zeta \neq \zeta_0$
      near $\zeta_0$ the two-strand linkage $(\Phi(\zeta), \Phi(\zeta_0))$ is braided,
      and in a chart its relative winding (Definition~\ref{def:relative-winding}) is
      \[
        \Theta\bigl(\Phi(\zeta), \Phi(\zeta_0)\bigr) \;=\;
        \sum_{k=1}^{n-1}\Arg\lambda_k + O\bigl(\abs{\zeta - \zeta_0}\bigr).
      \]
      All nearby linkages of the family wind about $\Lambda(\Phi(\zeta_0))$ in the same
      way.
    \item Conversely, let $U \subset \C$ be open and
      $\Phi = (\mathrm{id}, \Phi_2, \ldots, \Phi_n)$ of class $C^1$ on $U$, with
      $\Phi_2, \ldots, \Phi_{n-1}$ local diffeomorphisms, so that near every point
      the $k$-th segments form the graph congruence of the $C^1$ function
      $f_k = \Phi_{k+1} \circ \Phi_k^{-1}$, raised by $k - 1$.  Then $\Phi$ is
      holomorphic if and only if, in every slab and at every point, the twist
      form of this congruence is isotropic.
  \end{enumerate}
\end{proposition}
\begin{proof}
  The $k$-th segment of $\Lambda(\Phi(\zeta))$ joins $[\Phi_k(\zeta), k]$ to
  $[\Phi_{k+1}(\zeta), k + 1]$.
  (i) Since $d\Phi_k(\zeta_0) \neq 0$, $\Phi_k$ has a holomorphic inverse near $w_k$,
  so near $\zeta_0$ these segments join $[w, k]$ to $[f_k(w), k + 1]$; this is
  $\calK_{f_k}$ raised by $k - 1$.  By the chain rule $f_k'(w_k)$ is the screw
  multiplier $d\Phi_{k+1}/d\Phi_k$ of \S\ref{subsec:multivalued}.
  (ii) $v_k = d\Phi_k(\zeta_0)u$, so $v_{k+1} = \lambda_kv_k$.  For any $z, v \in \C^n$
  and $\varepsilon \in \R$, $\mathbf s_k(z + \varepsilon v) - \mathbf s_k(z) = [\varepsilon(v_{k+1} - v_k), 0]$,
  and Lemma~\ref{lem:det-horizontal} gives, as in \eqref{eq:moment}, the exact
  identity
  \[
    \det\bigl([\varepsilon v_k, 0],\; \mathbf s_k(z),\; \mathbf s_k(z + \varepsilon v)\bigr)
    \;=\; -\varepsilon^2\,\Im(\bar v_kv_{k+1}) .
  \]
  With $v_{k+1} = \lambda_kv_k$ this is $-\varepsilon^2\abs{v_k}^2\,\Im\lambda_k$, which is
  $-\varepsilon^2\,\tw_{f_k}(w_k; v_k)$ by Theorem~\ref{thm:CR-geometry}.
  (iii) In a chart, $d = \Phi(\zeta) - \Phi(\zeta_0)$ has entries
  $d_k = (\zeta - \zeta_0)\bigl(\Phi_k'(\zeta_0) + O(\abs{\zeta - \zeta_0})\bigr)$, which are nonzero
  for $\zeta \neq \zeta_0$ near $\zeta_0$, and $d_{k+1}/d_k = \lambda_k + O(\abs{\zeta - \zeta_0})$.
  Since $\lambda_k \notin (-\infty, 0]$, these ratios avoid $(-\infty, 0]$ for $\zeta$ near
  $\zeta_0$, so the pair is braided by Proposition~\ref{prop:collision}, and $\Arg$ is
  Lipschitz near each $\lambda_k$.
  (iv) If $\Phi$ is holomorphic, so is every $f_k$, and
  Theorem~\ref{thm:CR-geometry} gives isotropy.  Conversely, $\Phi_1 = \mathrm{id}$ is
  holomorphic.  If $\Phi_k$ is holomorphic, then near every point of
  $\Phi_k(U)$ the function $f_k$ is $C^1$, and complex differentiable by
  Theorem~\ref{thm:CR-geometry}, hence holomorphic; so $\Phi_{k+1} = f_k \circ \Phi_k$
  is holomorphic.  Induction on $k$ completes the proof.
\end{proof}

For $n = 2$ the proposition is the dictionary of \S\ref{subsec:multivalued}
with $p = \Phi_1$ and $q = \Phi_2$.  What holomorphy adds for $n \geq 3$ is that
the ratios $v_{k+1}/v_k$ do not depend on the direction of the motion.  For a
single direction $v$ at a single linkage $z$, the identity in the proof shows
that the $k$-th segments of $z$ and $z + \varepsilon v$ are coplanar exactly when $v_k$
and $v_{k+1}$ are real multiples of one another; otherwise they turn about each
other in the sense of $\sgn\Im(\bar v_kv_{k+1})$, which in general changes with $v$.

For the orbit family $\Phi_k = f^{k-1}$ of Remark~\ref{rem:readings}(c), on a
disc where no $f^{k-1}$ has a critical point, every slab carries the same
congruence $\calK_f$, $\lambda_k = f'(z_k)$ at the orbit $z_k = f^{k-1}(z_1)$, and
$v_k = (f^{k-1})'(z_1)\,u$.  At a fixed point $c$ with multiplier $\lambda \neq 0$
the velocity linkage is the spiral $u\,(1, \lambda, \ldots, \lambda^{n-1})$, and if
$\lambda \notin (-\infty, 0)$, the orbit linkages of the points $z_1$ near $c$ wind about the
vertical segment over $c$ through $(n - 1)\Arg\lambda + O(\abs{z_1 - c})$.  This is the
infinitesimal form of Proposition~\ref{prop:orbit}.

\clearpage
\part{Infinite Linkages and Operators}
\label{part:infinite}
\section{Infinite Linkages and Sequence Spaces}
\label{sec:sequences}

The linkage map makes sense for sequences.  A sequence
$z = (z_k)_{k \ge 1} \in \C^{\N}$, $\N = \{1, 2, 3, \ldots\}$, gives the infinite
chain $\Lambda(z) = P_1P_2P_3\cdots$ with $P_k = [z_k, k]$, which climbs the
planes $\Pi_1, \Pi_2, \ldots$ for ever.  This section asks what the spaces
\[
  \ell^1 = \Bigl\{z : \textstyle\sum_k \abs{z_k} < \infty\Bigr\},
  \qquad
  \ell^2 = \Bigl\{z : \textstyle\sum_k \abs{z_k}^2 < \infty\Bigr\}
\]
of complex sequences on $\N$ with the counting measure look like in this
picture.  Both conditions concern only the tail of the chain, the way it
approaches the height axis, and the point is to see exactly which features of
the tail they measure.  In brief: the norms measure the distance of the
vertices from the axis, which the shape of the chain determines only through
its whole tail; the isometries of $\ell^2$ see a single number, those of
$\ell^1$ the whole radial profile; the backward shift is a vertical
translation, whose eigenvectors are the spirals of \S\ref{subsec:shift} and
whose approximate eigenvectors are long pieces of helices; and twisting space
about the axis turns the moment of inertia into an average over twists, which
is Parseval's identity.  The last subsection allows $0 < p < 1$: there the
failure of local convexity is the fact that spreading a displacement over many
levels makes it large.  The functional analysis is classical; what the section
adds is its geometric reading.

\medskip\noindent\textbf{Notation.}
We write $c_0$ for the null sequences, $c$ for the convergent ones and
$\ell^\infty$ for the bounded ones, with the usual norms $\norm z_p$; thus
$\ell^1 \subset \ell^2 \subset c_0 \subset c \subset \ell^\infty$ and
$\norm z_\infty \le \norm z_2 \le \norm z_1$.  The quantities $\delta_k$,
$\Delta_k$, $\mathbf s_k$, $\ell_k$, $\theta_k$, $\tau_k$ of
\S\S\ref{sec:linkage}--\ref{sec:invariants} are defined for all $k \ge 1$.  On
$\C^{\N}$ let $S^*$ be the backward shift, $(S^*z)_k = z_{k+1}$, and $S$ the
forward shift, $(Sz)_1 = 0$ and $(Sz)_k = z_{k-1}$ for $k \ge 2$; the difference
operator is $D = S^* - I$, $(Dz)_k = \delta_k$.  We write $e_k$ for the unit
sequences, $r_k = \abs{z_k}$ for the \emph{radial profile}, the distances of the
vertices from the height axis, and $\ip{w}{z} = \sum_k \bar w_k z_k$, which by
\S\ref{subsec:linear-maps} is the sum of the plane-by-plane dot products of the
two chains' vertices plus $i$ times the sum of the signed areas they span.

\subsection{The Axis at Infinity}
\label{subsec:axis-infinity}

\begin{proposition}[The asymptote]
  \label{prop:asymptote}
  Let $z \in \C^{\N}$ and $c \in \C$.  Then $z_k \to c$ if and only if the
  distance from $P_k$ to the vertical line over $c$ tends to $0$, and then
  $\delta_k \to 0$, $\ell_k \to 1$ and $\theta_k \to 0$: the edges become
  vertical and the chain straightens.  A chain has at most one vertical
  asymptote, and $z \mapsto z + \kappa\one$ moves it by $\kappa$.  Hence $c_0$
  meets every $\G$-orbit in $c$ in exactly one $U(1)$-orbit.  In particular, the
  elements of $\G$ that preserve $\ell^p$ ($p < \infty$) are the rotations about
  the height axis, and the axis is intrinsic to every chain in $\ell^p$: it is
  the chain's asymptote.
\end{proposition}
\begin{proof}
  The distance from $P_k$ to the vertical line over $c$ is $\abs{z_k - c}$.  If
  $z_k \to c$, then $\delta_k \to 0$, so $\ell_k = (1 + \abs{\delta_k}^2)^{1/2} \to 1$
  and $\cos\theta_k \to 1$ by Proposition~\ref{prop:bending}.  Two distinct
  vertical lines are a positive distance apart.  If $z_k \to c$, the elements
  $e^{i\vartheta}z + \kappa\one$ of the $\G$-orbit of $z$ that lie in $c_0$ are
  those with $e^{i\vartheta}c + \kappa = 0$, that is, the
  $e^{i\vartheta}(z - c\one)$.
\end{proof}

\begin{proposition}[The shape determines the chain, unstably]
  \label{prop:unstable}
  Let $1 \le p < \infty$.
  \begin{enumerate}[label=(\roman*)]
    \item $D$ maps $\ell^p$ injectively into itself, with $\norm D = 2$, and the
      chain is recovered from its shape by $z_k = -\sum_{j \ge k}\delta_j$.
    \item The range of $D$ is dense in $\ell^p$ but not closed, so there is no
      constant $C$ with $\norm z_p \le C\norm{Dz}_p$.  For the \emph{plateau}
      $\mathbf p_N = e_1 + \cdots + e_N$, which runs vertically at distance $1$
      from the axis for $N$ levels and then returns to it in one edge,
      $\norm{\mathbf p_N}_p = N^{1/p}$ while $\norm{D\mathbf p_N}_p = 1$.
  \end{enumerate}
\end{proposition}
\begin{proof}
  (i) The kernel of $D$ on $\C^{\N}$ is $\C\one$, and $\one \notin \ell^p$.  Next,
  $\norm{Dz}_p \le \norm{S^*z}_p + \norm z_p \le 2\norm z_p$, and for
  $z = \sum_{k \le N}(-1)^k e_k$ one has $\norm{Dz}_p^p = 2^p(N - 1) + 1$ and
  $\norm z_p^p = N$.  Since $z_k \to 0$,
  $z_k = \lim_N (z_k - z_{N+1}) = -\lim_N \sum_{j=k}^{N}\delta_j$.
  (ii) The values for $\mathbf p_N$ are immediate.  If the range of $D$ were
  closed, $D$ would be an isomorphism onto it by the open mapping theorem, and
  such a $C$ would exist.  The annihilator of the range in the dual space
  ($\ell^q$ with $1/p + 1/q = 1$, or $\ell^\infty$ if $p = 1$) is the kernel of
  the adjoint $S - I$, which is $\{0\}$ because $Sw = w$ forces $w_1 = 0$ and
  $w_k = w_{k-1}$; so the range is dense.
\end{proof}

\subsection{Norms, Unit Balls and Symmetries}
\label{subsec:balls}

\begin{proposition}[The norms as geometry]
  \label{prop:norms}
  \begin{enumerate}[label=(\roman*)]
    \item $\norm z_2^2 = \sum_k r_k^2$ is the moment of inertia of the vertices,
      with unit masses, about the height axis; $\norm z_1 = \sum_k r_k$ is their
      total distance from it; and $\norm z_\infty = \sup_k r_k$ is the radius of
      the thinnest solid cylinder about the axis that contains $\Lambda(z)$.
    \item The closed unit ball of $\ell^1$ is the closed convex hull of the
      \emph{spikes} $e^{i\vartheta}e_k$, the chains that run up the axis and
      leave it only at height $k$, to reach distance $1$; the spikes are its
      extreme points.
    \item The extreme points of the closed unit ball of $\ell^\infty$ are the
      chains with every vertex on the unit cylinder $\{\abs w = 1\}$, among them
      the regular helices $(e^{i(k-1)\vartheta})_{k \ge 1}$.  The unit ball of
      $\ell^2$ is strictly convex.
  \end{enumerate}
\end{proposition}
\begin{proof}
  (i) A solid cylinder is convex, and the edges join vertices.  (ii) A $z$ with
  $\norm z_1 \le 1$ is the limit of the convex combinations
  $\sum_{k \le N}r_k\,(e^{i\arg z_k}e_k) + \bigl(1 - \sum_{k \le N}r_k\bigr)\cdot 0$,
  and $0 = \frac12\bigl(e_1 + (-e_1)\bigr)$.  If $\norm z_1 < 1$, or if $z$ has
  two nonzero entries, $z$ is the midpoint of two distinct points of the
  ball: perturb one entry, or move mass between two entries.  If
  $ce_k = \frac12(u + v)$ with $\abs c = 1$ and $\norm u_1, \norm v_1 \le 1$, then
  $u_k = v_k = c$, because $c$ is an extreme point of the closed disc, and the
  other entries of $u$ and $v$ vanish.  (iii) Each coordinate of an extreme
  point is an extreme point of the closed disc, and conversely.  Strict
  convexity of the ball of $\ell^2$ follows from the parallelogram law.
\end{proof}

\begin{theorem}[Isometries]
  \label{thm:isometries}
  \begin{enumerate}[label=(\roman*)]
    \item The linear isometries of $\ell^2$ onto itself are the unitary
      operators.  They act transitively on spheres: two chains in $\ell^2$ are
      related by one of them if and only if they have the same moment of
      inertia.
    \item The linear isometries $T$ of $\ell^1$ onto itself are the maps
      $(Tz)_k = c_k z_{\sigma(k)}$ with $\abs{c_k} = 1$ and $\sigma$ a bijection of
      $\N$: each vertex is rotated about the axis within its own plane, and the
      planes are permuted.  Two chains in $\ell^1$ are related by one of them if
      and only if their radial profiles agree up to a permutation of $\N$.  The
      same description holds in $\ell^p$ for $1 \le p < \infty$, $p \neq 2$
      \cite{Ban32, Lam58}.
    \item The only bounded linear maps of $\ell^p$, $1 \le p < \infty$, that act
      on every chain by an element of $\G$ are the rotations $e^{i\alpha}I$.
  \end{enumerate}
\end{theorem}
\begin{proof}
  (i) is standard.  (ii) $T$ maps the closed unit ball onto itself and hence
  permutes its extreme points, so by Proposition~\ref{prop:norms}(ii)
  $Te_k = c'_k e_{\pi(k)}$ with $\abs{c'_k} = 1$.  The map $\pi$ is injective,
  since $Te_k$ and $Te_l$ are not parallel for $k \neq l$, and surjective,
  since $T^{-1}$ has the same form.  By linearity and continuity
  $Tz = \sum_k c'_k z_k e_{\pi(k)}$, which is the stated form with
  $\sigma = \pi^{-1}$ and $c_k = c'_{\sigma(k)}$; such maps are clearly isometries
  onto.  (iii) If $Tz = e^{i\vartheta}z + \kappa\one$ with $z, Tz \in \ell^p$,
  then $\kappa\one \in \ell^p$, so $\kappa = 0$.  Thus every $z$ is an
  eigenvector of $T$, and then $T$ is a scalar, of modulus $1$.
\end{proof}

\begin{figure}[!t]
  \centering
\begin{tikzpicture}[line join=round]
\draw[lkgray!45, line width=0.35pt] (0.435,0.502) -- (0.447,0.51) -- (0.46,0.515) -- (0.472,0.519) -- (0.484,0.52) -- (0.497,0.519) -- (0.509,0.516) -- (0.521,0.51) -- (0.533,0.502) -- (0.545,0.493) -- (0.557,0.481) -- (0.568,0.467) -- (0.579,0.451) -- (0.589,0.433) -- (0.599,0.413) -- (0.609,0.391) -- (0.618,0.368) -- (0.626,0.343) -- (0.634,0.317) -- (0.641,0.289) -- (0.648,0.26) -- (0.654,0.23) -- (0.659,0.199) -- (0.663,0.168) -- (0.667,0.135) -- (0.67,0.102) -- (0.672,0.068) -- (0.673,0.034) -- (0.673,0) -- (0.673,-0.034) -- (0.672,-0.067) -- (0.67,-0.101) -- (0.667,-0.134) -- (0.663,-0.167) -- (0.659,-0.199) -- (0.654,-0.23) -- (0.648,-0.26) -- (0.642,-0.289) -- (0.634,-0.316) -- (0.627,-0.343) -- (0.618,-0.367) -- (0.609,-0.391) -- (0.6,-0.412) -- (0.59,-0.432) -- (0.579,-0.45) -- (0.568,-0.466) -- (0.557,-0.48) -- (0.545,-0.492) -- (0.534,-0.502) -- (0.521,-0.51) -- (0.509,-0.515) -- (0.497,-0.519) -- (0.485,-0.52) -- (0.472,-0.519) -- (0.46,-0.516) -- (0.448,-0.51) -- (0.436,-0.502) -- (0.424,-0.493) -- (0.412,-0.481) -- (0.401,-0.467) -- (0.39,-0.451) -- (0.38,-0.433) -- (0.37,-0.413) -- (0.36,-0.391) -- (0.351,-0.368) -- (0.342,-0.343) -- (0.335,-0.317) -- (0.327,-0.289) -- (0.321,-0.26) -- (0.315,-0.23) -- (0.31,-0.199) -- (0.306,-0.168) -- (0.302,-0.135) -- (0.299,-0.102) -- (0.297,-0.068) -- (0.296,-0.034) -- (0.295,0) -- (0.296,0.034) -- (0.297,0.067) -- (0.299,0.101) -- (0.302,0.134) -- (0.305,0.167) -- (0.31,0.199) -- (0.315,0.23) -- (0.321,0.26) -- (0.327,0.289) -- (0.334,0.316) -- (0.342,0.343) -- (0.351,0.367) -- (0.36,0.391) -- (0.369,0.412) -- (0.379,0.432) -- (0.39,0.45) -- (0.401,0.466) -- (0.412,0.48) -- (0.424,0.492) -- (0.435,0.502);
\draw[lkaxis, -{Stealth[length=1.6mm,width=1.2mm]}] (0.218,0) -- (4.311,0);
\draw[lkgray!45, line width=0.45pt] (0.484,0) -- (0.491,0.468);
\draw[lkgray!45, line width=0.45pt] (0.969,0) -- (1.062,-0.043);
\draw[lkgray!45, line width=0.45pt] (1.453,0) -- (1.247,0.062);
\draw[lkgray!45, line width=0.45pt] (1.938,0) -- (1.97,-0.128);
\draw[lkgray!45, line width=0.45pt] (2.422,0) -- (2.507,0.313);
\draw[lkgray!45, line width=0.45pt] (2.907,0) -- (2.872,-0.185);
\draw[lkgray, line width=0.9pt] (0.491,0.468) -- (1.062,-0.043) -- (1.247,0.062) -- (1.97,-0.128) -- (2.507,0.313) -- (2.872,-0.185) -- (3.391,0) -- (3.875,0);
\node[circle, fill=lkgray, inner sep=0pt, minimum size=2.4pt] at (0.491,0.468) {};
\node[circle, fill=lkgray, inner sep=0pt, minimum size=2.4pt] at (1.062,-0.043) {};
\node[circle, fill=lkgray, inner sep=0pt, minimum size=2.4pt] at (1.247,0.062) {};
\node[circle, fill=lkgray, inner sep=0pt, minimum size=2.4pt] at (1.97,-0.128) {};
\node[circle, fill=lkgray, inner sep=0pt, minimum size=2.4pt] at (2.507,0.313) {};
\node[circle, fill=lkgray, inner sep=0pt, minimum size=2.4pt] at (2.872,-0.185) {};
\node[circle, fill=lkgray, inner sep=0pt, minimum size=2.4pt] at (3.391,0) {};
\node[circle, fill=lkgray, inner sep=0pt, minimum size=2.4pt] at (3.875,0) {};
\node[font=\footnotesize, anchor=west] at (0.184,1.15) {(a) $z$};
\draw[lkgray!70, line width=0.4pt] (0.334,-3) -- (4.434,-3);
\fill[lkgray!70] (0.514,-3) rectangle (0.854,-2.145);
\node[font=\tiny, lkgray] at (0.684,-3.15) {1};
\fill[lkgray!70] (1.014,-3) rectangle (1.354,-2.525);
\node[font=\tiny, lkgray] at (1.184,-3.15) {2};
\fill[lkgray!70] (1.514,-3) rectangle (1.854,-1.955);
\node[font=\tiny, lkgray] at (1.684,-3.15) {3};
\fill[lkgray!70] (2.014,-3) rectangle (2.354,-2.715);
\node[font=\tiny, lkgray] at (2.184,-3.15) {4};
\fill[lkgray!70] (2.514,-3) rectangle (2.854,-2.288);
\node[font=\tiny, lkgray] at (2.684,-3.15) {5};
\fill[lkgray!70] (3.014,-3) rectangle (3.354,-2.62);
\node[font=\tiny, lkgray] at (3.184,-3.15) {6};
\node[font=\tiny, lkgray] at (3.684,-3.15) {7};
\node[font=\tiny, lkgray] at (4.184,-3.15) {8};
\node[font=\scriptsize] at (2.434,-3.55) {$\norm{\cdot}_1 = 3.95$, \ $\norm{\cdot}_2 = 1.76$};
\node[font=\scriptsize, anchor=east] at (0.284,-2.43) {$r_k$};
\draw[lkgray!45, line width=0.35pt] (5.685,0.502) -- (5.697,0.51) -- (5.71,0.515) -- (5.722,0.519) -- (5.734,0.52) -- (5.747,0.519) -- (5.759,0.516) -- (5.771,0.51) -- (5.783,0.502) -- (5.795,0.493) -- (5.807,0.481) -- (5.818,0.467) -- (5.829,0.451) -- (5.839,0.433) -- (5.849,0.413) -- (5.859,0.391) -- (5.868,0.368) -- (5.876,0.343) -- (5.884,0.317) -- (5.891,0.289) -- (5.898,0.26) -- (5.904,0.23) -- (5.909,0.199) -- (5.913,0.168) -- (5.917,0.135) -- (5.92,0.102) -- (5.922,0.068) -- (5.923,0.034) -- (5.923,0) -- (5.923,-0.034) -- (5.922,-0.067) -- (5.92,-0.101) -- (5.917,-0.134) -- (5.913,-0.167) -- (5.909,-0.199) -- (5.904,-0.23) -- (5.898,-0.26) -- (5.892,-0.289) -- (5.884,-0.316) -- (5.877,-0.343) -- (5.868,-0.367) -- (5.859,-0.391) -- (5.85,-0.412) -- (5.84,-0.432) -- (5.829,-0.45) -- (5.818,-0.466) -- (5.807,-0.48) -- (5.795,-0.492) -- (5.784,-0.502) -- (5.771,-0.51) -- (5.759,-0.515) -- (5.747,-0.519) -- (5.735,-0.52) -- (5.722,-0.519) -- (5.71,-0.516) -- (5.698,-0.51) -- (5.686,-0.502) -- (5.674,-0.493) -- (5.662,-0.481) -- (5.651,-0.467) -- (5.64,-0.451) -- (5.63,-0.433) -- (5.62,-0.413) -- (5.61,-0.391) -- (5.601,-0.368) -- (5.592,-0.343) -- (5.585,-0.317) -- (5.577,-0.289) -- (5.571,-0.26) -- (5.565,-0.23) -- (5.56,-0.199) -- (5.556,-0.168) -- (5.552,-0.135) -- (5.549,-0.102) -- (5.547,-0.068) -- (5.546,-0.034) -- (5.545,0) -- (5.546,0.034) -- (5.547,0.067) -- (5.549,0.101) -- (5.552,0.134) -- (5.555,0.167) -- (5.56,0.199) -- (5.565,0.23) -- (5.571,0.26) -- (5.577,0.289) -- (5.584,0.316) -- (5.592,0.343) -- (5.601,0.367) -- (5.61,0.391) -- (5.619,0.412) -- (5.629,0.432) -- (5.64,0.45) -- (5.651,0.466) -- (5.662,0.48) -- (5.674,0.492) -- (5.685,0.502);
\draw[lkaxis, -{Stealth[length=1.6mm,width=1.2mm]}] (5.468,0) -- (9.561,0);
\draw[lkblue!45, line width=0.45pt] (5.734,0) -- (5.822,0.518);
\draw[lkblue!45, line width=0.45pt] (6.219,0) -- (6.114,0.369);
\draw[lkblue!45, line width=0.45pt] (6.703,0) -- (6.69,-0.388);
\draw[lkblue!45, line width=0.45pt] (7.188,0) -- (7.146,0.233);
\draw[lkblue!45, line width=0.45pt] (7.672,0) -- (7.614,-0.133);
\draw[lkblue!45, line width=0.45pt] (8.157,0) -- (8.12,-0.12);
\draw[lkblue, line width=0.9pt] (5.822,0.518) -- (6.114,0.369) -- (6.69,-0.388) -- (7.146,0.233) -- (7.614,-0.133) -- (8.12,-0.12) -- (8.641,0) -- (9.125,0);
\node[circle, fill=lkblue, inner sep=0pt, minimum size=2.4pt] at (5.822,0.518) {};
\node[circle, fill=lkblue, inner sep=0pt, minimum size=2.4pt] at (6.114,0.369) {};
\node[circle, fill=lkblue, inner sep=0pt, minimum size=2.4pt] at (6.69,-0.388) {};
\node[circle, fill=lkblue, inner sep=0pt, minimum size=2.4pt] at (7.146,0.233) {};
\node[circle, fill=lkblue, inner sep=0pt, minimum size=2.4pt] at (7.614,-0.133) {};
\node[circle, fill=lkblue, inner sep=0pt, minimum size=2.4pt] at (8.12,-0.12) {};
\node[circle, fill=lkblue, inner sep=0pt, minimum size=2.4pt] at (8.641,0) {};
\node[circle, fill=lkblue, inner sep=0pt, minimum size=2.4pt] at (9.125,0) {};
\node[font=\footnotesize, anchor=west] at (5.434,1.15) {(b) an isometry of $\ell^1$};
\draw[lkgray!70, line width=0.4pt] (5.584,-3) -- (9.684,-3);
\fill[lkblue!70] (5.764,-3) rectangle (6.104,-1.955);
\node[font=\tiny, lkgray] at (5.934,-3.15) {1};
\fill[lkblue!70] (6.264,-3) rectangle (6.604,-2.145);
\node[font=\tiny, lkgray] at (6.434,-3.15) {2};
\fill[lkblue!70] (6.764,-3) rectangle (7.104,-2.288);
\node[font=\tiny, lkgray] at (6.934,-3.15) {3};
\fill[lkblue!70] (7.264,-3) rectangle (7.604,-2.525);
\node[font=\tiny, lkgray] at (7.434,-3.15) {4};
\fill[lkblue!70] (7.764,-3) rectangle (8.104,-2.62);
\node[font=\tiny, lkgray] at (7.934,-3.15) {5};
\fill[lkblue!70] (8.264,-3) rectangle (8.604,-2.715);
\node[font=\tiny, lkgray] at (8.434,-3.15) {6};
\node[font=\tiny, lkgray] at (8.934,-3.15) {7};
\node[font=\tiny, lkgray] at (9.434,-3.15) {8};
\node[font=\scriptsize] at (7.684,-3.55) {$\norm{\cdot}_1 = 3.95$, \ $\norm{\cdot}_2 = 1.76$};
\draw[lkgray!45, line width=0.35pt] (10.935,0.502) -- (10.947,0.51) -- (10.96,0.515) -- (10.972,0.519) -- (10.984,0.52) -- (10.997,0.519) -- (11.009,0.516) -- (11.021,0.51) -- (11.033,0.502) -- (11.045,0.493) -- (11.057,0.481) -- (11.068,0.467) -- (11.079,0.451) -- (11.089,0.433) -- (11.099,0.413) -- (11.109,0.391) -- (11.118,0.368) -- (11.126,0.343) -- (11.134,0.317) -- (11.141,0.289) -- (11.148,0.26) -- (11.154,0.23) -- (11.159,0.199) -- (11.163,0.168) -- (11.167,0.135) -- (11.17,0.102) -- (11.172,0.068) -- (11.173,0.034) -- (11.173,0) -- (11.173,-0.034) -- (11.172,-0.067) -- (11.17,-0.101) -- (11.167,-0.134) -- (11.163,-0.167) -- (11.159,-0.199) -- (11.154,-0.23) -- (11.148,-0.26) -- (11.142,-0.289) -- (11.134,-0.316) -- (11.127,-0.343) -- (11.118,-0.367) -- (11.109,-0.391) -- (11.1,-0.412) -- (11.09,-0.432) -- (11.079,-0.45) -- (11.068,-0.466) -- (11.057,-0.48) -- (11.045,-0.492) -- (11.034,-0.502) -- (11.021,-0.51) -- (11.009,-0.515) -- (10.997,-0.519) -- (10.985,-0.52) -- (10.972,-0.519) -- (10.96,-0.516) -- (10.948,-0.51) -- (10.936,-0.502) -- (10.924,-0.493) -- (10.912,-0.481) -- (10.901,-0.467) -- (10.89,-0.451) -- (10.88,-0.433) -- (10.87,-0.413) -- (10.86,-0.391) -- (10.851,-0.368) -- (10.842,-0.343) -- (10.835,-0.317) -- (10.827,-0.289) -- (10.821,-0.26) -- (10.815,-0.23) -- (10.81,-0.199) -- (10.806,-0.168) -- (10.802,-0.135) -- (10.799,-0.102) -- (10.797,-0.068) -- (10.796,-0.034) -- (10.795,0) -- (10.796,0.034) -- (10.797,0.067) -- (10.799,0.101) -- (10.802,0.134) -- (10.805,0.167) -- (10.81,0.199) -- (10.815,0.23) -- (10.821,0.26) -- (10.827,0.289) -- (10.834,0.316) -- (10.842,0.343) -- (10.851,0.367) -- (10.86,0.391) -- (10.869,0.412) -- (10.879,0.432) -- (10.89,0.45) -- (10.901,0.466) -- (10.912,0.48) -- (10.924,0.492) -- (10.935,0.502);
\draw[lkaxis, -{Stealth[length=1.6mm,width=1.2mm]}] (10.718,0) -- (14.811,0);
\draw[lkverm!45, line width=0.45pt] (11.953,0) -- (11.916,0.907);
\draw[lkverm, line width=0.9pt] (10.984,0) -- (11.469,0) -- (11.916,0.907) -- (12.438,0) -- (12.922,0) -- (13.407,0) -- (13.891,0) -- (14.375,0);
\node[circle, fill=lkverm, inner sep=0pt, minimum size=2.4pt] at (10.984,0) {};
\node[circle, fill=lkverm, inner sep=0pt, minimum size=2.4pt] at (11.469,0) {};
\node[circle, fill=lkverm, inner sep=0pt, minimum size=2.4pt] at (11.916,0.907) {};
\node[circle, fill=lkverm, inner sep=0pt, minimum size=2.4pt] at (12.438,0) {};
\node[circle, fill=lkverm, inner sep=0pt, minimum size=2.4pt] at (12.922,0) {};
\node[circle, fill=lkverm, inner sep=0pt, minimum size=2.4pt] at (13.407,0) {};
\node[circle, fill=lkverm, inner sep=0pt, minimum size=2.4pt] at (13.891,0) {};
\node[circle, fill=lkverm, inner sep=0pt, minimum size=2.4pt] at (14.375,0) {};
\node[font=\footnotesize, anchor=west] at (10.684,1.15) {(c) a unitary map};
\draw[lkgray!70, line width=0.4pt] (10.834,-3) -- (14.934,-3);
\node[font=\tiny, lkgray] at (11.184,-3.15) {1};
\node[font=\tiny, lkgray] at (11.684,-3.15) {2};
\fill[lkverm!70] (12.014,-3) rectangle (12.354,-1.332);
\node[font=\tiny, lkgray] at (12.184,-3.15) {3};
\node[font=\tiny, lkgray] at (12.684,-3.15) {4};
\node[font=\tiny, lkgray] at (13.184,-3.15) {5};
\node[font=\tiny, lkgray] at (13.684,-3.15) {6};
\node[font=\tiny, lkgray] at (14.184,-3.15) {7};
\node[font=\tiny, lkgray] at (14.684,-3.15) {8};
\node[font=\scriptsize] at (12.934,-3.55) {$\norm{\cdot}_1 = 1.76$, \ $\norm{\cdot}_2 = 1.76$};
\end{tikzpicture}
  \caption{Isometries (Theorem~\ref{thm:isometries}), with the radial profile of
    each chain below it.  (a) A chain $z$ with six vertices off the axis.
    (b) An isometry of $\ell^1$ rotates each vertex within its own plane and
    permutes the planes: the profile is rearranged, here into decreasing order,
    and both norms are unchanged.  (c) A unitary map that takes $z$ to a
    multiple of $e_3$ keeps only the moment of inertia: the chain becomes a
    single spike, with the same $\norm\cdot_2$ and a smaller $\norm\cdot_1$.}
  \label{fig:isometries}
\end{figure}
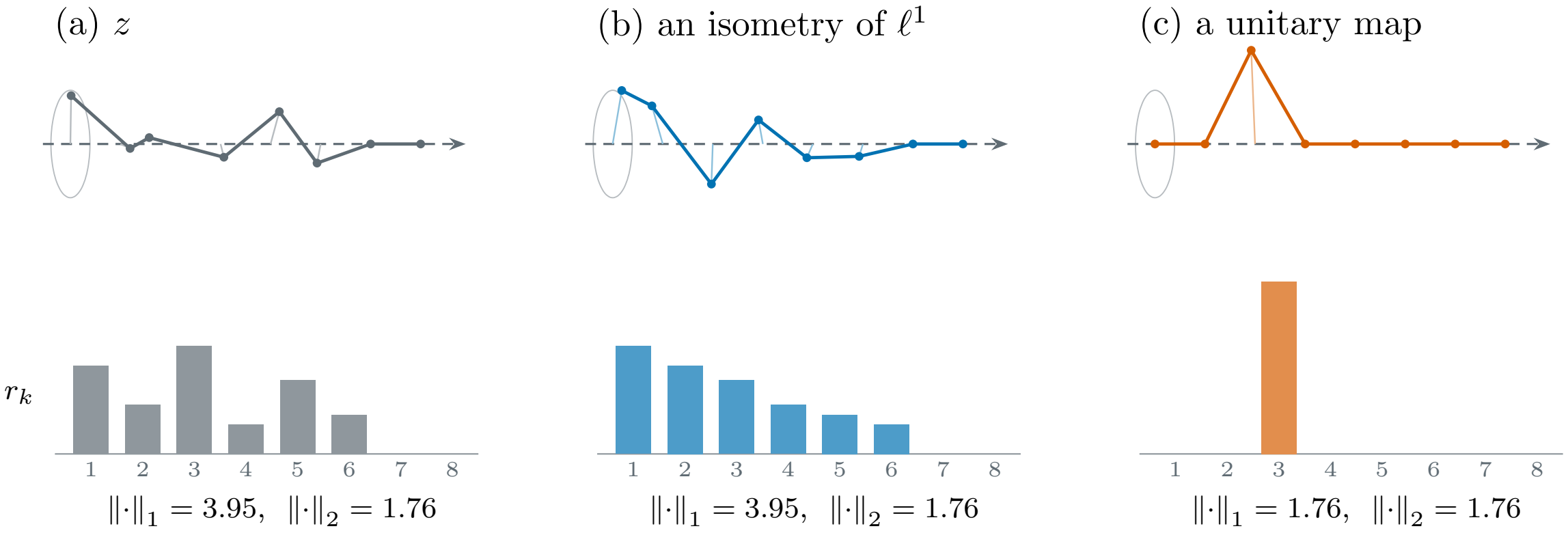

\begin{remark}[The hierarchy of \S\ref{sec:invariant-hierarchy} at $n = \infty$]
  \label{rem:hierarchy-infinity}
  The isometries of $\ell^1$ are unitary on $\ell^2$, and the rotations about
  the axis are isometries of both, so
  \[
    U(\ell^2) \;\supset\; \mathrm{Iso}(\ell^1) = \T^{\N} \rtimes \mathrm{Sym}(\N)
    \;\supset\; U(1)
  \]
  realizes, at $n = \infty$, the hierarchy of \S\ref{sec:invariant-hierarchy}.
  The geometry of $\ell^2$ sees one number, the moment of inertia; that of
  $\ell^1$ sees the radial profile up to rearrangement, which is the
  $\T^n$-level of the hierarchy enlarged by the permutations of the planes;
  and only the rotations see the shape (Figure~\ref{fig:isometries}).
\end{remark}

\subsection{The Shape of the Tail}
\label{subsec:tail-shape}

\begin{figure}[!t]
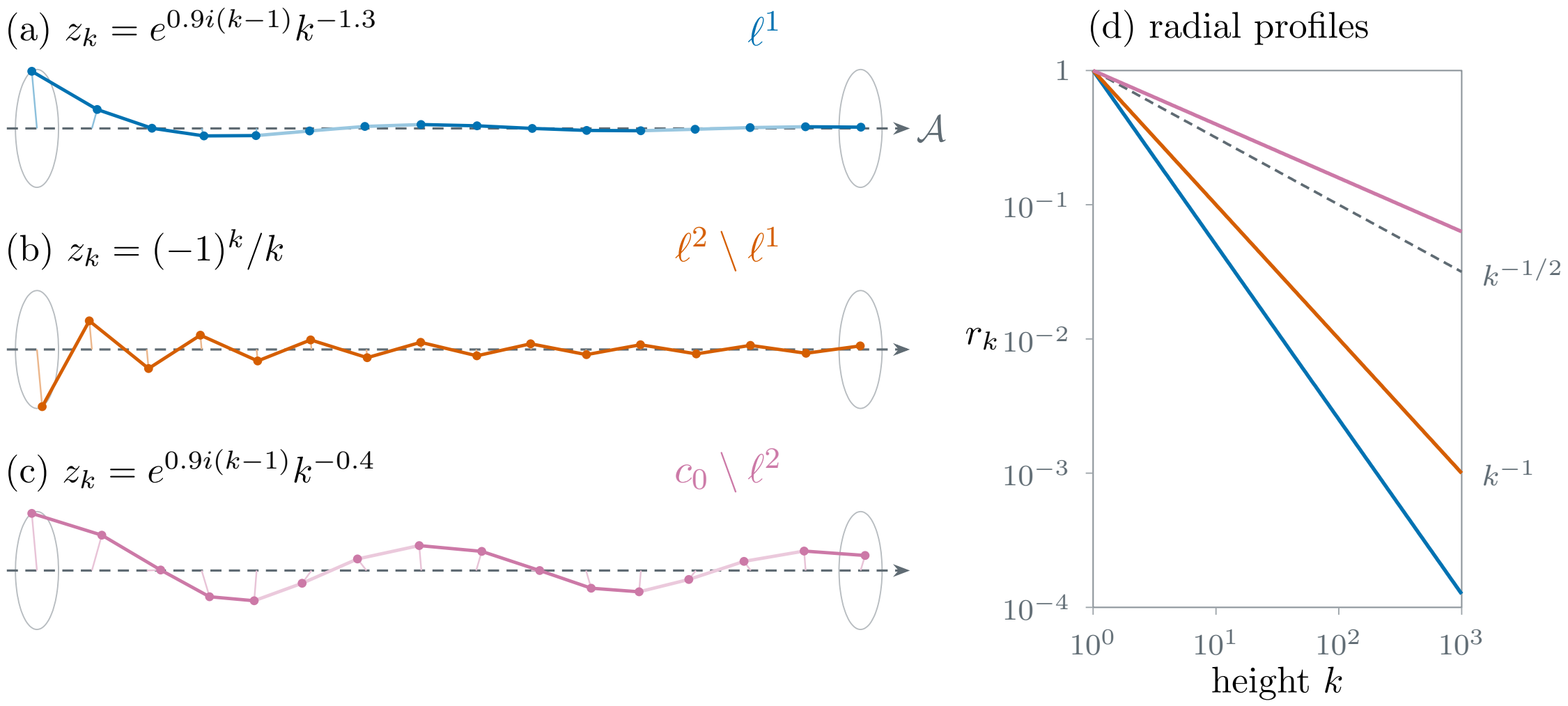

  \centering

  \caption{Tails of infinite linkages, drawn with the height axis $\calA$ running to
    the right.  Thin lines join each vertex to the axis, so their lengths are the
    radial profile $r_k$; edges behind the axis are drawn faint.  (a) A spiral
    with $r_k = k^{-1.3}$, in $\ell^1$.  (b) The planar zigzag $(-1)^k/k$ of
    Theorem~\ref{thm:tail-shape}, in $\ell^2$ but not in $\ell^1$: its shadow
    and its total curvature are infinite.  (c) A spiral with $r_k = k^{-0.4}$, in
    $c_0$ but not in $\ell^2$.  (d) The three radial profiles on logarithmic
    axes.  A profile bounded by $Ck^{-1-\epsilon}$ lies in $\ell^1$, one bounded
    by $Ck^{-1/2-\epsilon}$ in $\ell^2$; the zigzag lies on the line $k^{-1}$
    itself.}
  \label{fig:tails}
\end{figure}

\begin{theorem}[Shape at infinity]
  \label{thm:tail-shape}
  Let $z \in c_0$.
  \begin{enumerate}[label=(\roman*)]
    \item The \emph{excess length} $\sum_k (\ell_k - 1)$ of $\Lambda(z)$ is finite
      if and only if $Dz \in \ell^2$, and it is at most $\frac12\norm{Dz}_2^2$.
    \item The \emph{shadow} $\pi(\Lambda(z))$, the polygon $z_1z_2z_3\cdots$ in
      $\C$, has length $\norm{Dz}_1$.
    \item The \emph{total curvature} $\sum_k\theta_k$ is finite if and only if
      $D^2z \in \ell^1$, and $\sum_k\theta_k^2 < \infty$ if and only if
      $D^2z \in \ell^2$.
  \end{enumerate}
  Consequently, if $z \in \ell^1$, then the excess length, the length of the
  shadow and the total curvature are finite; if $z \in \ell^2$, only the excess
  length and $\sum_k\theta_k^2$ need be.  The planar zigzag $z_k = (-1)^k/k$ lies
  in $\ell^2$, and its shadow and total curvature are infinite
  (Figure~\ref{fig:tails}(b)).
\end{theorem}
\begin{proof}
  (i) $\ell_k - 1 = \abs{\delta_k}^2/(\ell_k + 1)$, and $\ell_k \to 1$ by
  Proposition~\ref{prop:asymptote}.  (ii) is the definition of the length of a
  polygon.  (iii) By Lemma~\ref{lem:normal},
  $\abs{\mathbf n_k}^2 = \abs{\Delta_k}^2 + \Im(\bar\delta_k\delta_{k+1})^2$, and
  $\Im(\bar\delta_k\delta_{k+1}) = \Im(\bar\delta_k\Delta_k)$; hence
  $\abs{\Delta_k} \le \abs{\mathbf n_k} \le \ell_k\abs{\Delta_k}$ and
  \[
    \frac{\abs{\Delta_k}}{\ell_k\ell_{k+1}} \;\le\; \sin\theta_k
    \;\le\; \frac{\abs{\Delta_k}}{\ell_{k+1}} .
  \]
  Since $\ell_k \to 1$ and $\theta_k \to 0$, the ratio $\theta_k/\abs{\Delta_k}$
  tends to $1$ along the $k$ with $\Delta_k \neq 0$, and $\theta_k = 0$ when
  $\Delta_k = 0$ (Corollary~\ref{cor:bending-range}); compare the series.  For
  the consequences, note that $D$ is bounded on $\ell^1$ and on $\ell^2$, and
  that $\ell^1 \subset \ell^2$.  For the zigzag,
  $\abs{\delta_k} = \frac1k + \frac1{k+1}$ and
  $\abs{\Delta_k} = \frac1k + \frac2{k+1} + \frac1{k+2}$.
\end{proof}

The norms, however, measure the radial profile, and the shape determines the
profile only through the tail sums $z_k = -\sum_{j \ge k}\delta_j$.  The next
theorem bounds the profile by the shape weighted by height.

\begin{theorem}[Distance to the axis from the shape]
  \label{thm:hardy}
  Let $z \in c_0$.  Then $r_k \le \sum_{j \ge k}\abs{\delta_j}$, the length of the
  shadow of the part of $\Lambda(z)$ above height $k$, and
  \[
    \norm z_1 \;\le\; \sum_k k\,\abs{\delta_k},
    \qquad
    \norm z_2 \;\le\; 2\Bigl(\sum_k k^2\abs{\delta_k}^2\Bigr)^{1/2} .
  \]
  When its right-hand side is finite, the first inequality is an equality if
  and only if all nonzero $\delta_k$ have the same argument, that is, if the
  shadow is a segment run through monotonically towards $0$.  (When both sides
  are infinite there is nothing to characterize: the zigzag
  $z_k = (-1)^k/k$ has $\norm z_1 = \sum_k k\abs{\delta_k} = \infty$.)  The constant $2$ in the second is sharp.  Neither
  inequality can be reversed: for the spike $e_n$, $n \ge 2$, the left-hand
  sides equal $1$, while the right-hand sides grow linearly in $n$.
\end{theorem}
\begin{proof}
  By Proposition~\ref{prop:unstable}(i), $r_k = \abs{\sum_{j \ge k}\delta_j}
  \le \sum_{j \ge k}\abs{\delta_j} =: a^+_k$, and $\sum_k a^+_k = \sum_j j\abs{\delta_j}$.
  If $\sum_j j\abs{\delta_j} < \infty$, equality of the sums forces $r_k = a^+_k$ for
  every $k$, and equality $r_k = a^+_k$ for every $k$ holds exactly when the
  nonzero $\delta_j$ share one argument.  For the second inequality it suffices to show
  $\sum_k (a^+_k)^2 \le 4\sum_k k^2a_k^2$ for $a_k = \abs{\delta_k}$, and by
  monotone convergence we may assume that only finitely many $a_k$ are
  nonzero.  Then $(a^+_m)^2 - (a^+_{m+1})^2 = a_m(a^+_m + a^+_{m+1}) \le 2a_ma^+_m$,
  so by the Cauchy--Schwarz inequality
  \[
    \sum_k (a^+_k)^2 = \sum_m m\bigl((a^+_m)^2 - (a^+_{m+1})^2\bigr)
    \le 2\sum_m m\,a_m\,a^+_m
    \le 2\Bigl(\sum_m m^2a_m^2\Bigr)^{1/2}\Bigl(\sum_m (a^+_m)^2\Bigr)^{1/2} .
  \]
  This is Copson's inequality \cite{Cop28}, the dual form of Hardy's
  \cite{HLP52}; the choice $a_j = j^{-3/2-\epsilon}$ with $\epsilon \to 0$ shows
  that $2$ is sharp.  For $e_n$, $\delta_{n-1} = 1$ and $\delta_n = -1$.
\end{proof}

\begin{proposition}[Finite geometry outside $\ell^2$]
  \label{prop:power}
  For $\alpha > 0$, the planar chain $z_k = k^{-\alpha}$ has finite excess
  length, shadow length and total curvature.  It lies in $\ell^1$ if and only if
  $\alpha > 1$, and in $\ell^2$ if and only if $\alpha > \frac12$.  So these
  three quantities can be finite outside $\ell^2$, and by
  Theorem~\ref{thm:tail-shape} they can be infinite inside $\ell^2$.
\end{proposition}
\begin{proof}
  $\delta_k = -\alpha k^{-\alpha-1}(1 + O(1/k))$ and
  $\Delta_k = \alpha(\alpha + 1)k^{-\alpha-2}(1 + O(1/k))$; apply
  Theorem~\ref{thm:tail-shape}.
\end{proof}

So membership in $\ell^1$ or $\ell^2$ is not a summability condition on the
Frenet data (Figure~\ref{fig:tails}).  It is a property of the radial profile, which the shape
determines only globally, through the tail sums.  For chains whose shadow runs
straight and monotonically towards $0$, such as $k^{-\alpha}$, the first
inequality of Theorem~\ref{thm:hardy} is an equality.  Oscillating chains can
lie in $\ell^1$ or $\ell^2$ by cancellation in their tail sums even when the
right-hand sides diverge: $z_k = (-1)^k/k^2$ lies in $\ell^1$, and the zigzag
$(-1)^k/k$ in $\ell^2$, although $k\abs{\delta_k}$ does not tend to $0$ for the
zigzag and is not summable for the other.

\subsection{The Shift: Spirals and Helices}
\label{subsec:shift}

\begin{figure}[!t]
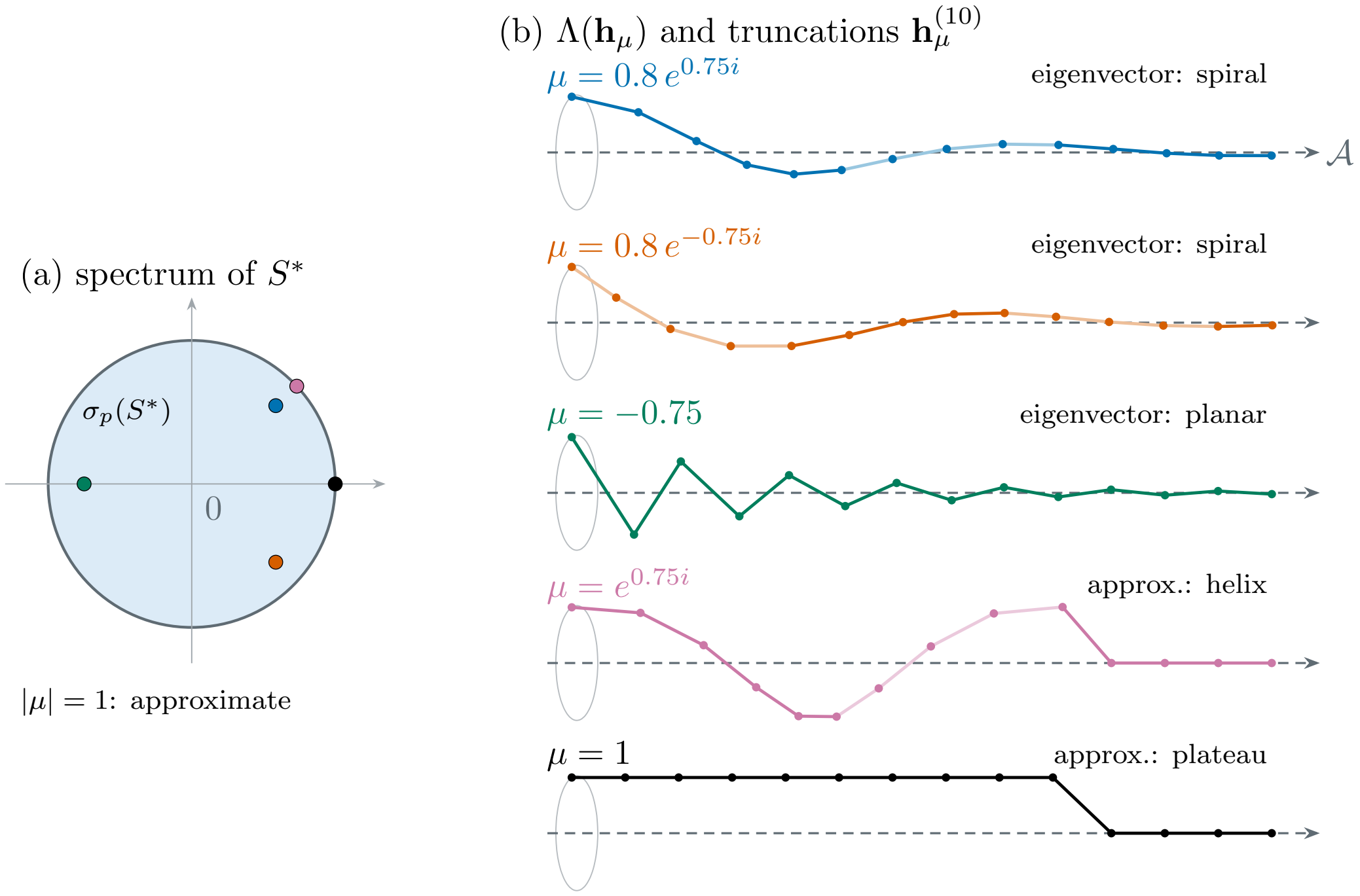

  \centering

  \caption{The backward shift (Theorem~\ref{thm:backward-shift}).  (a) Its
    spectrum is the closed unit disc: the interior consists of eigenvalues, the
    circle of approximate eigenvalues; the dots mark the values of $\mu$ used in
    (b).  (b) For $\abs\mu < 1$ the eigenvector $\mathbf h_\mu = (\mu^{k-1})$ is a
    spiral into the axis, carried into itself by the screw-dilation
    $[w, h] \mapsto [\mu w, h + 1]$; the spirals for $\mu$ and $\bar\mu$ have
    opposite handedness, as the faint back edges show, and real $\mu$ gives a
    planar chain.  For $\abs\mu = 1$ the truncation $\mathbf h_\mu^{(10)}$ is a
    piece of a regular helix, and for $\mu = 1$ a plateau; these are
    approximate eigenvectors.}
  \label{fig:shiftspec}
\end{figure}

\begin{theorem}[The backward shift]
  \label{thm:backward-shift}
  Let $1 \le p < \infty$.
  \begin{enumerate}[label=(\roman*)]
    \item $\Lambda(S^*z)$ is $\Lambda(z)$ without its first edge, lowered by one
      level, and $\Lambda(Sz)$ is $\Lambda(z)$ raised by one level and preceded by
      the vertex $[0, 1]$ on the axis.  $S$ is an isometry of $\ell^p$, $S^*$ is
      a contraction, and $D = S^* - I$.
    \item The eigenvectors of $S^*$ are the nonzero multiples of the
      geometric sequences $\mathbf h_\mu = (\mu^{k-1})_{k \ge 1}$, for which
      $S^*\mathbf h_\mu = \mu\mathbf h_\mu$; and $\mathbf h_\mu \in \ell^p$ if and only
      if $\abs\mu < 1$.  The chain
      $\Lambda(\mathbf h_\mu)$ is carried into itself, shifted by one edge, by the
      screw-dilation $[w, h] \mapsto [\mu w, h + 1]$: it is the orbit linkage of
      $w \mapsto \mu w$ (\S\ref{subsec:fixed}), and its vertices lie on the horn
      $r = \abs\mu^{h-1}$ about the axis.  It is planar if $\mu \in \R$, and
      otherwise every $\theta_k \neq 0$ and $\sgn\tau_k = \sgn\Im\mu$.
    \item Let $\abs\mu = 1$.  For $\mu \neq 1$, $\mathbf h_\mu$ is a regular discrete
      helix on the unit cylinder (a planar zigzag if $\mu = -1$), with constant
      $\ell_k$, $\theta_k$ and $\tau_k$; for $\mu = 1$ it is the vertical line
      $\one$.  It is bounded but not in $\ell^p$.  Its truncations
      $\mathbf h_\mu^{(N)} = \sum_{k \le N}\mu^{k-1}e_k$ satisfy
      $\norm{(S^* - \mu)\mathbf h_\mu^{(N)}}_p = 1$ and
      $\norm{\mathbf h_\mu^{(N)}}_p = N^{1/p}$, so $\mu$ is an approximate eigenvalue.
      Hence the spectrum of $S^*$ is the closed unit disc: its interior consists
      of eigenvalues, with spirals as eigenvectors, and its boundary of
      approximate eigenvalues, with long pieces of helices as approximate
      eigenvectors (Figure~\ref{fig:shiftspec}).
    \item For $\mu = 1$ the truncations are the plateaus of
      Proposition~\ref{prop:unstable}, pieces of the vertical line at distance
      $1$ from the axis.  So the instability found there is the
      statement that $0$ lies on the boundary of the spectrum of
      $D = S^* - I$, the disc of radius $1$ about $-1$.
  \end{enumerate}
\end{theorem}
\begin{proof}
  (i) is immediate from $P_k = [z_k, k]$.  (ii) $S^*z = \mu z$ means
  $z_{k+1} = \mu z_k$, and the screw-dilation maps $[\mu^{k-1}, k]$ to
  $[\mu^k, k + 1]$.  The rest is the computation after
  Proposition~\ref{prop:orbit}: $\delta_{k+1} = \mu\delta_k$ and
  $\Delta_k = (\mu - 1)\delta_k$, so
  $\Im(\bar\Delta_k\Delta_{k+1}) = \abs{\Delta_k}^2\Im\mu$, with $\Delta_k \neq 0$ for
  $\mu \neq 0, 1$; and for real $\mu$ the hodograph lies on the line $\R\delta_1$
  (Proposition~\ref{prop:planar}).  (iii) For $\abs\mu = 1$ the screw-dilation is
  a rigid screw motion, which maps each edge to the next.  The truncations
  satisfy $(S^* - \mu)\mathbf h_\mu^{(N)} = -\mu^N e_N$.  Since $S^*$ is a
  contraction, its spectrum lies in the closed disc; it contains the open disc
  by (ii), and the circle by what was just shown.  (iv) $\mathbf h_1 = \one$ and
  $\mathbf h_1^{(N)} = \mathbf p_N$, and $\sigma(S^* - I) = \sigma(S^*) - 1$.
\end{proof}


\subsection{Twisting and Duality}
\label{subsec:twisting}

For $\vartheta \in \R$ let $U_\vartheta = \diag\bigl(e^{i(k-1)\vartheta}\bigr)_{k \ge 1}$,
an element of the torus $\T^{\N}$ (\S\ref{subsec:diag-torus}).  It rotates the
vertex $P_k$ about the axis through $(k - 1)\vartheta$, so on vertices it is the
\emph{twist} $[w, h] \mapsto [e^{i(h-1)\vartheta}w, h]$ of $\R^3$, which turns each
plane $\Pi_h$ through an angle proportional to its height.  For $z \in \ell^1$ put
\[
  F_z(e^{i\vartheta}) \;=\; \sum_k z_k\,e^{i(k-1)\vartheta}
  \;=\; \sum_k (U_\vartheta z)_k \;=\; \ip{\mathbf h_{e^{-i\vartheta}}}{z},
\]
the sum of the vertices of the twisted chain, or equivalently the pairing of
$z$ with the regular helix $\mathbf h_{e^{-i\vartheta}}$ of
Theorem~\ref{thm:backward-shift}.

\begin{theorem}[Twisting and the moment of inertia]
  \label{thm:parseval}
  \begin{enumerate}[label=(\roman*)]
    \item If $z \in \ell^1$, the twisted vertex sums converge absolutely and
      uniformly in $\vartheta$; $F_z$ is continuous, $\abs{F_z} \le \norm z_1$, and
      $F_z$ determines $z$.
    \item If $z \in \ell^2$, the series converges in $L^2(d\vartheta/2\pi)$, and
      \[
        \frac{1}{2\pi}\int_0^{2\pi}\abs{F_z(e^{i\vartheta})}^2\,d\vartheta
        \;=\; \norm z_2^2 :
      \]
      the moment of inertia of a chain about its axis is the mean square, over
      all twist rates, of the vertex sum of the twisted chain.
  \end{enumerate}
\end{theorem}
\begin{proof}
  (i) follows from the Weierstrass test, and
  $z_k = \frac{1}{2\pi}\int_0^{2\pi}F_z(e^{i\vartheta})\,e^{-i(k-1)\vartheta}\,d\vartheta$.
  (ii) is Parseval's identity for the orthonormal system
  $(e^{i(k-1)\vartheta})_{k \ge 1}$ in $L^2(d\vartheta/2\pi)$.
\end{proof}

\begin{remark}[Spirals as reproducing kernels; almost every twist]
  \label{rem:hardy-space}
  For $\abs\zeta < 1$, $F_z(\zeta) = \sum_k z_k\zeta^{k-1} = \ip{\mathbf h_{\bar\zeta}}{z}$
  is the vertex sum after the screw-dilation $[w, h] \mapsto [\zeta^{h-1}w, h]$,
  and $F_{S^*z} = (F_z - F_z(0))/\zeta$.  So $z \mapsto F_z$ identifies $\ell^2$ with
  the Hardy space $H^2$ of the disc and $\ell^1$ with the algebra of power series
  with absolutely summable coefficients; it takes the backward shift to the
  backward shift of function theory, and the spirals $\mathbf h_{\bar\zeta}$ to the
  reproducing kernels of $H^2$.  The untwisted vertex sum of a chain in
  $\ell^2$ may diverge ($z_k = 1/k$), but by Carleson's theorem the twisted
  vertex sums converge for almost every $\vartheta$ \cite{Car66}.
\end{remark}

\begin{proposition}[Escaping spikes]
  \label{prop:schur}
  The spikes $e_n$, which leave the axis only at height $n$, converge weakly to
  $0$ in $\ell^2$ as $n \to \infty$: every $w \in \ell^2$ is asymptotic to the
  axis, so $\ip{w}{e_n} = \bar w_n \to 0$.  In $\ell^1$ they do not converge
  weakly: the dual space $\ell^\infty$ contains the vertical line $\one$ at
  distance $1$ from the axis, and $\ip{\one}{e_n} = 1$ for all $n$.  The vertex
  sum $z \mapsto \ip{\one}{z} = \sum_k z_k$, which for finite $n$ is $n$ times
  the common mode of \S\ref{sec:spectral}, is continuous on $\ell^1$ but not on
  $\ell^2$.  More generally, every weakly convergent sequence in $\ell^1$
  converges in norm \cite{Sch21}.
\end{proposition}
\begin{proof}
  By the Riesz representation theorem the continuous functionals on $\ell^2$
  are the $\ip{w}{\cdot}$ with $w \in \ell^2$, and $w_n \to 0$.  On $\ell^1$,
  $\abs{\sum_k z_k} \le \norm z_1$, and $\ip{\one}{e_n} = 1$; a weak limit of the
  $e_n$ would have to be $0$, since their coordinates tend to $0$.  On $\ell^2$,
  the unit vectors $N^{-1/2}\mathbf p_N$ have vertex sum $N^{1/2}$.  The last
  statement is Schur's theorem.
\end{proof}

Geometrically, the dual of $\ell^1$ contains chains that stay away from the
axis for ever, such as vertical lines and helices, and they detect mass
escaping up an $\ell^1$ chain; in $\ell^2$, which is its own dual, every test
chain is asymptotic to the axis and eventually stops seeing a spike that moves
up.

\subsection{Local Convexity and Spreading}
\label{subsec:convexity}

The definitions make sense for every $0 < p < \infty$: $\ell^p$ consists of the
$z$ with $\sum_k r_k^p < \infty$, and $\norm z_p = (\sum_k r_k^p)^{1/p}$ depends only
on the radial profile.  For $p < 1$ this is not a norm but a quasi-norm, and the
topology of $\ell^p$ is given by the complete invariant metric
$d_p(z, w) = \sum_k \abs{z_k - w_k}^p$, which charges $\rho^p$ for moving one
vertex a horizontal distance $\rho$.  For $p < 1$ this cost is concave, so it is
cheaper to move one vertex far than many vertices a little; for $p > 1$ it is
convex, and the reverse holds.  The exponent $p = 1$ therefore separates two
regimes, concentration and spreading, and local convexity is on the side of
spreading.

\begin{figure}[!t]
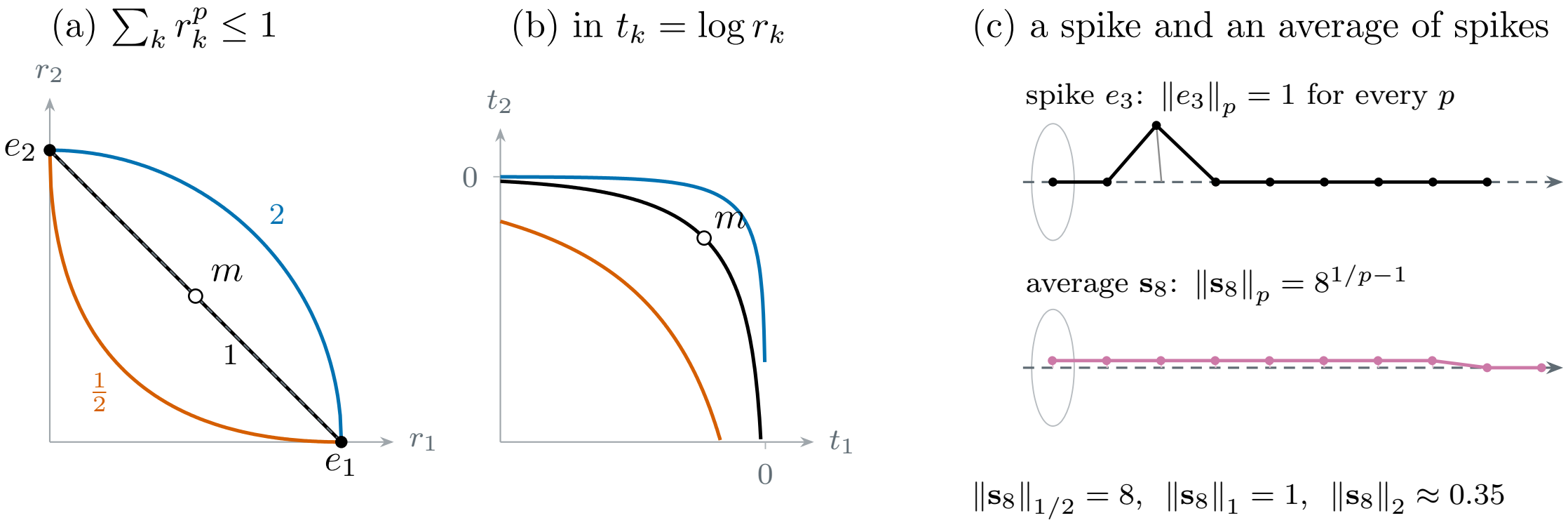

  \centering

  \caption{Local convexity (Theorem~\ref{thm:convexity},
    Remark~\ref{rem:log-convex}).  (a) The radial profiles $(r_1, r_2)$ of the
    unit balls of $\ell^p$ for $p = \frac12, 1, 2$.  The spikes $e_1$, $e_2$ lie on
    every unit sphere; their midpoint $m = \frac12(e_1 + e_2)$ lies inside the
    ball for $p = 2$, on its boundary for $p = 1$, and outside it for
    $p = \frac12$, whose ball is not convex.  (b) The same balls in the logarithms
    $t_k = \log r_k$ of the distances to the axis, where all three are convex.
    (c) The spike $e_3$ has size $1$ in every $\ell^p$; the average
    $\mathbf s_8$ of the first eight spikes, a plateau of height $\frac18$, has size
    $8^{1/p - 1}$.  Spreading makes a chain small for $p > 1$ and large for
    $p < 1$.}
  \label{fig:convexity}
\end{figure}

\begin{theorem}[Spreading and local convexity]
  \label{thm:convexity}
  Let $0 < p < \infty$, let $B_p = \{\norm z_p \le 1\}$, and let
  $\mathbf s_N = \frac1N(e_1 + \cdots + e_N)$ be the average of the first $N$ spikes,
  the plateau of height $\frac1N$ over $N$ levels.  Every spike has
  $\norm{e_k}_p = 1$, while $\norm{\mathbf s_N}_p = N^{1/p - 1}$.
  \begin{enumerate}[label=(\roman*)]
    \item If $p \ge 1$, then $B_p$ is convex: the vertex-wise average of chains
      is never larger than the larger of them.  For $p > 1$, spreading a
      displacement over many levels makes it small: $\norm{\mathbf s_N}_p \to 0$.
    \item If $0 < p < 1$, the average of two spikes already leaves $B_p$, since
      $\norm{\frac12(e_1 + e_2)}_p = 2^{1/p - 1} > 1$, and spreading makes chains
      large: $\norm{\mathbf s_N}_p \to \infty$.  Hence no convex neighbourhood of $0$
      in $\ell^p$ is bounded, and $\ell^p$ is not locally convex
      (Figure~\ref{fig:convexity}).
    \item If $0 < p < 1$, then $\norm z_1 \le \norm z_p$, and the convex hull of the
      open unit ball of $\ell^p$ is $\{z \in \ell^p : \norm z_1 < 1\}$: averaging
      chains of $\ell^p$-size less than $1$ produces exactly the chains in $\ell^p$
      whose vertices have total distance less than $1$ from the axis.
  \end{enumerate}
\end{theorem}
\begin{proof}
  $\norm{\mathbf s_N}_p^p = N\cdot N^{-p}$.  (i) is Minkowski's inequality.
  (ii) If $U$ is a convex neighbourhood of $0$, then $\varepsilon B_p \subset U$
  for some $\varepsilon > 0$, so $U$ contains the averages $\varepsilon\mathbf s_N$ of
  the spikes $\varepsilon e_k$, whose sizes $\varepsilon N^{1/p - 1}$ are unbounded.
  If $\ell^p$ were locally convex, the neighbourhood $B_p$ would contain a convex
  neighbourhood of $0$, which would be bounded.
  (iii) If $\norm z_p = 1$, then every $r_k \le 1$, so $r_k \le r_k^p$ and
  $\norm z_1 \le 1$; the inequality follows by homogeneity.  Hence the open unit
  ball of $\ell^p$ lies in the convex set $\{\norm z_1 < 1\}$.  Conversely, let
  $z \in \ell^p$ with $\norm z_1 < c < 1$, and write $z_k = r_k\omega_k$ with
  $\abs{\omega_k} = 1$.  Choose $N$ with
  $\norm{z - \sum_{k \le N}z_ke_k}_p < 1 - \norm z_1/c =: \lambda_0'$.  Then
  \[
    z = \sum_{k \le N}\frac{r_k}{c}\,(c\,\omega_k e_k) + \lambda_0\,u_0,
    \qquad
    \lambda_0 = 1 - \sum_{k \le N}\frac{r_k}{c} \ge \lambda_0',
    \qquad
    u_0 = \frac{1}{\lambda_0}\Bigl(z - \sum_{k \le N}z_ke_k\Bigr),
  \]
  is a convex combination of points $c\,\omega_ke_k$ and $u_0$ of the open unit
  ball, since $\norm{u_0}_p < \lambda_0'/\lambda_0 \le 1$.
\end{proof}

\begin{proposition}[Linear tests see only the convex hull]
  \label{prop:dual-p}
  Let $0 < p \le 1$.  The continuous linear functionals on $\ell^p$ are the
  pairings $\ip{w}{\cdot}$ with $w \in \ell^\infty$, and
  $\sup_{z \in B_p}\abs{\ip{w}{z}} = \norm w_\infty$, exactly as for $\ell^1$.  In
  particular the dual separates points: reading off one vertex,
  $z \mapsto z_k$, is continuous.
\end{proposition}
\begin{proof}
  A continuous functional $\phi$ is bounded on some ball $\varepsilon B_p$, hence
  by some $C$ on $B_p$; so $w_k = \overline{\phi(e_k)}$ satisfies $\abs{w_k} \le C$,
  and $\phi = \ip{w}{\cdot}$ on the finitely supported sequences, which are dense.
  Conversely $\abs{\ip{w}{z}} \le \norm w_\infty\norm z_1 \le \norm w_\infty\norm z_p$,
  with equality for the spikes.
\end{proof}

\begin{remark}[The atoms of the counting measure]
  \label{rem:day}
  The coordinate functionals are continuous because the counting measure has
  an atom at every height: a chain cannot hide a vertex.  On a measure space
  without atoms, such as $[0, 1]$ with Lebesgue measure, $L^p$ with $0 < p < 1$
  has no continuous linear functional other than $0$ \cite{Day40}; the analogue
  of a chain over a continuum of heights would be invisible to every linear
  test.  So the discreteness of the linkage, one vertex in each plane, is what
  keeps $\ell^p$ visible for $p < 1$; by Theorem~\ref{thm:convexity}(iii) and
  Proposition~\ref{prop:dual-p}, what the linear tests see of it is its convex
  hull, the unit ball of $\ell^1$.
\end{remark}

\begin{remark}[Convex in the logarithm of the profile]
  \label{rem:log-convex}
  The open unit ball of $\ell^p$ in $\C^n$, $\{\sum_k \abs{z_k}^p < 1\}$, is a
  complete Reinhardt domain: it is invariant under the torus $\T^n$, which
  rotates each vertex in its own plane, so it is determined by its region of
  radial profiles $\{r \in [0, \infty)^n : \sum_k r_k^p < 1\}$, and it is convex
  if and only if that region is, that is, if and only if $p \ge 1$.  In the
  logarithms $t_k = \log r_k$ of the distances to the axis, however, the region
  $\{\sum_k e^{p t_k} < 1\}$ is convex for every $p > 0$
  (Figure~\ref{fig:convexity}(b)).  So the ball is
  logarithmically convex, and hence a domain of holomorphy, for every $p > 0$
  \cite{Ran86}.  The failure of local convexity for $p < 1$ is a failure of
  linear convexity, not of the pseudoconvexity that governs holomorphic
  functions.
\end{remark}

\subsection{Neighbourhoods as Tubes}
\label{subsec:tubes}

A neighbourhood of a chain is a family of chains near it, and the topologies
on $\C^{\N}$ differ in what near means.  The linkage picture compares them with
the Hausdorff distance $d_H$ between closed subsets of $\R^3$.  For a finite or
infinite chain $w$ write $L(w) = \sup_k\ell_k(w) \in [1, \infty]$ for the length of
its longest segment.

\begin{proposition}[Tubes and Hausdorff distance]
  \label{prop:tubes}
  \begin{enumerate}[label=(\roman*)]
    \item For $z, w \in \C^n$, or $z, w \in \C^{\N}$,
      $d_H(\Lambda(z), \Lambda(w)) \le \norm{z - w}_\infty$.  If
      $d_H(\Lambda(z), \Lambda(w)) < 1/2$, then
      $\norm{z - w}_\infty \le L(w)\,d_H(\Lambda(z), \Lambda(w))$.
    \item The factor $L(w)$ is attained: for $M \ge 0$, $w = (0, M, 2M)$,
      $z = (0, M + t, 2M)$ and $0 < t < 1/2$, one has $\norm{z - w}_\infty = t$ and
      $d_H(\Lambda(z), \Lambda(w)) = t/\sqrt{1 + M^2} = t/L(w)$.
    \item The product topology of $\C^{\N}$ is the topology of Hausdorff
      convergence of every finite part: $z^{(m)} \to z$ vertex by vertex if and
      only if, for every $N$, $\Lambda(z^{(m)}_1, \ldots, z^{(m)}_N) \to
      \Lambda(z_1, \ldots, z_N)$ in $d_H$.
  \end{enumerate}
  In particular, on the chains whose segments are no longer than a fixed $L$,
  the metric of $\ell^\infty$ and the Hausdorff metric define the same topology.
\end{proposition}
\begin{proof}
  (i) For $h = k + t \in [k, k+1]$ the points of $\Lambda(z)$ and $\Lambda(w)$ at
  height $h$ are $[(1-t)z_k + tz_{k+1}, h]$ and $[(1-t)w_k + tw_{k+1}, h]$, at
  distance at most $\max(\abs{z_k - w_k}, \abs{z_{k+1} - w_{k+1}})$; this gives the
  first inequality.  Conversely, let $d_H(\Lambda(z), \Lambda(w)) < \epsilon < 1/2$
  and fix $k$.  Some point $Q$ of $\Lambda(w)$ lies within $\epsilon$ of $P_k(z)$.  Its
  height $k + \eta$ has $\abs\eta < 1/2$, so $Q$ lies on a segment of $\Lambda(w)$ that
  ends at $P_k(w)$: $Q = [w_k + \eta\delta, k + \eta]$ with $\delta = \delta_k(w)$ if
  $\eta \ge 0$ and $\delta = \delta_{k-1}(w)$ if $\eta < 0$.  By the Cauchy--Schwarz
  inequality,
  \[
    \abs{z_k - w_k} \;\le\; \abs{z_k - w_k - \eta\delta} + \abs\eta\abs\delta
    \;\le\; \bigl(\abs{z_k - w_k - \eta\delta}^2 + \eta^2\bigr)^{1/2}
    \bigl(1 + \abs\delta^2\bigr)^{1/2} \;\le\; \epsilon\,L(w).
  \]
  Let $\epsilon$ decrease to $d_H$.  (ii) $\Lambda(w)$ is the segment from $[0, 1]$ to
  $[2M, 3]$, and $\Lambda(z)$ is the polygon through its ends and $[M + t, 2]$.  That
  vertex lies at distance $t/\sqrt{1 + M^2}$ from the line of $\Lambda(w)$, with its
  foot inside the segment, and the distance between the two polygons, measured
  perpendicular to that line, is largest there.  (iii) If the vertices converge,
  (i) applied to the first $N$ vertices gives convergence in $d_H$.  Conversely,
  once the distance is below $1/2$, (i) bounds $\max_{k \le N}\abs{z^{(m)}_k - z_k}$ by
  $\max_{k < N}\ell_k(z)$ times it.
\end{proof}

\begin{remark}[The topologies as tubes]
  \label{rem:tubes}
  Around a chain $w$:
  \begin{itemize}
    \item a ball of $\ell^\infty$ is a tube of constant radius about the vertices,
      and by Proposition~\ref{prop:tubes} a Hausdorff neighbourhood up to the
      factor $L(w)$;
    \item a basic neighbourhood in the product topology is a tube at finitely
      many levels, with the other vertices free; the cylinder corridors of
      Definition~\ref{def:cylinder} are its half-open versions;
    \item a neighbourhood in the box topology is a tube whose radius $r_k > 0$ may
      shrink with the height.  This is not a vector-space topology: $t\one$ lies in
      the tube $r_k = 1/k$ about $0$ for no $t \neq 0$, so $t \mapsto t\one$ is not
      continuous;
    \item a ball of $\ell^p$, $p < \infty$, is a tube in which the levels share one
      budget, $\sum_k\abs{z_k - w_k}^p < r^p$.  Up to constants it bounds the
      horizontal displacement integrated over the height: if $Z(h) \in \C$ is the
      horizontal position of $\Lambda(z)$ at height $h \ge 1$, then
      \[
        c_p\norm z_p^p \;\le\; \int_1^\infty\abs{Z(h)}^p\,dh \;\le\; \norm z_p^p ,
      \]
      with $c_p > 0$ depending only on $p$ and $c_2 = 1/6$; applied to $z - w$, the
      integral measures the horizontal displacement between $\Lambda(z)$ and
      $\Lambda(w)$, height by height.  On $[k, k+1]$, $Z$
      interpolates linearly between $a = z_k$ and $b = z_{k+1}$, and
      $\int_0^1\abs{(1-t)a + tb}^p\,dt$ lies between $c_p(\abs a^p + \abs b^p)$ and
      $(\abs a^p + \abs b^p)/2$: the upper bound by convexity, the lower one by
      compactness, with $c_p$ its minimum on $\abs a^p + \abs b^p = 1$.  For $p = 2$
      the integral is $(\abs a^2 + \abs b^2 + \Re\bar ab)/3$, which gives $c_2 = 1/6$,
      at $b = -a$.  Every vertex lies on one or two segments, so summing over $k$
      gives the two bounds;
    \item for $1 < p < \infty$, a weak neighbourhood
      $\{z : \abs{\ip{v_j}{z - w}} < \epsilon,\ j = 1, \ldots, m\}$ is a slab cut out
      by finitely many dual chains $v_j \in \ell^q$.  It is unbounded, and on bounded
      sets the weak topology is the product topology, since the finitely supported
      dual chains are dense in $\ell^q$.  What it does not see is what escapes
      upward: the spikes of Proposition~\ref{prop:schur} and the spirals that open
      into helices (Proposition~\ref{prop:spiral-disc}(iii)).
  \end{itemize}
  The norms of $\ell^p$ are positional: translations leave these spaces, and the
  axis is intrinsic (Proposition~\ref{prop:asymptote}).  The quantities of
  Theorem~\ref{thm:tail-shape}, $\norm{Dz}_2$, $\norm{Dz}_1$ and $\norm{D^2z}_1$, are
  geometric: they are invariant under $\G$ and vanish on $\C\one$, so they see no
  axis.  Proposition~\ref{prop:unstable} shows that the two kinds are not
  equivalent, and Theorem~\ref{thm:hardy} bounds the first by the second
  weighted by height.
\end{remark}

\section{Dual Linkages}
\label{sec:duality}

In $\C^n$ every linear functional is the pairing $\ip{w}{\cdot}$ with a unique
vector $w$, so functionals are linkages too, and the Hermitian structure
identifies each linkage with its own dual.  For infinite chains the two sides
come apart.  The functionals on $\ell^p$ are the chains of $\ell^q$,
$1/p + 1/q = 1$, which approach the axis at a different rate, and at the ends
of the scale some functionals are not chains at all.  This section identifies
the chain that represents a functional, the chain that represents a given
chain in the dual space, and what duality does to tails.  Here $X$ is one of
the sequence spaces of \S\ref{sec:sequences}, a \emph{functional} on $X$ is a
continuous linear map $X \to \C$, and $\norm\phi$ is its norm.  The functional
analysis is classical; what the section adds is its geometric reading.

\subsection{The Dual Chain of a Functional}
\label{subsec:dual-chain}

\begin{definition}[Dual chain]
  \label{def:dual-chain}
  The \emph{dual chain} of a functional $\phi$ on $X$ is $\Lambda(w)$, where
  $w_k = \overline{\phi(e_k)}$.
\end{definition}

\begin{proposition}[The dual chain is a gradient]
  \label{prop:gradient}
  Let $\phi$ be a functional on $X$ with dual chain $\Lambda(w)$.
  \begin{enumerate}[label=(\roman*)]
    \item If the vertex $P_k$ of $\Lambda(z)$ is moved within $\Pi_k$ by a
      horizontal vector $v$, then $\Re\phi$ changes by the dot product
      $w_k \cdot v$.  So $[w_k, k]$ is the gradient of $\Re\phi$ with respect to
      the position of $P_k$, and since $\phi(z) = \Re\phi(z) - i\Re\phi(iz)$, the
      dual chain determines $\phi$ on the finitely supported chains.
    \item On those chains $\phi(z) = \ip wz = \sum_k w_k \cdot z_k + i\sum_k w_k \times z_k$,
      the sum of the plane-by-plane dot products of the two chains' vertices
      plus $i$ times the sum of the signed areas they span
      (\S\ref{subsec:linear-maps}).
    \item If $T$ is a unitary map of $\ell^2$, or an isometry of $\ell^p$ as in
      Theorem~\ref{thm:isometries}(ii), then the dual chain of $\phi \circ T^{-1}$
      is $\Lambda(Tw)$: dual chains move with the chains they test.  The chain
      $\Lambda(\bar w)$ of the values $\phi(e_k)$ is the mirror image of
      $\Lambda(w)$ in the vertical plane $\{x_2 = 0\}$; it reverses every torsion
      sign, and it moves by the conjugate maps $\bar T$.
  \end{enumerate}
  The map $\phi \mapsto w$ is injective when the finitely supported chains are
  dense in $X$, that is, for $\ell^p$ with $p < \infty$ and for $c_0$.  It is not
  injective on $c$ or on $\ell^\infty$ (\S\ref{subsec:observers}).
\end{proposition}
\begin{proof}
  (i) $\phi(z + ve_k) - \phi(z) = \bar w_kv$, and $\Re(\bar w_kv) = w_k \cdot v$
  when $w_k$ and $v$ are read as vectors of $\R^2$.  (ii) is linearity and
  $\bar w_kz_k = w_k \cdot z_k + i\,w_k \times z_k$.  (iii) The maps $T$ in question
  satisfy $\ip{Tw}{Tx} = \ip wx$ (Remark~\ref{rem:hierarchy-infinity}), with
  absolutely convergent series.  The isometries of $\ell^p$ preserve the finitely
  supported chains, on which $\phi(T^{-1}z) = \ip{w}{T^{-1}z} = \ip{Tw}{z}$; for a
  unitary map of $\ell^2$ the same holds everywhere, since $\phi = \ip w\cdot$ by the
  Riesz representation theorem.
  Conjugation fixes $\Re w$ and reverses $\Im w$, and
  $\sgn\tau_k = \sgn\Im(\bar\Delta_k\Delta_{k+1})$.  If $w = 0$, then $\phi$
  vanishes on the finitely supported chains and hence on their closure.
\end{proof}

We use $\Lambda(w)$ rather than its mirror image because it transforms like
the chains themselves.  In $\C^n$ the dual chain of $\ip z\cdot$ is $\Lambda(z)$,
and the dual of a linkage is the linkage itself; the mirror image appears only
if one records the coefficients $\phi(e_k)$.

\begin{theorem}[The dual of $\ell^p$ and the harmonic split]
  \label{thm:dual-ellp}
  Let $1 \le p < \infty$ and $q = p/(p - 1)$, with $q = \infty$ for $p = 1$.
  \begin{enumerate}[label=(\roman*)]
    \item The dual chains of the functionals on $\ell^p$ are exactly the chains
      of $\ell^q$, and $\norm\phi = \norm w_q$; those of the functionals on $c_0$
      are exactly the chains of $\ell^1$, and $\norm\phi = \norm w_1$.  For
      $0 < p < 1$ they are the chains of $\ell^\infty$
      (Proposition~\ref{prop:dual-p}).
    \item $\abs{\ip wz} \le \sum_k \abs{w_k}\abs{z_k} \le \norm w_q\norm z_p$: the
      pairing is controlled by the products of the distances of matching
      vertices from the axis.
    \item A chain with radial profile $k^{-\alpha}$ lies in $\ell^p$ if and only
      if $\alpha > 1/p$, and a dual chain with profile $k^{-\beta}$ lies in
      $\ell^q$ if and only if $\beta > 1/q$.  The critical exponents add up to
      $1/p + 1/q = 1$: at the critical rates the radii of a chain and of a dual
      chain multiply to the harmonic profile $1/k$, the borderline of
      summability.
  \end{enumerate}
\end{theorem}
\begin{proof}
  (ii) is the triangle and H\"older inequalities, and (iii) is
  $\sum_k k^{-\alpha p} < \infty \iff \alpha p > 1$.  (i) By (ii) every $w \in \ell^q$
  gives a functional with $\norm\phi \le \norm w_q$.  Conversely, let $\phi$ be a
  functional on $\ell^p$ with dual chain $\Lambda(w)$, and write
  $w_k = \abs{w_k}\omega_k$ with $\abs{\omega_k} = 1$.  For $p = 1$,
  $\abs{w_k} = \abs{\phi(e_k)} \le \norm\phi$.  For $p > 1$ the truncations
  $z^{(N)} = \sum_{k \le N}\abs{w_k}^{q-1}\omega_ke_k$ satisfy
  $\phi(z^{(N)}) = \sum_{k \le N}\abs{w_k}^q$ and, since $(q - 1)p = q$,
  $\norm{z^{(N)}}_p = (\sum_{k \le N}\abs{w_k}^q)^{1/p}$; so
  $(\sum_{k \le N}\abs{w_k}^q)^{1/q} \le \norm\phi$ for every $N$.  In both cases
  $w \in \ell^q$, $\norm w_q \le \norm\phi$, and $\phi = \ip w\cdot$ on the dense set
  of finitely supported chains.  For $c_0$ use $z^{(N)} = \sum_{k \le N}\omega_ke_k$.
\end{proof}

So the relation $1/p + 1/q = 1$ says that $\ell^p$ and its dual divide the
harmonic decay between them.  The space $\ell^1$ takes all of it, and its dual
chains need not approach the axis at all; $\ell^2$ takes half, and is its own
dual.

\subsection{The Dual Linkage of a Chain}
\label{subsec:dual-linkage}

\begin{definition}[Dual linkage]
  \label{def:dual-linkage}
  A \emph{dual linkage} of a chain $z \neq 0$ of $X$ is the dual chain of a
  functional $\phi$ on $X$ with $\norm\phi = 1$ and $\phi(z) = \norm z$, a
  \emph{norming functional} of $z$; one exists by the Hahn--Banach theorem.
\end{definition}

\begin{theorem}[Dual linkages]
  \label{thm:dual-linkage}
  Let $z \neq 0$, and write $z_k = r_k\omega_k$ with $\abs{\omega_k} = 1$.
  \begin{enumerate}[label=(\roman*)]
    \item In $\ell^p$, $1 < p < \infty$, the chain $z$ has exactly one dual
      linkage, $\Lambda(J_pz)$, where
      \[
        (J_pz)_k \;=\; \Bigl(\frac{r_k}{\norm z_p}\Bigr)^{p-1}\omega_k :
      \]
      each vertex slides along its own ray from the axis, and the normalized
      radial profile is raised to the power $p - 1$.  $J_p$ maps the unit
      sphere of $\ell^p$ onto that of $\ell^q$, with inverse $J_q$, and both maps
      are uniformly continuous \cite{Maz29, BL00}.  The dual linkage of $z$ is
      a multiple of $z$ if and only if $p = 2$ or all nonzero $r_k$ are equal;
      in $\ell^2$ it is $z/\norm z_2$.
    \item In $\ell^1$ the dual linkages of $z$ are the $\Lambda(w)$ with
      $\norm w_\infty = 1$ and $w_k = \omega_k$ wherever $r_k > 0$: the vertices off
      the axis are pushed out along their rays onto the unit cylinder, and the
      vertices on the axis may go anywhere in the closed unit disc of their
      plane.  The dual linkage is unique if and only if no vertex of $\Lambda(z)$
      lies on the axis, and it is then the \emph{phase chain} $\Lambda(\omega)$,
      which lies on the unit cylinder.
    \item In $c_0$ the set $A$ of heights at which $r_k = \norm z_\infty$ is finite
      and nonempty, and the dual linkages of $z$ are the
      $\Lambda\bigl(\sum_{k \in A}t_k\omega_ke_k\bigr)$ with $t_k \ge 0$ and
      $\sum_k t_k = 1$: the convex combinations of the spikes at the farthest
      vertices, pointing at them.  The dual linkage is unique if and only if
      $\Lambda(z)$ has a single farthest vertex.
    \item As $p \downarrow 1$, $J_pz \to \omega$ entrywise on the support of $z$,
      if $z \in \ell^1$.  As $p \to \infty$, $J_pz \to \frac{1}{\abs A}\sum_{k \in A}\omega_ke_k$
      entrywise, if $z \in \ell^{p_0}$ for some $p_0 < \infty$.
  \end{enumerate}
\end{theorem}
\begin{proof}
  (i) If $\norm w_q = 1$ and $\ip wz = \norm z_p$, then
  $\norm z_p = \Re\ip wz \le \sum_k\abs{w_k}r_k \le \norm z_p$, so both inequalities
  are equalities.  The first gives $w_k = \abs{w_k}\omega_k$ where $r_k > 0$.  The
  second is equality in H\"older's inequality, which forces
  $\abs{w_k}^q = (r_k/\norm z_p)^p$, that is $\abs{w_k} = (r_k/\norm z_p)^{p-1}$
  since $p/q = p - 1$; in particular $w_k = 0$ where $r_k = 0$.  Conversely $J_pz$
  has these properties.  The profile of $J_q(J_pz)$ is
  $(r_k/\norm z_p)^{(p-1)(q-1)} = r_k/\norm z_p$, because $(p - 1)(q - 1) = 1$, and
  the directions are kept, so $J_qJ_pz = z/\norm z_p$.  On the unit sphere $J_p$
  is the Mazur map, which is uniformly continuous with uniformly continuous
  inverse \cite[Theorem~9.1]{BL00}.  Finally $J_pz = cz$ means
  $r_k^{p-2} = c\norm z_p^{p-1}$ wherever $r_k > 0$.
  (ii) If $\norm w_\infty \le 1$, then $\Re\ip wz \le \sum_k\abs{w_k}r_k \le \norm z_1$, with
  equality if and only if $\bar w_kz_k = r_k$ wherever $r_k > 0$.
  (iii) $A$ is finite and nonempty because $r_k \to 0$.  If $\norm w_1 \le 1$, then
  $\Re\ip wz \le \sum_k\abs{w_k}r_k \le \norm z_\infty\norm w_1 \le \norm z_\infty$, with equality
  if and only if $w$ is carried by $A$, $\norm w_1 = 1$ and $\bar w_kz_k \ge 0$.
  (iv) If $z \in \ell^1$, dominated convergence gives $\norm z_p \to \norm z_1$, so
  $(r_k/\norm z_p)^{p-1} \to 1$ where $r_k > 0$.  As $p \to \infty$, put
  $M = \norm z_\infty$; then $\norm z_p^p = M^p(\abs A + \epsilon_p)$ with
  $\epsilon_p = \sum_{k \notin A}(r_k/M)^p \to 0$, by dominated convergence, so
  $(M/\norm z_p)^{p-1} = (\abs A + \epsilon_p)^{-(p-1)/p} \to 1/\abs A$, while
  $(r_k/\norm z_p)^{p-1} \le (r_k/M)^{p-1} \to 0$ for $k \notin A$.
\end{proof}

\begin{figure}[!t]
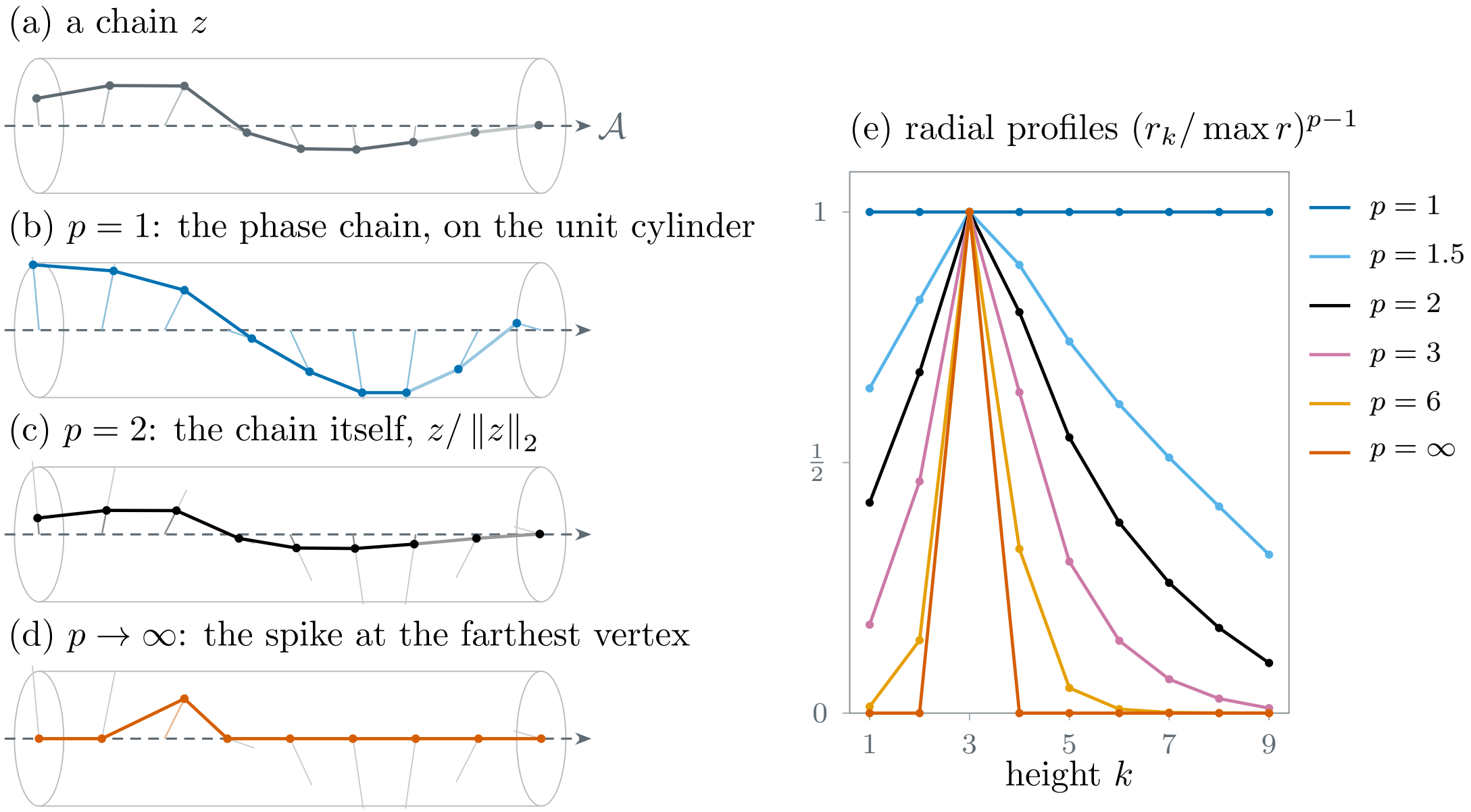

  \centering

  \caption{Dual linkages (Theorem~\ref{thm:dual-linkage}).  (a) A chain $z$ with a
    single farthest vertex, at height $3$, and no vertex on the axis.  The gray
    segments in (b)--(d) are the rays from the axis through its vertices, along
    which the vertices slide.  (b) For $p = 1$ the dual linkage is the phase
    chain: every vertex is pushed out to the unit cylinder.  (c) For $p = 2$ it is
    $z/\norm z_2$.  (d) As $p \to \infty$ it tends to the spike at the farthest
    vertex.  (e) The radial profiles of $J_pz$, each scaled so that its largest
    radius is $1$: as $p$ increases they run from the flat profile of the phase
    chain to the spike.}
  \label{fig:duallinkage}
\end{figure}

So, as $p$ runs from $1$ to $\infty$, the dual linkage runs from the phase chain
on the unit cylinder, the most spread-out chain with the directions of $z$,
through $z$ itself at $p = 2$, to the average of the spikes at the farthest
vertices, the most concentrated (Figure~\ref{fig:duallinkage}): duality exchanges the spreading and the
concentration of \S\ref{subsec:convexity}.  On tails, $J_p$ takes the profile
$k^{-\alpha}$ to $k^{-\alpha(p-1)}$, and $\alpha > 1/p$ if and only if
$\alpha(p - 1) > 1/q$, so it matches the critical rates of
Theorem~\ref{thm:dual-ellp}(iii).  For $p < 2$ the dual linkage approaches the
axis more slowly than the chain, for $p > 2$ faster, and for $p = 1$ not at
all.

\begin{corollary}[Smooth points and the cone of the axis]
  \label{cor:smooth}
  \leavevmode
  \begin{enumerate}[label=(\roman*)]
    \item For $1 < p < \infty$ the norm of $\ell^p$ is Fr\'echet differentiable
      away from $0$, and $\frac{d}{dt}\norm{z + th}_p\big|_{t=0} = \Re\ip{J_pz}{h}$:
      the dual linkage is the gradient of the norm.
    \item The norm of $\ell^1$ is G\^ateaux differentiable at $z$ if and only if no
      vertex of $\Lambda(z)$ lies on the axis, with derivative $\Re\ip\omega\cdot$,
      and it is Fr\'echet differentiable nowhere.
    \item The norm of $c_0$ is Fr\'echet differentiable at $z$ if and only if
      $\Lambda(z)$ has a single farthest vertex.
  \end{enumerate}
  The obstruction in (ii) lies in the tail.  Reflecting the vertex $P_n$
  through the axis, $z_n \mapsto -z_n$, leaves $\norm z_1$ unchanged, whereas the
  derivative predicts a decrease by $2r_n$; and since $r_n \to 0$, these
  reflections are arbitrarily small perturbations.  Every chain of $\ell^1$ has
  vertices arbitrarily close to the axis, where the distance to the axis has
  its cone point.  In $c_0$ the farthest vertices are finitely many and stand a
  positive distance clear of the others, so no such obstruction arises.
\end{corollary}
\begin{proof}
  A continuous convex function is G\^ateaux differentiable at a point exactly
  when it has a single subgradient there, and the subgradients of the norm at
  $z \neq 0$ are the real parts of the norming functionals; so
  Theorem~\ref{thm:dual-linkage} decides G\^ateaux differentiability.
  (i) For $\abs t \le 1$, $\abs{\abs{a + th}^p - \abs a^p} \le p\abs t(\abs a + \abs h)^{p-1}\abs h$, which
  is summable over the entries of $z$ and $h$ by H\"older's inequality, so
  dominated convergence gives
  $\frac{d}{dt}\norm{z + th}_p^p\big|_{t=0} = p\sum_kr_k^{p-1}\Re(\bar\omega_kh_k)$ and
  the stated formula.  The derivative $z \mapsto \Re\ip{J_pz}\cdot$ is
  norm-continuous on $\ell^p \setminus \{0\}$ (Theorem~\ref{thm:dual-linkage}(i)),
  and a function whose G\^ateaux derivative is continuous is Fr\'echet
  differentiable, by the mean value theorem along segments.
  (ii) If every $z_k \neq 0$, the difference quotients of $\abs{z_k + th_k}$ are
  bounded by $\abs{h_k}$ and converge to $\Re(\bar\omega_kh_k)$.  If $z_k = 0$, the
  one-sided derivatives in the direction $e_k$ are $\pm 1$.  For Fr\'echet
  differentiability, take $h_n = -2z_ne_n$ with $z_n \neq 0$: then
  $\norm{z + h_n}_1 - \norm z_1 - \Re\ip\omega{h_n} = 2r_n = \norm{h_n}_1$, which is not
  $o(\norm{h_n}_1)$ as $n \to \infty$.
  (iii) If $k_0$ is the only farthest vertex and $\norm h_\infty$ is less than half
  the gap between $r_{k_0}$ and $\sup_{k \neq k_0}r_k$, then
  $\norm{z + h}_\infty = \abs{z_{k_0} + h_{k_0}}$, a smooth function of $h_{k_0}$ near
  $z_{k_0} \neq 0$.
\end{proof}

\subsection{Norm Attainment and Escaping Maximizers}
\label{subsec:attainment}

\begin{proposition}[Norm attainment]
  \label{prop:attainment}
  Let $w \neq 0$ be a dual chain, and write $w_k = \abs{w_k}\omega_k$.  Here
  $\ip w\cdot$ \emph{attains its norm} at $z$ if $\norm z \leq 1$ and
  $\ip wz = \norm w$, the normalization of Definition~\ref{def:dual-linkage}; if
  $\abs{\ip wz} = \norm w$ is allowed instead, every maximizer below may be
  multiplied by a unimodular constant.
  \begin{enumerate}[label=(\roman*)]
    \item If $w \in \ell^q$, $1 < q < \infty$, then $\ip w\cdot$ attains its norm on
      the unit ball of $\ell^p$ at exactly one chain, $J_qw$: every chain on the
      unit sphere of $\ell^q$ is the dual linkage of exactly one chain on the
      unit sphere of $\ell^p$.
    \item If $w \in \ell^\infty$, then $\ip w\cdot$ attains its norm on the unit
      ball of $\ell^1$ if and only if $\Lambda(w)$ has a farthest vertex, and it
      does so at the convex combinations of the spikes $\omega_ke_k$ at the
      farthest vertices.  If $\Lambda(w)$ has no farthest vertex, every sequence
      $z^{(j)}$ in the unit ball of $\ell^1$ with $\ip w{z^{(j)}} \to \norm w_\infty$
      escapes up the axis: for every $K$, its mass
      $\sum_{k \le K}\abs{z^{(j)}_k}$ below height $K$ tends to $0$.
    \item If $w \in \ell^1$, then $\ip w\cdot$ attains its norm on the unit ball of
      $c_0$ if and only if only finitely many vertices of $\Lambda(w)$ lie off the
      axis.  Otherwise every sequence $z^{(j)}$ in the unit ball of $c_0$ with
      $\ip w{z^{(j)}} \to \norm w_1$ converges, at each height where $w_k \neq 0$, to
      the phase chain: the maximizers are pressed onto the unit cylinder over
      ever longer stretches, and their limit has left $c_0$.  For the spiral
      $w = \mathbf h_\mu$, $0 < \abs\mu < 1$, the phase chain is the regular helix
      $\mathbf h_{\mu/\abs\mu}$, and its truncations, the approximate eigenvectors
      of Theorem~\ref{thm:backward-shift}(iii), form a maximizing sequence.
  \end{enumerate}
\end{proposition}
\begin{proof}
  (i) is Theorem~\ref{thm:dual-linkage}(i) applied in $\ell^q$.  (ii) The first
  statement is the equality case of
  $\Re\ip wz \le \sum_k\abs{w_k}\abs{z_k} \le \norm w_\infty\norm z_1$, as in
  Theorem~\ref{thm:dual-linkage}(iii).  If the supremum
  $M = \norm w_\infty$ is not attained, then $M_K = \max_{k \le K}\abs{w_k} < M$ and
  $\Re\ip wz \le M_K\sum_{k \le K}\abs{z_k} + M\sum_{k > K}\abs{z_k}
  \le M - (M - M_K)\sum_{k \le K}\abs{z_k}$ for $\norm z_1 \le 1$.
  (iii) For $\norm z_\infty \le 1$,
  $\norm w_1 - \Re\ip wz = \sum_k\abs{w_k}\bigl(1 - \Re(\bar\omega_kz_k)\bigr)$, a sum of
  nonnegative terms.  So the norm is attained exactly at the $z$ with
  $z_k = \omega_k$ wherever $w_k \neq 0$, which lie in $c_0$ only if there are finitely
  many such $k$; and along a maximizing sequence each term tends to $0$, which
  forces $z^{(j)}_k \to \omega_k$.  For $w = \mathbf h_\mu$,
  $\omega_k = (\mu/\abs\mu)^{k-1}$.
\end{proof}

\begin{figure}[!t]
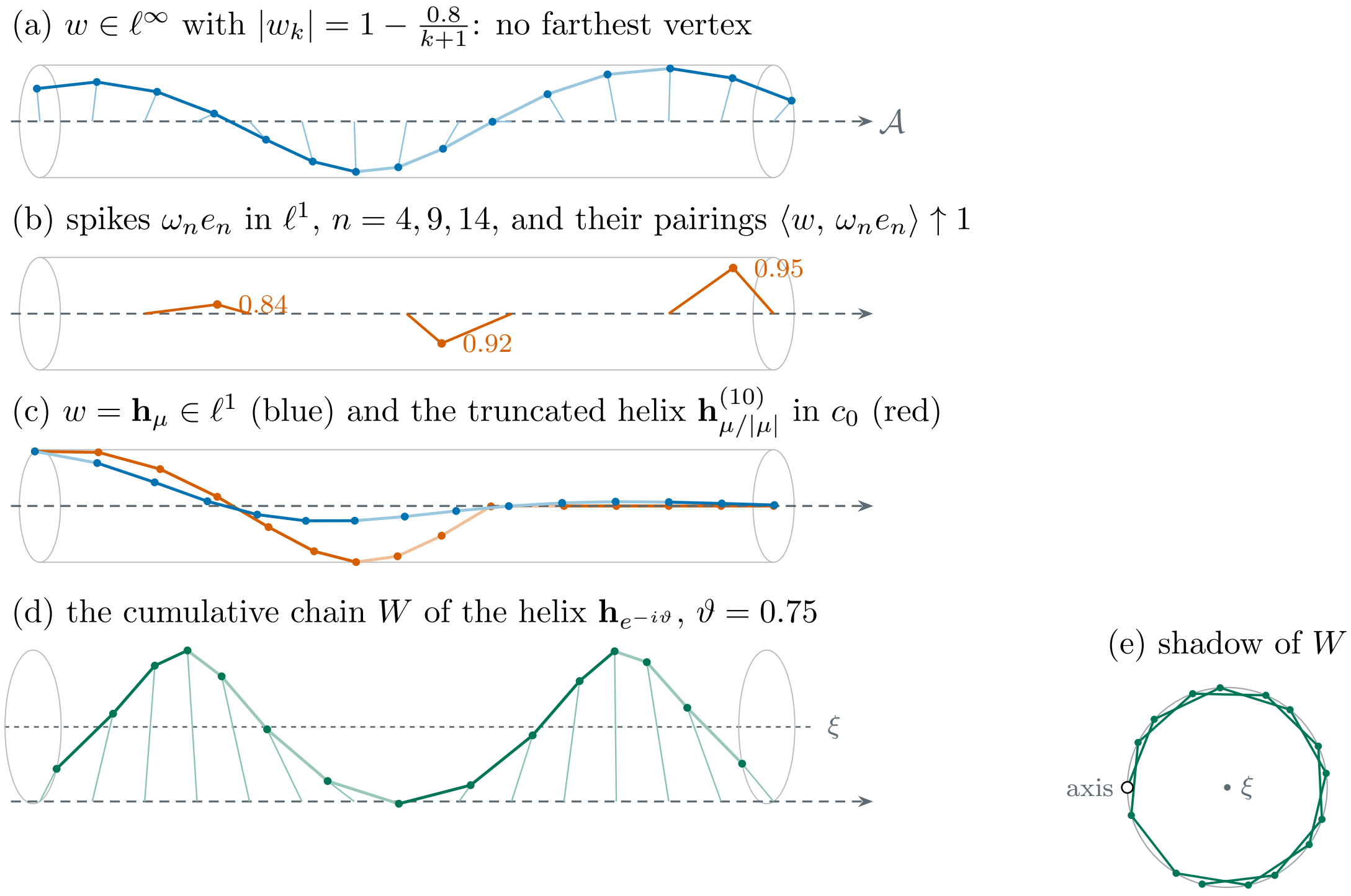

  \centering

  \caption{Norm attainment (Propositions~\ref{prop:attainment}
    and~\ref{prop:cumulative}).  (a) A dual chain $w \in \ell^\infty$ whose vertices
    approach the unit cylinder only at infinity, so that $\Lambda(w)$ has no
    farthest vertex.  (b) The spikes $\omega_ne_n$, $n = 4, 9, 14$, pair with $w$ to
    $0.84$, $0.92$ and $0.95$; the supremum $1$ is approached only by spikes
    running up the axis.  (c) The spiral $\mathbf h_\mu$, $\mu = 0.8\,e^{0.55i}$, as a
    functional on $c_0$, and a member of a maximizing sequence, which follows
    the helix $\mathbf h_{\mu/\abs\mu}$ on the unit cylinder for ten levels and then
    returns to the axis.  Longer pieces do better, and their limit, the whole
    helix, is not in $c_0$.  (d) The cumulative chain $W$ of the regular helix $\mathbf h_{e^{-i\vartheta}}$,
    $\vartheta = 0.75$, is a regular helix on a cylinder about the vertical line over
    $\xi = 1/(1 - e^{-i\vartheta})$ (dotted), and that cylinder contains the height axis;
    the picture is turned about the axis so that $\xi$ lies in its plane.
    (e) The shadow of $W$ lies on the circle through $0$ about $\xi$.}
  \label{fig:attainment}
\end{figure}

By James's theorem \cite{Jam64} a Banach space is reflexive if and only if
every functional attains its norm on the unit ball.  Parts (ii) and (iii) show
what the failure looks like in the two non-reflexive spaces of the scale:
maximizing chains that escape to infinity, as spikes running up the axis, or
as ever longer pieces of chains on the unit cylinder (Figure~\ref{fig:attainment}).  In $\ell^p$,
$1 < p < \infty$, nothing escapes, because the dual linkage of a dual linkage is
the chain one started with.


\subsection{Observers at Infinity}
\label{subsec:observers}

On spaces in which the finitely supported chains are not dense, a functional
need not be determined by its dual chain, and some functionals have dual chain
$0$.

\begin{proposition}[Observers at infinity]
  \label{prop:observers}
  \leavevmode
  \begin{enumerate}[label=(\roman*)]
    \item On the space $c$ of chains with a vertical asymptote, the position of
      the asymptote, $z \mapsto \lim_k z_k$, is a functional with dual chain $0$.
      Every functional on $c$ is $\phi = \ip w\cdot + a\lim_k$ with $w \in \ell^1$ its
      dual chain and $a \in \C$, and $\norm\phi = \norm w_1 + \abs a$.
    \item Every functional $\phi$ on $\ell^\infty$ splits uniquely as
      $\phi = \ip w\cdot + \psi$, with $w \in \ell^1$ its dual chain and $\psi$ vanishing
      on $c_0$, and $\norm\phi = \norm w_1 + \norm\psi$ \cite{YH52}.  The functionals
      $\psi$ that vanish on $c_0$, the \emph{observers at infinity}, are blind to
      every chain that approaches the axis.  If $\gamma$ is a cluster point of the
      vertices $z_k$ of a bounded chain, some observer at infinity $\psi$ with
      $\norm\psi = \psi(\one) = 1$ has $\psi(z) = \gamma$.  A shift-invariant one,
      $\psi \circ S^* = \psi$ (a Banach limit \cite{Ban32}), assigns $0$ to every
      regular helix $\mathbf h_\mu$, $\abs\mu = 1$, $\mu \neq 1$, and $1$ to the vertical
      line $\one$.
  \end{enumerate}
\end{proposition}
\begin{proof}
  (i) $\phi - \ip w\cdot$ vanishes on $c_0$, which has codimension $1$ in $c$, with
  complement $\C\one$.  (ii) The restriction of $\phi$ to $c_0$ is $\ip w\cdot$ with
  $w \in \ell^1$, by Theorem~\ref{thm:dual-ellp}(i), and $\psi = \phi - \ip w\cdot$
  vanishes on $c_0$; uniqueness holds because $\psi$ must vanish on the $e_k$.
  The norm is at most $\norm w_1 + \norm\psi$.  Conversely, given $\varepsilon > 0$,
  choose $K$ with $\sum_{k > K}\abs{w_k} < \varepsilon$ and $u$ with $\norm u_\infty \le 1$ and
  $\Re\psi(u) > \norm\psi - \varepsilon$; the chain $z$ that agrees with the phase chain
  of $w$ below height $K$ and with $u$ above it has $\psi(z) = \psi(u)$, since
  $z - u$ is finitely supported, and $\Re\phi(z) > \norm w_1 + \norm\psi - 3\varepsilon$.
  The same argument, with $u = (\bar a/\abs a)\one$ if $a \neq 0$, proves the norm
  formula in (i).  For a cluster point $\gamma$, choose $k_j \to \infty$ with $z_{k_j} \to \gamma$, and
  extend the functional
  $u \mapsto \lim_ju_{k_j}$, of norm $1$ on the subspace where the limit exists, to
  $\ell^\infty$ by the Hahn--Banach theorem.  Finally
  $\psi(\mathbf h_\mu) = \psi(S^*\mathbf h_\mu) = \mu\,\psi(\mathbf h_\mu)$.
\end{proof}

So the dual of the space of bounded chains consists of the dual chains in
$\ell^1$, which up to a small error look at finitely many levels, and of
observers at infinite height.  These see only where the chain goes in the
limit: the asymptote, when there is one, and in general the cluster points of
its vertices, which a chain in $c_0$ does not have away from the axis.

\subsection{Tails and Heads}
\label{subsec:tails-heads}

By Proposition~\ref{prop:unstable}(i), a chain of $\ell^p$ is recovered from its
shape through the tail sums $z_k = -\sum_{j \ge k}\delta_j$.  The dual
operation runs through the \emph{head}: the \emph{cumulative chain}
$W_k = w_1 + \cdots + w_k$ of a dual chain $w$, with $W_0 = 0$.

\begin{proposition}[Raising and lowering are dual]
  \label{prop:summation}
  \leavevmode
  \begin{enumerate}[label=(\roman*)]
    \item $\ip w{Sz} = \ip{S^*w}z$ for $z \in \ell^p$ and $w \in \ell^q$: raising a chain
      by one level is dual to lowering its dual by one level.  In particular
      $D^* = S - I$, $(D^*w)_1 = -w_1$ and $(D^*w)_k = w_{k-1} - w_k$.
    \item For every $N$,
      $\sum_{k \le N}\bar w_kz_k = \bar W_Nz_N - \sum_{k < N}\bar W_k\delta_k$.  Hence, if
      $\bar W_Nz_N \to 0$, then $\ip wz = -\ip W{Dz}$, in the sense that either
      side converges if the other does: a functional acts on the shape of a
      chain through the cumulative chain of its dual.
  \end{enumerate}
\end{proposition}
\begin{proof}
  (i) $\sum_{k \ge 2}\bar w_kz_{k-1} = \sum_{k \ge 1}\bar w_{k+1}z_k$.  (ii) is summation by
  parts: $\bar w_k = \bar W_k - \bar W_{k-1}$.
\end{proof}

The \emph{centroid chain} of $w$ is $Aw$, $(Aw)_k = W_k/k$: its vertex at height
$k$ is the centroid of the first $k$ vertices of $\Lambda(w)$.  Its adjoint is
$(A^*u)_k = \sum_{j \ge k}u_j/j$, and the tail sums are $z = -A^*(k\delta_k)_k$.  So
the inequalities of Theorem~\ref{thm:hardy}, which bound the distance of a chain
from the axis by its shape weighted by height, are statements about $A^*$, and
by duality about centroids.

\begin{theorem}[Hardy and Copson: heads and tails]
  \label{thm:hardy-copson}
  For $1 \le p < \infty$ and $z \in c_0$,
  \[
    \norm z_p \;\le\; p\,\Bigl(\sum_k k^p\abs{\delta_k}^p\Bigr)^{1/p},
  \]
  and the constant $p$ is sharp.  This is dual to Hardy's inequality
  $\norm{Aw}_q \le p\norm w_q$, $q = p/(p - 1)$: for $1 < q \le \infty$ the chain of
  centroids of the initial segments of a chain of $\ell^q$ lies in $\ell^q$, with at
  most $p$ times its size.  For $p = 1$ and $p = 2$ these are the two
  inequalities of Theorem~\ref{thm:hardy}.
\end{theorem}
\begin{proof}
  If $u = (k\delta_k)_k \in \ell^p$, then $\sum_k\abs{\delta_k} < \infty$, for $p > 1$ by
  H\"older's inequality, and $z = -A^*u$ since $z \in c_0$.  For $p = 1$,
  $\norm{A^*u}_1 \le \sum_k\sum_{j \ge k}\abs{u_j}/j = \norm u_1$, with equality for $u \ge 0$.
  For $1 < p < \infty$, $\norm{A^*}_{\ell^p \to \ell^p} = \norm A_{\ell^q \to \ell^q} = q/(q - 1) = p$ by
  Hardy's inequality and the sharpness of its constant \cite[Ch.~IX]{HLP52};
  this is Copson's inequality \cite{Cop28}.  Every $u \in \ell^p$ arises, from
  the chain $z = -A^*u \in c_0$, whose differences are $\delta_k = u_k/k$.  For
  $q = \infty$, $\norm{Aw}_\infty \le \norm w_\infty$.
\end{proof}

\begin{proposition}[The cumulative chain of a helix]
  \label{prop:cumulative}
  Let $0 < \vartheta < 2\pi$, and let $w = \mathbf h_{e^{-i\vartheta}}$, the regular helix
  whose pairing with $z$ is the twisted vertex sum $F_z(e^{i\vartheta})$
  (\S\ref{subsec:twisting}).
  \begin{enumerate}[label=(\roman*)]
    \item The cumulative chain $W_k = (1 - e^{-ik\vartheta})/(1 - e^{-i\vartheta})$ is a
      regular helix of the same pitch on the cylinder of radius
      $\abs\xi = 1/(2\sin\frac\vartheta2)$ about the vertical line over
      $\xi = 1/(1 - e^{-i\vartheta})$, a cylinder that contains the height axis; so
      $\abs{W_k} \le 1/\sin\frac\vartheta2$.  For $\vartheta = 0$ the helix is the vertical
      line $\one$, and its cumulative chain is the ramp $W_k = k$.
    \item If $z \in c_0$ has a shadow of finite length, $Dz \in \ell^1$, then
      $F_z(e^{i\vartheta})$ converges for every $\vartheta \notin 2\pi\Z$, uniformly on compact
      subsets of $(0, 2\pi)$, and
      $\abs{F_z(e^{i\vartheta})} \le \norm{Dz}_1/\sin\frac\vartheta2$.  The untwisted sum may
      diverge: $z_k = 1/k$ has a shadow of length $1$.
  \end{enumerate}
\end{proposition}
\begin{proof}
  (i) $W_k - \xi = -\xi\,e^{-ik\vartheta}$, so $W_k$ turns about $\xi$ by $-\vartheta$ per level at
  the constant distance $\abs\xi$, and $\abs{1 - e^{-i\vartheta}} = 2\sin\frac\vartheta2$.
  (ii) By Proposition~\ref{prop:summation}(ii), since $W$ is bounded and
  $z_N \to 0$, $F_z(e^{i\vartheta}) = -\sum_k\bar W_k\delta_k$, which converges absolutely, with
  the stated bound.  The same estimate applied to the pieces
  $\sum_{k = M}^N\bar w_kz_k$ gives uniformity.
\end{proof}

This is the Dirichlet test.  In the linkage it says that the twisted vertex
sums of a chain with a finite shadow converge at every nonzero twist rate,
which improves Carleson's almost-everywhere convergence
(Remark~\ref{rem:hardy-space}) for such chains, because the cumulative chain
of a twisted helix stays on a cylinder, while that of the vertical line
climbs away from the axis (Figure~\ref{fig:attainment}(d,e)).

\section{Hardy Space and Operators}
\label{sec:hardy}

By Remark~\ref{rem:hardy-space}, the generating function
$F_z(\zeta) = \sum_k z_k\zeta^{k-1}$ identifies $\ell^2$ with the Hardy space $H^2$ of
the unit disc $\mathbb D$, and $F_z(\mu) = \ip{\mathbf h_{\bar\mu}}z$: in the language of
\S\ref{sec:duality}, the spiral $\mathbf h_{\bar\mu}$ is the dual chain of evaluation
at $\mu$.  This section follows the spirals into the operator theory of $H^2$.
They form a hyperbolic disc in the projective space of chains
(\S\ref{subsec:spiral-disc}).  They are the common eigenvectors of the
operators that commute with lowering the chain, the anticausal filters
(\S\ref{subsec:filters}).  The index of a Toeplitz operator counts the spirals
that can rest on the floor at height $1$ (\S\ref{subsec:floor}).  In weighted
spaces the vertices carry masses, and duality inverts them
(\S\ref{subsec:weighted}).  All of this is classical operator theory
\cite{MR07, BS06, Shi74, GMR16}; what the linkage adds is a geometric reading
of it.  We
pass freely between a chain $z$ and its generating function $F_z$, and write
$H^\infty$ for the bounded holomorphic functions on $\mathbb D$, with
$\norm\phi_\infty = \sup_{\mathbb D}\abs\phi$.

\subsection{The Disc of Spirals}
\label{subsec:spiral-disc}

\begin{proposition}[The disc of spirals]
  \label{prop:spiral-disc}
  For $\mu \in \mathbb D$ let $\mathbf k_\mu = (1 - \abs\mu^2)^{1/2}\,\mathbf h_{\bar\mu}$.
  \begin{enumerate}[label=(\roman*)]
    \item Evaluation at $\mu$, $z \mapsto F_z(\mu)$, is a functional on $\ell^2$ with
      dual chain $\mathbf h_{\bar\mu}$ and norm $(1 - \abs\mu^2)^{-1/2}$; its dual linkage
      is $\mathbf k_\mu$.
    \item $\abs{\ip{\mathbf k_\mu}{\mathbf k_\lambda}}^2 = 1 - \rho(\mu, \lambda)^2$, where
      $\rho(\mu, \lambda) = \abs{\mu - \lambda}/\abs{1 - \bar\lambda\mu}$ is the pseudo-hyperbolic
      distance.  So the spirals, taken up to rotation about the axis and
      scaling, form a disc in the projective space of chains,
      $\mathbb P(\ell^2) = (\ell^2 \setminus \{0\})/\C^*$, the $U(1)$-reduced space of
      \S\ref{sec:cpn} at $n = \infty$.  The Fubini--Study metric of
      \S\ref{sec:cpn} restricts on it to the Poincar\'e metric
      $\abs{d\mu}^2/(1 - \abs\mu^2)^2$, of curvature $-4$, and the Fubini--Study
      distance from $[\mathbf k_\mu]$ to $[\mathbf k_\lambda]$ is $\arcsin\rho(\mu, \lambda)$.
    \item As $\abs\mu \to 1$, $\mathbf k_\mu \to 0$ weakly: spirals that open into helices
      become invisible to every fixed dual chain, like the escaping spikes of
      Proposition~\ref{prop:schur}.  Spirals whose ratios tend to different
      points of the circle become orthogonal.
  \end{enumerate}
\end{proposition}
\begin{proof}
  (i) $\abs{\ip{\mathbf h_{\bar\mu}}z} \le \norm{\mathbf h_{\bar\mu}}_2\norm z_2$, with equality at
  $z = \mathbf h_{\bar\mu}$, and $\norm{\mathbf h_{\bar\mu}}_2^2 = \sum_k\abs\mu^{2(k-1)}$.  (ii)
  $\ip{\mathbf h_{\bar\mu}}{\mathbf h_{\bar\lambda}} = \sum_k(\mu\bar\lambda)^{k-1} = (1 - \mu\bar\lambda)^{-1}$, and
  $\abs{1 - \bar\lambda\mu}^2 - \abs{\mu - \lambda}^2 = (1 - \abs\mu^2)(1 - \abs\lambda^2)$.  The
  Fubini--Study metric restricted to the holomorphic curve $\mu \mapsto \mathbf h_\mu$
  is
  \[
    \partial_\mu\partial_{\bar\mu}\log\norm{\mathbf h_\mu}_2^2\,\abs{d\mu}^2
    \;=\; \frac{\abs{d\mu}^2}{(1 - \abs\mu^2)^2},
  \]
  and $\mu \mapsto \bar\mu$ is an isometry of this metric.  Its curvature is
  $-4(1 - \abs\mu^2)^2\,\partial_\mu\partial_{\bar\mu}\log(1 - \abs\mu^2)^{-1} = -4$.  The distance
  $d$ satisfies $\cos d = \abs{\ip{\mathbf k_\mu}{\mathbf k_\lambda}} = (1 - \rho^2)^{1/2}$.
  (iii) $\ip{e_j}{\mathbf k_\mu} = (1 - \abs\mu^2)^{1/2}\bar\mu^{j-1} \to 0$, and $\rho(\mu, \lambda) \to 1$
  as $\mu$ and $\lambda$ tend to distinct points of the circle.
\end{proof}

Two spirals are nearly parallel exactly when their ratios are hyperbolically
close, and the helices, at the boundary of the disc, are at infinite distance
from every spiral.  The disc has the full symmetry of the hyperbolic plane.

\begin{remark}[M\"obius symmetry]
  \label{rem:mobius}
  For an automorphism $\varphi$ of $\mathbb D$, the operator $V_\varphi$ given by
  $(V_\varphi F)(\zeta) = \varphi'(\zeta)^{1/2}F(\varphi(\zeta))$ is unitary on $H^2$, and it maps
  $\mathbf k_\nu$ to a unimodular multiple of $\mathbf k_{\varphi^{-1}(\nu)}$.  Indeed, on the
  circle $\abs{\varphi'(\zeta)}\abs{d\zeta}$ is the arc length at $\varphi(\zeta)$; and for
  $\varphi(\zeta) = (\zeta - a)/(1 - \bar a\zeta)$ a short computation gives
  $V_\varphi(1 - \bar\nu\zeta)^{-1} = c\,(1 - \overline{\nu'}\zeta)^{-1}$, where
  $\nu' = (\nu + a)/(1 + \bar a\nu) = \varphi^{-1}(\nu)$.  For the rotation $\varphi(\zeta) = e^{i\vartheta}\zeta$,
  $V_\varphi = e^{i\vartheta/2}U_\vartheta$ is the twist of \S\ref{subsec:twisting}, which
  turns each plane through an angle proportional to its height.  For $a \neq 0$,
  $V_\varphi$ is not diagonal, and by Theorem~\ref{thm:isometries}(iii) it does not
  act on chains by rigid motions; yet, through $F$, it is a unitary map of
  $\ell^2$ that carries spirals to spirals.
\end{remark}

\subsection{Filters}
\label{subsec:filters}

\begin{definition}[Causal and anticausal filters]
  \label{def:filters}
  For $\phi(\zeta) = \sum_{m \ge 0}a_m\zeta^m$ in $H^\infty$, the \emph{causal filter}
  $T_\phi$ and the \emph{anticausal filter} $T_\phi^*$ act by
  \[
    (T_\phi z)_k = \sum_{m=0}^{k-1}a_m\,z_{k-m},
    \qquad
    (T_\phi^*z)_k = \sum_{m \ge 0}\bar a_m\,z_{k+m},
  \]
  so that $F_{T_\phi z} = \phi F_z$.  In the linkage, the vertex of the output at
  height $k$ is a fixed combination of the input vertices at the heights
  $k, k - 1, \ldots, 1$ below it, or at the heights $k, k + 1, \ldots$ above it,
  with weights that depend only on the difference of heights.  Thus
  $T_\zeta = S$, $T_\zeta^* = S^*$, and the difference operator is the anticausal
  filter $D = T_{\zeta - 1}^*$.
\end{definition}

\begin{theorem}[Spirals and filters]
  \label{thm:filters}
  Let $\phi \in H^\infty$.
  \begin{enumerate}[label=(\roman*)]
    \item $T_\phi^*\mathbf h_{\bar\mu} = \overline{\phi(\mu)}\,\mathbf h_{\bar\mu}$ for every $\mu \in \mathbb D$:
      every spiral is an eigenvector of every anticausal filter.
    \item For a bounded operator $T$ on $\ell^2$ the following are equivalent:
      $T$ commutes with lowering, $TS^* = S^*T$; $T$ is an anticausal filter;
      every spiral is an eigenvector of $T$.
    \item $\norm{T_\phi} = \norm{T_\phi^*} = \norm\phi_\infty$.
  \end{enumerate}
\end{theorem}
\begin{proof}
  (i) $(T_\phi^*\mathbf h_{\bar\mu})_k = \sum_m\bar a_m\bar\mu^{k+m-1} = \bar\mu^{k-1}\,\overline{\phi(\mu)}$.
  (ii) The operators commuting with $S$ are the $T_\phi$ with $\phi \in H^\infty$
  \cite[Chapter~3]{MR07}; take adjoints.  Anticausal filters have the spirals
  as eigenvectors by (i).  Conversely, if $T\mathbf h_{\bar\mu} = c(\mu)\mathbf h_{\bar\mu}$ for all
  $\mu$, then $(TS^* - S^*T)\mathbf h_{\bar\mu} = 0$, and the spirals span a dense subspace,
  since $\ip{\mathbf h_{\bar\mu}}z = F_z(\mu)$ vanishes for all $\mu$ only if $z = 0$.
  (iii) By (i), $\norm{T_\phi^*} \ge \abs{\phi(\mu)}$ for every $\mu \in \mathbb D$.  Conversely, for
  $0 < r < 1$, Parseval's identity at radius $r$ gives
  $\sum_k\abs{(T_\phi z)_k}^2r^{2(k-1)} = \frac1{2\pi}\int_0^{2\pi}\abs{\phi F_z}^2(re^{i\vartheta})\,d\vartheta
  \le \norm\phi_\infty^2\norm z_2^2$; let $r \uparrow 1$.
\end{proof}

The geometric content of (i) and (ii) is self-similarity.  A spiral is the
chain whose part above any height is a rotated and scaled copy of the whole,
$(S^*)^{k-1}\mathbf h_{\bar\mu} = \bar\mu^{k-1}\mathbf h_{\bar\mu}$.  An anticausal filter applies the
same rule at every height to the part of the chain above that height, so on a
spiral its output at height $k$ is $\bar\mu^{k-1}$ times its output at height $1$.
Causal filters commute with raising, which has no eigenvectors, and they have
no common eigenvector.

\subsection{The Floor and the Index}
\label{subsec:floor}

A sequence $(z_k)_{k \in \Z}$ gives a chain through all the planes $\Pi_k$,
$k \in \Z$.  Raising it by one level is the translation $x \mapsto x + e_3$ of
$\R^3$, a rigid motion, and on $\ell^2(\Z)$ it is the bilateral shift, a unitary
map with no eigenvectors.  The operators commuting with it are the Laurent
operators $(L_\phi z)_j = \sum_k\hat\phi(j - k)z_k$, $\phi \in L^\infty(\T)$, which
$z \mapsto \sum_kz_ke^{ik\vartheta}$ turns into multiplication by $\phi$ on $L^2(\T)$.  On
$\ell^2 = \ell^2(\N)$ there is a floor: raising inserts a vertex on the axis at
height $1$ (Theorem~\ref{thm:backward-shift}(i)), and $SS^* = I - e_1e_1^*$, so
the defect of raising is the spike at the floor.  The \emph{Toeplitz operator}
$T_\phi$ applies the height-invariant rule of $L_\phi$ to the half-chain above the
floor and cuts the result off there, $(T_\phi z)_j = \sum_{k \ge 1}\hat\phi(j - k)z_k$ for
$j \ge 1$; for $\phi \in H^\infty$ it is the causal filter of
Definition~\ref{def:filters}.  Brown and Halmos characterized the Toeplitz
operators as the bounded $T$ with $S^*TS = T$ \cite{BH64}: raising a chain,
applying $T$ and lowering the result gives $T$ again, so $T$ looks the same at
every height.

\begin{figure}[!t]
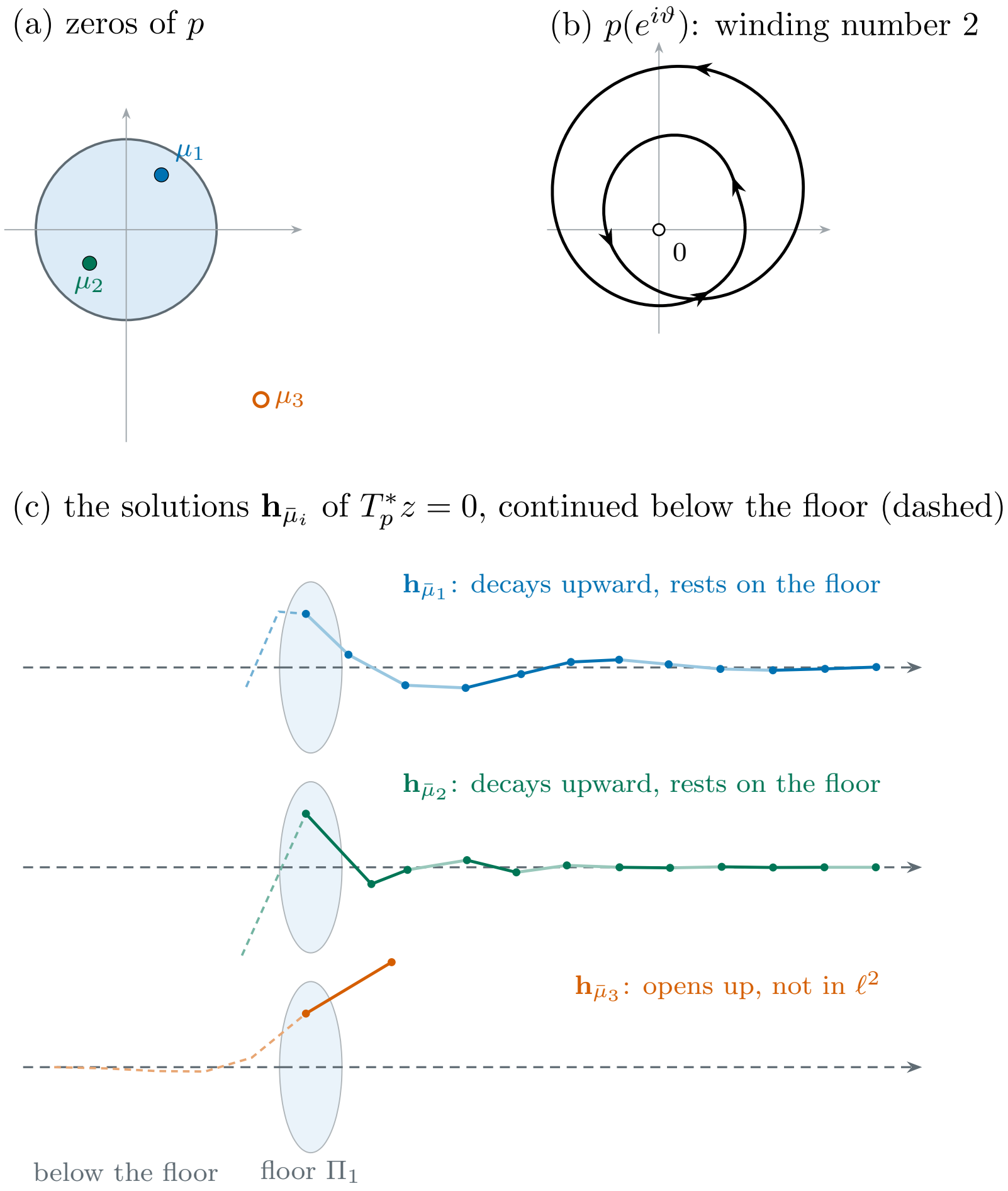

  \centering

  \caption{The floor and the index (Theorem~\ref{thm:floor}), for
    $p(\zeta) = (\zeta - \mu_1)(\zeta - \mu_2)(\zeta - \mu_3)$ with $\mu_1 = 0.72\,e^{i}$ and
    $\mu_2 = 0.55\,e^{-2.4i}$ in the disc and $\mu_3 = 2.4\,e^{-0.9i}$ outside it.
    (a) The zeros.  (b) The curve $p(e^{i\vartheta})$, the twisted vertex sum of the
    coefficient chain of $p$, winds twice about $0$, so $T_p$ has index $-2$.
    (c) The solutions $\mathbf h_{\bar\mu_i}$ of $T_p^*z = 0$ above the floor $\Pi_1$ (solid),
    continued below it (dashed).  The first two decay upward and rest on the
    floor; they span $\ker T_p^*$, the orthogonal complement of the range of $T_p$.
    Below the floor they open up, so they are not admissible on bi-infinite
    chains, where $L_p$ is invertible.  The third opens upward and is not in
    $\ell^2$.}
  \label{fig:floor}
\end{figure}

\begin{theorem}[Spirals trapped by the floor]
  \label{thm:floor}
  Let $p(\zeta) = \sum_{m=0}^da_m\zeta^m$, $d \ge 1$, $a_d \neq 0$, have no zeros on the unit
  circle, and let $\mu_1, \ldots, \mu_s$ be its distinct zeros in $\mathbb D$, with
  multiplicities $m_1, \ldots, m_s$ and $Z = m_1 + \cdots + m_s$.  For $\nu \in \C$ let
  $\mathbf h_\nu^{(j)} = \partial_\nu^j\mathbf h_\nu$, the \emph{generalized spirals}, with radial profiles
  of the order of $k^j\abs\nu^k$; for $\nu = 0$, $\mathbf h_0^{(j)} = j!\,e_{j+1}$.
  \begin{enumerate}[label=(\roman*)]
    \item The chains annihilated by the anticausal filter
      $(T_p^*z)_k = \sum_{m=0}^d\bar a_mz_{k+m}$ are the solutions of a linear
      recurrence of order $d$.  Those in $\ell^2$ form the space of dimension $Z$
      spanned by the $\mathbf h_{\bar\mu_i}^{(j)}$, $j < m_i$; for a zero at $0$ these are
      spikes at the floor.  The zeros of $p$ outside the closed disc give
      solutions that open up.
    \item $T_p$ is injective with closed range, whose orthogonal complement is
      $\ker T_p^*$.  So $T_p$ is Fredholm with index $-Z = -\wind(p(e^{i\vartheta}), 0)$,
      and the curve $\vartheta \mapsto p(e^{i\vartheta})$ is the twisted vertex sum of the
      coefficient chain $(a_0, a_1, \ldots, a_d)$ (\S\ref{subsec:twisting}).
    \item On $\ell^2(\Z)$ the Laurent operator $L_p$ is invertible, and no nonzero
      solution of the recurrence over $\Z$ is square-summable: a spiral that
      decays upward grows downward.  The index of $T_p$ is created by the
      floor; it counts the spirals, decaying upward, that can rest on it.
    \item If $\phi$ is continuous and nowhere zero on $\T$, then $T_\phi$ is a
      Fredholm operator of index $-\wind(\phi, 0)$, and its spectrum is
      \cite{BS06}
      \[
        \sigma(T_\phi) \;=\; \phi(\T) \cup \{\lambda : \wind(\phi - \lambda, 0) \neq 0\} .
      \]
      For
      $\phi(\zeta) = \zeta$ this is the closed disc of
      Theorem~\ref{thm:backward-shift}, and for $\phi(\zeta) = \zeta - 1$, whose curve
      passes through $0$, it is the failure of $D = T_{\zeta-1}^*$ to have closed
      range in Proposition~\ref{prop:unstable}(ii).
  \end{enumerate}
\end{theorem}
\begin{proof}
  (i) The recurrence $\sum_m\bar a_mz_{k+m} = 0$ determines $z_{k+d}$ from the previous
  $d$ entries.  Let $q(\zeta) = \sum_m\bar a_m\zeta^{d-m} = \zeta^d\,\overline{p(1/\bar\zeta)}$, whose
  zeros are the $1/\bar\mu$ for the nonzero zeros $\mu$ of $p$.  The coefficient of
  $\zeta^{n}$, $n \ge d$, in $qF_z$ is $\sum_m\bar a_mz_{n-d+1+m}$, so $z$ is a solution if
  and only if $qF_z$ is a polynomial of degree less than $d$.  By partial
  fractions, these $F_z$ are spanned by the $\partial_\nu^j(1 - \nu\zeta)^{-1}$ at the
  $\nu = \bar\mu$, $j$ less than the multiplicity, together with the monomials
  $\zeta^j$ for a zero of multiplicity $m_0$ at $0$, $j < m_0$; these are the
  generating functions of the generalized spirals.  A rational function lies
  in $H^2$ if and only if it has no pole in the closed disc, and
  $\abs{1/\bar\mu} > 1$ if and only if $\abs\mu < 1$.
  (ii) $T_p = a_d\prod_\mu(S - \mu)$ over the zeros with multiplicity.  For
  $\abs\mu > 1$, $S - \mu$ is invertible; for $\abs\mu < 1$,
  $\norm{(S - \mu)z}_2 \ge (1 - \abs\mu)\norm z_2$, because $S$ is an isometry.  So
  $T_p$ is bounded below, and its range is closed, with orthogonal complement
  $\ker T_p^*$, of dimension $Z$ by (i).  By the argument principle
  $Z = \wind(p(e^{i\vartheta}), 0)$, and $\sum_ka_{k-1}e^{i(k-1)\vartheta} = p(e^{i\vartheta})$.
  (iii) $1/p$ is continuous on $\T$, so $L_{1/p}$ inverts $L_p$; hence
  $L_p^* = L_{\bar p}$ is invertible too, and the square-summable solutions of the
  recurrence over $\Z$, which are the kernel of $L_p^*$, are $\{0\}$.  (iv) is the theorem of Gohberg and Krein
  \cite[Chapter~2]{BS06}.  For $\phi(\zeta) = \zeta$, $\wind(\phi - \lambda, 0) = 1$ for
  $\abs\lambda < 1$.
\end{proof}

In the linkage, the index has a simple origin (Figure~\ref{fig:floor}).  Bi-infinite chains have no
floor, and an anticausal filter with a nonvanishing symbol annihilates no chain
of $\ell^2(\Z)$, because every solution of its recurrence opens up at one end
or the other.  Cut the chains off at height $1$, and the lower end disappears:
the solutions that decay upward, the spirals at the conjugates of the zeros
inside the disc, become admissible.  The causal filter $T_p$ misses exactly
these chains, because its range is the orthogonal complement of the spirals.
The difference operator $D$ is the borderline case.  Its symbol vanishes at the
point $1$ of the circle, the solution of its recurrence is the vertical line
$\one$, which neither decays nor grows, and the range of $D$ is dense but not
closed; the plateaus of Proposition~\ref{prop:unstable} are the long pieces of
that line.

\begin{remark}[Families of chains closed under lowering]
  \label{rem:beurling}
  By Beurling's theorem \cite{Beu49}, the closed subspaces of $\ell^2$ invariant
  under raising are, through $F$, the $\theta H^2$ with $\theta$ inner; so the closed
  subspaces invariant under lowering are their orthogonal complements $K_\theta$,
  the model spaces \cite{GMR16}.  Since $\ip{\mathbf h_{\bar\mu}}{\theta G} = \theta(\mu)G(\mu)$, the
  spiral $\mathbf h_{\bar\mu}$ lies in $K_\theta$ exactly when $\theta(\mu) = 0$.  If $\theta$ is a finite
  Blaschke product, $K_\theta$ is spanned by the generalized spirals at the
  conjugates of its zeros, as in Theorem~\ref{thm:floor}(i), and these are the
  only finite-dimensional examples.  If $\theta$ has no zeros, as
  $\theta(\zeta) = \exp\bigl(-(1 + \zeta)/(1 - \zeta)\bigr)$ does, then $K_\theta$ is an
  infinite-dimensional family of chains, closed under lowering, that contains
  no spiral at all: lowering has no eigenvector in it, and its spectrum there
  is the single point $1$ \cite[Chapter~9]{GMR16}, the ratio of the vertical
  line.
\end{remark}

\subsection{Weighted Spaces: Masses on the Vertices}
\label{subsec:weighted}

For a positive sequence $\beta = (\beta_k)$, let $H^2(\beta)$ be the space of chains with
\[
  \norm z_\beta^2 \;=\; \sum_k\beta_k^2\abs{z_k}^2 \;<\; \infty ,
\]
the chains of finite moment of inertia about the axis when the vertex in
$\Pi_k$ carries the mass $\beta_k^2$.  Equivalently, the magnification
$M_\beta z = (\beta_kz_k)_k$, which dilates each plane $\Pi_k$ about the axis by the
factor $\beta_k$, lies in $\ell^2$.  Through $F$, the masses $\beta_k^2 = 1$, $1/k$ and $k$
give the Hardy space $H^2$, the Bergman space $A^2$, with
$\norm F^2 = \frac1\pi\int_{\mathbb D}\abs F^2\,dA$, and the Dirichlet space $\mathcal D$, with
$\norm F^2 = \norm F_{H^2}^2 + \frac1\pi\int_{\mathbb D}\abs{F'}^2\,dA$.

\begin{figure}[!t]
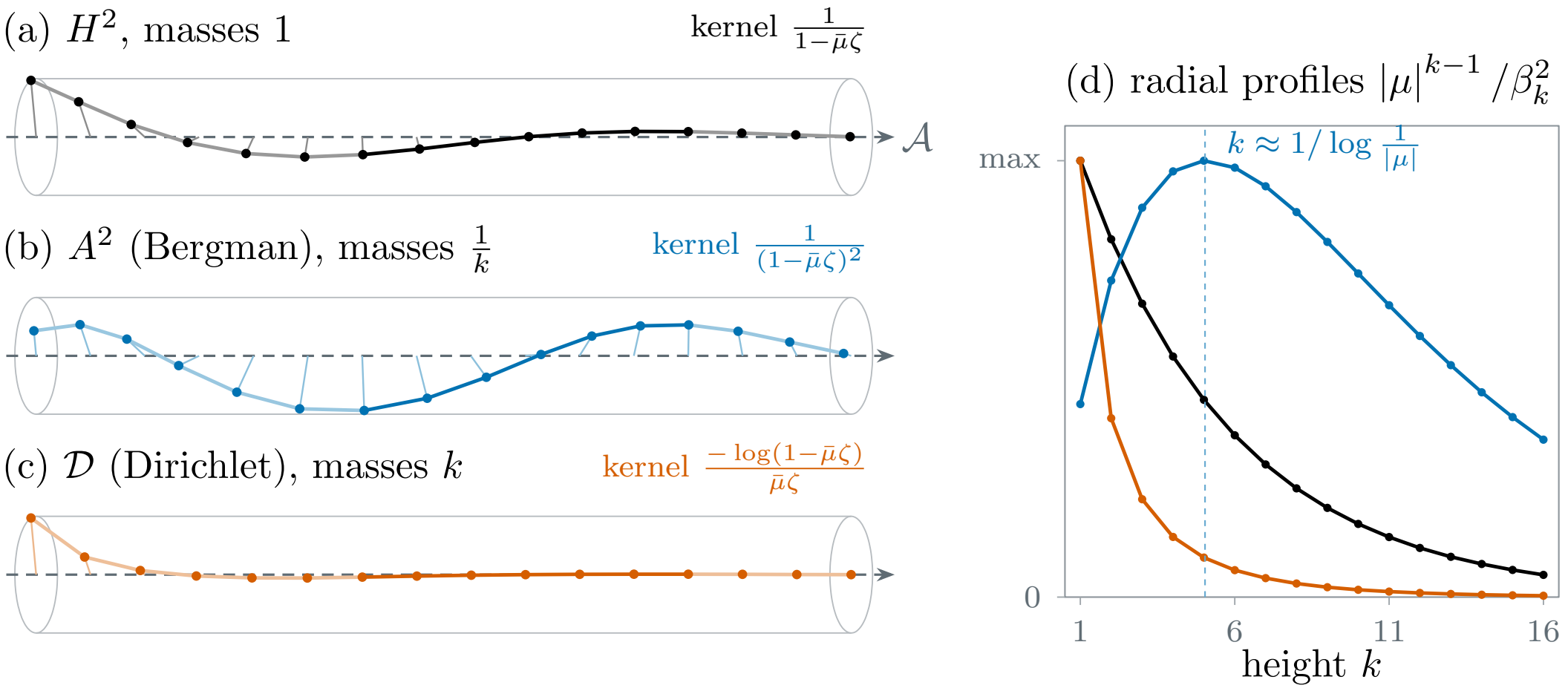

  \centering

  \caption{Weighted spaces (Proposition~\ref{prop:weighted}).  The reproducing
    kernels at $\mu = 0.82\,e^{0.5i}$ of (a) the Hardy space, (b) the Bergman space
    and (c) the Dirichlet space, drawn as chains: the spiral $\mathbf h_{\bar\mu}$
    divided by the masses $\beta_k^2 = 1$, $1/k$ and $k$, each scaled so that its
    farthest vertex is at distance $1$ from the axis.  (d) Their radial profiles
    $\abs\mu^{k-1}/\beta_k^2$, scaled to maximum $1$.  The Bergman kernel moves away
    from the axis up to height about $1/\log(1/\abs\mu) \approx 5$ before it
    returns.}
  \label{fig:weighted}
\end{figure}

\begin{proposition}[Masses, magnification and weighted climbs]
  \label{prop:weighted}
  \leavevmode
  \begin{enumerate}[label=(\roman*)]
    \item \emph{Duality inverts the masses.}  The dual chains of the functionals
      on $H^2(\beta)$ are the chains of $H^2(1/\beta)$, and $\norm\phi = \norm w_{1/\beta}$.  The
      dual chain of evaluation at $\mu$ is the spiral $\mathbf h_{\bar\mu}$ in every
      $H^2(\beta)$, and evaluation is continuous if and only if
      $\sum_k\abs\mu^{2(k-1)}/\beta_k^2 < \infty$; it is then represented inside $H^2(\beta)$
      by the reproducing kernel $\mathbf K^\beta_\mu = (\bar\mu^{k-1}/\beta_k^2)_k$, the spiral
      divided by the masses.  The Bergman and Dirichlet spaces are each other's
      duals, and $H^2$ is the only weighted space that is isometrically its own
      dual.
    \item Multiplication by $\zeta$ on $H^2(\beta)$, bounded when
      $\sup_k\beta_{k+1}/\beta_k < \infty$, is raising, $z \mapsto Sz$.  The magnification
      turns it into the \emph{weighted climb}
      $S_w = M_\beta SM_\beta^{-1}$, $S_we_k = w_ke_{k+1}$ with $w_k = \beta_{k+1}/\beta_k$: raise the
      chain by one level and multiply the distance of each vertex from the
      axis by $w_k$.  Moreover $\norm{S_w} = \sup_kw_k$ and
      $r(S_w) = \lim_n\sup_k(w_kw_{k+1}\cdots w_{k+n-1})^{1/n}$.
    \item \emph{Twist covariance.}  $U_\vartheta S_wU_\vartheta^{-1} = e^{i\vartheta}S_w$.  Hence the spectrum,
      the point and approximate point spectra and the numerical range of $S_w$
      and of $S_w^*$ are invariant under the rotations about $0$, and the
      spectrum of $S_w$ is the closed disc of radius $r(S_w)$ \cite{Shi74}.
    \item The eigenvectors of the weighted lowering $S_w^*$ are the multiples of
      \[
        \Bigl(\frac{\lambda^{k-1}}{w_1\cdots w_{k-1}}\Bigr)_{k \ge 1},
      \]
      for the $\lambda$ for which this sequence is square-summable ($\abs\lambda < 1$ for the
      Hardy, Bergman and Dirichlet weights),
      which $M_\beta^{-1}$ takes to the kernels $\mathbf K^\beta_{\bar\lambda}$: weighted spirals,
      with radial profile $\abs\lambda^{k-1}/\beta_k^2$.
      For the Bergman space the profile $k\abs\lambda^{k-1}$ first moves away from the
      axis, up to height about $1/\log(1/\abs\lambda)$, and then returns; for the
      Dirichlet space, $\abs\lambda^{k-1}/k$ returns faster than the Hardy spiral.
  \end{enumerate}
\end{proposition}
\begin{proof}
  (i) $\abs{\ip wz} = \abs{\sum_k(\bar w_k/\beta_k)(\beta_kz_k)} \le \norm w_{1/\beta}\norm z_\beta$, with equality
  for $z = (w_k/\beta_k^2)_k$; and a functional on $H^2(\beta)$ composed with $M_\beta^{-1}$
  is a functional on $\ell^2$, with dual chain $(w_k/\beta_k)_k$.  The kernel satisfies
  $\sum_k\beta_k^2\,\overline{(\bar\mu^{k-1}/\beta_k^2)}\,z_k = F_z(\mu)$, and $1/\beta = \beta$ forces $\beta = 1$.
  (ii) $M_\beta SM_\beta^{-1}e_k = (\beta_{k+1}/\beta_k)e_{k+1}$.  The images $S_w^ne_k$ are orthogonal,
  with $\norm{S_w^ne_k} = w_k\cdots w_{k+n-1}$, so
  $\norm{S_w^n} = \sup_kw_k\cdots w_{k+n-1}$; apply the spectral radius formula.
  (iii) $U_\vartheta S_wU_\vartheta^{-1}e_k = e^{-i(k-1)\vartheta}w_ke^{ik\vartheta}e_{k+1} = e^{i\vartheta}S_we_k$, so $S_w$ is
  unitarily equivalent to $e^{i\vartheta}S_w$; the disc is Shields's theorem.
  (iv) $S_w^*e_1 = 0$ and $S_w^*e_{k+1} = w_ke_k$, so $S_w^*x = \lambda x$ means
  $w_kx_{k+1} = \lambda x_k$.  Since $w_1\cdots w_{k-1} = \beta_k/\beta_1$, $M_\beta^{-1}x = \beta_1x_1\mathbf K^\beta_{\bar\lambda}$.
  The profile $k\abs\lambda^{k-1}$ is largest where $1/k + \log\abs\lambda = 0$.
\end{proof}

So the three classical spaces of the disc are the same chains with different
masses on their vertices (Figure~\ref{fig:weighted}).  Their reproducing kernels are the same spiral
divided by the masses, and the plain pairing, which identifies each space's
dual, inverts the masses: it exchanges $A^2$ and $\mathcal D$ and fixes $H^2$, as
the conjugate exponents exchange $\ell^p$ and $\ell^q$ and fix $\ell^2$
(Theorem~\ref{thm:dual-ellp}).  The twist rotates every weighted climb into a
multiple of itself, which is why weighted shifts have circular spectra.

\subsection{Independence of Spirals}
\label{subsec:spiral-independence}

Finitely many spirals with distinct ratios are linearly independent, by the
Vandermonde determinant (\S\ref{sec:spiral-set}).  For infinitely many, linear
independence splits into inequivalent notions, and for spirals each is a
condition on the ratios, read off from the angles between the spirals.  For
$\mu \in \mathbb D$ the spiral $\mathbf h_\mu$ lies in $\ell^2$, and by
Remark~\ref{rem:hardy-space} it is the reproducing kernel of $H^2$ at $\bar\mu$:
$\ip{\mathbf h_\mu}{z} = F_z(\bar\mu)$.

\begin{proposition}[Independence of spirals]
  \label{prop:spiral-independence}
  Let $\mu_1, \mu_2, \ldots$ be distinct points of $\mathbb D$.
  \begin{enumerate}[label=(\roman*)]
    \item The spirals $\mathbf h_{\mu_j}$ span a dense subspace of $\ell^2$ if and
      only if $\sum_j(1 - \abs{\mu_j}) = \infty$.
    \item They are \emph{minimal}, no $\mathbf h_{\mu_j}$ lying in the closed span of
      the others, if and only if $\sum_j(1 - \abs{\mu_j}) < \infty$.  So no family
      of spirals is both complete and minimal, and no family of spirals is a
      basis of $\ell^2$.
    \item The normalized spirals $\hat{\mathbf h}_j = \mathbf h_{\mu_j}/\norm{\mathbf h_{\mu_j}}_2$
      form a Riesz sequence, that is,
      \[
        A\sum_j\abs{c_j}^2 \;\le\; \Bigl\|\sum_jc_j\hat{\mathbf h}_j\Bigr\|_2^2 \;\le\; B\sum_j\abs{c_j}^2
      \]
      for some $0 < A \le B < \infty$ and all finitely supported $(c_j)$, if and only if
      \[
        \inf_j\,\prod_{i \neq j}\,\sin d_{FS}\bigl([\mathbf h_{\mu_i}], [\mathbf h_{\mu_j}]\bigr) \;>\; 0 .
      \]
      By Proposition~\ref{prop:spiral-disc}(ii), $\sin d_{FS}([\mathbf h_{\mu_i}], [\mathbf h_{\mu_j}])
      = \rho(\mu_i, \mu_j)$, so this is Carleson's condition for interpolating
      sequences \cite{Car58, SS61}: the angles between the spirals must have
      products bounded below, not merely be bounded below.
  \end{enumerate}
\end{proposition}
\begin{proof}
  (i) A chain $z$ is orthogonal to every $\mathbf h_{\mu_j}$ exactly when $F_z$
  vanishes at every $\bar\mu_j$.  The zeros of a function in $H^2$ that is not
  identically $0$ satisfy $\sum_j(1 - \abs{\mu_j}) < \infty$ \cite[Ch.~2]{Dur70}.
  Conversely, if the sum is finite, the Blaschke product with zeros $\bar\mu_j$ is a
  bounded function, so it lies in $H^2$, and it is not $0$; its coefficient chain
  is orthogonal to every $\mathbf h_{\mu_j}$.
  (ii) If the sum is finite, the Blaschke product $B_j$ with zeros $\bar\mu_i$,
  $i \neq j$, has a coefficient chain $b_j$ orthogonal to $\mathbf h_{\mu_i}$ for
  $i \neq j$, with $\ip{\mathbf h_{\mu_j}}{b_j} = B_j(\bar\mu_j) \neq 0$; so $\mathbf h_{\mu_j}$
  is not in the closed span of the others.  If the sum is infinite, it stays
  infinite when one term is removed, so by (i) the others already span a dense
  subspace.  A basis is complete and minimal.
  (iii) The map $T z = (\ip{\hat{\mathbf h}_j}{z})_j = ((1 - \abs{\mu_j}^2)^{1/2}F_z(\bar\mu_j))_j$
  takes $H^2$ onto $\ell^2$ if and only if the points $\bar\mu_j$ satisfy
  $\inf_j\prod_{i \neq j}\rho(\bar\mu_i, \bar\mu_j) > 0$ \cite{SS61}, the condition of
  Carleson's interpolation theorem \cite{Car58}, and $\rho(\bar\mu_i, \bar\mu_j) =
  \rho(\mu_i, \mu_j)$.  When it does, $T$ is bounded, by the closed graph theorem.  The
  synthesis map $c \mapsto \sum_jc_j\hat{\mathbf h}_j$ is the adjoint of $T$, since
  $\ip{\sum_jc_j\hat{\mathbf h}_j}{z} = \ip{c}{Tz}$, and the $\hat{\mathbf h}_j$ form a
  Riesz sequence exactly when this map is bounded and bounded below, that is, by
  the closed range theorem, exactly when $T$ is bounded and onto.
\end{proof}

\begin{remark}[Spirals opening towards one helix]
  \label{rem:spiral-independence}
  Near a single helix the three notions separate.  For $\mu_j = 1 - 2^{-j}$ the
  ratios satisfy Carleson's condition, so these spirals, which open towards the
  helix with ratio $1$, stay uniformly independent, and by (i) they span a
  proper closed subspace.  For $\mu_j = 1 - 1/(j + 1)$ the sum diverges: the spirals
  are complete, and each is a limit of combinations of the others.  Merging two
  Carleson sequences whose points pair off with $\rho(\mu, \mu') \to 0$ along the
  pairs gives a minimal family that is not a Riesz sequence.  For a finite family of
  normalized spirals the distance from $\hat{\mathbf h}_j$ to the span of the
  others is $\prod_{i \neq j}\rho(\mu_i, \mu_j)$, the modulus at $\bar\mu_j$ of the
  Blaschke product with zeros $\bar\mu_i$, $i \neq j$; Carleson's condition asks
  for these distances to be bounded below.
\end{remark}

\clearpage
\part{Holonomy and Braids}
\label{part:transport}
\section{Holonomy and the Energy Shift}
\label{sec:holonomy}

So far rotation about the height axis has been a symmetry to divide out.  The
shape layer is what survives the quotient (Remark~\ref{rem:two-layers}), and
the energy shift of Theorem~\ref{thm:shift} hides in its fibres.  The quotient
map is a principal $U(1)$-bundle, and the motion of the vertices equips it with
a connection: a motion is \emph{horizontal} when its angular momentum about
the axis vanishes.  This section works out that connection and what it sees.
Its curvature is twice the Fubini--Study form of \S\ref{sec:cpn}, so a cycle
of shapes performed without angular momentum returns the linkage rotated
through an angle fixed by the area the cycle spans: the falling cat in its
simplest, abelian form.  Under Schr\"odinger evolution the angular momentum is
minus the mean energy, and the rotation of the linkage over a cycle splits into
a dynamical part, which carries the energy shift, and a geometric part, which
belongs to the shape layer.  None of this is new as mathematics.  The
connection is the mechanical connection of a system with symmetry
\cite{Gui84, MMR90, Mon93, LR97}, and for Schr\"odinger evolution the
geometric part is the Aharonov--Anandan phase \cite{AA87}, the non-adiabatic
form of Berry's phase \cite{Ber84, Sim83}.  What the linkage adds is a
mechanical reading of these objects as rotations about the axis, and a precise
sense in which the two layers of \S\ref{sec:spectral} are the base and the
fibre of a bundle with connection.

\medskip\noindent\textbf{Conventions.}
Let $Q = \C^n \setminus \{0\}$ be the set of linkages not contained in the
height axis $\calA$.  The circle $U(1)$ acts on $Q$ by $z \mapsto e^{i\vartheta}z$,
the rotation through $\vartheta$ about $\calA$ in the complex orientation
(Proposition~\ref{prop:center}), and $B = Q/U(1)$ is the space of
\emph{shapes modulo rotation}, with quotient map $\pi$.  In this section
translations are not divided out; we return to them in
\S\ref{subsec:holonomy-axis}.  The action is free, and $\pi$ is the principal
$U(1)$-bundle
$(0,\infty) \times S^{2n-1} \to (0,\infty) \times \CP^{n-1}$,
$z \mapsto (\norm z, [z])$, the Hopf fibration times a half-line.  We write
$\mathrm{pr} : B \to \CP^{n-1}$ for the second factor, so that
$\mathrm{pr}(\pi(z)) = [z]$ is the shape modulo rotation and scale.  A tangent
vector to $\CP^{n-1}$ at $[z]$ is represented by a unique $u' \in \C^n$ with
$\ip{z}{u'} = 0$: the image of $u \in \C^n$ under the differential of
$z \mapsto [z]$ is represented by $u' = u - (\ip zu/\norm z^2)\,z$.  In this
representation the Fubini--Study metric of \S\ref{sec:cpn} is
$g_{FS}(u', v') = \Re\ip{u'}{v'}/\norm z^2$, the complex structure is
multiplication by $i$, and the K\"ahler form is
\[
  \omega_{FS}(u', v') \;=\; g_{FS}(iu', v') \;=\; \frac{\Im\ip{u'}{v'}}{\norm z^2}.
\]
Vertex $k$ moves in its plane $\Pi_k$.  We give every vertex unit mass, so a
motion $z(t)$ of the linkage has kinetic energy $\frac12\norm{\dot z}^2$ and
moment of inertia $\norm z^2 = \sum_k r_k^2$ about $\calA$, where
$z_k = r_ke^{i\alpha_k}$.  Its \emph{angular momentum about $\calA$}, in the
complex orientation, is
\[
  L(z, \dot z) \;=\; \sum_k r_k^2\,\dot\alpha_k \;=\; \sum_k \Im(\bar z_k\dot z_k)
  \;=\; \Im\ip{z}{\dot z} ;
\]
the middle expression makes sense also where some $z_k = 0$.  Since the
complex orientation is the right-hand orientation about $+e_3$
(Remark~\ref{rem:orientation}), it is the angular momentum
$e_3 \cdot \sum_k (P_k - \iota_k(0)) \times \dot P_k$ of mechanics.

\subsection{The Angular-Momentum Connection}
\label{subsec:connection}

\begin{definition}[Angular-momentum connection]
  \label{def:connection}
  For $z \in Q$ and $v \in T_zQ = \C^n$ put
  \[
    A_z(v) \;=\; \frac{\Im\ip{z}{v}}{\norm z^2} \;=\; \frac{L(z, v)}{\norm z^2}.
  \]
  Thus $A(\dot z)$ is the angular velocity $a$ of the rigid rotation
  $\dot z = iaz$ that has the same angular momentum as $\dot z$.
\end{definition}

\begin{proposition}[The connection and its curvature]
  \label{prop:connection}
  \begin{enumerate}[label=(\roman*)]
    \item $A$ is a connection form on the principal bundle $\pi$:
      $A_{e^{i\vartheta}z}(e^{i\vartheta}v) = A_z(v)$, and $A_z(iz) = 1$ on the
      generator $iz$ of the action.  It is also invariant under dilations,
      $A_{sz}(sv) = A_z(v)$ for $s > 0$, and $A_z(z) = 0$.
    \item The horizontal space $\ker A_z$ is the orthogonal complement of the
      fibre direction $i\R z$ for the real inner product $\Re\ip\cdot\cdot$, so
      a motion is horizontal if and only if its angular momentum about $\calA$
      vanishes.  Every velocity splits orthogonally as
      $\dot z = A(\dot z)\,iz + \dot z_h$ with $\dot z_h$ horizontal, and
      \[
        \norm{\dot z}^2 = \frac{L(z, \dot z)^2}{\norm z^2} + \norm{\dot z_h}^2,
        \qquad
        \frac{\norm{\dot z_h}^2}{\norm z^2}
        = \Bigl(\frac{d}{dt}\log\norm z\Bigr)^2
        + \Bigl\|\frac{d}{dt}[z]\Bigr\|_{FS}^2 .
      \]
      The kinetic energy is the energy of the rotation about $\calA$ plus the
      energy of the change of shape.  Among the motions $e^{i\eta(t)}z(t)$
      with the same shapes, those with zero angular momentum at time $t$, and
      only those, have the least kinetic energy at time $t$.
    \item The curvature is twice the Fubini--Study form:
      $dA = (\mathrm{pr} \circ \pi)^*(2\omega_{FS})$, that is,
      \[
        dA_z(u, v) \;=\; \frac{2\Im\ip{u'}{v'}}{\norm z^2},
      \]
      where $u', v'$ are the components of $u, v$ orthogonal to $z$.  On every
      projective line $\CP^1 \subset \CP^{n-1}$, $\int_{\CP^1}\omega_{FS} = \pi$,
      so the curvature has flux $2\pi$ through it.
  \end{enumerate}
\end{proposition}
\begin{proof}
  (i) $\ip{e^{i\vartheta}z}{e^{i\vartheta}v} = \ip zv$ and
  $\norm{e^{i\vartheta}z} = \norm z$, and $\ip z{iz} = i\norm z^2$; the vector
  $iz = \frac{d}{d\vartheta}e^{i\vartheta}z\big|_{\vartheta = 0}$ generates the
  action.  Numerator and denominator of $A$ are homogeneous of degree $2$ under
  dilations, and $\ip zz$ is real.

  (ii) $\Im\ip zv = \Re\ip{iz}{v}$, so $\ker A_z = (i\R z)^\perp$, and the
  component of $v$ along $iz$ is $\Re\ip{iz}v\,iz/\norm z^2 = A_z(v)\,iz$;
  Pythagoras gives the first identity.  For the second, write
  $\dot z = (\ip z{\dot z}/\norm z^2)\,z + \dot z'$ with $\ip z{\dot z'} = 0$.
  Then $\dot z_h = (\Re\ip z{\dot z}/\norm z^2)\,z + \dot z'$, the two terms
  are orthogonal, $\Re\ip z{\dot z}/\norm z^2 = \frac{d}{dt}\log\norm z$, and
  $\norm{\dot z'}^2/\norm z^2 = \norm{\dot z}^2/\norm z^2 - \abs{\ip z{\dot z}}^2/\norm z^4$
  is the squared Fubini--Study speed of $[z]$ by the formula of
  \S\ref{sec:cpn}.  Finally
  $\frac{d}{dt}(e^{i\eta}z) = e^{i\eta}\bigl((A(\dot z) + \dot\eta)\,iz + \dot z_h\bigr)$,
  whose squared norm $(A(\dot z) + \dot\eta)^2\norm z^2 + \norm{\dot z_h}^2$ is
  least exactly when $\dot\eta = -A(\dot z)$, that is, when $e^{i\eta}z$ has
  zero angular momentum.

  (iii) Write $z_k = x_k + iy_k$.  The $1$-form
  $\Im\ip z{dz} = \sum_k(x_k\,dy_k - y_k\,dx_k)$ has exterior derivative
  $2\sum_k dx_k \wedge dy_k$, whose value on $(u, v)$ is $2\Im\ip uv$.  With
  $N = \norm z^2$, so that $dN(u) = 2\Re\ip zu$, we get
  \[
    dA_z(u, v) = \frac{2}{N}\Bigl[\Im\ip uv
      - \frac{\Re\ip zu\,\Im\ip zv - \Re\ip zv\,\Im\ip zu}{N}\Bigr].
  \]
  Write $u = az + u'$ and $v = bz + v'$ with $a = \ip zu/N$, $b = \ip zv/N$
  and $u', v' \perp z$.  Then $\Im\ip uv = N\Im(\bar ab) + \Im\ip{u'}{v'}$,
  while
  $\Re\ip zu\,\Im\ip zv - \Re\ip zv\,\Im\ip zu = N^2(\Re a\,\Im b - \Re b\,\Im a)
  = N^2\Im(\bar ab)$.  Hence $dA_z(u, v) = 2\Im\ip{u'}{v'}/N$, which is
  $2\omega_{FS}$ evaluated on the images of $u$ and $v$ in $\CP^{n-1}$.  For
  the flux, a unitary change of coordinates preserves $A$ and $\omega_{FS}$ and
  moves any projective line to the closure of $\{[1 : w : 0 : \cdots : 0]\}$.
  In the chart $w = x + iy$ the metric of \S\ref{sec:cpn} is
  $\abs{dw}^2/(1 + \abs w^2)^2$, so
  $\omega_{FS} = dx \wedge dy/(1 + \abs w^2)^2$ and
  $\int_{\CP^1}\omega_{FS} = \int_0^\infty 2\pi\rho\,d\rho/(1 + \rho^2)^2 = \pi$.
\end{proof}

In mechanics $A$ is the \emph{mechanical connection}: momentum divided by
the locked moment of inertia \cite{Gui84, MMR90, LR97}.  On the unit sphere it
is the standard connection of the Hopf fibration, and for unit vectors
$\psi$ it is minus Berry's connection $i\ip\psi{d\psi}$.  Its curvature has
flux $2\pi$ through a projective line, so the Hopf fibration has Chern number
one.  That the bundle is not trivial can also be seen without differential
geometry.

\begin{corollary}[No continuous heading]
  \label{cor:heading}
  Let $n \geq 2$.  There is no continuous function $\nu : Q \to \R/2\pi\Z$ with
  $\nu(e^{i\vartheta}z) = \nu(z) + \vartheta$ for all $z$ and $\vartheta$;
  equivalently, $\pi$ has no continuous section.  No rule that assigns to
  every linkage off the axis a heading turning with the linkage can be
  continuous.  For $n = 1$, $\nu(z) = \arg z$ is such a rule.
\end{corollary}
\begin{proof}
  A continuous section $s$ gives the heading $\nu(z) = \arg\ip{s(\pi(z))}{z}$,
  and a heading gives the section $\pi(z) \mapsto e^{-i\nu(z)}z$.  Suppose
  $\nu$ exists.  Since $Q \cong (0,\infty) \times S^{2n-1}$ is simply connected
  for $n \geq 2$, $\nu$ lifts to a continuous $\tilde\nu : Q \to \R$.  For
  fixed $z$, the function
  $\vartheta \mapsto \tilde\nu(e^{i\vartheta}z) - \tilde\nu(z) - \vartheta$ is
  continuous on $\R$ with values in $2\pi\Z$ and vanishes at $\vartheta = 0$,
  so it vanishes identically; but at $\vartheta = 2\pi$ it equals $-2\pi$.
\end{proof}

Every concrete heading, such as the direction of a fixed vertex or of
$\ip uz$ for a fixed $u$, breaks down where it is undefined, at
$\ip uz = 0$.  The curvature gives a second proof: a smooth section $s$ over a
projective line would turn $s^*A$ into a $1$-form with
$d(s^*A) = 2\omega_{FS}$ there, and Stokes' theorem would give
$2\pi = \int_{\CP^1}2\omega_{FS} = 0$.

\subsection{Cycles of Shapes}
\label{subsec:cycles}

\begin{theorem}[Rotation produced by a cycle of shapes]
  \label{thm:holonomy}
  Let $z : [0, T] \to Q$ be a piecewise $C^1$ motion whose shape returns,
  $\pi(z(T)) = \pi(z(0))$, so that $z(T) = e^{i\gamma}z(0)$ for a unique
  $\gamma \in \R/2\pi\Z$, and let $\sigma = \pi \circ z$ be its cycle of
  shapes.  Then
  \begin{equation}
    \label{eq:holonomy}
    \gamma \;\equiv\; \int_0^T A(\dot z(t))\,dt \;+\; \hol(\sigma) \pmod{2\pi},
  \end{equation}
  where the \emph{holonomy} $\hol(\sigma) \in \R/2\pi\Z$ depends only on the
  loop $\mathrm{pr} \circ \sigma$ in $\CP^{n-1}$, up to orientation-preserving
  reparametrization: not on the motion realizing $\sigma$, and not on the size
  of the linkage along it.  Moreover:
  \begin{enumerate}[label=(\roman*)]
    \item $z_h(t) = e^{-i\int_0^tA(\dot z)}z(t)$ is the unique motion with zero
      angular momentum, the same shapes and $z_h(0) = z(0)$, and
      $z_h(T) = e^{i\hol(\sigma)}z(0)$.
    \item If $f : \bar D \to \CP^{n-1}$ is a smooth map on the closed unit disc
      whose boundary loop $\theta \mapsto f(e^{i\theta})$,
      $0 \leq \theta \leq 2\pi$, is $\mathrm{pr} \circ \sigma$ up to
      orientation-preserving reparametrization, then
      \[
        \hol(\sigma) \;\equiv\; -2\int_D f^*\omega_{FS} \pmod{2\pi}.
      \]
  \end{enumerate}
\end{theorem}
\begin{proof}
  The action is free, so $\gamma$ exists and is unique.  Put
  $\beta(t) = \int_0^tA(\dot z)$ and $z_h = e^{-i\beta}z$.  By
  Proposition~\ref{prop:connection}(i),
  $A(\dot z_h) = A_{e^{-i\beta}z}\bigl(e^{-i\beta}(\dot z - i\dot\beta z)\bigr)
  = A(\dot z) - \dot\beta = 0$.  The other motions with the same shapes
  starting at $z(0)$ are the $e^{i\eta}z_h$ with $\eta(0) = 0$, and
  $A\bigl(\tfrac{d}{dt}(e^{i\eta}z_h)\bigr) = \dot\eta$, so $z_h$ is the only
  horizontal one.  It ends at $z_h(T) = e^{i(\gamma - \beta(T))}z(0)$, and we
  define $\hol(\sigma) = \gamma - \beta(T)$, which is \eqref{eq:holonomy}.

  Now let $w : [0, T'] \to Q$ be another motion whose shape returns, with
  $\mathrm{pr} \circ \pi \circ w = \mathrm{pr} \circ \sigma \circ \tau$ for an
  increasing piecewise $C^1$ bijection $\tau : [0, T'] \to [0, T]$.  Then
  $w(t) \in \C^*z(\tau(t))$ for every $t$, so $w = \lambda\cdot(z \circ \tau)$
  with $\lambda = \ip{z \circ \tau}{w}/\norm{z \circ \tau}^2$ piecewise $C^1$
  and nonvanishing, and $\lambda = e^{\rho + i\eta}$ with $\rho, \eta$ real and
  piecewise $C^1$.  By Proposition~\ref{prop:connection}(i),
  $A(\dot w) = \dot\eta + \dot\tau\,A(\dot z \circ \tau)$, so
  $\int_0^{T'}A(\dot w) = \eta(T') - \eta(0) + \int_0^TA(\dot z)$.  Comparing
  $w(T') = e^{i\gamma_w}w(0)$ with $z(T) = e^{i\gamma}z(0)$ gives
  $e^{i\gamma_w} = e^{i\gamma}\lambda(T')/\lambda(0)$, so
  $\gamma_w \equiv \gamma + \eta(T') - \eta(0)$.  Hence
  $\gamma_w - \int A(\dot w) \equiv \gamma - \int A(\dot z)$, which proves the
  independence.

  (ii) Since $\bar D$ is contractible, $f$ lifts to a smooth map
  $Z : \bar D \to S^{2n-1}$ with $[Z] = f$; for instance, transport a point
  over $f(0)$ horizontally along the radii of $\bar D$.  The motion
  $\theta \mapsto Z(e^{i\theta})$ is closed, so its rotation is $0$, and it
  realizes $\mathrm{pr} \circ \sigma$ up to reparametrization.  By the first
  part and Stokes' theorem,
  \[
    \hol(\sigma) \;\equiv\; -\oint_{\partial D}Z^*A \;=\; -\int_D Z^*dA
    \;=\; -2\int_D Z^*(\mathrm{pr} \circ \pi)^*\omega_{FS}
    \;=\; -2\int_D f^*\omega_{FS} . \qedhere
  \]
\end{proof}

Since $\CP^{n-1}$ is simply connected, every smooth loop bounds a smooth
disc, so (ii) computes every holonomy.  When $f$ is holomorphic,
$f^*\omega_{FS}$ is the area form of $f^*g_{FS}$, and the cycle turns the
linkage through minus twice the Fubini--Study area of the disc
(Example~\ref{ex:spiral-holonomy}).

\begin{figure}[!t]
  \centering
\begin{tikzpicture}[line join=round]
\path[lkplanefill] (0.58,2.025) -- (-2.511,1.461) -- (-0.58,0.557) -- (2.511,1.121) -- cycle;
\node[lklab, lkgray, anchor=east] at (-2.511,1.461) {$\Pi_{1}$};
\path[lkplanefill] (0.58,3.316) -- (-2.511,2.752) -- (-0.58,1.848) -- (2.511,2.413) -- cycle;
\node[lklab, lkgray, anchor=east] at (-2.511,2.752) {$\Pi_{2}$};
\draw[lkaxis, -{Stealth[length=1.8mm,width=1.3mm]}] (0,0.581) -- (0,3.55);
\node[lklab, lkgray, anchor=south] at (0,3.55) {$\mathcal A$};
\node[lkgdot] at (0,1.291) {};
\node[lkgdot] at (0,2.582) {};
\draw[lkgray!55, line width=0.4pt, dash pattern=on 1.5pt off 1pt] (-1.145,1.082) -- (-1.096,1.06) -- (-1.042,1.04) -- (-0.983,1.021) -- (-0.921,1.002) -- (-0.854,0.985) -- (-0.784,0.97) -- (-0.71,0.955) -- (-0.634,0.943) -- (-0.554,0.931) -- (-0.473,0.921) -- (-0.389,0.913) -- (-0.304,0.906) -- (-0.217,0.901) -- (-0.129,0.898) -- (-0.041,0.896) -- (0.047,0.897) -- (0.135,0.898) -- (0.223,0.902) -- (0.309,0.907) -- (0.395,0.914) -- (0.478,0.922) -- (0.56,0.932) -- (0.639,0.943) -- (0.715,0.956) -- (0.789,0.971) -- (0.859,0.986) -- (0.925,1.004) -- (0.987,1.022) -- (1.045,1.041) -- (1.099,1.062) -- (1.148,1.083) -- (1.192,1.106) -- (1.231,1.129) -- (1.265,1.153) -- (1.293,1.177) -- (1.315,1.202) -- (1.332,1.228) -- (1.344,1.253) -- (1.349,1.279) -- (1.349,1.305) -- (1.343,1.331) -- (1.331,1.356) -- (1.314,1.381) -- (1.291,1.406) -- (1.262,1.431) -- (1.228,1.455) -- (1.189,1.478) -- (1.145,1.5) -- (1.096,1.522) -- (1.042,1.542) -- (0.983,1.561) -- (0.921,1.58) -- (0.854,1.597) -- (0.784,1.612) -- (0.71,1.627) -- (0.634,1.64) -- (0.554,1.651) -- (0.473,1.661) -- (0.389,1.669) -- (0.304,1.676) -- (0.217,1.681) -- (0.129,1.684) -- (0.041,1.686) -- (-0.047,1.685) -- (-0.135,1.684) -- (-0.223,1.68) -- (-0.309,1.675) -- (-0.395,1.668) -- (-0.478,1.66) -- (-0.56,1.65) -- (-0.639,1.639) -- (-0.715,1.626) -- (-0.789,1.611) -- (-0.859,1.596) -- (-0.925,1.579) -- (-0.987,1.56) -- (-1.045,1.541) -- (-1.099,1.52) -- (-1.148,1.499) -- (-1.192,1.476) -- (-1.231,1.453) -- (-1.265,1.429) -- (-1.293,1.405) -- (-1.315,1.38) -- (-1.332,1.354) -- (-1.344,1.329) -- (-1.349,1.303) -- (-1.349,1.277) -- (-1.343,1.251) -- (-1.331,1.226) -- (-1.314,1.201) -- (-1.291,1.176) -- (-1.262,1.151) -- (-1.228,1.127) -- (-1.189,1.104) -- (-1.145,1.082);
\draw[lkgray!55, line width=0.4pt, dash pattern=on 1.5pt off 1pt] (-0.71,2.452) -- (-0.679,2.439) -- (-0.646,2.426) -- (-0.61,2.414) -- (-0.571,2.403) -- (-0.53,2.393) -- (-0.486,2.383) -- (-0.44,2.374) -- (-0.393,2.366) -- (-0.344,2.359) -- (-0.293,2.353) -- (-0.241,2.348) -- (-0.188,2.344) -- (-0.135,2.34) -- (-0.08,2.338) -- (-0.026,2.337) -- (0.029,2.337) -- (0.084,2.339) -- (0.138,2.341) -- (0.192,2.344) -- (0.245,2.348) -- (0.297,2.353) -- (0.347,2.359) -- (0.396,2.366) -- (0.444,2.374) -- (0.489,2.383) -- (0.532,2.393) -- (0.573,2.404) -- (0.612,2.415) -- (0.648,2.427) -- (0.681,2.44) -- (0.712,2.453) -- (0.739,2.467) -- (0.763,2.482) -- (0.784,2.496) -- (0.801,2.511) -- (0.816,2.527) -- (0.826,2.543) -- (0.833,2.559) -- (0.837,2.575) -- (0.836,2.591) -- (0.833,2.607) -- (0.826,2.622) -- (0.815,2.638) -- (0.8,2.654) -- (0.783,2.669) -- (0.762,2.684) -- (0.737,2.698) -- (0.71,2.712) -- (0.679,2.725) -- (0.646,2.738) -- (0.61,2.75) -- (0.571,2.761) -- (0.53,2.772) -- (0.486,2.781) -- (0.44,2.79) -- (0.393,2.798) -- (0.344,2.805) -- (0.293,2.811) -- (0.241,2.816) -- (0.188,2.82) -- (0.135,2.824) -- (0.08,2.826) -- (0.026,2.827) -- (-0.029,2.827) -- (-0.084,2.826) -- (-0.138,2.823) -- (-0.192,2.82) -- (-0.245,2.816) -- (-0.297,2.811) -- (-0.347,2.805) -- (-0.396,2.798) -- (-0.444,2.79) -- (-0.489,2.781) -- (-0.532,2.771) -- (-0.573,2.76) -- (-0.612,2.749) -- (-0.648,2.737) -- (-0.681,2.724) -- (-0.712,2.711) -- (-0.739,2.697) -- (-0.763,2.683) -- (-0.784,2.668) -- (-0.801,2.653) -- (-0.816,2.637) -- (-0.826,2.621) -- (-0.833,2.605) -- (-0.837,2.589) -- (-0.836,2.573) -- (-0.833,2.558) -- (-0.826,2.542) -- (-0.815,2.526) -- (-0.8,2.51) -- (-0.783,2.495) -- (-0.762,2.481) -- (-0.737,2.466) -- (-0.71,2.452);
\draw[lkgray!30, line width=0.6pt] (-1.079,1.054) -- (-0.164,2.342);
\draw[lkgray!30, line width=0.6pt] (-0.635,0.943) -- (-0.813,2.524);
\draw[lkgray!30, line width=0.6pt] (-0.073,0.897) -- (-0.523,2.773);
\draw[lkblue, line width=0.9pt, -{Stealth[length=1.8mm,width=1.3mm]}] (-1.321,1.209) -- (-1.312,1.198) -- (-1.302,1.187) -- (-1.291,1.175) -- (-1.279,1.164) -- (-1.265,1.153) -- (-1.251,1.142) -- (-1.235,1.132) -- (-1.218,1.121) -- (-1.201,1.111) -- (-1.182,1.1) -- (-1.162,1.09) -- (-1.141,1.08) -- (-1.12,1.07) -- (-1.097,1.061) -- (-1.073,1.051) -- (-1.048,1.042) -- (-1.023,1.033) -- (-0.996,1.025) -- (-0.969,1.016) -- (-0.941,1.008) -- (-0.912,1) -- (-0.882,0.992) -- (-0.851,0.985) -- (-0.82,0.977) -- (-0.788,0.97) -- (-0.755,0.964) -- (-0.722,0.957) -- (-0.688,0.951) -- (-0.653,0.946) -- (-0.618,0.94) -- (-0.582,0.935) -- (-0.546,0.93) -- (-0.509,0.925) -- (-0.472,0.921) -- (-0.434,0.917) -- (-0.396,0.914) -- (-0.358,0.91) -- (-0.319,0.907) -- (-0.28,0.905) -- (-0.241,0.903) -- (-0.202,0.901) -- (-0.162,0.899) -- (-0.122,0.898) -- (-0.083,0.897) -- (-0.043,0.897) -- (-0.003,0.896) -- (0.037,0.896) -- (0.077,0.897) -- (0.117,0.898) -- (0.157,0.899) -- (0.196,0.9) -- (0.236,0.902) -- (0.275,0.905) -- (0.314,0.907) -- (0.352,0.91) -- (0.391,0.913) -- (0.429,0.917) -- (0.466,0.921) -- (0.504,0.925);
\draw[lkverm, line width=0.9pt, -{Stealth[length=1.8mm,width=1.3mm]}] (0.675,2.437) -- (0.658,2.431) -- (0.641,2.425) -- (0.623,2.419) -- (0.605,2.413) -- (0.585,2.407) -- (0.565,2.402) -- (0.545,2.396) -- (0.524,2.391) -- (0.502,2.386) -- (0.48,2.382) -- (0.458,2.377) -- (0.435,2.373) -- (0.411,2.369) -- (0.387,2.365) -- (0.363,2.361) -- (0.338,2.358) -- (0.313,2.355) -- (0.287,2.352) -- (0.261,2.35) -- (0.235,2.347) -- (0.209,2.345) -- (0.182,2.343) -- (0.155,2.342) -- (0.128,2.34) -- (0.101,2.339) -- (0.074,2.338) -- (0.047,2.338) -- (0.02,2.337) -- (-0.008,2.337) -- (-0.035,2.338) -- (-0.062,2.338) -- (-0.09,2.339) -- (-0.117,2.34) -- (-0.144,2.341) -- (-0.17,2.342) -- (-0.197,2.344) -- (-0.224,2.346) -- (-0.25,2.348) -- (-0.276,2.351) -- (-0.301,2.354) -- (-0.327,2.357) -- (-0.352,2.36) -- (-0.376,2.363) -- (-0.401,2.367) -- (-0.424,2.371) -- (-0.448,2.375) -- (-0.47,2.38) -- (-0.493,2.384) -- (-0.515,2.389) -- (-0.536,2.394) -- (-0.557,2.399) -- (-0.577,2.405) -- (-0.596,2.41) -- (-0.615,2.416) -- (-0.633,2.422) -- (-0.651,2.428) -- (-0.668,2.434) -- (-0.684,2.441) -- (-0.699,2.447) -- (-0.714,2.454) -- (-0.728,2.461) -- (-0.741,2.468) -- (-0.753,2.475) -- (-0.765,2.483) -- (-0.775,2.49) -- (-0.785,2.497) -- (-0.794,2.505) -- (-0.802,2.512) -- (-0.81,2.52) -- (-0.816,2.528) -- (-0.822,2.536) -- (-0.827,2.544) -- (-0.83,2.552) -- (-0.833,2.559) -- (-0.836,2.567) -- (-0.837,2.575) -- (-0.837,2.583) -- (-0.836,2.591) -- (-0.835,2.599) -- (-0.833,2.607) -- (-0.829,2.615) -- (-0.825,2.623) -- (-0.82,2.631) -- (-0.814,2.639) -- (-0.807,2.647) -- (-0.8,2.654) -- (-0.791,2.662) -- (-0.782,2.669) -- (-0.772,2.677) -- (-0.761,2.684) -- (-0.749,2.691) -- (-0.736,2.698) -- (-0.723,2.705) -- (-0.709,2.712) -- (-0.694,2.719) -- (-0.678,2.725) -- (-0.662,2.732) -- (-0.645,2.738) -- (-0.627,2.744) -- (-0.609,2.75) -- (-0.59,2.756) -- (-0.57,2.761) -- (-0.55,2.767) -- (-0.529,2.772) -- (-0.507,2.777) -- (-0.485,2.781) -- (-0.463,2.786) -- (-0.44,2.79) -- (-0.416,2.794) -- (-0.392,2.798) -- (-0.368,2.802) -- (-0.343,2.805) -- (-0.318,2.808) -- (-0.293,2.811) -- (-0.267,2.814) -- (-0.241,2.816) -- (-0.214,2.819) -- (-0.188,2.82) -- (-0.161,2.822) -- (-0.134,2.824) -- (-0.107,2.825) -- (-0.08,2.826) -- (-0.053,2.826) -- (-0.026,2.827) -- (0.002,2.827) -- (0.029,2.827) -- (0.056,2.826) -- (0.084,2.826) -- (0.111,2.825) -- (0.138,2.823) -- (0.165,2.822) -- (0.191,2.82) -- (0.218,2.818) -- (0.244,2.816) -- (0.27,2.814) -- (0.296,2.811) -- (0.321,2.808) -- (0.346,2.805) -- (0.371,2.801);
\draw[lkgray!60, line width=1.5pt, line cap=round] (-1.321,1.209) -- (0.675,2.437);
\node[circle, fill=lkgray!70, inner sep=0pt, minimum size=3.4pt] at (-1.321,1.209) {};
\node[circle, fill=lkgray!70, inner sep=0pt, minimum size=3.4pt] at (0.675,2.437) {};
\draw[black, line width=1.3pt, line cap=round] (0.504,0.925) -- (0.371,2.801);
\node[lkdot] at (0.504,0.925) {};
\node[lkdot] at (0.371,2.801) {};
\node[lklab, lkgray] at (-1.371,0.929) {$P_1$};
\node[lklab, lkgray] at (0.975,2.487) {$P_2$};
\node[lklab, lkblue] at (-0.749,0.528) {$+100^\circ$};
\node[lklab, lkverm] at (-1.248,2.876) {$-260^\circ$};
\node[font=\footnotesize, anchor=west] at (-2.511,4.166) {(a) zero angular momentum about $\mathcal A$};
\draw[lkgray, line width=0.6pt] (5.511,1.837) circle (1.75);
\path[fill=lkblue!16] (3.975,2.675) -- (3.968,2.66) -- (3.961,2.645) -- (3.956,2.63) -- (3.951,2.614) -- (3.948,2.599) -- (3.945,2.584) -- (3.944,2.568) -- (3.944,2.553) -- (3.945,2.538) -- (3.947,2.522) -- (3.95,2.507) -- (3.954,2.492) -- (3.959,2.476) -- (3.965,2.461) -- (3.973,2.446) -- (3.981,2.431) -- (3.99,2.416) -- (4.001,2.401) -- (4.012,2.386) -- (4.025,2.372) -- (4.038,2.357) -- (4.053,2.343) -- (4.068,2.329) -- (4.085,2.315) -- (4.103,2.301) -- (4.121,2.287) -- (4.14,2.273) -- (4.161,2.26) -- (4.182,2.247) -- (4.204,2.234) -- (4.227,2.221) -- (4.251,2.209) -- (4.276,2.197) -- (4.302,2.185) -- (4.328,2.173) -- (4.356,2.161) -- (4.384,2.15) -- (4.413,2.139) -- (4.442,2.129) -- (4.473,2.118) -- (4.504,2.108) -- (4.536,2.098) -- (4.568,2.089) -- (4.601,2.08) -- (4.635,2.071) -- (4.669,2.063) -- (4.704,2.055) -- (4.739,2.047) -- (4.775,2.04) -- (4.812,2.033) -- (4.849,2.026) -- (4.886,2.02) -- (4.924,2.014) -- (4.962,2.008) -- (5.001,2.003) -- (5.04,1.998) -- (5.079,1.994) -- (5.119,1.99) -- (5.159,1.986) -- (5.199,1.983) -- (5.239,1.98) -- (5.28,1.977) -- (5.32,1.975) -- (5.361,1.974) -- (5.402,1.972) -- (5.443,1.971) -- (5.484,1.971) -- (5.525,1.971) -- (5.566,1.971) -- (5.607,1.972) -- (5.648,1.973) -- (5.689,1.975) -- (5.729,1.977) -- (5.77,1.979) -- (5.81,1.982) -- (5.851,1.985) -- (5.891,1.988) -- (5.93,1.992) -- (5.97,1.996) -- (6.009,2.001) -- (6.047,2.006) -- (6.086,2.012) -- (6.124,2.018) -- (6.161,2.024) -- (6.198,2.03) -- (6.235,2.037) -- (6.271,2.044) -- (6.307,2.052) -- (6.342,2.06) -- (6.376,2.068) -- (6.41,2.077) -- (6.444,2.086) -- (6.476,2.095) -- (6.508,2.105) -- (6.54,2.115) -- (6.57,2.125) -- (6.6,2.136) -- (6.629,2.146) -- (6.658,2.158) -- (6.685,2.169) -- (6.712,2.181) -- (6.738,2.192) -- (6.763,2.205) -- (6.787,2.217) -- (6.811,2.23) -- (6.833,2.243) -- (6.855,2.256) -- (6.876,2.269) -- (6.895,2.282) -- (6.914,2.296) -- (6.932,2.31) -- (6.949,2.324) -- (6.965,2.338) -- (6.98,2.352) -- (6.993,2.367) -- (7.006,2.381) -- (7.018,2.396) -- (7.029,2.411) -- (7.039,2.426) -- (7.047,2.441) -- (7.055,2.456) -- (7.062,2.471) -- (7.067,2.486) -- (7.072,2.502) -- (7.075,2.517) -- (7.077,2.532) -- (7.079,2.548) -- (7.079,2.563) -- (7.078,2.579) -- (7.076,2.594) -- (7.073,2.609) -- (7.069,2.624) -- (7.064,2.64) -- (7.057,2.655) -- (7.05,2.67) -- (7.05,2.67) -- (7.027,2.712) -- (7.003,2.752) -- (6.977,2.793) -- (6.951,2.832) -- (6.923,2.871) -- (6.894,2.909) -- (6.865,2.946) -- (6.834,2.982) -- (6.803,3.018) -- (6.77,3.052) -- (6.737,3.086) -- (6.702,3.119) -- (6.667,3.151) -- (6.631,3.182) -- (6.594,3.211) -- (6.556,3.24) -- (6.518,3.268) -- (6.478,3.295) -- (6.438,3.321) -- (6.398,3.345) -- (6.357,3.369) -- (6.315,3.391) -- (6.272,3.413) -- (6.229,3.433) -- (6.185,3.451) -- (6.141,3.469) -- (6.097,3.486) -- (6.052,3.501) -- (6.006,3.515) -- (5.961,3.528) -- (5.914,3.539) -- (5.868,3.55) -- (5.821,3.559) -- (5.775,3.567) -- (5.727,3.573) -- (5.68,3.578) -- (5.633,3.582) -- (5.585,3.585) -- (5.538,3.586) -- (5.49,3.586) -- (5.443,3.585) -- (5.395,3.583) -- (5.348,3.579) -- (5.301,3.574) -- (5.254,3.567) -- (5.207,3.56) -- (5.16,3.551) -- (5.114,3.541) -- (5.068,3.529) -- (5.022,3.517) -- (4.976,3.503) -- (4.931,3.488) -- (4.887,3.471) -- (4.843,3.454) -- (4.799,3.435) -- (4.756,3.415) -- (4.713,3.394) -- (4.671,3.372) -- (4.63,3.348) -- (4.589,3.324) -- (4.549,3.298) -- (4.51,3.271) -- (4.471,3.244) -- (4.433,3.215) -- (4.396,3.185) -- (4.36,3.154) -- (4.325,3.123) -- (4.29,3.09) -- (4.257,3.056) -- (4.224,3.022) -- (4.192,2.986) -- (4.161,2.95) -- (4.132,2.913) -- (4.103,2.875) -- (4.075,2.837) -- (4.049,2.797) -- (4.023,2.757) -- (3.999,2.716) -- (3.975,2.675) -- cycle;
\draw[lkblue, line width=1.0pt] (6.895,2.282) -- (6.914,2.296) -- (6.932,2.31) -- (6.949,2.324) -- (6.965,2.338) -- (6.98,2.352) -- (6.993,2.367) -- (7.006,2.381) -- (7.018,2.396) -- (7.029,2.411) -- (7.039,2.426) -- (7.047,2.441) -- (7.055,2.456) -- (7.062,2.471) -- (7.067,2.486) -- (7.072,2.502) -- (7.075,2.517) -- (7.077,2.532) -- (7.079,2.548) -- (7.079,2.563) -- (7.078,2.579) -- (7.076,2.594) -- (7.073,2.609) -- (7.069,2.624) -- (7.064,2.64) -- (7.057,2.655) -- (7.05,2.67);
\draw[lkblue, line width=1.0pt] (3.975,2.675) -- (3.968,2.66) -- (3.961,2.645) -- (3.956,2.63) -- (3.951,2.614) -- (3.948,2.599) -- (3.945,2.584) -- (3.944,2.568) -- (3.944,2.553) -- (3.945,2.538) -- (3.947,2.522) -- (3.95,2.507) -- (3.954,2.492) -- (3.959,2.476) -- (3.965,2.461) -- (3.973,2.446) -- (3.981,2.431) -- (3.99,2.416) -- (4.001,2.401) -- (4.012,2.386) -- (4.025,2.372) -- (4.038,2.357) -- (4.053,2.343) -- (4.068,2.329) -- (4.085,2.315) -- (4.103,2.301) -- (4.121,2.287) -- (4.14,2.273) -- (4.161,2.26) -- (4.182,2.247) -- (4.204,2.234) -- (4.227,2.221) -- (4.251,2.209) -- (4.276,2.197) -- (4.302,2.185) -- (4.328,2.173) -- (4.356,2.161) -- (4.384,2.15) -- (4.413,2.139) -- (4.442,2.129) -- (4.473,2.118) -- (4.504,2.108) -- (4.536,2.098) -- (4.568,2.089) -- (4.601,2.08) -- (4.635,2.071) -- (4.669,2.063) -- (4.704,2.055) -- (4.739,2.047) -- (4.775,2.04) -- (4.812,2.033) -- (4.849,2.026) -- (4.886,2.02) -- (4.924,2.014) -- (4.962,2.008) -- (5.001,2.003) -- (5.04,1.998) -- (5.079,1.994) -- (5.119,1.99) -- (5.159,1.986) -- (5.199,1.983) -- (5.239,1.98) -- (5.28,1.977) -- (5.32,1.975) -- (5.361,1.974) -- (5.402,1.972) -- (5.443,1.971) -- (5.484,1.971) -- (5.525,1.971) -- (5.566,1.971) -- (5.607,1.972) -- (5.648,1.973) -- (5.689,1.975) -- (5.729,1.977) -- (5.77,1.979) -- (5.81,1.982) -- (5.851,1.985) -- (5.891,1.988) -- (5.93,1.992) -- (5.97,1.996) -- (6.009,2.001) -- (6.047,2.006) -- (6.086,2.012) -- (6.124,2.018) -- (6.161,2.024) -- (6.198,2.03) -- (6.235,2.037) -- (6.271,2.044) -- (6.307,2.052) -- (6.342,2.06) -- (6.376,2.068) -- (6.41,2.077) -- (6.444,2.086) -- (6.476,2.095) -- (6.508,2.105) -- (6.54,2.115) -- (6.57,2.125) -- (6.6,2.136) -- (6.629,2.146) -- (6.658,2.158) -- (6.685,2.169) -- (6.712,2.181) -- (6.738,2.192) -- (6.763,2.205) -- (6.787,2.217) -- (6.811,2.23) -- (6.833,2.243) -- (6.855,2.256) -- (6.876,2.269) -- (6.895,2.282);
\draw[lkblue!70, line width=0.6pt, dash pattern=on 1.5pt off 1.2pt] (7.042,2.685) -- (7.032,2.7) -- (7.022,2.715) -- (7.01,2.73) -- (6.998,2.744) -- (6.984,2.759) -- (6.97,2.773) -- (6.954,2.787) -- (6.938,2.802) -- (6.92,2.815) -- (6.902,2.829) -- (6.882,2.843) -- (6.862,2.856) -- (6.841,2.869) -- (6.818,2.882) -- (6.795,2.895) -- (6.771,2.907) -- (6.747,2.92) -- (6.721,2.932) -- (6.694,2.943) -- (6.667,2.955) -- (6.639,2.966) -- (6.61,2.977) -- (6.58,2.987) -- (6.55,2.998) -- (6.519,3.008) -- (6.487,3.018) -- (6.455,3.027) -- (6.422,3.036) -- (6.388,3.045) -- (6.354,3.053) -- (6.319,3.061) -- (6.283,3.069) -- (6.247,3.076) -- (6.211,3.084) -- (6.174,3.09) -- (6.136,3.097) -- (6.099,3.102) -- (6.06,3.108) -- (6.022,3.113) -- (5.983,3.118) -- (5.943,3.122) -- (5.904,3.127) -- (5.864,3.13) -- (5.824,3.133) -- (5.784,3.136) -- (5.743,3.139) -- (5.702,3.141) -- (5.662,3.143) -- (5.621,3.144) -- (5.58,3.145) -- (5.539,3.145) -- (5.498,3.145) -- (5.457,3.145) -- (5.416,3.144) -- (5.375,3.143) -- (5.334,3.141) -- (5.293,3.139) -- (5.253,3.137) -- (5.212,3.134) -- (5.172,3.131) -- (5.132,3.128) -- (5.092,3.124) -- (5.053,3.12) -- (5.014,3.115) -- (4.975,3.11) -- (4.937,3.104) -- (4.899,3.099) -- (4.861,3.092) -- (4.824,3.086) -- (4.788,3.079) -- (4.751,3.072) -- (4.716,3.064) -- (4.681,3.056) -- (4.646,3.048) -- (4.612,3.039) -- (4.579,3.03) -- (4.546,3.021) -- (4.514,3.011) -- (4.483,3.001) -- (4.452,2.991) -- (4.422,2.98) -- (4.393,2.97) -- (4.365,2.958) -- (4.337,2.947) -- (4.311,2.935) -- (4.285,2.924) -- (4.26,2.911) -- (4.235,2.899) -- (4.212,2.886) -- (4.189,2.874) -- (4.168,2.86) -- (4.147,2.847) -- (4.127,2.834) -- (4.109,2.82) -- (4.091,2.806) -- (4.074,2.792) -- (4.058,2.778) -- (4.043,2.764) -- (4.029,2.749) -- (4.016,2.735) -- (4.005,2.72) -- (3.994,2.705) -- (3.984,2.69);
\draw[lkgray!50, line width=0.35pt] (7.057,1.529) -- (7.077,1.544) -- (7.097,1.559) -- (7.116,1.575) -- (7.134,1.591) -- (7.151,1.607) -- (7.166,1.623) -- (7.18,1.639) -- (7.194,1.656) -- (7.206,1.672) -- (7.216,1.689) -- (7.226,1.706) -- (7.235,1.723) -- (7.242,1.74) -- (7.248,1.757) -- (7.253,1.774) -- (7.257,1.791) -- (7.26,1.808) -- (7.261,1.825);
\draw[lkgray!50, line width=0.35pt] (3.761,1.831) -- (3.762,1.814) -- (3.765,1.796) -- (3.768,1.779) -- (3.773,1.762) -- (3.778,1.745) -- (3.785,1.728) -- (3.793,1.711) -- (3.803,1.695) -- (3.813,1.678) -- (3.825,1.661) -- (3.838,1.645) -- (3.852,1.629) -- (3.867,1.612) -- (3.883,1.596) -- (3.9,1.58) -- (3.919,1.565) -- (3.938,1.549) -- (3.959,1.534) -- (3.981,1.519) -- (4.003,1.504) -- (4.027,1.489) -- (4.052,1.475) -- (4.078,1.461) -- (4.105,1.447) -- (4.132,1.433) -- (4.161,1.42) -- (4.191,1.406) -- (4.221,1.394) -- (4.253,1.381) -- (4.285,1.369) -- (4.318,1.357) -- (4.352,1.346) -- (4.386,1.334) -- (4.422,1.323) -- (4.458,1.313) -- (4.495,1.303) -- (4.533,1.293) -- (4.571,1.284) -- (4.61,1.275) -- (4.65,1.266) -- (4.69,1.258) -- (4.73,1.25) -- (4.772,1.242) -- (4.814,1.235) -- (4.856,1.229) -- (4.898,1.222) -- (4.942,1.217) -- (4.985,1.211) -- (5.029,1.206) -- (5.073,1.202) -- (5.118,1.198) -- (5.162,1.194) -- (5.207,1.191) -- (5.253,1.188) -- (5.298,1.186) -- (5.344,1.184) -- (5.389,1.183) -- (5.435,1.182) -- (5.481,1.181) -- (5.527,1.181) -- (5.572,1.181) -- (5.618,1.182) -- (5.664,1.183) -- (5.709,1.185) -- (5.755,1.187) -- (5.8,1.19) -- (5.845,1.193) -- (5.89,1.196) -- (5.935,1.2) -- (5.979,1.205) -- (6.023,1.21) -- (6.067,1.215) -- (6.11,1.22) -- (6.153,1.227) -- (6.195,1.233) -- (6.237,1.24) -- (6.278,1.247) -- (6.319,1.255) -- (6.36,1.263) -- (6.4,1.272) -- (6.439,1.281) -- (6.477,1.29) -- (6.515,1.3) -- (6.552,1.31) -- (6.589,1.32) -- (6.624,1.331) -- (6.659,1.342) -- (6.694,1.353) -- (6.727,1.365) -- (6.76,1.377) -- (6.791,1.389) -- (6.822,1.402) -- (6.852,1.415) -- (6.881,1.428) -- (6.909,1.442) -- (6.936,1.456) -- (6.962,1.47) -- (6.987,1.484) -- (7.011,1.499) -- (7.034,1.514) -- (7.057,1.529);
\draw[lkblue, line width=1.0pt, -{Stealth[length=2.2mm,width=1.6mm]}] (4.504,2.108) -- (4.739,2.047);
\node[lkdot] at (5.511,3.459) {};
\node[lklab] at (5.511,3.739) {$z_2 = 0$};
\node[lklab, lkgray] at (5.511,-0.066) {$z_1 = 0$};
\node[font=\small, lkblue] at (5.717,3.27) {$R$};
\node[lklab] at (8.095,2.332) {$t = \frac{r_1^2 - r_2^2}{r_1^2 + r_2^2}$};
\node[font=\footnotesize, anchor=west] at (3.761,4.166) {(b) the loop of shapes on the Hopf sphere};
\node[font=\footnotesize, lkblue, anchor=west] at (7.361,0.174) {$\mathrm{hol}(\sigma) = \tfrac12\,\mathrm{area}(R)$};
\end{tikzpicture}
  \caption{A cycle of shapes without angular momentum
    (Example~\ref{ex:two-vertices}, $r_1 = 1$, $r_2 = 0.62$).  (a) The relative
    angle $\alpha_1 - \alpha_2$ of the two vertices increases by $2\pi$ while
    $r_1^2\dot\alpha_1 + r_2^2\dot\alpha_2 = 0$: $P_1$ advances through
    $\hol(\sigma) = 2\pi r_2^2/(r_1^2 + r_2^2) \approx 100^\circ$ and $P_2$ falls
    back through $360^\circ - \hol(\sigma)$, so the segment (gray: start;
    black: end; faint: intermediate positions) returns to its shape turned
    through $\hol(\sigma)$ about $\calA$, in the complex orientation.  (b) The
    same cycle on the Hopf sphere of \S\ref{sec:cpn}: the circle of latitude
    $t = (r_1^2 - r_2^2)/(r_1^2 + r_2^2)$, traversed in the direction of
    increasing $\arg(z_1\bar z_2)$, bounds the cap $R$ around the pole
    $z_2 = 0$, and $\hol(\sigma)$ is half its area
    (Proposition~\ref{prop:half-area}).}
  \label{fig:holonomy}
\end{figure}
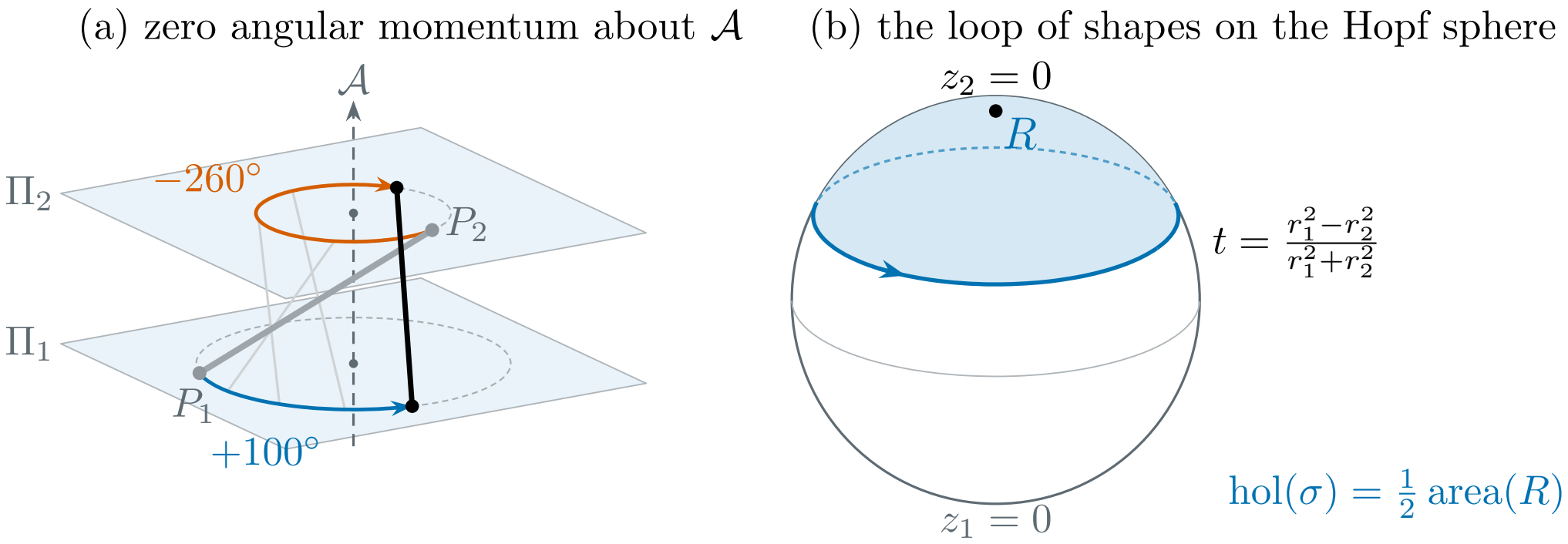

\begin{example}[Two vertices]
  \label{ex:two-vertices}
  Let $n = 2$ and keep the radii $r_1, r_2 > 0$ of the two vertices fixed while
  their relative angle $\psi = \alpha_1 - \alpha_2$ increases by $2\pi$, with
  zero angular momentum $r_1^2\dot\alpha_1 + r_2^2\dot\alpha_2 = 0$.  Then
  \[
    \dot\alpha_1 = \frac{r_2^2}{r_1^2 + r_2^2}\,\dot\psi,
    \qquad
    \dot\alpha_2 = -\frac{r_1^2}{r_1^2 + r_2^2}\,\dot\psi .
  \]
  Over the cycle $\alpha_1$ increases by $2\pi r_2^2/(r_1^2 + r_2^2)$ and
  $\alpha_2$ decreases by
  $2\pi r_1^2/(r_1^2 + r_2^2) = 2\pi - 2\pi r_2^2/(r_1^2 + r_2^2)$, so the
  segment returns to its shape turned through
  \[
    \hol(\sigma) \;=\; \frac{2\pi r_2^2}{r_1^2 + r_2^2}
  \]
  about $\calA$ in the complex orientation (Figure~\ref{fig:holonomy}(a)).  Both
  vertices have moved and no
  torque was applied: the rotation is paid for by the change of shape.  Equal
  radii give a half turn; as $r_2 \to 0$ the second vertex, close to the axis,
  circles it while the first barely moves, and $\hol(\sigma) \to 0$.  On the Hopf sphere of \S\ref{sec:cpn}
  the cycle is a circle of latitude, and $\hol(\sigma)$ is half the area of the
  cap it bounds (Proposition~\ref{prop:half-area} and
  Figure~\ref{fig:holonomy}(b)).  A vector of $\C^2$ is a
  spinor of spin $\frac12$, and the Hopf sphere is its Bloch sphere reflected in a
  plane through the axis, since $h$ records $2z_1\bar z_2$ where the Bloch vector
  records $2\bar z_1z_2$.  So $\hol(\sigma)$ is the geometric phase of the spin
  \cite{Ber84, AA87}: minus half the solid angle on the left of the path of its
  spin direction.
\end{example}

\begin{corollary}[Every rotation without angular momentum]
  \label{cor:reorient}
  Let $n \geq 2$.  For every $z \in Q$ and $\vartheta \in \R$ there is a
  piecewise smooth motion from $z$ to $e^{i\vartheta}z$ with zero angular
  momentum at all times.  For $n = 1$ there is none unless
  $e^{i\vartheta} = 1$.
\end{corollary}
\begin{proof}
  For $a, b \in \C^n$ the straight motion $p(s) = (1 - s)a + sb$,
  $0 \leq s \leq 1$, satisfies $\Im\ip p{\dot p} = \Im\ip ab$, so it has zero
  angular momentum when $\ip ab$ is real, and it avoids $0$ when $\ip ab > 0$,
  because then $\ip a{p(s)} = (1 - s)\norm a^2 + s\ip ab > 0$.  Let
  $n \geq 2$, $R = \norm z$, $\hat z = z/R$, let $u$ be a unit vector with
  $\ip zu = 0$, let $0 < r_2 < 1$ and $r_1 = (1 - r_2^2)^{1/2}$, and put
  $z_1 = R(r_1\hat z + r_2u)$, so that $\ip z{z_1} = R^2r_1 > 0$.  Go straight
  from $z$ to $z_1$; then follow
  $c(t) = R\bigl(r_1e^{i\alpha_1(t)}\hat z + r_2e^{i\alpha_2(t)}u\bigr)$ with
  $\alpha_1, \alpha_2$ as in Example~\ref{ex:two-vertices}, for which
  $\Im\ip c{\dot c} = R^2(r_1^2\dot\alpha_1 + r_2^2\dot\alpha_2) = 0$ and which
  ends at $e^{i\phi}z_1$ with $\phi = 2\pi r_2^2$; then go straight from
  $e^{i\phi}z_1$ to $e^{i\phi}z$.  The composite has zero angular momentum and
  takes $z$ to $e^{i\phi}z$, and $\phi = 2\pi r_2^2$ takes every value in
  $(0, 2\pi)$; the constant motion takes care of $e^{i\vartheta} = 1$.  For
  $n = 1$, $\Im(\bar z\dot z) = r^2\dot\alpha$ with $r > 0$,
  so zero angular momentum forces $\arg z$ to be constant.
\end{proof}

\begin{proposition}[Half the solid angle]
  \label{prop:half-area}
  Let $n = 2$, identify $\R \times \C$ with $\R^3$ by
  $(t, w) \mapsto (t, \Re w, \Im w)$, and orient the unit sphere $S^2$ by its
  outward normal.  Let $\sigma$ be a cycle of shapes whose image under the
  Hopf map of \S\ref{sec:cpn}, $\bar h(\pi(z)) = h(z/\norm z)$, is a smooth
  simple closed curve, traversed as the oriented boundary of a closed region
  $R \subset S^2$ (counterclockwise around $R$ as seen from outside).  Then
  \[
    \hol(\sigma) \;\equiv\; \tfrac12\,\mathrm{area}(R) \pmod{2\pi},
  \]
  half the solid angle that $R$ subtends at the centre.  Equivalently, the
  induced diffeomorphism $\CP^1 \to S^2$ multiplies areas by $4$ and reverses
  orientation.
\end{proposition}
\begin{proof}
  Write $h$ also for the diffeomorphism $\CP^1 \to S^2$,
  $[z] \mapsto h(z/\norm z)$.  In the chart $w = z_2/z_1$, with
  $z = (1, w)/(1 + \abs w^2)^{1/2}$,
  \[
    h \;=\; \Bigl(\frac{1 - \abs w^2}{1 + \abs w^2},\; \frac{2\bar w}{1 + \abs w^2}\Bigr)
    \;=\; S(\bar w),
    \qquad
    S(u) = \Bigl(\frac{1 - \abs u^2}{1 + \abs u^2},\; \frac{2u}{1 + \abs u^2}\Bigr),
  \]
  and $S$ is the inverse of the stereographic projection from $(-1, 0)$.  It
  is classical that $S$ pulls the round metric back to
  $4\abs{du}^2/(1 + \abs u^2)^2$, and $S$ preserves orientation: at $u = 0$
  the vectors $\partial_{\Re u}S = (0, 2, 0)$, $\partial_{\Im u}S = (0, 0, 2)$
  and the outward normal $(1, 0, 0)$ form a positive basis, and the sign of
  the Jacobian is constant on the connected chart.  Since $u = \bar w$ is an
  orientation-reversing isometry of $\abs{dw}^2/(1 + \abs w^2)^2$, $h$ pulls
  the round metric back to $4g_{FS}$ and reverses orientation, so
  $h^*\mathrm{vol}_{S^2} = -4\omega_{FS}$ for the area form
  $\mathrm{vol}_{S^2}$, on the chart and by continuity everywhere.  By the Schoenflies theorem $R$ is a
  smooth closed disc; let $g : \bar D \to R$ be an orientation-preserving
  diffeomorphism and $f = h^{-1} \circ g$.  The boundary loop of $f$ is
  $\mathrm{pr} \circ \sigma$ up to orientation-preserving reparametrization,
  and Theorem~\ref{thm:holonomy}(ii) gives
  $\hol(\sigma) \equiv -2\int_D f^*\omega_{FS} = \frac12\int_D g^*\mathrm{vol}_{S^2}
  = \frac12\,\mathrm{area}(R)$.
\end{proof}

The complementary region has the opposite boundary orientation and area
$4\pi - \mathrm{area}(R)$, and consistently
$\hol(\sigma^{-1}) = -\hol(\sigma) \equiv \frac12(4\pi - \mathrm{area}(R))$.
In Example~\ref{ex:two-vertices},
$\bar h = \bigl(t_0, 2r_1r_2e^{i\psi}/(r_1^2 + r_2^2)\bigr)$ with
$t_0 = (r_1^2 - r_2^2)/(r_1^2 + r_2^2)$.  This is the circle of latitude $t_0$,
run counterclockwise about the pole $z_2 = 0$; it bounds the cap
$\{t \geq t_0\}$, of area $2\pi(1 - t_0) = 4\pi r_2^2/(r_1^2 + r_2^2)$, and
the proposition returns the value $2\pi r_2^2/(r_1^2 + r_2^2)$ found there.

\begin{example}[Turning the twist of a spiral]
  \label{ex:spiral-holonomy}
  Definition~\ref{def:connection} makes sense on $\ell^2 \setminus \{0\}$, and
  the computation in the proof of Theorem~\ref{thm:holonomy}(i) is unchanged.
  Carry the spiral $\mathbf h_\mu = (\mu^{k-1})_{k \geq 1}$ of
  \S\ref{sec:hardy} around a loop $\mu(t)$ that bounds a region
  $W \subset \mathbb D$ counterclockwise, and let $\sigma$ be the cycle of
  shapes.  Since
  $\norm{\mathbf h_\mu}_2^2 = (1 - \abs\mu^2)^{-1}$ and
  $\ip{\mathbf h_\mu}{\dot{\mathbf h}_\mu} = \bar\mu\dot\mu/(1 - \abs\mu^2)^2$,
  \[
    A(\dot{\mathbf h}_\mu) \;=\; \frac{\Im(\bar\mu\dot\mu)}{1 - \abs\mu^2},
    \qquad
    d\Bigl(\frac{\Im(\bar\mu\,d\mu)}{1 - \abs\mu^2}\Bigr)
    = \frac{2\,dx \wedge dy}{(1 - \abs\mu^2)^2}
    \quad (\mu = x + iy).
  \]
  The motion $t \mapsto \mathbf h_{\mu(t)}$ is closed, so by Green's theorem
  the spirals carried around the same loop with zero angular momentum come
  back turned through
  \[
    \hol(\sigma) \;\equiv\; -2\int_W\frac{dx\,dy}{(1 - \abs\mu^2)^2},
  \]
  minus twice the area of $W$ in the metric of
  Proposition~\ref{prop:spiral-disc}.  For $\mu = re^{i\varphi}$ and $\varphi$
  running from $0$ to $2\pi$, the twist per level makes one full turn at fixed
  decay ratio $r$, and the spiral turns through $-2\pi r^2/(1 - r^2)$, without
  bound as it opens into a helix.
\end{example}

\subsection{Schr\"odinger Evolution}
\label{subsec:schrodinger-holonomy}

Let $H$ be Hermitian with orthonormal eigenvectors $v_j$ and eigenvalues
$\lambda_j$, not necessarily distinct, and let $z(t) = e^{-iHt}z(0)$ with
$z(0) = \sum_jc_jv_j \neq 0$.  Put $p_j = \abs{c_j}^2/\norm{z(0)}^2$, and let
\[
  E = \sum_j p_j\lambda_j = \frac{\ip z{Hz}}{\norm z^2},
  \qquad
  (\Delta E)^2 = \sum_j p_j(\lambda_j - E)^2 = \frac{\norm{Hz}^2}{\norm z^2} - E^2
\]
be the mean energy and the energy uncertainty; both are constant in time.

\begin{proposition}[Energy is minus angular momentum]
  \label{prop:energy-momentum}
  For all $t$:
  \begin{enumerate}[label=(\roman*)]
    \item $L(z, \dot z) = -E\norm z^2$, that is, $A(\dot z) = -E$: the linkage
      turns about $\calA$ with constant angular momentum, minus its mean energy
      times its moment of inertia.  For an eigenvector this is the rigid
      rotation of Theorem~\ref{thm:rigid}.
    \item $\norm{\dot z}^2 = (E^2 + (\Delta E)^2)\norm z^2$, of which
      $E^2\norm z^2$ is the energy of the rotation about $\calA$ and
      $(\Delta E)^2\norm z^2$ that of the change of shape.  The size is
      constant, and $[z(t)]$ moves at constant Fubini--Study speed $\Delta E$.
    \item The motion with zero angular momentum and the same shapes is
      \[
        z_h(t) \;=\; e^{iEt}z(t) \;=\; e^{-i(H - EI)t}z(0).
      \]
      Replacing $H$ by $H + \beta I$ changes the angular momentum by
      $-\beta\norm z^2$ and
      leaves $z_h$ unchanged: the energy shift is a uniform spin about the axis
      superimposed on a fixed motion of shapes, and $\beta = -E$ is the only
      shift that removes the spin.
  \end{enumerate}
\end{proposition}
\begin{proof}
  $\dot z = -iHz$, so $\ip z{\dot z} = -i\ip z{Hz}$ with
  $\ip z{Hz} = E\norm z^2$ real, which gives (i), and $\Re\ip z{\dot z} = 0$,
  so $\norm z$ is constant.  Next $\norm{\dot z}^2 = \norm{Hz}^2$, and
  Proposition~\ref{prop:connection}(ii), with
  $L(z, \dot z)^2/\norm z^2 = E^2\norm z^2$ and $\frac{d}{dt}\log\norm z = 0$,
  gives the split and the speed.  For (iii), $z_h = e^{-i\int A(\dot z)}z
  = e^{iEt}z$ by (i) and Theorem~\ref{thm:holonomy}(i).  Under
  $H \mapsto H + \beta I$, $z(t) \mapsto e^{-i\beta t}z(t)$
  (Theorem~\ref{thm:shift}) and $E \mapsto E + \beta$, so
  $z_h \mapsto e^{i(E + \beta)t}e^{-i\beta t}z(t) = z_h$, and the angular
  momentum $-(E + \beta)\norm z^2$ vanishes only for $\beta = -E$.
\end{proof}

The constant speed $\Delta E$ is the Anandan--Aharonov relation
\cite{AA90}: the energy uncertainty is the speed at which the shape moves.

\begin{theorem}[Cyclic evolutions]
  \label{thm:cyclic}
  Suppose that the shape returns at time $T > 0$, $\pi(z(T)) = \pi(z(0))$, so
  that $z(T) = e^{i\gamma}z(0)$, and let $\sigma$ be the cycle of shapes
  $\pi(z(t))$, $0 \leq t \leq T$.  Let $S = \{j : c_j \neq 0\}$.
  \begin{enumerate}[label=(\roman*)]
    \item The rotation of the linkage over the cycle is the dynamical rotation
      $-ET$, fixed by the angular momentum, plus the holonomy of the cycle of
      shapes:
      \begin{equation}
        \label{eq:AA}
        \gamma \;\equiv\; -ET \;+\; \hol(\sigma) \pmod{2\pi}.
      \end{equation}
    \item The shape returns at time $T$ if and only if
      $(\lambda_j - \lambda_k)T \in 2\pi\Z$ for all $j, k \in S$.  In that case
      $\gamma \equiv -\lambda_jT$ for every $j \in S$, and for any fixed
      $j \in S$, with the integers $m_k = (\lambda_k - \lambda_j)T/2\pi$
      $(k \in S)$,
      \[
        \hol(\sigma) \;\equiv\; T\sum_{k \in S}p_k(\lambda_k - \lambda_j)
        \;=\; 2\pi\sum_{k \in S}p_km_k \pmod{2\pi}.
      \]
    \item Replacing $H$ by $H + \beta I$ keeps $T$, changes $\gamma$ and the
      dynamical rotation by $-\beta T$ each, and leaves $\hol(\sigma)$
      unchanged.
  \end{enumerate}
\end{theorem}
\begin{proof}
  (i) is Theorem~\ref{thm:holonomy} with $A(\dot z) = -E$.  (ii)
  $z(T) = \sum_ke^{-i\lambda_kT}c_kv_k$ equals $e^{i\gamma}\sum_kc_kv_k$ if and
  only if $e^{-i\lambda_kT} = e^{i\gamma}$ for all $k \in S$.  Such a $\gamma$
  exists if and only if the numbers $e^{-i\lambda_kT}$, $k \in S$, coincide,
  that is, if and only if all $(\lambda_j - \lambda_k)T \in 2\pi\Z$, and then
  $\gamma \equiv -\lambda_jT$.  Hence, by (i),
  $\hol(\sigma) \equiv \gamma + ET = T(E - \lambda_j)
  = T\sum_{k \in S}p_k(\lambda_k - \lambda_j)$, since $\sum_{k \in S}p_k = 1$.
  (iii) By Proposition~\ref{prop:energy-momentum}(iii) the cycle of shapes is
  unchanged, and so is its holonomy; $z(T) \mapsto e^{-i\beta T}z(T)$ changes
  $\gamma$ by $-\beta T$, and $E \mapsto E + \beta$ changes $-ET$ by
  $-\beta T$.
\end{proof}

So $\hol(\sigma)$ is a shape-layer quantity, computed from the cycle of shapes
alone and blind to the energy shift, while $\gamma$ is two-time data: it
compares $z(T)$ with $z(0)$, and the energy shift lives entirely in its
dynamical part.  Cyclic evolutions are special once three or more eigenvalues
are involved; for the others the best-fit rotation takes the place of
$\gamma$.

\begin{proposition}[Best-fit rotation and the open-path phase]
  \label{prop:open-path}
  \begin{enumerate}[label=(\roman*)]
    \item For $a, b \in Q$ with $\ip ab \neq 0$, the rotation about $\calA$ that
      best superposes $\Lambda(a)$ on $\Lambda(b)$, in the sense that it
      minimizes the sum $\sum_k\abs{b_k - e^{i\vartheta}a_k}^2$ of the squared
      distances between corresponding vertices, is unique: it is
      $\vartheta = \arg\ip ab$.  The straight motion from $b$ to
      $e^{i\vartheta}a$ stays in $Q$ and has zero angular momentum.
    \item Let $\vartheta^*(t) = \arg\ip{z(0)}{z(t)}$ be the best-fit rotation of
      the initial linkage onto the linkage at time $t$, defined while the
      return amplitude
      $\ip{z(0)}{z(t)}/\norm{z(0)}^2 = \sum_jp_je^{-i\lambda_jt}$ is nonzero.
      Close the shape path $\pi(z(s))$, $0 \leq s \leq t$, by the shapes of
      the straight motion from $z(t)$ to $e^{i\vartheta^*(t)}z(0)$, and let
      $\bar\sigma_t$ be the resulting cycle of shapes.  Then
      \[
        \hol(\bar\sigma_t) \;\equiv\; \vartheta^*(t) + Et
        \;\equiv\; \arg\sum_jp_j\,e^{-i(\lambda_j - E)t} \pmod{2\pi}.
      \]
    \item Under $H \mapsto H + \beta I$, $\vartheta^*(t) \mapsto \vartheta^*(t) - \beta t$,
      while $\hol(\bar\sigma_t)$ is unchanged.  If the evolution is cyclic with
      period $T$, then $\vartheta^*(T) = \gamma$ and
      $\hol(\bar\sigma_T) = \hol(\sigma)$.
  \end{enumerate}
\end{proposition}
\begin{proof}
  (i) $\sum_k\abs{b_k - e^{i\vartheta}a_k}^2
  = \norm a^2 + \norm b^2 - 2\Re\bigl(e^{-i\vartheta}\ip ab\bigr)$ is least
  exactly when $e^{-i\vartheta}\ip ab > 0$, and corresponding vertices lie in
  the same plane $\Pi_k$, so $\abs{b_k - e^{i\vartheta}a_k}$ is their distance
  in $\R^3$.  For $a' = e^{i\vartheta}a$ we have $\ip b{a'} = \abs{\ip ab} > 0$,
  and the first lines of the proof of Corollary~\ref{cor:reorient} apply.
  (ii) The motion $z(s)$, $0 \leq s \leq t$, followed by the straight motion
  from $z(t)$ to $e^{i\vartheta^*}z(0)$ realizes $\bar\sigma_t$ and ends at
  $e^{i\vartheta^*}z(0)$, so its rotation is $\vartheta^*$; and
  $\int A = -Et + 0$ by Proposition~\ref{prop:energy-momentum}(i) and (i).
  Theorem~\ref{thm:holonomy} gives $\hol(\bar\sigma_t) \equiv \vartheta^* + Et$,
  and $\ip{z(0)}{z(t)} = \sum_j\abs{c_j}^2e^{-i\lambda_jt}$ gives the last
  expression.  (iii) The last expression involves only the differences
  $\lambda_j - E$, which the shift does not change, while $\ip{z(0)}{z(t)}$
  acquires the factor $e^{-i\beta t}$.  If $z(T) = e^{i\gamma}z(0)$, then
  $\ip{z(0)}{z(T)} = e^{i\gamma}\norm{z(0)}^2$, the closing motion is
  constant, $\bar\sigma_T = \sigma$, and $\hol(\bar\sigma_T) = \gamma + ET$.
\end{proof}

Normalized, the closing motion runs along a horizontal great circle of the
unit sphere, so its image in $\CP^{n-1}$ has Fubini--Study length
$\arccos(\abs{\ip{z(0)}{z(t)}}/\norm{z(0)}^2)$, the Fubini--Study distance:
it is a shortest geodesic, and $\hol(\bar\sigma_t)$ is the phase that
Samuel and Bhandari assign to an open path \cite{SB88}.  In the linkage no
closing convention is needed: it is the best-fit rotation of the initial
chain onto the current one, corrected by the dynamical rotation $-Et$.

\begin{remark}[Two levels, and what one rotation fixes]
  \label{rem:two-level}
  (a) For $n = 2$ and $\lambda_1 < \lambda_2$ every evolution is cyclic,
  with $T = 2\pi/(\lambda_2 - \lambda_1)$, and Theorem~\ref{thm:cyclic} gives
  $\hol(\sigma) \equiv 2\pi p_2$.  If $H = \diag(\lambda_1, \lambda_2)$, the
  vertices keep their radii $r_k = \abs{z_k}$ and turn with angular velocities
  $-\lambda_1$ and $-\lambda_2$; the horizontal motion
  $e^{-i(H - EI)t}z(0)$ is then exactly Example~\ref{ex:two-vertices}, and
  $\hol(\sigma) = 2\pi r_2^2/(r_1^2 + r_2^2)$ is half the area of the cap
  around $\bar h(e_1)$.
  (b) Once the support $S$ has three or more elements, cyclicity requires the
  gaps on $S$ to be commensurable, which fails for generic $H$.
  Proposition~\ref{prop:open-path} needs no such condition.
  (c) If the gaps on $S$ are known, for instance from shape data
  (Theorem~\ref{thm:shape-recovery}), then the single two-time number $\gamma$
  of a cycle fixes every eigenvalue in $S$ modulo $2\pi/T$, because
  $\lambda_j \equiv -\gamma/T$.  For example $\lambda = (0, 1, 3, 7, 12)$ has
  pairwise distinct differences, as Theorem~\ref{thm:shape-recovery} requires,
  and all its evolutions are cyclic with $T = 2\pi$.
\end{remark}

\subsection{What the Holonomy Sees}
\label{subsec:holonomy-axis}

The holonomy is computed from shapes modulo rotation, so it is blind to the
energy shift.  But shapes modulo rotation still remember where the linkage
sits relative to the axis, and so does the holonomy.

\begin{proposition}[The holonomy sees the axis]
  \label{prop:sees-axis}
  Let $n = 2$, and let $c(u) = (e^{iu}, 1)$ and $c(u) + \one = (1 + e^{iu}, 2)$
  for $0 \leq u \leq 2\pi$.  At every $u$ the two linkages differ by the
  translation $z \mapsto z + \one$, so the two cycles have the same shape
  modulo $\G$, and the same Frenet data, at every time.  Both motions are
  closed, and
  \[
    \hol(\pi \circ c) \;\equiv\; \pi,
    \qquad
    \hol(\pi \circ (c + \one)) \;\equiv\; -\pi\bigl(1 - 1/\sqrt2\bigr)
    \;\approx\; -0.9202 .
  \]
  So the holonomy is not a function of the cycle of shapes modulo $\G$, and in
  particular not of the time series of Frenet data.
\end{proposition}
\begin{proof}
  Both motions are closed, so $\hol = -\int A$ by
  Theorem~\ref{thm:holonomy}.  For $c$, $\ip c{\dot c} = e^{-iu}\,ie^{iu} = i$
  and $\norm c^2 = 2$, so $\int_0^{2\pi}A(\dot c)\,du = \pi$.  For $c + \one$,
  $\ip{c + \one}{\dot c} = (1 + e^{-iu})\,ie^{iu} = i(1 + e^{iu})$ and
  $\norm{c + \one}^2 = 6 + 2\cos u$, so
  \[
    \int_0^{2\pi}\frac{1 + \cos u}{6 + 2\cos u}\,du
    = \int_0^{2\pi}\Bigl(\frac12 - \frac1{3 + \cos u}\Bigr)du
    = \pi - \frac{\pi}{\sqrt2},
  \]
  using $\int_0^{2\pi}du/(3 + \cos u) = 2\pi/\sqrt8$.
\end{proof}

Nothing here is special to $n = 2$.  With fixed further vertices
$a_3, \ldots, a_n$ the same computation gives
\[
  \hol(\pi \circ c) \equiv -\frac{2\pi}{2 + M},
  \qquad
  \hol(\pi \circ (c + \one)) \equiv -\pi\Bigl(1 - \sqrt{\frac{C - 2}{C + 2}}\Bigr),
\]
where $M = \sum_{k \geq 3}\abs{a_k}^2$ and
$C = 6 + \sum_{k \geq 3}\abs{a_k + 1}^2$.

To obtain a $\G$-invariant holonomy, divide out the translations with the
common mode $\zeta = \frac1n\sum_kz_k$ of \S\ref{sec:spectral} and the
centred chain $z' = z - \zeta\one \in \one^\perp$, excluding the linkages
contained in a vertical line, $z \in \C\one$.  The horizontal projection of a
linkage is a labelled configuration $z_1, \ldots, z_n$ in $\C$, and modulo
translation, rotation and scale these configurations are Kendall's planar
shapes, which form $\CP(\one^\perp) \cong \CP^{n-2}$ \cite{Ken84}.

\begin{proposition}[Spin about the centroid]
  \label{prop:spin}
  \begin{enumerate}[label=(\roman*)]
    \item \emph{(Parallel axes.)}  $\norm z^2 = n\abs\zeta^2 + \norm{z'}^2$ and
      $L(z, \dot z) = n\Im(\bar\zeta\dot\zeta) + L(z', \dot z')$: the angular
      momentum about $\calA$ is that of the centroid plus the \emph{spin}
      $L' = L(z', \dot z')$ about the vertical line through the centroid.
      Moreover
      \[
        \norm{z'}^2 = \frac1n\sum_{k<l}\abs{z_l - z_k}^2,
        \qquad
        L(z', \dot z') = \frac1n\sum_{k<l}\Im\bigl(\overline{(z_l - z_k)}\,(\dot z_l - \dot z_k)\bigr).
      \]
    \item The form $A'_{z'}(v) = \Im\ip{z'}{v}/\norm{z'}^2$ is a connection form
      on the principal $U(1)$-bundle
      $\one^\perp \setminus \{0\} \to (0, \infty) \times \CP(\one^\perp)$, whose
      base is the space of shapes modulo $\G$ of linkages not contained in a
      vertical line; its curvature is twice the Fubini--Study form of
      $\CP(\one^\perp) \cong \CP^{n-2}$.  Its holonomy $\hol_\G(\sigma_\G)$
      along a cycle $\sigma_\G$ of shapes modulo $\G$ is defined as in
      Theorem~\ref{thm:holonomy}, with the spin in place of the angular
      momentum; it depends only on $\sigma_\G$ and vanishes identically for
      $n = 2$.  On non-planar linkages with all $\theta_k > 0$ it is therefore
      a function of the time series $(\ell, \theta, \tau)(t)$.
    \item Let $\sigma$ be a cycle of shapes modulo rotation along which the
      linkages avoid vertical lines, and $\sigma_\G$ the induced cycle modulo
      $\G$.  For every motion $z(t)$ realizing $\sigma$,
      \[
        \hol(\sigma) \;\equiv\; \hol_\G(\sigma_\G)
        + n\int_0^T\frac{\abs\zeta^2L' - \norm{z'}^2\Im(\bar\zeta\dot\zeta)}
                         {\norm z^2\,\norm{z'}^2}\,dt \pmod{2\pi}.
      \]
      In particular $\hol(\sigma) = \hol_\G(\sigma_\G)$ if the centroid stays on
      the axis.
    \item If moreover no segment is vertical along $\sigma_\G$, write
      $\delta_k = \rho_ke^{i\psi_k}$ with $\psi_1 = 0$ and
      $\psi_{k+1} = \psi_k + \omega_k$ (Theorem~\ref{thm:reconstruction}), and
      $d_{kl} = \sum_{j=k}^{l-1}\delta_j$.  Then
      \[
        \hol_\G(\sigma_\G) \;\equiv\;
        -\int_0^T\frac{\sum_{k<l}\Im(\bar d_{kl}\,\dot d_{kl})}{\sum_{k<l}\abs{d_{kl}}^2}\,dt
        \pmod{2\pi},
      \]
      an explicit functional of the loop $(\rho_k(t), \omega_k(t))$ of
      intrinsic invariants.
  \end{enumerate}
\end{proposition}
\begin{proof}
  (i) For $a, b \in \C^n$ with means $a_c, b_c$ and centred parts $a', b'$,
  $\ip ab = n\bar a_cb_c + \ip{a'}{b'}$, because $\ip{a_c\one}{b'} = 0$ and
  $\ip{a'}{b_c\one} = 0$.  Take $a = b = z$, and then $a = z$, $b = \dot z$
  (whose mean is $\dot\zeta$) and imaginary parts.  For the pairwise forms,
  $\sum_{k,l}\overline{(a_l - a_k)}(b_l - b_k) = 2n\ip ab - 2\overline{\textstyle\sum_ka_k}\textstyle\sum_lb_l
  = 2n\ip{a'}{b'}$; the terms with $k = l$ vanish and those with $k > l$
  repeat those with $k < l$.
  (ii) The orthogonal projection $z \mapsto z'$ onto $\one^\perp$ commutes with
  $U(1)$ and its fibres are the orbits $z + \C\one$ of the translations, so
  $\{z \notin \C\one\}/\G = (\one^\perp \setminus \{0\})/U(1)$.
  Proposition~\ref{prop:connection} and Theorem~\ref{thm:holonomy} apply
  verbatim in the Hermitian space $\one^\perp \cong \C^{n-1}$.  For $n = 2$,
  $\CP(\one^\perp)$ is a point and Theorem~\ref{thm:holonomy}(ii) gives
  $\hol_\G = 0$.  By Proposition~\ref{prop:realizability}, on non-planar
  linkages with all $\theta_k > 0$ the Frenet data determine the shape modulo
  $\G$, hence $\sigma_\G$ and $\hol_\G(\sigma_\G)$.
  (iii) If $z(T) = e^{i\gamma}z(0)$, then $z'(T) = e^{i\gamma}z'(0)$, so
  Theorem~\ref{thm:holonomy} for $z$ and for $z'$ gives
  $\hol(\sigma) - \hol_\G(\sigma_\G) \equiv \int_0^T(L'/\norm{z'}^2 - L/\norm z^2)\,dt$,
  and by (i)
  $L'\norm z^2 - L\norm{z'}^2 = n\bigl(\abs\zeta^2L' - \norm{z'}^2\Im(\bar\zeta\dot\zeta)\bigr)$.
  (iv) The differences determine the centred chain, with $z_l - z_k = d_{kl}$,
  and the normalization $\psi_1 = 0$ picks in each shape modulo $\G$ the
  representative whose first difference is a positive real number.  Along
  $\sigma_\G$ the functions $\rho_k$ and $e^{i\omega_k}$ are periodic, so the
  normalized centred chains form a closed motion realizing $\sigma_\G$; its
  rotation is $0$, and Theorem~\ref{thm:holonomy} with the pairwise form of
  (i) gives the formula, the factors $1/n$ cancelling.
\end{proof}

\begin{remark}[Two transports]
  \label{rem:two-transports}
  The Frenet frames of \S\ref{sec:frenet} and the holonomy $\hol_\G$ are both
  transports, but in different directions of the lattice of indices $k$ and
  times $t$.  The propagation matrices $\Phi_k(t)$ of
  Proposition~\ref{prop:frame} carry the frame $F_k(t)$ to $F_{k+1}(t)$ along
  the chain at a fixed time and depend only on $\theta_k(t)$ and $\tau_k(t)$;
  $\hol_\G$ compares the linkage with itself after a cycle in time.  Neither
  determines the other: for $n = 3$ there is no propagation matrix, while the
  construction of Corollary~\ref{cor:reorient} in $\one^\perp \cong \C^2$
  shows that $\hol_\G$ takes every value.  When the frames depend
  differentiably on $t$, their angular velocities
  $\Omega_k = \dot F_kF_k^{\mathsf T}$ are skew, and differentiating
  $F_{k+1} = \Phi_kF_k$ gives
  \[
    \dot\Phi_k \;=\; \Omega_{k+1}\Phi_k - \Phi_k\Omega_k ,
  \]
  a discrete zero-curvature condition on the lattice.  A rotation about
  $\calA$ adds to every $\Omega_k$ the same infinitesimal rotation, written in
  the $k$-th frame, and leaves every $\Phi_k$ unchanged.
  Proposition~\ref{prop:spin}(iv) expresses $\hol_\G$ through the intrinsic
  data $(\rho, \omega)$; whether it also has a natural expression in the
  transports $(\Phi_k, \Omega_k)$, a Frenet formula for the geometric phase, we
  leave open.
\end{remark}

\begin{remark}[Symmetries and conserved quantities]
  \label{rem:noether}
  Noether's theorem needs a Hamiltonian or variational evolution.  Of the
  evolutions in this paper only Schr\"odinger's qualifies: the heat flow of
  Proposition~\ref{prop:heat-flow} is a gradient flow, and the strands of
  \S\ref{sec:random} are random.  For $\dot z = -iHz$ and Hermitian $A$,
  \[
    \frac d{dt}\ip z{Az} \;=\; i\,\ip z{[H, A]\,z},
  \]
  so $\ip z{Az}$ is conserved for every initial value exactly when the group
  $e^{iAs}$ commutes with the evolution.  This is Noether's theorem for linear
  flows.  The symmetries of the construction give the following charges.
  \begin{enumerate}[label=(\alph*)]
    \item \emph{One level} ($A = E_{kk}$, the rotation of $\Pi_k$ about $\calA$):
      $\abs{z_k}^2$, the squared distance of $P_k$ from the axis and a component
      of the moment map of Observation~\ref{obs:moment-map}.  It is conserved
      for every initial value exactly when $H_{kl} = 0$ for all $l \neq k$.
    \item \emph{The whole linkage} ($A = I$, Proposition~\ref{prop:center}):
      $\norm z^2$, the moment of inertia about $\calA$, conserved for every $H$.
    \item \emph{Horizontal translations} $z \mapsto z + \kappa\one$: the common
      mode $\zeta$.  Here $\frac d{dt}\ip{\one}{z} = -i\ip{H\one}{z}$, so $\zeta$ is
      conserved exactly when $H\one = 0$
      (Proposition~\ref{prop:equivariant-maps}(iii)).  For the symplectic form
      $\Im\ip uv$ the functions $\Im\ip{\one}{z} = n\Im\zeta$ and
      $\Im\ip{i\one}{z} = -n\Re\zeta$ generate the translations along $\one$ and
      $i\one$, and $\{\Re\zeta, \Im\zeta\} = 1/n$, up to the sign convention.
      The translations commute, but their charges do not: the motions of the
      plane act with a central extension, and the two coordinates of the
      centroid are conjugate, like those of the guiding centre of a charge in a
      uniform magnetic field.
    \item \emph{Time} ($A = H$): $\ip z{Hz}$, the mean energy times
      $\norm z^2$.  It equals $-L$, because $L = \Im\ip z{-iHz}$.
  \end{enumerate}
  Under $H \mapsto H + \beta I$ the motion acquires the rigid rotation
  $e^{-i\beta t}$, and $L$ changes by $-\beta\norm z^2$, the angular momentum of
  that rotation.  So the shift of Remark~\ref{rem:shift-category} is a change to
  a rotating frame, and the shape layer forgets $\beta$ because it does not see
  rigid rotation.  The connection of this section is the ratio
  $L/\norm z^2$ of two charges of the same rotation: its charge for the kinetic
  energy $\frac12\norm{\dot z}^2$ over its charge for the Schr\"odinger flow.

  \emph{Local form.}  By (a),
  $\frac d{dt}\abs{z_k}^2 = 2\sum_l\Im(\bar z_kH_{kl}z_l)$.  For real
  tridiagonal $H$, with $b_k = H_{k,k+1}$, this is a continuity equation on the
  levels:
  \[
    \frac d{dt}\abs{z_k}^2 = j_{k-1} - j_k,
    \qquad
    j_k = -2b_k\Im(\bar z_kz_{k+1}) = -2b_k\ip{e_3}{P_k \times P_{k+1}},
  \]
  with $j_0 = j_n = 0$.  The current through the segment $P_kP_{k+1}$ is
  $-4b_k$ times the signed area of the triangle $0, z_k, z_{k+1}$: the area that
  the segment, seen from above, sweeps about the axis, positive when $z_{k+1}$
  lies counterclockwise of $z_k$ (Remark~\ref{rem:orientation}).  The rotation
  of the whole linkage is a symmetry and the rotations of single levels are
  not; the hopping that breaks them appears as this current.  This is a
  conservation law on the lattice of levels and times of
  Remark~\ref{rem:two-transports}.  As mathematics it is the continuity
  equation of a lattice Schr\"odinger operator; the linkage reads the current
  as an area.

  \emph{Height as time.}  $\Lambda(z)$ is the space-time graph of the discrete
  planar motion $k \mapsto z_k$, with velocities $\delta_k$ and accelerations
  $\Delta_k$.  The proper rigid motions that preserve $\calL_n$ form the group
  $\G$ of rotations and translations of the plane (\S\ref{subsec:count}), and
  the half-turn excluded there is time reversal composed with a reflection.  Rotation about $\calA$ then gives a
  conservation law along the chain.  Let $n \geq 3$ and $z_k \neq 0$ for
  $1 < k < n$.  Since
  \[
    \Im(\bar z_kz_{k+1}) - \Im(\bar z_{k-1}z_k) \;=\; \Im\bigl(\bar z_k(z_{k+1} + z_{k-1})\bigr)
    \;=\; \Im(\bar z_k\Delta_{k-1}),
  \]
  the quantity $\Im(\bar z_kz_{k+1}) = \ip{e_3}{P_k \times P_{k+1}}$ is
  independent of $k$ if and only if every interior acceleration points along
  the line through the axis, $\Delta_{k-1} \in \R z_k$.  These are exactly the
  chains that are stationary, with fixed ends, for some action
  $\sum_k\frac12\abs{\delta_k}^2 - \sum_kU_k(\abs{z_k})$, and the constant is the
  discrete form of Kepler's second law.  Straight chains ($U_k = 0$) satisfy
  it, and so do helices, with $\Delta_{k-1} = (2\cos\alpha - 2)z_k$.  The
  spirals $z_k = a\mu^{k-1}$ of \S\ref{subsec:shift} satisfy it only when
  $\mu + 1/\mu$ is real, that is when $\mu$ is real or $\abs\mu = 1$.  So the law
  concerns central chains; it does not reinterpret the families studied
  elsewhere in this paper.  It is the same area as in the local form, with the
  roles exchanged: there it carries charge between levels in time, here it is
  conserved from level to level.

  \emph{What Noether does not cover.}  The linking number with the axis of
  Proposition~\ref{prop:linking} is constant along every motion of admissible
  linkages, and the braid class of \S\ref{sec:braids} along every motion
  without collisions of strands.  These are topological, and no symmetry is
  involved.
  Conversely, the dilations $z \mapsto rz$, $r > 0$, carry solutions to
  solutions but multiply the symplectic form by $r^2$, so they give no charge.
  The half-turn is discrete and gives only reversibility.  The heat flow keeps
  $\zeta$ constant (Proposition~\ref{prop:heat-flow}(i)) without being
  Hamiltonian.
\end{remark}

\section{Braided Linkages}
\label{sec:braids}

A single linkage is never knotted.  It rises monotonically, one vertex in each
plane $\Pi_k$, so it is the graph of a path over the height axis, and shrinking
the horizontal coordinate, $(x, h) \mapsto ((1 - s)x, h)$, is an isotopy that
carries it to a vertical segment.  Knotting therefore needs several strands.
Linkages $z^{(1)}, \ldots, z^{(m)} \in \C^n$ drawn over the same planes form a
piecewise linear geometric braid on $m$ strands whenever their chains are
disjoint, with the height as braid time; braid groups, closures and the
Alexander and Markov theorems are classical \cite{KT08}.  This section begins
with two strands, where everything can be made exact: the braid is decided by
one number, the vertex winding of \S\ref{sec:winding} applied to the
difference of the two linkages.

\subsection{Two Strands}
\label{subsec:two-strands}

\begin{definition}[Two-strand linkages]
  \label{def:two-strand}
  A \emph{two-strand linkage} is a pair $(z, w)$ of linkages in $\C^n$,
  $n \geq 2$, with strands $\Lambda(z)$ and $\Lambda(w)$.  It is
  \emph{braided} if the strands are disjoint.  Its \emph{mean} and
  \emph{difference} are the linkages $c = \frac12(z + w)$ and $d = z - w$.
\end{definition}

\begin{proposition}[Collision criterion]
  \label{prop:collision}
  The strands of $(z, w)$ meet if and only if $d_k = 0$ for some $k$ or
  $d_{k+1}/d_k \in \R_{<0}$ for some $k$; that is, $(z, w)$ is braided if and
  only if the polygon $d_1 \to d_2 \to \cdots \to d_n$ in $\C$ avoids $0$, the
  admissibility condition of Definition~\ref{def:admissible} without the
  closure.  In that case, between the planes $\Pi_k$ and $\Pi_{k+1}$ the
  horizontal displacement from the second strand to the first turns
  monotonically about $0$ through the angle $\Arg(d_{k+1}/d_k)$.  The mean
  $c$ plays no role.
\end{proposition}
\begin{proof}
  The point of $\Lambda(z)$ at height $k + s$, $0 \leq s \leq 1$, is
  $[(1 - s)z_k + sz_{k+1},\, k + s]$, and similarly for $\Lambda(w)$, so the
  strands can only meet at equal heights, where the horizontal displacement
  is $(1 - s)d_k + sd_{k+1}$.  This vanishes for some $s \in [0, 1]$ exactly
  when the segment $[d_k, d_{k+1}]$ contains $0$, that is, when $d_k = 0$,
  $d_{k+1} = 0$ or $d_{k+1}/d_k < 0$.  A segment avoiding $0$ is seen from $0$
  under the angle $\Arg(d_{k+1}/d_k)$, and the argument along a line not
  through $0$ is monotone.
\end{proof}

\begin{definition}[Relative winding]
  \label{def:relative-winding}
  The \emph{relative winding} of a braided two-strand linkage is
  \[
    \Theta(z, w) \;=\; \sum_{k=1}^{n-1}\Arg\frac{d_{k+1}}{d_k},
  \]
  the total angle through which the first strand turns about the second, in
  the complex orientation.  It is unchanged when the two strands are moved by
  the same element of $\G$ and when the mean $c$ is changed, and
  $\abs{\Theta} < (n - 1)\pi$.
\end{definition}

\begin{theorem}[Two strands with fixed ends]
  \label{thm:two-strands}
  Let $n \geq 2$, fix $a, b, a', b' \in \C$ with $a \neq b$ and $a' \neq b'$,
  put $q = (a' - b')/(a - b)$, and let $X$ be the set of braided two-strand
  linkages with $z_1 = a$, $w_1 = b$, $z_n = a'$, $w_n = b'$.
  \begin{enumerate}[label=(\roman*)]
    \item $\Theta$ maps $X$ onto
      $\{\Theta \in \arg q + 2\pi\Z : \abs\Theta < (n - 1)\pi\}$.
    \item Each fibre of $\Theta$ is a connected component of $X$, and it is
      contractible: in the coordinates given by the interior means
      $c_2, \ldots, c_{n-1}$ and the logarithms of the ratios $d_{k+1}/d_k$ it
      is the product of an affine space and an open convex set.
    \item Two elements of $X$ are isotopic as geometric braids with these ends
      if and only if they have the same relative winding.  A geometric braid on
      two strands with these ends is isotopic to a two-strand linkage with $n$
      levels if and only if its relative winding $\Theta$ satisfies
      $\abs\Theta < (n - 1)\pi$.  In particular the braid with $k$ half-twists,
      $\Theta = k\pi$, needs exactly $\abs k + 2$ levels.
  \end{enumerate}
\end{theorem}
\begin{proof}
  (i), (ii)  The map $(z, w) \mapsto (c, d)$ is a linear bijection, the ends
  of $c$ and $d$ are fixed by those of $z$ and $w$, and by
  Proposition~\ref{prop:collision} only $d$ is constrained.  So
  $X \cong \C^{n-2} \times D$, where $D$ is the set of polygons
  $d_1 = a - b \to \cdots \to d_n = a' - b'$ avoiding $0$.  Such a polygon is
  determined by its ratios $\varrho_k = d_{k+1}/d_k$, which lie in the slit
  plane $\C \setminus (-\infty, 0]$ and have product $q$; and the principal
  logarithm $\varrho_k \mapsto x_k + i\theta_k$ is a diffeomorphism of the
  slit plane onto $\R \times (-\pi, \pi)$.  Hence
  \[
    D \;\cong\; \Bigl\{(x, \theta) \in \R^{n-1} \times (-\pi, \pi)^{n-1} :
      \sum_kx_k = \log\abs q,\ \sum_k\theta_k \in \arg q + 2\pi\Z\Bigr\},
  \]
  with $\Theta = \sum_k\theta_k$.  The fibre over $\Theta$ is an affine
  hyperplane times the open convex set
  $\{\theta \in (-\pi, \pi)^{n-1} : \sum_k\theta_k = \Theta\}$, which is
  nonempty if and only if $\abs\Theta < (n - 1)\pi$, as the equal split
  $\theta_k = \Theta/(n - 1)$ shows.  $\Theta$ is continuous on $X$ with
  values in a discrete set, so its fibres are open and closed in $X$; being
  convex, they are connected, hence the components.

  (iii)  A geometric braid on two strands with these ends is a pair of
  disjoint strands parametrized by height, and an isotopy is a continuous
  family of such with fixed ends \cite{KT08}.  At height $h$ the horizontal
  displacement $\delta(h)$ from the second strand to the first is nonzero,
  and the continuous angle it sweeps from $h = 1$ to $h = n$, the relative
  winding, lies in $\arg q + 2\pi\Z$ and is therefore constant along
  isotopies; for a two-strand linkage it is $\Theta$, by
  Proposition~\ref{prop:collision}.  Conversely, two braids with the same
  relative winding are isotopic: their displacement paths are homotopic
  through paths in $\C^*$ with fixed ends, their mean paths through the
  straight homotopy, and recombining gives braids at every stage, because
  only the displacement must avoid $0$.  Together with (i) this proves the
  first two statements.  For $k$ half-twists, $\Theta = k\pi$ lies in
  $\arg q + 2\pi\Z$ exactly when $q$ is a positive multiple of $(-1)^k$, and
  then (i) allows it if and only if $\abs k < n - 1$.
\end{proof}

The bound comes from the straightness of the segments: between consecutive
planes the strands turn about each other by less than half a turn, so a full
twist of two strands needs at least three segments.

\begin{corollary}[Closures]
  \label{cor:closures}
  Let $(z, w)$ be braided with $\{z_n, w_n\} = \{z_1, w_1\}$, and close each
  strand by the standard closure of a braid, with arcs outside a cylinder
  containing both strands \cite{KT08}.  Orient the strands upward.
  \begin{enumerate}[label=(\roman*)]
    \item If $z_n = z_1$ and $w_n = w_1$, then $d$ is a closed admissible
      linkage, $\Theta = 2\pi V(d)$ with $V$ the vertex winding number of
      Definition~\ref{def:vertex-winding}, and $\abs{V(d)} < (n - 1)/2$.  The
      closure is a two-component link, the torus link $T(2, 2V(d))$ up to
      mirror image, and
      \[
        \Lk\bigl(\text{closure of } \Lambda(z),\; \text{closure of } \Lambda(w)\bigr)
        \;=\; V(d).
      \]
    \item If $z_n = w_1$ and $w_n = z_1$, then $\Theta/\pi$ is an odd integer
      and the closure is a knot, the torus knot $T(2, \Theta/\pi)$ up to mirror
      image.
  \end{enumerate}
  So the Hopf link needs at least $4$ levels, the trefoil $5$, the Solomon
  link $6$ and the cinquefoil $7$, and no closure of a two-strand linkage is a
  figure-eight knot or any other link that is not a torus link $T(2, k)$.
\end{corollary}
\begin{proof}
  (i)  $d_n = d_1$, so $d$ is closed and, by Proposition~\ref{prop:collision},
  admissible; the formulas for $\Theta$ and $V(d)$ agree, and the bound is
  Definition~\ref{def:relative-winding}.  The closure of the braid with $k$
  half-twists is $T(2, k)$ up to mirror image \cite{KT08}.  For the linking
  number, write $z(h)$ and $w(h)$ for the horizontal positions of the strands
  at height $h \in [1, n]$, let $b = w_1 = w_n$, and deform
  \[
    w_s(h) = w(h) - s\,(w(h) - b),
    \qquad
    z_s(h) = z(h) - s\,(w(h) - b),
    \qquad 0 \leq s \leq 1 .
  \]
  The displacement $z_s - w_s = z - w$ does not change, so the strands stay
  disjoint, and the ends stay fixed because $w(1) = w(n) = b$; with closing
  arcs outside a cylinder containing every $z_s$ and $w_s$, this is an isotopy
  of links.  At $s = 1$, after the translation by $-b$, the second component
  is the segment of $\calA$ between heights $1$ and $n$ closed by an arc far
  away, and the first is $\Lambda(d)$ closed by its arc.  Replacing that arc by
  the vertical segment of Proposition~\ref{prop:linking} changes the first
  component by a closed curve in a vertical plane through $d_1$, which may be
  taken parallel to and distinct from the plane carrying the second component,
  so the linking number is unchanged.  Pushing the far arc of the second
  component to infinity turns it into $\calA$, oriented by $+e_3$, in the
  complement of the bounded curve $\bar\Lambda(d)$.  So the linking number is
  $\Lk(\bar\Lambda(d), \calA) = V(d)$ by Proposition~\ref{prop:linking}.

  (ii)  Here $d_n = -d_1$, so $\Theta \in \pi + 2\pi\Z$; the strands exchange
  their ends, the closure has one component, and it is $T(2, \Theta/\pi)$.
  The level counts follow from Theorem~\ref{thm:two-strands}(iii).
\end{proof}

\begin{remark}[The sheared picture, and three strands]
  \label{rem:sheared}
  The level-preserving homeomorphism $(x, h) \mapsto (x - w(h), h)$ of
  $\C \times [1, n]$ carries $\Lambda(w)$ onto a segment of the axis and
  $\Lambda(z)$ onto $\Lambda(d)$.  A braided two-strand linkage is therefore
  the same thing as an admissible linkage braided with the axis, and its
  relative winding is the winding of \S\ref{sec:winding} read from the second
  strand.  Nothing like this survives for three or more strands.  The pure
  braid group on three strands is not abelian, so pairwise relative windings
  no longer determine the braid: the Borromean rings are the closure of
  $(\sigma_1\sigma_2^{-1})^3$, whose pairwise linking numbers all vanish.  Each
  pair of strands still turns by less than $\pi$ between consecutive planes,
  so $\abs{\Theta(z^{(a)}, z^{(b)})} < (n - 1)\pi$ for every pair, but which
  braids are realized with $n$ levels is open.
\end{remark}

\clearpage
\part{Holomorphic Functions and Spirals}
\label{part:complex}
\section{Conformal Maps onto Polygons}
\label{sec:polygons}

A conformal map $f$ of the disc onto a polygon is seen by the linkage in two
ways: through the graph congruence of \S\ref{sec:graphs}, the lines joining
$[\zeta, 1]$ to $[f(\zeta), 2]$, and through the chain of its Taylor
coefficients (\S\ref{sec:hardy}).  By the Schwarz--Christoffel formula,
$f'(\zeta) = C\prod_k(1 - \zeta/w_k)^{-\beta_k}$, with prevertices $w_k$ on the
circle and exterior angles $\pi\beta_k$, $\beta_k < 1$, $\sum_k\beta_k = 2$
\cite{DT02}.  The corners appear in both pictures: they are where the
congruence focuses, and in the coefficient chain each is a damped helix.  For
regular polygons symmetry makes everything explicit and the helices cancel;
for an irregular pentagon they separate.

\begin{figure}[!t]
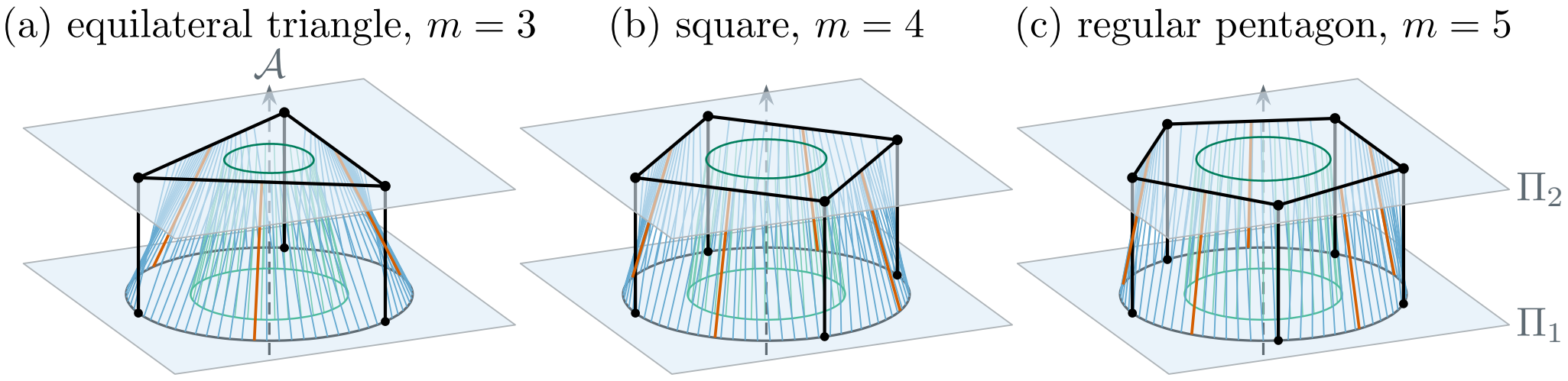

  \centering

  \caption{Graph congruences of the Schwarz--Christoffel maps onto
    the regular polygons with vertices at the roots of unity
    (Example~\ref{ex:regular-polygons}): the lines from $[\zeta, 1]$ in the
    disc plane $\Pi_1$ to $[f_m(\zeta), 2]$ in the polygon plane $\Pi_2$.  Blue:
    the rulings from $72$ equally spaced points of the unit circle, which
    crowd toward the midpoints of the sides; green: from $36$ points of the
    circle $\abs\zeta = 0.55$ and its image.  Black: the vertical rulings at the
    prevertices, $f_m(w) = w$.  Vermilion: the rulings from the midpoints of
    the arcs, which lean in to the midpoints of the sides.}
  \label{fig:scpolygons}
\end{figure}

\begin{example}[Regular polygons]
  \label{ex:regular-polygons}
  For $m \geq 3$,
  \[
    f_m(\zeta) \;=\; c_m\int_0^\zeta\frac{dt}{(1 - t^m)^{2/m}}
    \;=\; c_m\,\zeta\;{}_2F_1\Bigl(\frac2m, \frac1m; 1 + \frac1m; \zeta^m\Bigr),
  \]
  with
  $c_m = \Gamma(1 - \frac1m)/\bigl(\Gamma(1 + \frac1m)\,\Gamma(1 - \frac2m)\bigr)$,
  maps $\mathbb D$ onto the regular $m$-gon whose vertices are the $m$-th roots of
  unity, with $f_m(w) = w$ for $w^m = 1$; Gauss's summation formula gives
  $c_m$, and $c_3 \approx 0.5660$, $c_4 \approx 0.7628$, $c_5 \approx 0.8515$.
  Figure~\ref{fig:scpolygons} shows the graph congruences for $m = 3, 4, 5$.
  \begin{enumerate}[label=(\roman*)]
    \item \emph{The congruence.}  The ruling at a prevertex is vertical, since
      $f_m(w) = w$, and the ruling at the midpoint $e^{i\pi(2k+1)/m}$ of an arc
      leans inward to the midpoint $\cos(\pi/m)\,e^{i\pi(2k+1)/m}$ of a side.
      Since $\abs{f_m'(e^{i\theta})} = c_m\abs{2\sin(m\theta/2)}^{-2/m}$, equally
      spaced points of the circle crowd toward the midpoints of the sides and
      thin out at the corners.  At a corner the focal height behaves like
      $\nu_f \sim -(1 - \zeta/w)^{2/m}/(c_mm^{-2/m})$, so the waist of the pencil
      descends to the disc plane.
    \item \emph{The coefficient chain.}  Expanding the integrand,
      \[
        f_m(\zeta) = c_m\sum_{j \geq 0}\frac{(2/m)_j}{j!}\,\frac{\zeta^{mj+1}}{mj + 1}:
      \]
      the chain is real and positive, lies in the vertical plane through
      $e_1$, and leaves the axis only at the heights $mj + 2$.  Near every
      corner $f_m' \sim C_k(1 - \zeta/w_k)^{-2/m}$ with the same constant
      $C_k = c_mm^{-2/m}$, so the $m$ helices of the singularity expansion in
      Example~\ref{ex:schwarz-christoffel}(ii) have equal amplitudes, and they
      interfere:
      $\sum_k\bar w_k^{\,n-1} = m$ if $n \equiv 1 \pmod m$ and $0$ otherwise.  So the
      helices cancel except at every $m$-th level, where they add in phase, and
      $a_n \sim m^{1-2/m}c_m\,n^{2/m-2}/\Gamma(2/m)$ for $n \equiv 1 \pmod m$.
    \item \emph{Area.}  $\pi\sum_nn\,a_n^2 = \frac m2\sin\frac{2\pi}m$, the area of the
      $m$-gon, as Proposition~\ref{prop:weighted} reads it.
  \end{enumerate}
\end{example}

\begin{example}[An irregular pentagon]
  \label{ex:schwarz-christoffel}
  Without symmetry the helices separate.  Take $C = 1$, $f(0) = 0$,
  \[
    (\arg w_k)_{k=1}^5 = (0.4,\ 1.5,\ 2.6,\ 3.9,\ 5.2),
    \qquad
    (\beta_k)_{k=1}^5 = (0.8,\ 0.4,\ -0.3,\ 0.6,\ 0.5).
  \]
  Numerically the image of the circle is a simple pentagon with one reflex
  corner, at $f(w_3)$, and area $6.20888$; by the Darboux--Picard boundary
  correspondence $f$ is univalent.  Put
  $C_k = \prod_{j \neq k}(1 - w_k/w_j)^{-\beta_j}$, so that
  $f' \sim C_k(1 - \zeta/w_k)^{-\beta_k}$ near $w_k$.
  \begin{enumerate}[label=(\roman*)]
    \item \emph{The graph congruence of \S\ref{sec:graphs}.}  The screw of
      Theorem~\ref{thm:screw} at $\zeta$ is $f'(\zeta)$, and
      $\log f' = -\sum_k\beta_k\log(1 - \zeta/w_k)$: the screws are generated by
      charges $-\beta_k$ at the prevertices.  On the circle,
      $\arg f'(e^{i\theta}) + \theta + \frac\pi2$ is the direction of the side
      being traced, constant on each arc and jumping by $\pi\beta_k$ at $w_k$;
      this is the Schwarz--Christoffel formula itself.  The corners are focal
      events.  The complex focal height $\nu_f = 1/(1 - f')$ satisfies
      \[
        \nu_f \sim -\frac{(1 - \zeta/w_k)^{\beta_k}}{C_k}
        \quad (\beta_k > 0),
        \qquad
        \nu_f - 1 \sim C_k(1 - \zeta/w_k)^{-\beta_k}
        \quad (\beta_k < 0),
      \]
      so as $\zeta$ approaches the prevertex of a convex corner the waist of the
      pencil, at height $1 + \Re\nu_f$, descends to the disc plane $\Pi_1$, and
      at a reflex corner it rises to the polygon plane $\Pi_2$, at the rate
      $\abs{\zeta - w_k}^{\abs{\beta_k}}$.
    \item \emph{The coefficient chain.}  Let $z$ be the chain with $F_z = f$,
      so that $z_{n+1} = a_n$ is the $n$-th Taylor coefficient.  The vertex sum
      of the twisted chain $U_\vartheta z$ is $F_z(e^{i\vartheta}) = f(e^{i\vartheta})$,
      so as the twist turns once, the vertex sum runs once around the pentagon.
      By singularity analysis \cite{FlS09},
      \[
        a_n \;=\; \sum_k\frac{C_k}{\Gamma(\beta_k)}\,\bar w_k^{\,n-1}\,n^{\beta_k - 2}
        \;+\; O\bigl(n^{\beta^* - 3}\bigr),
        \qquad \beta^* = \max_k\beta_k :
      \]
      every corner contributes a helix, the spiral $\mathbf h_{\bar w_k}$ of
      Proposition~\ref{prop:spiral-disc} on the unit circle, damped by
      $n^{\beta_k - 2}$.  The prevertex sets the twist per level and the corner
      sets the damping, so the sharpest corner dominates, and the turning of the
      chain per level tends to $-\arg w_k$ at the corner with $\beta_k = \beta^*$,
      here $-0.4$, with error $O(n^{\beta_2 - \beta^*})$, $\beta_2$ the next
      largest exponent.  A corner is visible above the error term only if
      $\beta_k > \beta^* - 1$, so here the reflex corner ($-0.3 < -0.2$) is not:
      demodulating the first $2\cdot10^5$ coefficients at $\bar w_k$ recovers
      $C_k/\Gamma(\beta_k)$ to within $0.4\%$ at the four convex corners and
      fails at the reflex one.
    \item \emph{Area.}  The area of the pentagon is $\pi\sum_nn\abs{a_n}^2$, the
      moment of inertia of the coefficient chain with the Dirichlet masses of
      Proposition~\ref{prop:weighted}; the first $2\cdot10^5$ terms, with the
      helix tail added, reproduce the area to six digits.
  \end{enumerate}
  All of this is classical complex analysis.  What the linkage contributes is
  the reading: corners are focal events of the graph congruence and damped
  helices of the coefficient chain.  It gives no new way of computing the
  prevertices: recovering them from the helices is a singularity-location
  problem from Taylor coefficients, whose algebraic damping makes it slow.
\end{example}

\section{Functions on Linkages}
\label{sec:functions}

A function on linkages is a map $\C^n \to \C$, and a map between linkages is a
map $\C^n \to \C^m$; in this generality nothing is special to linkages.  The
linkage enters through the structure such a map can respect: the rigid motions
of $\G$, the twist $U_\vartheta$ of \S\ref{subsec:twisting}, the split of a
linkage into its shape and its position, and the operation of growing a chain
by one vertex.  This section takes them in turn.  Holomorphic functions are
graded by the rotation and the twist, so a holomorphic function that turns
with the linkage is linear, and every invariant of this paper is necessarily
non-holomorphic (\S\ref{subsec:functions-scalar}).  The polynomial invariants
are generated by Hermitian products of segments; the Frenet data reach two
segments apart, and Proposition~\ref{prop:realizability} stops exactly where an
invariant three segments apart is needed (\S\ref{subsec:functions-scalar}).  Holomorphic maps that commute with
$\G$ are affine averages, and holomorphic maps that preserve every shape are
rigid in rotation but free in position (\S\ref{subsec:functions-maps}).
Finally, a function $\C^n \to \C$ is a rule for adding a vertex; iterating it
grows an infinite linkage, the orbit of a shift map, and for $n = 1$ the
classical local dynamics of a holomorphic map reappears in the language of
spirals and of $\ell^p$ (\S\ref{subsec:functions-rules}).  The analysis is
classical: Hartogs' theorem, the first fundamental theorem for $SO(2)$
\cite{Wey39}, Koenigs, Leau--Fatou and Siegel \cite{Mil06}, and Hénon maps
\cite{FM89}.  What is new is the linkage reading.

Throughout, $\delta_k = z_{k+1} - z_k$, $\zeta = \frac1n\sum_kz_k$ is the common
mode of \S\ref{sec:spectral}, $z' = z - \zeta\one$ is the centred chain of
\S\ref{subsec:holonomy-axis}, and $\G$ acts by $z \mapsto e^{i\vartheta}z + \kappa\one$.

\subsection{Holomorphic and Real Functions}
\label{subsec:functions-scalar}

\begin{proposition}[Charges]
  \label{prop:charges}
  Let $f(z) = \sum_\alpha c_\alpha z^\alpha$ be holomorphic on $\C^n$.  For
  $\vartheta, \theta \in \R$,
  \[
    f(e^{i\vartheta}U_\theta z) \;=\; \sum_{d, w \geq 0}e^{i(d\vartheta + w\theta)}f_{d,w}(z),
    \qquad
    f_{d,w}(z) = \sum_{\abs\alpha = d,\ \sum_k(k-1)\alpha_k = w}c_\alpha z^\alpha:
  \]
  the rotation charge of a monomial is its degree and its twist charge is
  $\sum_k(k - 1)\alpha_k$.
  \begin{enumerate}[label=(\roman*)]
    \item If $f(e^{i\vartheta}z) = f(z)$ for all $\vartheta$, then $f$ is constant.
      The same holds for $f$ holomorphic on $\C^n \setminus \{0\}$.
    \item If $f(e^{i\vartheta}z) = e^{i\vartheta}f(z)$ for all $\vartheta$, then
      $f(z) = \sum_kc_kz_k$ is linear, the functional with dual chain
      $\Lambda(\bar c)$ (Definition~\ref{def:dual-chain}).  If moreover
      $f(z + \kappa\one) = f(z) + \kappa$ for all $\kappa$, then $\sum_kc_k = 1$.
    \item If $f(U_\theta z) = f(z)$ for all $\theta$, then $f$ depends only on
      $z_1$.
  \end{enumerate}
  In particular no nonconstant holomorphic function is $\G$-invariant: the
  lengths, bending angles, torsions, windings and relative windings of this
  paper are all necessarily non-holomorphic.
\end{proposition}
\begin{proof}
  The power series converges absolutely and uniformly on compact sets, and
  $e^{i\vartheta}U_\theta$ multiplies $z^\alpha$ by
  $e^{i(\abs\alpha\vartheta + \sum_k(k-1)\alpha_k\theta)}$; for fixed $z$ the
  $f_{d,w}(z)$ are therefore the Fourier coefficients of a function on the
  torus, and each $f_{d,w}$ is a polynomial, since only finitely many monomials
  have degree $d$.  In (i) all $f_{d,w}$ with $d \geq 1$ vanish, so
  $f = f_{0,0}$.  On $\C^n \setminus \{0\}$, $f$ extends holomorphically to $\C^n$
  by Hartogs' theorem when $n \geq 2$; when $n = 1$, invariance kills every term
  of the Laurent series but the constant.  In (ii) only $d = 1$ survives, and
  $f(\kappa\one) = \kappa\sum_kc_k$ together with
  $f(\kappa\one) = f(0) + \kappa = \kappa$ gives $\sum_kc_k = 1$.  In (iii) only
  $w = 0$ survives, which forces $\alpha_k = 0$ for $k \geq 2$.
\end{proof}

So the real-valued $\G$-invariant functions, which are exactly the functions of
the shape modulo $\G$, must be built from both $z$ and $\bar z$.  For
polynomials they are described by the Hermitian products of the segments,
\[
  \pi_{jk} \;=\; \bar\delta_j\delta_k
  \qquad (1 \leq j, k \leq n - 1),
\]
and the segment vectors $\mathbf s_k = (\Re\delta_k, \Im\delta_k, 1)$ of
\S\ref{sec:frenet}.

\begin{proposition}[Local and non-local invariants]
  \label{prop:invariant-ring}
  Let $n \geq 2$ and consider real polynomials and real rational functions of
  $\Re z_k$ and $\Im z_k$.
  \begin{enumerate}[label=(\roman*)]
    \item The $\G$-invariant polynomials are exactly the real polynomials in the
      $\Re\pi_{jk}$ and $\Im\pi_{jk}$, $j \leq k$.
    \item Every $\G$-invariant rational function is a rational function of the
      nearest-neighbour products $\pi_{kk} = \abs{\delta_k}^2$ and
      $\pi_{k,k+1}$: indeed, where the intermediate $\delta_i$ do not vanish,
      \[
        \pi_{jk} \;=\; \frac{\pi_{j,j+1}\,\pi_{j+1,j+2}\cdots\pi_{k-1,k}}
                            {\pi_{j+1,j+1}\cdots\pi_{k-1,k-1}}
        \qquad (j < k).
      \]
    \item For $k \geq j + 2$, neither $\Re\pi_{jk}$ nor $\Im\pi_{jk}$ is a
      polynomial in the nearest-neighbour products.
    \item $\mathbf s_j \cdot \mathbf s_k = 1 + \Re\pi_{jk}$, and
      \[
        \det(\mathbf s_k, \mathbf s_{k+1}, \mathbf s_{k+2})
        \;=\; \Im\pi_{k,k+1} + \Im\pi_{k+1,k+2} - \Im\pi_{k,k+2}.
      \]
  \end{enumerate}
\end{proposition}
\begin{proof}
  (i) In the coordinates $(z_1, \delta_1, \ldots, \delta_{n-1})$ a translation
  changes only $z_1$, so a translation-invariant polynomial is a polynomial in
  the $\delta_k$ and $\bar\delta_k$.  A rotation multiplies
  $\delta^\alpha\bar\delta^\beta$ by $e^{i(\abs\alpha - \abs\beta)\vartheta}$, so
  the invariant polynomials are the combinations of monomials with
  $\abs\alpha = \abs\beta$, and such a monomial is a product of $\abs\alpha$
  factors $\bar\delta_j\delta_k = \pi_{jk}$; a real invariant polynomial is the
  real part of such a combination.  This is the first fundamental theorem for
  $SO(2)$ \cite{Wey39}.
  (ii) Let $R = P/Q$ be invariant, with $P, Q$ coprime in the factorial ring
  $\C[\delta, \bar\delta]$ (translation invariance removes $z_1$ as before).
  Since $P(e^{i\vartheta}\cdot)/Q(e^{i\vartheta}\cdot) = P/Q$ with coprime
  numerator and denominator, $P(e^{i\vartheta}\cdot) = c(\vartheta)P$ and
  $Q(e^{i\vartheta}\cdot) = c(\vartheta)Q$ for a continuous character
  $c(\vartheta) = e^{im\vartheta}$.  Then $R = P\bar Q/(Q\bar Q)$ is a quotient of
  invariant polynomials, hence by (i) a rational function of the $\pi_{jk}$, and
  the displayed identity, which telescopes, expresses each $\pi_{jk}$ through
  the nearest-neighbour products.
  (iii) On the linkages with $\delta_i = 0$ for $j < i < k$, rotating
  $(\delta_1, \ldots, \delta_j)$ by $e^{i\vartheta}$ and keeping
  $(\delta_k, \ldots, \delta_{n-1})$ fixed changes no nearest-neighbour product,
  since products within a block are invariant and products across the gap
  vanish; but it multiplies $\pi_{jk}$ by $e^{-i\vartheta}$.  A polynomial
  identity $\Re\pi_{jk} = P(\text{nearest-neighbour products})$ would make
  $\Re(e^{-i\vartheta}\pi_{jk})$ independent of $\vartheta$, which fails whenever
  $\pi_{jk} \neq 0$.  The same argument applies to $\Im\pi_{jk}$.
  (iv) is a direct computation: expanding the determinant along its last
  column gives $(x_ky_{k+1} - x_{k+1}y_k) + (x_{k+1}y_{k+2} - x_{k+2}y_{k+1})
  - (x_ky_{k+2} - x_{k+2}y_k)$ with $\delta_i = x_i + iy_i$.  This is
  $\Im(\bar\Delta_k\Delta_{k+1})$, as in Proposition~\ref{prop:torsion-delta}.
\end{proof}

\begin{remark}[How far the Frenet data reach]
  \label{rem:reach}
  The segment lengths and bending angles,
  $\ell_k^2 = 1 + \pi_{kk}$ and
  $\cos\theta_k = (1 + \Re\pi_{k,k+1})/(\ell_k\ell_{k+1})$, are
  nearest-neighbour quantities.  The torsion is not: it depends on the triple
  product of three consecutive segments, which by (iv) contains
  $\Im\pi_{k,k+2}$, and when the middle
  segment is vertical, $\delta_{k+1} = 0$, it reduces to
  $-\Im\pi_{k,k+2} = -\abs{\delta_k}\abs{\delta_{k+2}}\sin\arg(\delta_{k+2}/\delta_k)$,
  which by (iii) no polynomial in the nearest-neighbour products can express.
  So the Frenet data reach two segments apart.  When two consecutive segments
  are vertical, $\delta_{k+1} = \delta_{k+2} = 0$, the bending angle $\theta_{k+1}$
  vanishes, the frames are undefined, and the invariant
  $\arg(\delta_{k+3}/\delta_k)$, which needs a product three segments apart,
  lies outside the reach of Proposition~\ref{prop:realizability}.
\end{remark}

\subsection{Maps Between Linkages}
\label{subsec:functions-maps}

\begin{proposition}[Maps that commute with rigid motions]
  \label{prop:equivariant-maps}
  A map $F : \C^n \to \C^m$ is \emph{$\G$-equivariant} if
  $F(e^{i\vartheta}z + \kappa\one_n) = e^{i\vartheta}F(z) + \kappa\one_m$ for all
  $\vartheta \in \R$, $\kappa \in \C$.
  \begin{enumerate}[label=(\roman*)]
    \item A holomorphic $F$ is $\G$-equivariant if and only if $F(z) = Az$ with
      $A \in \C^{m \times n}$ and $A\one_n = \one_m$: every new vertex is an
      affine combination of the old ones.
    \item A polynomial map in $z$ and $\bar z$ is $\G$-equivariant if and only if
      $F(z) = \zeta\one_m + N\delta$, where $N$ is an $m \times (n - 1)$ matrix of
      complex polynomials in the $\pi_{jk}$.
    \item For $H$ Hermitian, $e^{-iHt}$ is $\G$-equivariant for every $t$ if and
      only if $H\one = 0$; then the common mode $\zeta$ is conserved.
  \end{enumerate}
\end{proposition}
\begin{proof}
  (i) By Proposition~\ref{prop:charges}(ii) every coordinate of $F$ is linear,
  and translation equivariance gives $A\one_n = \one_m$; the converse is
  immediate.  (ii) Write $F = \zeta\one_m + \Psi$.  Translation equivariance
  makes $\Psi$ translation invariant, hence a polynomial in $\delta, \bar\delta$,
  and rotation equivariance makes each coordinate a combination of monomials
  $\delta^\alpha\bar\delta^\beta$ with $\abs\alpha - \abs\beta = 1$.  Such a
  monomial is $\delta_j$ times a monomial with $\abs\alpha = \abs\beta$, that is,
  $\delta_j$ times a polynomial in the $\pi_{jk}$.  (iii) $e^{-iHt}\one = \one$
  for all $t$ exactly when $H\one = 0$, and then
  $\frac{d}{dt}\ip{\one}{z} = -i\ip{H\one}{z} = 0$.
\end{proof}

Laplacian smoothing $z \mapsto z - \varepsilon L_Pz$ and the midpoint map
$\C^n \to \C^{n-1}$, $z_k \mapsto \frac12(z_k + z_{k+1})$, are examples of (i).
The path-graph Laplacian $L_P$ of \S\ref{sec:spectral} satisfies (iii), so
Schrödinger evolution under it acts on the shapes modulo $\G$, the dynamics on
Kendall's shape space; and if the centroid starts on the axis it stays there,
so the holonomy of every cycle equals its spin holonomy
(Proposition~\ref{prop:spin}(iii)).

\begin{proposition}[Maps that preserve shapes or lengths]
  \label{prop:shape-maps}
  Let $n \geq 2$ and let $F : \C^n \to \C^n$ be holomorphic.
  \begin{enumerate}[label=(\roman*)]
    \item $F(z) \in \G z$ for every $z$ if and only if
      $F(z) = e^{i\vartheta}z + \kappa(z)\one$ with $\vartheta \in \R$ constant
      and $\kappa$ entire.  For $n \geq 4$ the same conclusion holds if $F$ only
      preserves the Frenet data $(\ell, \theta, \tau)$ of the non-planar
      linkages with all $\theta_k > 0$.
    \item Such an $F$ is bijective if and only if, in the coordinates
      $(\zeta, z')$,
      \[
        F(\zeta, z') \;=\; \bigl(A(z')\zeta + B(z'),\; e^{i\vartheta}z'\bigr)
      \]
      with $A, B$ entire on $\one^\perp$ and $A$ nowhere zero.  These maps form
      a group that contains $\G$ properly.
    \item $\abs{\delta_k(F(z))} = \abs{\delta_k(z)}$ for all $k$ and $z$ if and
      only if $\delta_k(F(z)) = e^{i\vartheta_k}\delta_k(z)$ for constants
      $\vartheta_k$, with $F(z)_1$ an arbitrary entire function.  If $F$ also
      preserves every bending angle, all $\vartheta_k$ are equal, and $F$ is as in
      (i).
  \end{enumerate}
\end{proposition}
\begin{proof}
  (i) If $F(z) = e^{i\vartheta(z)}z + \kappa(z)\one$, the centred parts satisfy
  $F(z)' = e^{i\vartheta(z)}z'$.  For each $j$ the quotient $F(z)'_j/z'_j$ is
  holomorphic on the connected set $\{z'_j \neq 0\}$, the complement of a
  complex hyperplane, and has modulus one, so it is a constant by the open
  mapping theorem; these sets overlap, so the constants agree, and
  $F(z)' = e^{i\vartheta}z'$ everywhere by continuity.  Then
  $\kappa(z) = \frac1n\ip{\one}{F(z) - e^{i\vartheta}z}$ is entire.  The converse
  is clear.  For the Frenet version, a non-planar linkage has some
  $\tau_k \notin \{0, \pi\}$, so $F(z)$ is non-planar as well, and
  Proposition~\ref{prop:realizability}(b) gives $F(z) \in \G z$ on the dense set
  of such linkages; the quotients above are then unimodular on a dense subset
  of $\{z'_j \neq 0\}$, hence everywhere.
  (ii) In the coordinates $(\zeta, z')$ the map is
  $(e^{i\vartheta}\zeta + \kappa(\zeta\one + z'),\, e^{i\vartheta}z')$, which is
  bijective exactly when, for every $z'$, the entire function
  $\zeta \mapsto e^{i\vartheta}\zeta + \kappa(\zeta\one + z')$ is a bijection of $\C$.
  An injective entire function is affine, so this function is
  $A(z')\zeta + B(z')$ with $A(z') \neq 0$, and $A$ and $B$ are entire in $z'$.
  Conversely, such a map has the holomorphic inverse
  $(\eta, y') \mapsto \bigl((\eta - B(e^{-i\vartheta}y'))/A(e^{-i\vartheta}y'),\, e^{-i\vartheta}y'\bigr)$.
  The rigid motions are the case $A \equiv e^{i\vartheta}$, $B$ constant, and
  $A = e^{z'_2}$, $B = 0$ is not a rigid motion.
  (iii) The quotient $\delta_k(F(z))/\delta_k(z)$ is holomorphic and unimodular
  on the connected set $\{\delta_k \neq 0\}$, hence a constant $e^{i\vartheta_k}$.
  If the bending angles are preserved as well, then by
  Remark~\ref{rem:reach} so is $\Re\pi_{k,k+1}$, that is,
  $\Re\bigl(e^{i(\vartheta_{k+1} - \vartheta_k)}\bar\delta_k\delta_{k+1}\bigr)
  = \Re(\bar\delta_k\delta_{k+1})$ for all $\delta$, which forces
  $\vartheta_{k+1} = \vartheta_k$.
\end{proof}

Holomorphy makes the rotation part rigid, but the position is free: a
holomorphic automorphism of linkage space may move each linkage horizontally
by an amount that depends holomorphically on its shape, and no shape invariant
can detect it.

\subsection{Functions as Rules for Adding a Vertex}
\label{subsec:functions-rules}

\begin{definition}[Extension rules and orbit linkages]
  \label{def:extension}
  A function $f : \C^n \to \C$ is a rule for adding a vertex: the \emph{orbit
  linkage} of $z \in \C^n$ is the infinite chain with vertices $z_1, \ldots, z_n$
  followed by
  \[
    z_{k+n} \;=\; f(z_k, \ldots, z_{k+n-1}) \qquad (k \geq 1).
  \]
  Equivalently, $z_k$ is the first coordinate of $\Phi_f^{\,k-1}(z)$, where
  $\Phi_f(z) = (z_2, \ldots, z_n, f(z))$ is the \emph{shift map} of $f$.  For
  $n = 1$ the orbit linkage of $z$ is $z, f(z), f(f(z)), \ldots$, and its first
  segment is the segment of the graph congruence of \S\ref{sec:graphs}.
\end{definition}

\begin{proposition}[Linear and reversible rules]
  \label{prop:rules}
  \begin{enumerate}[label=(\roman*)]
    \item A holomorphic rule that turns with the linkage,
      $f(e^{i\vartheta}z) = e^{i\vartheta}f(z)$, is linear,
      $f(z) = \sum_{j=1}^nc_jz_j$.  If its characteristic polynomial
      $\chi(\mu) = \mu^n - \sum_{j=1}^nc_j\mu^{j-1}$ has distinct roots
      $\mu_1, \ldots, \mu_n$, every orbit linkage is a superposition of spirals,
      $\sum_ja_j\mathbf h_{\mu_j}$, with rational generating function of
      denominator $\prod_j(1 - \mu_j\zeta)$.  All orbit linkages lie in $\ell^2$ if
      and only if every $|\mu_j| < 1$, and then they form the model space
      $K_B$ of the Blaschke product $B$ with zeros $\bar\mu_1, \ldots, \bar\mu_n$
      (Remark~\ref{rem:beurling}).
    \item If $f$ is also translation covariant, then $\chi(1) = 0$: one of the
      spirals is the vertical line $\mathbf h_1$, every vertical line is a fixed
      point of $\Phi_f$, and when the other roots lie in the disc every orbit
      linkage converges to a vertical line.
    \item For a polynomial $f$, $\Phi_f$ is bijective if and only if
      $f(z) = az_1 + g(z_2, \ldots, z_n)$ with $a \neq 0$ and $g$ a polynomial; then
      $\det D\Phi_f = (-1)^{n+1}a$, and the past of an orbit linkage is determined
      by any $n$ consecutive vertices.  For $n = 2$ these are the complex Hénon
      maps $z_{k+2} = g(z_{k+1}) + az_k$ \cite{FM89}.  For an entire $f$ the
      condition is $f = e^{h(z_2, \ldots, z_n)}z_1 + g(z_2, \ldots, z_n)$.
  \end{enumerate}
\end{proposition}
\begin{proof}
  (i) Linearity is Proposition~\ref{prop:charges}(ii).  The recurrence
  $z_{k+n} = \sum_jc_jz_{k+j-1}$ has the solutions $\mu^{k-1}$, $\chi(\mu) = 0$; with
  distinct roots they span its $n$-dimensional solution space, and the
  coefficients $a_j$ are fixed by $z_1, \ldots, z_n$ through a Vandermonde
  system.  Then $F_z(\zeta) = \sum_ja_j/(1 - \mu_j\zeta)$.  The spiral $\mathbf h_\mu$
  is in $\ell^2$ iff $\abs\mu < 1$, and the $\mathbf h_{\mu_j}$ are linearly
  independent, so all orbit linkages are in $\ell^2$ iff all $\abs{\mu_j} < 1$;
  they then span the space of Remark~\ref{rem:beurling}.  (ii) Translation
  covariance gives $\sum_jc_j = 1$ by Proposition~\ref{prop:charges}(ii), that
  is, $\chi(1) = 0$, and $f(\kappa\one) = \kappa$.  (iii) If $\Phi_f$ is bijective,
  then for fixed $z'' = (z_2, \ldots, z_n)$ the map $z_1 \mapsto f(z_1, z'')$ is a
  bijection of $\C$, because $\Phi_f(z_1, z'') = (z'', f(z_1, z''))$.  A
  polynomial (or entire) bijection of $\C$ is affine, so
  $f = a(z'')z_1 + g(z'')$ with $a$ nowhere zero; a polynomial without zeros on
  $\C^{n-1}$ is constant, and a nowhere-zero entire function on $\C^{n-1}$ is
  $e^h$.  Conversely,
  $\Phi_f^{-1}(y) = \bigl((y_n - g(y_1, \ldots, y_{n-1}))/a,\, y_1, \ldots, y_{n-1}\bigr)$.
  Expanding $\det D\Phi_f$ along its first column gives $(-1)^{n+1}\partial_1f$.
\end{proof}

The averaging rule $z_{k+2} = \frac12(z_k + z_{k+1})$ is an example of (ii):
$\chi(\mu) = (\mu - 1)(\mu + \frac12)$, so every orbit linkage is the vertical line
through $\frac13(z_1 + 2z_2)$ plus the alternating spiral $\mathbf h_{-1/2}$.

\begin{figure}[!t]
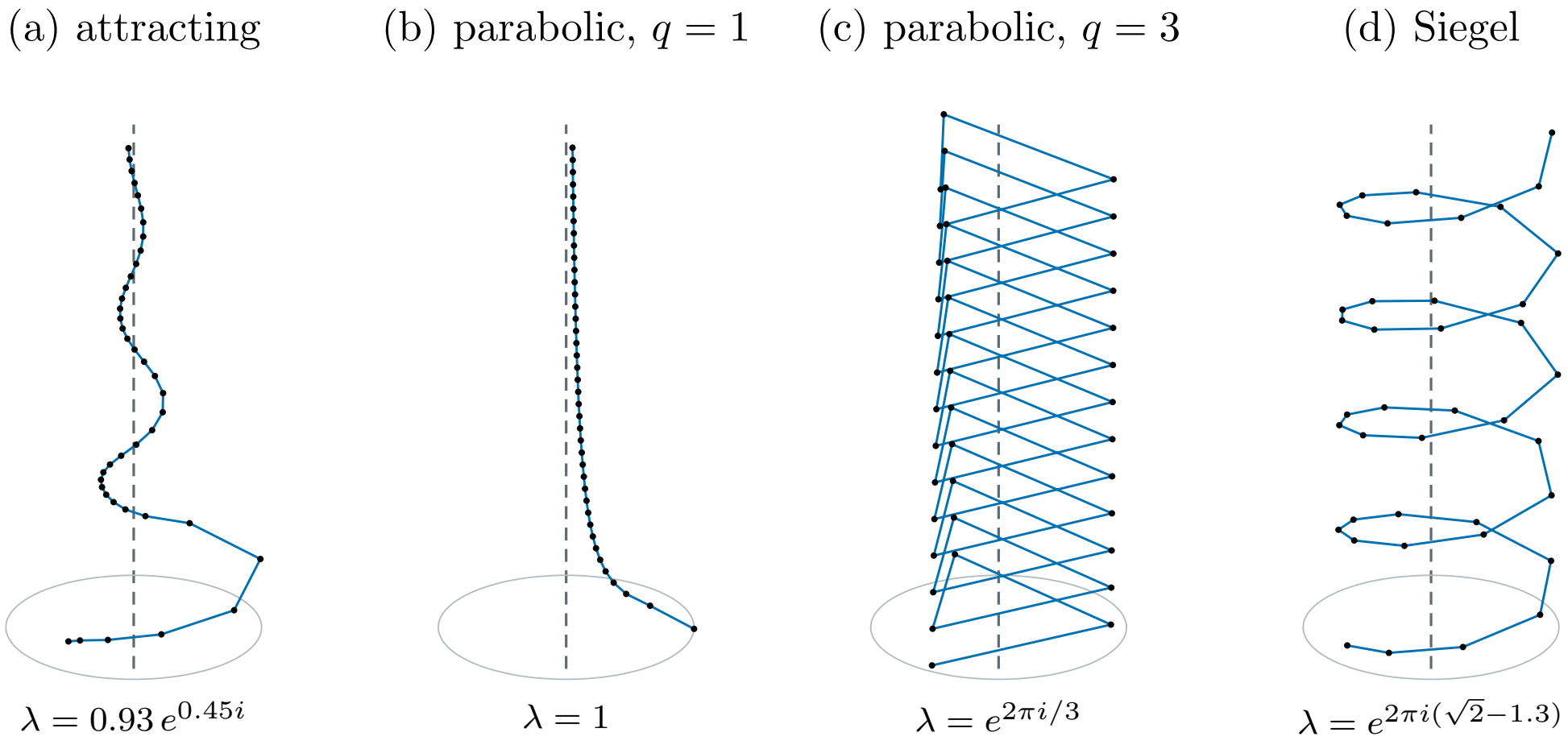

  \centering

  \caption{Orbit linkages of $f(z) = \lambda z + z^2$ near its fixed point $0$,
    $40$ levels each, seen from the vertical line through the fixed point
    (dashed); horizontal coordinates are magnified so that the largest vertex
    lies on the gray unit circle, and levels are compressed
    (Proposition~\ref{prop:orbit-linkages}).  (a) Attracting: the linkage
    converges to the spiral $c\,\mathbf h_\lambda$.  (b) Parabolic with one petal:
    it approaches the axis like $1/k$, in $\ell^2$ but not in $\ell^1$.
    (c) Parabolic with three petals: three arms, turning $120^\circ$ per level,
    approach the axis like $k^{-1/3}$, in $\ell^p$ only for $p > 3$.  (d) Siegel:
    a helix, turning on average $41^\circ$ per level, wound on an invariant curve,
    in no $\ell^p$.}
  \label{fig:orbits}
\end{figure}

For $n = 1$ the orbit linkages are the orbits of a holomorphic map of the
plane, and the local theory of fixed points becomes a statement about spirals
and $\ell^p$.  Let $z_*$ be a fixed point of $f$ with multiplier $\lambda = f'(z_*)$,
and look at an orbit linkage from the vertical line through $z_*$, that is, at
$x_k = z_k - z_*$; Figure~\ref{fig:orbits} shows the four cases.

\begin{proposition}[Orbit linkages near a fixed point]
  \label{prop:orbit-linkages}
  Let $f$ be holomorphic near a fixed point $z_*$ with multiplier $\lambda$, and
  let $x_k = z_k - z_*$ along an orbit linkage with $x_k \neq 0$.
  \begin{enumerate}[label=(\roman*)]
    \item \emph{Attracting}, $0 < \abs\lambda < 1$: if the orbit linkage converges to
      $z_*$, then $x_k = c\lambda^{k-1}(1 + o(1))$ with
      $c \neq 0$.  The orbit linkage converges to the spiral $c\,\mathbf h_\lambda$
      about the vertical line through $z_*$, turning through $\arg\lambda$ per level,
      and lies in every $\ell^p$, $p \geq 1$.
    \item \emph{Parabolic}, $f(z) = z + a(z - z_*)^{q+1} + O((z - z_*)^{q+2})$ with
      $a \neq 0$: if the orbit linkage converges to $z_*$, then
      $x_k^q \sim -1/(qak)$, so $\abs{x_k} \sim (q\abs ak)^{-1/q}$ and the
      orbit linkage lies in $\ell^p$ if and only if $p > q$.  It is never in
      $\ell^1$, and it is in $\ell^2$ if and only if $q = 1$.
    \item \emph{Siegel}: let $\abs\lambda = 1$ with $\lambda$ not a root of unity, and let $f$
      be linearizable at $z_*$, $\varphi(f(z_* + x) - z_*) = \lambda\varphi(x)$.  For $z_1 \neq z_*$
      in the Siegel disc, $x_k = \varphi^{-1}(\lambda^{k-1}\varphi(x_1))$, and the orbit
      linkage does not converge to $z_*$.  It is a helix wound on the
      invariant curve through $x_1$, turning on average through $\arg\lambda$ per level
      (exactly so in the coordinate $\varphi$), and it lies in no $\ell^p$.
  \end{enumerate}
\end{proposition}
\begin{proof}
  (i) By Koenigs' theorem \cite[\S8]{Mil06} there is a local holomorphic
  $\varphi$ with $\varphi(0) = 0$, $\varphi'(0) = 1$ and $\varphi(f(z_* + x) - z_*) = \lambda\varphi(x)$.
  For $m$ large, $x_m$ lies in a disc where $\varphi$ is injective, so
  $\varphi(x_k) = \lambda^{k-m}\varphi(x_m)$ for $k \geq m$ with $\varphi(x_m) \neq 0$, and
  $x_k = \varphi(x_k)(1 + O(\abs{x_k}))$ gives the claim with
  $c = \lambda^{1-m}\varphi(x_m)$.
  (ii) With $w = -1/(qax^q)$ the map becomes $w \mapsto w + 1 + O(\abs w^{-1/q})$,
  so $w_k \sim k$ along any orbit that converges to $z_*$, which lies eventually
  in an attracting petal \cite[\S10]{Mil06}.  Then $\sum_k\abs{x_k}^p$ converges
  exactly when $p/q > 1$.
  (iii) The orbit of $w_1 = \varphi(x_1)$ under multiplication by $\lambda$ lies on the circle
  of radius $\abs{w_1} > 0$, and $\varphi^{-1}$ is continuous and vanishes only
  at $0$, so $\abs{x_k}$ is bounded below by its minimum on that circle; in
  particular $x_k \not\to 0$.  The function $\varphi^{-1}(w)/w$ is holomorphic and
  nonvanishing on the image of the Siegel disc under $\varphi$, a disc about $0$, so it
  has a continuous argument $\gamma$ there, and the
  angle turned between levels $k$ and $k + 1$ is
  $\arg\lambda + \gamma(\lambda^k w_1) - \gamma(\lambda^{k-1}w_1)$.  The correction terms
  telescope and $\gamma$ is bounded on the circle, so the mean angle per level is
  $\arg\lambda$.
\end{proof}

When $\lambda$ is a primitive $s$-th root of unity, the orbit linkage turns through
$2\pi r/s$ per level and its $s$ arms approach $z_*$ in the same way, with $q$ the
number of petals; for $f(z) = e^{2\pi i/3}z + z^2$, $q = 3$ and the orbit linkage
lies in $\ell^p$ exactly for $p > 3$.  So the dichotomy between $\ell^1$ and $\ell^2$
of \S\ref{sec:sequences} reads the petal number of a parabolic point.

\section{Multivalued Functions on Linkages}
\label{sec:multivalued}

A multivalued function $f$ of one variable sends a linkage to countably many
linkages.  How many, and how they are related, depends on how the branches are
chosen.  Chosen vertex by vertex, the branches of $\log$ give a $\Z^n$-family of
linkages, most of which have different shapes.  The linkage itself suggests a
smaller family: continue one branch from $z_1$ along the shadow of $\Lambda(z)$,
the polygon $z_1 \to z_2 \to \cdots \to z_n$.  (\S\ref{subsec:multivalued}
looked at the sheets of a multivalued function one line of its graph
congruence at a time; here the function acts on whole linkages.)  For $\log$ the images obtained in
this way are translates of one another, and in general they are the orbit of
the monodromy of $f$, applied vertex by vertex.  This section asks when the
images are translates, or congruent, and what the monodromy looks like in
linkage terms (\S\ref{subsec:coherent}).  For $\log$ it identifies the coherent
images with the universal cover of the space of linkages that are
admissible in the sense of \S\ref{sec:winding}, whose deck group is generated by one turn of the linkage
about $\calA$ (\S\ref{subsec:coherent-log}).  For a Schwarz--Christoffel map
continued beyond the disc, the monodromy rotates the image about the corners of
the polygon.  For a regular $m$-gon, the images of a linkage are discrete
exactly when $m \in \{3, 4, 6\}$ and dense otherwise: the crystallographic
restriction (\S\ref{subsec:sc-monodromy}).  The analysis is classical
(analytic continuation and the theorem of Poincaré and Volterra \cite{For81},
the reflection principle behind the Schwarz--Christoffel formula
\cite{Neh52, DT02}, and the arithmetic of cyclotomic integers \cite{Was97}).
What is new is the linkage reading.

Throughout, $\Sigma \subset \C$ is closed and discrete, and $f$ is an analytic
function on $\C \setminus \Sigma$ in the sense of Weierstrass: a germ of a
holomorphic function at a point of $\C \setminus \Sigma$, together with all its
analytic continuations, where the germ can be continued along every path in
$\C \setminus \Sigma$.  Write $\mathcal G_a$ for the set of germs of $f$ at
$a \in \C \setminus \Sigma$.  By the monodromy theorem, the result of
continuation depends only on the homotopy class of the path in
$\C \setminus \Sigma$ with fixed ends.  Since $\pi_1(\C \setminus \Sigma)$ is
countable, every $\mathcal G_a$ is countable, as the theorem of Poincaré and
Volterra asserts in general.  A germ $g \in \mathcal G_a$ extends to a
holomorphic function on every disc about $a$ that misses $\Sigma$, and we use
the same letter for the extension.

\subsection{Coherent Continuation}
\label{subsec:coherent}

\begin{definition}[Coherent and vertexwise images]
  \label{def:coherent}
  A linkage $z \in \C^n$ is \emph{$f$-admissible} if its shadow, the polygon
  $z_1 \to z_2 \to \cdots \to z_n$ (Theorem~\ref{thm:tail-shape}), does not
  meet $\Sigma$; these linkages form a set $\mathcal U_f$.  For
  $g \in \mathcal G_{z_1}$, the \emph{coherent image} $f_g(z) \in \C^n$ has
  $k$-th vertex the value at $z_k$ of the continuation of $g$ along the shadow
  from $z_1$ to $z_k$.  The \emph{vertexwise images} of $z$ are the vectors
  $(g_1(z_1), \ldots, g_n(z_n))$ with $g_k \in \mathcal G_{z_k}$.
\end{definition}

For $\log$, $\Sigma = \{0\}$, and a linkage is $\log$-admissible exactly when no
segment of its shadow passes through $0$, that is, when $z_k \neq 0$ and
$z_{k+1}/z_k \notin \R_{<0}$: the admissibility of
Definition~\ref{def:admissible}, without the requirement $z_n = z_1$.

\begin{proposition}[Coherent images]
  \label{prop:coherent}
  Let $z$ be $f$-admissible.
  \begin{enumerate}[label=(\roman*)]
    \item The coherent images of $z$ are countable, and each of them is a
      vertexwise image.
    \item The vertexwise images of $z$ are the vectors of values at
      $z_1, \ldots, z_n$ of one germ continued along a path that passes
      through $z_1, \ldots, z_n$ in order: the shadow with every segment
      $[z_k, z_{k+1}]$ replaced by some path in $\C \setminus \Sigma$ with the
      same ends.  The coherent images are those obtained from some such path in which
      every replacement is homotopic to the segment with fixed ends (a vertexwise
      image may arise from several paths).
    \item $\mathcal U_f$ is open.  For every coherent image $f_g(z)$ there are a
      neighbourhood $N$ of $z$ and a holomorphic map $F : N \to \C^n$ with
      $F(z) = f_g(z)$ such that $F(y)$ is a coherent image of $y$ for every
      $y \in N$.  So coherent images can be continued along paths in
      $\mathcal U_f$, and they remain coherent.
  \end{enumerate}
\end{proposition}
\begin{proof}
  (i) $g \mapsto f_g(z)$ maps the countable set $\mathcal G_{z_1}$ onto the
  coherent images, and $f_g(z)_k$ is the value of a germ in $\mathcal G_{z_k}$.
  (ii) All germs of $f$ are continuations of one another, so given
  $g_k \in \mathcal G_{z_k}$ there is a path from $z_k$ to $z_{k+1}$ along which
  $g_k$ continues to $g_{k+1}$; concatenating these paths gives one path, and the
  converse is clear.  By the monodromy theorem, replacing a segment by a path
  homotopic to it with fixed ends changes nothing.
  (iii) Let $r > 0$ be the distance from the shadow of $z$ to $\Sigma$, and let
  $N = \{y : \max_k\abs{y_k - z_k} < r\}$.  The point at parameter $t$ on the
  segment $[y_k, y_{k+1}]$ is within
  $\abs{(1 - t)(y_k - z_k) + t(y_{k+1} - z_{k+1})} < r$ of the corresponding
  point for $z$, so the shadows of $y \in N$ miss $\Sigma$, and so does the
  straight-line homotopy between the two shadows.  Let $G_k$ be the
  continuation of $g$ along the shadow of $z$ to $z_k$, holomorphic on the disc
  $D(z_k, r)$, and for $y \in N$ let $g^y$ be the continuation of $g$ along
  $[z_1, y_1]$.  Continuing $g^y$ along the shadow of $y$ to $y_k$ is
  continuation of $g$ along a path homotopic in $\C \setminus \Sigma$ to the
  shadow of $z$ followed by $[z_k, y_k]$, so $f_{g^y}(y)_k = G_k(y_k)$, and
  $F(y) = (G_k(y_k))_k$ is holomorphic.
\end{proof}

When the monodromy of $f$ acts by composition with fixed maps, the coherent
images are related vertex by vertex.  Since continuation commutes with
$w \mapsto uw + b$, the affine case is the one that respects the linkage.

\begin{proposition}[Translates and congruent images]
  \label{prop:congruent-images}
  Let $f$ be nonconstant.
  \begin{enumerate}[label=(\roman*)]
    \item The following are equivalent: the coherent images of every
      $f$-admissible linkage are translates of one another,
      $f_{\tilde g}(z) = f_g(z) + \kappa\one$; the same for $n = 2$; any two germs
      of $f$ at the same point differ by a constant; $f'$ is single-valued on
      $\C \setminus \Sigma$.
    \item The following are equivalent: the coherent images of every
      $f$-admissible linkage are $\G$-congruent,
      $f_{\tilde g}(z) = e^{i\vartheta}f_g(z) + \kappa\one$; the same for $n = 2$;
      any two germs at the same point satisfy $\tilde g = ug + b$ with
      $\abs u = 1$; $\abs{f'}$ is single-valued on $\C \setminus \Sigma$.
    \item Any two germs at the same point satisfy $\tilde g = ug + b$ with
      $u \in \C^*$ if and only if $f''/f'$ is single-valued.  Then
      $f_{\tilde g}(z) = uf_g(z) + b\one$; when $\abs u \neq 1$ this multiplies
      the horizontal coordinates by $\abs u$ and leaves the heights alone, so it
      is not a congruence of linkages.
  \end{enumerate}
\end{proposition}
\begin{proof}
  If $\tilde g = ug + b$ near $z_1$, then $uG + b$ is the continuation of
  $\tilde g$ along any path along which $G$ continues $g$, so
  $f_{\tilde g}(z) = uf_g(z) + b\one$.  This gives the third condition $\Rightarrow$
  the first in (i) and (ii), and the formula in (iii).  The first condition
  contains the second.  For the second $\Rightarrow$ the third, let
  $g, \tilde g \in \mathcal G_a$ be holomorphic on a disc $D$ about $a$ that
  misses $\Sigma$.  For $y \in D$ the linkage $(a, y)$ is $f$-admissible, with
  coherent images $(g(a), g(y))$ and $(\tilde g(a), \tilde g(y))$.  In (i) they
  are translates, so $\tilde g(y) - \tilde g(a) = g(y) - g(a)$ on $D$.  In (ii),
  $\tilde g(y) - \tilde g(a) = u(y)(g(y) - g(a))$ with $\abs{u(y)} = 1$; on
  $D \setminus g^{-1}(g(a))$, which is connected because $g$ is nonconstant,
  $u$ is holomorphic and unimodular, hence a constant, and
  $\tilde g = ug + (\tilde g(a) - ug(a))$.  Finally, $\tilde g = ug + b$ gives
  $\tilde g' = ug'$, $\abs{\tilde g'} = \abs u\abs{g'}$ and
  $\tilde g''/\tilde g' = g''/g'$.  Conversely, if $\tilde g''/\tilde g' = g''/g'$,
  or if $\abs{\tilde g'} = \abs{g'}$, then $\tilde g'/g'$ is constant, by the
  vanishing of its derivative or by the open mapping theorem, and integrating
  gives $\tilde g = ug + b$, with $\abs u = 1$ in the second case.
\end{proof}

The condition in (i) is the one in Proposition~\ref{prop:monodromy}(i), where
it makes the sheets of the graph congruence indistinguishable to first order;
on linkages it makes the images rigid translates of one another.

\begin{example}[Elementary multivalued functions]
  \label{ex:elementary-multivalued}
  \begin{enumerate}[label=(\alph*)]
    \item $\log$: $\Sigma = \{0\}$, the germs at a point differ by $2\pi i\Z$,
      and the coherent images are translates
      (Proposition~\ref{prop:coherent-log}).
    \item $\arctan = \frac1{2i}\log\frac{1 + iz}{1 - iz}$: $\Sigma = \{\pm i\}$,
      $f' = 1/(1 + z^2)$ is single-valued, and a loop around $i$ adds $\pi$: the
      coherent images are translates by $\pi\Z\one$, in the real direction.
    \item $z^\alpha = e^{\alpha\log z}$, $\alpha \notin \Z$: the germs at a point are
      $e^{2\pi i\alpha m}g$.  For real $\alpha$ the coherent images are rotations
      of one another about $\calA$; there are $q$ of them if $\alpha = p/q$ in
      lowest terms, and they are dense in the circle of rotations if $\alpha$ is
      irrational.  For $\alpha \notin \R$, $\abs{e^{2\pi i\alpha m}} \neq 1$ for
      $m \neq 0$, and by Proposition~\ref{prop:congruent-images}(iii) the images
      are not congruent.
    \item $\arcsin$: $\Sigma = \{\pm1\}$, a loop around $1$ sends a germ $g$ to
      $\pi - g$ and a loop around $-1$ to $-\pi - g$, and the germs at a point
      are $g + 2\pi\Z$ and $\pi - g + 2\pi\Z$.  The map $z \mapsto -z + \pi\one$
      is the element of $\G$ that turns a linkage through $\pi$ about the line
      parallel to $\calA$ through $\pi/2$, so all coherent images are congruent.
    \item The inverse of $w \mapsto w^3 - 3w$: $\Sigma = \{\pm2\}$, there are
      three germs at each point, and a loop around $2$ exchanges two of them.
      The monodromy is not affine.  For
      $z = (0.5 + 0.5i,\, 1.5 + 0.8i,\, 2.5 + 0.2i,\, 2.2 - 0.9i,\, 0.4 - 1.2i)$,
      no two of the three coherent images are related by a vertexwise affine
      map: the least-squares residual is at least $0.19$.
  \end{enumerate}
\end{example}

\begin{remark}[Two other readings]
  \label{rem:other-readings}
  A branch of $f$ near $z_0$ also defines the linkage of its Taylor
  coefficients at $z_0$, as in \S\ref{sec:hardy} and
  Example~\ref{ex:schwarz-christoffel}(ii).  In that reading the branches of
  $\log$ differ only in the constant term, so a change of branch moves a single
  vertex, while the branches of $z^\alpha$ multiply every coefficient by
  $e^{2\pi i\alpha m}$ and turn the whole chain about $\calA$.  So the translates
  of this section belong to the vertexwise reading.  Multivalued functions
  $\C^n \to \C$ appear too: $\log\ip uz$ changes by $2\pi i$ around the loop of
  rotations $e^{i\vartheta}z$, a heading is a single-valued branch of its
  imaginary part, and Corollary~\ref{cor:heading} says that no heading is
  continuous on all of $Q = \C^n \setminus \{0\}$ (\S\ref{sec:holonomy}).
\end{remark}

\subsection{The Logarithm}
\label{subsec:coherent-log}

\begin{figure}[!t]
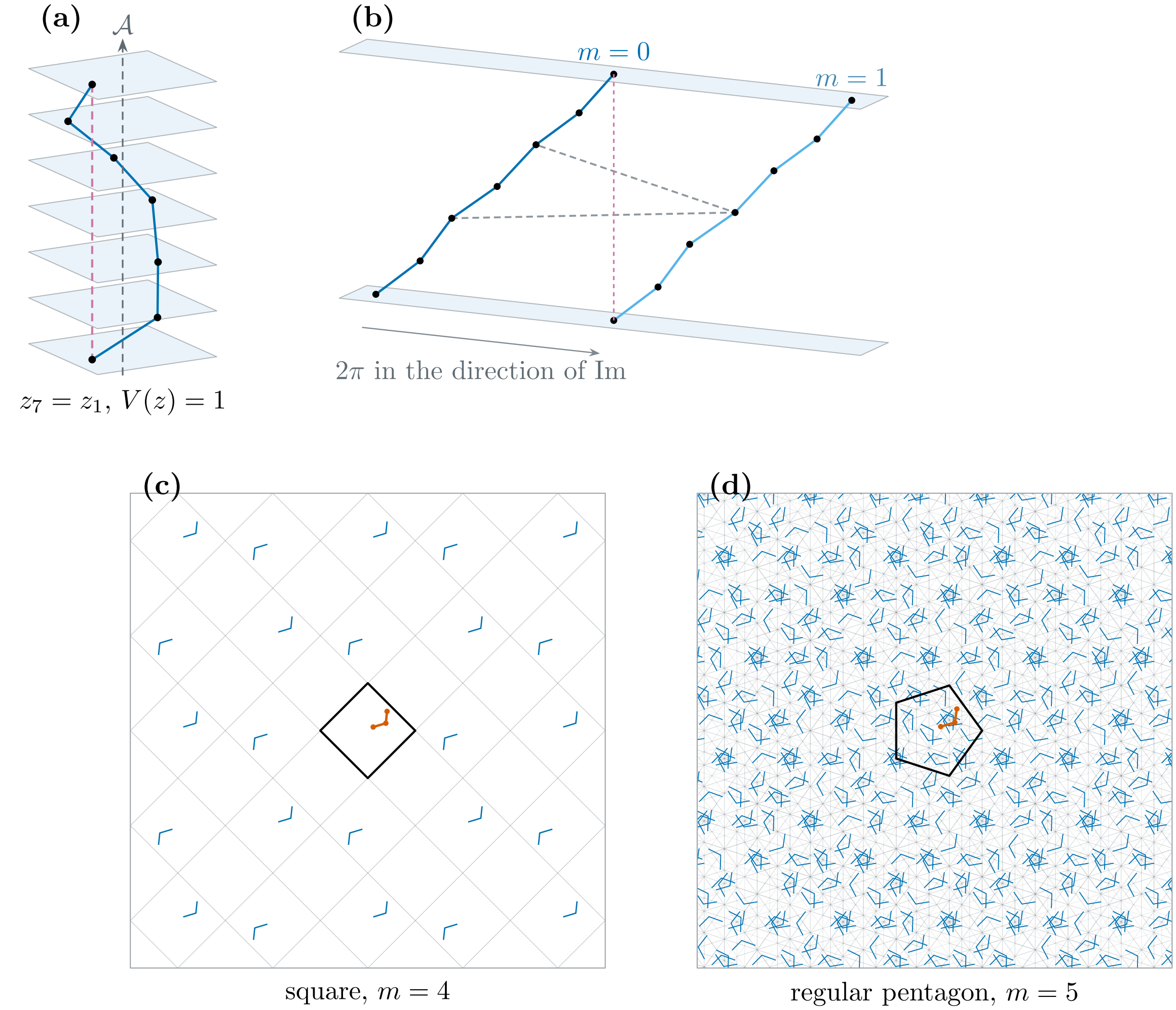

  \centering

  \caption{Multivalued functions on linkages (Section~\ref{sec:multivalued}).
    (a) A closed admissible linkage, $z_7 = z_1$, with vertex winding number
    $V(z) = 1$; dashed: the closing segment.  (b) Its coherent logarithms
    $L(z) + 2\pi im\one$ for $m = 0, 1$ (Proposition~\ref{prop:coherent-log}):
    translates by $2\pi$ in the direction of $\Im$.  Since
    $L(z)_7 - L(z)_1 = 2\pi iV(z)$, the last vertex of the first lies over the
    first vertex of the second (dotted).  Dashed gray: the vertexwise logarithm
    $L(z) + 2\pi i\,\mathbf e_4$, which has a different shape.  (c, d) Seen from
    above, in the window $\abs{\Re w}, \abs{\Im w} \leq 5$: a linkage in the disc
    mapped onto the square and onto the regular pentagon by $f_m$ (vermilion,
    inside the black polygon), and its coherent images under the continued map
    (blue), with the images of the polygon (gray)
    (Theorems~\ref{thm:corner-monodromy} and~\ref{thm:crystallographic}).
    For the square the monodromy group is the wallpaper group $p2$, and the
    images are locally finite.  For the pentagon, drawn for words of length at
    most $5$ in the corner rotations, they are dense.}
  \label{fig:multivalued}
\end{figure}

Let
$\mathcal U = \{z \in \C^n : z_k \neq 0,\ z_{k+1}/z_k \notin \R_{<0}\}$ be the
$\log$-admissible linkages, let
$\Omega = \{w \in \C^n : \abs{\Im(w_{k+1} - w_k)} < \pi\}$, and for $z \in \mathcal U$
let
\[
  L(z)_k \;=\; \Log z_1 + \sum_{j=1}^{k-1}\Log\frac{z_{j+1}}{z_j},
\]
with $\Log$ the principal logarithm.  The exponential acts vertex by vertex.
Figure~\ref{fig:multivalued}(a,b) shows a closed linkage and its coherent
logarithms.

\begin{proposition}[The coherent logarithm]
  \label{prop:coherent-log}
  \begin{enumerate}[label=(\roman*)]
    \item The coherent images of $z \in \mathcal U$ under $\log$ are
      $L(z) + 2\pi im\one$, $m \in \Z$: translates of one another by $2\pi m$ in
      the direction of $\Im$.  The vertexwise images are the $L(z) + 2\pi im$,
      $m \in \Z^n$; two of them are translates of one another exactly when
      their $m$'s differ by an element of $\Z\one$.  So the vertexwise images
      fall into $\Z^{n-1}$ classes of translates, and the coherent images are
      the class in which every segment has $\abs{\Im\delta_k} < \pi$.
    \item $\exp : \Omega \to \mathcal U$ is a holomorphic covering map with deck
      group $\{w \mapsto w + 2\pi im\one : m \in \Z\}$.  Since $\Omega$ is convex,
      it is the universal cover of $\mathcal U$, and $\pi_1(\mathcal U) \cong \Z$,
      generated by one turn of the linkage about the axis,
      $t \mapsto e^{2\pi it}z$.  The coherent images of $z$ are its preimages in
      $\Omega$, and continuing them around a loop of linkages in the class
      $j \in \Z$ adds $2\pi ij\one$.  Since $\exp(w + \kappa\one) = e^\kappa\exp(w)$,
      turning a linkage through $\vartheta$ about $\calA$ translates its
      logarithm by $i\vartheta\one$, and dilating it by $r > 0$ translates its
      logarithm by $(\log r)\one$.
    \item The shape of the coherent logarithm is single-valued:
      \[
        L(z)_{k+1} - L(z)_k \;=\; \log\frac{\abs{z_{k+1}}}{\abs{z_k}} + i\Arg\frac{z_{k+1}}{z_k},
      \]
      the logarithm of the ratio of the distances to the axis, and the angle that
      the segment $[z_k, z_{k+1}]$ of the shadow subtends at $0$.  If $z$ is an
      admissible closed linkage, $z_n = z_1$, then
      $L(z)_n - L(z)_1 = 2\pi iV(z)$, with $V$ the vertex winding number of
      Definition~\ref{def:vertex-winding}: the logarithm opens the linkage, and
      its ends differ by $2\pi V(z)$ in the direction of $\Im$.
    \item For $c \neq 0$ and $\mu \notin \R_{\leq0}$, the spiral $c\,\mathbf h_\mu$
      lies in $\mathcal U$, and $L(c\,\mathbf h_\mu)_k = \Log c + (k - 1)\Log\mu$:
      its logarithm is a straight linkage, all vertices on one line of $\R^3$.
      Conversely, $\exp$ maps the straight linkage with vertices
      $w_1 + (k - 1)s$ to the spiral $e^{w_1}\mathbf h_{e^s}$, and the straight
      linkage lies in $\Omega$ exactly when $\abs{\Im s} < \pi$.
    \item If $z \in \mathcal U$ and $\abs{\Arg(z_{k+1}/z_k) + \vartheta} < \pi$ for
      all $k$, then $U_\vartheta z \in \mathcal U$ and
      $L(U_\vartheta z)_k = L(z)_k + i(k - 1)\vartheta$: within this range the twist
      becomes a horizontal shear.  When $\Arg(z_{k+1}/z_k) + \vartheta$ crosses
      $\pm\pi$, the linkage $U_\vartheta z$ crosses a wall of $\mathcal U$, and from
      the vertex $k + 1$ on the coherent logarithm jumps by $\mp2\pi i$.
  \end{enumerate}
\end{proposition}
\begin{proof}
  (i) Let $r = z_{k+1}/z_k \notin \R_{\leq0}$.  If
  $1 + t(r - 1) \in \R_{\leq0}$ for some $t \in (0, 1]$, then $r$ is real and
  $r \leq 1 - 1/t \leq 0$; so the segment from $1$ to $r$ misses $\R_{\leq0}$,
  and $t \mapsto \Log(1 + t(r - 1))$ is a continuous logarithm of
  $(z_k + t(z_{k+1} - z_k))/z_k$.  Continuing a logarithm $\ell$ of $z_k$
  along $[z_k, z_{k+1}]$ therefore ends at $\ell + \Log r$, and continuing
  $\Log z_1 + 2\pi im$ along the shadow gives $L(z) + 2\pi im\one$.  Since
  $e^{L(z)_k} = z_k$, the vertexwise images are the $L(z) + 2\pi im$,
  $m \in \Z^n$.  Their segments are $\Log(z_{k+1}/z_k) + 2\pi i(m_{k+1} - m_k)$,
  so two of them are translates exactly when the differences $m_{k+1} - m_k$
  agree, and $\abs{\Im\delta_k} < \pi$ for all $k$ exactly when they vanish.
  (ii) If $w \in \Omega$, then $e^{w_{k+1}}/e^{w_k} = e^{w_{k+1} - w_k}$ is not in
  $\R_{\leq0}$, so $\exp(\Omega) \subset \mathcal U$, and $\exp(L(z)) = z$ gives
  equality.  The preimage $\exp^{-1}(\mathcal U)$ is the disjoint union of the
  open sets $\Omega + 2\pi im$, one for each value of
  $(m_{k+1} - m_k)_k \in \Z^{n-1}$, and the vertexwise exponential is a covering
  of $(\C^*)^n$; so its restriction to the open and closed subset $\Omega$ of
  $\exp^{-1}(\mathcal U)$ is a covering of $\mathcal U$.  By (i) its fibres are
  the sets $L(z) + 2\pi i\Z\one$, on which the translations by $2\pi i\Z\one$
  act simply transitively.  The path $t \mapsto L(z) + 2\pi it\one$ in $\Omega$
  lifts $t \mapsto e^{2\pi it}z$ and joins $L(z)$ to $L(z) + 2\pi i\one$, so this
  loop generates $\pi_1(\mathcal U)$.  Coherent images continue along paths in
  $\mathcal U$ (Proposition~\ref{prop:coherent}(iii)) as continuous lifts
  through $\exp$, and lifts are unique.
  (iii) The first statement is the formula for $L$.  If $z_n = z_1$, then
  $L(z)_n - L(z)_1 = \sum_{k=1}^{n-1}\Log(z_{k+1}/z_k)$, whose real part is
  $\log(\abs{z_n}/\abs{z_1}) = 0$ and whose imaginary part is $2\pi V(z)$.
  (iv) The segments of $c\,\mathbf h_\mu$ have ratio $\mu$, and the vertices
  $[w_1 + (k - 1)s, k]$ lie on the line through $[w_1, 1]$ in the direction
  $(\Re s, \Im s, 1)$.  The rest is (ii).
  (v) $(U_\vartheta z)_{k+1}/(U_\vartheta z)_k = e^{i\vartheta}z_{k+1}/z_k$, whose
  principal logarithm is $\Log(z_{k+1}/z_k) + i\vartheta$ as long as the argument
  stays in $(-\pi, \pi)$ and changes by $\mp2\pi i$ when it crosses $\pm\pi$; and
  $(U_\vartheta z)_1 = z_1$.
\end{proof}

So the countably many logarithms of a linkage form a single orbit of a
translation group, and that group is the deck group of the rotation of the
linkage about its axis: this is the precise form of the statement that the
images of $\log$ are translates.  The exponential runs the other way and is
single-valued.  It curls straight linkages into spirals, and $\Omega$ is the
largest region on which it can be undone coherently.

\subsection{Schwarz--Christoffel Maps Beyond the Disc}
\label{subsec:sc-monodromy}

Let $w_1, \ldots, w_N$ be distinct points of the unit circle in counterclockwise
order, let $\beta_1, \ldots, \beta_N \in (-1, 1) \setminus \{0\}$ with
$\sum_k\beta_k = 2$, and let
\[
  f(\zeta) \;=\; \int_0^\zeta C\prod_{k=1}^N\Bigl(1 - \frac t{w_k}\Bigr)^{-\beta_k}dt
\]
in the disc, with principal powers, as in \S\ref{sec:polygons}.  When $f$ is
univalent it maps the disc onto a polygon with corners $c_k = f(w_k)$ and
interior angles $\alpha_k\pi$, $\alpha_k = 1 - \beta_k$.  Its derivative
continues along every path in $\C \setminus \{w_1, \ldots, w_N\}$, and so does
$f$: it is an analytic function with $\Sigma = \{w_1, \ldots, w_N\}$.  For
$0 < r < 1$ smaller than half the distance between any two prevertices, let
$\gamma_k$ be the loop that runs from $0$ along the radius to $(1 - r)w_k$, once
counterclockwise around the circle $\abs{\zeta - w_k} = r$, and back.

\begin{theorem}[Corner monodromy]
  \label{thm:corner-monodromy}
  \begin{enumerate}[label=(\roman*)]
    \item Continuing the germ $f$ at $0$ along $\gamma_k$ gives $R_k \circ f$, where
      \[
        R_k(w) \;=\; c_k + e^{-2\pi i\beta_k}(w - c_k)
      \]
      is the rotation about the corner $c_k$ through $2\pi\alpha_k$, twice the
      interior angle: the product of the reflections in the two sides that meet
      at $c_k$.
    \item Let $H$ be the group generated by $R_1, \ldots, R_N$.  The germs of $f$
      at $0$ are the $R \circ f$, $R \in H$.  Continuation along
      $\gamma_{k_1}\gamma_{k_2}\cdots\gamma_{k_j}$, traversed from left to right,
      gives $R_{k_1} \circ R_{k_2} \circ \cdots \circ R_{k_j} \circ f$, and
      $R_1 \circ R_2 \circ \cdots \circ R_N = \mathrm{id}$.
    \item The coherent images of an $f$-admissible linkage $z$ are the
      $R \circ f_g(z)$, $R \in H$, for any one of them $f_g(z)$, with $R$ applied
      vertex by vertex.  They are all $\G$-congruent.
  \end{enumerate}
\end{theorem}
\begin{proof}
  (i) On the disc $D = D(w_k, 2r)$, which contains no other prevertex, the
  product of the other factors continues to a holomorphic function without
  zeros, so $f'(\zeta) = (\zeta - w_k)^{-\beta_k}h(\zeta)$ on $D \cap \mathbb D$ for a
  branch of the power and some $h$ holomorphic on $D$.  Expanding
  $h = \sum_jh_j(\zeta - w_k)^j$, the function
  $\Phi(\zeta) = (\zeta - w_k)^{1-\beta_k}\varphi(\zeta)$, with
  $\varphi = \sum_jh_j(\zeta - w_k)^j/(j + 1 - \beta_k)$ holomorphic on $D$, satisfies
  $\Phi' = f'$ on $D \cap \mathbb D$ and $\Phi \to 0$ at $w_k$, because
  $1 - \beta_k > 0$.  Hence $f = c_k + \Phi$ on $D \cap \mathbb D$, with
  $c_k = \lim_{\zeta \to w_k}f(\zeta)$ the corner.  Once around $w_k$
  counterclockwise, $(\zeta - w_k)^{1-\beta_k}$ is multiplied by
  $e^{2\pi i(1-\beta_k)} = e^{-2\pi i\beta_k}$ and $\varphi$ is unchanged, so the germ
  that comes back to $(1 - r)w_k$ is $c_k + e^{-2\pi i\beta_k}(f - c_k)$, which is
  holomorphic on $\mathbb D$ and is carried back to $0$ unchanged.  Two
  reflections in lines that meet at $c_k$ at the angle $\alpha_k\pi$ compose to a
  rotation about $c_k$ through $\pm2\pi\alpha_k$; this is how the Schwarz
  reflection principle produces the Schwarz--Christoffel formula
  \cite{Neh52}.
  (ii) $\pi_1(\C \setminus \{w_1, \ldots, w_N\}, 0)$ is free on
  $\gamma_1, \ldots, \gamma_N$, so every germ at $0$ comes from a word in the
  $\gamma_k$.  If continuation along $\gamma$ gives $R \circ f$ and along $\gamma'$
  gives $R' \circ f$, then continuation of $R \circ f$ along $\gamma'$ gives
  $R \circ R' \circ f$, since continuation commutes with $R$; this gives the
  order of composition.  The loop $\gamma_1\gamma_2\cdots\gamma_N$ is homotopic to a
  loop that runs out along a radius between $w_N$ and $w_1$ to the circle
  $\abs\zeta = \rho > 1$, once counterclockwise around it, and back.  On
  $\abs\zeta > 1$,
  $(1 - \zeta/w_j)^{-\beta_j} = (-\zeta/w_j)^{-\beta_j}(1 - w_j/\zeta)^{-\beta_j}$, where
  the second factor is single-valued and the product of the first factors is a
  constant times $\zeta^{-\sum_j\beta_j} = \zeta^{-2}$.  So every continuation of $f'$
  to $\abs\zeta > 1$ is single-valued there, of the form
  $\sum_{j\geq2}a_j\zeta^{-j}$, without a term in $\zeta^{-1}$.  Its integral around
  the circle vanishes, the germs of $f$ return to themselves, and
  $R_1 \circ \cdots \circ R_N = \mathrm{id}$.
  (iii) Fix a path from $0$ to $z_1$ in $\C \setminus \Sigma$, and let $g$ be the
  continuation of $f$ along it.  Every germ at $z_1$ is the continuation along
  this path of a germ at $0$, hence of the form $R \circ g$, and
  $f_{R\circ g}(z) = R(f_g(z))$ because continuation commutes with $R$.  Every
  $R \in H$ has the form $w \mapsto e^{i\vartheta}w + b$, since each $R_k$ does.
\end{proof}

For the regular $m$-gon $f_m$ of Example~\ref{ex:regular-polygons}, the corners
are the $m$-th roots of unity, and every $R_k$ is a rotation through
$2\pi(1 - 2/m)$; write $\omega = e^{-4\pi i/m}$ and
$\zeta_m = e^{2\pi i/m}$.  The coherent images of a linkage in the disc are the
images of $f_m(z)$ under $H_m$, and Figure~\ref{fig:multivalued}(c,d) shows
them, seen from above, for the square and the pentagon.

\begin{theorem}[Crystallographic restriction]
  \label{thm:crystallographic}
  Let $m \geq 3$.  Every element of $H_m$ has the form $w \mapsto \omega^jw + b$
  with $b \in \Z[\zeta_m]$, and the translations in $H_m$ form a group
  $T_m \subset \C$ with
  \[
    (1 - \omega)(1 - \zeta_m)\,\Z[\zeta_m] \;\subset\; T_m \;\subset\; \Z[\zeta_m].
  \]
  \begin{enumerate}[label=(\roman*)]
    \item For $m = 3, 4, 6$, $H_m$ is a discrete group of isometries, the
      wallpaper group $p3$, $p2$, $p3$ respectively, and the coherent images of
      an $f_m$-admissible linkage are locally finite: only finitely many have a
      vertex in a given bounded set.
    \item For every other $m$, $T_m$ is dense in $\C$.  If $w$ is a coherent image
      of an $f_m$-admissible linkage, the closure of its coherent images is the
      union of the families $\{\omega^jw + \kappa\one : \kappa \in \C\}$ over the
      powers $\omega^j$: finitely many rotations, each filled densely by
      translates.
  \end{enumerate}
\end{theorem}
\begin{proof}
  Here $c_k = \zeta_m^{k-1}$ and $R_k(w) = \omega w + (1 - \omega)c_k$.  Since
  $\omega = \zeta_m^{-2}$ is a unit of the ring $\Z[\zeta_m]$, which contains every
  $c_k$, the maps $w \mapsto \omega^jw + b$ with $b \in \Z[\zeta_m]$ form a group,
  and it contains $H_m$.  So $T_m \subset \Z[\zeta_m]$.  Conversely,
  $R_j \circ R_k^{-1}$ is the translation by $(1 - \omega)(c_j - c_k)$.  The
  differences $\zeta_m^j - 1$ span the ideal $(\zeta_m - 1)\Z[\zeta_m]$ over $\Z$,
  because $(\zeta_m - 1)\zeta_m^i = (\zeta_m^{i+1} - 1) - (\zeta_m^i - 1)$.  This gives
  the lower bound.  The cyclotomic polynomial is irreducible, so $\Z[\zeta_m]$ is
  free abelian of rank $\varphi(m)$, Euler's function \cite{Was97}.  Since
  $\omega \neq 1$ and $\zeta_m \neq 1$, multiplication by $(1 - \omega)(1 - \zeta_m)$
  is injective, and both bounds have rank $\varphi(m)$.
  (i) For $m = 3, 4, 6$, $\varphi(m) = 2$, and $\Z[\zeta_m]$ is the lattice $\Z[i]$ or
  $\Z[e^{2\pi i/3}]$.  So $H_m$ is discrete, with a translation lattice of rank
  $2$ and rotation parts the powers of $\omega$, of order $3$, $2$, $3$.  A
  discrete group of orientation-preserving isometries with a lattice of
  translations and cyclic rotation parts of order $q$ is the wallpaper group
  $pq$.  Discrete groups of isometries act properly discontinuously, which
  gives local finiteness.
  (ii) For the other $m \geq 3$, $\varphi(m) \geq 4$, and a free abelian subgroup
  of $\R^2$ of rank greater than $2$ is not discrete, so $T_m$ is not discrete.
  Its closure $\bar T_m$ is a closed subgroup of $\R^2$, the sum of a linear
  subspace $V$, its identity component, and a discrete group, and $V \neq 0$.
  Conjugation by $R_1$ sends the translation by $b$ to the translation by
  $\omega b$, so $\omega\bar T_m = \bar T_m$ and $\omega V = V$.  Now $\omega$ is real only
  when $m$ divides $4$, so here $\omega \notin \R$; a real line through $0$ cannot
  be invariant under multiplication by $\omega$, so $V = \C$.  The elements of
  $H_m$ with rotation part $\omega^j$ form a coset of $T_m$, nonempty because it
  contains $R_1^j$, and by Theorem~\ref{thm:corner-monodromy}(iii) the coherent
  images with rotation part $\omega^j$ are the $\omega^jw + b\one$, with $b$ running
  through a dense coset.
\end{proof}

For $m = 5$, for instance, $\epsilon = \zeta_5 + \zeta_5^4 = (\sqrt5 - 1)/2$ lies in
$\Z[\zeta_5]$, so the translations by $(1 - \omega)(1 - \zeta_5)\epsilon^j$ belong to
$H_5$ and tend to $0$.  The square is discrete but its group is only $p2$,
not $p4$: the corner rotations are half-turns.

\begin{remark}[Arbitrary polygons]
  \label{rem:arbitrary-polygons}
  For a general polygon, discreteness of $H$ forces every corner rotation to
  have order $2$, $3$, $4$ or $6$, that is, every interior angle to be a
  multiple of $\pi/4$ or of $\pi/6$.  Indeed, rotations about two distinct
  corners do not commute, so their commutator is a nonzero translation, and the
  translations of $H$ form a discrete group $T \neq 0$ that is mapped to itself
  by every rotation part.  If $T$ has rank one, every rotation part is $\pm1$.
  If $T$ has rank two, every rotation part preserves the lattice $T$, so
  $2\cos(2\pi\alpha_k) \in \Z$, which leaves the orders $1, 2, 3, 4, 6$.  The
  interior angles of the pentagon of Example~\ref{ex:schwarz-christoffel} are
  $(0.2, 0.6, 1.3, 0.4, 0.5)\pi$, so $R_1$ has order $5$ and $H$ is not discrete:
  it has elements $R \neq \mathrm{id}$ arbitrarily close to the identity.  An
  orientation-preserving isometry that fixes two points is the identity, so
  the coherent images of any linkage whose images have two distinct vertices
  accumulate.
\end{remark}

All of this is classical complex analysis.  The linkage contributes the
choice of path, its own shadow, and with it the reading: the logarithms of a
linkage are the deck translates of its rotations about the axis, and the
continuations of a Schwarz--Christoffel map past the circle turn the linkage
rigidly about the corners of the polygon, in a pattern that is crystalline
exactly for the triangle, the square and the hexagon.

\section{M\"obius Maps and the Set of Spirals}
\label{sec:spiral-set}

A map $\varphi$ of the ratio plane acts on the spirals
$\mathbf h_\mu = (\mu^{k-1})_{k=1}^n$ of $\C^n$ by $\mathbf h_\mu \mapsto \mathbf h_{\varphi(\mu)}$.
This section asks two questions about such actions.  Which of them come from
maps of all linkages?  Which respect the geometry that the spirals inherit from
linkage space?  For linear maps of linkage space the answer is exact.  They act
on ratios by Möbius transformations, which are conformal, and every Möbius
transformation arises, built from the twist, the reversal of the chain and the
binomial transform (\S\ref{subsec:spiral-linear}).  Holomorphic maps of linkage
space induce holomorphic maps of ratios.  The vertexwise maps that keep spirals
spirals also induce non-conformal ones, so it is linearity, or holomorphy, that
forces conformality, not the preservation of spirals.  With the Fubini--Study
metric of \S\ref{sec:cpn}, the set of spirals is a round sphere for $n = 2$
and, in $\ell^2$, the hyperbolic disc of Proposition~\ref{prop:spiral-disc}.  In
between its curvature is not constant: it is hyperbolic near the spirals that
collapse or grow fastest and positively curved along the helices.  For
$3 \leq n \leq 12$ its isometries are then only the twist, the reversal and complex
conjugation, and the same holds for every $n$ for which the curvature exceeds $-4$
away from $0$ and $\infty$, which we checked numerically up to $n = 40$
(\S\ref{subsec:spiral-metric}).  For every $n \geq 3$, the disc automorphisms that move
$0$ only slightly are not isometries.  So the Möbius symmetry of the disc of
spirals belongs to infinite linkages.  The rational normal curve and its symmetry
group \cite{Har92}, the binomial transform \cite{GKP94} and the curvature of
holomorphic curves \cite{GH78} are classical.  What is new is the linkage
reading, and the curvature of the set of spirals, a routine computation for
which we know no reference.

Write $\hat\C = \C \cup \{\infty\}$ and $\mathbf h_\infty = e_n$, the limit of
$\mu^{1-n}\mathbf h_\mu$ as $\mu \to \infty$.  The \emph{set of spirals} is
\[
  \mathcal S_n \;=\; \{[\mathbf h_\mu] : \mu \in \hat\C\} \;\subset\; \CP^{n-1},
\]
the spirals up to rotation about the axis and scaling.  The map
$\mu \mapsto [\mathbf h_\mu]$ is the rational normal curve of degree $n - 1$, a
holomorphic embedding of the Riemann sphere \cite{Har92}.  Any $n$ spirals with
distinct ratios are linearly independent, by the Vandermonde determinant.  For
$n = 2$, $\mathcal S_2 = \CP^1$.

\subsection{Linear Maps That Preserve Spirals}
\label{subsec:spiral-linear}

For an invertible matrix $A = \bigl(\begin{smallmatrix} a & b \\ c & d\end{smallmatrix}\bigr)$
write $\varphi_A(\mu) = (a\mu + b)/(c\mu + d)$, and let $M_A$ be the $n \times n$
matrix whose entry $(k, j)$ is the coefficient of $\mu^{j-1}$ in
$(a\mu + b)^{k-1}(c\mu + d)^{n-k}$.

\begin{proposition}[Möbius maps act on linkages]
  \label{prop:moebius-linear}
  \begin{enumerate}[label=(\roman*)]
    \item $M_A\mathbf h_\mu = (c\mu + d)^{n-1}\,\mathbf h_{\varphi_A(\mu)}$ for every $\mu \in \C$ with
      $c\mu + d \neq 0$, and $[M_A]$ maps $\mathcal S_n$ onto itself, inducing $\varphi_A$
      on ratios, including at $\mu = -d/c$ and $\mu = \infty$.
    \item $M_{AB} = M_AM_B$ and $M_{\lambda A} = \lambda^{n-1}M_A$.  So the Möbius group acts
      on $\CP^{n-1}$, preserving $\mathcal S_n$.
    \item The generators act as follows.  For $\varphi(\mu) = c\mu$, $M_A = \diag(c^{k-1})$;
      for $c = e^{i\vartheta}$ this is the twist $U_\vartheta$ of \S\ref{subsec:twisting}.  For
      $\varphi(\mu) = 1/\mu$, $M_A$ is the reversal $(Rz)_k = z_{n+1-k}$, which turns the
      chain upside down.  For $\varphi(\mu) = \mu + b$, $M_A$ is the \emph{binomial
      transform}
      \[
        (B_bz)_k \;=\; \sum_{j=1}^k\binom{k-1}{j-1}b^{k-j}z_j,
        \qquad B_bB_{b'} = B_{b+b'},
      \]
      and on generating functions
      $F_{B_bz}(\zeta) = (1 - b\zeta)^{-1}F_z\bigl(\zeta/(1 - b\zeta)\bigr)$ modulo $\zeta^n$.  Every
      Möbius transformation is a composition of these.
  \end{enumerate}
\end{proposition}
\begin{proof}
  (i) $(a\mu + b)^{k-1}(c\mu + d)^{n-k} = (c\mu + d)^{n-1}\varphi_A(\mu)^{k-1}$.  At
  $\mu = -d/c$ only the last entry survives, so $M_A\mathbf h_\mu$ is a multiple of
  $e_n = \mathbf h_\infty$.  The last column of $M_A$ is $(a^{k-1}c^{n-k})_k$, a multiple of
  $\mathbf h_{a/c}$ if $c \neq 0$ and of $e_n$ if $c = 0$; that is,
  $M_A\mathbf h_\infty \in \C^*\mathbf h_{\varphi_A(\infty)}$.
  (ii) Applying (i) twice,
  $M_AM_B\mathbf h_\mu = \bigl((c_Aa_B + d_Ac_B)\mu + c_Ab_B + d_Ad_B\bigr)^{n-1}\mathbf h_{\varphi_A(\varphi_B(\mu))}
  = M_{AB}\mathbf h_\mu$, and the spirals span $\C^n$.  The second identity is clear.
  (iii) The three matrices come from
  $\bigl(\begin{smallmatrix} c & 0 \\ 0 & 1\end{smallmatrix}\bigr)$,
  $\bigl(\begin{smallmatrix} 0 & 1 \\ 1 & 0\end{smallmatrix}\bigr)$ and
  $\bigl(\begin{smallmatrix} 1 & b \\ 0 & 1\end{smallmatrix}\bigr)$.  For the binomial transform,
  $(\mu + b)^{k-1} = \sum_j\binom{k-1}{j-1}b^{k-j}\mu^{j-1}$, and
  $(1 - b\zeta)^{-1}\bigl(1 - \mu\zeta/(1 - b\zeta)\bigr)^{-1} = \bigl(1 - (\mu + b)\zeta\bigr)^{-1}$, which is
  the formula for $F$ on spirals.  Since $B_b$ is lower triangular, the first $n$
  coefficients of $F_{B_bz}$ depend only on $z_1, \ldots, z_n$, and both sides are
  linear in $z$.  Finally,
  $\varphi_A(\mu) = a/c - (ad - bc)/\bigl(c(c\mu + d)\bigr)$ for $c \neq 0$.
\end{proof}

The twist and the reversal have the form of Theorem~\ref{thm:isometries}(ii):
each vertex turns about the axis within its own plane, and the planes are
permuted.  The binomial transform does not.  For $b \neq 0$ it is not unitary,
since $\norm{B_be_1} > 1$, and $(B_bz)_k$ depends on all of $z_1, \ldots, z_k$.  Yet it
carries every spiral to a spiral, shifting the ratio by $b$.  It is the finite form of the operator $F \mapsto \psi'^{1/2}\,F \circ \psi$ of
Remark~\ref{rem:mobius}, for $\psi(\zeta) = \zeta/(1 - b\zeta)$.  By the Schwarz lemma this
$\psi$ does not map the disc into itself, since $\psi(0) = 0$ and $\psi'(0) = 1$.

\begin{theorem}[Linear maps that preserve spirals]
  \label{thm:spiral-linear}
  Let $n \geq 2$ and $T \in GL_n(\C)$, and suppose that $[T]$ maps $\mathcal S_n$ into
  itself.  Then $T = \lambda M_A$ for some $\lambda \in \C^*$ and some $A$, and the map that
  $T$ induces on ratios is the Möbius transformation $\varphi_A$; $\varphi_A$ is unique,
  and $\lambda M_A$ is determined by $T$ up to the scaling in
  Proposition~\ref{prop:moebius-linear}(ii).  An invertible antilinear map
  $z \mapsto T\bar z$ that preserves $\mathcal S_n$ induces $\mu \mapsto \varphi_A(\bar\mu)$.
  Consequently, a map of ratios is induced by a linear map of linkage space if
  and only if it is a Möbius transformation, and by an antilinear map if and
  only if it is an anti-Möbius transformation.
\end{theorem}
\begin{proof}
  $[T]$ is a biholomorphism of $\CP^{n-1}$, and $\mu \mapsto [\mathbf h_\mu]$ is a holomorphic
  embedding of $\hat\C$.  So $\varphi = \nu^{-1} \circ [T] \circ \nu$, with $\nu(\mu) = [\mathbf h_\mu]$, is
  an injective holomorphic map of $\hat\C$ to itself.  A nonconstant holomorphic
  map of the Riemann sphere to itself is surjective, and an injective one has
  degree one, so $\varphi$ is a Möbius transformation $\varphi_A$.  Then
  $S = M_A^{-1}T$ satisfies $S\mathbf h_\mu = c(\mu)\mathbf h_\mu$ for every $\mu$.  Take $n$ distinct
  ratios $\mu_1, \ldots, \mu_n$ and one more, $\mu_0$.  Then
  $\mathbf h_{\mu_0} = \sum_i\alpha_i\mathbf h_{\mu_i}$ with every $\alpha_i \neq 0$, since any $n$
  spirals with distinct ratios are independent.  Applying $S$ gives
  $c(\mu_0)\alpha_i = c(\mu_i)\alpha_i$, so $c$ is constant, and $S$ is a scalar.  For an
  antilinear map, $T\overline{\mathbf h_\mu} = T\mathbf h_{\bar\mu}$, and the same argument applies
  to $\mu \mapsto [T\mathbf h_{\bar\mu}]$.  The converse is
  Proposition~\ref{prop:moebius-linear}, composed with complex conjugation of
  linkages for the anti-Möbius case.
\end{proof}

\begin{proposition}[Nonlinear maps that preserve spirals]
  \label{prop:spiral-extensions}
  \begin{enumerate}[label=(\roman*)]
    \item Let $D \subset \C$ be open, and let $F$ be holomorphic on a neighbourhood
      of $\{\mathbf h_\mu : \mu \in D\}$ in $\C^n$, such that $F(\mathbf h_\mu)$ is a nonzero
      multiple of $\mathbf h_{\varphi(\mu)}$ with $\varphi(\mu) \neq \infty$.  Then $\varphi$ is
      holomorphic on $D$.  Conversely, every holomorphic $\varphi : D \to \C$ is induced
      by the holomorphic map
      \[
        F(z) \;=\; z_1\mathbf h_{\varphi(z_2/z_1)}, \qquad z_1 \neq 0,\ z_2/z_1 \in D,
      \]
      which satisfies $F(c\,\mathbf h_\mu) = c\,\mathbf h_{\varphi(\mu)}$.
    \item Let $n \geq 3$, and let $f : \C^* \to \C^*$ be continuous, acting on linkages
      vertex by vertex.  Then $f$ maps every spiral $c\,\mathbf h_\mu$ ($c, \mu \neq 0$) to
      a spiral if and only if
      \[
        f(z) \;=\; C\,z^p\abs z^{2\beta}, \qquad C \in \C^*,\ p \in \Z,\ \beta \in \C,
      \]
      where $\abs z^{2\beta} = e^{2\beta\log\abs z}$.  It then induces
      $\varphi(\mu) = \mu^p\abs\mu^{2\beta}$, which is conformal (holomorphic) if and only if
      $\beta = 0$, and anticonformal (antiholomorphic) if and only if $\beta = -p$, when
      $f(z) = C\bar z^{-p}$ and $\varphi(\mu) = \bar\mu^{-p}$; complex conjugation and $1/\bar z$ are
      examples.
      In logarithmic coordinates $w = \log z$ these maps are the real-affine
      maps $w \mapsto \log C + (p + \beta)w + \beta\bar w$, and spirals correspond to straight
      linkages as in Proposition~\ref{prop:coherent-log}(iv).
  \end{enumerate}
\end{proposition}
\begin{proof}
  (i) $\varphi(\mu) = F(\mathbf h_\mu)_2/F(\mathbf h_\mu)_1$ is holomorphic, because $\mu \mapsto \mathbf h_\mu$ is
  holomorphic and $F(\mathbf h_\mu)_1 \neq 0$.  The converse is immediate.
  (ii) For $n \geq 3$, $f(c\,\mathbf h_\mu)$ is a spiral for all $c, \mu$ exactly when
  $f(z)f(z\mu^2) = f(z\mu)^2$ for all $z, \mu \in \C^*$.  Lift $f$ through the exponential:
  there is a continuous $\Phi : \C \to \C$ with $e^{\Phi(w)} = f(e^w)$.  Then
  $\Phi(w) + \Phi(w + 2s) - 2\Phi(w + s)$ lies in $2\pi i\Z$, depends continuously on
  $(w, s) \in \C^2$ and vanishes at $s = 0$, so it vanishes identically.  Thus $\Phi$
  satisfies Jensen's equation $\Phi(\frac{u+v}2) = \frac12(\Phi(u) + \Phi(v))$, and being
  continuous it is real-affine: $\Phi(w) = \alpha w + \beta\bar w + \gamma$.  Since
  $f(e^{w + 2\pi i}) = f(e^w)$, the constant $\Phi(w + 2\pi i) - \Phi(w) = 2\pi i(\alpha - \beta)$ lies in
  $2\pi i\Z$; so $\alpha = p + \beta$ with $p \in \Z$.  Then
  $f(z) = e^\gamma z^pe^{\beta(\log z + \overline{\log z})} = e^\gamma z^p\abs z^{2\beta}$.  Conversely,
  $f(c\mu^{k-1}) = f(c)\,(\mu^p\abs\mu^{2\beta})^{k-1}$.  Finally, $\mu^p\abs\mu^{2\beta}$ is holomorphic
  on $\C^*$ only if $\abs\mu^{2\beta}$ is, that is, only if $\beta = 0$.  In the coordinate
  $w = \log\mu$ the map is $w \mapsto (p + \beta)w + \beta\bar w$, which is antiholomorphic iff
  $p + \beta = 0$, and then $\mu^p\abs\mu^{-2p} = \bar\mu^{-p}$.
\end{proof}

Among the vertexwise maps, the conformal ones that keep spirals spirals are
only the $Cz^p$, and the anticonformal ones only the $C\bar z^q$.  A conformal map such as $e^z$ or $z + z^2$ sends spirals to
linkages that are not spirals, while the non-conformal map $z\abs z^{2i}$ keeps
them.  Linearity of the action on linkages forces the induced map of ratios to
be Möbius, and holomorphy forces it to be holomorphic.  Preserving the set of
spirals alone forces neither.

\subsection{The Geometry of the Set of Spirals}
\label{subsec:spiral-metric}

The Fubini--Study metric of \S\ref{sec:cpn} restricts to the holomorphic curve
$\mu \mapsto \mathbf h_\mu$ as
\[
  \partial_\mu\partial_{\bar\mu}\log\norm{\mathbf h_\mu}^2\,\abs{d\mu}^2,
\]
as in the proof of Proposition~\ref{prop:spiral-disc}.  With $t = \abs\mu^2$ and
$S_n(t) = \sum_{k=0}^{n-1}t^k = \norm{\mathbf h_\mu}^2$ this is
\[
  g_n(t)\,\abs{d\mu}^2, \qquad g_n \;=\; \Bigl(\frac{tS_n'}{S_n}\Bigr)',
  \qquad
  K_n \;=\; -\frac2{g_n}\bigl(t\,(\log g_n)'\bigr)',
\]
where $K_n$ is the Gaussian curvature and the prime is $d/dt$.  We used that
$\partial_\mu\partial_{\bar\mu}u(\abs\mu^2) = (tu')'$.  The Fubini--Study distance between
$[\mathbf h_\mu]$ and $[\mathbf h_\nu]$ is
\[
  d_n(\mu, \nu) \;=\; \arccos\frac{\abs{S_n(\bar\mu\nu)}}{\bigl(S_n(\abs\mu^2)\,S_n(\abs\nu^2)\bigr)^{1/2}}.
\]

\begin{figure}[!t]
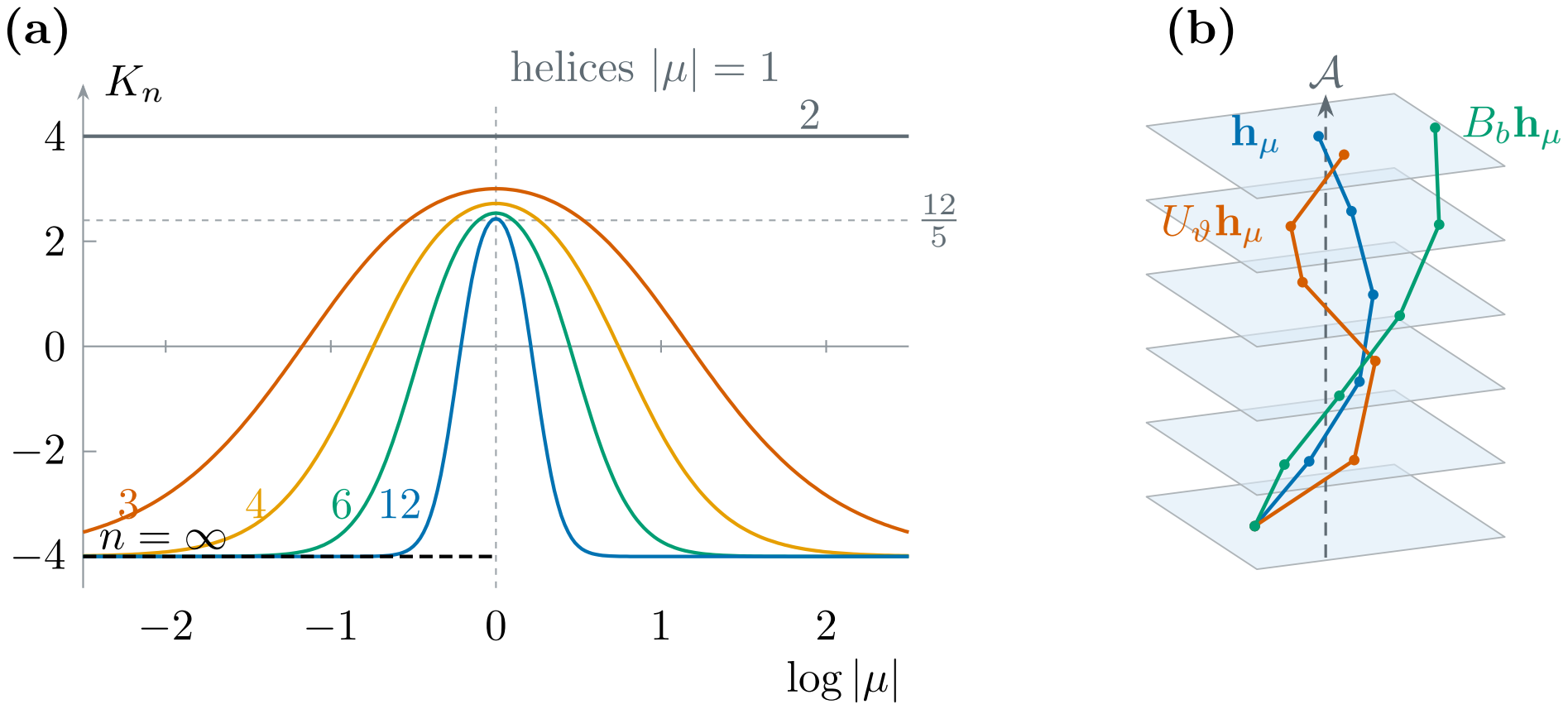

  \centering

  \caption{The set of spirals (Section~\ref{sec:spiral-set}).  (a) The
    Fubini--Study curvature $K_n$ of $\mathcal S_n$ against $\log\abs\mu$ for
    $n = 2, 3, 4, 6, 12$ (Theorem~\ref{thm:spiral-curvature}).  It is symmetric
    under $\mu \mapsto 1/\mu$, equals $-4$ at the spirals that collapse or grow fastest,
    and is largest on the helices $\abs\mu = 1$, where it is
    $\frac{12}5(n^2 + 1)/(n^2 - 1)$.  Dashed: the disc of infinite spirals
    (Proposition~\ref{prop:spiral-disc}), where $K = -4$.  (b) The spiral $\mathbf h_\mu$,
    $\mu = 0.85e^{0.9i}$, $n = 6$, with its twist $U_\vartheta\mathbf h_\mu = \mathbf h_{e^{i\vartheta}\mu}$
    ($\vartheta = 0.7$) and its binomial transform $B_b\mathbf h_\mu = \mathbf h_{\mu + b}$ ($b = 0.35$),
    which opens it into a growing spiral, $\abs{\mu + b} = 1.10$
    (Proposition~\ref{prop:moebius-linear}).  All three start at the vertex $[1, 1]$.}
  \label{fig:spiralset}
\end{figure}

\begin{theorem}[Curvature of the set of spirals]
  \label{thm:spiral-curvature}
  \begin{enumerate}[label=(\roman*)]
    \item For $n = 2$, $\mathcal S_2 = \CP^1$ is the round sphere of curvature $4$.  Its
      isometries are the Möbius maps $\varphi_A$ with $A \in SU(2)$, for which $M_A$ is
      unitary, together with their compositions with $\mu \mapsto \bar\mu$.
    \item For $n \geq 3$:
      \begin{itemize}
        \item $K_n(1/t) = K_n(t)$.
        \item As $\mu \to 0$, $K_n = -4 + 2n^2(n - 1)^2\abs\mu^{2(n-2)} + O(\abs\mu^{2(n-1)})$.
        \item On the circle of helices $\abs\mu = 1$,
          \[
            K_n \;=\; \frac{12}5\cdot\frac{n^2 + 1}{n^2 - 1},
          \]
          which decreases to $12/5$ as $n \to \infty$.
        \item Everywhere $K_n \leq 4$, the area of $\mathcal S_n$ is $\pi(n - 1)$, and its
          total curvature is $4\pi$.
      \end{itemize}
    \item Suppose that $n \geq 3$ and $K_n > -4$ on $\C \setminus \{0\}$, which holds for
      $3 \leq n \leq 12$; for these $n$, $K_n$ even increases strictly with $\abs\mu$ on
      $[0, 1]$.  Then the isometries of $\mathcal S_n$ are exactly the maps generated by
      $\mu \mapsto e^{i\vartheta}\mu$, $\mu \mapsto 1/\mu$ and $\mu \mapsto \bar\mu$.  They are induced by the
      twist $U_\vartheta$, the reversal $R$ and complex conjugation of linkages.  In
      particular no other Möbius transformation is an isometry.
    \item For every $n \geq 3$ there is $r_n > 0$ such that no isometry maps $0$ to a
      point $\mu$ with $0 < \abs\mu < r_n$; in particular no automorphism $\varphi$ of the disc
      with $0 < \abs{\varphi(0)} < r_n$ is an isometry.  As
      $n \to \infty$, $g_n$ and the Fubini--Study distances converge, uniformly on
      compact subsets of $\mathbb D$, to the Poincaré metric and to
      $\arcsin\rho(\mu, \nu)$ of Proposition~\ref{prop:spiral-disc}.  So the
      automorphisms of the disc are isometries only in the limit, where
      Remark~\ref{rem:mobius} implements them by unitaries of $\ell^2$.
  \end{enumerate}
\end{theorem}
\begin{proof}
  (i) $S_2 = 1 + t$ gives $g_2 = (1 + t)^{-2}$ and $K_2 = 4$.  The orientation-preserving
  isometries of the round sphere are its rotations, which in the coordinate $\mu$
  are the $\varphi_A$ with $A = \bigl(\begin{smallmatrix} a & b \\ -\bar b & \bar a\end{smallmatrix}\bigr)$,
  $\abs a^2 + \abs b^2 = 1$; then
  $M_A = \bigl(\begin{smallmatrix} \bar a & -\bar b \\ b & a\end{smallmatrix}\bigr)$ is unitary.
  (ii) The reversal is unitary and $R\mathbf h_\mu = \mu^{n-1}\mathbf h_{1/\mu}$, so $\mu \mapsto 1/\mu$ is an
  isometry of $\mathcal S_n$ and preserves curvature.  For the expansion, write
  $\log S_n = -\log(1 - t) + \log(1 - t^n) = -\log(1 - t) - t^n + O(t^{2n})$.  Then
  $g_n = (1 - t)^{-2} - n^2t^{n-1} + O(t^{2n-1})$,
  $\log g_n = -2\log(1 - t) - n^2t^{n-1} + O(t^n)$, and
  $\bigl(t(\log g_n)'\bigr)' = 2(1 - t)^{-2} - n^2(n - 1)^2t^{n-2} + O(t^{n-1})$.  Since
  $1/g_n = (1 - t)^2 + O(t^{n-1})$, the formula follows.  At $t = 1$,
  $K_n$ is a rational expression in $S_n^{(j)}(1)$, $j \leq 4$, and
  $S_n^{(j)}(1) = \sum_{k<n}k(k - 1)\cdots(k - j + 1) = n(n - 1)\cdots(n - j)/(j + 1)$ by the
  hockey-stick identity.  Substituting these polynomials in $n$ and simplifying
  gives the stated value; we did this by computer algebra (the script
  \texttt{spirals\_checks.py} in the ancillary files).  A holomorphic curve in a Kähler manifold of
  holomorphic sectional curvature $4$ has Gaussian curvature at most $4$, by the
  Gauss equation \cite{GH78}.  The area is
  $\pi\int_0^\infty g_n\,dt = \pi\bigl[tS_n'/S_n\bigr]_0^\infty = \pi(n - 1)$, as Wirtinger's theorem
  predicts for a curve of degree $n - 1$ \cite{GH78}, and the total curvature is $4\pi$ by
  Gauss--Bonnet.
  (iii) For $3 \leq n \leq 12$ we computed $K_n'$ as a rational function of $t$.
  After removing the factors $t$ and $t - 1$, its numerator has no root in
  $[0, 1]$ (by a Sturm count), its denominator has none, and $K_n'(\tfrac12) > 0$.
  So $K_n$ increases strictly on $(0, 1)$, from $K_n(0) = -4$; by (ii) it exceeds
  $-4$ on $\C \setminus \{0\}$.  For $13 \leq n \leq 40$ we checked $K_n > -4$ on a grid in
  $[0.01, 1]$ with $200$ digits, and below $0.01$ the expansion in (ii)
  dominates; we have no proof for general $n$.  Now let $\psi$ be an isometry.  It preserves curvature, and
  $K_n = -4$ only at $0$ and $\infty$, so $\psi$ permutes $\{0, \infty\}$.  After composing
  with $\mu \mapsto 1/\mu$ we may assume $\psi(0) = 0$.  Its differential at $0$ is an
  orthogonal map of $T_0\hat\C$, and so is the differential of some $\chi$ in the group
  generated by rotations and conjugation.  Then $\chi^{-1} \circ \psi$ is an isometry that
  fixes $0$ with identity differential, hence the identity.  The maps listed
  are induced by $U_\vartheta$, $R$ and conjugation, as in (ii) and
  Proposition~\ref{prop:moebius-linear}(iii).
  (iv) By (ii), $K_n(\mu) > -4 = K_n(0)$ for $0 < \abs\mu < r_n$, so no isometry maps $0$
  there.  For $\abs\mu, \abs\nu \leq r < 1$, $S_n(\bar\mu\nu) \to (1 - \bar\mu\nu)^{-1}$ uniformly, together
  with all derivatives, which gives the convergence of the metrics and of the
  distances.
\end{proof}

\begin{example}[Three vertices]
  \label{ex:three-spirals}
  For $n = 3$,
  \[
    g_3 = \frac{1 + 4t + t^2}{(1 + t + t^2)^2}, \qquad
    K_3 = -4\,\frac{1 - 6t - 39t^2 - 74t^3 - 39t^4 - 6t^5 + t^6}{(1 + 4t + t^2)^3},
  \]
  so $K_3 = -4 + 72t + O(t^2)$ near the collapsing spirals and $K_3 = 3$ on the
  helices.  The numerator is palindromic, and $K_3$ changes sign on the two
  circles $\abs\mu = 0.3094$ and $\abs\mu = 1/0.3094 = 3.232$.  For the
  automorphism $\varphi(\mu) = (\mu - a)/(1 - \bar a\mu)$ with $a = 0.4 + 0.2i$, compare the
  distance between the spirals with ratios $0$ and $-0.8$ with the distance
  between their images, whose ratios are $-a$ and $\varphi(-0.8)$, of modulus $0.915$.
  The two differ by $0.31$ for $n = 3$, by $7.1 \cdot 10^{-2}$ for $n = 10$ and by
  $3.1 \cdot 10^{-4}$ for $n = 40$.  In $\ell^2$ both equal $\arcsin 0.8$.  The defect is
  smaller for ratios farther from the helices: for the ratios $0$ and $0.5$,
  whose images have moduli $0.447$ and $0.277$, it is $5.2 \cdot 10^{-3}$ for $n = 3$ and below $10^{-6}$ for $n = 10$.
\end{example}

\begin{remark}[Helices and the two limits]
  \label{rem:helix-band}
  The limits disagree on the helices: $K_n \to -4$ inside the disc, but
  $K_n(1) \to 12/5$.  The helices never enter $\ell^2$
  (Proposition~\ref{prop:spiral-disc}(iii)), and for every finite $n$ they
  carry a band of positive curvature.  The area $\pi(n - 1)$ grows with $n$ while the
  total curvature stays $4\pi$; most of the new area is hyperbolic, near the
  spirals that collapse or grow fastest.  For infinite spirals the metric is
  the Poincaré metric, and the Schwarz--Pick lemma says that a holomorphic
  self-map of $\mathbb D$ does not increase the Fubini--Study distance between spirals,
  with equality for the automorphisms.  For finite $n$ it is the equal masses of
  the vertices that break the symmetry.  With the masses
  $\beta_k^2 = \binom{n-1}{k-1}$ of \S\ref{subsec:weighted},
  $\norm{\mathbf h_\mu}_\beta^2 = (1 + \abs\mu^2)^{n-1}$, and the metric becomes
  $(n - 1)\abs{d\mu}^2/(1 + \abs\mu^2)^2$, a round sphere of curvature $4/(n - 1)$.  Every
  $M_A$ with $A \in SU(2)$ is then unitary for $\norm\cdot_\beta$: this is the
  classical Veronese embedding \cite{Har92}.  A non-conformal map can increase it:
  the radial stretch $\mu \mapsto \mu\abs\mu^{-1/2}$ moves $[\mathbf h_0]$ and $[\mathbf h_r]$ apart, since
  $\arcsin\sqrt r > \arcsin r$.

  With these masses the spirals are the coherent states of a spin.  For
  $j = (n - 1)/2$, $A \mapsto M_A$ on $SU(2)$ is the spin-$j$ representation, and
  $\mathbf h_\mu$ is the coherent state whose spin direction has stereographic
  coordinate $\mu$, up at $\mu = 0$ \cite{ACGT72}.  Take the holonomy of
  \S\ref{sec:holonomy} for the masses $\beta_k^2$, that is, with $\sum_k\beta_k^2\bar u_kv_k$ in
  place of $\ip uv$ in Definition~\ref{def:connection}; Theorem~\ref{thm:holonomy}
  holds verbatim.  It is
  Berry's phase of the spin \cite{Ber84}.  Carried counterclockwise around
  $\abs\mu = r$ with zero angular momentum, as in Example~\ref{ex:spiral-holonomy},
  the spiral comes back turned through
  \[
    -2\pi(n - 1)\,\frac{r^2}{1 + r^2} \;=\; -j\,\Omega,
    \qquad \Omega \;=\; \frac{4\pi r^2}{1 + r^2},
  \]
  minus $j$ times the solid angle of the cap $\abs\mu \leq r$.  For $n = 2$ the masses
  are $1$, and this is minus the angle of Example~\ref{ex:two-vertices} with
  $r = r_2/r_1$, where $z_2/z_1$ runs clockwise.  With unit masses the same loop gives
  \[
    -2\pi\,\frac{\sum_{k=1}^n (k - 1)\,r^{2(k-1)}}{\sum_{k=1}^n r^{2(k-1)}},
  \]
  which tends to $-2\pi r^2/(1 - r^2)$, the value of Example~\ref{ex:spiral-holonomy},
  as $n \to \infty$ with $r < 1$.  For $n \geq 3$ the two angles agree on the helices
  $r = 1$, where both are $-\pi(n - 1)$, and, as we checked for $n \leq 40$, at no
  other $r > 0$.  Near $\mu = 0$ the unit-mass angle is about $1/(n - 1)$ of $j\Omega$.
  So the reading as spin needs the binomial masses.
\end{remark}

Figure~\ref{fig:spiralset} shows the curvature and the three generators.  So
conformality enters the set of spirals in two ways.  Every Möbius
transformation of ratios is realized linearly on linkages, and only Möbius
transformations are (Theorem~\ref{thm:spiral-linear}).  But the Fubini--Study
geometry that linkage space gives the spirals keeps only a small part of this
symmetry, unless the linkage is a single segment or is infinite
(Theorem~\ref{thm:spiral-curvature}).

\begin{remark}[Spin rotations as motions of linkages]
  \label{rem:spin-normalizer}
  Through $A \mapsto M_A$ every element of $SU(2)$ acts on linkages, but few act as
  motions.  Let $T$ be the diagonal torus of $SU(2)$, $N(T)$ its normalizer, which
  consists of the diagonal and the antidiagonal matrices, and $j = (n - 1)/2$.
  \begin{enumerate}[label=(\roman*)]
    \item For $A = \diag(e^{i\vartheta/2}, e^{-i\vartheta/2})$, $M_A = e^{-ij\vartheta}U_\vartheta$: the twist,
      followed by the rotation through $-j\vartheta$ about the axis.  The rotation of
      the spin through $2\pi$, $A = -I$, acts as $(-1)^{n-1}$.  For even $n$, half-integral
      spin, this is the half-turn about the axis, so the linkage registers the
      sign of the spinor; for odd $n$ it is the identity.
    \item For $A = \bigl(\begin{smallmatrix} 0 & i \\ i & 0\end{smallmatrix}\bigr)$, $M_A = i^{n-1}R$: the reversal,
      which is the reflection of $\Lambda(z)$ in the mid-plane $x_3 = (n + 1)/2$,
      followed by a rotation about the axis.  This half-turn of the spin, which
      exchanges its poles, acts as an improper motion of the chain.
    \item $M_A$ turns each vertex within its plane and permutes the planes, as the
      maps of Theorem~\ref{thm:isometries}(ii) do, if and only if $A \in N(T)$.
      Indeed the first row of $M_A$ holds the coefficients $d^{n-1}$ and $c^{n-1}$ of
      $(c\mu + d)^{n-1}$ in the places $1$ and $n$, so $cd = 0$, and for $A \in SU(2)$
      this says that $A$ is diagonal or antidiagonal.  Every other $M_A$ mixes the
      planes.
    \item No other action does better.  $SU(2)$ is perfect, so it has no nontrivial
      homomorphism into a solvable group, such as the group $E(2) \times \Z/2$ of
      rigid motions of $\R^3$ that permute the planes $\Pi_1, \ldots, \Pi_n$.  It has no
      nontrivial continuous homomorphism into the group $\T^n \rtimes S_n$ of the maps
      of Theorem~\ref{thm:isometries}(ii) either, since the identity component $\T^n$
      is abelian.
    \item Under the hypothesis of Theorem~\ref{thm:spiral-curvature}(iii), in
      particular for $3 \leq n \leq 12$, the orientation-preserving isometries of
      $\mathcal S_n$ are the maps $\mu \mapsto e^{i\vartheta}\mu^{\pm1}$.  These are exactly the maps
      induced by $N(T)$, and they form the subgroup $O(2)$ of $SO(3)$ that preserves
      the pair of poles $\{0, \infty\}$.  So the Fubini--Study geometry of the set of
      spirals with unit masses keeps exactly the part of the spin symmetry that
      acts through the maps of Theorem~\ref{thm:isometries}(ii).  The binomial
      masses restore all of $SU(2)$ (Remark~\ref{rem:helix-band}), by maps that mix
      the planes.
  \end{enumerate}
\end{remark}

\clearpage
\part{Integration, Evolution and Probability}
\label{part:measure}
\section{Integration on Linkages}
\label{sec:integration}

This section builds Lebesgue's theory of integration on the set $\calL_n$ of
linkages from the linkages themselves.  The building blocks are the
\emph{corridors}: the families of linkages whose $k$-th vertex is confined to a
rectangle of the plane $\Pi_k$.  A corridor's volume is the product of the
areas offered to the vertices.  From corridors come the measurable families of
linkages and the volume (\S\ref{subsec:corridors}), and then simple and
measurable functions and their integrals (\S\ref{subsec:integral}).

Because $\Lambda$ is an isometry onto $\calL_n$ for the distance between
corresponding vertices, the theory agrees with Lebesgue's theory on $\C^n$
(Theorems~\ref{thm:volume} and~\ref{thm:transfer}).  That agreement is
transport of structure and holds by construction.  The content lies
elsewhere: the volume can be read in linkage terms in four ways
(\S\ref{subsec:faces}):
\begin{itemize}
  \item plane by plane;
  \item segment by segment;
  \item by the directions of the segments, with the weight $\ell^3$;
  \item by the position, orientation, size and shape of the linkage.
\end{itemize}
Two consequences follow.  A Gaussian linkage has a shape distributed by the
Fubini--Study volume.  A chain whose segments point in independent uniformly
random upward directions is a Cauchy random walk, and its end-to-end
direction is again uniformly random.  Finally, we compute how linear,
vertexwise and recursive maps change volume (\S\ref{subsec:volume-maps}).
Among vertexwise maps, the conformal (holomorphic) ones that preserve volume
are exactly the motions of $\G$; the anticonformal ones are the reflections in
vertical planes.  The measure theory is classical \cite{Fol99, Fed69}, and
so are the Gaussian shapes \cite{Ken84} and the Cauchy law \cite{Fel71}.  What
is new is the reading on linkages.

\subsection{Corridors and Volume}
\label{subsec:corridors}

Throughout, $P_k = \iota_k(z_k)$ denotes the $k$-th vertex of $\Lambda(z)$, and
$\calL_n$ carries the distance
\[
  d\bigl(\Lambda(z), \Lambda(w)\bigr) \;=\; \Bigl(\sum_{k=1}^n\abs{P_k - Q_k}^2\Bigr)^{1/2} \;=\; \norm{z - w},
\]
where $Q_k$ are the vertices of $\Lambda(w)$.  So $\Lambda : \C^n \to \calL_n$ is an
isometry.  In each plane $\Pi_k$ we use the coordinates $\Re z_k, \Im z_k$ and its
area measure $A_k$.

\begin{definition}[Corridors]
  \label{def:corridor}
  A \emph{rectangle} in $\Pi_k$ is a set $\iota_k\{x + iy : a \leq x < b,\ c \leq y < d\}$.  For rectangles $R_k \subset \Pi_k$, the \emph{corridor}
  \[
    C(R_1, \ldots, R_n) \;=\; \{\text{linkages whose $k$-th vertex lies in $R_k$ for
    every $k$}\}
  \]
  is the family of linkages that pass through all the rectangles, and its
  \emph{volume} is $\abs C = \prod_kA_k(R_k)$.
\end{definition}

\begin{proposition}[Corridors]
  \label{prop:corridors}
  The corridors form a semiring of subsets of $\calL_n$.  The volume is countably
  additive on it, and the corridors generate the Borel $\sigma$-algebra of
  $(\calL_n, d)$.
\end{proposition}
\begin{proof}
  $\Lambda^{-1}(C(R_1, \ldots, R_n))$ is the half-open box $\prod_k\iota_k^{-1}(R_k)$ of
  $\C^n = \R^{2n}$, and every half-open box arises in this way.  Its Euclidean
  volume is $\abs C$.  The half-open boxes form a semiring on which volume is
  countably additive, and every open set of $\R^{2n}$ is a countable union of
  half-open dyadic boxes \cite{Fol99}.  Since $\Lambda$ is an isometry, these
  facts transfer to $\calL_n$.
\end{proof}

\begin{definition}[Measurable families and volume]
  \label{def:volume}
  For $\mathcal F \subset \calL_n$ let
  \[
    m^*(\mathcal F) \;=\; \inf\Bigl\{\sum_j\abs{C_j} : \mathcal F \subset \bigcup_jC_j,\ C_j \text{ corridors}\Bigr\},
  \]
  the least total volume of countably many corridors that together contain
  every linkage of $\mathcal F$.  A family $\mathcal M$ is \emph{measurable} if
  $m^*(\mathcal F) = m^*(\mathcal F \cap \mathcal M) + m^*(\mathcal F \setminus \mathcal M)$ for every
  $\mathcal F$ (Carathéodory's criterion), and its \emph{volume} is
  $m(\mathcal M) = m^*(\mathcal M)$.
\end{definition}

\begin{theorem}[Volume is Lebesgue measure]
  \label{thm:volume}
  \begin{enumerate}[label=(\roman*)]
    \item $m^*(\mathcal F) = \lambda^*(\Lambda^{-1}\mathcal F)$ for every family $\mathcal F$, where $\lambda^*$ is
      Lebesgue outer measure on $\C^n = \R^{2n}$.
    \item A family $\mathcal M$ is measurable if and only if $\Lambda^{-1}(\mathcal M)$ is Lebesgue
      measurable, and then $m(\mathcal M) = \lambda(\Lambda^{-1}\mathcal M)$.
    \item The measurable families form a $\sigma$-algebra containing the Borel
      families, and $m$ is a complete, $\sigma$-finite Radon measure.  On Borel
      families it is the only measure that gives every corridor its volume.
  \end{enumerate}
\end{theorem}
\begin{proof}
  (i) Under $\Lambda^{-1}$, the covers of $\mathcal F$ by corridors are exactly the covers of
  $\Lambda^{-1}\mathcal F$ by half-open boxes, with the same total volume, and Lebesgue
  outer measure is the infimum of these sums \cite{Fol99}.  (ii) Carathéodory's
  criterion involves only the outer measure.  (iii) These are properties of
  Lebesgue measure, transferred by (ii); uniqueness holds because the premeasure
  is $\sigma$-finite \cite{Fol99}.
\end{proof}

\subsection{Simple Functions and the Integral}
\label{subsec:integral}

\begin{definition}[Functions on linkages and their integrals]
  \label{def:integral}
  A function $f : \calL_n \to [-\infty, \infty]$ is \emph{measurable} if
  $\{f > c\}$ is a measurable family for every $c \in \R$; a complex function is
  measurable if its real and imaginary parts are.  A \emph{simple function} is a
  measurable function with finitely many values.  It assigns the value $a_i$ to
  the linkages of a measurable family $\mathcal M_i$, the families $\mathcal M_i$ forming a
  partition of $\calL_n$: $s = \sum_ia_i\mathbf 1_{\mathcal M_i}$.  For $s \geq 0$,
  \[
    \int s\,dm \;=\; \sum_ia_i\,m(\mathcal M_i) \qquad (0 \cdot \infty = 0),
  \]
  and for measurable $f \geq 0$,
  $\int f\,dm = \sup\{\int s\,dm : s \text{ simple},\ 0 \leq s \leq f\}$.  A
  measurable $f$ is \emph{integrable} if $\int\abs f\,dm < \infty$, and then
  $\int f\,dm = \int f^+\,dm - \int f^-\,dm$, extended to complex $f$ by
  linearity.
\end{definition}

\begin{theorem}[Lebesgue's theory on linkages]
  \label{thm:transfer}
  \begin{enumerate}[label=(\roman*)]
    \item $f$ is measurable if and only if $f \circ \Lambda$ is Lebesgue measurable on
      $\C^n$; $s$ is simple if and only if $s \circ \Lambda$ is; and
      \[
        \int_{\calL_n}f\,dm \;=\; \int_{\C^n}f(\Lambda(z))\,d\lambda(z)
      \]
      for every measurable $f \geq 0$ and every integrable $f$.
    \item The monotone convergence theorem, Fatou's lemma and the dominated
      convergence theorem hold for functions on linkages, and
      $f \mapsto f \circ \Lambda$ is an isometric isomorphism
      $L^p(\calL_n, m) \to L^p(\C^n)$, $1 \leq p \leq \infty$.
    \item Every measurable $f \geq 0$ is the increasing limit of the simple functions
      $s_j = \min\bigl(j, 2^{-j}\lfloor2^jf\rfloor\bigr)$.  For $1 \leq p < \infty$, the finite
      linear combinations of indicator functions of corridors are dense in
      $L^p(\calL_n, m)$.
    \item \emph{(Lattice linkages.)}  For $f$ continuous with compact support,
      \[
        \int_{\calL_n}f\,dm \;=\; \lim_{\varepsilon\to0}\,\varepsilon^{2n}\!\!\sum_{z \in (\varepsilon\Z[i])^n}\!\! f(\Lambda(z)),
      \]
      a sum over the linkages whose vertices lie on the square lattices of mesh
      $\varepsilon$ in the planes $\Pi_k$.
  \end{enumerate}
\end{theorem}
\begin{proof}
  (i) $\{f \circ \Lambda > c\} = \Lambda^{-1}\{f > c\}$, so measurability transfers by
  Theorem~\ref{thm:volume}(ii), and so do the finitely many values of a simple
  function together with its integral.  The simple functions below $f$
  correspond bijectively to those below $f \circ \Lambda$, and the suprema agree.
  (ii) These are the Lebesgue theorems \cite{Fol99}, transferred by (i).  (iii)
  $s_j \uparrow f$ pointwise.  Under $\Lambda^{-1}$ the corridor combinations become step
  functions on half-open boxes, which are dense in $L^p(\R^{2n})$ \cite{Fol99}.
  (iv) The sum is $\int g_\varepsilon\,dm$ for the simple function $g_\varepsilon$ equal to
  $f(\Lambda(z))$ on the corridor of linkages whose vertices lie in the squares
  $\iota_k(z_k + [0, \varepsilon) + i[0, \varepsilon))$.  $g_\varepsilon \to f$ uniformly, with supports in a
  fixed compact family.
\end{proof}

\begin{remark}[What is and is not new]
  \label{rem:transport}
  Theorems~\ref{thm:volume} and~\ref{thm:transfer} are transport of structure.
  They say that the theory built from corridors is Lebesgue's, and nothing in
  them is new.  The point of building it from corridors is that it is
  intrinsic.  A corridor is a family of linkages defined by where their vertices
  may lie, and a simple function is a finite partition of all linkages into
  measurable families, with a value attached to each.  The volume of a family
  does not depend on how the linkages are described.  The next subsection
  describes them in four different ways.
\end{remark}

\subsection{Four Faces of the Volume}
\label{subsec:faces}

Write $\mathbf s_k = P_{k+1} - P_k = [\delta_k, 1]$ for the segments, $\ell_k = \abs{\mathbf s_k} = (1 + \abs{\delta_k}^2)^{1/2}$
for their lengths, and
\[
  T_k \;=\; \mathbf s_k/\ell_k \;\in\; S^2_+ \;=\; \{T \in S^2 : \ip T{e_3} > 0\}
\]
for their directions, on the open upper hemisphere with area measure $\sigma$.
Write $\zeta = \frac1n\sum_kz_k$ for the common mode, the horizontal position of
the centroid, and $z' = z - \zeta\one \in \one^\perp$ for the centred chain.  Then
$r = \norm{z'}$ satisfies
$r^2 = \sum_k\abs{z_k - \zeta}^2$, the moment of inertia, with unit masses, about the
vertical line through the centroid.  The \emph{shape} of a linkage not
contained in a vertical line is the complex line
$[z'] \in \CP(\one^\perp) \cong \CP^{n-2}$.  The group $\G$ moves $\zeta$ and turns $z'$
about the axis, and it fixes $r$ and $[z']$.

\begin{figure}[!t]
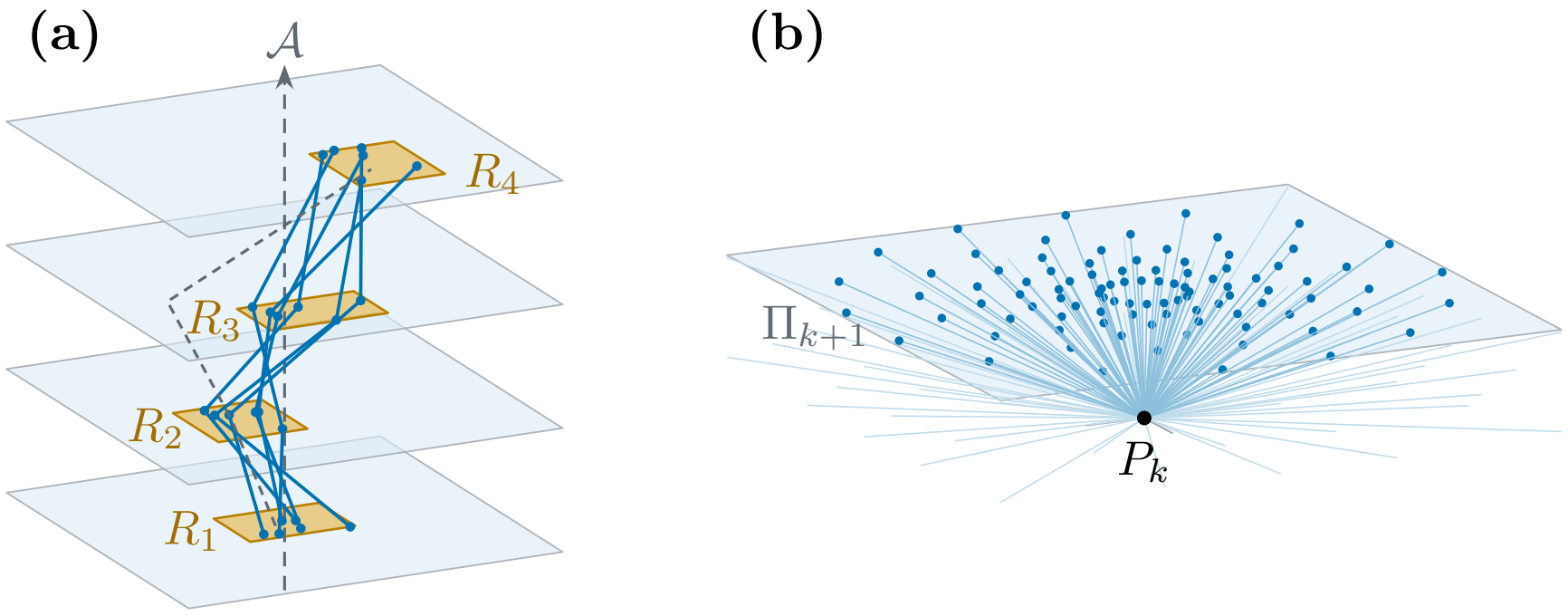

  \centering

  \caption{Integration on linkages (Section~\ref{sec:integration}).  (a) A corridor
    $C(R_1, \ldots, R_4)$: the linkages whose $k$-th vertex lies in the rectangle $R_k$
    (orange).  Six of them are drawn in blue; the dashed linkage misses $R_3$.  The
    volume of the corridor is the product of the four areas
    (Definition~\ref{def:corridor}).  (b) Directions of a segment from $P_k$,
    equally spaced in area on the upper hemisphere, and the points where they
    meet $\Pi_{k+1}$.  The hits thin out like $(1 + \abs\delta^2)^{-3/2}$: this is the weight
    $\ell^{-3}$ of Theorem~\ref{thm:faces}(iii) and the Cauchy law of
    Corollary~\ref{cor:cauchy}.  Faint: directions that leave the drawn part of
    the plane.}
  \label{fig:volume}
\end{figure}

\begin{theorem}[Four faces of the volume]
  \label{thm:faces}
  Let $n \geq 2$ and let $f \geq 0$ be measurable on $\calL_n$.
  \begin{enumerate}[label=(\roman*)]
    \item \emph{Plane by plane.}  In any order,
      $\displaystyle\int f\,dm = \int_{\Pi_1}\!\cdots\!\int_{\Pi_n}f\,dA_n(P_n)\cdots dA_1(P_1)$.
    \item \emph{Segment by segment.}  With the first vertex and the horizontal
      steps as coordinates,
      \[
        \int f\,dm \;=\; \int_{\Pi_1}\int_{\C^{n-1}}f\;dA(\delta_1)\cdots dA(\delta_{n-1})\,dA_1(P_1).
      \]
    \item \emph{By directions.}  With the first vertex and the directions of the
      segments as coordinates,
      \[
        \int f\,dm \;=\; \int_{\Pi_1}\int_{(S^2_+)^{n-1}}f\,\prod_{k=1}^{n-1}\ell_k^3\;d\sigma(T_1)\cdots d\sigma(T_{n-1})\,dA_1(P_1),
        \qquad \ell_k = \frac1{\ip{T_k}{e_3}} .
      \]
    \item \emph{By position, orientation, size and shape.}
      \[
        \int f\,dm \;=\; n\int_\C dA(\zeta)\int_0^\infty r^{2n-3}\,dr\int_{\CP(\one^\perp)}d\mathrm{vol}_{FS}([u])
        \int_0^{2\pi}f\bigl(\Lambda(\zeta\one + re^{i\vartheta}u)\bigr)\,d\vartheta,
      \]
      where $u$ is any unit vector on the line $[u]$, and $\mathrm{vol}_{FS}$ is the
      Fubini--Study volume of \S\ref{sec:cpn}, of total mass $\pi^{n-2}/(n - 2)!$.
  \end{enumerate}
\end{theorem}
\begin{proof}
  (i) Tonelli's theorem on $(\R^2)^n$, through Theorem~\ref{thm:transfer}(i).
  (ii) $z_k = z_1 + \delta_1 + \cdots + \delta_{k-1}$ is a lower triangular linear change of
  variables with ones on the diagonal, so its real Jacobian is $1$.
  (iii) The map $\delta \mapsto T = [\delta, 1]/\ell$ is a diffeomorphism of $\C$ onto $S^2_+$.
  Its inverse is central projection from the origin onto the plane at height
  $1$.  A small patch of area $dA$ at $[\delta, 1]$ lies at distance $\ell$ from the
  origin and makes the angle $\arccos(1/\ell)$ with the plane orthogonal to $T$,
  so it subtends the solid angle $d\sigma = \ell^{-1}\,dA/\ell^2 = \ell^{-3}\,dA$.  Apply this
  in each factor of (ii).
  (iv) $\C^n = \C\one \oplus \one^\perp$ orthogonally, and $\norm{\zeta\one} = \sqrt n\,\abs\zeta$, so the
  map $(\zeta, z') \mapsto z$ has real Jacobian $n$ with respect to an orthonormal basis of
  $\one^\perp$.  In polar coordinates on $\one^\perp \cong \R^{2n-2}$,
  $d\lambda = r^{2n-3}\,dr\,d\sigma_{2n-3}$, with $\sigma_{2n-3}$ the area measure of the unit
  sphere $S^{2n-3} \subset \one^\perp$.  The map $u \mapsto [u]$ from this sphere to $\CP(\one^\perp)$
  is a Riemannian submersion for the Fubini--Study metric of \S\ref{sec:cpn}.
  Indeed, on unit vectors $u$ and tangent vectors $du$ with $\ip u{du} = 0$, the
  formula there reduces to $\norm{du}^2$.  Its fibres are the great circles
  $e^{i\vartheta}u$, of length $2\pi$.  By the coarea formula \cite{Fed69},
  $\int_{S^{2n-3}}g\,d\sigma_{2n-3} = \int_{\CP(\one^\perp)}\int_0^{2\pi}g(e^{i\vartheta}u)\,d\vartheta\,d\mathrm{vol}_{FS}([u])$.
  Comparing total masses, $\mathrm{vol}_{FS}(\CP^{n-2}) = \sigma(S^{2n-3})/2\pi = \pi^{n-2}/(n - 2)!$.
\end{proof}

Form (iv) shows that the volume is invariant under $\G$, and that it descends to
the $\G$-orbits as $r^{2n-3}\,dr\,d\mathrm{vol}_{FS}$, the cone over the shape space.

\begin{example}[Cones of directions]
  \label{ex:cones}
  Fix $\alpha \in (0, \pi/2)$, and consider the linkages whose first vertex lies in a
  region of $\Pi_1$ of area $a$ and whose segments all make an angle of at most
  $\alpha$ with the vertical.  By (iii) each segment contributes
  $2\pi\int_0^\alpha\sec^3\beta\,\sin\beta\,d\beta = \pi\tan^2\alpha$, so the volume is $a\,(\pi\tan^2\alpha)^{n-1}$.  By
  (ii) the same factor is the area of the disc $\abs\delta \leq \tan\alpha$.  As $\alpha \to \pi/2$ the
  volume blows up, although the solid angle of the cap stays below $2\pi$.  The
  weight $\ell^3$ is the price of nearly horizontal segments.
\end{example}

\begin{corollary}[Gaussian linkages]
  \label{cor:gaussian-linkages}
  Let $n \geq 2$, and let $\gamma = \pi^{-n}e^{-\norm z^2}\,dm$, a probability measure on $\calL_n$.
  Under $\gamma$:
  \begin{itemize}
    \item the position $\zeta$ of the centroid, the size $r$ and the shape $[z']$ are
      independent;
    \item $\zeta$ is a complex Gaussian with $E\abs\zeta^2 = 1/n$;
    \item the moment of inertia $r^2$ has the Gamma law of shape $n - 1$;
    \item the shape is distributed by the normalized Fubini--Study volume on
      $\CP^{n-2}$;
    \item given the position, size and shape, the orientation is uniform on the
      circle.
  \end{itemize}
\end{corollary}
\begin{proof}
  By the parallel axis theorem (Proposition~\ref{prop:spin}(i)),
  $\norm z^2 = n\abs\zeta^2 + r^2$.  So in Theorem~\ref{thm:faces}(iv) the density
  $e^{-n\abs\zeta^2}e^{-r^2}$ is a product of a function of $\zeta$ and a function of $r$,
  constant in $\vartheta$ and $[u]$.  The law of $r^2$ is $\propto s^{n-2}e^{-s}\,ds$.
\end{proof}

This is Kendall's theorem for planar Gaussian configurations \cite{Ken84},
read on linkages and with the size kept.  Since $\G$ does not scale, the size
$r$ is part of the $\G$-orbit.

\begin{corollary}[Isotropic upward chains]
  \label{cor:cauchy}
  Fix the first vertex, and let the directions $T_1, \ldots, T_{n-1}$ of the segments
  be independent and uniformly distributed on $S^2_+$.
  \begin{enumerate}[label=(\roman*)]
    \item The horizontal steps $\delta_k$ are independent, each with the isotropic
      Cauchy density
      \[
        \frac1{2\pi\,(1 + \abs\delta^2)^{3/2}} .
      \]
      Equivalently, modulo the first vertex the chain has density
      $\prod_k(2\pi)^{-1}\ell_k^{-3}$ with respect to the volume.
    \item The horizontal displacement $D = z_n - z_1$ has the isotropic Cauchy law
      of scale $n - 1$, with density
      \[
        \frac{n - 1}{2\pi\,\bigl((n - 1)^2 + \abs D^2\bigr)^{3/2}} .
      \]
      Thus $P(\abs D \leq \rho) = 1 - (n - 1)/\sqrt{(n - 1)^2 + \rho^2}$, the median of $\abs D$ is
      $\sqrt3\,(n - 1)$, and $E\abs D = \infty$.
    \item The end-to-end direction $(P_n - P_1)/\abs{P_n - P_1}$ is again uniformly
      distributed on $S^2_+$.
  \end{enumerate}
\end{corollary}
\begin{proof}
  (i) The uniform law on $S^2_+$ is $(2\pi)^{-1}d\sigma$, and $d\sigma = \ell^{-3}\,dA(\delta)$ by
  the proof of Theorem~\ref{thm:faces}(iii).  (ii) The isotropic Cauchy law has
  characteristic function $E\,e^{i\Re(\bar\xi\delta)} = e^{-\abs\xi}$ \cite{Fel71}.  So
  $D = \delta_1 + \cdots + \delta_{n-1}$ has characteristic function $e^{-(n-1)\abs\xi}$, that of
  the same law scaled by $n - 1$.  The distribution function follows by
  integrating the density in polar coordinates.
  (iii) $P_n - P_1 = [D, n - 1] = (n - 1)[D/(n - 1), 1]$, and $D/(n - 1)$ has the
  law of a single step, whose direction is uniform by (i).
\end{proof}

An isotropic upward chain therefore reaches sideways in proportion to its
number of segments, not to its square root.  The stability of the Cauchy law
is, on linkages, the statement that uniformly random upward directions remain
uniformly random when segments are added end to end.

\subsection{Maps That Change Volume}
\label{subsec:volume-maps}

\begin{proposition}[Linear maps]
  \label{prop:volume-linear}
  For $T \in GL_n(\C)$, acting on linkages by $\Lambda(z) \mapsto \Lambda(Tz)$, and every
  measurable family $\mathcal M$,
  \[
    m(T\mathcal M) \;=\; \abs{\det T}^2\,m(\mathcal M).
  \]
  \begin{enumerate}[label=(\roman*)]
    \item Unitary maps, among them the twist, the reversal and the permutations
      of the vertices, preserve both $m$ and $\gamma$.
    \item The binomial transform $B_b$ of Proposition~\ref{prop:moebius-linear}
      has determinant $1$.  It preserves the volume of every measurable family,
      although it is not unitary and does not preserve $\gamma$.
    \item $\det M_A = (ad - bc)^{n(n-1)/2}$, so $M_A$ preserves volume exactly when
      $\abs{ad - bc} = 1$.  In particular $SL_2(\C)$ acts on linkages by
      volume-preserving linear maps that carry spirals to spirals.
  \end{enumerate}
\end{proposition}
\begin{proof}
  As a real linear map of $\R^{2n}$, $T$ has determinant $\abs{\det T}^2$, because its
  eigenvalues are those of $T$ together with their conjugates.  The change of
  variables for linear maps \cite{Fol99} gives the formula.  (i) Unitary maps
  preserve $\norm z$.  (ii) $B_b$ is lower triangular with ones on the diagonal,
  and $\norm{B_be_1} > 1$.  (iii) By Proposition~\ref{prop:moebius-linear}(ii),
  $A \mapsto \det M_A$ is a polynomial homomorphism $GL_2(\C) \to \C^*$.  It is trivial on
  $SL_2(\C)$, which equals its commutator subgroup, so it factors through
  $\det A$, as a polynomial homomorphism $\C^* \to \C^*$, that is, a power $t \mapsto t^N$.
  For $A = \lambda I$, $M_A = \lambda^{n-1}I_n$ has determinant $\lambda^{n(n-1)} = (\lambda^2)^N$, so
  $N = n(n - 1)/2$.
\end{proof}

\begin{proposition}[Vertexwise maps]
  \label{prop:volume-vertexwise}
  Let $F : U \to V$ be a $C^1$ diffeomorphism between open subsets of $\C$, acting on
  the linkages with all vertices in $U$ vertex by vertex.  Then for every
  measurable $f \geq 0$,
  \[
    \int_{\Lambda(V^n)}f\,dm \;=\; \int_{\Lambda(U^n)}f\bigl(\Lambda(F(z_1), \ldots, F(z_n))\bigr)
    \prod_{k=1}^n\abs{J_F(z_k)}\,dm, \qquad J_F = \abs{F_z}^2 - \abs{F_{\bar z}}^2 .
  \]
  For conformal (holomorphic) $F$ the weight is $\prod_k\abs{F'(z_k)}^2$.  The map preserves
  the volume of every measurable family if and only if $\abs{J_F} \equiv 1$.  If $U$ is
  connected, the holomorphic vertexwise maps that preserve volume are exactly the
  motions of $\G$, $F(z) = e^{i\vartheta}z + c$, and the antiholomorphic ones are the
  reflections in vertical planes, $F(z) = e^{i\vartheta}\bar z + c$, which are improper
  motions and lie outside $\G$.
\end{proposition}
\begin{proof}
  The map $z \mapsto (F(z_k))_k$ is a product of diffeomorphisms, so its Jacobian is
  block diagonal, with blocks the real Jacobians $J_F(z_k)$ of
  $v \mapsto F_zv + F_{\bar z}\bar v$; apply the change of variables formula
  \cite{Fol99}.  If $\abs{J_F(a)} \neq 1$, then by continuity the families of
  linkages with all vertices in a small disc about $a$ change volume.  A
  holomorphic $F'$ of constant modulus on a connected set is constant, so
  $F' = e^{i\vartheta}$.  If $F$ is antiholomorphic, $\bar F$ is holomorphic with
  $\abs{J_F} = \abs{(\bar F)'}^2$, and the same argument applies to $\bar F$.
\end{proof}

Among vertexwise maps, conformality and preservation of volume are
independent.  Area-preserving shears of the plane preserve the volume of
linkages but are not conformal, and $z \mapsto 2z$ is conformal but multiplies
volumes by $4^n$.  Among holomorphic maps, the group $\G$ is exactly where the two
meet.

\begin{proposition}[Rules]
  \label{prop:volume-rules}
  For a holomorphic rule $f$ (Definition~\ref{def:extension}), the shift map
  $\Phi_f$ has real Jacobian $\abs{\partial f/\partial z_1}^2$.  In particular, the reversible
  polynomial rules $f = az_1 + g(z_2, \ldots, z_n)$ of
  Proposition~\ref{prop:rules}(iii) multiply the volume of every measurable
  family of linkages by $\abs a^2$, and preserve it exactly when $\abs a = 1$.  For
  $n = 2$ these are the volume-preserving complex Hénon maps.
\end{proposition}
\begin{proof}
  Expanding along the first column, the complex Jacobian matrix of
  $\Phi_f(z) = (z_2, \ldots, z_n, f(z))$ has determinant $(-1)^{n+1}\,\partial f/\partial z_1$.  The
  real Jacobian is its squared modulus, as in
  Proposition~\ref{prop:volume-linear}.  For the
  reversible rules $\Phi_f$ is a bijection, by Proposition~\ref{prop:rules}(iii),
  and the change of variables formula applies.
\end{proof}

\begin{remark}[Infinite linkages and null families]
  \label{rem:infinite-volume}
  There is no volume on infinite linkages.  On an infinite-dimensional
  separable Hilbert space such as $\ell^2$, a Borel measure that is invariant
  under translations and finite on some ball is zero.  The ball of radius
  $\rho$ about $0$ contains the infinitely many disjoint balls of radius $\rho/4$ about
  the points $\frac\rho2e_k$, which are translates of one another and so have
  equal measure, necessarily zero; and countably many balls of radius $\rho/4$
  cover the space.  The Gaussian
  measures survive in another form.  The product of standard Gaussians is a
  probability measure on all sequences, but it gives $\ell^2$ measure zero, since
  $\sum_k\abs{z_k}^2 = \infty$ almost surely; random infinite linkages belong to
  abstract Wiener spaces \cite{Bog98}.

  In the other direction, the closed linkages ($z_n = z_1$), the spirals (for
  $n \geq 3$; for $n = 2$ every linkage with $z_1 \neq 0$ is the spiral
  $z_1\mathbf h_{z_2/z_1}$), the linkages with a vertical segment and the walls of
  \S\ref{sec:multivalued} are families of volume zero.  To integrate over them
  one uses their own Lebesgue measures through their parametrizations; the
  closed linkages, for example, carry the volume of $\C^{n-1}$ in the
  coordinates $z_1, \ldots, z_{n-1}$.
\end{remark}

\section{Differential Equations as Linkage Evolutions}
\label{sec:odes}

A solution of a differential equation is a motion of linkages: the initial
linkage moves as the system dictates.  For a general system on $\C^n$ this is
only a picture of the state.  It becomes informative when the equation
respects the structure of linkages: when the order of the vertices means
something (derivatives, or time steps), when each plane carries a complex
structure, or when the dynamics sees only relative positions and the overall
phase.  This section develops these cases.

The jet linkage of an equation of order $n$ moves by the shift map of
\S\ref{sec:functions}.  For linear equations the modes are spirals, and the
binomial transform of \S\ref{sec:spiral-set} is the gauge by exponentials
(\S\ref{subsec:ode-linear}).  Abel's identity is Liouville's theorem for
families of jet linkages, and Hamiltonian evolutions preserve the volume of
\S\ref{sec:integration} and satisfy Gromov's non-squeezing
(\S\ref{subsec:ode-volume}).  Two evolutions are native to linkages
(\S\ref{subsec:native-flows}).  The heat flow first flattens every linkage
into a vertical plane, for generic data in the shape of a half-wave and in
general in the shape of the first Neumann mode present.  The length-shortening
flow carries every linkage to the straight one, with a linearization that is
not complex-linear.  At a pole, the jet linkage turns toward the spiral at
infinity (\S\ref{subsec:blowup}).  The kinematics of a moving linkage is that
of \S\ref{sec:holonomy}: its rotation about the axis, its horizontal motion and
its holonomy.

The ingredients are classical: linear equations and Abel's formula
\cite{CL55}, Liouville's theorem \cite{Arn89}, non-squeezing
\cite{Gro85, MS98}.  The linkage reading is new.

\subsection{Three Readings}
\label{subsec:readings}

\begin{definition}[State, phase, jet and sample linkages]
  \label{def:readings}
  \begin{enumerate}[label=(\roman*)]
    \item The \emph{state linkage} of a solution $z(t)$ of a system $\dot z = F(t, z)$ on
      $\C^n$ is $\Lambda(z(t))$.  For a Hamiltonian system on $\R^{2n}$ with
      coordinates $(q, p)$, the \emph{phase linkage} has vertices $z_k = q_k + ip_k$.
      Each plane $\Pi_k$ is then the phase plane of one degree of freedom, and the
      symplectic form $\sum_kdq_k \wedge dp_k$ is the sum of the area forms of the
      planes.
    \item Let $y$ solve a scalar equation of order $n$.  Its \emph{jet linkage} is
      \[
        J_y(t) \;=\; \bigl(y(t), y'(t), \ldots, y^{(n-1)}(t)\bigr),
      \]
      so the $k$-th vertex holds the derivative of order $k - 1$.
    \item The \emph{sample linkage} of $y$ with step $h > 0$ is
      $S^h_y(t) = (y(t), y(t + h), \ldots, y(t + (n - 1)h))$.
  \end{enumerate}
\end{definition}

A real solution gives a flat linkage, with every vertex on the real axis of its
plane and the whole linkage in one vertical plane.  To see the linkage in
space one takes complex solutions, or pairs coordinates as in (i).

\begin{proposition}[Jets move by the shift map]
  \label{prop:jet-shift}
  If $y$ solves $y^{(n)} = f(y, y', \ldots, y^{(n-1)})$, then its jet linkage solves
  \[
    \dot x \;=\; \Phi_f(x) \;=\; (x_2, \ldots, x_n, f(x)),
  \]
  where $\Phi_f$ is the shift map of the rule $f$ (Definition~\ref{def:extension}).
  The same rule $f$ thus drives two dynamics.  The orbit linkage of
  \S\ref{sec:functions} applies $\Phi_f$ as a map, adding vertices; the jet
  linkage follows $\Phi_f$ as a vector field, moving the vertices.  For
  $y' = g(y)$ with flow $\varphi_t$, the sample linkage $S^h_y(t)$ consists of the first $n$
  vertices of the orbit linkage of $y(t)$ under the rule $\varphi_h$.
\end{proposition}
\begin{proof}
  $\frac d{dt}y^{(k-1)} = y^{(k)}$ for $k < n$, and $\frac d{dt}y^{(n-1)} = f(J_y)$.  For the last
  statement, $y(t + kh) = \varphi_h^k(y(t))$.
\end{proof}

\subsection{Linear Equations: Spirals as Modes}
\label{subsec:ode-linear}

Consider the equation $y^{(n)} = \sum_{j<n}a_jy^{(j)}$ with constant coefficients.  Its
characteristic polynomial is $p(\lambda) = \lambda^n - \sum_{j<n}a_j\lambda^j$, and with its companion
matrix $C$ the jet linkages satisfy $\dot J_y = CJ_y$.

\begin{proposition}[Spiral modes]
  \label{prop:spiral-modes}
  \begin{enumerate}[label=(\roman*)]
    \item $C\mathbf h_\lambda = \lambda\mathbf h_\lambda$ when $p(\lambda) = 0$.  If the roots
      $\lambda_1, \ldots, \lambda_n$ are distinct, then every jet linkage is
      \[
        J_y(t) \;=\; \sum_jc_je^{\lambda_jt}\,\mathbf h_{\lambda_j}.
      \]
      Each mode is a spiral whose ratio is a characteristic root.  It turns
      rigidly about the axis at the rate $\Im\lambda_j$ and is scaled horizontally by
      $e^{t\Re\lambda_j}$.  A root of multiplicity $m$ contributes the modes
      $e^{\lambda t}\sum_{i=0}^r\frac{t^{r-i}}{(r - i)!}\,\frac1{i!}\,\partial_\lambda^i\mathbf h_\lambda$, $r < m$.
    \item The sample linkages are $S^h_y(t) = \sum_jc_je^{\lambda_jt}\,\mathbf h_{e^{\lambda_jh}}$ for distinct
      roots: spirals whose ratios are the multipliers $e^{\lambda_jh}$.  For any roots,
      $S^h_y(t + h) = \Phi_g(S^h_y(t))$ for the linear rule $g$ whose characteristic
      polynomial is $\prod_j(\mu - e^{\lambda_jh})$.
    \item If $\lambda_1$ is a simple root whose real part exceeds those of all other
      roots, and $c_1 \neq 0$, then the shape of the jet linkage converges to the
      dominant spiral:
      \[
        d_{FS}\bigl([J_y(t)], [\mathbf h_{\lambda_1}]\bigr) \;=\; O\bigl(t^{m-1}e^{-(\Re\lambda_1 - \Re\lambda_2)t}\bigr),
      \]
      where $\lambda_2$ is a root of next largest real part, of the largest
      multiplicity $m$ among those.
    \item \emph{(Exponential gauge.)}  $J_{e^{bt}u}(t) = e^{bt}B_bJ_u(t)$, where $B_b$ is the
      binomial transform of Proposition~\ref{prop:moebius-linear}, and the
      companion matrix of $p(\lambda - b)$ is $bI + B_bCB_b^{-1}$.  Multiplying solutions
      by $e^{bt}$ acts on jet linkages by the binomial transform, and shifts
      every root, that is every spiral ratio, by $b$.
  \end{enumerate}
\end{proposition}
\begin{proof}
  (i) The last row of $C\mathbf h_\lambda$ is $\sum_ja_j\lambda^j = \lambda^n$ exactly when $p(\lambda) = 0$, and
  the other rows give $\lambda^k$.  The solutions $e^{\lambda_jt}$ have jets
  $e^{\lambda_jt}\mathbf h_{\lambda_j}$, and by the Vandermonde determinant these span.  For a root
  of multiplicity $m$, $t^re^{\lambda t}/r!$ is a solution for $r < m$, and its
  $k$-th derivative is $\partial_\lambda^r(\lambda^ke^{\lambda t})/r!$, which by Leibniz is the stated
  combination.
  (ii) $y(t + kh) = \sum_jc_je^{\lambda_jt}(e^{\lambda_jh})^k$.  Each solution of the equation
  satisfies the recurrence $\prod_j(E - e^{\lambda_jh})y = 0$, where $E$ is the shift by $h$,
  since $(E - e^{\lambda h})$ annihilates $t^re^{\lambda t}$ modulo lower powers of $t$.
  (iii) $J_y(t) = c_1e^{\lambda_1t}(\mathbf h_{\lambda_1} + O(t^{m-1}e^{-(\Re\lambda_1 - \Re\lambda_2)t}))$, and the
  Fubini--Study distance of $[\mathbf h + w]$ from $[\mathbf h]$ is $O(\norm w)$.
  (iv) Leibniz: $(e^{bt}u)^{(k)} = e^{bt}\sum_j\binom kjb^{k-j}u^{(j)}$, which is the first
  statement.  If $\dot J_u = CJ_u$, then $x = e^{bt}B_bJ_u$ satisfies
  $\dot x = (bI + B_bCB_b^{-1})x$.  On the other hand $(D - \lambda - b)(e^{bt}u) = e^{bt}(D - \lambda)u$,
  so $e^{bt}u$ solves the equation with characteristic polynomial $p(\lambda - b)$, and its
  jet $x$ also satisfies $\dot x = C'x$, with $C'$ the companion matrix of $p(\lambda - b)$.
  The jets of the solutions at a fixed time fill $\C^n$, so $C' = bI + B_bCB_b^{-1}$.
\end{proof}

For real coefficients the complex roots come in conjugate
pairs.  A real solution is then the sum of the modes $\mathbf h_\lambda$ and $\mathbf h_{\bar\lambda}$, which
turn in opposite senses about the axis, and its jet linkage stays flat.

\subsection{Volume, Liouville and Non-Squeezing}
\label{subsec:ode-volume}

\begin{proposition}[Abel and Liouville on linkages]
  \label{prop:abel-liouville}
  \begin{enumerate}[label=(\roman*)]
    \item Let the coefficients $a_j(t)$ be continuous, and let $y_1, \ldots, y_n$ solve
      $y^{(n)} = \sum_{j<n}a_j(t)y^{(j)}$.  Their Wronskian is the complex volume of their
      jet linkages, and
      \[
        W(t) \;=\; \det\bigl(J_{y_1}(t), \ldots, J_{y_n}(t)\bigr) \;=\; W(t_0)\exp\int_{t_0}^ta_{n-1}.
      \]
      The evolution of jet linkages from time $t_0$ to $t$ multiplies the volume of
      every measurable family by $\exp\bigl(2\Re\int_{t_0}^ta_{n-1}\bigr)$.
    \item If $f$ is holomorphic, then the flow of $\dot x = \Phi_f(x)$ changes volume
      at the rate $2\Re\,\partial f/\partial x_n$.  A family $\mathcal M$ moved by the flow satisfies
      \[
        \frac d{dt}\,m(\mathcal M_t) \;=\; \int_{\mathcal M_t}2\Re\frac{\partial f}{\partial x_n}\,dm .
      \]
      The map $\Phi_f$ changes volume through the first vertex
      (Proposition~\ref{prop:volume-rules}); the vector field $\Phi_f$ changes it
      through the last.
    \item The flow of a Hamiltonian system preserves the volume of every
      measurable family of phase linkages.  It also preserves, for every
      oriented surface of phase linkages, the sum of the signed areas of its
      projections to the planes $\Pi_k$.
  \end{enumerate}
\end{proposition}
\begin{proof}
  (i) Abel's formula \cite{CL55}: $\dot W = (\operatorname{tr}C(t))W$, and the trace of the
  companion matrix is $a_{n-1}$.  The flow map is the linear map with complex
  determinant $W(t)/W(t_0)$, and Proposition~\ref{prop:volume-linear} gives the
  factor $\abs{W(t)/W(t_0)}^2$.
  (ii) The real divergence of a holomorphic vector field $F$ is $2\Re\operatorname{tr}DF$, and
  $\operatorname{tr}D\Phi_f = \partial f/\partial x_n$, since the shift part has zero diagonal.  Liouville's
  formula for the derivative of a moving volume \cite{Arn89} gives the rest.
  (iii) Hamiltonian flows preserve $\omega = \sum_kdq_k \wedge dp_k$ and hence
  $\omega^n/n!$, which is Lebesgue measure \cite{Arn89}.  Integrating $\omega$ over a
  surface gives the sum of the signed areas of its projections to the planes,
  the integral invariant of Poincaré.
\end{proof}

\begin{remark}[Non-squeezing]
  \label{rem:nonsqueezing}
  Preservation of volume allows a family of linkages to be squeezed in one
  plane and spread in the others.  The map that halves the first vertex and
  stretches the others to compensate preserves volume, and it confines the first
  vertex of every linkage of the ball $\norm z < R$ to the disc of radius $R/2$.
  Hamiltonian evolutions cannot do this.  By Gromov's non-squeezing theorem
  \cite{Gro85}, no symplectic embedding maps the ball $\norm z < R$ into the
  family $\{\abs{z_1} < r\}$ when $r < R$: no Hamiltonian evolution can confine one
  vertex of every linkage of the ball to a disc smaller than the ball's
  radius.  For linear symplectic maps $S$ this is elementary \cite{MS98}: the
  first vertices of $S(\{\norm z < R\})$ fill an ellipse in $\Pi_1$ of area at least
  $\pi R^2$.  We checked this numerically for $300$ random linear symplectic maps:
  the smallest area found was $1.033\,\pi R^2$.
\end{remark}

\subsection{Flows Native to Linkages}
\label{subsec:native-flows}

Two functionals of a linkage give natural evolutions.  One is the horizontal
energy $E(z) = \frac12\sum_k\abs{\delta_k}^2$; the other is the length
$L(z) = \sum_k\ell_k = \sum_k(1 + \abs{\delta_k}^2)^{1/2}$.  We take their gradient flows for the real inner
product $\Re\ip zw$, with free ends unless the ends are pinned.  Both flows commute
with $\G$, so \S\ref{sec:holonomy} describes their rotation and holonomy, and
both keep the centroid fixed when the ends are free.

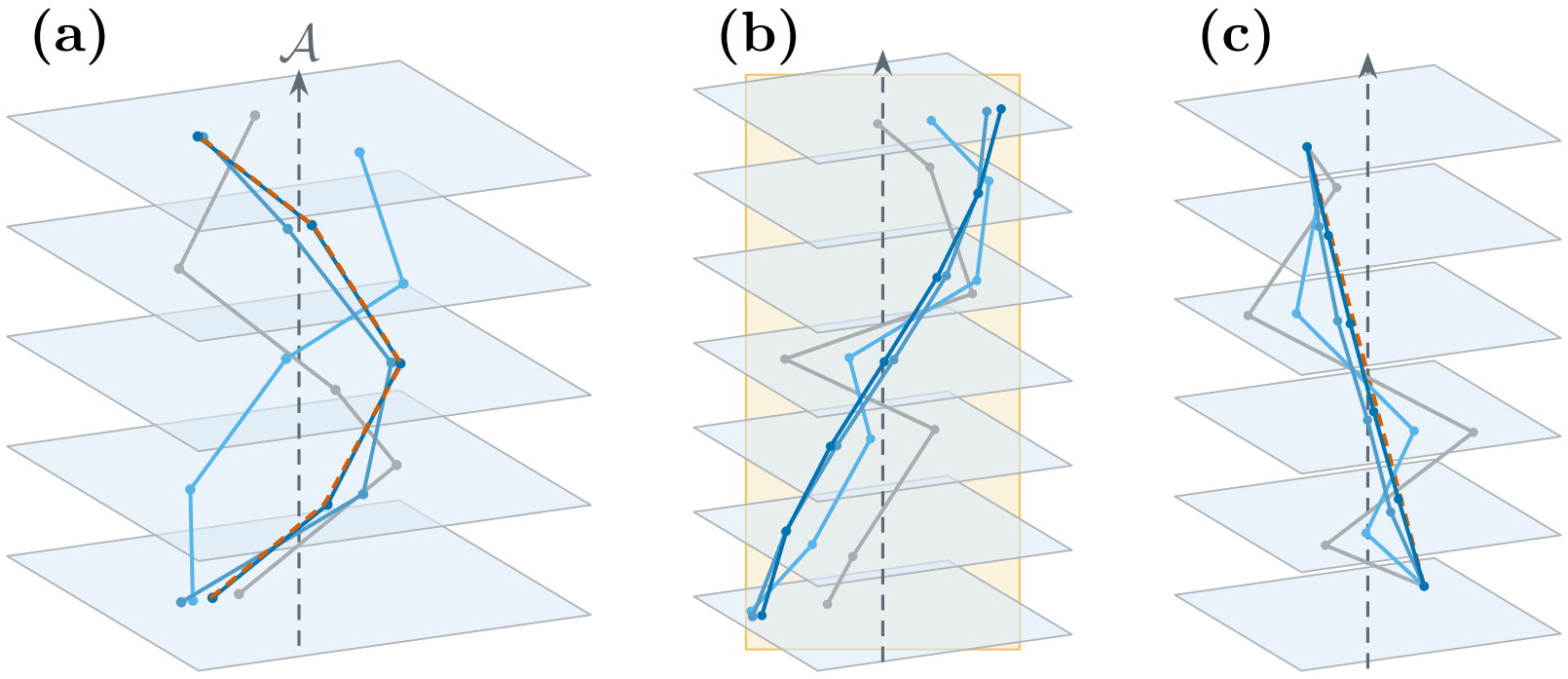
\begin{figure}[!t]
  \centering
\begin{tikzpicture}[line join=round]
\path[lkplanefill] (0.682,1.325) -- (-1.982,0.945) -- (-0.682,0.167) -- (1.982,0.546) -- cycle;
\path[lkplanefill] (0.682,2.071) -- (-1.982,1.691) -- (-0.682,0.912) -- (1.982,1.292) -- cycle;
\path[lkplanefill] (0.682,2.817) -- (-1.982,2.437) -- (-0.682,1.658) -- (1.982,2.038) -- cycle;
\path[lkplanefill] (0.682,3.563) -- (-1.982,3.183) -- (-0.682,2.404) -- (1.982,2.784) -- cycle;
\path[lkplanefill] (0.682,4.309) -- (-1.982,3.929) -- (-0.682,3.15) -- (1.982,3.53) -- cycle;
\draw[lkaxis, -{Stealth[length=1.8mm,width=1.3mm]}] (0,0.336) -- (0,4.252);
\node[lklab, lkgray, anchor=south] at (0,4.252) {$\mathcal A$};
\draw[lkgray!55, line width=0.75pt] (-0.408,0.688) -- (0.663,1.564) -- (0.248,2.074) -- (-0.815,2.897) -- (-0.298,3.938);
\node[circle, fill=lkgray!55, inner sep=0pt, minimum size=2.0pt] at (-0.408,0.688) {};
\node[circle, fill=lkgray!55, inner sep=0pt, minimum size=2.0pt] at (0.663,1.564) {};
\node[circle, fill=lkgray!55, inner sep=0pt, minimum size=2.0pt] at (0.248,2.074) {};
\node[circle, fill=lkgray!55, inner sep=0pt, minimum size=2.0pt] at (-0.815,2.897) {};
\node[circle, fill=lkgray!55, inner sep=0pt, minimum size=2.0pt] at (-0.298,3.938) {};
\draw[lksky, line width=0.75pt] (-0.721,0.643) -- (-0.738,1.398) -- (-0.087,2.285) -- (0.709,2.795) -- (0.412,3.687);
\node[circle, fill=lksky, inner sep=0pt, minimum size=2.0pt] at (-0.721,0.643) {};
\node[circle, fill=lksky, inner sep=0pt, minimum size=2.0pt] at (-0.738,1.398) {};
\node[circle, fill=lksky, inner sep=0pt, minimum size=2.0pt] at (-0.087,2.285) {};
\path[fill=lkorange, fill opacity=0.13, draw=lkorange!60, line width=0.4pt] (4.895,0.312) -- (3.035,0.312) -- (3.035,4.214) -- (4.895,4.214) -- cycle;
\node[circle, fill=lksky, inner sep=0pt, minimum size=2.0pt] at (0.709,2.795) {};
\node[circle, fill=lksky, inner sep=0pt, minimum size=2.0pt] at (0.412,3.687) {};
\draw[lkblue!70, line width=0.75pt] (-0.8,0.632) -- (0.436,1.366) -- (0.628,2.259) -- (-0.076,3.167) -- (-0.651,3.79);
\node[circle, fill=lkblue!70, inner sep=0pt, minimum size=2.0pt] at (-0.8,0.632) {};
\node[circle, fill=lkblue!70, inner sep=0pt, minimum size=2.0pt] at (0.436,1.366) {};
\node[circle, fill=lkblue!70, inner sep=0pt, minimum size=2.0pt] at (0.628,2.259) {};
\node[circle, fill=lkblue!70, inner sep=0pt, minimum size=2.0pt] at (-0.076,3.167) {};
\node[circle, fill=lkblue!70, inner sep=0pt, minimum size=2.0pt] at (-0.651,3.79) {};
\draw[lkblue, line width=0.75pt] (-0.587,0.662) -- (0.193,1.295) -- (0.689,2.253) -- (0.087,3.193) -- (-0.688,3.795);
\node[circle, fill=lkblue, inner sep=0pt, minimum size=2.0pt] at (-0.587,0.662) {};
\node[circle, fill=lkblue, inner sep=0pt, minimum size=2.0pt] at (0.193,1.295) {};
\node[circle, fill=lkblue, inner sep=0pt, minimum size=2.0pt] at (0.689,2.253) {};
\node[circle, fill=lkblue, inner sep=0pt, minimum size=2.0pt] at (0.087,3.193) {};
\node[circle, fill=lkblue, inner sep=0pt, minimum size=2.0pt] at (-0.688,3.795) {};
\draw[lkverm, line width=0.8pt, dash pattern=on 2.5pt off 1.5pt] (-0.602,0.66) -- (0.173,1.299) -- (0.696,2.25) -- (0.098,3.19) -- (-0.685,3.799);
\node[lkpanel] at (-1.982,4.809) {(a)};
\path[lkplanefill] (4.407,0.917) -- (2.682,0.671) -- (3.523,0.167) -- (5.249,0.413) -- cycle;
\path[lkplanefill] (4.407,1.491) -- (2.682,1.245) -- (3.523,0.74) -- (5.249,0.986) -- cycle;
\path[lkplanefill] (4.407,2.065) -- (2.682,1.819) -- (3.523,1.314) -- (5.249,1.56) -- cycle;
\path[lkplanefill] (4.407,2.639) -- (2.682,2.392) -- (3.523,1.888) -- (5.249,2.134) -- cycle;
\path[lkplanefill] (4.407,3.212) -- (2.682,2.966) -- (3.523,2.462) -- (5.249,2.708) -- cycle;
\path[lkplanefill] (4.407,3.786) -- (2.682,3.54) -- (3.523,3.035) -- (5.249,3.282) -- cycle;
\path[lkplanefill] (4.407,4.36) -- (2.682,4.114) -- (3.523,3.609) -- (5.249,3.855) -- cycle;
\draw[lkaxis, -{Stealth[length=1.8mm,width=1.3mm]}] (3.965,0.226) -- (3.965,4.386);
\draw[lkgray!55, line width=0.75pt] (3.589,0.618) -- (3.761,0.943) -- (4.318,1.805) -- (3.3,2.283) -- (4.574,2.727) -- (4.285,3.586) -- (3.93,3.881);
\node[circle, fill=lkgray!55, inner sep=0pt, minimum size=1.8pt] at (3.589,0.618) {};
\node[circle, fill=lkgray!55, inner sep=0pt, minimum size=1.8pt] at (3.761,0.943) {};
\node[circle, fill=lkgray!55, inner sep=0pt, minimum size=1.8pt] at (4.318,1.805) {};
\node[circle, fill=lkgray!55, inner sep=0pt, minimum size=1.8pt] at (3.3,2.283) {};
\node[circle, fill=lkgray!55, inner sep=0pt, minimum size=1.8pt] at (4.574,2.727) {};
\node[circle, fill=lkgray!55, inner sep=0pt, minimum size=1.8pt] at (4.285,3.586) {};
\node[circle, fill=lkgray!55, inner sep=0pt, minimum size=1.8pt] at (3.93,3.881) {};
\draw[lksky, line width=0.75pt] (3.07,0.571) -- (3.486,1.024) -- (3.882,1.742) -- (3.737,2.293) -- (4.603,2.816) -- (4.686,3.492) -- (4.294,3.903);
\node[circle, fill=lksky, inner sep=0pt, minimum size=1.8pt] at (3.07,0.571) {};
\node[circle, fill=lksky, inner sep=0pt, minimum size=1.8pt] at (3.486,1.024) {};
\node[circle, fill=lksky, inner sep=0pt, minimum size=1.8pt] at (3.882,1.742) {};
\node[circle, fill=lksky, inner sep=0pt, minimum size=1.8pt] at (3.737,2.293) {};
\node[circle, fill=lksky, inner sep=0pt, minimum size=1.8pt] at (4.603,2.816) {};
\node[circle, fill=lksky, inner sep=0pt, minimum size=1.8pt] at (4.686,3.492) {};
\node[circle, fill=lksky, inner sep=0pt, minimum size=1.8pt] at (4.294,3.903) {};
\draw[lkblue!70, line width=0.75pt] (3.081,0.534) -- (3.304,1.11) -- (3.653,1.696) -- (4.04,2.279) -- (4.397,2.849) -- (4.61,3.409) -- (4.672,3.965);
\node[circle, fill=lkblue!70, inner sep=0pt, minimum size=1.8pt] at (3.081,0.534) {};
\node[circle, fill=lkblue!70, inner sep=0pt, minimum size=1.8pt] at (3.304,1.11) {};
\node[circle, fill=lkblue!70, inner sep=0pt, minimum size=1.8pt] at (3.653,1.696) {};
\node[circle, fill=lkblue!70, inner sep=0pt, minimum size=1.8pt] at (4.04,2.279) {};
\node[circle, fill=lkblue!70, inner sep=0pt, minimum size=1.8pt] at (4.397,2.849) {};
\node[circle, fill=lkblue!70, inner sep=0pt, minimum size=1.8pt] at (4.61,3.409) {};
\node[circle, fill=lkblue!70, inner sep=0pt, minimum size=1.8pt] at (4.672,3.965) {};
\draw[lkblue, line width=0.75pt] (3.144,0.542) -- (3.311,1.116) -- (3.61,1.691) -- (3.975,2.265) -- (4.333,2.837) -- (4.615,3.409) -- (4.769,3.982);
\node[circle, fill=lkblue, inner sep=0pt, minimum size=1.8pt] at (3.144,0.542) {};
\node[circle, fill=lkblue, inner sep=0pt, minimum size=1.8pt] at (3.311,1.116) {};
\node[circle, fill=lkblue, inner sep=0pt, minimum size=1.8pt] at (3.61,1.691) {};
\node[circle, fill=lkblue, inner sep=0pt, minimum size=1.8pt] at (3.975,2.265) {};
\node[circle, fill=lkblue, inner sep=0pt, minimum size=1.8pt] at (4.333,2.837) {};
\node[circle, fill=lkblue, inner sep=0pt, minimum size=1.8pt] at (4.615,3.409) {};
\node[circle, fill=lkblue, inner sep=0pt, minimum size=1.8pt] at (4.769,3.982) {};
\node[lkpanel] at (2.682,4.809) {(b)};
\path[lkplanefill] (7.711,0.933) -- (5.949,0.682) -- (6.808,0.167) -- (8.57,0.418) -- cycle;
\path[lkplanefill] (7.711,1.602) -- (5.949,1.351) -- (6.808,0.836) -- (8.57,1.087) -- cycle;
\path[lkplanefill] (7.711,2.272) -- (5.949,2.02) -- (6.808,1.505) -- (8.57,1.757) -- cycle;
\path[lkplanefill] (7.711,2.941) -- (5.949,2.69) -- (6.808,2.175) -- (8.57,2.426) -- cycle;
\path[lkplanefill] (7.711,3.61) -- (5.949,3.359) -- (6.808,2.844) -- (8.57,3.095) -- cycle;
\path[lkplanefill] (7.711,4.28) -- (5.949,4.029) -- (6.808,3.514) -- (8.57,3.765) -- cycle;
\draw[lkaxis, -{Stealth[length=1.8mm,width=1.3mm]}] (7.259,0.181) -- (7.259,4.365);
\draw[lkverm, line width=0.8pt, dash pattern=on 2.5pt off 1.5pt] (7.642,0.741) -- (7.483,1.337) -- (7.324,1.934) -- (7.165,2.531) -- (7.006,3.127) -- (6.847,3.724);
\draw[lkgray!55, line width=0.75pt] (7.642,0.741) -- (6.971,1.019) -- (7.976,1.786) -- (6.446,2.579) -- (7.048,3.448) -- (6.847,3.724);
\node[circle, fill=lkgray!55, inner sep=0pt, minimum size=1.8pt] at (7.642,0.741) {};
\node[circle, fill=lkgray!55, inner sep=0pt, minimum size=1.8pt] at (6.971,1.019) {};
\node[circle, fill=lkgray!55, inner sep=0pt, minimum size=1.8pt] at (7.976,1.786) {};
\node[circle, fill=lkgray!55, inner sep=0pt, minimum size=1.8pt] at (6.446,2.579) {};
\node[circle, fill=lkgray!55, inner sep=0pt, minimum size=1.8pt] at (7.048,3.448) {};
\node[circle, fill=lkgray!55, inner sep=0pt, minimum size=1.8pt] at (6.847,3.724) {};
\draw[lksky, line width=0.75pt] (7.642,0.741) -- (7.247,1.101) -- (7.574,1.796) -- (6.774,2.592) -- (6.918,3.338) -- (6.847,3.724);
\node[circle, fill=lksky, inner sep=0pt, minimum size=1.8pt] at (7.642,0.741) {};
\node[circle, fill=lksky, inner sep=0pt, minimum size=1.8pt] at (7.247,1.101) {};
\node[circle, fill=lksky, inner sep=0pt, minimum size=1.8pt] at (7.574,1.796) {};
\node[circle, fill=lksky, inner sep=0pt, minimum size=1.8pt] at (6.774,2.592) {};
\node[circle, fill=lksky, inner sep=0pt, minimum size=1.8pt] at (6.918,3.338) {};
\node[circle, fill=lksky, inner sep=0pt, minimum size=1.8pt] at (6.847,3.724) {};
\draw[lkblue!70, line width=0.75pt] (7.642,0.741) -- (7.415,1.244) -- (7.257,1.869) -- (7.054,2.543) -- (6.929,3.181) -- (6.847,3.724);
\node[circle, fill=lkblue!70, inner sep=0pt, minimum size=1.8pt] at (7.642,0.741) {};
\node[circle, fill=lkblue!70, inner sep=0pt, minimum size=1.8pt] at (7.415,1.244) {};
\node[circle, fill=lkblue!70, inner sep=0pt, minimum size=1.8pt] at (7.257,1.869) {};
\node[circle, fill=lkblue!70, inner sep=0pt, minimum size=1.8pt] at (7.054,2.543) {};
\node[circle, fill=lkblue!70, inner sep=0pt, minimum size=1.8pt] at (6.929,3.181) {};
\node[circle, fill=lkblue!70, inner sep=0pt, minimum size=1.8pt] at (6.847,3.724) {};
\draw[lkblue, line width=0.75pt] (7.642,0.741) -- (7.467,1.332) -- (7.299,1.926) -- (7.14,2.523) -- (6.991,3.123) -- (6.847,3.724);
\node[circle, fill=lkblue, inner sep=0pt, minimum size=1.8pt] at (7.642,0.741) {};
\node[circle, fill=lkblue, inner sep=0pt, minimum size=1.8pt] at (7.467,1.332) {};
\node[circle, fill=lkblue, inner sep=0pt, minimum size=1.8pt] at (7.299,1.926) {};
\node[circle, fill=lkblue, inner sep=0pt, minimum size=1.8pt] at (7.14,2.523) {};
\node[circle, fill=lkblue, inner sep=0pt, minimum size=1.8pt] at (6.991,3.123) {};
\node[circle, fill=lkblue, inner sep=0pt, minimum size=1.8pt] at (6.847,3.724) {};
\node[lkpanel] at (5.949,4.809) {(c)};
\end{tikzpicture}
  \caption{Differential equations as linkage evolutions
    (Section~\ref{sec:odes}).  Snapshots from gray to blue.  (a) The jet linkage
    of a linear equation of order $5$ with roots
    $0.2 + i, -0.3 - 0.6i, -0.6 + 0.4i, -0.9 + 1.5i, -1.2 - 1.2i$ at
    $t = 0, 1.5, 4, 9$, normalized in size and turned so that the first vertex lies
    on a fixed ray.  The shape settles onto the dominant spiral $\mathbf h_{0.2+i}$
    (dashed, vermilion; Proposition~\ref{prop:spiral-modes}(iii)).  (b) The heat
    flow at $t = 0, 0.6, 2, 6$, centred and normalized.  The shape flattens into a
    vertical plane (orange) as the half-wave $\cos(\pi(k - \frac12)/7)$
    (Proposition~\ref{prop:heat-flow}).  (c) The length-shortening flow with
    pinned ends at $t = 0, 0.4, 1.5, 6$, approaching the straight linkage (dashed;
    Theorem~\ref{thm:length-flow}).}
  \label{fig:odes}
\end{figure}

\begin{proposition}[Heat flow]
  \label{prop:heat-flow}
  The gradient flow of $E$ is the heat equation $\dot z = \Delta z$, with
  $(\Delta z)_k = z_{k+1} - 2z_k + z_{k-1}$ and $z_0 = z_1$, $z_{n+1} = z_n$.
  \begin{enumerate}[label=(\roman*)]
    \item $\frac d{dt}E = -\norm{\Delta z}^2$, and the common mode $\zeta$ is constant.
    \item $\Delta$ has the eigenvalues $-\kappa_j$, $\kappa_j = 2 - 2\cos(\pi j/n)$, with the real eigenvectors
      $v_j = (\cos(\pi j(k - \frac12)/n))_k$, $j = 0, \ldots, n - 1$, where $n \geq 3$.  Let the centred
      chain $z'$ be nonzero, and let $j \geq 1$ be the least index with a nonzero
      component along $v_j$.  Its shape converges to $[v_j]$, with
      $d_{FS} = O(e^{-(\kappa_{j+1}-\kappa_j)t})$, and $d_{FS} = 0$ if $j = n - 1$.  For generic
      data $j = 1$ and the limit is the half-wave $[v_1]$.
    \item Since $v_j$ is real, the linkage flattens into a vertical plane before it
      collapses onto the vertical line through its centroid.  The ratio of the
      two singular values of the real $n \times 2$ matrix $(\Re z', \Im z')$ is
      $O(e^{-(\kappa_{j+1}-\kappa_j)t})$, and $0$ if $j = n - 1$, while $\norm{z'}$ decays like
      $e^{-\kappa_jt}$.
  \end{enumerate}
\end{proposition}
\begin{proof}
  (i) The real gradient of $E$ is $-\Delta z$.  Then
  $\dot E = \Re\ip{-\Delta z}{\dot z} = -\norm{\Delta z}^2$, and $\sum_k(\Delta z)_k = 0$.
  (ii) These are the eigenvectors of the free-end path Laplacian (the discrete
  cosine transform).  The centred chain is
  $z'(t) = \sum_{i\geq1}c_ie^{-\kappa_it}v_i$ with $c_i \in \C$.  The $\kappa_i$ increase strictly with
  $i$, so the leading term is $c_je^{-\kappa_jt}v_j$, and the others are smaller by
  $O(e^{-(\kappa_{j+1}-\kappa_j)t})$; for $j = n - 1$ there are no others.
  (iii) $c_jv_j$ is a real vector times one complex number, so its vertices lie on
  one horizontal line through the centroid.
\end{proof}

\begin{theorem}[Length-shortening flow]
  \label{thm:length-flow}
  The gradient flow of $L$ is $\dot z_k = u_k - u_{k-1}$ with $u_k = \delta_k/\ell_k$ and
  $u_0 = u_n = 0$.  With pinned ends, $z_1$ and $z_n$ are held fixed and the
  equation is imposed for $1 < k < n$.
  \begin{enumerate}[label=(\roman*)]
    \item $L$ decreases strictly along non-constant solutions.
    \item With free ends, every solution converges to the vertical line through
      its centroid.  With pinned ends, every solution converges to the straight
      linkage $z_k = z_1 + (k - 1)s$, $s = (z_n - z_1)/(n - 1)$.  This is the unique linkage of
      least length with these ends.
    \item The linearization at the straight linkage with step $s$ and pinned ends
      has the decay rates $\kappa_j'/\ell^3$ for perturbations along $s$ and $\kappa_j'/\ell$ for
      perturbations across $s$.  Here $\ell = (1 + \abs s^2)^{1/2}$ and
      $\kappa_j' = 2 - 2\cos(\pi j/(n - 1))$, $j = 1, \ldots, n - 2$.  So for $s \neq 0$ the
      linearization is not complex-linear, and wiggles across the direction of
      tilt die out $\ell^2$ times faster than wiggles along it.
  \end{enumerate}
\end{theorem}
\begin{proof}
  The real gradient of $\ell_k$ with respect to $z_k$ is $-u_k$, and with respect to
  $z_{k+1}$ it is $u_k$, which gives the equation and $\dot L = -\norm{\dot z}^2$.  For (ii),
  $\delta \mapsto (1 + \abs\delta^2)^{1/2}$ is strictly convex with Hessian
  \[
    \frac1{\ell^3}\,\hat s\hat s^{\mathsf T} \;+\; \frac1\ell\,\bigl(I - \hat s\hat s^{\mathsf T}\bigr)
  \]
  at $\delta = s$, where $\hat s$ is the unit vector along $s$.
  \begin{itemize}
    \item \emph{Pinned ends.}  The steps are an injective linear function of the
      interior vertices.  So $L$ is strictly convex and coercive
      ($L \geq \sum_k\abs{\delta_k}$) in the interior vertices, and its unique critical point is
      its minimum.  For a coercive function, the $\omega$-limit set of a gradient
      flow consists of critical points.
    \item \emph{Free ends.}  The steps evolve by the closed system
      $\dot\delta_k = \dot z_{k+1} - \dot z_k$, the gradient flow of $L$ in $\delta$ for a constant
      positive metric, with unique critical point $\delta = 0$.  The centroid is
      constant.
  \end{itemize}
  For (iii), the Hessian of $L$ at the straight linkage is
  $D^{\mathsf T}D \otimes \mathrm{Hess}$, with $D$ the difference operator from the interior
  vertices to the steps.  $D^{\mathsf T}D$ is the Dirichlet path Laplacian, with
  eigenvalues $\kappa_j'$.
\end{proof}

\subsection{Blow-up}
\label{subsec:blowup}

\begin{proposition}[Blow-up turns the jet toward the spiral at infinity]
  \label{prop:blowup}
  Let $y$ have a pole of order $p \geq 1$ at $t_0$.  Then the jet linkage
  $J_y = (y, \ldots, y^{(n-1)})$ satisfies
  \[
    d_{FS}\bigl([J_y(t)], [e_n]\bigr) \;=\; \frac{\abs{t - t_0}}{p + n - 2} + O(\abs{t - t_0}^2) \qquad (t \to t_0),
  \]
  so its shape tends to the spiral at infinity $[e_n] = [\mathbf h_\infty]$ of
  \S\ref{sec:spiral-set}.  At every pole of a solution of Painlevé I,
  $y'' = 6y^2 + t$, the jet linkage $(y, y')$ approaches $[e_2]$ at distance
  $\abs{t - t_0}/2 + O(\abs{t - t_0}^2)$.
\end{proposition}
\begin{proof}
  If $y = c(t - t_0)^{-p}(1 + O(t - t_0))$, then
  $y^{(k)} = c(-p)(-p - 1)\cdots(-p - k + 1)(t - t_0)^{-p-k}(1 + O(t - t_0))$.  The last vertex
  dominates, and
  $\abs{y^{(n-2)}/y^{(n-1)}} = \abs{t - t_0}/(p + n - 2) + O(\abs{t - t_0}^2)$, while the earlier
  vertices are smaller by further powers of $\abs{t - t_0}$.  The sine of the
  Fubini--Study distance to $[e_n]$ is the norm of the other vertices divided
  by $\norm{J_y}$.  The poles of Painlevé I are double, with
  $y = (t - t_0)^{-2} + O((t - t_0)^2)$.
\end{proof}

The converse fails: for $y = t^{n-1}$ the shape of the jet linkage tends to $[e_n]$
as $t \to 0$, because the lower derivatives vanish there, and nothing blows up.

Figure~\ref{fig:odes} shows a jet linkage settling onto its dominant spiral,
the flattening of the heat flow and the straightening of the length flow.

\section{Random Linkages, Winding and Braids}
\label{sec:random}

A random walk in the plane, recorded level by level, is a linkage, and two
strands held under tension, such as two DNA molecules pulled by a magnetic
bead, are two linkages over the same planes.  This section puts probability
on linkages.  The corridors of \S\ref{sec:integration} that constrain finitely
many planes are cylinder sets, so random walks and Brownian motion live on
infinite linkages.  For two random strands the braid of \S\ref{sec:braids}
becomes a random variable, and a transfer operator on the universal cover of
the punctured plane computes the probability of every braid class, with or
without a thickness of the strands.  From these probabilities come the free
energy of braiding and the torque needed to turn the bead.  The measure theory, Brownian
motion and the winding laws are classical
\cite{Bil95, Don51, Spi58, Bel89, Bel91}, as are the bead--spring chain
\cite{Rou53} and the mechanics and experiments of braided DNA
\cite{Mar97, CVBC05}.  The exact finite-level probabilities, the kernel identity
that separates a linkage from a Brownian path, and the computed free energies
and torques are what the linkage picture adds.

\subsection{Cylinder Corridors and Random Linkages}
\label{subsec:cylinder}

Write $\C^\N$ for the infinite linkages of \S\ref{sec:sequences}, with the product
topology, in which a sequence converges when every vertex does.

\begin{definition}[Cylinder corridors]
  \label{def:cylinder}
  Given heights $k_1 < \cdots < k_m$ and rectangles $R_j \subset \Pi_{k_j}$, half-open as in
  Definition~\ref{def:corridor}, the
  \emph{cylinder corridor} $\{z : z_{k_j} \in R_j,\ j = 1, \ldots, m\}$ is the
  family of linkages whose vertices at these heights lie in these rectangles;
  the other vertices are free.  For finite linkages the corridors of
  Definition~\ref{def:corridor} are the cylinder corridors that constrain every
  plane.
\end{definition}

\begin{proposition}[Corridors are cylinder sets]
  \label{prop:cylinder}
  \begin{enumerate}[label=(\roman*)]
    \item The cylinder corridors of $\C^\N$ form a semiring that generates the
      Borel $\sigma$-algebra of the product topology, which is also the smallest
      $\sigma$-algebra making every vertex $z_k$ measurable.
    \item Let $\mu_n$ be probability measures on $\C^n$, consistent in the sense
      that forgetting the top vertex carries $\mu_{n+1}$ to $\mu_n$.  Then there is a
      unique probability measure on $\C^\N$ whose image under
      $z \mapsto (z_1, \ldots, z_n)$ is $\mu_n$ for every $n$; it is determined by its
      values on cylinder corridors.
    \item The volumes of Theorem~\ref{thm:volume} are not consistent in this
      sense, since the corridor of $\C^2$ that constrains only $z_1$ has infinite
      volume.  On infinite linkages one works with probability measures, in
      agreement with Remark~\ref{rem:infinite-volume}.
  \end{enumerate}
\end{proposition}
\begin{proof}
  (i) The sets that constrain finitely many vertices to open rectangles form a
  base of the product topology on the second-countable space $\C^\N$, and each
  open rectangle is a countable union of half-open ones.  So every open set is a
  countable union of cylinder corridors; conversely each cylinder corridor is
  Borel.  The
  intersection of two cylinder corridors is one, and the difference of two is a
  finite disjoint union of them, as for the corridors of
  Proposition~\ref{prop:corridors}.  (ii) is Kolmogorov's existence theorem
  \cite[\S36]{Bil95}.  (iii) is immediate.
\end{proof}

\begin{definition}[Random-walk, Gaussian and Brownian linkages]
  \label{def:random-linkage}
  A \emph{random-walk linkage} has a random first vertex $z_1$ and independent,
  identically distributed steps $\delta_k = z_{k+1} - z_k$, independent of $z_1$.  It
  is \emph{Gaussian} with parameter $\sigma > 0$ if each step has the density
  $(\pi\sigma^2)^{-1}e^{-\abs\delta^2/\sigma^2}$, so that $\mathbb E\abs{\delta_k}^2 = \sigma^2$.  A
  \emph{Brownian linkage} is the graph $\{(\Re B_t, \Im B_t, t) : t \geq 1\}$ of a
  planar Brownian motion with $\mathbb E\abs{B_t - B_u}^2 = \sigma^2\abs{t - u}$: a chain with a
  vertex in every horizontal plane above $\Pi_1$.
\end{definition}

The finite-dimensional laws of a random-walk linkage are consistent, so by
Proposition~\ref{prop:cylinder}(ii) it is a probability measure on $\C^\N$.  The
vertices of a Brownian linkage at the integer heights form a Gaussian linkage:
it is the sample linkage of Definition~\ref{def:readings} with $h = 1$.  Its
corridor probabilities at arbitrary heights $t_1 < \cdots < t_m$ are the cylinder
probabilities of Wiener measure \cite[\S37]{Bil95}, so the corridor is the
natural set for linkages in continuous height as well.

\begin{proposition}[Gaussian linkages and Rouse modes]
  \label{prop:rouse}
  Let $z$ be a Gaussian linkage on $\C^n$ with parameter $\sigma$, let $\kappa_j$ and
  $v_j$ be the eigenvalues and eigenvectors of Proposition~\ref{prop:heat-flow},
  and put $u_j = v_j/\norm{v_j}$.
  \begin{enumerate}[label=(\roman*)]
    \item Given $z_1$, the density of $z$ is $(\pi\sigma^2)^{-(n-1)}\exp\bigl(-2E(z)/\sigma^2\bigr)$,
      where $E = \frac12\sum_k\abs{\delta_k}^2$ is the energy of the heat flow.
    \item The mode amplitudes $a_j = \ip{u_j}{z}$, $j = 1, \ldots, n-1$, are
      independent of each other and of $z_1$, and $a_j$ has the law of a Gaussian
      vertex with $\mathbb E\abs{a_j}^2 = \sigma^2/\kappa_j$.  In particular
      \[
        \mathbb E\sum_{k=1}^n\abs{z_k - \zeta}^2 \;=\; \sigma^2\sum_{j=1}^{n-1}\frac1{\kappa_j}
        \;=\; \frac{\sigma^2(n^2 - 1)}6 ,
      \]
      where $\zeta$ is the centroid: $n$ times the squared radius of gyration of the
      Gaussian chain.
    \item Let $W$ be a vector of independent complex Brownian motions with
      $\mathbb E\abs{W_k(t)}^2 = 2t$.  The shape of the solution of
      $dz = \Delta z\,dt + \sigma\,dW$, the heat flow of
      Proposition~\ref{prop:heat-flow} with noise, has the law of a Gaussian
      linkage as its stationary law: $a_j$ is an Ornstein--Uhlenbeck process
      relaxing at the rate $\kappa_j$ with stationary variance $\sigma^2/\kappa_j$.  This
      is the bead--spring chain of Rouse \cite{Rou53}.
  \end{enumerate}
\end{proposition}
\begin{proof}
  (i) The steps are independent with density $(\pi\sigma^2)^{-1}e^{-\abs{\delta_k}^2/\sigma^2}$, and
  $\sum_k\abs{\delta_k}^2 = 2E$.  (ii) Let $D$ be the difference map, so that $\delta = Dz$ and
  $D^*D = -\Delta$.  For $j \geq 1$, $u_j \perp \one$, and $a_j = \ip{Du_j}{\delta}/\kappa_j$, because
  $\ip{Du_j}{Dz} = \ip{-\Delta u_j}{z} = \kappa_j\ip{u_j}{z}$.  The vectors $Du_j$ are
  orthogonal with $\norm{Du_j}^2 = \kappa_j$, so the $a_j$ are independent complex
  Gaussians with $\mathbb E\abs{a_j}^2 = \sigma^2\kappa_j/\kappa_j^2$, and they do not involve $z_1$.  Then
  $\sum_k\abs{z_k - \zeta}^2 = \sum_{j \geq 1}\abs{a_j}^2$, and
  $\sum_{j=1}^{n-1}\bigl(2 - 2\cos(\pi j/n)\bigr)^{-1} = (n^2 - 1)/6$.  (iii) In the
  eigenbasis $da_j = -\kappa_ja_j\,dt + \sigma\,dw_j$ with $w_j = \ip{u_j}{W}$, so
  $\frac d{dt}\mathbb E\abs{a_j}^2 = -2\kappa_j\mathbb E\abs{a_j}^2 + 2\sigma^2$.
\end{proof}

\subsection{Braids of Random Strands}
\label{subsec:random-braids}

\begin{proposition}[Two random strands]
  \label{prop:random-strands}
  Let $z$ and $w$ be independent Gaussian linkages with parameter $\sigma$, possibly
  conditioned on their first and last vertices, and let $c = (z + w)/2$ and
  $d = z - w$ be the mean and difference linkages of \S\ref{subsec:two-strands}.
  \begin{enumerate}[label=(\roman*)]
    \item $d$ is a Gaussian linkage with parameter $s = \sqrt2\,\sigma$, a Gaussian
      bridge when the ends are fixed, and the steps of $c$ are independent of $d$.
      If the first vertices are fixed, or are independent circular complex
      Gaussians with a common variance, then $c$ and $d$ are independent.
    \item With probability one the strands do not meet, provided $d_1, d_n \neq 0$
      and $n \geq 3$ when the ends are fixed.  So the braid class of
      Theorem~\ref{thm:two-strands} is defined almost surely, and it depends on
      $d$ alone.
    \item With fixed ends, every value of the relative winding allowed by
      Theorem~\ref{thm:two-strands}(i) has positive probability.
  \end{enumerate}
\end{proposition}
\begin{proof}
  (i) The steps of $z$ and $w$ are independent circular complex Gaussians with the
  same covariance, so the steps of $c$ and of $d$ are jointly circular Gaussian with
  $\mathbb E\bigl[(\delta^z_k + \delta^w_k)\overline{(\delta^z_l - \delta^w_l)}\bigr] = 0$, hence
  independent, and all of them are independent of $(z_1, w_1)$.  The steps of $d$
  are differences of two independent steps, and $d_1 = z_1 - w_1$ is independent of
  them.  The same computation applies to $c_1 = (z_1 + w_1)/2$ and $d_1$ when the
  first vertices are independent circular Gaussians with a common variance, and
  there is nothing to prove when they are fixed.  Without such an assumption $c_1$
  and $d_1$ can be dependent: if $z_1$ and $w_1$ are independent and uniform on
  $\{0, 2\}$, then $c_1 = 1$ exactly when $d_1 \neq 0$.  Conditioning on the ends
  fixes the first vertices and then conditions $c$ and $d$ on their own last
  vertices, separately, which preserves their independence.  (ii) By
  Proposition~\ref{prop:collision} the strands meet only if some $d_k = 0$ or some
  $d_{k+1}/d_k$ is a negative real.  When $n \geq 3$ each of these conditions involves
  an interior vertex and defines a real hypersurface in the space of interior
  vertices, which has Gaussian measure zero.  (iii) The relative winding is locally constant on the open set of
  braided pairs, and by Theorem~\ref{thm:two-strands}(i)--(ii) each allowed value
  is taken on a nonempty open set.  A nondegenerate Gaussian measure charges
  every nonempty open set.
\end{proof}

From now on $d$ is a Gaussian bridge with parameter $s$ from $d_1$ to $d_n$, and
$\Theta = \sum_k\Arg(d_{k+1}/d_k)$ is its winding, so that $\Theta \in \Arg(d_n/d_1) + 2\pi\Z$ and
$\abs\Theta < (n-1)\pi$.

\begin{theorem}[Three levels]
  \label{thm:three-levels}
  Let $n = 3$, and write $d_3/d_1 = \abs{d_3/d_1}e^{i\psi}$ with $0 < \psi < \pi$.  Then
  $\Theta \in \{\psi, \psi - 2\pi\}$, and $\Theta = \psi - 2\pi$ exactly when $d_2$ lies in the wedge
  $W = \{-(\alpha d_1 + \beta d_3) : \alpha, \beta > 0\}$ of opening $\psi$, that is, when $0$ lies inside
  the triangle $d_1d_2d_3$.  With $m = (d_1 + d_3)/2$,
  $v = s^2/2$ and $\mu(\vartheta) = \Re(\bar me^{i\vartheta})$,
  \[
    \mathbb P(\Theta = \psi - 2\pi) \;=\; \int_{\vartheta \in W}\frac{e^{-\abs m^2/v}}{\pi v}
      \Bigl(\frac v2 + \frac{\sqrt{\pi v}}2\,\mu(\vartheta)\,e^{\mu(\vartheta)^2/v}\,
      \mathrm{erfc}\Bigl(-\frac{\mu(\vartheta)}{\sqrt v}\Bigr)\Bigr)\,d\vartheta ,
  \]
  the integral running over the directions $\vartheta$ of $W$.  The case $-\pi < \psi < 0$
  follows by conjugation.  If $\psi = 0$, then $\Theta = 0$ almost surely.  If $\psi = \pi$, the
  straight path passes through the axis, $\Theta = \pm\pi$ according to the side of the
  line $\R d_1$ on which $d_2$ lies, and each value has probability $\frac12$.
\end{theorem}
\begin{proof}
  Rotate so that $d_1 > 0$, and let $\vartheta_2 = \Arg d_2$.  Then
  \[
    \Theta \;=\; \Arg(d_2/d_1) + \Arg(d_3/d_2) \;=\; \vartheta_2 + \Arg\bigl(e^{i(\psi - \vartheta_2)}\bigr).
  \]
  If $\vartheta_2 \in [\psi - \pi, \pi]$, then $\psi - \vartheta_2 \in (-\pi, \pi]$, up to the null set
  $\vartheta_2 = \psi - \pi$, and $\Theta = \psi$.  If $\vartheta_2 \in (-\pi, \psi - \pi)$, then $\psi - \vartheta_2 \in (\pi, \pi + \psi)$, so
  $\Theta = \psi - 2\pi$; these are the directions of $W$, which runs from $-d_1$ to
  $-d_3$.  For $\psi = \pi$ the mean $m$ of $d_2$ lies on $\R d_1$, and the law of $d_2$ is
  symmetric about that line.  Given its ends, $d_2$ is a Gaussian
  vertex with mean $m$ and $\mathbb E\abs{d_2 - m}^2 = v$.  Integrating its density
  $(\pi v)^{-1}e^{-\abs{x - m}^2/v}$ over the ray $x = re^{i\vartheta}$, $r > 0$, with the weight
  $r\,dr$ gives the integrand, by completing the square in
  $\abs{re^{i\vartheta} - m}^2 = (r - \mu)^2 + \abs m^2 - \mu^2$.  If $\psi = 0$ the wedge is a ray.
\end{proof}

For $d_1 = 1$ and $\psi = 2$ the probability of the wrong-way braid is $0.0673$, and
for $d_1 = 0.5$, $\psi = 2.8$ it is $0.380$, both with $s = 1$ and $\abs{d_3} = \abs{d_1}$.
For $n \geq 4$ the event is no longer a wedge, and the probabilities come from a
transfer operator.  The strands get a thickness $a \geq 0$: they must stay at
least $a$ apart at every height, which for straight segments means that every
segment $[d_k, d_{k+1}]$ avoids the open disc $\abs w < a$.

\begin{lemma}[Clearing a disc]
  \label{lem:clear-disc}
  Let $a \geq 0$, let $\abs x, \abs y \geq a$, and let $\alpha = \abs{\Arg(y/x)} \in [0, \pi]$.  The
  segment $[x, y]$ avoids the open disc of radius $a$ about $0$ if and only if
  \[
    \alpha \;\leq\; A_a(\abs x, \abs y) \;=\; \arccos\frac a{\abs x} + \arccos\frac a{\abs y} .
  \]
\end{lemma}
\begin{proof}
  Let $h$ be the distance from $0$ to the line through $x$ and $y$.  If the foot of
  the perpendicular lies between $x$ and $y$, then
  $\alpha = \arccos(h/\abs x) + \arccos(h/\abs y)$, a strictly decreasing function of $h$ on
  $[0, \min(\abs x, \abs y)]$, and the segment meets the disc iff $h < a$, that is,
  iff $\alpha > A_a$.  Otherwise the triangle $0xy$ is obtuse at $x$, say, so that
  $\abs x \leq \abs y\cos\alpha$.  Then $x$ is the point of the segment nearest $0$, so the
  segment stays at distance $\abs x \geq a$, and
  $\alpha \leq \arccos(\abs x/\abs y) \leq \arccos(a/\abs y) \leq A_a$.
\end{proof}

For $a = 0$ the open disc is empty, $A_0 = \pi$, and the lemma holds trivially.
Disjoint strands must then avoid $0$ itself, which for $x, y \neq 0$ means
$\alpha < \pi$.  In Theorem~\ref{thm:braid-transfer} with $a = 0$ the two conditions differ
only on the event that some $d_k$ vanishes or two consecutive $d_k$ point in
opposite directions, which has probability $0$.

\begin{theorem}[Transfer operator for braids]
  \label{thm:braid-transfer}
  Let $d$ be a Gaussian random walk with parameter $s$ from $d_1 = D > 0$, and
  let $\Theta_m = \sum_{k<m}\Arg(d_{k+1}/d_k)$.  Let $g_m(r, \varphi)$ be the density of
  $(\abs{d_m}, \Theta_m)$, with respect to $r\,dr\,d\varphi$, on the event that the first
  $m - 1$ segments avoid the disc of radius $a \leq D$, and let
  $\hat g_m(r, \nu) = \int e^{-i\nu\varphi}g_m(r, \varphi)\,d\varphi$.
  \begin{enumerate}[label=(\roman*)]
    \item The pair $(\abs{d_m}, \Theta_m)$ is a Markov chain on the universal cover of
      the punctured plane, and
      \[
        g_{m+1}(r', \varphi') \;=\; \int_a^\infty\!\!\int g_m(r, \varphi)\,k_a(r, r', \varphi' - \varphi)\,d\varphi\,r\,dr,
      \]
      where, for $r, r' \geq a$ and $\abs\alpha \leq \min(\pi, A_a(r, r'))$,
      \[
        k_a(r, r', \alpha) \;=\; \frac1{\pi s^2}\exp\Bigl(-\frac{r^2 + r'^2 - 2rr'\cos\alpha}{s^2}\Bigr),
      \]
      and $k_a = 0$ otherwise.
    \item Each frequency $\nu \in \R$ evolves on its own:
      \[
        \hat g_{m+1}(r', \nu) \;=\; \int_a^\infty\hat K_a(r, r', \nu)\,\hat g_m(r, \nu)\,r\,dr,
        \qquad \hat g_2(r', \nu) \;=\; \hat K_a(D, r', \nu),
      \]
      where
      \[
        \hat K_a(r, r', \nu) \;=\; \frac2{\pi s^2}\,e^{-(r - r')^2/s^2}
          \int_0^{\min(\pi, A_a(r, r'))}\cos(\nu\alpha)\,e^{(2rr'/s^2)(\cos\alpha - 1)}\,d\alpha
      \]
      is real and symmetric in $r$ and $r'$.
    \item Consider the bridge from $D$ to $y = D'e^{i\psi}$ with $D' \geq a$, and let $P_j$ be
      the probability that the strands stay $a$ apart and $\Theta = \psi + 2\pi j$.  Then
      \[
        P_j \;=\; \frac{g_n(D', \psi + 2\pi j)}{p_{n-1}(y - D)},
        \qquad
        g_n(D', \varphi) \;=\; \frac1{2\pi}\int_\R e^{i\nu\varphi}\,\hat g_n(D', \nu)\,d\nu ,
      \]
      where $p_{n-1}$ is the density of $d_n - d_1$ for the free walk,
      \[
        p_{n-1}(x) \;=\; \frac{1}{\pi(n - 1)s^2}\,e^{-\abs x^2/((n-1)s^2)} .
      \]
  \end{enumerate}
\end{theorem}
\begin{proof}
  (i) Given $d_m = re^{i\phi}$ with lifted angle $\varphi$, the next vertex $r'e^{i\phi'}$ has the
  Gaussian density $(\pi s^2)^{-1}e^{-\abs{r'e^{i\phi'} - re^{i\phi}}^2/s^2}$, and the lifted angle
  increases by $\alpha = \Arg(d_{m+1}/d_m) \in (-\pi, \pi]$, so
  $\abs{r'e^{i\phi'} - re^{i\phi}}^2 = r^2 + r'^2 - 2rr'\cos\alpha$.  By
  Lemma~\ref{lem:clear-disc} the new segment avoids the disc iff
  $\abs\alpha \leq A_a(r, r')$.  The kernel depends on $\varphi$ and $\varphi'$ only through
  $\varphi' - \varphi$, by rotation invariance.  (ii) Fourier transform in $\varphi$ turns the
  convolution into a product; the kernel is even in $\alpha$, which gives the
  cosine.  (iii) The density of $d_n$ at $y$ with lifted angle $\psi + 2\pi j$ is
  $g_n(D', \psi + 2\pi j)$, since the lifting is a local isometry; divide by the
  density of the free endpoint.  The integral over $\nu$ is Fourier inversion.
\end{proof}

\begin{remark}[Computing with the transfer operator]
  \label{rem:transfer-numerics}
  The radial integral is discretized by Gauss--Legendre nodes on $[a, R]$, the
  integral over $\alpha$ by Gauss--Legendre nodes on $[0, \min(\pi, A_a, 16s/\sqrt{2rr'})]$,
  and the inversion in (iii) by a discrete Fourier sum over a window of
  windings.  The far tail is reached by \emph{tilting}: the same recursion with
  $\cos(\nu\alpha)$ replaced by $\cosh((\eta - i\nu)\alpha)$ on $[0, \min(\pi, A_a)]$, which is
  $e^{(\eta - i\nu)\alpha}$ integrated over the whole interval $\abs\alpha \leq \min(\pi, A_a)$, inverts
  $e^{\eta\varphi}g_n$ and keeps full relative precision at the windings that dominate
  the tilted density.  At $\nu = 0$ the tilted recursion gives
  $\int e^{\eta\varphi}g_n(D', \varphi)\,d\varphi$, the partition function at constant torque
  $\eta kT$, with the end on the circle of radius $D'$ and free to turn.  For
  $n = 100$, $D = s$, $a = 0$ the probabilities $P_k$ of the bridge from $D$ to $D$
  sum to $1.00000$ over $k \in \Z$.  Since $\hat g_n$ is real, $g_n(D', \cdot)$ is even and
  $P_{-k} = P_k$; the classes $k = 0, 1, 2, 3$ have probabilities $0.6090$,
  $0.1756$, $0.0185$, $0.0013$, within two standard errors of direct simulation.  With $a = s/2$
  the classes $k = 0, 1, 2$ agree in the same way with simulated strands that
  stay $a$ apart.  Each class is read from the tilt that weights it most, and a
  tilt is used only if it reproduces the previous one on the classes where both
  carry weight.  The test is needed: past a critical tilt (between $0.6$ and $1$
  for $n = 100$, $D = s$, $a = 0$) the tilted winding outgrows the window and
  folds back into it, and such a tilt fails the test.  Accepted tilts agree to
  seven digits where both are accurate, and a wider window changes the
  probabilities by less than $3 \cdot 10^{-7}$, down to probabilities of $10^{-94}$.
\end{remark}

\subsection{The Free Energy of Braiding}
\label{subsec:braid-energy}

Two strands under tension $f$, at scales where they behave as strings, have
Gaussian transverse steps: a step $\delta$ over a vertical distance $b$ costs the
tension energy $f(\sqrt{b^2 + \abs\delta^2} - b) \approx f\abs\delta^2/(2b)$, so each strand is a Gaussian
linkage with $\sigma^2 = 2kTb/f$ and the difference has $s^2 = 4kTb/f$; for $f = 2$ pN and
$b = 100$ nm, $s \approx 29$ nm.  The thickness $a$ stands for an effective diameter.
In a magnetic-tweezers experiment the strands are attached a distance $D$
apart below and on the bead above, and the bead is turned through $\psi$.  The
braid reached by turning continuously from $\psi = 0$ has $\Theta = \psi$, and its free
energy and the torque needed to hold the bead at $\psi$ are
\[
  F(\psi) - F(0) \;=\; -kT\log\frac{g_n(D, \psi)}{g_n(D, 0)},
  \qquad
  \Gamma(\psi) \;=\; \frac{dF}{d\psi},
\]
with $g_n$ the density of Theorem~\ref{thm:braid-transfer} for clearance $a$.  The
strands exert the restoring torque $-\Gamma(\psi)$ on the bead.  For
whole turns $\psi = 2\pi k$ the ends return to their positions, and
$F(2\pi k) - F(0) = -kT\log(P_k/P_0)$ with $P_k$ the probability that the bridge from
$D$ to $D$ stays $a$ apart and has $\Theta = 2\pi k$.  All numbers below are for
$n = 100$ levels and come from the transfer operator; lengths are in units of
$s$.

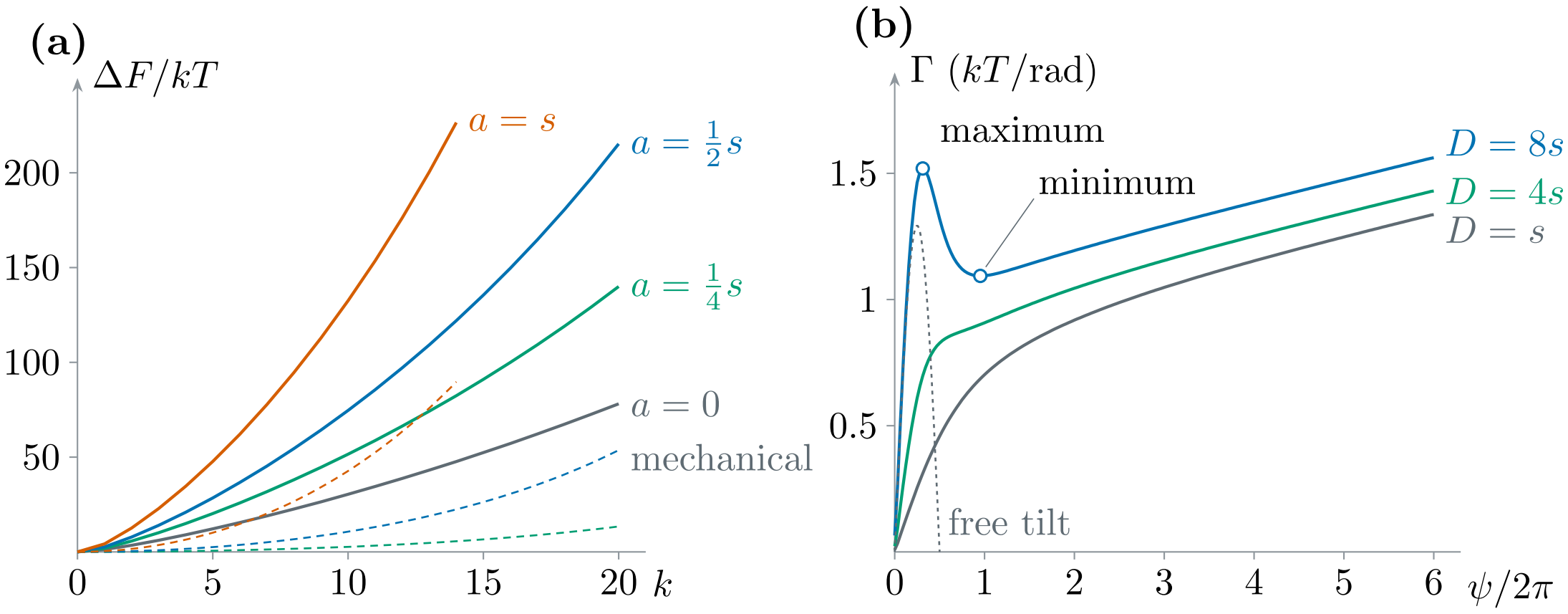
\begin{figure}[!t]
  \centering
\begin{tikzpicture}[line join=round]
\draw[lkgray!70, line width=0.4pt] (0,0) -- (5.25,0);
\draw[lkgray!70, line width=0.4pt, -{Stealth[length=1.3mm]}] (0,0) -- (0,4.375);
\draw[lkgray!70, line width=0.4pt] (0,0) -- (0,-0.07);
\node[lklab, anchor=north] at (0,-0.105) {$0$};
\draw[lkgray!70, line width=0.4pt] (1.25,0) -- (1.25,-0.07);
\node[lklab, anchor=north] at (1.25,-0.105) {$5$};
\draw[lkgray!70, line width=0.4pt] (2.5,0) -- (2.5,-0.07);
\node[lklab, anchor=north] at (2.5,-0.105) {$10$};
\draw[lkgray!70, line width=0.4pt] (3.75,0) -- (3.75,-0.07);
\node[lklab, anchor=north] at (3.75,-0.105) {$15$};
\draw[lkgray!70, line width=0.4pt] (5,0) -- (5,-0.07);
\node[lklab, anchor=north] at (5,-0.105) {$20$};
\draw[lkgray!70, line width=0.4pt] (0,0.875) -- (-0.075,0.875);
\node[lklab, anchor=east] at (-0.1,0.875) {$50$};
\draw[lkgray!70, line width=0.4pt] (0,1.75) -- (-0.075,1.75);
\node[lklab, anchor=east] at (-0.1,1.75) {$100$};
\draw[lkgray!70, line width=0.4pt] (0,2.625) -- (-0.075,2.625);
\node[lklab, anchor=east] at (-0.1,2.625) {$150$};
\draw[lkgray!70, line width=0.4pt] (0,3.5) -- (-0.075,3.5);
\node[lklab, anchor=east] at (-0.1,3.5) {$200$};
\node[lklab, anchor=north west] at (5.25,-0.105) {$k$};
\node[lklab, anchor=west] at (0.075,4.375) {$\Delta F/kT$};
\draw[lkgray, line width=0.8pt] (0,0) -- (0.25,0.022) -- (0.5,0.061) -- (0.75,0.107) -- (1,0.158) -- (1.25,0.213) -- (1.5,0.271) -- (1.75,0.332) -- (2,0.396) -- (2.25,0.462) -- (2.5,0.532) -- (2.75,0.604) -- (3,0.678) -- (3.25,0.755) -- (3.5,0.834) -- (3.75,0.917) -- (4,1.001) -- (4.25,1.089) -- (4.5,1.179) -- (4.75,1.272) -- (5,1.367);
\node[lklab, anchor=west, lkgray] at (5.05,1.367) {$a = 0$};
\draw[lkgreen, line width=0.8pt] (0,0) -- (0.25,0.034) -- (0.5,0.1) -- (0.75,0.177) -- (1,0.262) -- (1.25,0.354) -- (1.5,0.452) -- (1.75,0.556) -- (2,0.666) -- (2.25,0.781) -- (2.5,0.902) -- (2.75,1.028) -- (3,1.161) -- (3.25,1.299) -- (3.5,1.442) -- (3.75,1.593) -- (4,1.75) -- (4.25,1.913) -- (4.5,2.084) -- (4.75,2.263) -- (5,2.45);
\node[lklab, anchor=west, lkgreen] at (5.05,2.45) {$a = \tfrac14 s$};
\draw[lkgreen, line width=0.5pt, dash pattern=on 2pt off 1.5pt] (0,0) -- (0.085,0) -- (0.169,0) -- (0.254,0) -- (0.339,0.001) -- (0.424,0.001) -- (0.508,0.002) -- (0.593,0.002) -- (0.678,0.003) -- (0.763,0.004) -- (0.847,0.005) -- (0.932,0.006) -- (1.017,0.007) -- (1.102,0.009) -- (1.186,0.01) -- (1.271,0.011) -- (1.356,0.013) -- (1.441,0.015) -- (1.525,0.017) -- (1.61,0.019) -- (1.695,0.021) -- (1.78,0.023) -- (1.864,0.025) -- (1.949,0.028) -- (2.034,0.03) -- (2.119,0.033) -- (2.203,0.036) -- (2.288,0.039) -- (2.373,0.042) -- (2.458,0.045) -- (2.542,0.048) -- (2.627,0.052) -- (2.712,0.056) -- (2.797,0.06) -- (2.881,0.064) -- (2.966,0.068) -- (3.051,0.072) -- (3.136,0.077) -- (3.22,0.081) -- (3.305,0.086) -- (3.39,0.091) -- (3.475,0.097) -- (3.559,0.102) -- (3.644,0.108) -- (3.729,0.114) -- (3.814,0.12) -- (3.898,0.126) -- (3.983,0.133) -- (4.068,0.14) -- (4.153,0.147) -- (4.237,0.154) -- (4.322,0.162) -- (4.407,0.17) -- (4.492,0.178) -- (4.576,0.187) -- (4.661,0.196) -- (4.746,0.205) -- (4.831,0.214) -- (4.915,0.224) -- (5,0.235);
\draw[lkblue, line width=0.8pt] (0,0) -- (0.25,0.046) -- (0.5,0.137) -- (0.75,0.245) -- (1,0.366) -- (1.25,0.498) -- (1.5,0.641) -- (1.75,0.792) -- (2,0.954) -- (2.25,1.125) -- (2.5,1.306) -- (2.75,1.497) -- (3,1.699) -- (3.25,1.911) -- (3.5,2.135) -- (3.75,2.371) -- (4,2.62) -- (4.25,2.883) -- (4.5,3.161) -- (4.75,3.455) -- (5,3.767);
\node[lklab, anchor=west, lkblue] at (5.05,3.767) {$a = \tfrac12 s$};
\draw[lkblue, line width=0.5pt, dash pattern=on 2pt off 1.5pt] (0,0) -- (0.085,0) -- (0.169,0.001) -- (0.254,0.002) -- (0.339,0.003) -- (0.424,0.005) -- (0.508,0.007) -- (0.593,0.01) -- (0.678,0.013) -- (0.763,0.016) -- (0.847,0.02) -- (0.932,0.024) -- (1.017,0.029) -- (1.102,0.034) -- (1.186,0.04) -- (1.271,0.046) -- (1.356,0.052) -- (1.441,0.059) -- (1.525,0.067) -- (1.61,0.074) -- (1.695,0.083) -- (1.78,0.092) -- (1.864,0.101) -- (1.949,0.111) -- (2.034,0.121) -- (2.119,0.132) -- (2.203,0.143) -- (2.288,0.155) -- (2.373,0.167) -- (2.458,0.18) -- (2.542,0.194) -- (2.627,0.208) -- (2.712,0.223) -- (2.797,0.238) -- (2.881,0.254) -- (2.966,0.271) -- (3.051,0.288) -- (3.136,0.306) -- (3.22,0.325) -- (3.305,0.345) -- (3.39,0.365) -- (3.475,0.386) -- (3.559,0.408) -- (3.644,0.431) -- (3.729,0.454) -- (3.814,0.479) -- (3.898,0.504) -- (3.983,0.531) -- (4.068,0.558) -- (4.153,0.587) -- (4.237,0.616) -- (4.322,0.647) -- (4.407,0.679) -- (4.492,0.712) -- (4.576,0.747) -- (4.661,0.782) -- (4.746,0.819) -- (4.831,0.858) -- (4.915,0.898) -- (5,0.939);
\draw[lkverm, line width=0.8pt] (0,0) -- (0.25,0.074) -- (0.5,0.22) -- (0.75,0.4) -- (1,0.606) -- (1.25,0.835) -- (1.5,1.086) -- (1.75,1.36) -- (2,1.656) -- (2.25,1.975) -- (2.5,2.319) -- (2.75,2.687) -- (3,3.083) -- (3.25,3.508) -- (3.5,3.964);
\node[lklab, anchor=west, lkverm] at (3.55,3.964) {$a = s$};
\draw[lkverm, line width=0.5pt, dash pattern=on 2pt off 1.5pt] (0,0) -- (0.059,0) -- (0.119,0.002) -- (0.178,0.004) -- (0.237,0.006) -- (0.297,0.01) -- (0.356,0.014) -- (0.415,0.019) -- (0.475,0.025) -- (0.534,0.032) -- (0.593,0.039) -- (0.653,0.048) -- (0.712,0.057) -- (0.771,0.067) -- (0.831,0.078) -- (0.89,0.089) -- (0.949,0.102) -- (1.008,0.115) -- (1.068,0.129) -- (1.127,0.144) -- (1.186,0.16) -- (1.246,0.176) -- (1.305,0.194) -- (1.364,0.212) -- (1.424,0.231) -- (1.483,0.252) -- (1.542,0.273) -- (1.602,0.295) -- (1.661,0.317) -- (1.72,0.341) -- (1.78,0.366) -- (1.839,0.392) -- (1.898,0.418) -- (1.958,0.446) -- (2.017,0.475) -- (2.076,0.505) -- (2.136,0.535) -- (2.195,0.567) -- (2.254,0.6) -- (2.314,0.634) -- (2.373,0.669) -- (2.432,0.705) -- (2.492,0.742) -- (2.551,0.78) -- (2.61,0.82) -- (2.669,0.861) -- (2.729,0.903) -- (2.788,0.946) -- (2.847,0.99) -- (2.907,1.036) -- (2.966,1.083) -- (3.025,1.132) -- (3.085,1.181) -- (3.144,1.232) -- (3.203,1.285) -- (3.263,1.339) -- (3.322,1.395) -- (3.381,1.452) -- (3.441,1.51) -- (3.5,1.57);
\node[lklab, lkgray, anchor=west] at (5.05,0.875) {mechanical};
\node[lkpanel, anchor=west] at (-0.6,4.69) {(a)};
\draw[lkgray!70, line width=0.4pt] (7.55,0) -- (12.779,0);
\draw[lkgray!70, line width=0.4pt, -{Stealth[length=1.3mm]}] (7.55,0) -- (7.55,4.427);
\draw[lkgray!70, line width=0.4pt] (7.55,0) -- (7.55,-0.07);
\node[lklab, anchor=north] at (7.55,-0.105) {$0$};
\draw[lkgray!70, line width=0.4pt] (8.38,0) -- (8.38,-0.07);
\node[lklab, anchor=north] at (8.38,-0.105) {$1$};
\draw[lkgray!70, line width=0.4pt] (9.21,0) -- (9.21,-0.07);
\node[lklab, anchor=north] at (9.21,-0.105) {$2$};
\draw[lkgray!70, line width=0.4pt] (10.04,0) -- (10.04,-0.07);
\node[lklab, anchor=north] at (10.04,-0.105) {$3$};
\draw[lkgray!70, line width=0.4pt] (10.87,0) -- (10.87,-0.07);
\node[lklab, anchor=north] at (10.87,-0.105) {$4$};
\draw[lkgray!70, line width=0.4pt] (11.7,0) -- (11.7,-0.07);
\node[lklab, anchor=north] at (11.7,-0.105) {$5$};
\draw[lkgray!70, line width=0.4pt] (12.53,0) -- (12.53,-0.07);
\node[lklab, anchor=north] at (12.53,-0.105) {$6$};
\draw[lkgray!70, line width=0.4pt] (7.55,1.165) -- (7.475,1.165);
\node[lklab, anchor=east] at (7.45,1.165) {$0.5$};
\draw[lkgray!70, line width=0.4pt] (7.55,2.33) -- (7.475,2.33);
\node[lklab, anchor=east] at (7.45,2.33) {$1$};
\draw[lkgray!70, line width=0.4pt] (7.55,3.495) -- (7.475,3.495);
\node[lklab, anchor=east] at (7.45,3.495) {$1.5$};
\node[lklab, anchor=north west] at (12.779,-0.105) {$\psi/2\pi$};
\node[lklab, anchor=west] at (7.633,4.427) {$\Gamma$ ($kT$/rad)};
\draw[lkgray, line width=0.8pt] (7.55,0.019) -- (7.576,0.077) -- (7.602,0.154) -- (7.628,0.23) -- (7.654,0.305) -- (7.68,0.379) -- (7.706,0.451) -- (7.732,0.522) -- (7.757,0.592) -- (7.783,0.659) -- (7.809,0.724) -- (7.835,0.787) -- (7.861,0.848) -- (7.887,0.906) -- (7.913,0.962) -- (7.939,1.016) -- (7.965,1.067) -- (7.991,1.117) -- (8.017,1.164) -- (8.043,1.209) -- (8.069,1.251) -- (8.095,1.292) -- (8.121,1.331) -- (8.147,1.368) -- (8.172,1.404) -- (8.198,1.437) -- (8.224,1.47) -- (8.25,1.5) -- (8.276,1.53) -- (8.302,1.558) -- (8.328,1.585) -- (8.354,1.611) -- (8.38,1.636) -- (8.406,1.66) -- (8.432,1.683) -- (8.458,1.705) -- (8.484,1.726) -- (8.51,1.747) -- (8.536,1.767) -- (8.562,1.786) -- (8.588,1.805) -- (8.613,1.823) -- (8.639,1.84) -- (8.665,1.857) -- (8.691,1.874) -- (8.717,1.89) -- (8.743,1.906) -- (8.769,1.921) -- (8.795,1.936) -- (8.821,1.951) -- (8.847,1.965) -- (8.873,1.979) -- (8.899,1.993) -- (8.925,2.006) -- (8.951,2.019) -- (8.977,2.032) -- (9.002,2.045) -- (9.028,2.058) -- (9.054,2.07) -- (9.08,2.082) -- (9.106,2.094) -- (9.132,2.105) -- (9.158,2.117) -- (9.184,2.128) -- (9.21,2.14) -- (9.236,2.151) -- (9.262,2.161) -- (9.288,2.172) -- (9.314,2.183) -- (9.34,2.193) -- (9.366,2.204) -- (9.392,2.214) -- (9.418,2.224) -- (9.443,2.234) -- (9.469,2.244) -- (9.495,2.254) -- (9.521,2.264) -- (9.547,2.273) -- (9.573,2.283) -- (9.599,2.292) -- (9.625,2.302) -- (9.651,2.311) -- (9.677,2.32) -- (9.703,2.329) -- (9.729,2.338) -- (9.755,2.347) -- (9.781,2.356) -- (9.807,2.365) -- (9.832,2.374) -- (9.858,2.382) -- (9.884,2.391) -- (9.91,2.4) -- (9.936,2.408) -- (9.962,2.417) -- (9.988,2.425) -- (10.014,2.433) -- (10.04,2.442) -- (10.066,2.45) -- (10.092,2.458) -- (10.118,2.466) -- (10.144,2.474) -- (10.17,2.482) -- (10.196,2.49) -- (10.222,2.498) -- (10.248,2.506) -- (10.273,2.514) -- (10.299,2.522) -- (10.325,2.53) -- (10.351,2.538) -- (10.377,2.545) -- (10.403,2.553) -- (10.429,2.561) -- (10.455,2.568) -- (10.481,2.576) -- (10.507,2.584) -- (10.533,2.591) -- (10.559,2.599) -- (10.585,2.606) -- (10.611,2.614) -- (10.637,2.621) -- (10.662,2.628) -- (10.688,2.636) -- (10.714,2.643) -- (10.74,2.65) -- (10.766,2.658) -- (10.792,2.665) -- (10.818,2.672) -- (10.844,2.679) -- (10.87,2.687) -- (10.896,2.694) -- (10.922,2.701) -- (10.948,2.708) -- (10.974,2.715) -- (11,2.722) -- (11.026,2.729) -- (11.052,2.736) -- (11.078,2.743) -- (11.103,2.75) -- (11.129,2.757) -- (11.155,2.764) -- (11.181,2.771) -- (11.207,2.778) -- (11.233,2.785) -- (11.259,2.792) -- (11.285,2.799) -- (11.311,2.806) -- (11.337,2.813) -- (11.363,2.819) -- (11.389,2.826) -- (11.415,2.833) -- (11.441,2.84) -- (11.467,2.847) -- (11.492,2.853) -- (11.518,2.86) -- (11.544,2.867) -- (11.57,2.874) -- (11.596,2.88) -- (11.622,2.887) -- (11.648,2.894) -- (11.674,2.9) -- (11.7,2.907) -- (11.726,2.914) -- (11.752,2.92) -- (11.778,2.927) -- (11.804,2.934) -- (11.83,2.94) -- (11.856,2.947) -- (11.882,2.954) -- (11.907,2.96) -- (11.933,2.967) -- (11.959,2.973) -- (11.985,2.98) -- (12.011,2.986) -- (12.037,2.993) -- (12.063,3) -- (12.089,3.006) -- (12.115,3.013) -- (12.141,3.019) -- (12.167,3.026) -- (12.193,3.032) -- (12.219,3.039) -- (12.245,3.045) -- (12.271,3.052) -- (12.297,3.058) -- (12.322,3.065) -- (12.348,3.071) -- (12.374,3.077) -- (12.4,3.084) -- (12.426,3.09) -- (12.452,3.097) -- (12.478,3.103) -- (12.504,3.11) -- (12.53,3.114);
\node[lklab, anchor=west, lkgray] at (12.572,2.975) {$D = s$};
\draw[lkgreen, line width=0.8pt] (7.55,0.053) -- (7.576,0.211) -- (7.602,0.419) -- (7.628,0.619) -- (7.654,0.809) -- (7.68,0.985) -- (7.706,1.147) -- (7.732,1.292) -- (7.757,1.419) -- (7.783,1.53) -- (7.809,1.625) -- (7.835,1.704) -- (7.861,1.769) -- (7.887,1.823) -- (7.913,1.866) -- (7.939,1.901) -- (7.965,1.928) -- (7.991,1.951) -- (8.017,1.969) -- (8.043,1.984) -- (8.069,1.997) -- (8.095,2.008) -- (8.121,2.018) -- (8.147,2.028) -- (8.172,2.037) -- (8.198,2.046) -- (8.224,2.056) -- (8.25,2.065) -- (8.276,2.075) -- (8.302,2.085) -- (8.328,2.095) -- (8.354,2.105) -- (8.38,2.115) -- (8.406,2.126) -- (8.432,2.136) -- (8.458,2.147) -- (8.484,2.158) -- (8.51,2.168) -- (8.536,2.179) -- (8.562,2.19) -- (8.588,2.2) -- (8.613,2.211) -- (8.639,2.222) -- (8.665,2.232) -- (8.691,2.243) -- (8.717,2.253) -- (8.743,2.263) -- (8.769,2.273) -- (8.795,2.283) -- (8.821,2.294) -- (8.847,2.303) -- (8.873,2.313) -- (8.899,2.323) -- (8.925,2.333) -- (8.951,2.342) -- (8.977,2.352) -- (9.002,2.361) -- (9.028,2.37) -- (9.054,2.38) -- (9.08,2.389) -- (9.106,2.398) -- (9.132,2.407) -- (9.158,2.416) -- (9.184,2.425) -- (9.21,2.434) -- (9.236,2.442) -- (9.262,2.451) -- (9.288,2.46) -- (9.314,2.468) -- (9.34,2.477) -- (9.366,2.485) -- (9.392,2.494) -- (9.418,2.502) -- (9.443,2.51) -- (9.469,2.519) -- (9.495,2.527) -- (9.521,2.535) -- (9.547,2.543) -- (9.573,2.551) -- (9.599,2.559) -- (9.625,2.567) -- (9.651,2.575) -- (9.677,2.583) -- (9.703,2.591) -- (9.729,2.599) -- (9.755,2.607) -- (9.781,2.614) -- (9.807,2.622) -- (9.832,2.63) -- (9.858,2.637) -- (9.884,2.645) -- (9.91,2.653) -- (9.936,2.66) -- (9.962,2.668) -- (9.988,2.675) -- (10.014,2.683) -- (10.04,2.69) -- (10.066,2.697) -- (10.092,2.705) -- (10.118,2.712) -- (10.144,2.72) -- (10.17,2.727) -- (10.196,2.734) -- (10.222,2.741) -- (10.248,2.749) -- (10.273,2.756) -- (10.299,2.763) -- (10.325,2.77) -- (10.351,2.777) -- (10.377,2.784) -- (10.403,2.791) -- (10.429,2.799) -- (10.455,2.806) -- (10.481,2.813) -- (10.507,2.82) -- (10.533,2.827) -- (10.559,2.834) -- (10.585,2.841) -- (10.611,2.848) -- (10.637,2.855) -- (10.662,2.861) -- (10.688,2.868) -- (10.714,2.875) -- (10.74,2.882) -- (10.766,2.889) -- (10.792,2.896) -- (10.818,2.903) -- (10.844,2.909) -- (10.87,2.916) -- (10.896,2.923) -- (10.922,2.93) -- (10.948,2.937) -- (10.974,2.943) -- (11,2.95) -- (11.026,2.957) -- (11.052,2.964) -- (11.078,2.97) -- (11.103,2.977) -- (11.129,2.984) -- (11.155,2.99) -- (11.181,2.997) -- (11.207,3.004) -- (11.233,3.01) -- (11.259,3.017) -- (11.285,3.023) -- (11.311,3.03) -- (11.337,3.037) -- (11.363,3.043) -- (11.389,3.05) -- (11.415,3.056) -- (11.441,3.063) -- (11.467,3.07) -- (11.492,3.076) -- (11.518,3.083) -- (11.544,3.089) -- (11.57,3.096) -- (11.596,3.102) -- (11.622,3.109) -- (11.648,3.115) -- (11.674,3.122) -- (11.7,3.128) -- (11.726,3.135) -- (11.752,3.141) -- (11.778,3.148) -- (11.804,3.154) -- (11.83,3.161) -- (11.856,3.167) -- (11.882,3.174) -- (11.907,3.18) -- (11.933,3.187) -- (11.959,3.193) -- (11.985,3.199) -- (12.011,3.206) -- (12.037,3.212) -- (12.063,3.219) -- (12.089,3.225) -- (12.115,3.232) -- (12.141,3.238) -- (12.167,3.244) -- (12.193,3.251) -- (12.219,3.257) -- (12.245,3.264) -- (12.271,3.27) -- (12.297,3.276) -- (12.322,3.283) -- (12.348,3.289) -- (12.374,3.296) -- (12.4,3.302) -- (12.426,3.308) -- (12.452,3.315) -- (12.478,3.321) -- (12.504,3.328) -- (12.53,3.332);
\node[lklab, anchor=west, lkgreen] at (12.572,3.332) {$D = 4s$};
\draw[lkblue, line width=0.8pt] (7.55,0.152) -- (7.576,0.604) -- (7.602,1.188) -- (7.628,1.733) -- (7.654,2.221) -- (7.68,2.639) -- (7.706,2.979) -- (7.732,3.235) -- (7.757,3.409) -- (7.783,3.508) -- (7.809,3.54) -- (7.835,3.519) -- (7.861,3.46) -- (7.887,3.375) -- (7.913,3.277) -- (7.939,3.175) -- (7.965,3.075) -- (7.991,2.982) -- (8.017,2.9) -- (8.043,2.827) -- (8.069,2.766) -- (8.095,2.714) -- (8.121,2.672) -- (8.147,2.638) -- (8.172,2.611) -- (8.198,2.59) -- (8.224,2.574) -- (8.25,2.563) -- (8.276,2.555) -- (8.302,2.551) -- (8.328,2.549) -- (8.354,2.549) -- (8.38,2.55) -- (8.406,2.553) -- (8.432,2.557) -- (8.458,2.562) -- (8.484,2.568) -- (8.51,2.574) -- (8.536,2.581) -- (8.562,2.588) -- (8.588,2.595) -- (8.613,2.603) -- (8.639,2.611) -- (8.665,2.618) -- (8.691,2.626) -- (8.717,2.634) -- (8.743,2.642) -- (8.769,2.65) -- (8.795,2.658) -- (8.821,2.666) -- (8.847,2.674) -- (8.873,2.682) -- (8.899,2.69) -- (8.925,2.697) -- (8.951,2.705) -- (8.977,2.713) -- (9.002,2.721) -- (9.028,2.729) -- (9.054,2.736) -- (9.08,2.744) -- (9.106,2.752) -- (9.132,2.759) -- (9.158,2.767) -- (9.184,2.774) -- (9.21,2.782) -- (9.236,2.79) -- (9.262,2.797) -- (9.288,2.804) -- (9.314,2.812) -- (9.34,2.819) -- (9.366,2.827) -- (9.392,2.834) -- (9.418,2.841) -- (9.443,2.849) -- (9.469,2.856) -- (9.495,2.863) -- (9.521,2.87) -- (9.547,2.878) -- (9.573,2.885) -- (9.599,2.892) -- (9.625,2.899) -- (9.651,2.906) -- (9.677,2.913) -- (9.703,2.921) -- (9.729,2.928) -- (9.755,2.935) -- (9.781,2.942) -- (9.807,2.949) -- (9.832,2.956) -- (9.858,2.963) -- (9.884,2.97) -- (9.91,2.977) -- (9.936,2.984) -- (9.962,2.991) -- (9.988,2.998) -- (10.014,3.004) -- (10.04,3.011) -- (10.066,3.018) -- (10.092,3.025) -- (10.118,3.032) -- (10.144,3.039) -- (10.17,3.046) -- (10.196,3.052) -- (10.222,3.059) -- (10.248,3.066) -- (10.273,3.073) -- (10.299,3.08) -- (10.325,3.086) -- (10.351,3.093) -- (10.377,3.1) -- (10.403,3.107) -- (10.429,3.113) -- (10.455,3.12) -- (10.481,3.127) -- (10.507,3.133) -- (10.533,3.14) -- (10.559,3.147) -- (10.585,3.153) -- (10.611,3.16) -- (10.637,3.167) -- (10.662,3.173) -- (10.688,3.18) -- (10.714,3.187) -- (10.74,3.193) -- (10.766,3.2) -- (10.792,3.206) -- (10.818,3.213) -- (10.844,3.22) -- (10.87,3.226) -- (10.896,3.233) -- (10.922,3.239) -- (10.948,3.246) -- (10.974,3.252) -- (11,3.259) -- (11.026,3.266) -- (11.052,3.272) -- (11.078,3.279) -- (11.103,3.285) -- (11.129,3.292) -- (11.155,3.298) -- (11.181,3.305) -- (11.207,3.311) -- (11.233,3.318) -- (11.259,3.324) -- (11.285,3.331) -- (11.311,3.337) -- (11.337,3.344) -- (11.363,3.35) -- (11.389,3.357) -- (11.415,3.363) -- (11.441,3.37) -- (11.467,3.376) -- (11.492,3.383) -- (11.518,3.389) -- (11.544,3.396) -- (11.57,3.402) -- (11.596,3.409) -- (11.622,3.415) -- (11.648,3.422) -- (11.674,3.428) -- (11.7,3.434) -- (11.726,3.441) -- (11.752,3.447) -- (11.778,3.454) -- (11.804,3.46) -- (11.83,3.467) -- (11.856,3.473) -- (11.882,3.48) -- (11.907,3.486) -- (11.933,3.493) -- (11.959,3.499) -- (11.985,3.505) -- (12.011,3.512) -- (12.037,3.518) -- (12.063,3.525) -- (12.089,3.531) -- (12.115,3.538) -- (12.141,3.544) -- (12.167,3.551) -- (12.193,3.557) -- (12.219,3.563) -- (12.245,3.57) -- (12.271,3.576) -- (12.297,3.583) -- (12.322,3.589) -- (12.348,3.596) -- (12.374,3.602) -- (12.4,3.609) -- (12.426,3.615) -- (12.452,3.622) -- (12.478,3.628) -- (12.504,3.634) -- (12.53,3.639);
\node[lklab, anchor=west, lkblue] at (12.572,3.779) {$D = 8s$};
\draw[lkgray, line width=0.5pt, dash pattern=on 1pt off 1.2pt] (7.55,0) -- (7.561,0.242) -- (7.571,0.483) -- (7.582,0.721) -- (7.593,0.954) -- (7.603,1.181) -- (7.614,1.4) -- (7.624,1.61) -- (7.635,1.81) -- (7.646,1.998) -- (7.656,2.173) -- (7.667,2.334) -- (7.678,2.479) -- (7.688,2.609) -- (7.699,2.722) -- (7.71,2.817) -- (7.72,2.894) -- (7.731,2.952) -- (7.742,2.991) -- (7.752,3.01) -- (7.763,3.01) -- (7.773,2.991) -- (7.784,2.952) -- (7.795,2.894) -- (7.805,2.817) -- (7.816,2.722) -- (7.827,2.609) -- (7.837,2.479) -- (7.848,2.334) -- (7.859,2.173) -- (7.869,1.998) -- (7.88,1.81) -- (7.891,1.61) -- (7.901,1.4) -- (7.912,1.181) -- (7.922,0.954) -- (7.933,0.721) -- (7.944,0.483) -- (7.954,0.242) -- (7.965,0);
\node[circle, draw=lkblue, fill=white, line width=0.6pt, inner sep=0pt, minimum size=3.2pt] at (7.809,3.54) {};
\node[circle, draw=lkblue, fill=white, line width=0.6pt, inner sep=0pt, minimum size=3.2pt] at (8.341,2.548) {};
\node[lklab, anchor=south west] at (7.909,3.726) {maximum};
\draw[lkgray, line width=0.3pt] (8.391,2.63) -- (8.836,3.262);
\node[lklab, anchor=south west, inner sep=1pt] at (8.836,3.262) {minimum};
\node[lklab, lkgray, anchor=west] at (7.982,0.28) {free tilt};
\node[lkpanel, anchor=west] at (7.01,4.846) {(b)};
\end{tikzpicture}
  \caption{Braiding two random strands (Section~\ref{sec:random}), with
    $n = 100$ levels and lengths in units of the step $s$ of the difference.
    (a) The free energy of $k$ turns with the ends a distance $s$ apart, for four
    thicknesses $a$ (solid; Example~\ref{ex:braid-energy}), and the tension energy
    of the uniformly wound configuration (dashed).  Most of the free energy is
    entropic.  (b) The torque needed to turn the bead, against its rotation, for $a = s/2$
    (Example~\ref{ex:braid-torque}).  For ends $8s$ apart it has a maximum before
    half a turn and a minimum just before one turn; the dotted curve is the
    torque of two free strands tilting.}
  \label{fig:braids}
\end{figure}

\begin{example}[Free energy of $k$ turns]
  \label{ex:braid-energy}
  For $D = s$, the free energies $\Delta F(k) = F(2\pi k) - F(0)$ in units of $kT$ are:
  \begin{center}
  \small
  \begin{tabular}{r|rrrrrrr}
    $a/s$ & $k = 1$ & $2$ & $4$ & $8$ & $12$ & $14$ & $20$ \\ \hline
    $0$    & $1.24$ & $3.49$ & $9.04$  & $22.62$ & $38.74$  & $47.68$  & $78.14$ \\
    $0.25$ & $1.97$ & $5.70$ & $14.98$ & $38.07$ & $66.32$  & $82.43$  & $140.00$ \\
    $0.5$  & $2.64$ & $7.82$ & $20.94$ & $54.51$ & $97.06$  & $121.99$ & $215.28$ \\
    $1$    & $4.22$ & $12.60$ & $34.62$ & $94.63$ & $176.18$ & $226.50$ & ---
  \end{tabular}
  \end{center}
  The probability that the strands stay $a$ apart at all is $1$, $0.435$, $0.225$
  and $0.041$.  The uniformly wound configuration whose segments touch the disc
  has radius $a/\cos(\pi k/(n-1))$ and tension energy
  $4(n - 1)(a/s)^2\tan^2(\pi k/(n - 1))\,kT$, which is $6.66$, $15.87$ and $53.67$ for
  $a = s/2$ and $k = 8, 12, 20$, and $26.66$, $63.47$ for $a = s$ and $k = 8, 12$.
  Most of the free energy is therefore entropic: the cost of confining the
  difference walk to wind about the axis.  It is present at $a = 0$, and over
  this range it grows faster than linearly in $k$.
\end{example}

\begin{example}[Torque against rotation]
  \label{ex:braid-torque}
  Let $a = s/2$.  For $D = s$ and $D = 4s$ the torque increases with $\psi$
  throughout.  For $D = 8s$, where the ends are farther apart than the strands
  wander (the midpoint of the bridge has standard deviation $\sqrt{n-1}\,s/2 \approx 5s$),
  the torque has a maximum of $1.52\,kT$ per radian at $0.31$ turns, falls to
  $1.09\,kT$ per radian at $0.95$ turns, and then increases slowly, to $1.56\,kT$
  per radian at six turns (Figure~\ref{fig:braids}).  Over the first quarter turn
  $F$ follows the tilt of free strands, $4D^2\sin^2(\psi/2)/((n - 1)s^2)\,kT$, whose
  torque $fD^2\sin\psi/(2L)$, with $L = (n - 1)b$, is the classical torque of two
  separated strands; at a quarter turn $F = 1.38\,kT$ against $1.29\,kT$.  The
  maximum and the minimum bracket half a turn, where straight strands would
  meet: before it the strands tilt, after it they wind about each other.  Direct
  simulation gives $F = 3.662 \pm 0.003$ and $7.19 \pm 0.06$ at half a turn and
  one turn, against $3.665$ and $7.275$.  In the units above, $D = 8s$ is
  $230$ nm, $L$ is about $10\ \mu$m and the maximum is about $6$ pN\,nm.
\end{example}

\begin{remark}[What is classical, and what the model leaves out]
  \label{rem:braid-model}
  The mechanics of braided DNA and its free energy at high braid density are
  classical \cite{Mar97}, and magnetic-tweezers experiments show a slightly
  twisted regime before the first crossing, then braids, then plectonemes
  \cite{CVBC05}.  Example~\ref{ex:braid-torque} shows the first two regimes in
  an exact computation for two Gaussian strands.  The model has no bending
  stiffness below the scale $b$, no electrostatics beyond the thickness $a$,
  and, since linkages are graphs over the axis, no plectonemes.  The ratio $a/s$
  depends on the coarse-graining scale $b$, while $(D/s)^2/(n - 1) = D^2f/(4kTL)$
  does not; the maximum appears between the values $0.16$ ($D = 4s$) and $0.65$
  ($D = 8s$) of this parameter.  The comparison is therefore qualitative.  The
  exact probabilities of Theorems~\ref{thm:three-levels}
  and~\ref{thm:braid-transfer}, with the topology of \S\ref{sec:braids} built in,
  are the new part.
\end{remark}

\subsection{Toward Brownian Linkages}
\label{subsec:brownian}

\begin{proposition}[Random-walk linkages converge to Brownian linkages]
  \label{prop:donsker}
  Let $z$ be a random-walk linkage with $z_1 = 0$ and steps of mean zero with
  $\mathbb E(\Re\delta)^2 = \mathbb E(\Im\delta)^2 = \sigma^2/2$ and $\mathbb E(\Re\delta\,\Im\delta) = 0$.  Rescale the $n$-th
  linkage by $1/n$ in height and $1/(\sigma\sqrt n)$ horizontally, and join the
  vertices by segments.  As $n \to \infty$ these chains converge in law, as graphs
  over $[0, 1]$, to the Brownian linkage with $\sigma = 1$ started at $0$.  In
  particular the probability of every cylinder corridor at fixed heights
  converges.
\end{proposition}
\begin{proof}
  This is Donsker's invariance principle \cite{Don51} for the planar random
  walk, read in the linkage.  The corridor probabilities converge because the
  boundaries of rectangles have Gaussian measure zero.
\end{proof}

\begin{proposition}[Linkage winding and Brownian winding]
  \label{prop:bessel-kernel}
  For $a = 0$ and $\nu \geq 0$, put $\rho = 2rr'/s^2$.  Then
  \[
    \hat K_0(r, r', \nu) \;=\; \frac2{s^2}\,e^{-(r^2 + r'^2)/s^2}\,I_\nu(\rho)
      \;+\; \frac{2\sin(\nu\pi)}{\pi s^2}\,e^{-(r^2 + r'^2)/s^2}\int_0^\infty e^{-\rho\cosh t - \nu t}\,dt .
  \]
  The first term is the Fourier transform in the winding of the transition
  density of planar Brownian motion on the universal cover of the punctured
  plane, over one level of a Brownian linkage.  The second term is the whole
  difference between a linkage step and a Brownian increment.  It vanishes for
  integer $\nu$, and relative to the first it is at most $K_0(\rho)/(\pi I_\nu(\rho))$,
  which decays like $e^{-2\rho} = e^{-4rr'/s^2}$: a linkage step differs from a Brownian
  increment only near the axis, where the step can turn by less than $\pi$ but
  the Brownian path can wind without bound.
\end{proposition}
\begin{proof}
  The identity
  $\int_0^\pi e^{\rho\cos\alpha}\cos(\nu\alpha)\,d\alpha = \pi I_\nu(\rho) + \sin(\nu\pi)\int_0^\infty e^{-\rho\cosh t - \nu t}\,dt$ is the
  integral representation of $I_\nu$ for $\Re\rho > 0$; insert it in
  Theorem~\ref{thm:braid-transfer}(ii).  For Brownian motion with
  $\mathbb E\abs{B_1 - B_0}^2 = s^2$, the component of the lifted transition density with
  frequency $\nu$ evolves under the radial operator
  $\partial_r^2 + r^{-1}\partial_r - \nu^2/r^2$.  Indeed, by the skew-product decomposition the winding is
  an independent Brownian motion run at the clock $\int\abs{B_u}^{-2}du$, so by
  Feynman--Kac the frequency-$\nu$ component is the kernel of the radial part
  killed at the rate $s^2\nu^2/(4r^2)$, which is $(2/s^2)e^{-(r^2 + r'^2)/s^2}I_{\abs\nu}(2rr'/s^2)$ with respect
  to $r'\,dr'$ after one level \cite[Ch.~XI]{RY91}.  For
  $\nu \geq 0$, $\int_0^\infty e^{-\rho\cosh t - \nu t}\,dt \leq K_0(\rho)$, and
  $K_0(\rho)/I_\nu(\rho) = O(e^{-2\rho})$ as $\rho \to \infty$.
\end{proof}

\begin{remark}[Winding laws, and an open asymptotic]
  \label{rem:winding-laws}
  For planar Brownian motion started away from $0$, $2\theta_t/\log t$ converges to the
  standard Cauchy law \cite{Spi58}.  For random walks with bounded or
  spherically symmetric steps, $2\theta_n/\log n$ converges instead to the hyperbolic
  secant law, of density $\frac12\operatorname{sech}(\pi x/2)$ \cite{Bel89, Bel91}.  The
  heavy Cauchy tail comes from windings close to the point, which a walk
  cannot make; Proposition~\ref{prop:bessel-kernel} locates this difference in
  the kernel, and Theorem~\ref{thm:two-strands} bounds it, since one level
  turns by less than $\pi$.  For the bridge from $D$ to $D$, which has two ends
  near the axis, one expects $2\Theta/\log n$ to converge to the sum of two
  independent hyperbolic secant variables, of variance $2$.  Simulation up to
  $n = 10^4$ with $D = s$ gives $\mathrm{Var}\,\Theta = 20.7$, $30.3$, $41.5$, $52.9$, $66.9$ at
  $n = 10^2, \ldots, 10^4$; a fit $a(\log n)^2 + b\log n + c$ gives $a = 0.35 \pm 0.08$, which
  cannot separate the two-sided value $\frac12$ from the one-sided value $\frac14$.
  Convergence in $\log n$ is too slow for simulation to settle this.
\end{remark}

\begin{remark}[Brownian braids]
  \label{rem:brownian-braids}
  Two independent Brownian linkages over the same heights form a Brownian
  braid, whose difference is again a Brownian linkage.  With zero thickness
  the class distribution at fixed ends has heavy tails, coming from the
  dependence of the Bessel kernel on $\abs\nu$, as in Spitzer's law.  With thickness $a > 0$, letting the level
  spacing tend to zero in Theorem~\ref{thm:braid-transfer} formally replaces the
  kernels by the Bessel operators of Proposition~\ref{prop:bessel-kernel} on
  $r > a$, with the difference absorbed when it reaches the disc.  For three or
  more strands the universal cover of the punctured plane becomes the
  universal cover of the space of $m$ distinct points in the plane, whose
  fundamental group is the pure braid group \cite{KT08}, and the transfer
  operator acts on functions on that cover.
\end{remark}
\section*{Summary}
\addcontentsline{toc}{section}{Summary}

\noindent\textbf{Geometric framework (\S\S\ref{sec:linkage}--\ref{sec:cpn}).}
The linkage map $\Lambda$ is a bijection $\C^n \cong \calL_n$, under which
every segment vector has unit height component and $\Lambda(z)$ is the graph
of $k \mapsto z_k$.  Bending, normals and torsion are governed by the second
differences: $\theta_k = 0$ iff $\Delta_k = 0$, the horizontal part of the
hinge normal is $i\Delta_k$, $\sgn\tau_k = \sgn\Im(\bar\Delta_k\Delta_{k+1})$,
and a linkage is planar iff its hodograph is straight.  The rigid motions
preserving $\calL_n$ form $\G \cong U(1)\ltimes\C$; the Frenet data are a
complete $\G$-invariant on non-planar linkages and satisfy $n-3$ relations.
Read as imaginary quaternions, one product of consecutive segments carries the
bending angle and the hinge normal, and transport by unit quaternions gives a
frame and complex curvatures $\xi_k$ that are real-analytic on all of $\C^n$, so
that total torsion extends across straight runs
(\S\ref{subsec:quaternion-frame}).  The frame is a canonical spin frame: on a
closed linkage closed up by a vertical segment, its holonomy
$Q = \cos(\phi/2) + \sin(\phi/2)\mathbf T_1$ in the unit quaternions gives
$\mathrm{Wr} \equiv 1 + \phi/2\pi \pmod 2$, while the rotation it induces gives the writhe
only modulo $1$.  A linear
map respects the shape iff $\one$ is an eigenvector, the only maps acting
rigidly on every linkage are $z \mapsto e^{i\alpha}z + (c^Tz)\one$, and for
Hamiltonians with $H\one = \mu\one$ shape and position evolve independently
(\S\ref{subsec:linear-maps}).
In the group hierarchy, $U(n)$ preserves only the moment of inertia about the
axis, $\T^n$ the radial profile, and $U(1)$ everything that is insensitive to
rotation about the axis; the $U(1)$-reduced theory is $\CP^{n-1}$.
Rescaling the planes changes their spacing, so of the Frenet data only the
signs of the torsions and the vanishing of the bending angles survive it; angles between linkages that are invariant
under similarities of the planes compare their segment sequences, or their
centred vertices in Kendall's sense, and the two choices differ
(Remark~\ref{rem:similarity-angles}).

\medskip\noindent\textbf{Winding numbers (\S\ref{sec:winding}).}
The vertex winding number $V \in \Z$ equals the linking number of the
closed-up linkage with the height axis.  It is preserved by $U(1)$ and, for
$n \geq 4$, by no subgroup of $\T^n_{\mathrm{cl}}$ that is not contained in
$U(1)$; for $n = 3$ it vanishes identically.  It lives on the pointed polygon
space, where it records the position of the axis relative to the shape, while
the rotation number of the hodograph is the integer invariant on the moduli
space.

\medskip\noindent\textbf{Configuration spaces (\S\ref{sec:config}).}
$\calC(\bs\rho) \cong \C \times \T^{n-1}$ for all $\rho_k > 0$, with
reductions $\tilde{\calC} \cong \T^{n-1}$ and $\hat{\calC} \cong \T^{n-2}$.
The moduli space $M(\bs\rho)$ of closed linkages is a smooth compact
orientable $(n-4)$-manifold for generic $\bs\rho$, possibly empty or a pair of
tori, whose topology changes at the walls by an explicit surgery.  Small
cases: two points or $\emptyset$ $(n=4)$; $S^1$, $S^1 \sqcup S^1$ or
$\emptyset$ $(n=5)$; for $n = 6$ a surface with
$\chi = -\sum_{S\text{ short}}(-1)^{|S|}$, of genus $4$ in the equilateral
case.

\medskip\noindent\textbf{Spectral content (\S\ref{sec:spectral}).}
All single-time shape data are blind to the energy shift $H \mapsto H + \beta I$,
so they see the spectrum at best modulo a common shift; generically, through
the rank-one structure of the difference Gram matrix, they see exactly that,
with no turnpike-type reconstruction needed (for $n = 3$ the Frenet data alone
leave a reflection $\lambda \mapsto -\lambda$ as well).  Energy shifts become the
grading of a category of Hermitian matrices whose isomorphism classes are the
spectra modulo a shift, and generically the shape layer determines the class
and nothing finer.  Two-time correlations
see the eigenvalues: $\mathbf R(s) = D\mathbf C(s)D^*$ is a sum of rank-one
atoms, and for $\tr\mathbf R$ positivity gives recovery from $n$ lags, none of
them at zero, which is optimal.  Differencing loses exactly the circle
$\Stab(D) \cong U(1)$: replacing $(H, z(0))$ by $(UHU^*, Uz(0))$ with
$U \in \Stab(D)$ leaves the whole difference trajectory unchanged, and the
cross-correlation with the common mode restores completeness.  The linkage does not provide a
new spectral estimation algorithm; it provides a geometric decomposition of an
existing one, with an exact account of what each geometric layer sees.

\medskip\noindent\textbf{Graphs of holomorphic functions (\S\ref{sec:graphs}).}
For $n = 2$ a function $f$ of one complex variable becomes the congruence of
lines joining $[z, 1]$ to $[f(z), 2]$.  The Cauchy--Riemann equations say that
its twist form is isotropic, equivalently that thin tubes of lines have round
horizontal sections at every height, and the twist density is then $\Im f'$.
The derivative acts on neighbouring lines as a screw whose multiplier runs
from $1$ to $f'(z)$ across the slab.  A holomorphic congruence has no
astigmatic focal lines, and it is normal, or classically shear-free, only
when $f$ is affine with real slope.  Fixed points are the vertical lines, with
positive index, and a fixed point is attracting, indifferent or repelling
according as the waist of the surrounding lines lies above, on or below the
mid-plane; orbits near an attracting fixed point are linkages whose torsion
has the handedness of the twist.  Inverse functions are mirror images in the
mid-plane, and the sheets of a multivalued inverse carry the same screws
exactly when they differ by additive constants, as for $\log$; for roots,
and for inverses of polynomials, the screws over a point sum to zero.  A
holomorphic curve in $\C^n$ is a stack of such congruences, one per slab, with
screw multipliers $d\Phi_{k+1}/d\Phi_k$; its velocity linkage is the same for every
direction up to a factor, and nearby linkages of the family all wind about
one of them through the same angle.

\medskip\noindent\textbf{Sequence spaces (\S\ref{sec:sequences}).}
A sequence gives an infinite chain, and chains in $\ell^p$ are asymptotic to
the height axis, which becomes intrinsic: translations no longer act, and the
shape determines the chain through its tail sums, but not stably, because $1$
lies on the boundary of the spectrum of the backward shift.  The norms measure
the radial profile: $\norm z_2^2$ is the moment of inertia and $\norm z_1$ the
total distance from the axis.  The isometries of $\ell^2$ see only the moment
of inertia and those of $\ell^1$ the radial profile up to rearrangement, which
realizes the hierarchy of \S\ref{sec:invariant-hierarchy} at $n = \infty$.
Finite excess length, shadow length and total curvature neither imply nor
follow from membership in $\ell^2$, and the shape weighted by height bounds
the norms (Hardy--Copson).  The backward shift lowers the chain by one level;
its eigenvectors are the spirals of \S\ref{sec:graphs} and its approximate
eigenvectors are long pieces of helices.  Twisting space about the axis turns
the moment of inertia into the mean square of the vertex sum (Parseval), and
spikes escaping up the chain are invisible in $\ell^2$ but not in $\ell^1$
(Schur).  For $0 < p < 1$, $\ell^p$ is not locally convex because spreading a
displacement over many levels makes it large: the average of $N$ spikes has size
$N^{1/p-1}$.  The convex hull of its unit ball is the unit ball of $\ell^1$, its
linear tests are those of $\ell^1$, and its balls stay convex in the logarithm
of the radial profile, hence pseudoconvex.  Neighbourhoods are tubes: the metric of
$\ell^\infty$ is the Hausdorff metric of the chains in $\R^3$ up to the length of
the longest segment, the product topology is Hausdorff convergence of every
finite part, and the norms of $\ell^p$ integrate the horizontal displacement
over the height.

\medskip\noindent\textbf{Dual linkages (\S\ref{sec:duality}).}
A functional is represented by its dual chain, the chain of the gradients of
its real part, which transforms like the chains it tests; the chain of its
values on the spikes is the mirror image.  In $\C^n$ every linkage is its own
dual.  The dual chains of $\ell^p$ are the chains of $\ell^q$: a chain and its
dual divide the harmonic decay $1/k$ between them.  The dual linkage of a
chain, the dual chain of its norming functional, keeps the direction of every
vertex from the axis and raises the normalized radial profile to the power
$p - 1$; it is the chain itself only for $p = 2$ or a flat profile, the phase
chain on the unit cylinder for $p = 1$, and the spikes at the farthest
vertices as $p \to \infty$.  The norm of $\ell^1$ is smooth in the G\^ateaux sense
exactly at the chains that never touch the axis and in the Fr\'echet sense
nowhere, because the tail always comes close to the cone point of the
distance to the axis.  In the non-reflexive spaces $\ell^1$ and $c_0$,
maximizing chains escape to infinity, as spikes or as ever longer pieces of
chains on the unit cylinder, and some functionals on $\ell^\infty$ have no dual
chain at all: they are observers at infinity, which see only the cluster
points of the vertices.  Duality exchanges tails and heads: a functional acts
on the shape through the cumulative chain of its dual, Copson's bound on the
distance to the axis is Hardy's inequality for centroids, and because the
cumulative chain of a twisted helix stays on a cylinder, the twisted vertex
sums of a chain with a finite shadow converge at every nonzero twist.

\medskip\noindent\textbf{Hardy space and operators (\S\ref{sec:hardy}).}
Through the generating function, $\ell^2$ is the Hardy space, and the spiral
$\mathbf h_{\bar\mu}$ is the dual chain of evaluation at $\mu$.  Up to rotation and
scale the spirals form a disc of curvature $-4$ in the projective space of
chains, on which the Fubini--Study distance is the arcsine of the
pseudo-hyperbolic distance, and the M\"obius group acts by unitary maps that
carry spirals to spirals.  They are the common eigenvectors of the anticausal filters, which
are exactly the operators commuting with lowering, because a spiral looks the
same from every height.  A Toeplitz operator applies a height-invariant rule
and cuts the result off at the floor.  For a polynomial symbol its index is
minus the winding number of the twisted vertex sum of the coefficient chain,
and it counts the spirals that decay upward and can rest on the floor; on
bi-infinite chains every such spiral opens up downward, and there is no index.
The difference operator is the borderline case, with its zero on the circle.
In weighted spaces the vertices carry masses: the kernels are spirals divided
by the masses, duality inverts the masses and exchanges the Bergman and
Dirichlet spaces, and the twist rotates every weighted shift into a multiple
of itself, which makes its spectrum a disc.  Infinitely many spirals are complete
exactly when their ratios violate the Blaschke condition and minimal exactly
when they satisfy it, so no family of spirals is a basis; normalized, they form
a Riesz sequence exactly when the products of the sines of their mutual angles
are bounded below, which is Carleson's condition.

\medskip\noindent\textbf{Holonomy (\S\ref{sec:holonomy}).}
The linkages off the axis form a principal $U(1)$-bundle over their shapes
modulo rotation, and zero angular momentum about the axis is a connection on
it, the mechanical connection: the kinetic energy splits into the energy of
the rotation and that of the change of shape.  The curvature is twice the
Fubini--Study form, with flux $2\pi$ through every projective line, so no
heading can be chosen continuously, and a cycle of shapes performed without
angular momentum turns the chain through minus twice the Fubini--Study area it
spans.  For a single segment this is half the solid angle the cycle encloses
on the Hopf sphere: two vertices that keep their radii while their relative
angle makes a full turn end up turned through $2\pi r_2^2/(r_1^2 + r_2^2)$,
the geometric phase of a spin $\frac12$.
For $n \geq 2$ every rotation can be produced in this way, and a spiral
carried without angular momentum around a loop of ratios comes back turned
through minus twice the hyperbolic area the loop encloses.  Under Schr\"odinger evolution the angular momentum is minus
the mean energy times the moment of inertia, and the shape moves at
Fubini--Study speed $\Delta E$.  Over a cycle the chain turns through the
dynamical rotation $-ET$ plus the holonomy of the cycle of shapes, the
Aharonov--Anandan phase; the energy shift is a uniform spin, so it lives
entirely in the dynamical part, while the holonomy belongs to the shape
layer.  Without cyclicity, the best-fit rotation of the initial chain onto the
current one plays the role of the total rotation.  The holonomy depends on
where the chain sits relative to the axis, so it is not a function of the
Frenet data; the spin about the centroid defines a holonomy over Kendall's
shape space that is, and it has an explicit formula in the turning data.
Through Noether's theorem the moment of inertia, the common mode and the
energy are the charges of rotation, translation and time.  The current
between neighbouring levels is the area their segment sweeps about the axis,
and along a chain whose accelerations point at the axis the same area is
conserved, a discrete Kepler law.

\medskip\noindent\textbf{Braided linkages (\S\ref{sec:braids}).}
A single linkage is never knotted; several linkages over the same planes form
a braid.  Two strands meet exactly when their difference linkage passes
through the axis, so a braided pair is an arbitrary mean linkage together
with an admissible difference linkage, and with fixed ends its braid is
decided by one number, the relative winding: the vertex winding of
\S\ref{sec:winding} applied to the difference.  Each fibre of the relative
winding is a contractible component of the space of braided pairs, and since
the strands turn about each other by less than half a turn between
consecutive planes, $k$ half-twists need exactly $\abs k + 2$ levels.  Closed
up, two strands give only the torus links $T(2, k)$, with linking number
equal to the vertex winding of the difference.

\medskip\noindent\textbf{Conformal maps onto polygons (\S\ref{sec:polygons}).}
A Schwarz--Christoffel map is seen twice.  In its graph congruence the corners
are focal events: the waist of the pencil descends to the disc plane at a
convex corner and rises to the polygon plane at a reflex one.  In its
coefficient chain every corner is a helix, with pitch set by the prevertex and
damping by the corner angle.  For regular polygons the helices cancel except
at every $m$-th level, and the chain is planar; for an irregular pentagon they
separate, though a reflex corner can stay buried under the corrections of the
sharper convex ones.  The area of the polygon is the moment of inertia of the
chain with Dirichlet masses.  All of this is classical complex analysis read
in the linkage.

\medskip\noindent\textbf{Functions on linkages (\S\ref{sec:functions}).}
Holomorphic functions on linkages are graded by rotation and twist, so a
holomorphic function that turns with the linkage is linear, a dual chain, and
no geometric invariant of a linkage can be holomorphic.  The polynomial
invariants are generated by Hermitian products of segments; nearest-neighbour
products generate them only rationally, the Frenet data reach two segments
apart, and invariants three segments apart are exactly those lost when two
consecutive segments are vertical.  Holomorphic maps that commute with rigid
motions are affine averages of vertices; those that preserve every shape are
rigid in rotation but may move each linkage by a holomorphic function of its
shape.  A function $\C^n \to \C$ is a rule for adding a vertex: linear rules grow
superpositions of spirals, the model spaces of finite Blaschke products;
reversible polynomial rules are the shift maps $az_1 + g(z_2, \ldots, z_n)$, the
Hénon maps for $n = 2$; and for $n = 1$ the orbit linkage near a fixed point is a
spiral when the point attracts, a helix on an invariant curve at a Siegel
point, and at a parabolic point lies in $\ell^p$ exactly for $p$ above the number
of petals.

\medskip\noindent\textbf{Multivalued functions (\S\ref{sec:multivalued}).}
A multivalued function of one variable acts on a linkage once a branch is
continued from the first vertex along the shadow.  The images obtained in this
way are countable; they are translates of one another exactly when the
derivative of the function is single-valued, and congruent exactly when its
modulus is.  The logarithms of a linkage are the deck translates of its
rotations about the axis: the coherent logarithm is the universal cover of the
admissible linkages, a closed linkage opens into one whose ends differ by $2\pi$
times its vertex winding number, spirals become straight, and the twist
becomes a shear.  A Schwarz--Christoffel map continued past the circle turns
the linkage about the corners of the polygon through twice the interior
angles.  For a regular $m$-gon the images are locally finite exactly for
$m = 3, 4, 6$, and dense otherwise.

\medskip\noindent\textbf{M\"obius maps and the set of spirals (\S\ref{sec:spiral-set}).}
A linear map of linkage space that carries spirals to spirals acts on their
ratios by a Möbius transformation, and every Möbius transformation arises.
The generators are the twist, the reversal of the chain and the binomial
transform.  Holomorphic maps of linkage space induce holomorphic maps of
ratios, while vertexwise maps can preserve spirals and still act
non-conformally.  With the Fubini--Study metric the set of spirals is a round
sphere for a single segment and the hyperbolic disc for infinite linkages.  In
between its curvature tends to $-4$ at the spirals that collapse or grow
fastest and equals $\frac{12}5(n^2 + 1)/(n^2 - 1)$ on the helices.  For
$3 \leq n \leq 12$ it runs monotonically between these values and the isometries
are only the twist, the reversal and conjugation, so the
Möbius symmetry of the disc of spirals is a property of infinite linkages.
In the spin-$(n - 1)/2$ representation of $SU(2)$, only the normalizer of the
torus turns each vertex within its plane and permutes the planes, through the
twist and the reversal, and these induce exactly the orientation-preserving
isometries.  With binomial masses the spirals are spin coherent states, and a
spiral carried around a loop of ratios turns through Berry's phase, $-(n - 1)/2$
times the solid angle.

\medskip\noindent\textbf{Integration on linkages (\S\ref{sec:integration}).}
Corridors are the families of linkages whose vertices are confined to
rectangles of their planes.  They generate the measurable families, and a
corridor's volume is the product of the areas of its rectangles.  The theory
of simple functions, measurable functions and integrals built on them is
Lebesgue's, transported by $\Lambda$.  The volume has four faces:
plane by plane; first vertex and horizontal steps; first vertex and segment
directions, with the weight $\prod_k\ell_k^3$; and position, orientation, size and
shape, $n\,dA(\zeta)\,d\vartheta\,r^{2n-3}dr\,d\mathrm{vol}_{FS}$.  Gaussian linkages have shapes
distributed by the Fubini--Study volume.  Chains with uniformly random upward
segment directions are Cauchy walks, whose end-to-end direction is again
uniform.  Linear maps multiply volume by $\abs{\det}^2$, and the binomial
transform preserves it; vertexwise maps multiply it by $\prod_k\abs{J_F(z_k)}$.  Among
vertexwise holomorphic maps, the group $\G$ is exactly where conformality and
preservation of volume meet.

\medskip\noindent\textbf{Differential equations (\S\ref{sec:odes}).}
A solution of a differential equation is a motion of linkages, read as the
state, as the phase linkage of a Hamiltonian system, as the jet linkage of a
scalar equation or as its sample linkage.  The jet linkage of an equation of
order $n$ follows the shift map of its rule, used as a vector field.  For
constant coefficients the modes are spirals whose ratios are the
characteristic roots, the shape converges to the dominant spiral, and
multiplying solutions by $e^{bt}$ acts on jets by the binomial transform.
Abel's identity is Liouville's theorem for jet linkages; the shift vector field
changes volume through the last vertex, where the shift map changes it through
the first; Hamiltonian evolutions preserve volume and cannot squeeze.  The
heat flow flattens every linkage into a vertical plane; for generic data its
limiting shape is the half-wave, and in general it is the first Neumann mode
present.  The length-shortening flow carries every linkage to the straight
one.  At a pole of order $p$ the jet linkage reaches the spiral at
infinity at distance $\abs{t - t_0}/(p + n - 2)$.

\medskip\noindent\textbf{Random linkages (\S\ref{sec:random}).}
Corridors that constrain finitely many planes are the cylinder sets of
infinite linkages, so random walks and Brownian motion are measures on
linkages, and a Gaussian linkage is the bead--spring chain whose modes are
those of the heat flow.  For two random strands the braid class is a random
variable decided by the difference walk.  For three levels its law is the
Gaussian measure of a wedge; in general a transfer operator on the universal
cover of the punctured plane gives the probability of every class, for
strands of any thickness, and its kernel differs from the Brownian winding
kernel only by a term that is exponentially small away from the axis.  The
free energy of braiding is mostly entropic, and for strands attached far
apart the torque needed to turn the bead has a maximum before half a turn and a minimum
before one turn, the sequence seen when two DNA molecules are braided.

\medskip\noindent\textbf{Open directions (consolidated):}
\begin{enumerate}
  \item Topology of the winding strata $\calP^{\mathrm{adm}}_q(\bs\rho)$.
  \item Admissible range of winding numbers for given $\bs\rho$.
  \item The reversal walls of the rotation number in $M(\bs\rho)$ and their
    Poincar\'e-dual classes.
  \item Physical interpretation of $V$ for quantum states ($\norm{z}=1$).
  \item Circulant unitary actions on winding strata (via the DFT analysis of
    \S\ref{sec:specific}).
  \item Metric geometry of $\hat{\calC}(\bs\rho) \cong \T^{n-2}$.
  \item Sample complexity of linkage-based spectral estimation in noise.
  \item Stability of shape-layer spectral recovery.
  \item The minimal level spacing as a geometric readout.
  \item Conditioning of eigenvector recovery modulo $\Stab(D)$.
  \item Orbit linkages of holomorphic maps over the whole Fatou set, in
    particular near Siegel discs, where the linearized orbits are regular
    discrete helices (\S\ref{subsec:fixed}).
  \item Holomorphic curves in $\C^n$, $n \geq 3$, as two-parameter families of
    linkages: which linkage invariants are governed by derivatives, as the
    twist is governed by $\Im f'$ for $n = 2$?
  \item Infinite linkages $e^{-iHt}z(0)$ for Hamiltonians on $\ell^2$ with
    continuous spectrum: what remains of the shape and phase layers of
    \S\ref{sec:spectral}?
  \item An intrinsic description, in terms of the Frenet data, of the chains in
    $\ell^1$ and in $\ell^2$.
  \item The Frenet data of the dual linkage $J_pz$ in terms of those of $z$: the
    duality map keeps the directions of the vertices but not the shape.
  \item The relation, if any, between the number of zeros of $F_z$ in the disc,
    which is the winding number of the twisted vertex sum, and the winding
    invariants of \S\ref{sec:winding}.
  \item A geometric description of the chains in the model spaces $K_\theta$ of
    singular inner functions, which are closed under lowering but contain no
    spiral (Remark~\ref{rem:beurling}).
  \item A Frenet formula for the holonomy $\hol_\G$: an expression in the
    transports $(\Phi_k, \Omega_k)$ of Remark~\ref{rem:two-transports}, in
    the spirit of the discrete zero-curvature condition.
  \item How the holonomy of a cycle of shapes compares with that of its dual
    cycle under the duality map $J_p$ of \S\ref{sec:duality}, which commutes
    with rotation about the axis but changes the moment of inertia.
  \item Braided linkages with three or more strands: which braids are
    realized with $n$ levels, and how the pairwise relative windings and the
    Frenet data of the strands constrain the braid
    (Remark~\ref{rem:sheared}).
  \item For two strands, the mean linkage framed by the difference is a
    ribbon; after closure, the C\u{a}lug\u{a}reanu--White--Fuller formula splits the
    linking number into twist and writhe, and the twist of the difference
    measured against the Frenet frame of the mean (\S\ref{sec:frenet}) would
    connect braiding to the shape layer.
  \item Nonlinear morphisms of linkages.  Remark~\ref{rem:shift-category} treats
    the linear maps that respect the shape layer up to an energy shift, and
    shows that among holomorphic maps only the linear ones carry every shift
    over unchanged.  Which non-holomorphic maps, for instance the polynomials
    in $z$ and $\bar z$ of Proposition~\ref{prop:equivariant-maps}(ii), respect the
    shape layer up to a shift, and do they form a category?
  \item Orbit linkages of Hénon maps: which two-vertex seeds grow bi-infinite
    orbit linkages in $\ell^2$ near a saddle fixed point, read through the
    stable and unstable manifolds of $\Phi_f$.
  \item Coherent continuation for multivalued maps $\C^n \to \C^n$ that do not act
    vertex by vertex, such as the inverses of the shift maps $\Phi_f$ of
    \S\ref{subsec:functions-rules} that are not bijective.
  \item Abelian integrals of genus $g \geq 2$, whose coherent images are
    translates by periods (Proposition~\ref{prop:congruent-images}(i)): when the
    period module, of rank up to $2g$ in $\C$, is discrete, and what the dense
    case looks like on linkages.
  \item A proof that $K_n > -4$ away from $0$ and $\infty$ for every $n \geq 3$, which
    would extend Theorem~\ref{thm:spiral-curvature}(iii) to all $n$, and the
    shape of $K_n$ near the helices as $n \to \infty$.
  \item The binomial transform on infinite linkages: for which $b$, and on which
    weighted spaces of \S\ref{subsec:weighted}, the operators $B_b$ are bounded,
    given that $\zeta \mapsto \zeta/(1 - b\zeta)$ does not preserve the disc.
  \item The Gaussian volumes of the winding classes of closed linkages
    (\S\ref{sec:winding}).  For the braid classes of two strands
    (\S\ref{sec:braids}) Theorem~\ref{thm:braid-transfer} computes them; their
    law as $n \to \infty$, conjecturally a sum of two hyperbolic secant laws
    (Remark~\ref{rem:winding-laws}), is open.
  \item The laws of segment directions that reproduce themselves as the law of
    the end-to-end direction, as the uniform law on the hemisphere does
    (Corollary~\ref{cor:cauchy}(iii)); the strictly $1$-stable laws of the
    horizontal steps are the natural candidates.
  \item Nonlinear spiral modes: near an equilibrium of an analytic rule whose
    characteristic roots $\lambda_j$ lie in the Poincaré domain without resonances,
    Poincaré's linearization makes the jet linkages convergent sums of spirals
    with ratios $\sum_jm_j\lambda_j$, $m_j \geq 0$.  What do the resonant terms, and the
    Siegel domain, look like on linkages?
  \item How the winding invariants of \S\ref{sec:winding} change along the
    length-shortening flow of closed linkages, which ends at a vertical
    segment where they are undefined.
  \item Sample linkages of nonlinear flows are delay coordinates: which shape
    and Frenet invariants of the sample linkage are invariants of the flow?
  \item A discrete Hasimoto correspondence for linkages: is there a motion of
    linkages that the complex curvatures $\xi_k$ of
    \S\ref{subsec:quaternion-frame} carry to the Ablowitz--Ladik lattice, as
    for discrete curves with equal edge lengths \cite{DS95}?  The edge lengths
    of a linkage vary, and its curvatures fill only part of the polydisc.
  \item Stable reconstruction from the shape.  Theorem~\ref{thm:hardy} bounds a
    chain by its differences weighted by height, and
    Proposition~\ref{prop:unstable} shows that some weight is needed.  Which
    weighted norms on the shape make the reconstruction Lipschitz into $\ell^p$?
    The Frenet data $(\ell, \theta, \tau)$ cannot serve, for any weights:
    $\abs{\delta_k} = (\ell_k^2 - 1)^{1/2}$ has infinite derivative at $\ell_k = 1$, and
    $\tau_k$ is undefined where $\Delta_k = 0$, which is where chains in $\ell^p$
    end up.  The question is for the complex curvatures $\xi_k$ of
    Theorem~\ref{thm:quaternion-frame}, which are real-analytic across straight
    runs, on chains of finite total curvature (Theorem~\ref{thm:tail-shape}(iii)),
    whose frames converge at infinity and can be fixed there.  Then an error in
    the bending at height $j$ tilts every segment below $j$, which suggests
    weights growing like $j^2$.
  \item The value of $D^2f/(4kTL)$ at which the torque maximum of
    Example~\ref{ex:braid-torque} appears, and its dependence on the thickness.
  \item The continuum limit of Theorem~\ref{thm:braid-transfer} for thick
    Brownian strands, and transfer operators for three or more strands on the
    universal cover of their configuration space.
\end{enumerate}

\section*{Acknowledgments}

The author carried out this work in collaboration with Claude, an AI model
developed by Anthropic.  Claude helped find and check proofs, write and edit
the text, and test the results numerically; it also reviewed an earlier
version of the manuscript for consistency and rigor and drafted the resulting
revision.  The author takes full responsibility for the contents of this
paper, including any errors.  The Python scripts used for these tests are in
the ancillary files; their \texttt{README.md} lists, for each numerical
statement in the text, the script that reproduces it.

\clearpage\phantomsection

\end{document}